\documentclass{amsart}

\usepackage{graphicx} 

\usepackage[english]{babel}

\usepackage[letterpaper,top=2cm,bottom=2cm,left=2cm,right=2cm,marginparwidth=1.75cm]{geometry}

\usepackage{tgtermes} 
\usepackage{amsmath}
\usepackage{setspace}
\usepackage{amssymb}
\usepackage{graphicx}
\usepackage[colorlinks=true, allcolors=blue]{hyperref}
\usepackage{amsthm}
\usepackage{mathtools}
\usepackage{tensor}
\usepackage{enumitem}
\usepackage{cancel}
\usepackage{caption}
\usepackage{subcaption}
\usepackage{listings}
\usepackage{tikz-cd}
\usetikzlibrary{cd}

\numberwithin{equation}{section} 
\usepackage{algorithm}
\usepackage{algorithmic} 

\usepackage[colorlinks=true, allcolors=blue]{hyperref}
\usepackage{mathrsfs}
\allowdisplaybreaks

\theoremstyle{plain}
\newtheorem{defn}{Definition}[section]
\newtheorem{thm}{Theorem}[section]
\newtheorem{prop}{Proposition}[section]

\newtheorem{lemma}{Lemma}[section]
\newtheorem{cor}{Corollary}[section]
\theoremstyle{remark}
\newtheorem{rmk}{Remark}[section]
\newtheorem{claim}{Claim}[section]
\newtheorem{asumpn}{Assumption}[section]

\newlist{proofparts}{enumerate}{2}
\setlist[proofparts]{
  listparindent=\parindent,
  leftmargin=0pt,
  itemindent=*,
  parsep=0pt plus 1pt,
  }
\setlist[proofparts,1]{label=\textbf{Part \arabic*.}}
\setlist[proofparts,2]{label=\textbf{Part \arabic{proofpartsi}.\arabic*.}}

\title[Ancient MCF blowing down to quadratic cones]{Non-static ancient mean curvature flow asymptotic to certain quadratic cones}

\author{Yuxuan Song}
\address{Warwick Mathematics Institute, University of Warwick}
\email{yuxuan.song@warwick.ac.uk}

\author{Maxwell Stolarski}
\address{School of Mathematics and Statistics, University College Dublin}
\email{maxwell.stolarski@ucd.ie}

\begin{document}

\begin{abstract}
    Given an area-minimising quadratic cone satisfying a purely dimensional constraint, we construct a non-stationary ancient solution to the mean curvature flow whose parabolic blow-down limit is given by the cone. The construction relies on a reparametrisation of the unstable eigenspaces over the cone based on a generalised Jacobi field, and a refined analysis of a non-local linear PDE. Our solution intersects the cone and diverges away from the cone at large scale on each fixed time slice.
\end{abstract}

\maketitle

\tableofcontents

\section{Introduction}


A central theme in the study of geometric evolution problems is the analysis of singularities, which one typically studies via a blow-up procedure to look at potential singularities at an infinitesimal scale. Such a rescaling process leads us to special solutions to the geometric equation which are defined for all sufficiently negative times $t \in (-\infty, T]$. These are called \textit{ancient solutions} to geometric flows, which were first introduced by Hamilton \cite{Hamilton1993TheFO} in the context of Ricci flows.

Similar phenomena have also been extensively studied in \textit{mean curvature flows (MCF)}, an analogue of the heat equation in extrinsic differential geometry, which will be our focus in the present work. A $1$-parameter family $F(\cdot, t) \colon M^n \rightarrow \mathbb{R}^{n+1}$ of hypersurfaces is flowing by mean curvature if the following evolution equation is satisfied: \begin{equation}
    \left(\frac{\partial F}{\partial t}\right)^{\perp} = \mathbf{H}_{M_t} = -H_{M_t}\nu_{M_t},
\end{equation} where $\mathbf{H}_{M_t} = -H_{M_t}\nu_{M_t}$ is the \textit{mean curvature vector} of the time-slice $M_t = F(M, t)$. 
As the negative gradient flow of the area functional, one would expect the parabolic smoothing effect of the flow to deform a hypersurface with simpler geometry, while the competing non-linear nature of the evolution typically forces singularities to develop. In particular, the mean curvature flow with closed initial data always develops a finite-time singularity as a result of the avoidance principle. Application of mean curvature flow to geometric and topological questions requires a refined understanding of its singularity structure and thus its ancient solutions, in pursuit of a canonical extension past singular times.

\subsection{Ancient solutions with prescribed behaviour at spatial infinity and statement of the main result}

One might hope to understand the local behaviour of mean curvature flows near singularities via a classification of ancient mean curvature flows in full generality. This is however well-known to be almost impossible by the example of self-shrinking torus due to Angenent \cite{AngenentDoughnut92} and more recently by Bourni-Langford-Mramor \cite{bourni2019constructionclosednonconvexnonsoliton}. A promising route is to study ancient flows with prescribed asymptotic geometry near infinity. Given an ancient mean curvature flow $(M_t \mid t \leqslant 0)$, we consider as $\varrho \nearrow \infty$, a parabolic rescaling of the flow: \begin{equation*}
    M_t^{\varrho} := \varrho^{-1} M_{\varrho^2t}  \quad \text{ for all }\,\, t \leqslant 0.
\end{equation*} One can typically evoke a suitable compactness theory to pass to a subsequential limit $(M^{\infty}_t)$ (possibly only in the varifold sense), which gives us a \textit{tangent flow at $-\infty$ of $(M_t)$}. A consequence of Huisken's monotonicity formula \cite{Huisken90} is that a tangent flow at $-\infty$ is always homothetically shrinking. More precisely, up to higher multiplicity, any tangent flow (at $-\infty$) is given by $M_t^{\infty} = \sqrt{-t}\Sigma$ for some (possibly non-smooth) hypersurface $\Sigma \subset \mathbb{R}^{n+1}$ satisfying the following elliptic equation: \begin{equation}\label{eqn:SelfShrinkerEqn}
    \mathbf{H}_{\Sigma} + \frac{1}{2}F_{\Sigma} = 0.
\end{equation} We call any solution to the above equation a \textit{self-shrinker}, which can be equivalently defined as a critical point to the \textit{Gaussian area functional}: \begin{equation}
    \mathcal{F}(\Sigma) := (4\pi)^{-\frac{n}{2}} \int_{\Sigma} e^{-\frac{|x|^2}{4}}\, d\mu_{\Sigma}(x).
\end{equation} The most studied and perhaps simplest examples of self-shrinkers are given by generalised cylinders $\mathbb{R}^{n-k} \times S^k(0, \sqrt{2k})$ for $0 \leqslant k \leqslant n$, which have been long conjectured to model generic singularities and thus far enjoyed major development in recent years (see e.g. \cite{ccms24_generic, CCMS24}).

Despite its significance towards understanding generic mean curvature flows, generalised cylinders are smooth self-shrinkers while general tangent flows at $-\infty$ typically only arise as limits in the sense of Brakke flows. In particular, one cannot rule out singular self-shrinkers as potential singularity models. One can see that any minimal cone in $\mathbb{R}^{n+1}$ satisfies (\ref{eqn:SelfShrinkerEqn}) in the weak sense as a consequence of the monotonicity formula for stationary integral varifolds. 
Therefore, one is naturally led to consider ancient flows whose asymptotic geometry is determined by a regular area-minimising hypercone.

Through a series of contribution from S.Bernstein \cite{bernstein1917theoreme}, Fleming \cite{Fleming1962OnTO}, De Giorgi \cite{deGiorgi1965UnaED}, Almgren \cite{Almgren1966SomeIR}, and Simons \cite{simons1968minimal}, one can see that non-flat area-minimising hypercones can only exist in ambient dimension at least $8$. A fundamental example is the \textit{Simons' cone} or more generally \textit{minimising quadratic cones}, which are crucial in the regularity theory of area-minimising hypersurfaces.

\begin{defn}[Simons' cone and general quadratic cones]
    Let $n \geqslant 7$ and $p,q \geqslant 2$ such that $p + q = n+1$ as usual. The $(p,q)$ quadratic cone $\mathbf{C}_{p,q}$ is an $O(p) \times O(q)$-invariant regular hypercone which can be parametrised as follows:
    \begin{equation}\label{eqn:QuadConeDefn}
        \mathbf{C}_{p,q} := \{(x,y) \in \mathbb{R}^p \times \mathbb{R}^q \mid (q-1)|x|^2 = (p-1)|y|^2\} \subset \mathbb{R}^{p} \times \mathbb{R}^{q} = \mathbb{R}^{n+1}.
    \end{equation}
\end{defn}

The quadratic cones, which can be thought of as cones over products of spheres, are perhaps the most well-understood class of minimising cones. Simons \cite{simons1968minimal} first wrote down the cone $\mathbf{C}_{4,4}$ and proved it is minimal in the weak sense. Using ODE method, Bombieri-De Giorgi-Giusti \cite{BDGG69} constructed an $O(4) \times O(4)$-invariant smooth minimising hypersurface asymptotic to the Simons' cone, which lies entirely on one side of the cone. More generally, one can show that $\mathbf{C}_{p,q}$ is locally minimising whenever $(p,q) \neq (6,2), (2,6)$.
Moreover, Hardt-Simon \cite{HS85} showed that on either side of an arbitrary locally minimising regular hypercones, there exists an $O(p) \times O(q)$-invariant real-analytic area-minimiser $S_{\pm}$ of distance $1$ from the origin, which is asymptotic to the cone. One can generate a foliation of the complement of the cone by dilating $S_{\pm}$, which gives us a one-sided rigidity statement for area-minimising hypersurfaces. Based on the work of Hardt-Simon, Wang \cite{Wang2022MeanConvexSmoothing} recently constructed a smooth minimising hypersurface on one side of any minimising cone, while the uniqueness statement of such one-sided perturbation remains open.

The importance of quadratic cones and the associated \textit{Hardt-Simon (HS) foliation} is also reflected in the regularity and singularity theory for mean curvature flows. Vel\'{a}zquez \cite{Velzquez1994CurvatureBI} constructs, as a perturbation of the Simons' cones $\mathbf{C}_{m,m}$, a collection of solutions to the mean curvature flow with the same symmetry as the cone. Each solution develops a finite-time singularity such that one sees the Simons' cone after a parabolic rescaling (\textit{Type-I}) around the singularity. On the other hand, rescaling by the rate at which the second fundamental form blows up (\textit{Type-II}), Vel\'{a}zquez's solution converges to an associated HS leaf (see also extensions to general minimising quadratic cones by Liu \cite{liu24compactmcf} and non-symmetric minimising cones by Huang \cite{huang2025meancurvatureflowconverging}). In particular, the cone and the associated HS leaves are stationary and thus ancient MCFs arising as potential singularity models. Therefore, one is naturally led to the following question: \begin{equation*}
    \textit{Is there a non-stationary ancient solution whose tangent flow at $-\infty$ is given by a multiplicity-$1$ minimising quadratic cone?}
\end{equation*} Notice an analogous question in the elliptic setting has been answered by Simon-Solomon \cite{Simon1986MinimalHA}: a minimal hypersurface whose tangent cone at infinity given by a minimising quadratic cone is either the cone itself or an associated Hardt-Simon leaf. On the parabolic side, in a series of recent works \cite{Park26Unique1Sided}, \cite{park2026nongenericitymeancurvatureflow}, Park provides a partial negative answer to the above question: any \textit{one-sided} ancient MCF asymptotic to a minimising quadratic cone coincides with a HS leaf or the cone itself. Dropping the one-sided assumption, our main result in this article shows the existence of a non-stationary ancient flow crossing the cone. 

\begin{thm}[Existence of non-stationary ancient flow]\label{thm:informal}
    Let $p \geqslant 3$, $q \geqslant 2$, $n \geqslant 8$ such that $n+1=p+q$. Then there exists a non-stationary smooth, ancient solution $\mathcal{M} = (M_t \mid t \leqslant t_0)$ to the mean curvature flow whose tangent flow at $-\infty$ is given by the stationary flow of $\mathbf{C}_{p,q}$. Moreover, $\mathcal{M}$ has the same symmetry as its asymptotic cone and each time-slice intersects the cone.
\end{thm}

\begin{rmk}
    The concept of ancient solutions to a parabolic equation is analogous to the entire solutions of an elliptic equation, which allows us to view our existence result and the one-sided classification in \cite{Park26Unique1Sided}, \cite{park2026nongenericitymeancurvatureflow} as a starting point for a parabolic analogue of the classical Bernstein theorem.
\end{rmk}

There have been recent works suggesting that an instability of a critical point for a given energy functional corresponds to an ancient solution to the associated gradient flow. Indeed, this intuition was made precise in the work of Choi-Mantoulidis \cite{CM22}: given a Euclidean bundle $\pi \colon V \rightarrow \Sigma$ over a closed manifold and an elliptic functional $\mathcal{E} \colon \Gamma(V) \rightarrow \mathbb{R}$, for an unstable critical section $f$ of \textit{Morse index $I \in \mathbb{N}$}, there exists an $I$-parameter family of ancient gradient flows coming out of $f$. This principle was then extended to a non-compact setting by Chodosh-Choi-Mantoulidis-Schulze \cite{ccms24_generic}, where they constructed smooth ancient rescaled flows coming out of a fixed asymptotically conical self-shrinker $\Sigma \subset \mathbb{R}^{n+1}$. This is in fact a general phenomenon for non-linear parabolic PDEs (see for instance \cite[Chapter 9]{Lunardi1995}) where the asymptotic behaviour of the solution is determined by the linearisation at the limiting solution. Back to our setting, while any minimising quadratic cone $\mathbf{C}_{p,q}$ is necessarily (strictly) stable for the area functional, it is in fact unstable as a singular self-shrinker, i.e. for the Gaussian area.
More concretely, one can compute (see Proposition \ref{prop:spectral}) the spectrum of the \textit{linearised rescaled mean curvature operator} at the cone, where, modulo unstable and neutral modes induced by ambient isometries, $\mathbf{C}_{p,q}$ admits exactly two instabilities. The first unstable mode corresponds to precisely the decay rate in space of any HS leaf to the cone near infinity, whence one can interpret the HS leaves as an ancient solution corresponding to the first instability. In this article, we construct an ancient rescaled flow which corresponds to the second unstable eigenmode.

\begin{rmk}
    The spectral analysis of the linearisation operator at the cone $\mathbf{C}_{p,q} \subset \mathbb{R}^{n+1}$, i.e. existence of two geometrically significant instabilities, holds whenever $n \geqslant 7$, $p,q \geqslant 2$, in particular also including the stable, non-minimising cones $\mathbf{C}_{2,6}, \mathbf{C}_{6,2} \subset \mathbb{R}^8$. 
    The condition $n \geqslant 8$ arises from the non-linear error estimate and an improved asymptotic expansion for the associated HS leaves near infinity. We remark also that there exists an eigenvalue condition \cite[Page 4, (C)]{Simon1994} over the link which separates the $7$-dimensional minimising cones $\mathbf{C}_{4,4}, \mathbf{C}_{3,5}, \mathbf{C}_{5,3}$ from the higher-dimensional cases.
\end{rmk}

\subsection{Outline of construction and main ansatz}

The main strategy is again motivated by the spectral properties of a linearisation operator $\mathscr{L}_{f_{\mathbf{C}_{p,q}}}$ at the cone. We summarise the main strategy here and leave the precise formulation/definitions of involved quantities, parameters and operators to later sections. Ideally, akin to \cite[Section 3]{CM22} and \cite[Section 3, 6]{ccms24_generic}, one would want to construct an ancient rescaled flow as an $L^2$ perturbation of the cone with prescribed unstable components. Essentially due to the singular nature of the asymptotic model, this strategy need not give rise to a smooth ancient solution (see \cite{CHS84} for construction of singular examples in the elliptic setting). Near the isolated conical singularity in the asymptotic cone at a sufficiently small scale, which we refer to as the \textit{Hardt-Simon scale}, the linearisation operator no longer governs while the higher order errors become dominant (see Section \ref{section6}). This suggests to divide the problem into different regions, where one should consider a different model solution near the singularity.

An asymptotic matching argument similar to \cite[Section 2.3]{ADSTypeII} suggests to use a family of HS leaves evolving in time as a model solution near the origin, where the degeneration scale $\varrho(\tau)$ as $\tau \searrow -\infty$ (again derived in Section \ref{section6}) is chosen at main order to match the decay of the second unstable $\mathscr{L}_{f_{\mathbf{C}_{p,q}}}$-eigenmode. Notice here (see a more precise formulation in Proposition \ref{prop:spectral}) the second eigenmode $\varphi_2(s) = C_1s^{-\gamma_-} - C_2s^{2-\gamma_-}$ consists of two components with different behaviour near infinity, which we informally refer to as the \textit{decaying mode} and the \textit{growing mode}. Notice the $s^{-\gamma_-}$ component corresponds precisely to the spatial decay rate of a given HS leaf near infinity, which suggests to use the time-varying family of HS leaves as a global model. To match the desingularising effect of the leaves on the spatial blow-up $s^{-\gamma_-}$ near the origin, we also need to modify the growing mode near the origin. Our modification is based on a generalised Jacobi field, which is later glued to the true growing mode (see Section \ref{section:gluing}) at a time-dependent scale near infinity. This approach is motivated by the construction of perturbative spectral basis by Stolarski-Su \cite{stolarski2026spectralanalysisfinitetimesingularities} in the setting of Lagrangian mean curvature flows.

The above informal argument suggests to prescribe an unstable perturbation of the cone by the second eigenmode $e^{-\lambda_2\tau}\varphi$ at large scale, which gives us an approximate rescaled flow. More concretely, under the $O(p) \times O(q)$-symmetry assumption, one is reduced to (see Section \ref{section:variation}) studying \textit{profile functions} $U(\cdot, \tau) \colon [0, \infty) \rightarrow [0, \infty)$ solving: \begin{equation*}
    \frac{\partial U}{\partial \tau} = \mathscr{H}(U(\cdot, \tau)).
\end{equation*} Denoting by $\Phi_2 = \Phi_2^{\varrho, a_2}$ the approximate growing mode obtained based on a generalised Jacobi field with prescribed time decay $a_2(\tau) = \mathcal{O}(e^{-\lambda_2\tau})$ and a parabolic gluing construction (see Section \ref{section:gluing}), we impose the following ansatz on the full flow: \begin{equation}\label{eqn:RMCFAnsatzRhoA2}
    U(\cdot, \tau) = h_{\varrho(\tau)} + \Phi_2 + u(\cdot, \tau),
\end{equation} where $h_{\varrho(\tau)}$ is the profile function determining the HS leaf at scale $\varrho(\tau)$ (see Proposition \ref{prop:MinSurfAsympSummary}). Writing $f_{\mathbf{C}_{p,q}}$ for the profile of the quadratic cone, one can see that, to leading order, $h_{\varrho(\tau)} + \Phi_2^{\varrho, a_2}$ approximates $f_{\mathbf{C}_{p,q}} + e^{-\lambda_2\tau}\varphi_2$, which is an approximate solution to the rescaled flow equation. Reminiscent of the construction of ancient towers of bubbles by Daskalopoulos-del Pino-\v{S}e\v{s}um \cite{delpino2012typeiiancientcompact}, one studies the linearised rescaled flow equation at the time-dependent non-critical points $h_{\varrho(\tau)}$. The linear problem can be thought of as solving for the stable component of the perturbation from the quadratic cone, which is not necessarily preserved by the associated solution operator. To this end, one needs to incorporate a \textit{non-local orthogonality correction term} $C_{\varrho(\tau)}(u)$ (see Section \ref{section:variation}, \ref{section:gluing}, \ref{section:L2theory} for details) analogous to \cite[Section 2.1]{delpino2012typeiiancientcompact}, which gives us the main linear non-local equation of interest: \begin{equation*}
    \left(\frac{\partial}{\partial \tau} - \mathscr{L}_{h_{\varrho(\tau)}}\right)u = g - C_{\varrho(\tau)}(u),
\end{equation*} where, loosely speaking, a solution $u$ lies in the stable eigenspaces whenever $g$ does. We develop, in Section \ref{section:L2theory}, an $L^2$ existence theory for the non-local linear equation above via energy estimates and fixed point arguments. A key tool is an $L^2$ non-concentration inequality (\ref{eqn:L2nonConcentration}), which allows one to establish a full a priori energy estimate assuming the orthogonality condition. Section \ref{section:schauder} defines a globally weighted H\"{o}lder space suited for the later non-linear error estimate, which arises from assigning different weights near the origin and spatial infinity. In the same section, we derive a weighted estimate over the \textit{inner, parabolic and outer regions} by rescaling. To obtain a full a priori Schauder estimate, we prove, based on Liouville-type theorems developed in Sections \ref{section:blowupHS1}, \ref{section:blowupCone}, an $L^{\infty}$ non-concentration inequality (Theorem \ref{thm:LInftyNonConcentrationAncientSoln}) near the origin, which controls the solution by its behaviour over the parabolic region. Similarly, we also prove a barrier estimate near infinity based on an Ecker-Sobolev inequality argument. The required pointwise estimate thus follows by embedding the weighted H\"{o}lder space into a parabolic Sobolev space and an application of (\ref{eqn:L2nonConcentration}).

In general one cannot guarantee that the resulting non-linear error, denoted by $\mathscr{E}_{\tau}(\widetilde{u}) = \mathscr{E}^{\varrho, a_2}_{\tau}(\widetilde{u})$ depending on $(\varrho, a_2)$, satisfies the required orthogonality conditions. Therefore, we first consider the following projected equation: \begin{equation*}
    \left(\frac{\partial}{\partial \tau} - \mathscr{L}_{h_{\varrho(\tau)}}\right)u = \Pi_{>0}^{\varrho}\mathscr{E}_{\tau}^{\varrho, a_2}(\widetilde{u}) - C_{\varrho(\tau)}(u),
\end{equation*} where $\Pi_{>0} = \Pi_{>0}^{\varrho}$ is a projection map onto the stable eigenspaces to be determined later. Using fixed point arguments, one can obtain an ancient solution to the project equation above in the weighted H\"{o}lder space for each admissible pair of time-dependent parameters $(\varrho, a_2)$. The main assumption on the decay of $(\varrho, a_2)$ as $\tau \searrow -\infty$ is stated in Section \ref{section6}. Finally, in Sections \ref{section:nonlinearParam} and \ref{section:MainProof}, by solving the system of ODEs in time coming from the orthogonality correction, we derive the existence of an admissible pair $(\varrho, a_2)$ such that $\mathscr{E}_{\tau}^{\varrho, a_2}(\widetilde{u}) = \Pi_{>0}^{\varrho}\mathscr{E}_{\tau}^{\varrho, a_2}(\widetilde{u})$. The approach for working with a projected error is again motivated by \cite{delpino2012typeiiancientcompact} for constructing Type-II ancient Yamabe flows.

\begin{rmk}[Comparison with Lawlor neck desingularisation in LMCF]
    Our analysis is comparable to the work of Stolarski-Su \cite{stolarski2026finitetimesingularitieslagrangianmean}, \cite{stolarski2026spectralanalysisfinitetimesingularities} quantitatively describing finite-time singularity formation in Lagrangian mean curvature flows. In their case, the asymptotic model is given by a special Lagrangian transverse pair of cones with accompanying (smooth) Lawlor necks deforming towards the cone model. This special Lagrangian desingularisation is however not $L^2$ integrable, which forces the whole spectral analysis to be carried out over degenerating Lawlor necks via a construction of perturbative spectral basis. Here, under the symmetry assumption, one reduces to weighted $L^2$ spaces over $[0, \infty)$. These uniformly embed into the $L^2$ space over the cone (see Section \ref{section:L2theory}) which makes our analysis simpler.
\end{rmk}

\begin{rmk}
    One can also regard the orthogonality conditions (and the associated non-local correction term) as a solvability condition (see for instance \cite{WeiZhangZhou2022} for a more detailed exposition) for the linear equation.
\end{rmk}

\begin{rmk}[Lower-dimensional unstable cones]
    By taking the cone over any products of spheres, we obtain examples of unstable (for the area functional) minimal cones in $\mathbb{R}^{n+1}$ for all $2 \leqslant n \leqslant 6$. Using ODE methods, one can construct an infinitely wiggly smooth minimal surface asymptotic to the unstable cone as outlined in \cite[Lecture 4]{ilmanen2026lecturesmeancurvatureflow}. It is unclear to the author how one might construct ancient MCFs asymptotic to such an unstable cone.
\end{rmk}
\addtocontents{toc}{\protect\setcounter{tocdepth}{0}} 
\subsection*{Acknowledgements}
The authors are grateful to Felix Schulze for many insightful comments and for suggesting geometric applications of the result in the present work, which has led to an issue that was overlooked in an earlier draft. 
Moreover, the authors thank Junyoung Park and Natasa \v{S}e\v{s}um for their interest in this work, especially to Junyoung Park for many illuminating discussions on his work.
Y.S. would also like to thank Riccardo Caniato, Luca Gennaioli, Shing Tak Lam, James Tissot and Harry Turnbull for helpful conversations. 

Y.S. is supported by the Warwick Mathematics Institute Centre for Doctoral Training, and gratefully acknowledges funding by University of Warwick’s Chancellors' International Scholarship scheme.
M.S. was supported by a Leverhulme Trust Early Career Fellowship (ECF-2023-182).

\subsection*{On the use of AI}

Prior to using AI, the authors developed the main strategy and completed most of the proof by July 2026. AI tools were used to identify grammar mistakes and errors in compiling LaTeX codes, in particular with literature searches and correction of BibTeX citations. The authors have also used AI to check some routine computations, in particular the computations in Remark \ref{rmk2.2}, which were carried out after having realised the link between the diffeomorphism invariance of the area functional and non-normal perturbations from computing the first variation. No AI generated text is included in the paper. All mathematical ideas, arguments and results are due to the authors.
\addtocontents{toc}{\protect\setcounter{tocdepth}{2}}
\section{Preliminaries}\label{section1}

\noindent\textbf{Notation.} Given $I \subseteq \mathbb{R}$ and functions $\mathrm{u}, \mathrm{v} \colon I \rightarrow \mathbb{R}$, we write $\mathrm{u} \lesssim_{\cdot} \mathrm{v}$ (resp. $\mathrm{u} \gtrsim_{\cdot} \mathrm{v}$) if there exists some constants $C \in (0, \infty)$ depending only quantities in the subscript such that $\mathrm{u}(s) \leqslant C \mathrm{v}(s)$ (resp. $\mathrm{u}(s) \geqslant C\mathrm{v}(s)$) for all $s \in I$. We write $\mathrm{u} \sim_{\cdot} \mathrm{v}$ if $\mathrm{u} \lesssim_{\cdot} \mathrm{v} \lesssim_{\cdot} \mathrm{u}$. We often use the big-O notation as follows: $\mathrm{u} = \mathcal{O}(\mathrm{v})$ if $|\mathrm{u}| \lesssim_{p,q} |\mathrm{v}|$. \\
We will always denote by $\mathcal{L}^1$ the $1$-dimensional Lebesgue measure, restricted to the half-line $[0,\infty)$ unless explicitly stated otherwise. Furthermore, given a compactly supported smooth vector field $V \in C^{\infty}_c(\mathbb{R}^{n+1}; \mathbb{R}^{n+1})$, we denote by $e^{tV}$ the $1$-parameter family of diffeomorphism generated by $V$. 

\subsection{Reduction to ancient rescaled mean curvature flows}

Let us revisit our main question on the existence of an ancient MCF asymptotic to a quadratic cone. It is convenient to reformulate in the language of \textit{rescaled mean curvature flows (RMCF)}, which is the negative gradient flow of the Gaussian area functional, characterised by the following evolution equation: \begin{equation}\label{eqn:RMCFNoSym}
    \frac{\partial F}{\partial \tau} = \mathbf{H}_{M_t} + \frac{1}{2}F_{M_t}^{\perp} = \left(-H_{M_t} + \frac{1}{2}\langle F_{M_t}, \nu_{M_t} \rangle \right)\nu_{M_t}. 
\end{equation} Given an ancient solution $\mathcal{M} = (M_{\tau} \mid \tau \leqslant \tau_0)$ to the rescaled flow equation (\ref{eqn:RMCFNoSym}) with $\tau_0 \leqslant 0$, we obtain an ancient solution to the mean curvature flow via a continuous rescaling process: \begin{equation}
    \overline{M}_t = \sqrt{-t} M_{-\log(-t)} = e^{-\tau/2}M_{\tau} \quad \text{ for all }\,\,\, t \in (-\infty, -e^{-\tau_0}],
\end{equation} where $t(\tau) := -e^{-\tau}$ or equivalently $\tau(t) := -\log(-t)$. Suppose further that an ancient rescaled flow $(M_{\tau} \mid \tau \leqslant \tau_0)$ satisfies $M_{\tau} \rightarrow \mathbf{C}_{p,q}$ in the varifold sense as $\tau \searrow -\infty$. Then undoing the rescaling, one can show that the associated solution $(\overline{M}_t)$ to the mean curvature flow satisfies for all $-\infty < t \leqslant -e^{-\tau_0}$: \begin{equation*}
    \overline{M}_t^{\varrho} = \varrho^{-1}\overline{M}_{\varrho^2t} = \frac{1}{\varrho}\left(\sqrt{-\varrho^2t}M_{-\log(-\varrho^2t)}\right) = \sqrt{-t}M_{-\log(-\varrho^2t)} \overset{\varrho \rightarrow \infty}{\longrightarrow} \sqrt{-t}\mathbf{C}_{p,q} = \mathbf{C}_{p,q},
\end{equation*} which implies that the stationary flow of the quadratic cone is the unique tangent flow at $-\infty$ of $(\overline{M}_t)$. In particular, in order to prove Theorem \ref{thm:informal}, it suffices to construct an ancient solution to the rescaled flow equation (\ref{eqn:RMCFNoSym}) with the required properties.

\subsection{Geometric quantities on invariant hypersurfaces}

Let $p,q \geqslant 2$, $n \geqslant 7$ such that $n+1=p+q$. Let $M^n \subset \mathbb{R}^p \times \mathbb{R}^q$ be an $O(p) \times O(q)$-invariant hypersurface. Since $O(p)$ and $O(q)$ act transitively on $S^{p-1}$ and $S^{q-1}$ respectively, writing $\Pi := \{(x^1, 0, \dots, 0, y^1,0, \dots,0) \in \mathbb{R}^p \times \mathbb{R}^q \mid x^1, y^1 \geqslant 0\}$, $M^n$ is determined by its planar intersection $M^n \cap \Pi$, which we refer to as its \textit{profile curve}. We shall impose the further restriction that the profile curve of $M$ is graphical. More precisely, there exists some $U \colon \mathbb{R}_{\geqslant 0} \rightarrow \mathbb{R}_{\geqslant 0}$ such that the following holds: \begin{equation*}
    M \cap \Pi = \{(s, 0, \dots, 0, U(s), 0, \dots, 0) \in \mathbb{R}^p \times \mathbb{R}^q \mid s \geqslant 0\} \simeq \{(s, U(s)) \mid s \in [0, \infty)\} \cong \operatorname{graph}(U).
\end{equation*} We call $U$ the \textit{profile function} or simply the \textit{profile} of $M$ and write $M = M(U)$ throughout the article. For brevity, we say that $M \subset \mathbb{R}^p \times \mathbb{R}^q$ is $O(p)\times O(q)$-symmetric if $M$ is invariant under the action of $O(p) \times O(q)$ and its profile curve is given by the graph of some function $U \colon [0, \infty) \rightarrow [0, \infty)$.

In particular, any quadratic cone $\mathbf{C}_{p,q} \subset \mathbb{R}^p \times \mathbb{R}^q$ as given in (\ref{eqn:QuadConeDefn}) is an $O(p) \times O(q)$-symmetric hypersurface with profile function $f_{\mathbf{C}_{p,q}}(s) = c_{p,q}s$ where $c_{p,q} := \sqrt{\frac{q-1}{p-1}} > 0$.

For the remainder of this section, we fix some $O(p) \times O(q)$-symmetric hypersurface $M = M(U)$ with a sufficiently regular profile function $U \colon [0, \infty) \rightarrow [0, \infty)$. Under the symmetry assumptions, it is convenient to work with the following parametrisation of $M$: \begin{equation}
    F_U \colon (0, \infty) \times S^{p-1} \times S^{q-1} \longrightarrow \mathbb{R}^p \times \mathbb{R}^q, \quad F_U(s, \theta, \xi) := (s\theta, U(s)\xi).
\end{equation} 
Now a routine computation analogous to \cite[Appendix A]{stolarski23} allows us to compute the relevant geometric quantities on $M$.

\begin{lemma}[Geometric quantities on $M$]\label{lemma:GeomQuant}
    Let $M = M(U) \subset \mathbb{R}^p \times \mathbb{R}^q$ be as described above. Then the induced metric $g_M = F_U^*g_{\mathbb{R}^{n+1}}$ on $M$ is given by the warped product: \begin{equation}
        g_M = (1 + (U')^2)\left(\mathrm{d}s\right)^2 \oplus s^2g_{S^{p-1}} \oplus U^2g_{S^{q-1}}.
    \end{equation} Moreover, a local choice of the unit normal to $M \subset \mathbb{R}^{n+1}$, denoted by $\nu_M$, can be given as follows: \begin{equation}
        \nu_M \colon (0, \infty) \times S^{p-1} \times S^{q-1} \longrightarrow \mathbb{R}^p \times \mathbb{R}^q, \quad \nu_M(s, \theta, \xi) := \frac{(-U'(s)\theta, \xi)}{\sqrt{1+U'(s)^2}}.
    \end{equation} In particular, under the usual choice of parametrisation using the profile function, the normal part of $M$ is given by: \begin{equation}
        \left\langle F_{M(U)}, \nu_{M(U)} \right\rangle = \left\langle (s\theta, U(s)\xi), \frac{(-U'(s)\theta, \xi)}{\sqrt{1+U'(s)^2}}\right\rangle = \frac{U-sU'}{\sqrt{1 + (U')^2}}.
    \end{equation} Furthermore, the second fundamental form and the mean curvature of $M$ are given as follows: \begin{equation}
        \begin{split}
            |A_M|^2 & = \frac{1}{1+(U')^2}\left(\frac{(U'')^2}{(1+(U')^2)^2} + \frac{p-1}{s^2}(U')^2 + \frac{q-1}{U^2}\right); \\
            H_M & = \frac{1}{\sqrt{1+(U')^2}}\left(\frac{-U''}{1+(U')^2} - \frac{p-1}{s}U' + \frac{q-1}{U}\right).
        \end{split}
    \end{equation}
\end{lemma}

Under the assumption of $O(p) \times O(q)$-symmetry, we can reduce the minimal surface equation (MSE) and the mean curvature flow (MCF) equation as follows. An $O(p) \times O(q)$-symmetric hypersurface $M = M(U) \subset \mathbb{R}^p \times \mathbb{R}^q$ is minimal if and only if: \begin{equation}\label{eqn:MinSurfpq}
    \frac{U''}{1+(U')^2} + \frac{p-1}{s}U' - \frac{q-1}{U} = 0 \quad \text{ on }\,\, (0, \infty).
\end{equation} We say $U$ is a \textit{minimal profile} if $U$ defines a solution to the above equation (\ref{eqn:MinSurfpq}).  Similarly, let $I \subseteq \mathbb{R}$ be an interval and $\mathcal{M} = (M_t \mid t \in I)$ a solution to the mean curvature flow where $M_t = M(U(\cdot, t))$ for each $t \in I$. This is equivalent to requiring $U \colon [0,\infty) \times I \rightarrow \mathbb{R}$ to satisfy the following evolution equation: \begin{equation}\label{eqn:MCFpq}
    \frac{\partial U}{\partial t} = \frac{U''}{1+(U')^2} + \frac{p-1}{s}U' - \frac{q-1}{U} \quad \text{ on }\,\, (0, \infty) \times I.
\end{equation}

We will also need to consider scalar functions defined over hypersurfaces with $O(p)\times O(q)$-symmetry. 

\begin{lemma}\label{lemma:GeomEqns}
    Let $u \colon M^n \subset \mathbb{R}^p \times \mathbb{R}^q \rightarrow \mathbb{R}$ be invariant under the action of $O(p) \times O(q)$. Then $u$ can be rewritten as a function of the radial part of the $\mathbb{R}^p$ component and we adopt the following abuse of notation to write: \begin{equation}
        u(s) = u(s, \theta, \xi) = u(F_M(s, \theta, \xi)) \quad \text{ for all }\,\, (s, \theta, \xi) \in [0, \infty) \times S^{p-1} \times S^{q-1}.
    \end{equation} The (Riemannian) tangential gradient of $u$ on $M = M(U)$ is given by: \begin{equation}
        \begin{split}
            \nabla^Mu = \frac{u'}{1 + (U')^2} \frac{\partial F_{M(U)}}{\partial s} = \frac{u'(s)}{1+U'(s)^2}(\theta, U'(s)\xi) \quad \text{ for all } \,\, (s, \theta, \xi) \in [0, \infty) \times S^{p-1} \times S^{q-1}.
        \end{split}
    \end{equation} Moreover, the rough Laplacian of $u$ on $M = M(U)$ is given as follows: \begin{equation}
        \Delta_M u = \frac{1}{1 + (U')^2} \left( u'' - \frac{U''U'}{1 + (U')^2}u' + \frac{p-1}{s}u' + \frac{(q-1)U'}{U}u' \right).
    \end{equation} In particular, if $M = M(U) \subset \mathbb{R}^p \times \mathbb{R}^q$ is minimal, we obtain the following reduction of the rough Laplacian: \begin{equation}
        \Delta_Mu = \frac{u''}{1 + (U')^2} + \frac{p-1}{s}u'.
    \end{equation}
\end{lemma}
\begin{rmk}
    Let $M = M(U)$ be an $O(p) \times O(q)$-symmetric hypersurface and $u \colon M \rightarrow \mathbb{R}$ a function invariant under the action of $O(p) \times O(q)$. Throughout the article, we will always identify $u$ with a function defined on $[0,\infty)$ (still denoted by $u$) and write $u^{(j)} = \frac{\partial^ju}{\partial s^j}$ for any $j \in \mathbb{N}_0$. This notion of derivative should not be confused with the intrinsic gradient. 
\end{rmk}
\subsection{Profile variation for the area and Gaussian area}\label{section:variation}

Under the symmetry assumption, we can reduce the area and Gaussian area functionals to only act on the associated profile functions: \begin{equation}\label{eqn:EnergyFunctionalsDefn}
    \begin{split}
        \mathcal{A} \colon U \longmapsto \mathcal{H}^n(M(U)) & = \omega_{p-1}\omega_{q-1} \int \sqrt{1+U'(s)^2}s^{p-1}U(s)^{q-1}\, d\mathcal{L}^1(s) =: \int \mathcal{V}_U(s)\, d\mathcal{L}^1(s); \\
        \mathcal{F} \colon U \longmapsto \mathcal{F}(U) & = (4\pi)^{-\frac{n}{2}}\omega_{p-1}\omega_{q-1} \int_0^{\infty} \sqrt{1 + U'(s)^2}s^{p-1} U(s)^{q-1} e^{-\frac{s^2 + U(s)^2}{4}} \, d\mathcal{L}^1(s) =: \int \rho_U(s)\,d\mathcal{L}^1(s);
    \end{split}
\end{equation} where $\omega_l = \mathcal{H}^l(S^l)$ is the (intrinsic) volume of the unit $l$-sphere. For simplicity, we denote the standard volume and Gaussian density of $M(U)$ by $\mathcal{V}_U(s) = \omega_{p-1}\omega_{q-1}\sqrt{1 + U'(s)^2}s^{p-1} U(s)^{q-1}$ and $\rho_U(s) := (4\pi)^{-\frac{n}{2}}\mathcal{V}_U(s)e^{-\frac{s^2 + U(s)^2}{4}}$ respectively. 

\vspace{.3em}
Let $\mathrm{f} \colon [0, \infty) \rightarrow [0, \infty)$ be any profile. A computation gives us the first variation of the $\mathcal{A}$- and $\mathcal{F}$-functionals at $\mathrm{f}$: \begin{equation*}
    \begin{split}
        \delta_{\mathrm{f}}\mathcal{A} \cdot \varphi & = - \int \frac{\varphi}{1+(\mathrm{f}')^2}\left( \frac{\mathrm{f}''}{1+(\mathrm{f}')^2} + \frac{p-1}{s}\mathrm{f}' - \frac{q-1}{\mathrm{f}} \right) \mathcal{V}_Ud\mathcal{L}^1 = - \left\langle \frac{\varphi}{\sqrt{1+(\mathrm{f}')^2}}, H_{M(\mathrm{f})} \right\rangle_{L^2(\mathcal{V}_U\mathcal{L}^1)}; \\
        \delta_{\mathrm{f}}\mathcal{F} \cdot \varphi & = - \int \frac{\varphi}{1+(\mathrm{f})^2}\left(\frac{\mathrm{f}''}{1+(\mathrm{f}')^2} + \frac{p-1}{s}\mathrm{f}' - \frac{q-1}{\mathrm{f}} + \frac{1}{2}(\mathrm{f} - s\mathrm{f}')\right) \rho_Ud\mathcal{L}^1 \\
        & = - \left\langle \frac{\varphi}{\sqrt{1+(\mathrm{f}')^2}}, -H_{M(\mathrm{f})}+\frac{1}{2}\langle F_{M(\mathrm{f})}, \nu_{M(\mathrm{f})}\rangle \right\rangle_{L^2(\rho_U\mathcal{L}^1)}.
    \end{split}
\end{equation*} 
\begin{rmk}
    Due to the diffeomorphism invariance of the area and Gaussian area functionals, the tangential component of a given variation does not contribute at first order. More precisely, notice a profile perturbation by $\varphi \in C^{\infty}_c((0, \infty))$ corresponds to an ambient variation with its associated variation field given as follows, for all $(x, y) \in \mathbb{R}^p \times \mathbb{R}^q$: \begin{equation}
        V_{\varphi}(x,y) := \left(0, \varphi(|x|)\frac{y}{|y|} \right) \quad \text{ with normal part }\,\, \langle V_{\varphi}, \nu_{M(\mathrm{f})} \rangle = \left\langle (0, \varphi(s)\xi), \frac{(-\mathrm{f}'(s)\theta, \xi)}{\sqrt{1+\mathrm{f}'(s)^2}} \right\rangle = \frac{\varphi}{\sqrt{1+(\mathrm{f}')^2}}.
    \end{equation} Now applying the usual first variation formula (see for instance \cite[Chapter 1]{ColdingMinicozzi2011}) for the area gives us: \begin{equation}
        \begin{split}
            \left.\frac{\partial}{\partial \epsilon}\right|_{\epsilon = 0} \mathcal{H}^n(e^{\epsilon V_{\varphi}}M(\mathrm{f})) = \int_{M(\mathrm{f})} \langle V_{\varphi}, \mathbf{H} \rangle\, d\mathcal{H}^n = \int -H_{M(\mathrm{f})} \langle V_{\varphi}, \nu_{M(\mathrm{f})} \rangle \, \mathcal{V}_Ud\mathcal{L}^1 = \delta_{\mathrm{f}}\mathcal{A} \cdot \varphi.
        \end{split}
    \end{equation} An analogous computation can be carried out for the variation of the Gaussian area. Thus critical points of $\mathcal{A}$- and $\mathcal{F}$-functionals correspond precisely to \textit{$O(p) \times O(q)$-symmetric minimal hypersurfaces and self-shrinkers} respectively.
\end{rmk}
Since we only work with profile perturbations in this article, the above computation suggests that one should work with the following choice of weighted (rescaled) mean curvatures: \begin{equation}
    \begin{split}
        \mathrm{H}(U) & := -\sqrt{1+(U')^2}H_{M(U)} = \frac{U''}{1+(U')^2} + \frac{p-1}{s}U' - \frac{q-1}{U}; \\
        \mathscr{H}(U) & := \sqrt{1+(U')^2}\left(-H_{M(U)} + \frac{1}{2}\langle F_{M(U)}, \nu_{M(U)} \rangle \right) = \mathrm{H}(U) + \frac{1}{2}(U-sU').
    \end{split}
\end{equation} Setting $\mu(\mathrm{f}) := (1+(\mathrm{f}')^2)\mathcal{V}_{\mathrm{f}}\mathcal{L}^1$ and $\mu_{\mathrm{f}} := W_f \mathcal{L}^1$ with $W_{\mathrm{f}} := (1+(\mathrm{f}')^2)\rho_{\mathrm{f}}$, multiplication by $\frac{1}{1+(\mathrm{f}')^2}$ induces the following $L^2$ isometries: \begin{equation}
    \begin{split}
        \delta_{\mathrm{f}}\mathcal{A} \cdot \varphi & = -\left\langle \frac{\varphi}{\sqrt{1+(\mathrm{f}')^2}}, H_{M(\mathrm{f})} \right\rangle_{L^2(\mathcal{V}_{\mathrm{f}}\mathcal{L}^1)} = - \langle \varphi, \mathrm{H}(\mathrm{f}) \rangle_{L^2(\mu(\mathrm{f}))}; \\
        \delta_{\mathrm{f}}\mathcal{F} \cdot \varphi & = - \left\langle \frac{\varphi}{\sqrt{1+(\mathrm{f}')^2}}, -H_{M(\mathrm{f})} + \frac{1}{2}\langle F_{M(\mathrm{f})}, \nu_{M(\mathrm{f})}\rangle \right\rangle_{L^2(\mu_{\mathrm{f}})} = - \langle \varphi, \mathscr{H}(\mathrm{f}) \rangle_{L^2(\mu_{\mathrm{f}})}. 
    \end{split}
\end{equation} A straight-forward computation now gives us the rescaled mean curvature flow (RMCF) equation under $O(p)\times O(q)$-symmetry: \begin{equation}\label{eqn:RMCFpq}
    \frac{\partial U}{\partial \tau} = \mathscr{H}(U(\cdot, \tau)) = \frac{U''}{1+(U')^2} + \frac{p-1}{s}U' - \frac{q-1}{U} + \frac{1}{2}(U - sU').
\end{equation}

\subsection{Linearisation of MCF and RMCF} 

To carry out a fine analysis of the rescaled flow equation near the minimising cones $\mathbf{C}_{p,q}$, we will need to consider linearisations of $\mathrm{H}$ and $\mathscr{H}$ at minimal profiles, more precisely at the cone and Hardt-Simon (HS) profiles. Let $\mathrm{f}$ be an arbitrary minimal, but not necessarily conical profile. A routine computation using the MSE \ref{eqn:MinSurfpq} gives us the following second variation formulas, i.e. for all $\varphi \in C^{\infty}_c((0, \infty))$: \begin{equation}
    \delta_{\mathrm{f}}^2 \mathcal{A} \cdot \varphi = \langle \varphi, -L_{\mathrm{f}}\varphi \rangle_{L^2(\mu(\mathrm{f}))}; \quad \delta_{\mathrm{f}}^2\mathcal{F} \cdot \varphi = \langle \varphi, -\widetilde{\mathscr{L}}_{\mathrm{f}}\varphi \rangle_{L^2(\mu_{\mathrm{f}})},
\end{equation} where $L_{\mathrm{f}}$ and $\mathscr{L}_{\mathrm{f}}$ are linear elliptic operators corresponding to linearisation of $\mathrm{H}$ and $\mathscr{H}$ respective at $\mathrm{f}$, given by: \begin{equation}\label{eqn:linMCFMinSurf}
    \begin{split}
        L_{\mathrm{f}} & := \frac{1}{1+(\mathrm{f}')^2}\frac{\partial^2}{\partial s^2} + \left(\frac{p-1}{s} - \frac{2\mathrm{f}''\mathrm{f}'}{(1+(\mathrm{f}')^2)^2}\right)\frac{\partial}{\partial s} + \frac{q-1}{\mathrm{f}^2}; \\
        \widetilde{\mathscr{L}}_{\mathrm{f}} & := \frac{1}{1+(\mathrm{f}')^2}\frac{\partial^2}{\partial s^2} + \left(\frac{p-1}{s} - \frac{2\mathrm{f}''\mathrm{f}'}{(1+(\mathrm{f}')^2)^2} - \frac{s+\mathrm{f}'\mathrm{f}}{2(1+(\mathrm{f}')^2)}\right)\frac{\partial}{\partial s} + \left(\frac{q-1}{\mathrm{f}^2} + \frac{1}{2} + \mathscr{H}(\mathrm{f})\left(\frac{q-1}{\mathrm{f}} - \frac{\mathrm{f}}{2}\right)\right).
    \end{split}
\end{equation} For a technical reason arising from our analysis of the equation near HS leaves, it is convenient to instead consider the following choice of linearised rescaled mean curvature, which we will subsequently refer to as the \textit{$\mathcal{F}$-stability operator at $\mathrm{f}$}: \begin{equation}\label{eqn:DriftStabilityOperators}
    \mathscr{L}_{\mathrm{f}} = L_{\mathrm{f}} + \mathscr{D}_{\mathrm{f}} := \frac{1}{1+(\mathrm{f}')^2}\frac{\partial^2}{\partial s^2} + \left(\frac{p-1}{s} - \frac{2\mathrm{f}''\mathrm{f}'}{(1+(\mathrm{f}')^2)^2} - \frac{s+\mathrm{f}'\mathrm{f}}{2(1+(\mathrm{f}')^2)}\right)\frac{\partial}{\partial s} + \left(\frac{q-1}{\mathrm{f}^2} + \frac{1}{2} \right),
\end{equation} where $\mathscr{D}_{\mathrm{f}} = \frac{-1}{2}\langle F_{M(\mathrm{f})}, \nabla^{M(\mathrm{f})} \rangle + \frac{1}{2} =  \frac{s+\mathrm{f}'\mathrm{f}}{2(1+(\mathrm{f}')^2)}\frac{\partial}{\partial s} + \frac{1}{2}$ defines a drift operator at $\mathrm{f}$. We remark that $L_{\mathrm{f}}$ and $\mathscr{L}_{\mathrm{f}}$ can be rewritten into operators of divergence form as follows: \begin{equation}\label{eqn:linMCFopDivForm}
    L_{\mathrm{f}}\varphi = \frac{1}{\mathcal{V}_{\mathrm{f}}}\frac{\partial}{\partial s}\left( \frac{\mathcal{V}_{\mathrm{f}}}{1+(\mathrm{f}')^2}\varphi' \right) + \frac{q-1}{\mathrm{f}^2}\varphi; \quad \mathscr{L}_{\mathrm{f}}\varphi = \frac{1}{W_{\mathrm{f}}}\frac{\partial}{\partial s}\left( \frac{W_{\mathrm{f}}}{1+(\mathrm{f}')^2}\varphi'\right) + \left(\frac{q-1}{\mathrm{f}^2} + \frac{1}{2}\right)\varphi,
\end{equation} which are thus symmetric on $C^{\infty}_c((0, \infty))$ with respect to the $L^2(\mu(\mathrm{f}))$ and $L^2(\mu_{\mathrm{f}})$ inner products respectively.

\begin{rmk}\label{rmk2.2}
    The operator $L_{\mathrm{f}}$, which arises from linearisation with respect to perturbation of the profile, is different from the usual Jacobi operator $L_M = \Delta_M + |A_M|^2$. Notice first the following commutator formula via a tedious computation: \begin{equation}\label{eqn:JacobiOpCommutator}
        L_{M(\mathrm{f})}\left(\frac{\varphi}{\sqrt{1+(\mathrm{f}')^2}}\right) = \frac{1}{\sqrt{1+(\mathrm{f}')^2}}L_{\mathrm{f}}\varphi \quad \text{ for all }\,\, \varphi \in C^{\infty}_c((0,\infty)),
    \end{equation} which only holds if $\mathrm{f}$ is a minimal profile. This again follows from the diffeomorphism invariance of the area functional. Indeed, for a minimal hypersurface $M = M(\mathrm{f})$, a tangential variation does not contribute a change in area (resp. Gaussian area) up to second order. In particular, using the usual second variation of area, we obtain via a straight-forward computation: \begin{equation}\label{eqn:2ndVarAreaMinSurf}
        \begin{split}
            \left.\frac{\partial^2}{\partial \epsilon^2}\right|_{\epsilon = 0} \mathcal{H}^n(e^{\epsilon V_{\varphi}}M(\mathrm{f})) & = - \int_{M(\mathrm{f})} \langle V_{\varphi}, (\Delta_{M(\mathrm{f})}^{\perp} + \widetilde{A}_{M(\mathrm{f})})V_{\varphi} \rangle\, d\mathcal{H}^n = -\int_{M(\mathrm{f})} \langle V_{\varphi}^{\perp}, \Delta_{M(\mathrm{f})}^{\perp} + \widetilde{A}_{M(\mathrm{f})})V_{\varphi}^{\perp} \rangle\, d\mathcal{H}^n \\
            & = \left\langle \frac{\varphi}{\sqrt{1+(\mathrm{f}')^2}}, -L_{M(\mathrm{f})}\left(\frac{\varphi}{\sqrt{1+(\mathrm{f}')^2}}\right) \right\rangle_{L^2(\mathcal{V}_{\mathrm{f}}\mathcal{L}^1)} = \langle \varphi, -L_{\mathrm{f}}\varphi \rangle_{L^2(\mu(\mathrm{f}))},
        \end{split}
    \end{equation} where $\widetilde{A}_{M(\mathrm{f})} = S^T_{M(\mathrm{f})} \cdot S_{M(\mathrm{f})}$ is the Simons' operator (see \cite[(2.2.5)]{simons1968minimal}), which vanishes on tangential sections. If we take the cone profile $\mathrm{f} = f = f_{\mathbf{C}_{p,q}}$, whose induced hypersurface $\mathbf{C}_{p,q} = M(f_{\mathbf{C}_{p,q}})$ is both minimal and self-shrinking, then: \begin{equation}\label{eqn:coneLinRMCFOp}
        \begin{split}
            L_f & = \frac{1}{1+(f')^2}\frac{\partial^2}{\partial s^2} + \left(\frac{p-1}{s} - \frac{2f''f'}{(1+(f')^2)^2}\right)\frac{\partial}{\partial s} + \frac{q-1}{f^2} = \frac{p-1}{n-1}\frac{\partial^2}{\partial s^2} + \frac{p-1}{s}\frac{\partial}{\partial s} + \frac{p-1}{s^2} = L_{M(f)}; \\
            \mathscr{L}_f & = \frac{p-1}{n-1}\frac{\partial^2}{\partial s^2} + \left(\frac{p-1}{s} - \frac{s}{2}\right)\frac{\partial}{\partial s} + \left(\frac{p-1}{s^2} + \frac{1}{2} \right) = \Delta_{\mathbf{C}_{p,q}} - \frac{1}{2}\left\langle F_{\mathbf{C}_{p,q}}, \nabla^{\mathbf{C}_{p,q}} \right\rangle + |A_{\mathbf{C}_{p,q}}|^2 + \frac{1}{2}  = \widetilde{\mathscr{L}}_f.
        \end{split}
    \end{equation}
\end{rmk}

\subsection{Asymptotics of smooth minimal hypersurfaces near area-minimising cones}

Let $\mathbf{C}_{p,q} \subset \mathbb{R}^{n+1}$ be a quadratic hypercone where $n \geqslant 7$ and $p,q \geqslant 2$ with $p + q = n + 1$. In what follows, we assume that the quadratic cone in question is area-minimising, i.e. $(p,q) \neq (2, 6), (6, 2)$. It is well-known that, see \cite{HS85}, \cite{BDGG69} and in particular \cite{Velzquez1994CurvatureBI}, there exists an $O(p) \times O(q)$-invariant smooth area-minimising hypersurface $S_1 \subset \mathbb{R}^{n+1}$ asymptotic to the quadratic cone, with distance $1$ from the origin. More precisely, $\mathbf{C}_{p,q}$ arises as a \textit{tangent cone (at the origin) to $S_1$ at infinity}: \begin{equation*}
    \lambda \cdot S_1 = \left(\eta_{0, \lambda} \right)_* S_1 \overset{\lambda \rightarrow \infty}{\longrightarrow} \mathbf{C}_{p,q} \quad \text{ in the }\,\, C^{\infty}_{loc}(\mathbb{R}^{n+1} \setminus \{0\}) \,\, \text{ sense}.
\end{equation*} 

The asymptotic behaviour of area-minimising hypersurfaces asymptotic to the cone, near spatial infinity, can be derived by analysing the associated phase portraits, see for instance the proof of \cite[Proposition 2.2]{Velzquez1994CurvatureBI}, \cite[Section 2]{GuoSesum18} and \cite[Section 2]{liu24compactmcf}. We briefly summarise these results in the following.

\begin{prop}[Minimising hypersurfaces asymptotic to quadratic cones]\label{prop:MinSurfAsympSummary}
   Let $\mathbf{C}_{p,q} \subset \mathbb{R}^{n+1}$ be an area-minimising quadratic hypercone as given in (\ref{eqn:QuadConeDefn}), i.e. $(p,q) \neq (2,6), (6,2)$ and $n \geqslant 7$. Then there exists an $O(p) \times O(q)$-invariant, oriented connected, embedded real-analytic area-minimising hypersurface $S_1 \subset \mathbb{R}^{n+1}$ lying on one side of the cone, whose tangent cone at infinity is given by $\mathbf{C}_{p,q}$. Moreover, $S_1$ can be fully determined by a convex profile function $h_1 \colon [0, \infty) \rightarrow (0, \infty)$, which satisfies $h_1 > f_{\mathbf{C}_{p,q}}$ everywhere and solves the following initial value problem: \begin{equation}\label{eqn5.2}
    \begin{dcases*}
        \frac{h''}{1 + (h')^2} + \frac{p-1}{s}h' - \frac{q-1}{h} = 0 \quad \text{ on }\, (0, \infty); \\
        h(0) = 1 \quad \text{ and } \quad h'(0) = 0;
    \end{dcases*} 
\end{equation} Furthermore, $h_1$ satisfies the following asymptotic expansion propagating to derivatives of all orders: \begin{equation}\label{eqn:HS1ProfileAsymp}
    h_1(s) \, = \, \begin{dcases*}
        1+\frac{q-1}{2p}s^2 + \mathcal{O}(s^4) \qquad \qquad \qquad \quad\, \text{ near }\,\, s = 0; \\
        f_{\mathbf{C}_{p,q}}(s) + C_hs^{-\gamma_-} + \mathcal{O}(s^{-(\gamma_-+1)}) \quad \text{ near }\,\, s = \infty;
    \end{dcases*} 
\end{equation} where $C_h = C_h(p,q) \in (0, \infty)$. Moreover, writing $v_1 := h_1 - f_{\mathbf{C}_{p,q}} \in C^{\infty}([0, \infty))$, we have for all $m \in \mathbb{N}$: \begin{equation}
    |v_1^{(m)}(s)| \lesssim_{p,q,m} (1+s)^{-(m+\gamma_-)} \quad \text{ for all }\,\, s \in [0, \infty). 
\end{equation}
\end{prop}

\begin{rmk}
    The existence of the minimising hypersurface $S_1$ asymptotic to $\mathbf{C}_{p,q}$ as described above follows from solving the IVP (\ref{eqn5.2}), which then has to agree with one of the Hardt-Simon leaves by the rigidity of one-sided minimising hypersurfaces in \cite[Theorem 2.1]{HS85}, which is thus necessarily embedded real-analytic. Using smoothness of the full profile near the origin and its asymptotics near infinity, the global estimates on $v_1$ follows from an interpolation argument.
\end{rmk}

If $n\geqslant 8$, the lower order terms in the expansion of $h_1$ near $s=\infty$ can be improved to have faster decay by Lemma \ref{lemma:improvedAsympHS}. More precisely, we have: \begin{equation}\label{eqn:improvedAsymp}
    h_1(s) = f_{\mathbf{C}_{p,q}}(s) + C_hs^{-\gamma_-} + \mathcal{O}(s^{-(2\gamma_-+1)}) \quad \text{ near }\,\, s =\infty.    
\end{equation}

We can homothetically rescale the profile $h_1$ corresponding to the minimising hypersurface obtained from Proposition \ref{prop:MinSurfAsympSummary}, which gives another minimising hypersurface remaining on the same side of $\mathbf{C}_{p,q}$. The resulting estimates are stated below.

\begin{cor}[Estimates for rescaled profiles]\label{cor:HSRescaledProfileEst}
    Let $\varrho \in (0, \infty)$ be arbitrary. We set $h_{\varrho}(s) := \varrho h_1(s/\varrho)$. Then for all $m \in \mathbb{N}$: \begin{equation}\label{eqn5.18}
        |h_{\varrho}^{(m)}(s) - f_{\mathbf{C}_{p,q}}^{(m)}(s)| \lesssim_{p,q,m} \varrho^{1+\gamma_-}(\varrho+s)^{-(\gamma_-+m)} \quad \text{ for all }\,\, s \in [0, \infty).
    \end{equation} Moreover, we have $h_{\varrho}(s) \geqslant \min\{\varrho, f_{\mathbf{C}_{p,q}}(s)\}$ and $h_{\varrho}'(s) \geqslant 0$ for all $s \in [0, \infty)$, and the following global comparability estimate, i.e. there exists some $0<\widetilde{c}(p,q)<\widetilde{C}(p,q)< \infty$ such that: \begin{equation}\label{eqn:5.23}
        \widetilde{c}(\varrho+s) \leqslant h_{\varrho}(s) \leqslant \widetilde{C}(\varrho+s) \quad \text{ for all }\,\, s \in [0, \infty).
    \end{equation}
\end{cor}

\begin{cor}\label{cor:HSScalingLipEst}
    Let $\varrho \in (0,\infty)$ be arbitrary. Then writing $v_{\varrho}(s) = \varrho v_1(s/\varrho)$, we have $h_{\varrho}(s) - sh_{\varrho}'(s) = v_{\varrho}(s) - sv_{\varrho}'(s) > 0$ for all $s > 0$. Moreover, we have for all fixed $s \in [0, \infty)$: \begin{equation}\label{eqn5.20}
        \frac{\partial}{\partial \varrho}(h_{\varrho}(s)) = \frac{\partial}{\partial \varrho}\left(\varrho h_1(s/\varrho)\right) = \frac{1}{\varrho}(h_{\varrho}-sh_{\varrho}') > 0.
    \end{equation} In particular, the family $(h_{\varrho} \mid \varrho \in (0, \infty))$ is monotone-increasing with respect to the scaling parameter and $h_{\varrho}'' > 0$ everywhere on $[0, \infty)$.
\end{cor}

\begin{cor}[Gradient bound on HS profiles]\label{cor:HSProfileGradientBound}
    Let $\varrho \in (0, \infty)$. Then $0 \leqslant h_{\varrho}'(s) = h_1'(s/\varrho) < c_{p,q} = \sqrt{\frac{q-1}{p-1}}$.
\end{cor}
\begin{proof}
    The non-negativity of $h_{\varrho}'$ follows from the convexity of $h_{\varrho}$ and the initial data $h_{\varrho}'(0) = 0$. Now if the upper bound by $c_{p,q}$ were not true, then by smoothness, we can find some $s_* > 0$ where $h_{\varrho}'(s_*) = c_{p,q}$. Evaluating (\ref{eqn:MinSurfpq}) at $s=s_*$ gives us: \begin{equation*}
        0 < \frac{h_{\varrho}''(s_*)}{1+h_{\varrho}'(s_*)^2} = \frac{q-1}{h_{\varrho}(s_*)} - \frac{p-1}{s_*}h_{\varrho}'(s_*) \leqslant s_*^{-1}\left(\frac{q-1}{c_{p,q}} - (p-1)c_{p,q}\right) = 0,
    \end{equation*} where we have used $h_{\varrho}(s) > f_{\mathbf{C}_{p,q}}(s) = c_{p,q}s$ for all $s \in [0, \infty)$ by one-sidedness. This gives us a contradiction.
\end{proof}

\begin{rmk}[Hardt-Simon leaves and uniqueness on one side of quadratic cones]
    Let $S_1$ be the minimising hypersurface obtained in Proposition \ref{prop:MinSurfAsympSummary} with profile $h_1$, i.e. $S_1 = M(h_1)$. A homothetic rescaling $\varrho \in (0, \infty)$ gives us the full Hardt-Simon (HS) foliation $(S_{\varrho} \mid \varrho \in (0. \infty))$ on one side of the cone $\mathbf{C}_{p,q}$. Given any $\varrho \in (0, \infty)$, we refer to $S_{\varrho} = M(h_{\varrho})$ (resp. the associated profile $h_{\varrho}$) as the \textit{scale-$\varrho$ Hardt-Simon (HS) leaf (resp. profile)}.
\end{rmk}
\section{Linear $L^2$ theory over the asymptotic cone and scale-$1$ HS desingularisation}\label{section:spectral}

Throughout this section, we fix some arbitrary $p,q \geqslant 2$ and $n\geqslant 7$ such that $p+q = n+1$ and $(p,q) \neq (2,6), (6,2)$, whence $\mathbf{C}_{p,q}$ is an area-minimising quadratic hypercone.

\subsection{Spectral properties of Gaussian stability operator on $\mathbf{C}_{p,q}$}\label{section3.1}

\begin{defn}[Gaussian-Sobolev spaces over the cone]
    Let $f = f_{\mathbf{C}_{p,q}} \colon [0,\infty) \rightarrow [0, \infty)$ be the profile of the cone $\mathbf{C}_{p,q}$. Let $u \in C^{\infty}_c([0, \infty))$ be arbitrary. We define, for each $k \in \mathbb{N}$, the Gaussian $L^2$ and Sobolev norms of $u$ over the cone as follows: \begin{equation}
        \|u\|_{L^2(\mu_f)}^2 := \int u^2\, d\mu_f; \quad \|u\|_{H^k(\mu_f)}^2 := \sum_{j=0}^k \|u^{(j)}\|_{L^2(\mu_f)}^2 = \sum_{j=0}^k \int (u^{(j)})^2\, d\mu_f.
    \end{equation} We define for each $k \in \mathbb{N}_0$ the Gaussian Sobolev spaces $H^k(\mu_f)$ as the closure of $C^{\infty}_c([0, \infty))$ under the topology induced by the norm $\|\cdot\|_{H^k(\mu_f)}$, where we adopt the abuse of notation $H^0(\mu_f) = L^2(\mu_f)$ and $\|\cdot\|_{H^0(\mu_f)} = \|\cdot\|_{L^2(\mu_f)}$. 
\end{defn}
\begin{rmk}
    The above weighted spaces are Hilbert spaces equipped with the natural $H^k$ inner product with respect to the weighted Gaussian measure. Furthermore, the usual embedding and compactness theorems carry over to the weighted setting.
\end{rmk}

\begin{lemma}[Hardy-type inequality I]\label{lemma3.1}
    Let $n \geqslant 3$ and $u \in H^1(\mu_f)$. Then $\|u/s\|_{L^2(\mu_f)} \lesssim_{p,q} \|u\|_{H^1(\mu_f)}$. More precisely, we have: \begin{equation}\label{eqn3.1}
        \int_0^{\infty} (u')^2\, W_f d\mathcal{L}^1 \geqslant \frac{(n-2)^2}{4} \int_0^{\infty} \frac{u^2}{s^2} \, W_fd\mathcal{L}^1 - \frac{(n-2)(n-1)}{4(p-1)} \int_0^{\infty} u^2 \,W_fd\mathcal{L}^1.
    \end{equation}
\end{lemma}

\begin{proof}
    The proof is a modification of the uncertainty principle lemma in \cite[Page 169]{reed1975ii}, which derives a similar inequality in $\mathbb{R}^3$. By density, it suffices to work with $u \in C^{\infty}_c([0, \infty))$. Using the Leibniz rule and chain rule, we get: \begin{equation*}
        \frac{\partial}{\partial s} \left( s^{\frac{n}{2} - 1} u(s) \right) = \frac{n-2}{2} s^{\frac{n}{2} - 1} \frac{u(s)}{s} + s^{\frac{n}{2} - 1} u'(s),
    \end{equation*} which can be rearranged to give a pointwise inequality for all $s > 0$: \begin{equation*}
        \begin{split}
            u'(s)^2 & = \left( s^{1-\frac{n}{2}}\frac{\partial}{\partial s} \left( s^{\frac{n}{2} - 1} u(s) \right) - \frac{n-2}{2}\frac{u(s)}{s} \right)^2 \\
            & = \frac{1}{s^{n-2}} \left( \frac{\partial}{\partial s} \left( s^{\frac{n}{2}-1} u(s) \right) \right)^2 + \frac{(n-2)^2}{4}\frac{u^2(s)}{s^2} - (n-2)s^{-\frac{n}{2}} u(s) \frac{\partial}{\partial s} \left( s^{\frac{n}{2}-1} u(s) \right) \\
            & \geqslant \frac{(n-2)^2}{4}\frac{u^2(s)}{s^2} - (n-2)s^{-\frac{n}{2}} u(s) \frac{\partial}{\partial s} \left( s^{\frac{n}{2} - 1} u(s) \right).
        \end{split}
    \end{equation*} Notice $W_f(s) = C(p,q)s^{n-1}e^{-\frac{n-1}{p-1}\frac{s^2}{4}}$ with $C(p,q) = \frac{c_{p,q}^{q-1}}{\sqrt{1+c_{p,q}^2}}$. Thus integrating the above inequality with respect to $\mu_f = W_f\mathcal{L}^1$ gives us: \begin{equation*}
        \begin{split}
            \int (u')^2 W_fd\mathcal{L}^1 & \geqslant \frac{(n-2)^2}{4} \int \frac{u^2}{s^2} W_fd\mathcal{L}^1 - (n-2) \int s^{-\frac{n}{2}} u \frac{\partial}{\partial s}\left( s^{\frac{n}{2}-1}u\right)W_fd\mathcal{L}^1 \\
            & \geqslant \frac{(n-2)^2}{4} \int \frac{u^2}{s^2} W_fd\mathcal{L}^1 - (n-2) C(p,q)\int s^{\frac{n}{2} - 1} u \frac{\partial}{\partial s} \left( s^{\frac{n}{2}-1} u \right) e^{-\frac{n-1}{p-1}\frac{s^2}{4}}d\mathcal{L}^1,
        \end{split}
    \end{equation*} where we have left out some constant depending on $n,p$ in the second integral. Now notice: \begin{equation*}
        \begin{split}
            \int s^{\frac{n}{2} - 1} u \frac{\partial}{\partial s} \left( s^{\frac{n}{2}-1} u\right) e^{-\frac{n-1}{p-1}\frac{s^2}{4}}d\mathcal{L}^1 & = \frac{1}{2}\int\frac{\partial}{\partial s} \left( s^{n - 2} u^2 \right)e^{-\frac{n-1}{p-1}\frac{s^2}{4}} d\mathcal{L}^1 = \frac{-1}{2}\int -\frac{n-1}{p-1}\frac{s}{2}e^{-\frac{n-1}{p-1}\frac{s^2}{4}} s^{n-2}u^2 d\mathcal{L}^1 \\
            & = \frac{1}{4}\frac{n-1}{p-1} \int u^2 s^{n-1}e^{-\frac{n-1}{p-1}}d\mathcal{L}^1 = \frac{1}{4C(p,q)}\frac{n-1}{p-1} \int u^2 W_f\mathcal{L}^1,
        \end{split}
    \end{equation*} which gives us the required inequality.
\end{proof}

\noindent Now applying inequality (\ref{eqn3.1}) the quadratic form induced by $-\mathscr{L}_f$ gives us: \begin{equation}
    \begin{split}
        \left\langle u, -\mathscr{L}_fu \right\rangle_{L^2(\mu_f)} & = \frac{p-1}{n-1}\int (u')^2 W_fd\mathcal{L}^1 - \int \left(\frac{p-1}{s^2} + \frac{1}{2} \right) u^2 W_fd\mathcal{L}^1 \\
        & \geqslant \frac{p-1}{n-1}\left( \frac{(n-2)^2}{4} - (n-1) \right) \int \frac{u^2}{s^2}\, W_fd\mathcal{L}^1 - \left( \frac{n-2}{4} + \frac{1}{2} \right) \int u^2\, W_fd\mathcal{L}^1,
    \end{split}
\end{equation} where $\frac{(n-2)^2}{4} - (n-1) = \frac{1}{4}(n^2-8n+8) \geqslant 0$ for all $n \geqslant 7$.

\begin{cor}[Semi-boundedness of $\mathscr{L}_f$]\label{cor:semiBoundedCone}
    Let $\mathscr{L}_f$ be the $\mathcal{F}$-stability operator for the cone $\mathbf{C}_{p,q}$ as given in (\ref{eqn:coneLinRMCFOp}) Then: \begin{equation}
        \langle u, -\mathscr{L}_fu \rangle_{L^2(\mu_f)} \geqslant - \left( \frac{n-2}{4} + \frac{1}{2} \right) \|u\|_{L^2(\mu_f)}^2 \quad \text{ for all } \,\, u \in C^{\infty}_c((0, \infty)).
    \end{equation}
\end{cor}

\begin{rmk}
    It is quite surprising that the semi-boundedness of $\mathscr{L}_f$ only depends on the dimension of the hypercone, which would, as we will show soon, lead directly to a self-adjoint extension preserving the spectral bounds. We would have expected this to depend more on the specific choice of $(p,q)$. More precisely, we thought it would only yields self-adjointness for area-minimising hypercones. An example is $\mathbf{C}_{2,6}$ and symmetrically $\mathbf{C}_{6,2}$, which is linearisation stable but not area-minimising. 
\end{rmk}

\begin{rmk}[Extension of Hardy-type inequality]\label{rmk:HardyExtension}
    For any $u \in H^2(\mu_f)$, we obtain by bootstrapping the above Hardy-type inequality with Young's inequality: \begin{equation*}
        \begin{split}
            \left\|\frac{u}{s^2}\right\|_{L^2(\mu_f)} & \lesssim_{p,q} \left\|\frac{u}{s}\right\|_{H^1(\mu_f)} \lesssim \left\|\frac{u}{s}\right\|_{L^2(\mu_f)} + \left\| \frac{u'}{s} - \frac{u}{s^2} \right\|_{L^2(\mu_f)} \\
            & \lesssim \left\|\frac{u}{s}\right\|_{L^2(\mu_f)} + \frac{1}{\varepsilon}\left\|\frac{u'}{s} \right\|_{L^2(\mu_f)} + \varepsilon\left\|\frac{u}{s^2} \right\|_{L^2(\mu_f)} \lesssim_{p,q} (1+\varepsilon^{-1})\|u\|_{H^2(\mu_f)} + \varepsilon\left\|\frac{u}{s^2}\right\|_{L^2(\mu_f)},
        \end{split}
    \end{equation*} where it remains to pick $\varepsilon(p,q) \ll 1$ to absorb the last term above into LHS.
\end{rmk}

We will need the following result to later control the linearisation errors.

\begin{lemma}[Ecker-Sobolev inequality on quadratic cone]
    Let $n \geqslant 7$ and $p,q \geqslant 2$ with $p+q = n+1$. Then: \begin{equation}\label{eqn:ESineqCone}
        \int s^2u^2\, d\mu_f \leqslant C(p,q)\left(\int (u')^2 + \int u^2\, d\mu_f\right) = C(p,q)\|u\|_{H^1(\mu_f)}^2 \quad \text{ for all }\,\, u \in H^1(\mu_f).
    \end{equation}
\end{lemma}
\begin{proof}
    Let $\varepsilon > 0$ to be determined later. Notice we clearly have: \begin{equation*}
        0 \leqslant \int (u' - \varepsilon su)^2 \, d\mu_f \leqslant \int (u')^2\, d\mu_f + \varepsilon^2\int s^2u^2\, d\mu_f - \varepsilon \int s(u^2)'\, d\mu_f.
    \end{equation*} Now recall $\mu_f = C_{p,q}s^{n-1}e^{-\frac{n-1}{p-1}\frac{s^2}{4}}\mathcal{L}^1$ where $C_{p,q} = \frac{c^{q-1}}{\sqrt{1 + c^2}} > 0$ and $c = \sqrt{\frac{q-1}{p-1}}$. Integration by parts thus gives us: \begin{equation*}
        -\int s(u^2)'\, s^{n-1}e^{-\frac{n-1}{p-1}\frac{s^2}{4}} d\mathcal{L}^1(s) = \int \left(n - \frac{1}{2}\frac{n-1}{p-1}s^2 \right)u^2\, s^{n-1}e^{-\frac{n-1}{p-1}\frac{s^2}{4}} d\mathcal{L}^1(s).
    \end{equation*} Combining the above estimates and rearranging, we can deduce: \begin{equation*}
        \varepsilon\left( \frac{1}{2}\frac{n-1}{p-1} - \varepsilon \right) \int s^2u^2\, d\mu_f \leqslant \int (u')^2\, d\mu_f + n\varepsilon \int u^2\, d\mu_f,
    \end{equation*} whence choosing $\varepsilon = \varepsilon(p,q) \in (0, \frac{1}{2}\frac{n-1}{p-1})$ gives us the required estimate.
\end{proof}

It is well-known that a symmetric, semi-bounded operator admits a self-adjoint extension. Therefore, Corollary \ref{cor:semiBoundedCone} allows us to extend the formally $L^2(\mu_f)$ self-adjoint operator to the whole space $H^1(\mu_f)$, whence we can refine our understanding of the spectrum of $\mathscr{L}_f$. The spectral properties of the linearised rescaled mean curvature of $\mathbf{C}_{p,q}$ is the starting point of our construction. This result is mentioned in \cite[Proposition 3.1]{liu24compactmcf} and \cite[Proposition 2.1]{Velzquez1994CurvatureBI} (see also \cite{Park26Unique1Sided}). Alternatively, the proof follows verbatim the same strategy as in \cite[Lemma 2.3]{HV} or \cite[Section 5.2]{kowalski2009spectral}.

\begin{prop}[Extension and spectral theorems for $\mathscr{L}_f$]\label{prop:spectral}
    Let $n \geqslant 7$ and $C_n = \frac{n-2}{4} + \frac{1}{2}$. Let $\mathscr{L}_f$ denote the stability operator for the $\mathcal{F}$-functional on profile functions over the cone as given in (\ref{eqn:coneLinRMCFOp}), initially defined on: \begin{equation*}
        -\mathscr{L}_f \colon C^{\infty}_c((0, \infty)) \longrightarrow L^2(\mu_f).
    \end{equation*} Then $-\mathscr{L}_f$ is formally $L^2(\mu_f)$ self-adjoint and bounded from below on $C^{\infty}_c((0, \infty))$, i.e. we have: \begin{equation}
        \langle \varphi, -\mathscr{L}_f\varphi \rangle_{L^2(\mu_f)} \geqslant -C_n\|\varphi\|_{L^2(\mu_f)}^2 \quad \text{ for all }\,\, \varphi \in C^{\infty}_c((0, \infty)).
    \end{equation} In particular, $-\mathscr{L}_f$ admits a $L^2(\mu_f)$ self-adjoint extension, still denoted by $(D(-\mathscr{L}_f), -\mathscr{L}_f)$ where: \begin{equation}
        D(-\mathscr{L}_f) = H^1(\mu_f) \quad \text{ and } \quad \langle u, -\mathscr{L}_fu \rangle_{L^2(\mu_f)} \geqslant -C_n\|u\|_{L^2(\mu_f)^2} \,\, \text{ for all }\,\, u \in H^1(\mu_f). 
    \end{equation} Moreover, the spectrum of $-\mathscr{L}_f$ is discrete and consists of a sequence of eigenvalues $(\lambda_j) \in \mathbb{R}$ with $\lambda_j \rightarrow \infty$. In particular, by normalising the eigenfunctions, there exists an $L^2(\mu_f)$-orthonormal eigenbasis $(\varphi_j)$ for $-\mathscr{L}_f$, i.e. for all $j \in \mathbb{N}$: \begin{equation*}
        \mathscr{L}_f\varphi_j = -\lambda_j \varphi_j \quad \text{ in the }\, L^2(\mu_f)\, \text{sense}.
    \end{equation*} The eigenvalues $(\lambda_i \mid i \in \mathbb{N})$ and eigenfunction $(\varphi_i \mid i \in \mathbb{N})$ of $\mathscr{L}_f$ are given as follows: \begin{equation}
        \lambda_i = \frac{-1}{2}(1+\gamma_-) + i-1 \quad \text{and} \quad \varphi_i(s) = C_is^{-\gamma_-} - C_{2,i}s^{2-\gamma_-} + \cdots + (-1)^{i-1}C_{i,i}s^{2(i-1)-\gamma_-},
    \end{equation} where $C_j,C_{j,i} > 0$ with $j\geqslant i$ are normalisation constants (depending on $p,q,n$) such that $\|\varphi_i\|_{L^2(\mu_f)} = 1$, and $\gamma_- = \gamma_-(n) = \frac{n-2}{2} - \sqrt{(\frac{n-2}{2})^2 - (n-1)} \in (1,2]$. Furthermore, the asymptotic behaviours of the eigenfunctions are: \begin{equation}
        \varphi_i(s) \sim_{p,q,i} \, s^{-\gamma_-} \, \text{ near } \,\, s = 0 \quad \text{ and } \quad |\varphi_i(s)| \sim_{p,q,i} s^{2(i-1) - \gamma_-} \, \text{ near } \,\, s = \infty. 
    \end{equation}
\end{prop}

\begin{rmk}[Unstable eigenmodes]
    Notice for $n \geqslant 7$, we always have exactly two unstable eigenmodes. In general (see \cite[(47), Section 2.2]{Park26Unique1Sided}), $\mathbf{C}_{p,q}$ admits more unstable and neutral modes, which are induced from ambient isometries.
\end{rmk}

\subsection{Linear blow-up model I: Parabolic Jacobi equation of scale-$1$ HS leaf}\label{section:blowupHS1}


We study the linearised MCF equation over the scale-$1$ HS leaf $h_1$ for the minimising cone $\mathbf{C}_{p,q} \subset \mathbb{R}^{n+1}$ given as follows:  \begin{equation}\label{eqn:linMCFHS1}
    \frac{\partial u}{\partial t} = L_{h_1}u + g \quad \text{ on }\,\, (0, \infty) \times I,
\end{equation} where we have either $I = (-\infty, 0)$ or $I = [0, T]$ for some $T \in (0, \infty)$. The above equation arises as one of the two blow-up models for the linearised rescaled flow equation near $\mathbf{C}_{p,q}$. The rescaling limit is either an ancient solution to (\ref{eqn:linMCFHS1}) or a solution to the IVP for homogeneous equation with zero initial data.

We first derive a weighted Schauder estimate for solutions to the linearised MCF equation over the scale-$1$ HS leaf. To this end, given $k \in \mathbb{N}_0$, $\alpha \in (0, 1)$ and $\beta > 0$, we define for each $u \in C^{k, \alpha}_{loc}([0, \infty))$ the following weighted H\"{o}lder norm:
\begin{equation}
    \|u\|_{C^{k,\alpha}_{\beta,1}([0, \infty))} := \sum_{j = 0}^k \sup_{s \geqslant 0} (1+s)^{\beta + j}|u^{(j)}(s)| + \sup_{s_1 \neq s_2 \in [0, \infty)} \min_{i = 1,2} (1+s_i)^{k+\beta+\alpha} \frac{|u^{(k)}(s_1) - u^{(k)}(s_2)|}{|s_1 - s_2|^{\alpha}},
\end{equation} where we say $u \in C^{k, \alpha}_{\beta, 1}([0, \infty))$ if $u \in C^{k, \alpha}_{loc}([0, \infty))$ and $\|u\|_{C^{k, \alpha}_{\beta, 1}([0, \infty))} < \infty$. In this case, we have $|u^{(j)}(s)| \lesssim (1+s)^{-(\beta+j)}$ for all $j = 0,1, \dots, k$. Following similar arguments as in \cite[Section 4,5]{stolarski23}, the weighted Schauder estimate below will allow us to derive a Liouville-type vanishing theorem for ancient solutions and a uniqueness theorem.

\begin{lemma}[Weighted Schauder estimates for scale-$1$ HS]\label{lemma:ParabolicSchauderHS1}
  Let $u,g \colon [0, \infty) \rightarrow \mathbb{R}$ are classical solutions to the equation: \begin{equation}
      \left(\frac{\partial}{\partial t} - L_{h_1} \right)u = g \quad \text{ on }\,\, (0, \infty) \times (-\infty, 0).
\end{equation} Then we have for any fixed $\beta > 0$: \begin{equation}\label{eqn:scale1HSParEst}
    \sup_{t \leqslant 0} \|u(\cdot, t)\|_{C^{2, \alpha}_{\beta}([0, \infty))} \lesssim_{p,q, \alpha} \sup_{t \leqslant 0} \|u(\cdot, t)\|_{C^0_{\beta}([0,\infty))} + \sup_{t \leqslant 0} \|g(\cdot, t)\|_{C^{0, \alpha}_{\beta + 2}([0, \infty))}.
\end{equation} Moreover, if $u,g \colon [0, \infty) \times [T, 0] \rightarrow \mathbb{R}$ define a solution to the following IVP: \begin{equation}
    \begin{dcases*}
        \quad \,\, \frac{\partial u}{\partial t} = L_{h_1}u \quad\,\, \text{ on }\,\, (0, \infty) \times (T, 0); \\
        u(\cdot, T) = u_T \qquad \text{ on }\,\, (0, \infty);
    \end{dcases*}
\end{equation} then we have for any fixed $\beta > 0$: \begin{equation}\label{eqn:scale1HSParEstIVPFiniteTime}
    \sup_{t \in [T, 0]} \|u(\cdot, t)\|_{C^{2, \alpha}_{\beta}([0, \infty))} \lesssim_{p,q,\alpha} \|u_T\|_{C^{2, \alpha}_{\beta}([0, \infty))} + \sup_{t \in [T, 0]} \|u(\cdot, t)\|_{C^0_{\beta}([0, \infty))} + \sup_{t \in [T, 0]} \|g(\cdot, t)\|_{C^{0, \alpha}_{\beta+2}([0,\infty))}.
\end{equation}
\end{lemma}

\begin{proof}[Proof Sketch]
    We only present the main argument here and leave the details to Appendix \ref{appendix:ParabolicEsts}. Near the origin the weight is of order $\mathcal{O}(1)$, thus the weighted estimate follows from applying a non-standard interior Schauder estimate for radially symmetric solutions on $\mathbb{R}^p$. Working away from the origin, we consider a dyadic blow-down sequence. The rescaled functions would then solve equations converging to the parabolic Jacobi equation over $\mathbf{C}_{p,q}$. Away from the origin, this gives us uniform boundedness of all involved coefficients, thus the same interior estimate applies. Now patching together the estimates over each dyadic piece gives us a global estimate.
\end{proof}

\begin{cor}\label{cor:ImprovedDecayHSScale1}
    Let $u \colon [0, \infty) \times (-\infty, 0] \rightarrow \mathbb{R}$ be a solution to the equation: \begin{equation}\label{eqn:parHom}
        \left(\frac{\partial}{\partial t} - L_{h_1}\right)u = 0 \quad \text{ on }\,\, (0, \infty) \times (-\infty, 0).
    \end{equation} Suppose for some $\beta > 0$, $u(\cdot, t) \in C^0_{\beta}([0, \infty))$ for all $t \leqslant 0$ with $\sup_{t \leqslant 0} \|u(\cdot, t)\|_{C^0_{\beta}([0, \infty))} =: C < \infty$. Then: \begin{equation}
        \sup_{t \leqslant 0} \|(L_{h_1}^ku)(\cdot, t)\|_{C^0_{\beta + 2k}([0, \infty))} < \infty \quad \text{ for all }\,\, k \in \mathbb{N}_0.
    \end{equation} In particular, we can deduce that for any fixed $k \in \mathbb{N}_0$, $|(L_{h_1}^ku)(s, t)| \lesssim (1+s)^{-(\beta+2k)}$ for all $(s, t) \in [0, \infty) \times (-\infty, 0]$. \\
    Similarly, if $u \colon [0, \infty) \rightarrow [T, 0] \rightarrow \mathbb{R}$ for some $T \in (-\infty,0)$ solves the same equation with $\sup_{t \in [T, 0]} \|u(\cdot, t)\|_{C^0_{\beta}([0, \infty))} < \infty$ and zero initial data, i.e. $u(\cdot, T) \equiv 0$ on $[0, \infty)$, then we can deduce: \begin{equation}
        \sup_{t \in [T, 0]} \|(L_{h_1}^ku)(\cdot, t)\|_{C^0_{\beta+2k}([0, \infty))} < \infty \quad \text{ for all }\,\, k \in \mathbb{N}.
    \end{equation}
\end{cor}
\begin{proof}
    Notice $u$ is smooth by bootstrapping standard parabolic regularity. Thus, $(\frac{\partial}{\partial t} - L_{h_1})$ and $L_{h_1}$ commute and we have: \begin{equation*}
        \left(\frac{\partial}{\partial t} - L_{h_1}\right)\cdot(L_1^ku) = L_1^k \cdot \left(\left(\frac{\partial}{\partial t} - L_1 \right)u\right) = 0 \quad \text{ for all } \,\, k \in \mathbb{N}.
    \end{equation*} The above implies that $L_{h_1}^ku$ solves the homogeneous parabolic equation (\ref{eqn:parHom}) for any fixed $k \in \mathbb{N}_0$ whenever $u$ defines a solution. We now proceed by induction, where the base case $k = 0$ is trivial. The weighted Schauder estimate (\ref{eqn:scale1HSParEst}) and the inductive hypothesis give us: \begin{equation*}
        \sup_{t \leqslant 0} \|(L_{h_1}^ku)(\cdot, t)\|_{C^2_{\beta + 2k}([0, \infty))} \lesssim \sup_{t \leqslant 0} \|(L_{h_1}^ku)(\cdot, t)\|_{C^0_{\beta+2k}([0, \infty))} < \infty.
    \end{equation*} Now using the asymptotics of the scale-$1$ Hardt-Simon profile $h_1$, we can deduce that working away from spatial origin: \begin{equation*}
        \begin{split}
            |(L_{h_1}^{k+1}u)| & \leqslant \frac{|(L_{h_1}^ku)''|}{1+(h_1')^2} + \left|\frac{p-1}{s} - \frac{2h_1''h_1'}{(1+(h_1')^2)^2}\right||(L_{h_1}^ku)'| + \frac{q-1}{h_1^2}|L_{h_1}^ku| \\ 
            \lesssim |(L_{h_1}^k&u)''| + \left( s^{-1} + (1+s)^{-(2+\gamma_-)}\right)|(L_{h_1}^ku)'| + s^{-2}|L_{h_1}^ku| \lesssim (1+s)^{-(\beta + 2k+2)}\sup_{t \leqslant 0} \|(L_{h_1}^ku)(\cdot, t)\|_{C^{2, \alpha}_{\beta+2k}([0, \infty))}.
        \end{split}
    \end{equation*} On the other hand, we have $L_{h_1}^ku \in \ker (\frac{\partial}{\partial t} - L_{h_1})$ as remarked at the beginning of the proof. Now lifting everything to $\mathbb{R}^p$ via radial extension, $L_{h_1}^ku$ must admit an even radial expansion near the origin by symmetry. In particular, we have $|(L_{h_1}^ku)'(s,t)| = \mathcal{O}(s)$ for fixed $t \leqslant 0$ and thus near the origin: \begin{equation*}
        |L_{h_1}^{k+1}u| \leqslant \frac{|(L_{h_1}^ku)''|}{1+(h_1')^2} + \left|\frac{p-1}{s} - \frac{2h_1''h_1'}{(1+(h_1')^2)^2}\right||(L_{h_1}^ku)'| + \frac{q-1}{h_1^2}|L_{h_1}^ku| \leqslant M < \infty,
    \end{equation*} which follows from standard parabolic estimates after radial extension to $\mathbb{R}^p$. The above unweighted estimate implies the required weighted estimate since $1+s \sim 1$ for $s \in [0, 2s_0]$. Again, an entirely analogous proof, replacing the use of (\ref{eqn:scale1HSParEst}) with (\ref{eqn:scale1HSParEstIVPFiniteTime}) everywhere, gives us the required spatial asymptotics for solutions to the initial value problem. 
\end{proof}

\begin{prop}\label{prop:basis}
    There exist smooth $u_0, v_0 \colon [0, \infty) \rightarrow \mathbb{R}$ which forms a basis of $\ker L_{h_1}$ and satisfy: \begin{equation}\label{eqn:JacobiFieldsAsymp}
       \begin{split}
            u_0(s) \sim 1 \qquad \, &\text{ and } \quad v_0(s) \sim s^{-(p-2)} \quad \text{ near }\,\, s = 0 \\
            u_0(s) \sim s^{-\gamma_-} \,\,\,&\text{ and } \quad v_0(s) \sim s^{-\gamma_+} \qquad \text{ near }\,\, s = \infty.
       \end{split}
    \end{equation}
\end{prop}

\begin{proof}[Proof Sketch]
    The proof is entirely analogous to \cite[Appendix B]{stolarski23}. Thus we leave the full proof to Appendix \ref{appendix:JacobiBasisAsympProof} and only briefly describe why one should expect the asymptotic behaviours of $L_{h_1}$-Jacobi fields as in (\ref{eqn:JacobiFieldsAsymp}). Using the asymptotics (\ref{eqn:HS1ProfileAsymp}) of $h_1$ near $s = 0$ and $s = \infty$, we can approximate the equation $L_{h_1}u = 0$ by the Euler-type equations: \begin{equation*}
        \begin{split}
            L_{h_1}u(s) & \,\approx\, u''(s) + \frac{p-1}{s}u'(s) + (q-1)u(s) = 0 \qquad \quad \text{ near }\,\, s = 0; \\
            L_{h_1}u(s) & \,\approx\, \frac{p-1}{n-1}u''(s) + \frac{p-1}{s}u'(s) + \frac{p-1}{s^2}u(s) = 0 \quad \text{ near }\,\, s = \infty.
        \end{split}
    \end{equation*} Now imposing a power law ansatz $u(s) = s^{-\gamma}$, the above equations can be reduced to quadratic equations for $\gamma > 0$: \begin{equation}
       \begin{split}
            s^{-\gamma-2}(\gamma(\gamma + 1) - (p-1)\gamma + (q-1)s^2) & \approx s^{-\gamma-2}(\gamma^2 - (p-2)\gamma) = 0 \qquad \qquad \qquad \qquad  \text{ near } \,\, s = 0; \\
            \frac{p-1}{n-1}s^{-\gamma-2}(\gamma(\gamma+1) - (n-1)\gamma + (n-1)) & =  \frac{p-1}{n-1}s^{-\gamma-2}(\gamma^2 - (n-2)\gamma + (n-1)) = 0 \quad \text{ near } \,\, s = \infty;
       \end{split}
    \end{equation} which thus yields the indicial roots $\gamma = 0, p-2$ near $s = 0$ and $\gamma_{\pm} = \frac{n-2}{2} \pm \frac{1}{2}\sqrt{n^2 - 8n + 8}$. 
\end{proof}

We first derive the existence and uniqueness theorem to IVPs associated to (\ref{eqn:linMCFHS1}). For brevity, given any $\varrho \in (0, \infty)$ and the profile $h_{\varrho}$ of the scale-$\varrho$ HS leaf, we will write $\mu_{\varrho} := \mu(h_{\varrho})$ for simplicity. 

\begin{thm}[Existence and uniqueness of weak solution to IVP]\label{thm:existenceParJacobiL2HS1}
    Let $T \in (0, \infty)$ be arbitrary. Then given any $g \in H^1(\mu_1)$ and $f \in L^2([0, T]; L^2(\mu_1))$, there exists a unique weak solution $u \in H^1([0, T]; L^2(\mu_1)) \cap L^2([0, T]; H^1(\mu_1))$ to the IVP below: \begin{equation}\label{eqn3.25}
        \begin{dcases*}
            \quad\, \frac{\partial u}{\partial t} = L_{h_1}u + f \quad \,\,\, \text{ on }\,\, (0, \infty) \times (0, T); \\
            u(\cdot, 0) = g \qquad \qquad\quad \text{ on }\,\, (0, \infty).
        \end{dcases*}
    \end{equation} Moreover, the following a priori energy estimate holds for the solution to the above IVP: \begin{equation}\label{eqn:energyBoundHS1L2}
       \sup_{t \in [0, T]} \|u(\cdot, t)\|_{L^2(\mu_1)} + \|u\|_{L^2([0, T]; H^1(\mu_1))} + \left\|\frac{\partial u}{\partial t}\right\|_{L^2([0, T]; L^2(\mu_1))} \lesssim_{p,q,T} \|g\|_{H^1(\mu_1)} + \|f\|_{L^2([0, T]; L^2(\mu_1))}.
    \end{equation}
\end{thm}
\begin{proof}
    The proof follows from standard energy methods, which we briefly describe here. Note first the elliptic part $L_{h_1}$ is stable, which follows from the fact that $S_1 = M(h_1) \subset \mathbb{R}^{n+1}$ is minimising and thus stable under any ambient perturbation. Now via a simple computation using the convexity of the profile $h_1$ and the one-sidedness $h_1 > f_{\mathbf{C}_{p,q}}$ everywhere, we obtain a Hardy-type inequality over $L^2(\mu_1)$: \begin{equation}
        \int \frac{u^2}{h_1^2}\, d\mu_1 \leqslant \frac{4(p-1)}{(q-1)^3} \int (u')^2\, d\mu_1 \lesssim_{p,q} \int (u')^2\, d\mu_1.
    \end{equation} The above allows us to deduce that $-L_{h_1}$ is semi-bounded and formally $L^2(\mu_1)$ self-adjoint by (\ref{eqn:linMCFopDivForm}), which thus admits a self-adjoint extension with a discrete $L^2(\mu_1)$ spectrum. In particular, we obtain an $L^2(\mu_1)$-orthonormal basis consisting of eigenfunctions of $L_{h_1}$. Now the remainder of the proof follows from a straight-forward adaptation of Galerkin's method similar to \cite[Section 7.1.2, Theorem 3, 4]{evans10}. One first proves a uniform-in-$N$ energy estimate by the forcing term $g$ and the initial data, for the approximate solutions over the first $N$ eigenspaces. Then a weak $L^2(\mu_1)$ solution can be extracted using weak compactness of Hilbert spaces and passing the weak formulation of (\ref{eqn3.25}) to the limit.
\end{proof}

Given the classification of the asymptotic behaviours of $L_{h_1}$-Jacobi fields and energy estimate for ancient solutions, we can deduce a vanishing theorem for the parabolic Jacobi equation on the scale-$1$ HS leaf.

\begin{thm}[Liouville-type theorem I on HS leaf]\label{thm3.2}
    Let $u \colon [0, \infty) \times (-\infty, 0] \rightarrow \mathbb{R}$ be an ancient solution to the equation: \begin{equation}\label{eqn:linParabolicJacobiHS1}
        \frac{\partial u}{\partial t} = L_{h_1}u = \frac{u''}{1 + (h_1')^2} + \left( \frac{p-1}{s} - \frac{2h_1''h_1'}{(1 + (h_1')^2)^2} \right)u' + \frac{q-1}{h_1^2}u.
    \end{equation} Suppose for some $\beta > \frac{n}{2}$, we have the following decay condition: \begin{equation}\label{eqn:globalDecayHS1}
        |u(s, t)| \lesssim (1 + s)^{-\beta} \quad \text{ for all }\,\, (s,t) \in [0, \infty) \times (-\infty, 0],
    \end{equation} Then $u$ vanishes identically, i.e. $u \equiv 0$.
\end{thm}
\begin{proof}
    Notice first by bootstrapping standard parabolic regularity theory, we necessarily have $u$ is smooth everywhere. By (\ref{eqn:globalDecayHS1}), we have $u(\cdot, t) \in L^2(\mu_1)$ for all $t \leqslant 0$. Indeed, by (\ref{eqn:HS1ProfileAsymp}) and the assumption $\beta > \frac{n}{2}$: \begin{equation*}
        \begin{split}
            \sup_{t \leqslant 0} \int u^2(\cdot, t)\, d\mu_1 & \lesssim \int_0^{\infty} (1 + s)^{-2\beta} \frac{s^{p-1}h_1(s)^{q-1}}{\sqrt{1 + h_1'(s)^2}} \, d\mathcal{L}^1(s) \lesssim_{p,q} \int_0^{\infty} (1 + s)^{-2\beta}s^{p-1}(1 + s)^{q-1}\, d\mathcal{L}^1(s) \\
            & \lesssim_{p,q} \int_0^1 (1 + s)^{n-1-2\beta}\, d\mathcal{L}^1(s) + \int_1^{\infty} s^{n-1-2\beta}\, d\mathcal{L}^1(s) < \infty,
        \end{split}
     \end{equation*} Thus using the stability of $L_{h_1}$, by multiplying both sides of (\ref{eqn:linParabolicJacobiHS1}) and integrating against $\mu_1$, we obtain: \begin{equation*}
        \frac{\partial}{\partial t} \frac{1}{2}\|u(\cdot, t)\|_{L^2(\mu_1)}^2 = \left\langle \frac{\partial u}{\partial t}, u(\cdot, t) \right\rangle_{L^2(\mu_1)} = \langle L_{h_1}u, u \rangle_{L^2(\mu_1)} \leqslant 0,
    \end{equation*} which implies that $t \mapsto \|u(\cdot, t)\|_{L^2(\mu_1)}$ is non-increasing in time. In particular, by the uniform-in-time $L^2(\mu_1)$ bound from (\ref{eqn:globalDecayHS1}), the above monotonicity gives us: \begin{equation*}
        \lim_{t \downarrow -\infty} \|u(\cdot, t)\|_{L^2(\mu_1)}^2 = m \in [0, \infty).
    \end{equation*} Take a subsequence $t_i \searrow -\infty$ and define $u_i(\cdot, t) := u(\cdot, t + t_i)$ for all $i \in \mathbb{N}$. Using (\ref{eqn:HS1ProfileAsymp}) and Lemma \ref{lemma:ParabolicSchauderHS1}, we can deduce for all $t \in \mathbb{R}$ and $i \in \mathbb{N}$ sufficiently large: \begin{equation*}
        \|u_i(\cdot, t)\|_{C^{2, \alpha}(I)} = \|u(\cdot, t + t_i)\|_{C^{2, \alpha}(I)} \lesssim_I \sup_{t \leqslant 0} \|u(\cdot, t)\|_{C^{2, \alpha}_{\beta}([0, \infty))} \lesssim_{p,q,\alpha} \sup_{t \leqslant 0}\|u(\cdot, t)\|_{C^0_{\beta}([0, \infty))} < \infty.
    \end{equation*} In particular, we can pass to a subsequential limit $u_i \rightarrow u_{\infty}$ in the $C^2_{loc}$ sense in space and thus also in the $C^1_{loc}$ sense in time, whence $u_{\infty}$ satisfies the following conditions: \begin{equation*}
        \frac{\partial u_{\infty}}{\partial t} = L_{h_1}u_{\infty} \,\, \text{ on }\,\, (0, \infty) \times \mathbb{R}; \quad |u_{\infty}(s, t)| \leqslant \liminf_{i \rightarrow \infty} |u_i(s, t)| \lesssim (1+s)^{-\beta}.
    \end{equation*} Moreover, by the dominated convergence theorem, we must also have $\|u_{\infty}(\cdot, t)\|_{L^2(\mu_1)} = \sqrt{m}$ for all $t \in \mathbb{R}$ and therefore: \begin{equation*}
        0 = \frac{1}{2}\frac{\partial}{\partial t}\|u_{\infty}(\cdot, t)\|_{L^2(\mu_1)}^2 = \langle L_{h_1}u_{\infty}, u_{\infty} \rangle.
    \end{equation*}
    Thus we can see that $u_{\infty} \in L^2(\mu_1)$ can only be non-trivial along Jacobi fields. The condition (\ref{eqn:globalDecayHS1}) implies $u(\cdot, t) = \mathcal{O}(1)$ near the origin and decays faster that $s^{-\gamma_-}$ near infinity, which cannot happen by Proposition \ref{prop:basis} unless $u \equiv 0$.
\end{proof}

\begin{prop}[Improved Liouville-type theorem]\label{thm:impLiouvilleS1}
    Let $u \colon [0, \infty) \times (-\infty, 0] \rightarrow \mathbb{R}$ be a solution to the equation: \begin{equation}
        \frac{\partial u}{\partial t} = L_{h_1}u \quad \text{ on }\,\, (0, \infty) \times (-\infty, 0).
    \end{equation} Suppose further that for $\beta \in (\gamma_-, 2+\gamma_+)$, there exists some uniform-in-$(s,t)$ constant $C \in (0, \infty)$ such that: \begin{equation}
        |u(s, t)| \leqslant C(1+s)^{-\beta} \quad \text{ for all }\,\, (s, t) \in [0, \infty) \times (-\infty, 0].
    \end{equation} Then we have $u \equiv 0$.
\end{prop}
\begin{proof}
    It remains to prove the statement for $\beta \in (\gamma_-, \frac{n}{2}]$. Fix some $k \in \mathbb{N}$ sufficiently large such that $\beta + 2k \in (\frac{n}{2}, 2+\gamma_+)$. Then from the proof of the above corollary, we can see that $L_1^ku$ also defines an ancient solution to the same equation and $|L_{h_1}^ku| \lesssim (1+s)^{-(\beta+2k)}$ everywhere. Now using the previous Liouville-type theorem \ref{thm3.2} and Proposition \ref{prop:basis}, we can deduce $L_{h_1}^ku \equiv 0$ and thus $L_{h_1}^{k-1}u \in \ker L_{h_1}$. Repeating the same argument gives: \begin{equation*}
        0 \equiv L_{h_1}^ku \equiv L_{h_1}^{k-1}u \equiv \dots \equiv L_{h_1}u \equiv u \quad \text{ on } \,\, (0, \infty) \times (-\infty, 0),
    \end{equation*} which follows from the asymptotic behaviour of kernel elements for $L_1$. This gives us the required statement.
\end{proof}

\subsection{Linear blow-up model II: Parabolic Jacobi equation on the quadratic cone}\label{section:blowupCone}


\begin{thm}[{\cite[Corollary 5.5]{stolarski23}}]
    Let $n+1 = 2N \geqslant 8$ and $u \colon \mathbf{C}_{N, N} \times (-\infty, T] \rightarrow \mathbb{R}$ an ancient solution to: \begin{equation}
        \frac{\partial u}{\partial t} = L_fu := \left( \Delta_{\mathbf{C}_{N,N}} + |A_{\mathbf{C}_{N,N}}|^2 \right)u \quad \text{ on }\,\, (\mathbf{C}_{N,N} \setminus \{0\}) \times(-\infty, T].
    \end{equation} Suppose $u$ is invariant under the action of $O(N) \times O(N)$. In particular, it solves the following equation: \begin{equation}\label{eqn3.40}
        \frac{\partial u}{\partial t} = \frac{u''}{2} + \frac{N-1}{s}u' + \frac{N-1}{s^2} = \frac{u''}{2} + \frac{n-1}{2s}u' + \frac{n-1}{2s^2}u \quad \text{ on }\,\, (0, \infty) \times (-\infty, T].
    \end{equation} Suppose for some $\beta \in (\gamma_-, 2 + \gamma_+)$, we have: \begin{equation}
        |u(x, t)| \lesssim |x|^{-\beta} \quad \text{ for all }\,\, (x, t) \in (\mathbf{C}_{p,p} \setminus \{0\}) \times (-\infty, T].
    \end{equation} Then we must have $u \equiv 0$ everywhere.
\end{thm}

\begin{rmk}[Numerology II]
    The vanishing theorem in \cite{stolarski23} is stated for Simons' cone in even-dimensional spaces, i.e. $C_{N, N} \subset \mathbb{R}^{2N}$ for $N \geqslant 4$. The decay condition as stated in \cite{stolarski23} is given by: \begin{equation*}
        |u(|x|, t)| \lesssim |x|^{\alpha - \delta} \quad \text{ for all }\,\, (x,t) \in (\mathbf{C}_{N,N} \setminus \{0\}) \times (-\infty, T],
    \end{equation*} for some $\delta \in (0, 2\mu + 2)$. The constants $\alpha = \alpha(N)$ and $\mu = \mu(N)$ are given by: \begin{equation*}
        \begin{split}
            \mu & = \sqrt{\frac{1}{4} + (N-1)(N-4)} = \sqrt{\frac{1}{4} + \left(\frac{n+1}{2} - 1\right)\left( \frac{n+1}{2} - 4 \right)} = \frac{1}{2}\sqrt{1 + (n-1)(n-7)} = \frac{1}{2}\sqrt{n^2 - 8n + 8}; \\
            \alpha & = -\frac{2N-3}{2} + \frac{1}{2}\sqrt{(2N - 3)^2 - 8(N-1)} = -\frac{n+1-3}{2} + \frac{1}{2}\sqrt{(n+1 - 3)^2 - 8\left( \frac{n+1}{2} - 1 \right)} = -\gamma_-;
        \end{split}
    \end{equation*} where $n+1 = 2N$ is the ambient dimension with respect to our notation. In particular, denote by $-\beta = \alpha - \delta$ the decay rate: \begin{equation*}
       \gamma_- = -\alpha < \beta = \delta - \alpha < 2\mu+2 - \alpha = 2 + \gamma_+,
    \end{equation*} which is precisely the condition on $\beta$ as stated in the above theorem.
\end{rmk}

\cite{stolarski23} proves the above vanishing theorem using the heat kernel estimates. Using the $O(p) \times O(q)$-invariance of the Jacobi equation on the cone, an appropriate transformation of the equation allows us to extend the Liouville-type theorem to a general quadratic cone. This in fact implies the stronger fact that the corresponding heat kernel only depends on the dimension.

\begin{thm}[Liouville-type theorem on quadratic cone]\label{thm3.4}
    Let $n \geqslant 7$ and $p,q \geqslant 2$ with $n+1 = p+q$. Suppose $u \colon \mathbf{C}_{p,q} \times (-\infty, T] \rightarrow \mathbb{R}$ is an $O(p) \times O(q)$-invariant ancient solution to the parabolic Jacobi equation: \begin{equation}
        \frac{\partial u}{\partial t} = \left(\Delta_{\mathbf{C}_{p,q}} + |A_{\mathbf{C}_{p,q}}|^2\right)u \quad \text{ on }\,\, (\mathbf{C}_{p,q} \setminus \{0\}) \times (-\infty, T].
    \end{equation} Suppose for some $\beta \in (\gamma_-, 2 + \gamma_+)$, we have: \begin{equation}
        |u(x, t)| \lesssim |x|^{-\beta} \quad \text{ for all }\,\, (x,t) \in (\mathbf{C}_{p,q} \setminus \{0\}) \times (-\infty, T].
    \end{equation} Then $u$ has to vanish identically, i.e. $u \equiv 0$ everywhere.
\end{thm}
\begin{proof}
    Let $u$ be an $O(p) \times O(q)$-invariant ancient solution to the equation on $\mathbf{C}_{p,q} \subset \mathbb{R}^{n+1}$. Then consider: \begin{equation*}
        w \colon (0, \infty) \times (-\infty, T] \longrightarrow \mathbb{R}, \quad w(s, t) := u(\sqrt{\lambda}s, t),
    \end{equation*} for some choice of $\lambda > 0$ to be determined later. Then we have $w'(s, t) = \sqrt{\lambda}u'(\sqrt{\lambda}s, t)$ and $w''(s, t) = \lambda u''(\sqrt{\lambda}s, t)$. Thus: \begin{equation*}
        \left.\frac{\partial w}{\partial t}\right|_{(s, \tau)} = \left.\frac{\partial u}{\partial t}\right|_{(\sqrt{\lambda}s, \tau)} = \frac{p-1}{n-1}\left( \frac{w''(s,t)}{\lambda} + \frac{n-1}{\sqrt{\lambda}s}\frac{w'(s, t)}{\sqrt{\lambda}} + \frac{n-1}{\lambda s^2} w(s, t) \right) = \frac{1}{\lambda}\frac{p-1}{n-1} \left( w'' + \frac{n-1}{s}w' + \frac{n-1}{s^2}w \right).
    \end{equation*} Now it suffices to notice, if we pick $\lambda = \sqrt{2\frac{p-1}{n-1}}$, then $w$ solves the parabolic Jacobi equation (\ref{eqn3.40}) on the Simons' cone in $\mathbb{R}^{n+1}$. By assumption, the vanishing theorem on the Simons cone applies to give us $w \equiv 0$. This can only happen if $u \equiv 0$.
\end{proof}

\section{Formal asymptotic matching and degeneration ansatz on parameters} \label{section6}

We carry out a formal asymptotic expansion of the full profile solving (\ref{eqn:RMCFpq}), which motivates our use of a degenerating family of HS leaves and a desingularisation of the unstable cone eigenmodes near the origin while preserving the asymptotics near spatial infinity as a perturbation of the cone. The arguments in this section are not rigorous and solely serve to motivate our choice of ansatz. To this end, we impose an ansatz $U(\cdot, \tau) = f_{\mathbf{C}_{p,q}} + u(\cdot, \tau)$ on solutions to (\ref{eqn:RMCFpq}). Linearising the rescaled flow equation at the critical profile $f_{\mathbf{C}_{p,q}}$, we obtain: \begin{equation}\label{eqn6.3}
    \left( \frac{\partial}{\partial \tau} - \mathscr{L}_{f_{\mathbf{C}_{p,q}}} \right)u = \mathscr{H}\left(f_{\mathbf{C}_{p,q}} + u(\cdot, \tau) \right) - \underbrace{\mathscr{H}\left( f_{\mathbf{C}_{p,q}} \right)}_{= 0} - \mathscr{L}_{f_{\mathbf{C}_{p,q}}}u =: E(u(\cdot, \tau)),
\end{equation} where the linearisation error is given as follows: \begin{equation}
    E(u) := \left( \frac{1}{1 + (f' + u')^2} - \frac{1}{1 + (f')^2} \right)u'' + \frac{p-1}{s}f' - \frac{q-1}{f + u} - \frac{p-1}{s^2}u.
\end{equation} Provided that the linearisation error is sufficiently small, an approximate solution to (\ref{eqn6.3}) can be given by a solution to its homogeneous part. Set $\widetilde{u}(\cdot, \tau) = e^{-\lambda_2\tau}\varphi_2$, we have via linearity and the eigenvalue equation $\mathscr{L}_{f_{\mathbf{C}_{p,q}}}\varphi_2 = -\lambda_2\varphi_2$: \begin{equation*}
    \frac{\partial \widetilde{u}}{\partial \tau} = - \lambda_2 e^{-\lambda_2\tau}\varphi_2 = e^{-\lambda_2\tau}\left(-\lambda_2\varphi_2 \right) = e^{-\lambda_2\tau}\mathscr{L}_{f_{\mathcal{C}_{p,q}}}\varphi_2 = \mathscr{L}_{f_{\mathcal{C}_{p,q}}}\widetilde{u}.
\end{equation*} 
One can only expect the approximation with $\widetilde{u}(\cdot, \tau)$ to hold when the non-linear error is small relative to the linear part of the equation. By a direct computation, for any $u \in C^2((0, \infty))$, we have over the region $|u(s)| < f_{\mathbf{C}_{p,q}}(s) = c_{p,q}s$: \begin{equation}
    |E(u)| \lesssim_{p,q} |u''|\left(|u'| + |u'|^2 \right) + \frac{u^2}{s^3}.
\end{equation}
Since the linear terms are of order $\sim \frac{u}{s^2}$, the non-linear terms are only dominated by the linearisation when $\frac{|u|}{cs} \leqslant 1$. Now recall: \begin{equation}
    \varphi_2(s) = C_1s^{-\gamma_-}(1 - C_2s^2) \, \sim_{p,q} \, s^{-\gamma_-} \quad \text{ as }\,\, s \rightarrow 0. 
\end{equation}
In particular, the approximation by $\widetilde{u}(\cdot, \tau) = e^{-\lambda_2\tau}\varphi_2$ fails in a region near $s = 0$: \begin{equation}
   cs \leqslant u(s, \tau) \,\lesssim_{p,q}\, e^{-\lambda_2\tau}s^{-\gamma_-}  \quad \Longleftrightarrow \quad s \,\lesssim_{p,q}\, e^{\frac{-\lambda_2\tau}{1 + \gamma_-}}.
\end{equation} This suggests dividing the problem into inner and outer regions, where the dynamics over the outer region is governed by the linearisation at the cone and thus simpler. To study the solution at these scales, we consider a time-dependent rescaling: \begin{equation}
    \xi := e^{\frac{\lambda_2\tau}{1 + \gamma_-}}s \quad \text{ and }\quad W(\xi, \tau) := e^{\frac{\lambda_2\tau}{1 + \gamma_-}}U\left( e^{\frac{-\lambda_2\tau}{1 + \gamma_-}}\xi, \tau \right),
\end{equation} where we notice $W'(\xi, \tau) = U'(e^{\frac{-\lambda_2\tau}{1+\gamma_-}}\xi, \tau)$ and $W''(\xi, \tau) = e^{\frac{-\lambda_2\tau}{1+\gamma_-}}U''(e^{\frac{-\lambda_2\tau}{1+\gamma_-}}\xi, \tau)$. Now we can compute with $s = e^{\frac{-\lambda_2\tau}{1+\gamma_-}}\xi$: \begin{equation}
    \begin{split}
        \frac{\partial W}{\partial \tau} & = \frac{\lambda_2}{1+\gamma_-}e^{\frac{\lambda_2\tau}{1+\gamma_-}}U + e^{\frac{\lambda_2\tau}{1+\gamma_-}} \frac{\partial s}{\partial \tau} U' + e^{\frac{\lambda_2\tau}{1+\gamma_-}}\frac{\partial U}{\partial \tau} \\
        & = \left(\frac{1}{2} - \frac{-\lambda_2}{1+\gamma_-}\right)(W-\xi W') + e^{\frac{2\lambda_2\tau}{1+\gamma_-}}\left(\frac{W''}{1+(W')^2} + \frac{p-1}{\xi}W' - \frac{q-1}{W}\right),
    \end{split}
\end{equation} where the second term in the last line above is the scaling of the mean curvature of $M(W)$. Assuming $\tau \ll -1$ is sufficiently small, an approximate solution is given by a HS profile at some scale $\varrho_0 > 0$. Now as $\xi \nearrow \infty$, the rescaled full profile $W$ should match with $e^{\frac{\lambda_2\tau}{1+\gamma_-}}U(\cdot, \tau)$ as $s \searrow 0$ to leading order. Using the asymptotics of the HS leaves (near infinity) and of the second unstable mode $\varphi_2$ (near the origin), we can deduce: \begin{equation*}
    \begin{split}
        e^{\frac{-\lambda_2\tau}{1+\gamma_-}}W(\xi, \tau) & \approx e^{\frac{-\lambda_2\tau}{1+\gamma_-}}h_{\varrho_0}(\xi) = f_{\mathbf{C}_{p,q}}(s) + C_h\varrho_0 e^{\frac{-\lambda_2\tau}{1+\gamma_-}}\left(\varrho_0e^{\frac{\lambda_2\tau}{1+\gamma_-}}s\right)^{-\gamma_-} + \mathcal{O}(s^{-(1+\gamma_-)}) \\
        & = f_{\mathbf{C}_{p,q}}(s) + C\varrho_0^{1+\gamma_-}e^{-\lambda_2\tau}s^{-\gamma_-} + \mathcal{O}(s^{-(1+\gamma_-)}) \quad \text{ as }\,\, \xi \rightarrow \infty; \\
        U(s, \tau) & \approx f_{\mathbf{C}_{p,q}}(s) + e^{-\lambda_2\tau}\varphi_2(s) = f_{\mathbf{C}_{p,q}}(s) + C_1e^{-\lambda_2\tau}s^{-\gamma_-} + \mathcal{O}(s^{1-\gamma_-}) \quad \text{ as }\,\, s \rightarrow 0.
    \end{split}
\end{equation*} 
In particular, we can match up to first order with $C_1 = C\varrho_0(0)^{1+\gamma_-}$, which suggests $\varrho_0(0) = \varrho_0[p,q](0) = (C_1/C_h)^{\frac{1}{1+\gamma_-}} > 0$. This implies that an approximate solution to the rescaled flow equation should be given by: \begin{equation}
    U(s, \tau) \approx e^{\frac{-\lambda_2\tau}{1+\gamma_-}}W(e^{\frac{-\lambda_2\tau}{1+\gamma_-}}s, \tau) \approx e^{\frac{-\lambda_2\tau}{1+\gamma_-}}h_{\varrho_0}(e^{\frac{-\lambda_2\tau}{1+\gamma_-}}s) = h_{\varrho(\tau)}(s),
\end{equation} 
where $\varrho_0(\tau) = \varrho_0(0)e^{\frac{-\lambda_2\tau}{1+\gamma_-}}$ gives us a degeneration ansatz for the model HS leaves.

We state our main degeneration ansatz on the time-dependent parameters $\varrho, a_2$ governing the decay rate of our solution to the asymptotic cone $\mathbf{C}_{p,q}$ as $\tau \rightarrow -\infty$.

For some $\tau_0 \ll -1$ sufficiently negative and $\delta \ll 1$ sufficiently small to be chosen later, we set $\kappa_0 = -(1+\delta)\lambda_2 > 0$ for brevity. We define the following choice of weighted $C^0$ norms for $\varrho, \widetilde{a}_2 \colon (-\infty, \tau_0] \rightarrow \mathbb{R}$ respectively: \begin{equation}\label{eqn:TimeParameterNorm}
    \|\varrho\|_{0, \frac{-\lambda_2}{1+\gamma_-}, \tau_0} := \sup_{\tau \leqslant \tau_0} \frac{|\varrho(\tau)|}{\varrho_0(\tau)} = \sup_{\tau \leqslant \tau_0} e^{\frac{\lambda_2\tau}{1+\gamma_-}}|\varrho(\tau)|; \quad \|\widetilde{a}_2\|_{0, \kappa_0, \tau_0} := \sup_{\tau \leqslant \tau_0} e^{-\kappa_0\tau}|\widetilde{a}_2(\tau)|.
\end{equation}
This allows us to define the following choice of weighted $C^1$ parameter spaces, i.e. given $\tau_0 \ll -1$ sufficiently small: \begin{equation}
    \begin{split}
        C^1_{\frac{-\lambda_2}{1+\gamma_-}}((-\infty, \tau_0]) & := \left\{ \varrho \in C^1_{loc}((-\infty, \tau_0]) \mid \|\varrho\|_{1, \frac{-\lambda_2}{1+\gamma_-}, \tau_0} := \|\varrho\|_{0, \frac{-\lambda_2}{1+\gamma_-}, \tau_0} + \|\Dot{\varrho}\|_{0, \frac{-\lambda_2}{1+\gamma_-}, \tau_0} < \infty \right\}; \\
        C^1_{\kappa_0}((-\infty, \tau_0]) & := \{\widetilde{a}_2 \in C^1_{loc}((-\infty, \tau_0]) \mid \|\widetilde{a}_2\|_{1, \kappa_0, \tau_0} := \|\widetilde{a}_2\|_{0, \kappa_0, \tau_0} + \|\Dot{\widetilde{a}}_2\|_{0, \kappa_0, \tau_0} < \infty \};
    \end{split}
\end{equation} which define Banach spaces when equipped with the norms $\|\cdot\|_{1, \frac{-\lambda_2}{1+\gamma_-}, \tau_0}$ and $\|\cdot\|_{1, \kappa_0, \tau_0}$ respectively. Similarly, we set: \begin{equation}
    C^1_{\frac{-\delta\lambda_2}{1+\gamma_-}}((-\infty, \tau_0]) := \left\{ w \in C^1_{loc}((-\infty, \tau_0]) \mid \|w\|_{1, \frac{-\delta\lambda_2}{1+\gamma_-}, \tau_0} = \|w\|_{0, \frac{-\delta\lambda_2}{1+\gamma_-}, \tau_0} + \|\Dot{w}\|_{0, \frac{-\delta\lambda_2}{1+\gamma_-}, \tau_0} < \infty \right\},
\end{equation} where $\|w\|_{0, \frac{-\delta\lambda_2}{1+\gamma_-}, \tau_0} := \sup_{\tau \leqslant \tau_0} \varrho_0(\tau)^{-\delta}|w(\tau)|$. An element $w \in C^1_{\frac{-\delta\lambda_2}{1+\gamma_-}}((-\infty, \tau_0])$ will be used in our ansatz to guarantee that the scaling parameter $\varrho$ is uniformly comparable with $\varrho_0$. Throughout the article, we shall work with time parameters $\varrho = \varrho(\tau)$ and $a_2=a_2(\tau)$ which satisfy the following assumption.

\begin{asumpn}\label{asumpn:TimeParameter}
    Writing $\varrho_0(\tau) = \varrho_0(0)e^{\frac{-\lambda_2\tau}{1+\gamma_-}}$ and $a_{2,0}(\tau) = e^{-\lambda_2\tau}$, given $w \in C^1_{\frac{-\delta\lambda_2}{1+\gamma_-}}((-\infty, \tau_0])$ and $\widetilde{a}_2 \in C^1_{\kappa_0}((-\infty, \tau_0])$, we consider the parameters $\varrho, a_2 \colon (-\infty, \tau_0] \rightarrow \mathbb{R}$ given as follows: \begin{equation}
        \varrho(\tau) = \varrho[w](\tau) := \varrho_0(\tau)\left(\overline{c}/\varrho_0(0)^{1+\gamma_-} + w(\tau)\right)^{\frac{1}{1+\gamma_-}}; \qquad a_2(\tau) := a_{2,0}(\tau) + \widetilde{a}_2(\tau) = e^{-\lambda_2\tau} + \widetilde{a}_2(\tau).
    \end{equation} 
\end{asumpn}
\begin{rmk}[Uniform comparability with model decay parameters]
    In particular, given $r_1, r_2 > 0$, up to picking $\tau_0 \ll -1$ sufficiently negative, we can guarantee $\varrho_0(\tau) \sim_{p,q,r_1} \varrho[w](\tau), \Dot{\varrho}[w](\tau)$ and $a_{2,0}(\tau) \sim_{p,q,r_2} a_2(\tau), \Dot{a}_2(\tau)$ uniformly on $(-\infty, \tau_0]$ whenever $\|w\|_{1, \frac{-\delta\lambda_2}{1+\gamma_-}, \tau_0} \leqslant r_1$ and $\|\widetilde{a}_2\|_{1, \kappa_0, \tau_0} \leqslant r_2$.
\end{rmk}
\section{Gluing construction for smoothing out $\mathscr{L}_f$-eigenmodes near the origin}\label{section:gluing}

We will assume throughout that $\mathbf{C}_{p,q} \subset \mathbb{R}^{n+1}$ is an area-minimising quadratic hypercone with $n \geqslant 8$ and $p \geq 3$. We first identify a canonical $L_{h_1}$-Jacobi field.

\begin{lemma}[Jacobi field of the linearised mean curvature]\label{lemma:Scale1Kernel}
    Let $\psi_{0,1} := h_1 - sh_1'$. Then $L_{h_1}\psi_{0,1} = 0$ where $L_{h_1}$ is the linearised mean curvature as given in (\ref{eqn:linMCFHS1}). Moreover, the following asymptotic expansions hold near the origin and infinity: \begin{equation}
        \psi_{0,1}(s) = \begin{dcases*}
            1 -\frac{q-1}{2p}s^2 + \mathcal{O}(s^4) \qquad \qquad \qquad \,\,\text{ near }\,\, s = 0; \\
            (1+\gamma_-)C_hs^{-\gamma_-} + \mathcal{O}(s^{-(1+2\gamma_-)})\, \quad \text{ near }\,\, s = \infty.
        \end{dcases*}
    \end{equation}
\end{lemma}
\begin{proof}
    The fact that $\psi_{0,1}$ defines an $L_{h_1}$-Jacobi field follows from a straight-forward computation by differentiating (\ref{eqn:MinSurfpq}). Alternatively, notice $\psi_{0,1} = \sqrt{1+(h_1')^2}\langle F_{S_1}, \nu_{S_1} \rangle$, where we know that $\langle F_{S_1}, \nu_{S_1} \rangle$ is a Jacobi field on $S_1$ induced by ambient translations. Now $L_{h_1}\psi_{0,1} = 0$ follows from the minimality of $h_1$ and (\ref{eqn:JacobiOpCommutator}). The asymptotic expansions follow from (\ref{eqn:improvedAsymp}): \begin{equation*}
        \begin{split}
           \psi_{0,1}(s) & = \left(1+\frac{q-1}{2p}s^2 + \mathcal{O}(s^4)\right) - s\left(\frac{q-1}{p}s + \mathcal{O}(s^4)\right) = 1 - \frac{q-1}{2p}s^2 + \mathcal{O}(s^4) \qquad \qquad \qquad \qquad\, \text{ near }\,\, s = 0; \\
           \psi_{0,1}(s) & = \left(f_{\mathbf{C}_{p,q}}(s) - c_{p,q}s\right) + (1+\gamma_-)C_hs^{-\gamma_-} + \mathcal{O}(s^{-(1+2\gamma_-)}) = (1+\gamma_-)C_hs^{-\gamma_-} + \mathcal{O}(s^{-(1+2\gamma_-)}) \,\, \text{ near } \,\, s=\infty.
        \end{split} 
    \end{equation*} 
\end{proof}

The ansatz (\ref{eqn:RMCFAnsatzRhoA2}) for the full rescaled flow consists of a perturbation of a time-varying HS profile, which should resemble the a perturbation of the asymptotic cone $\mathbf{C}_{p,q}$ by the second eigenmode at main orders. We recall first that the second unstable $\mathscr{L}_f$-eigenmode is given by: \begin{equation*}
    \varphi_2(s) = C_2s^{-\gamma_-} - C_{2,i}s^{2-\gamma_-} = (C_2/C_1)\varphi_1(s) + \overline{\varphi}_2(s),
\end{equation*} where $\overline{\varphi}_2(s) = -C_{2,i}s^{2-\gamma_-}$ is the \textit{growing mode in $\varphi_2$}, giving us the behaviour of $\varphi_2$ near spatial infinity.
Now recall the decay rate near spatial infinity of a given HS leaf to the cone corresponds to precisely the first unstable mode over $\mathbf{C}_{p,q}$. In particular, (\ref{eqn:RMCFAnsatzRhoA2}) can be thought of as prescribing perturbations of the cone $\mathbf{C}_{p,q}$ along $\varphi_1$ and the growing mode in $\varphi_2$, where the singular behaviour of the cone eigenfunctions $\varphi_1, \varphi_2$ near the origin are smoothed out. 

\vspace{.3em}

We shall first use the $L_{h_1}$-Jacobi field $\psi_{0,1}$ to construction a smooth approximation of the first unstable mode. Recall the normalised first unstable $\mathscr{L}_f$-eigenmode is given by $\varphi_1(s) = C_1s^{-\gamma_-}$. Given $\varrho = \varrho(\tau)$ satisfying Assumption \ref{asumpn:TimeParameter}, we define: \begin{equation}
    \phi_{1, \varrho(\tau)}(s) := \frac{\overline{c}_1}{\varrho(\tau)^{1+\gamma_-}}\varrho(\tau)\psi_{0,1}(s/\varrho(\tau)) = \frac{\overline{c}_1}{\varrho(\tau)^{1+\gamma_-}}\left(h_{\varrho(\tau)} - sh_{\varrho(\tau)}' \right),
\end{equation} where $\overline{c}_1 = \frac{C_1}{C_h(1+\gamma_-)} \in (0, \infty)$ is a normalisation constant chosen such that $\phi_{1,\varrho(\tau)}$ is exactly an order $\mathcal{O}(\varrho(\tau))$ perturbation of $\varphi_1$ away from the origin. More precisely, there exists some $s_3 \in (0, \infty)$ such that: \begin{equation}\label{eqn:phi1RhoExpansionInfty}
    \begin{split}
        \phi_{1, \varrho(\tau)}(s) & = \frac{C_1}{C_h(1+\gamma_-)}\frac{1}{\varrho(\tau)^{1+\gamma_-}}\varrho(\tau)\left((1+\gamma_-)C_h(s/\varrho(\tau))^{-\gamma_-} + \mathcal{O}((s/\varrho(\tau))^{-(1+\gamma_-)})\right) \\
        & = C_1s^{-\gamma_-} + \mathcal{O}(\varrho(\tau)s^{-(1+\gamma_-)}) = \varphi_1(s) + \mathcal{O}(\varrho(\tau)s^{-(1+\gamma_-)}) \quad \text{ for all }\,\, s \geqslant \varrho(\tau)s_3.
    \end{split}
\end{equation}
\begin{rmk}[Asymptotics near $s = \infty$]
    We remark that using Lemma \ref{lemma:improvedAsympHS}, we can improve the approximation $\phi_{1,\varrho(\tau)}$ of $\varphi_1$. This improvement is however not necessary here and we shall only work with the expansion (\ref{eqn:phi1RhoExpansionInfty}), which works for any $n \geqslant 7$, $(p,q) \neq (2,6), (6,2)$.  
\end{rmk}


The construction of the smoothing for the growing mode is more involved, which arises from considering a generalised $L_{h_1}$-Jacobi field. We first derive some technical lemmas which will aid our construction.

\begin{lemma}\label{lemma:parabolicScaling}
    Let $w \colon [0, \infty) \rightarrow \mathbb{R}$ be sufficiently smooth and $l \in \mathbb{N}_0$. Then for any $\varrho = \varrho(\tau)$, we have: \begin{equation}
        \left(\frac{\partial}{\partial \tau} - \mathscr{L}_{h_{\varrho(\tau)}}\right)\left(\varrho(\tau)^l w\left(\frac{s}{\varrho(\tau)}\right)\right) = \varrho(\tau)^l \left(B_{0, l}w\left(\frac{s}{\varrho(\tau)} \right) + B_1\left(\frac{s}{\varrho(\tau)} \right) w'\left(\frac{s}{\varrho(\tau)}\right)\right) - \varrho(\tau)^{l-2}(L_{h_1}w)\left(\frac{s}{\varrho(\tau)}\right),
    \end{equation} where we have used the following short-hand notations: \begin{equation}
    \begin{split}
        B_{0,l} := l \frac{\Dot{\varrho}(\tau)}{\varrho(\tau)} - \frac{1}{2}; \quad
        B_1(s) := \frac{1}{1+h_1'(s)^2}\left(\frac{s}{2} + \frac{h_1'(s)h_1(s)}{2}\right) - \frac{\Dot{\varrho}(\tau)}{\varrho(\tau)}s.
    \end{split}
\end{equation}
\end{lemma}
\begin{proof}
    This is a straight-forward computation after recalling the scaling of the HS profiles $h_{\varrho}(s)=\varrho h_1(\frac{s}{\varrho})$. One first recall $\mathscr{L}_{h_{\varrho}} = L_{h_{\varrho}} + \mathscr{D}_{h_{\varrho}}$, then compute the action of the stability operator $L_{h_{\varrho}}$ and the drift operator $\mathscr{D}_{h_{\varrho}}$ on $w_{\varrho}(s) := \varrho^lw(s/\varrho)$ separately, as well as the evolution equation of $w_{\varrho}$.
\end{proof}

\begin{rmk}
    Notice near the spatial origin, we can use the real-analyticity and evenness of the HS-profiles to see: \begin{equation}\label{eqn:9.235}
    \begin{split}
        B_1(s) & = \frac{1}{1+(\frac{q-1}{p}s + \mathcal{O}(s^3))^2}\left( \frac{s}{2} + \frac{1}{2}\left(\frac{q-1}{p}s + \mathcal{O}(s^3)\right)\left(1+\frac{q-1}{2p}s^2 + \mathcal{O}(s^4)\right) \right) - \frac{\Dot{\varrho}(\tau)}{\varrho(\tau)}s \\
        & = \left(1+ \mathcal{O}(s^2)\right)\left(\frac{s}{2} + \frac{q-1}{2p}s + \mathcal{O}(s^3)\right) - \frac{\Dot{\varrho}(\tau)}{\varrho(\tau)}s = \left(\frac{n}{2p} - \frac{\Dot{\varrho}(\tau)}{\varrho(\tau)}\right)s + \mathcal{O}(s^3).
    \end{split}
\end{equation}
Similarly, we can also derive the asymptotics of relevant terms near $s = \infty$: \begin{equation}\label{eqn:9.236}
    B_1(s) = \left(\frac{p-1}{n-1} + \mathcal{O}(s^{-(2+2\gamma_-)})\right)\left(\frac{s}{2} + \frac{1}{2}\frac{q-1}{p-1}s + \mathcal{O}(s^{-(1+2\gamma_-)})\right) - \frac{\Dot{\varrho}(\tau)}{\varrho(\tau)}s = \left(\frac{1}{2} - \frac{\Dot{\varrho}(\tau)}{\varrho(\tau)} \right)s + \mathcal{O}(s^{-(1+2\gamma_-)}).
\end{equation}
\end{rmk}

\begin{lemma}[$L_{h_1}$-inversion formula, see also \cite{Park26Unique1Sided}]\label{lemma:inversion}
    Let $g \colon [0,\infty) \rightarrow \mathbb{R}$ with $|g(s)| \leqslant C(1+s)^{-\gamma_-}$ for all $s \in [0, \infty)$. Consider: \begin{equation}
        \begin{dcases*}
            L_{h_1}u = g \quad \text{ on }\,\, (0, \infty); \\
            u(0) = u'(0) = 0.
        \end{dcases*} 
    \end{equation} Then a solution to the above initial value problem is given by: \begin{equation}\label{eqn:InversionFormulaHS1}
        u(s) := \psi_{0,1}(s) \int_0^s \frac{1+h_1'(\sigma)^2}{\psi_{0,1}^2(\sigma)\rho_1(\sigma)} \left(\int_0^{\sigma} g(\varsigma)\psi_{0,1}(\varsigma)\, d\mu_1(\varsigma)\right)\, d\mathcal{L}^1(\varsigma),
    \end{equation} where $\mu_1 = \mu(h_1) = (1+(h_1')^2)\mathcal{V}_{h_1}\cdot \mathcal{L}^1$ is the weighted area measure as given in Section \ref{section1}. 
\end{lemma}
\begin{proof}
    We first check that $u$ given by the inversion formula is well-defined near $s = 0$. Indeed, recall first that $\psi_{0,1}(s) \sim 1$ near the origin. Thus for $s \ll 1$ (thus also $\sigma \ll 1$) sufficiently small, we have: \begin{equation*}
        \int_0^{\sigma} |g(\varsigma)||\psi_{0,1}(\varsigma)|\, d\mu_1(\varsigma) \lesssim \int_0^{\sigma} (1+\varsigma)^{-\gamma_-}\mathcal{O}(1) \varsigma^{p-1}(1+\varsigma)^{q-1}\, d\mathcal{L}^1(\varsigma) \lesssim \int_0^{\sigma} \varsigma^{N_1}\underbrace{\left(\frac{\varsigma}{1+\varsigma}\right)^{N_2}}_{\leqslant 1}\, d\mathcal{L}^1(\varsigma) = \mathcal{O}(1) < \infty,
    \end{equation*} where $N_1 + N_2 = p-1$ with $N_2 = (p-1) - (\gamma_- - (q-1)) > 0$. In particular, again using the asymptotics of $h_1$ near $s = 0$: \begin{equation*}
        \int_0^s \left|\frac{1+h_1'(\sigma)^2}{\psi_{0,1}^2(\sigma)}\right| \left|\int_0^{\sigma} g(\varsigma)\psi_{0,1}(\varsigma)\, d\mu_1(\varsigma)\right| d\mathcal{L}^1(\sigma) \lesssim \int_0^s \frac{1+\mathcal{O}(1)}{1} \mathcal{O}(1)\, d\mathcal{L}^1(\sigma) < \infty,
    \end{equation*} which is well-defined. Now it is straight-forward to see that evaluating (\ref{eqn:InversionFormulaHS1}) at $s=0$ gives us $u(0) = 0$. Now one can differentiate (\ref{eqn:InversionFormulaHS1}) to see $u'(0) = 0$. Differentiating again gives us that $u$ solves the $L_{h_1}$-Jacobi equation.
\end{proof}

\begin{lemma}[Generalised $L_{h_1}$-Jacobi field]
    Let $\psi_{0,1} = h_1 - sh_1'$. Consider the following $L_{h_1}$-Poisson equation: \begin{equation}
        L_{h_1}\psi_{1,1} = \psi_{0,1} \quad \text{ on }\,\, (0, \infty).
    \end{equation} Then a solution $\psi_{1,1}$ satisfying $\psi_{1,1}(0) = \psi_{1,1}'(0) = 0$ to the above equation can be given by the inversion formula: \begin{equation}
        \psi_{1,1}(s) = \psi_{0,1}(s)\int_0^s \frac{1+h_1'(\sigma)^2}{\psi_{0,1}^2(\sigma)\rho_1(\sigma)} \left(\int_0^{\sigma} \psi_{0,1}^2(v)\, d\mu_1(v)\right) d\mathcal{L}^1(\sigma).
    \end{equation} Moreover, we can deduce the asymptotic expansion of $\psi_{1,1}$ near the origin and spatial infinity, and a global $C^0$ bound: \begin{equation}\label{psi11AsympExpansion}
        \begin{dcases*}
            \psi_{1,1}(s) = \frac{s^2}{2p} + \mathcal{O}(s^4) \qquad \qquad \quad\, \text{ near }\,\, s = 0; \\
            \psi_{1,1}(s) = C_{1,1}s^{2-\gamma_-} + \mathcal{O}(s^{-\gamma_-}) \,\,\,\,\, \text{ near }\,\, s = \infty;
        \end{dcases*} \,\,\, \text{ and }\quad |\psi_{1,1}(s)| \lesssim_{p,q} s^2(1+s)^{-\gamma_-} \,\,\, \text{ for all }\,\, s \in [0, \infty),
    \end{equation} where we have denoted by $C_{1,1} = C_{1,1}(p,q) = \frac{(1+\gamma_-)C_h(1+c_{p,q}^2)}{2(n-2\gamma_-)} = \frac{(1+\gamma_-)C_h}{2(n-2\gamma_-)}\frac{n-1}{p-1} \in (0, \infty)$.
\end{lemma}
\begin{proof}
    It suffices to show the solution given by the inversion formula satisfies the asymptotics as described. Recall: \begin{equation*}
        \begin{split}
            \psi_{0,1}(s) & = h_1(s) - sh_1'(s) = \begin{dcases*}
                    1 - \frac{q-1}{2p}s^2 + \mathcal{O}(s^4) \qquad \qquad \qquad \qquad \qquad \qquad \qquad \qquad \qquad \,\,\,\, \text{ near }\,\, s = 0; \\
                    (1+\gamma_-)C_hs^{-\gamma} + \mathcal{O}(s^{-(1+2\gamma_-)}) \qquad \qquad \qquad \qquad \qquad \qquad \qquad \text{ near } \,\, s = \infty;
                \end{dcases*} \\
            \vspace{.1em}
            \rho_1(s) & = \frac{s^{p-1}h_1^{q-1}(s)}{\sqrt{1+h_1'(s)^2}} = \begin{dcases*}
                \frac{s^{p-1}(1+\mathcal{O}(s^2))}{\sqrt{1+\mathcal{O}(s^2)}} = s^{p-1}(1+\mathcal{O}(s^2)) \qquad \qquad \qquad \qquad \qquad \qquad \,\,\, \text{ near }\,\, s = 0; \\
                \frac{s^{p-1}(c_{p,q}s + \mathcal{O}(s^{-\gamma_-}))^{q-1}}{\sqrt{1+c_{p,q}^2 + \mathcal{O}(s^{-\gamma_-})}} = \frac{c_{p,q}^{q-1}}{\sqrt{1+c_{p,q}^2}}s^{n-1}(1+\mathcal{O}(s^{-(1+\gamma_-)})) \quad \text{ near }\,\, s = \infty.
            \end{dcases*}
        \end{split}
    \end{equation*} Now combining the proof of Lemma \ref{lemma:inversion} and the above asymptotics, a computation gives us an expansion for $w'$: \begin{equation*}
        \begin{split}
            w'(\sigma) & = \frac{1+h_1'(\sigma)^2}{\psi_{0,1}^2(\sigma)\rho_1(\sigma)} \int_0^{\sigma} \psi_{0,1}^2(\sigma) \rho_1(\sigma)\, d\mathcal{L}^1(\sigma) = \begin{dcases*}
            \frac{\sigma^p}{p} + \mathcal{O}(\sigma^3) \qquad \qquad \qquad\, \text{ near }\,\, \sigma = 0; \\
            \frac{1+c_{p,q}^2}{n-2\gamma_-}\sigma + \mathcal{O}(\sigma^{-\gamma_-}) \qquad \text{ near }\,\, \sigma = \infty.
        \end{dcases*}
        \end{split}
    \end{equation*} Integrating the above asymptotic expansion and recalling the initial data $w(0) = 0$, we obtain: \begin{equation*}
        \psi_{1,1}(s) = \psi_{0,1}(s)w(s) = \begin{dcases*}
            \frac{s^2}{2p} + \mathcal{O}(s^4) \qquad \qquad\qquad\, \text{ near }\,\, s = 0; \\
            C_{1,1}s^{2-\gamma_-} + \mathcal{O}(s^{-3\gamma_-}) \quad\,\,\, \text{ near }\,\, s = \infty;
        \end{dcases*}
    \end{equation*} where $C_{1,1} > 0$ is as in the statement. The global $C^0$ bound follows from an interpolation argument.
\end{proof}

In particular, using the asymptotics of $\psi_{1,1}$ near infinity as in (\ref{psi11AsympExpansion}) and writing $\widetilde{c}_{1,1} = \frac{-C_{2,2}}{C_{1,1}} < 0$, we have up to picking larger $s_3 \gg 1$: \begin{equation}
    \widetilde{c}_{1,1}\psi_{1,1}(s) = \frac{-C_{2,2}}{C_{1,1}}\left(C_{1,1}s^{2-\gamma_-} + \mathcal{O}(s^{-\gamma_-})\right) = -C_{2,2}s^{2-\gamma_-} + \mathcal{O}(s^{-\gamma_-}) = \overline{\varphi}_2(s) + \mathcal{O}(s^{-\gamma_-}) \quad \text{ for all }\,\, s \geqslant s_3.
\end{equation} For a reason which will become clearer in Section \ref{section:ErrorEstImproved}, given $\varrho = \varrho(\tau)$ satisfying Assumption \ref{asumpn:TimeParameter}, we define an approximation of $\overline{\varphi}_2$ as follows: \begin{equation}
    \phi_{2, \varrho(\tau)}(s) := \frac{\widetilde{c}_{1,1}}{\varrho(\tau)^{1+\gamma_-}}\varrho(\tau)^3\psi_{1,1}(s/\varrho(\tau)),
\end{equation} which is an order $\mathcal{O}(\varrho(\tau)^2)$ approximation of the growing mode away from the origin, i.e. we have: \begin{equation}\label{eqn:phi2InftyAsymp}
    \begin{split}
        \phi_{2, \varrho(\tau)}(s) & := \frac{1}{\varrho(\tau)^{1+\gamma_-}}\frac{-C_{2,2}}{C_{1,1}}\varrho(\tau)^3\left(C_{1,1}\left(\frac{s}{\varrho(\tau)}\right)^{2-\gamma_-} + \mathcal{O}((s/\varrho(\tau))^{-\gamma_-})\right) \\
        & = \frac{1}{\varrho(\tau)^{1+\gamma_-}}\left(-C_{2,2}\varrho(\tau)^{1+\gamma_-}s^{2-\gamma_-} + \mathcal{O}(\varrho(\tau)^{3+\gamma_-}s^{-\gamma_-}) \right) = \overline{\varphi}_2(s) + \varrho^2(\tau)\mathcal{O}(s^{-\gamma_-}) \,\, \text{ for all }\,\, s \geqslant \varrho(\tau)s_3.
    \end{split}
\end{equation} 

Elliptic regularity gives us higher order estimates for the scalings $\phi_{2,\varrho}$, which we describe in Sections \ref{section:elliptic1}, \ref{section:elliptic2}. These are then used to derive a global estimate for the non-linear error in Section \ref{section:ErrorEstImproved}, which motivates our gluing construction to approximate the growing mode. For $i=1,2$, we will loosely refer to $\phi_{i,\varrho(\tau)}$ as \textit{$\varphi_i$-smoothings} in what follows.

\subsubsection{Weighted estimates for $\varphi_2$-smoothing near the origin}\label{section:elliptic1}

\begin{defn}[Weighted H\"{o}lder norm near spatial origin]
    Let $k = 0,1,2$, $R > 0$ and $l \in \mathbb{N}_0$ be arbitrary. We define for a given sufficiently regular function $u \colon [0, \infty) \rightarrow \mathbb{R}$: \begin{equation}
        \|u\|_{C^{k, \alpha}_{l, \gamma_-}([0, R])} := \sum_{j = 0}^k \sup_{s \in I} s^{j-l}(1+s)^{\gamma_-}|u^{(j)}(s)| + \sup_{\sigma_1 \neq \sigma_2 \in [0, R]} \left(\min_{i = 1,2}\sigma_i^{k-l +\alpha}(1 + \sigma_i)^{\gamma_-}\right) \cdot \frac{|u^{(k)}(\sigma_1) - u^{(k)}(\sigma_2)|}{|\sigma_1 - \sigma_2|^{\alpha}}.
    \end{equation} In particular, if $u \in C^0_{l, \gamma_-}([0, R])$, then we have $|u(s)| \leqslant Cs^l(1 + s)^{-\gamma_-}$ for all $s \in [0, R]$ for some constant $C > 0$.
\end{defn} 

\begin{prop}[Estimates near $s=0$]\label{prop:EllipticSchauderOriginHS1}
    Let $u,g \colon [0, \infty) \rightarrow \mathbb{R}$ solve the following equation in the classical sense: \begin{equation}
        L_{h_1}u = \frac{u''}{1+(h_1')^2} + \left(\frac{p-1}{s} - \frac{2h_1''h_1'}{(1+(h_1')^2)^2} \right)u' + \frac{q-1}{h_1^2}u = g \quad \text{ on }\,\, (0, \infty).
    \end{equation} Let $s_2 > 0$ be arbitrary and suppose $g \in C^{0,\alpha}_{0,\gamma_-}([0, 2s_2])$. Then we have: \begin{equation}
        \|u\|_{C^{2, \alpha}_{2,\gamma_-}([0, s_2])} \lesssim_{p,q,s_2,\alpha} \|u\|_{C^0_{2,\gamma_-}([0, 2s_2])} + \|g\|_{C^{0, \alpha}_{0,\gamma_-}([0, 2s_2])}.
    \end{equation} 
\end{prop}
\begin{proof}[Proof sketch]
    We only describe the main argument here, where a detailed proof can be found in Appendix \ref{appendix:ellipticEsts}. Let $\lambda_k = 2^{-k}$ and denote by $u_k, g_k$ the rescalings of $u,g$ by $\lambda_k$. Now $u_k,g_k$ solve the $L_{h_{\lambda_k^{-1}}}$-Poisson equation where $\lambda_k \rightarrow 0$ and we have $L_{h_{\lambda_k^{-1}}} \rightarrow \Delta_{\mathbb{R}^p}$ (since the scale-$1$ HS surface is regular near the origin, thus we see the flat tangent space in the blow-up limit). Now standard elliptic estimates apply and undoing the rescaling yields the required estimates.
\end{proof}

\begin{rmk}[$C^1$ bound on the Jacobi field]
    Recall $\psi_{0,1} = h_1 - sh_1'$ and thus $\psi_{0,1}' = -sh_1''$, where both are bounded in the $C^0$ sense by some constant depending only on $p,q$. This follows from the estimates on the Hardt-Simon profile functions.
\end{rmk}

\begin{cor}\label{psi11boundOrigin}
    Let $\psi_{1,1} \colon [0,\infty) \rightarrow \mathbb{R}$ be the solution to $L_{h_1}\psi_{1,1} = \psi_{0,1}$ on $(0,\infty)$ given in Lemma \ref{lemma:inversion}. Then for all $s_2 > 0$: \begin{equation}
        \|\psi_{1,1}\|_{C^{2,\alpha}_{2, \gamma_-}([0, s_2])} \lesssim_{p,q, s_2, \alpha} \|\psi_{1,1}\|_{C^0_{2,\gamma_-}([0, 2s_2])} + \|\psi_{0,1}\|_{C^{0, \alpha}_{0, \gamma_-}([0, 2s_2])} \lesssim_{p,q,s_2} \|\psi_{1,1}\|_{C^0_{2,\gamma_-}([0, 2s_2])} + \|\psi_{0,1}\|_{C^1([0, 2s_2])} < \infty.
    \end{equation} In particular, we can deduce for each $j = 0,1,2$, there exists some constant $C(p,q, s_2, \alpha) \in (0, \infty)$ such that: \begin{equation}
        |\psi_{1,1}^{(j)}(s)| \leqslant C(p,q, s_2,\alpha)s^{2-j}(1+s)^{-\gamma_-} \quad \text{ for all }\,\, s  \in [0, 2s_2].
    \end{equation} 
\end{cor}


\subsubsection{Weighted estimates for $\varphi_2$-smoothings near infinity}\label{section:elliptic2}

\begin{defn}[Homogeneously weighted H\"{o}lder norm near infinity]
    Let $k = 0,1,2$, $R > 0$, $l \in \mathbb{R}$ be arbitrary. We define for a given sufficiently regular function $u \colon [0, \infty) \rightarrow \mathbb{R}$: \begin{equation}
        \|u\|_{C^{k, \alpha}_l([R, \infty))} := \sum_{j = 0}^k \sup_{s \geqslant R} s^{-l+j}|u^{(j)}(s)| + \sup_{\sigma_1 \neq \sigma_2 \in [R, \infty)} \left(\min_{i=1,2} \sigma_i^{k-l+\alpha}\right)\frac{|u^{(k)}(\sigma_1) - u^{(k)}(\sigma_2)|}{|\sigma_1 - \sigma_2|^{\alpha}}.
    \end{equation} In particular, if $u \in C^0_l([R, \infty))$, then there exists some constant $C\in (0, \infty)$, such that $|u(s)| \leqslant Cs^{-l}$ for all $s \geqslant R$.
\end{defn}

\begin{prop}[Estimates near $s = \infty$]\label{prop:EllipticSchauderInftyHS1}
    Let $u,g \colon [0, \infty) \rightarrow \mathbb{R}$ solve the following equation in the classical sense: \begin{equation}
        L_{h_1}u = \frac{u''}{1+(h_1')^2} + \left(\frac{p-1}{s} - \frac{2h_1''h_1'}{(1+(h_1')^2)^2} \right)u' + \frac{q-1}{h_1^2}u = g \quad \text{ on }\,\, (0, \infty).
    \end{equation} Let $R > 0$ be arbitrary and suppose $g \in C^{0,\alpha}_{\gamma_-}([R, \infty))$. Then we have: \begin{equation}
        \|u\|_{C^{2, \alpha}_{2-\gamma_-}([R, \infty))} \lesssim_{p,q,\alpha, R} \|u\|_{C^0_{2-\gamma_-}([\frac{2R}{3}, \infty))} + \|g\|_{C^{0, \alpha}_{\gamma_-}([\frac{2R}{3}, \infty))}.
    \end{equation}
\end{prop}
\begin{proof}[Proof sketch]
  Again using $\lambda_k = 2^k$ to blow the equation down. Now using $L_{h_{\lambda_k^{-1}}} \rightarrow L_f$ (i.e. any HS leaf is asymptotic to the corresponding minimising cone near infinity) and the fact that $L_f$ has smooth, uniformly bounded coefficients away from the origin, standard elliptic estimates apply and undoing the rescaling gives us the estimates up to near $s = \infty$.  
\end{proof}

\begin{cor}\label{psi11boundInfty}
    Let $\psi_{1,1} \colon [0, \infty) \rightarrow \mathbb{R}$ be the solution to $L_1\psi_{1,1} = \psi_{0,1}$ on $(0, \infty)$ given by Lemma \ref{lemma:inversion}. Then for all $R > 0$: \begin{equation}
        \|\psi_{1,1}\|_{C^{2, \alpha}_{2-\gamma_-}([R, \infty))} \lesssim_{p,q, \alpha, R} \|\psi_{1,1}\|_{C^0_{2-\gamma_-}([\frac{2R}{3}, \infty))} + \|\psi_{0,1}\|_{C^1([\frac{2R}{3}, \infty))} < \infty.
    \end{equation} In particular, for each $j = 0,1,2$, we can find some constant $C(p,q,\alpha,R) \in (0, \infty)$ such that: \begin{equation}
        |\psi_{1,1}^{(j)}(s)| \leqslant C(p,q,\alpha,R)s^{2-j-\gamma_-} \quad \text{ for all }\,\, s \in [R, \infty).
    \end{equation}
\end{cor}

We fix some $0 < s_2 < R < \infty$ to be determined later, which shall only depend on $p,q$.

\begin{lemma}[Global $C^2$ bound]\label{psi11boundGlobal}
    Let $\psi_{1,1} \colon [0, \infty) \rightarrow \mathbb{R}$ be the solution to $L_1\psi_{1,1} = \psi_{0,1}$ on $(0, \infty)$ given by: \begin{equation*}
        \psi_{1,1}(s) := \psi_{0,1}(s) \int_0^s \frac{1+h_1'(\sigma)^2}{\psi_{0,1}^2(\sigma)\rho_1(\sigma)} \left(\int_0^{\sigma} \psi_{0,1}^2(\varsigma)\, d\mu_1(\varsigma) \right) d\mathcal{L}^1(\sigma).
    \end{equation*} Then there exists some constant $C(p,q) \in (0, \infty)$ such that for each $j=0,1,2$: \begin{equation}
        |\psi_{1,1}^{(j)}(s)| \leqslant C(p,q, \alpha)s^{2-j}(1+s)^{-\gamma_-} \quad \text{ for all }\,\, s \in [0, \infty).
    \end{equation} In particular, setting $\phi_{2, \varrho}(s) := \frac{\widetilde{c}_{1,1}}{\varrho^{1+\gamma_-}}\varrho^3\psi_{1,1}(\frac{s}{\varrho})$, we can deduce for each fixed $j = 0,1,2$: \begin{equation}
        |\phi_{2, \varrho}^{(j)}(s)| \leqslant C(p,q, \alpha)s^{2-j}(\varrho + s)^{-\gamma_-} \quad \text{ for all }\,\, s \in [0, \infty).
    \end{equation}
\end{lemma}

\begin{proof}
    The first part follows from an interpolation argument. Indeed, note from the estimate near the origin in Corollary \ref{psi11boundOrigin}: \begin{equation*}
        |\psi_{1,1}^{(j)}(s)| \leqslant \|\psi_{1,1}\|_{C^{2, \alpha}_{2, \gamma_-}([0, s_2])}s^{2-j}(1+s)^{-\gamma_-} \lesssim_{p,q,s_2} s^{2-j}(1+s)^{-\gamma_-} \quad \text{ for all }\,\, s \in [0, s_2] \,\text{ and each }\, j = 0,1,2.
    \end{equation*} Near spatial infinity, i.e. for $s \geqslant R$, we can deduce using Corollary \ref{psi11boundInfty} and $1+s \sim s$ near $s = \infty$: \begin{equation*}
       \begin{split}
            |\psi_{1,1}^{(j)}(s)| & \leqslant \|\psi_{1,1}\|_{C^{2, \alpha}_{2-\gamma_-}([R, \infty))}s^{2-j-\gamma_-} = \|\psi_{1,1}\|_{C^{2, \alpha}_{2-\gamma_-}([R, \infty))}s^{2-j} \left(1+\frac{1}{s}\right)^{\gamma_-}(1+s)^{-\gamma_-} \\
            & \leqslant \|\psi_{1,1}\|_{C^{2, \alpha}_{2-\gamma_-}([R, \infty))}s^{2-j} \underbrace{\left(1+\frac{1}{R}\right)^{\gamma_-}}_{< \infty} (1+s)^{-\gamma_-} \lesssim_{p,q} s^{2-j}(1+s)^{-\gamma_-} \quad \text{ for all }\,\, s \geqslant R.
       \end{split}
    \end{equation*} Since $s \mapsto s^{2-j}(1+s)^{-\gamma_-}$ is a smooth mapping for each $j = 0,1,2$, this is uniformly bounded from above and below on the compact subset $[s_2/2, 2R]$. In particular, we can conclude the global $C^2$ bound on $\psi_{1,1}$ using its smoothness over $(0, \infty)$. Now the second part follows from a rescaling argument: \begin{equation*}
        |\phi_{2, \varrho}^{(j)}(s)| = \frac{|\widetilde{c}_{1,1}|}{\varrho^{1+\gamma_-}}\varrho^{3-j}|\psi_{1,1}^{(j)}(s/\varrho)| \lesssim_{p,q} \varrho^{2-j-\gamma_-} (s/\varrho)^{2-j})\left(1+\frac{s}{\varrho}\right)^{-\gamma_-}  = s^{2-j}(\varrho+s)^{-\gamma_-} \quad \text{ for all }\,\, s \in [0, \infty),
    \end{equation*} where we have used the global $C^2$ bound for the scale-$1$ case as derived above.
\end{proof}
\begin{rmk}[Global $C^3$ bound]\label{rmk:globalC3psi11}
    We will also need third order information on our approximate second eigenmode. Notice from (\ref{psi11AsympExpansion}), we have: \begin{equation*}
        \psi_{1,1}'''(s) = \mathcal{O}(s) \text{ near } s = 0 \quad \text{and} \quad \psi_{1,1}'''(s) = \mathcal{O}(s^{-(1+\gamma_-)})  \text{ near } s=\infty.
    \end{equation*} An interpolation argument gives us $|\psi_{1,1}'''(s)| \lesssim s(1+s)^{-(2+\gamma_-)}$ for all $s \geqslant 0$. Now scaling with an arbitrary $\varrho > 0$ gives: \begin{equation}
        |\phi_{2, \varrho}'''(s)| = \varrho^{-(1+\gamma_-)}|\psi_{1,1}'''(s/\varrho)| \lesssim_{p,q} \frac{1}{\varrho^{1+\gamma_-}}\frac{s}{\varrho}(1+s/\varrho)^{-(2+\gamma_-)} = s(\varrho + s)^{-(2+\gamma_-)} \leqslant (\varrho+s)^{-(1+\gamma_-)}.
    \end{equation}
\end{rmk}

\subsubsection{Non-linear error along the second unstable eigenmode}\label{section:ErrorEstImproved}

\begin{lemma}\label{lemma:NonLinearError2}
    Let $\varrho = \varrho(\tau)$ and $a_2 = a_2(\tau)$ satisfy Assumption \ref{asumpn:TimeParameter}. Then for all $s \in (0, \infty)$: \begin{equation}
        \left( \frac{\partial}{\partial \tau} - \mathscr{L}_{h_{\varrho(\tau)}}(s) \right)\left( a_2(\tau)\phi_{2, \varrho(\tau)} \right) = \widetilde{c}_{1,1}(1+\gamma_-)a_2(\tau)\phi_{1, \varrho(\tau)} + \left(\frac{\Dot{a}_2(\tau)}{a_2(\tau)} + \lambda_2\right)a_2(\tau)\phi_{2, \varrho(\tau)} + F_2(s, \tau),
    \end{equation} where we denote by $F_2 = F_2^{\varrho, a_2}$ the following function: \begin{equation}
         \begin{split}
            F_2^{\varrho, a_2}(s, \tau) & := \left((2-\gamma_-)\frac{\Dot{\varrho}(\tau)}{\varrho(\tau)} - \frac{1}{2} - \lambda_2\right)a_2(\tau)\phi_{2, \varrho(\tau)} + \left(\frac{s+h_{\varrho(\tau)}'h_{\varrho(\tau)}}{2(1+(h_{\varrho(\tau)}')^2)} - \frac{\Dot{\varrho}(\tau)}{\varrho(\tau)}s\right)a_2(\tau)\phi_{2, \varrho(\tau)}' \\
            & = \widetilde{c}_{1,1}\frac{a_2(\tau)}{\varrho(\tau)^{1+\gamma_-}}\varrho^3(\tau)\left((2-\gamma_-)\frac{\Dot{\varrho}(\tau)}{\varrho(\tau)} - \frac{1}{2} - \lambda_2\right)\psi_{1,1}\left(\frac{s}{\varrho(\tau)}\right) \\
            & \qquad + \widetilde{c}_{1,1}\frac{a_2(\tau)}{\varrho(\tau)^{1+\gamma_-}}\varrho^3(\tau)\left(\frac{1}{1+h_1'(\frac{s}{\varrho(\tau)})^2}\left(\frac{s/\varrho(\tau)}{2} + \frac{h_1'(\frac{s}{\varrho(\tau)})h_1(\frac{s}{\varrho(\tau)})}{2}\right) - \frac{\Dot{\varrho}(\tau)}{\varrho(\tau)}\frac{s}{\varrho(\tau)} \right)\psi_{1,1}'\left(\frac{s}{\varrho(\tau)}\right).
        \end{split}
    \end{equation} Moreover, $F_2$ satisfies $|F_2(s, \tau)| \lesssim_{p,q} \varrho^2(\tau)a_2(\tau)s^2(\varrho(\tau)+s)^{-(2+\gamma_-)}$ for all $(s, \tau) \in [0, \infty) \times (-\infty, \tau_0]$.
\end{lemma}

\begin{proof}
    This is a straight-forward computation using Lemma \ref{lemma:parabolicScaling}. Indeed, we have:
    \begin{equation*}
        \begin{split}
            \left( \frac{\partial}{\partial \tau} - \mathscr{L}_{h_{\varrho(\tau)}} \right)\left(a_2(\tau)\phi_{2, \varrho(\tau)}\right) & = \left(\frac{\Dot{a}_2(\tau)}{a_2(\tau)} - (1+\gamma_-)\frac{\Dot{\varrho}(\tau)}{\varrho(\tau)}\right)a_2(\tau)\phi_{2, \varrho(\tau)} \\
            & \qquad + \widetilde{c}_{1,1}\frac{a_2(\tau)}{\varrho(\tau)^{1+\gamma_-}}\left(\frac{\partial}{\partial \tau} - \mathscr{L}_{h_{\varrho(\tau)}}\right)\left(\varrho(\tau)^3\psi_{1,1}\left(\frac{s}{\varrho(\tau)}\right)\right) \\
            & = \left(\frac{\Dot{a}_2(\tau)}{a_2(\tau)} - (1+\gamma_-)\frac{\Dot{\varrho}(\tau)}{\varrho(\tau)}\right)a_2(\tau)\phi_{2, \varrho(\tau)} - \widetilde{c}_{1,1}\frac{a_2(\tau)}{\varrho(\tau)^{1+\gamma_-}}\varrho(\tau)(L_1\psi_{1,1})\left(\frac{s}{\varrho(\tau)}\right) \\
            & \qquad + \widetilde{c}_{1,1}\frac{a_2(\tau)}{\varrho(\tau)}\varrho^3(\tau)\left(B_{0,3}\psi_{1,1}\left(\frac{s}{\varrho(\tau)}\right) + B_1\left(\frac{s}{\varrho(\tau)}\right)\psi_{1,1}'\left(\frac{s}{\varrho(\tau)}\right)\right) \\
            & = \left(\frac{\Dot{a}_2(\tau)}{a_2(\tau)} + \lambda_2\right)a_2(\tau)\phi_{2, \varrho(\tau)} + \frac{C_2}{C_{1,1}}(1+\gamma_-)a_2(\tau)\phi_{1,\varrho(\tau)} + F_2^{\varrho(\tau), a_2(\tau)}(s, \tau).
        \end{split}
    \end{equation*}
    \begin{claim}\label{claim7.1}
        Let $F_2^{1, \varrho}(s, \tau) := ((2-\gamma_-)\frac{\Dot{\varrho}(\tau)}{\varrho(\tau)} - \frac{1}{2} - \lambda_2)\psi_{1,1}(s) + (\frac{s+h_1'h_1}{2(1+(h_1')^2)} - \frac{\Dot{\varrho}(\tau)}{\varrho(\tau)}s)\psi_{1,1}'(s)$. Then: \begin{equation}
            |F_2^{1, \varrho}(s, \tau)| \lesssim s^2(1+s)^{-(2+\gamma_-)} \quad \text{ for all }\,\, (s, \tau) \in [0, \infty) \times (-\infty, \tau_0].
        \end{equation}
    \end{claim}
    \begin{proof}[Proof of Claim]
        Indeed, recall first that $\psi_{1,1}(s) \sim s^2$ near the origin, which propagates to higher order derivatives. Again using (\ref{eqn:9.235}), we can deduce $B_1(s) \sim s$ near the origin and therefore: \begin{equation*}
            |F_2^{1, \varrho}(s, \tau)| = \left|\left((2-\gamma_-)\frac{\Dot{\varrho}(\tau)}{\varrho(\tau)} - \frac{1}{2} - \lambda_2\right)\psi_{1,1}(s) + B_1(s)\psi_{1,1}'(s)\right| \lesssim |\psi_{1,1}(s)| + s|\psi_{1,1}'(s)| \lesssim s^2 \quad \text{ near }\,\, s=0.
        \end{equation*} Using (\ref{eqn:9.236}), we can see the leading order term vanishes near infinity: \begin{equation*}
            \begin{split}
                F_2^{1, \varrho}(s, \tau) & = \left((2-\gamma_-)\frac{\Dot{\varrho}(\tau)}{\varrho(\tau)} - \frac{1}{2} - \lambda_2\right)\left(C_{1,1}s^{2-\gamma_-} + \mathcal{O}(s^{-\gamma_-})\right) \\
                & \qquad + \left(\left(\frac{1}{2} - \frac{\Dot{\varrho}(\tau)}{\varrho(\tau)}\right)s + \mathcal{O}(s^{-(1+\gamma_-)})\right)((2-\gamma_-)C_{1,1}s^{1-\gamma_-} + \mathcal{O}(s^{-1-\gamma_-})) \\
                & = \left(\frac{2-\gamma_-}{2} - \frac{1}{2} - \lambda_2\right)C_{1,1}s^{2-\gamma_-} + \mathcal{O}(s^{-\gamma_-}) = \mathcal{O}(s^{-\gamma_-}),
            \end{split}
        \end{equation*} where the last line follows since $\lambda_2 = \frac{-1}{2}(1+\gamma_-) + 2-1 = \frac{1-\gamma_-}{2}$. Now the global $C^0$ bound follows from interpolation.
    \end{proof} \noindent Notice $F_2^{\varrho, a_2}(s) = \widetilde{c}_{1,1}\frac{a_2(\tau)}{\varrho(\tau)^{1+\gamma_-}}F_2^{1, \varrho}(\frac{s}{\varrho(\tau)}, \tau)$. Then scaling the above global $C^0$ bound gives us: \begin{equation*}
        |F_2^{\varrho, a_2}(s)| \lesssim \frac{a_2(\tau)}{\varrho(\tau)^{1+\gamma_-}}\varrho^3(\tau)(s/\varrho(\tau))^2(1+s/\varrho(\tau))^{-(2+\gamma_-)} = a_2(\tau)\varrho^2(\tau)s^2(\varrho(\tau)+s)^{-(2+\gamma_-)},
    \end{equation*} which holds for all $s \in [0, \infty)$. Thus we obtain a time decay of order $\mathcal{O}(\varrho^2(\tau)a_2(\tau)) = \mathcal{O}(\varrho_0(\tau)^{3+\gamma_-})$.
\end{proof}

Heuristically, the dynamics of the rescaled flow should be dominated by its asymptotic cone, which suggests a gluing ansatz with the true growing mode $\overline{\varphi}$ over the cone as follows.

\vspace{.3em}

Fix some smooth cut-off function $\eta \colon [0,\infty) \rightarrow [0,1]$ which satisfies: \begin{equation*}
    \eta \equiv 1 \text{ on }\,\, [0, 1]; \quad \operatorname{supp} \eta \subset [0,2]; \quad \eta' \leqslant 0 \,\, \text{ everywhere on }\,\, [0, \infty).
\end{equation*} For some $\delta \in (0, \gamma_-(n) - 1)$, we set $\eta_{\varrho(\tau)^{-\delta}}(s) := \eta(s/\varrho(\tau)^{-\delta})$. We often abuse the notation and write $\eta = \eta_{\varrho(\tau)^{-\delta}}$ in short whenever $\varrho = \varrho(\tau)$ is fixed. Now given $\varrho = \varrho(\tau)$ and $a_2 = a_2(\tau)$ satisfying Assumption \ref{asumpn:TimeParameter}, we consider a gluing of $a_2(\tau)\phi_{2, \varrho(\tau)}$ with the true growing mode $e^{-\lambda_2\tau}\overline{\varphi}_2$ with the associated time decay: \begin{equation}\label{eqn:Phi2AnsatzGluingMode}
    \Phi_2^{\varrho, a_2}(s, \tau) := a_2(\tau)\eta_{\varrho(\tau)^{-\delta}}(s)\phi_{2, \varrho(\tau)}(s) + (1-\eta_{\varrho(\tau)^{-\delta}}(s))e^{-\lambda_2\tau}\overline{\varphi}_2.
\end{equation}

\begin{rmk}
    Given the improvement of time decay of $F_2^{\varrho, a_2}$ as given in Lemma \ref{lemma:NonLinearError2}, one would hope to work directly with $\varphi_i$-smoothings $\phi_{1,\varrho(\tau)}$ and $\phi_{2, \varrho(\tau)}$. However, in order to guarantee that the lower-order perturbation $u = u(\cdot, \tau)$ lies in the stable $\mathscr{L}_f$-eigenspaces, we need to introduce a non-local correction term, which is spanned by smoothings of $\varphi_1$ and $\overline{\varphi}_2$. Our weighted Schauder theory then requires these $\varphi_i$-smoothings to have the same asymptotic behaviour near infinity. Thus we will work with $\phi_{1, \varrho(\tau)}$ and $\eta\phi_{2, \varrho(\tau)}$ to guarantee orthogonality to the unstable spaces. On the other hand, we need the above gluing construction such that the second unstable mode dominates.
\end{rmk}

Notice from a straight-forward computation, we have: \begin{equation}\label{eqn:Phi2GluingModeDerivatives}
    \begin{split}
        \partial_s\Phi_2^{\varrho, a_2} & = a_2(\tau)\eta\phi_{2, \varrho(\tau)}' + (1-\eta)e^{-\lambda_2\tau}\overline{\varphi}_2' + \frac{\eta'}{\varrho(\tau)^{-\delta}}\left(a_2(\tau)\phi_{2, \varrho(\tau)} - e^{-\lambda_2\tau}\overline{\varphi}_2)\right); \\
        \partial_s^2\Phi_2^{\varrho, a_2} & = a_2(\tau)\eta\phi_{2,\varrho(\tau)}'' + (1-\eta)e^{-\lambda_2\tau}\overline{\varphi}_2'' + \frac{2\eta'}{\varrho(\tau)^{-\delta}}(a_2(\tau)\phi_{2, \varrho(\tau)}' - e^{-\lambda_2\tau}\overline{\varphi}_2') + \frac{\eta''}{\varrho(\tau)^{-2\delta}}(a_2(\tau)\phi_{2,\varrho(\tau)} - e^{-\lambda_2\tau}\overline{\varphi}_2) \\
        \frac{\partial \Phi_2^{\varrho, a_2}}{\partial \tau} & = \Dot{a}_2(\tau)\eta\phi_{2, \varrho(\tau)} -\lambda_2 (1-\eta)e^{-\lambda_2\tau}\overline{\varphi}_2 + a_2(\tau)\frac{\partial \phi_{2, \varrho(\tau)}}{\partial \tau} + \frac{\delta \Dot{\varrho}(\tau)}{\varrho(\tau)}\frac{s}{\varrho(\tau)^{-\delta}}\left(a_2(\tau)\phi_{2, \varrho(\tau)} - e^{-\lambda_2\tau}\overline{\varphi}_2\right).
    \end{split}
\end{equation}

\begin{lemma}[Evolution of $\Phi_2$]
    Let $\varrho = \varrho(\tau)$ and $a_2 = a_2(\tau)$ satisfy Assumption \ref{asumpn:TimeParameter}. Then we have: \begin{equation}
        \begin{split}
            \left(\frac{\partial}{\partial \tau} - \mathscr{L}_{h_{\varrho(\tau)}}\right)\Phi_2^{\varrho, a_2} & = \frac{C_2}{C_{1,1}}(1+\gamma_-)a_2(\tau)\phi_{1,\varrho(\tau)} + \left(\frac{\Dot{a}_2(\tau)}{a_2(\tau)} + \lambda_2\right)a_2(\tau)\eta\phi_{2, \varrho(\tau)} \\
            & \qquad + (1-\eta)\left(\frac{\partial}{\partial \tau} - \mathscr{L}_{f_{\mathbf{C}_{p,q}}}\right)(e^{-\lambda_2\tau}\overline{\varphi_2}) - (1-\eta)e^{-\lambda_2\tau}\left(\mathscr{L}_{h_{\varrho(\tau)}} - \mathscr{L}_{f_{\mathbf{C}_{p,q}}}\right) \overline{\varphi}_2 \\
            & \qquad + \eta F_2^{\varrho, a_2}(s, \tau) - \frac{C_2}{C_{1,1}}(1+\gamma_-)a_2(\tau)(1-\eta)\phi_{1,\varrho(\tau)} + \mathcal{E}_{com}^{\varrho, a_2}(s, \tau),
        \end{split}
    \end{equation} where $F_2^{\varrho, a_2}$ is given as in Lemma \ref{lemma:NonLinearError2} and we denote the commutator error by: \begin{equation}\label{eqn:commutatorErr}
        \begin{split}
            \mathcal{E}_{com}^{\varrho, a_2}(s, \tau) & := \left(\delta \frac{\Dot{\varrho}(\tau)}{\varrho(\tau)}\frac{s}{\varrho(\tau)^{-\delta}} + \frac{1}{\varrho(\tau)^{-\delta}}\frac{s+h_{\varrho(\tau)}' h_{\varrho(\tau)}}{2(1+(h_{\varrho(\tau)}')^2)}\right)\eta'\left( a_2(\tau)\phi_{2, \varrho(\tau)} - e^{-\lambda_2\tau}\overline{\varphi}_2\right) \\
            & \qquad + \frac{2}{1+(h_{\varrho(\tau)}')^2}\frac{\eta'}{\varrho(\tau)^{-\delta}}\left( e^{-\lambda_2\tau}\overline{\varphi}_2' - a_2(\tau)\phi_{2, \varrho(\tau)}' \right) \\
            & \qquad + \left(\frac{1}{1+(h_{\varrho(\tau)}')^2}\frac{\eta''}{\varrho(\tau)^{-2\delta}} + \left(\frac{p-1}{s} - \frac{2h_{\varrho(\tau)}''h_{\varrho(\tau)}'}{(1+(h_{\varrho(\tau)}')^2)^2}\right) \frac{\eta'}{\varrho(\tau)^{-\delta}} \right)\left(e^{-\lambda_2\tau}\overline{\varphi}_2 - a_2(\tau)\phi_{2, \varrho(\tau)} \right).
        \end{split}
    \end{equation}
\end{lemma}
\begin{proof}
    This follows from a straight-forward but tedious computation using the above.
\end{proof}
\section{Linearisation at time-varying non-critical profiles and $L^2$ existence theory}\label{section:L2theory}

Recall that for a fixed pair of parameters $(\varrho, a_2)$ satisfying Assumption \ref{asumpn:TimeParameter}, we solve for the lower-order component of the full flow, which should correspond to perturbation along the stable eigenmodes. We derive the linearisation of the rescaled flow equation \ref{eqn:RMCFpq} at the HS profile $h_{\varrho(\tau)}$ with a \textit{non-local orthogonality correction term}. The solution to the resulting non-local equation is guaranteed to be orthogonal to the unstable $\mathscr{L}_f$-eigenspaces whenever we can project away the unstable components of the non-linear error. The main goal of this section is to derive an existence theory for the non-local linear equation via a priori estimates.  Throughout the section, we fix some parameter pair $(\varrho, a_2)$ satisfying Assumption \ref{asumpn:TimeParameter}.

\subsection{Evolution equations near varying Hardt-Simon leaves and orthogonality conditions}

Using the definition of $\phi_{1, \varrho(\tau)}$, $\Phi_2^{\varrho, a_2}$ and minimality of $h_{\varrho(\tau)}$, under the ansatz (\ref{eqn:RMCFAnsatzRhoA2}), we obtain using the linearised rescaled mean curvature (\ref{eqn:DriftStabilityOperators}) at $h_{\varrho(\tau)}$: \begin{equation}\label{eqn:localLinRMCFHSRho}
    \left(\frac{\partial}{\partial \tau} - \mathscr{L}_{h_{\varrho(\tau)}}\right)u = \mathscr{E}_{\tau}^{\varrho, a_2}(u) := \mathscr{Q}_{\tau}^{\varrho, a_2}(\widetilde{u}) - \overline{c}_0\left((1+\gamma_-)\frac{\Dot{\varrho}(\tau)}{\varrho(\tau)} + \lambda_1\right)\varrho(\tau)^{1+\gamma_-}\phi_{1,\varrho(\tau)} - \left(\frac{\partial}{\partial \tau} - \mathscr{L}_{h_{\varrho(\tau)}} \right)\Phi_2^{\varrho, a_2},
\end{equation} where we write $\overline{c}_0 = C_h/C_1 \in (0, \infty)$, $\widetilde{u}(\cdot, \tau) := \Phi_2^{\varrho, a_2} + u(\cdot, \tau)$ and $\mathscr{Q}_{\tau}^{\varrho, a_2}(\widetilde{u}) := \mathscr{H}(h_{\varrho(\tau)} + \widetilde{u}(\cdot, \tau)) - \mathscr{H}(h_{\varrho(\tau)}) - \mathscr{L}_{h_{\varrho(\tau)}}\widetilde{u}$. For convenience, we shall write $\mathscr{E}_{\tau}(\widetilde{u}) = \mathscr{E}_{\tau}^{\varrho, a_2}(\widetilde{u})$, $\mathscr{Q}_{\tau}(\widetilde{u}) = \mathscr{Q}_{\tau}^{\varrho, a_2}(\widetilde{u})$ and $\Phi_2 = \Phi_2^{\varrho, a_2}$.

We develop a linear theory associated to the parabolic operator $\frac{\partial}{\partial \tau} - \mathscr{L}_{h_{\varrho(\tau)}}$. The inhomogeneity in (\ref{eqn:localLinRMCFHSRho}) is given by $g = \mathscr{E}_{\tau}(u)$, which consists of a term non-linear in $u$ and terms depending only on the unstable eigenmodes and parameters $(\varrho, a_2)$. Under the ansatz (\ref{eqn:RMCFAnsatzRhoA2}), the contribution along the unstable modes should only come from the HS profile and the approximate growing mode $\Phi_2$, whereas $u = u(\cdot, \tau)$ should be a purely stable component. To this end, we would like to impose the following orthogonality condition: \begin{equation}\label{eqn:OGcondition12}
    u(\cdot, \tau) \perp_{L^2(\mu_f)} \, \varphi_i \,\,\text{ for }\,\, i = 1,2 \quad \text{ for a.e. }\,\, \tau \leqslant \tau_0,
\end{equation} which needs to be preserved by the associated solution operator for our fixed point argument. Due to the time dependence of the linear operator $\mathscr{L}_{h_{\varrho(\tau)}}$, we need to add a non-local correction term $C_{\varrho(\tau)}(u)$, which would allow us to manually remove the unstable components in the solution. More precisely, we consider the following linear equation: \begin{equation}\label{eqn9.4}
    \frac{\partial u}{\partial \tau} = \mathscr{L}_{h_{\varrho(\tau)}}u + \left( g - C_{\varrho(\tau)}(u) \right) \quad \text{ on }\,\, (0, \infty) \times (-\infty, \tau_0),
\end{equation} where we assume $g(\cdot, \tau) \perp_{L^2(\mu_f)} \varphi_1, \varphi_2$. Here, it is more convenient to consider an approximation by the cone operator: \begin{equation}\label{eqn9.4cone}
    \left(\frac{\partial}{\partial \tau} - \mathscr{L}_f \right)u = \left( \mathscr{L}_{h_{\varrho(\tau)}} - \mathscr{L}_f \right)u + \left( g - C_{\varrho(\tau)}(u) \right).
\end{equation} Using the spectral properties of $\mathscr{L}_f$ (i.e. existence of $L^2(\mu_f)$-orthonormal eigenbasis), standard parabolic theory implies that a solution takes the form $u(\cdot, \tau) = \sum_{i \in \mathbb{N}} u_i(\tau)\varphi_i$. Thus the preservation of (\ref{eqn:OGcondition12}) by the solution reduces to $u_1(\tau) = u_2(\tau) = 0$ for a.e. $\tau \leqslant \tau_0$. We assume that the correction term is spanned by our $\varphi_i$-smoothings as constructed in Section \ref{section:gluing}: \begin{equation}\label{eqn9.8}
    C_{\varrho(\tau)}(u) = d_1^{\varrho}(u, \tau) \phi_{1, \varrho(\tau)} + d_2^{\varrho}(u, \tau) \eta_{\varrho(\tau)^{-\delta}}\phi_{2,\varrho(\tau)} = d_2(u, \tau)\phi_{1, \varrho(\tau)} + d_2(u, \tau)\eta\phi_{2, \varrho(\tau)}
\end{equation} where $\eta = \eta_{\varrho(\tau)^{-\delta}}$ for some $\delta \ll 1$ for some $\delta \ll 1$ to be chosen later.
We will now show that one can choose $d_i^{\varrho}(u, \tau)$ such that any strong $L^2$ solution to (\ref{eqn9.4cone}) satisfies (\ref{eqn:OGcondition12}) whenever the forcing term $g$ does.

\begin{defn}[Parabolic Gaussian Sobolev spaces over HS-leaves]\label{defn:SobolevNorms}
    Let $\delta' \in (0, -\lambda_2)$ and $I \subseteq (-\infty, \tau_0]$ an interval with $\tau_0 \ll -1$. We can similarly define, for some $\varrho = \varrho(\tau)$ satisfying Assumption \ref{asumpn:TimeParameter}, the weighted parabolic Sobolev spaces over evolving Hardt-Simon leaves on $(0, \infty) \times I$ as follows: \begin{equation}
        \begin{split}
            L^2_{\delta', I}H^k(\mu_h) & := \left\{ u \colon (0, \infty) \times (T, \tau_0) \rightarrow \mathbb{R} \mid \int_I e^{-2\delta'\tau}\|u(\cdot, \tau)\|_{H^k(\mu_{h_{\varrho(\tau)}})}^2\, d\tau < \infty \right\}; \\
            H^1_{\delta', I}L^2(\mu_h) & := \left\{ u \in L^2_{\delta'}L^2(\mu_h) \mid \int_I e^{-2\delta'\tau} \left\|\frac{\partial u}{\partial \tau}(\cdot, \tau)\right\|_{L^2(\mu_{h_{\varrho(\tau)}})}^2 \, d\tau < \infty \right\}.
        \end{split}
    \end{equation} The corresponding weighted parabolic Sobolev norms over $(0, \infty) \times I$ are given by: \begin{equation}
        \begin{split}
            \|u\|_{L^2_{\delta', I}H^k(\mu_h)}^2 & := \int_I e^{-2\delta'\tau}\|u(\cdot, \tau)\|_{H^k(\mu_{h_{\varrho(\tau)}})}^2\, d\tau = \sum_{j \leqslant k} \|D^j_su\|_{L^2_{\delta', I}L^2(\mu_{h_{\varrho(\tau)}})}^2; \\
            \|u\|_{H^1_{\delta', I}L^2(\mu_h)} & := \int_I e^{-2\delta'\tau}\left( \|u(\cdot, \tau)\|_{L^2(\mu_h)}^2 + \left\|\frac{\partial u}{\partial \tau}\right\|_{L^2(\mu_h)}^2 \right)\, d\tau.
        \end{split}
    \end{equation} where for convenience we write $L^2_{\delta', I}L^2(\mu_h) = L^2_{\delta', I}H^0(\mu_h)$ and $\|\cdot\|_{L^2_{\delta', I}L^2(\mu_h)} = \|\cdot\|_{L^2_{\delta', I}H^0(\mu_h)}$. If $I = (-\infty, \tau_0]$, we will omit $I$ everywhere for simplicity and write $L^2_{\delta'}H^k(\mu_h) = L^2_{\delta', (-\infty, \tau_0]}H^k(\mu_h)$ and $\|\cdot\|_{L^2_{\delta'}H^k(\mu_h)} = \|\cdot\|_{L^2_{\delta', (-\infty, \tau_0]}H^k(\mu_h)}$.
\end{defn}

We will need the following auxiliary embedding to make sense of the orthogonality condition (\ref{eqn:OGcondition12}).

\begin{lemma} 
    Let $\varrho \in (0, \infty)$ be arbitrary. Then there exists some uniform constant $C(p,q) \in (0, \infty)$ such that: \begin{equation}\label{eqn9.22}
        \left|\frac{W_f(s)}{W_{h_{\varrho}}(s)} \right| \leqslant C(p,q)e^{\frac{\varrho^2}{4}} < \infty \quad \text{ for all }\,\, s \in [0, \infty),
    \end{equation} where $W_f(s) = \frac{s^{p-1}f(s)^{q-1}}{1+f'(s)^2}e^{-\frac{s^2+f(s)^2}{4}}$ is as given in Section \ref{section:variation} and similarly for $W_{h_{\varrho}}$. In particular, we can see $L^2(\mu_{h_{\varrho}}) \hookrightarrow L^2(\mu_f)$ uniformly in $\varrho \in (0, \infty)$. Moreover, the density functions $W_{h_{\varrho}}$ and $W_f$ are uniformly comparable away from the origin. More precisely, for any fixed $\mathfrak{s} > 0$: \begin{equation}\label{eqn:ConeHSRhoDensityComparisonII}
        \left|\frac{W_{h_{\varrho}}(s)}{W_f(s)}\right| \lesssim_{p,q} \left(1 + \frac{\varrho}{\mathfrak{s}}\right)^{q-1}\max\{1, e^{\varrho^2/4}\} < \infty \quad \text{ for all }\,\, s \in [\mathfrak{s}, \infty).
    \end{equation}
\end{lemma}
\begin{proof}
    This follows from the definition and the asymptotics of $h_{\varrho}$. Indeed, by the global profile bounds (\ref{eqn:5.23}) and (\ref{eqn5.18}): \begin{equation*}
        \begin{split}
            \frac{W_f(s)}{W_{h_{\varrho}}(s)} & = \frac{\frac{(f')^{q-1}}{\sqrt{1 + (f')^2}}s^{n-1}e^{-\frac{s^2 + f(s)^2}{4}}}{\frac{1}{\sqrt{1 + (h_{\varrho}')^2}}s^{p-1} h_{\varrho}(s)^{q-1} e^{-\frac{s^2 + h_{\varrho}(s)^2}{4}}} \lesssim_{p,q} \sqrt{\frac{1 + (h_{\varrho}')^2}{1 + (f')^2}} \left( \frac{s}{h_{\varrho}(s)} \right)^{q-1}e^{-\frac{f(s)^2 - h_{\varrho}(s)^2}{4}} \\
            & \lesssim_{p,q} \left(\frac{s}{\varrho + s}\right)^{q-1}\exp\left(\frac{(|h_{\varrho}| + |f(s)|)|h_{\varrho}-f(s)|}{4}\right) \lesssim_{p,q} \exp\left(\frac{\varrho^{1+\gamma_-}(\varrho+s)^{1-\gamma_-}}{4}\right) \leqslant e^{\varrho^2/4} < \infty.
        \end{split}
    \end{equation*} Now fixing some $s^* > 0$, we can see again using (\ref{eqn:5.23}): \begin{equation*}
        \begin{split}
            \frac{W_{h_{\varrho}}(s)}{W_f(s)} & = \sqrt{\frac{1+(f')^2}{1+(h')^2}} \left(\frac{h_{\varrho}(s)}{f(s)}\right)^{q-1} e^{-\frac{h_{\varrho}(s)^2 - f(s)^2}{4}} \\
            & \lesssim_{p,q} \left(\frac{\varrho + s}{s}\right)^{q-1}e^{\frac{f(s)^2-h_{\varrho}(s)^2}{4}} \leqslant \left(1 + \frac{\varrho}{\mathfrak{s}}\right)^{q-1}\max\{1, e^{\varrho^2/4}\} <\infty,
        \end{split}
    \end{equation*} which holds for all $s \geqslant \mathfrak{s} > 0$. This gives us the required boundedness for the density ratio.
\end{proof}

For simplicity, we will often suppress the fact that we are working with the inner product on $L^2(\mu_f)$ and write $\langle \cdot, \cdot \rangle = \langle \cdot, \cdot \rangle_{L^2(\mu_f)}$. In what follows, we will often use the abbreviation $h^{(j)} = h_{\varrho(\tau)}^{(j)}$ for $j = 0,1,2$ whenever the scale of our Hardt-Simon leaf is clear. We first establish estimates for the smoothings of $\mathscr{L}_f$-eigenfunctions on the $L^2$ level.

\begin{lemma}[$L^2$ estimates for $\varphi_1$-smoothing]\label{lemma:phi1L2estimate}
    Let $\varrho \in (0, \infty)$. Then we obtain decay estimates for $\phi_{1,\varrho}$: \begin{equation}\label{eqn:phi1decay}
        \left\|h_{\varrho} - sh_{\varrho}'\right\|_{L^2(\mu_{h_{\varrho}})} \lesssim_{p,q} \varrho^{1+\gamma_-} \quad \text{ and }\quad \|\phi_{1,\varrho}\|_{L^2(\mu_{h_{\varrho}})} = \mathcal{O}(1).
    \end{equation} Moreover, there exists some $\tau_0 \ll -1$ such that the following estimates hold whenever $\tau \leqslant \tau_0$: \begin{equation}
      \frac{35}{72} \leqslant |\langle \phi_{1,\varrho(\tau)}, \varphi_1 \rangle_{L^2(\mu_f)}| \leqslant \mathcal{O}(1) 
       \quad \text{ and } \quad |\langle \phi_{1, \varrho(\tau)}, \varphi_2 \rangle_{L^2(\mu_f)}| \leqslant \mathcal{O}(\varrho(\tau_0)).
    \end{equation}
\end{lemma}
\begin{proof} 
    Let $N_1 + N_2 = p-1$ with $N_1 = p-1 - (2\gamma_- - (q-1)) = n-1-2\gamma_-(n) > 2 > 0$. Now (\ref{eqn:5.23}) gives: \begin{equation*}
        \begin{split}
            \|h_{\varrho} - sh_{\varrho}'\|_{L^2(\mu_{h_{\varrho}})}^2 & = \int |h_{\varrho} - sh_{\varrho}'|^2\frac{s^{p-1}h_{\varrho}^{q-1}(s)}{\sqrt{1+h_{\varrho}'(s)^2}}e^{-\frac{s^2+h_{\varrho}^2(s)}{4}}d\mathcal{L}^1(s) \\
            & \lesssim_{p,q} \varrho^{2+2\gamma_-}\int \frac{s^{p-1}(\varrho + s)^{q-1}}{(\varrho + s)^{2\gamma_-}}e^{-\frac{s^2 + h_{\varrho(\tau)^2(s)}}{4}}d\mathcal{L}^1(s) \\ & \lesssim_{p,q} \varrho^{2+2\gamma_-} \int \underbrace{\left(\frac{s}{\varrho + s}\right)^{N_1}}_{\leqslant 1} s^{N_2} e^{-\frac{s^2+h_{\varrho}^2(s)}{4}}d\mathcal{L}^1(s) = \mathcal{O}(\varrho^{1+\gamma_-})^2,
        \end{split}
    \end{equation*}
    Using the Cauchy-Schwarz inequality, we can derive an upper bound for the $L^2(\mu_f)$-inner product with $\varphi_1$: \begin{equation*}
        \begin{split}
            |\langle \phi_{1, \varrho(\tau)}, \varphi_1 \rangle_{L^2(\mu_f)}| & \lesssim_{p,q} \frac{1}{\varrho(\tau)^{1+\gamma_-}}|\langle h_{\varrho(\tau)} - sh_{\varrho(\tau)}', \varphi_1 \rangle_{L^2(\mu_f)}| \leqslant \frac{1}{\varrho(\tau)^{1+\gamma_-}}\|h_{\varrho(\tau)} - sh_{\varrho(\tau)}\|_{L^2(\mu_f)}\underbrace{\|\varphi_1\|_{L^2(\mu_f)}}_{=1} \\
            & \lesssim_{p,q,n} \frac{1}{\varrho(\tau)^{1+\gamma_-}}\|h_{\varrho(\tau)} - sh_{\varrho(\tau)}\|_{L^2(\mu_{h_{\varrho(\tau)}})} \lesssim_{p,q} \frac{\mathcal{O}(\varrho(\tau)^{1+\gamma_-})}{\varrho(\tau)^{1+\gamma_-}} = \mathcal{O}(1).
        \end{split}
    \end{equation*} Now recall from (\ref{eqn:phi1RhoExpansionInfty}), we can deduce at each time $\tau \leqslant \tau_0$: \begin{equation*}
        \begin{split}
            \int |\varphi_1 - \phi_{1,\varrho(\tau)}|^2\, d\mu_f & \leqslant \int_0^{\varrho(\tau)s_3} (|\varphi_1|^2+ |\phi_{1, \varrho(\tau)}|^2)\, d\mu_f(s) + \int_{\varrho(\tau)s_3}^{\infty} |\varphi_1(s) - \phi_{1, \varrho(\tau)}(s)|^2\, d\mu_f(s) \\
            & \lesssim_{p,q} \int_0^{\varrho(\tau)s_3} \left(s^{-2\gamma_-} + (\varrho(\tau)+s)^{-2\gamma_-}\right)\, s^{n-1}d\mathcal{L}^1(s) + \int_{\varrho(\tau)s_3}^{\infty} \mathcal{O}(\varrho(\tau)^2s^{-2(1+\gamma_-)})\, d\mu_f(s) \\
            & \leqslant \int_0^{\varrho(\tau)s_3} s^{n-1-2\gamma_-}\, d\mathcal{L}^1(s) + \mathcal{O}(\varrho(\tau)^2)\underbrace{\int s^{-2(1+\gamma_-)}\, d\mu_f}_{< \infty} \lesssim_{p,q} \mathcal{O}(\varrho(\tau)^2),
        \end{split}
    \end{equation*} where the last line follows since $n-2\gamma_-(n) > 3 > 0$ whenever $n \geqslant 8$. Thus we can choose $\tau_0 \ll -1$ sufficiently small such that: \begin{equation*}
        \|\varphi_1 - \phi_{1, \varrho(\tau)}\|_{L^2(\mu_f)} \leqslant \min\left\{\frac{1}{6}, \frac{\overline{C}_{p,q}}{6} \right\} \quad \text{ for all }\,\, \tau \leqslant \tau_0.
    \end{equation*} Now using the polarisation identity, we can deduce a lower bound for the cross $L^2(\mu_f)$-inner product: \begin{equation*}
        \begin{split}
            \langle \phi_{1,\varrho(\tau)}, \varphi_1 \rangle_{L^2(\mu_f)} & = \frac{1}{2}\left( \|\phi_{1,\varrho(\tau)}\|_{L^2(\mu_f)}^2 + \|\varphi_1\|_{L^2(\mu_f)}^2 - \|\varphi_1 - \phi_{1,\varrho(\tau)}\|_{L^2(\mu_f)}^2 \right) \\
            & \geqslant \frac{1}{2}\left(1 - \|\varphi_1 - \phi_{1,\varrho(\tau)}\|_{L^2(\mu_f)}^2\right) \geqslant \frac{35}{72} > 0, 
        \end{split}
    \end{equation*} which holds for all $\tau \leqslant \tau_0$ with $\tau_0 \ll -1$ chosen specifically small as above. Now since $\varphi_1 \perp_{L^2(\mu_f)} \varphi_2$, we have: \begin{equation*}
        |\langle \phi_{1,\varrho(\tau)}, \varphi_2 \rangle_{L^2(\mu_f)}| = |\langle \phi_{1,\varrho(\tau)} - \varphi_1, \varphi_2 \rangle_{L^2(\mu_f)}| \leqslant \|\phi_{1,\varrho(\tau)} - \varphi_1\|_{L^2(\mu_f)} \|\varphi_2\|_{L^2(\mu_f)} = \mathcal{O}(\varrho(\tau)),
    \end{equation*} which can thus be made arbitrarily small by modifying our choice of $\tau_0 \ll -1$.
\end{proof}

Similarly, we can derive $L^2$ estimates for the smoothing $\phi_{2, \varrho(\tau)}$.

\begin{lemma}[$L^2$ estimates for $\varphi_2$-smoothing]\label{lemma:phi2L2estimate}
    Let $\tau \leqslant \tau_0$ be arbitrary. Then $\phi_{2, \varrho(\tau)} \in L^2(\mu_{h_{\varrho(\tau)}})$. Moreover, we have: \begin{equation}\label{eqn:phi2decay}
        \|\phi_{2,\varrho(\tau)}\|_{L^2(\mu_{h_{\varrho(\tau)}})} = \mathcal{O}(1); \quad |\langle \phi_{2, \varrho(\tau)}, \varphi_1 \rangle_{L^2(\mu_f)}| = \mathcal{O}(1); \quad \frac{1}{5} \leqslant \langle \phi_{2, \varrho(\tau)}, \varphi_2 \rangle_{L^2(\mu_f)} = \mathcal{O}(1).
    \end{equation}
\end{lemma}
\begin{proof}
    The square-integrability of $\phi_{2, \varrho(\tau)}$ follows from its smoothness near the origin and growth of at most polynomial order near infinity. More precisely, we can deduce from (\ref{eqn:5.23}) and Lemma \ref{psi11boundGlobal}: \begin{equation*}
        \begin{split}
            \int \phi_{2, \varrho(\tau)}^2 \, d\mu_{h_{\varrho(\tau)}} & \lesssim_{p,q} \int s^4(\varrho(\tau)+s)^{-2\gamma_-}\, d\mu_{h_{\varrho(\tau)}}(s) \\
            & \lesssim_{p,q} \int_0^1 s^{4}(\varrho(\tau)+s)^{-2\gamma_-}\, s^{p-1}(\varrho(\tau)+s)^{q-1}d\mathcal{L}^1(s) + \int_1^{\infty} (s^{2-\gamma_-})^2\, s^{n-1}e^{-\frac{s^2}{4}}d\mathcal{L}^1(s) \\
            & \leqslant \int_0^1 s^{4+N_1}\underbrace{\left(\frac{s}{\varrho(\tau)+s}\right)^{N_2}}_{\leqslant 1}\, d\mathcal{L}^1(s) + \int_1^{\infty} (s^{2-\gamma_-})^2\, s^{n-1}e^{-\frac{s^2}{4}}d\mathcal{L}^1(s) = \mathcal{O}(1),
        \end{split}
    \end{equation*} where $N_1+N_2 = p-1$ with $N_2 = p-1-(2\gamma_- - (q-1)) > 0$. Notice we have also used $\gamma_- = \gamma_-(n) \in (1, 2)$ whenever $n \geqslant 8$, and the fact that $\mu_{h_{\varrho(\tau)}}$ and $\mu_f$ are uniformly equivalent away from the origin. Now by the Cauchy-Schwarz inequality: \begin{equation*}
        |\langle \phi_{2, \varrho(\tau)}, \varphi_i \rangle_{L^2(\mu_f)}| \leqslant \|\phi_{2, \varrho(\tau)}\|_{L^2(\mu_f)}\|\varphi_i\|_{L^2(\mu_f)} \leqslant \|\phi_{2, \varrho(\tau)}\|_{L^2(\mu_{h_{\varrho(\tau)}})} = \mathcal{O}(1).
    \end{equation*} Using the asymptotic expansion (\ref{eqn:phi2InftyAsymp}), we can mimick the proof of Lemma \ref{lemma:phi1L2estimate} to deduce:\begin{equation*}
        \begin{split}
           \int |\phi_{2, \varrho(\tau)} - & (-C_{2,2}s^{2-\gamma_-})|^2\, d\mu_f \leqslant \int_0^{\varrho(\tau)s_3} (\overline{\varphi}_2^2(s) + \phi_{2, \varrho(\tau)}^2(s))\, d\mu_f(s) + \int_{\varrho(\tau)s_3}^{\infty} \mathcal{O}(\varrho(\tau)^4s^{-2\gamma_-})\, d\mu_f(s) \\
           & \lesssim_{p,q,s_2,R} \int_0^{\varrho(\tau)s_3} (s^{4-2\gamma_-} + s^4(\varrho(\tau)+s)^{-2\gamma_-})\, s^{n-1}d\mathcal{L}^1(s) + \mathcal{O}(\varrho(\tau)^4) \|\varphi_1\|_{L^2(\mu_f)}^2 \\
           & \lesssim \int_0^{\varrho(\tau)s_3} s^{4+n-1-2\gamma_-}d\mathcal{L}^1(s) + \int_0^{\varrho(\tau)s_3} s^{4+N_1}\underbrace{\left(\frac{s}{\varrho(\tau) + s}\right)^{N_2}}_{\leqslant 1}\, d\mathcal{L}^1(s) + \mathcal{O}(\varrho(\tau)^4) = \mathcal{O}(\varrho(\tau)^4).
        \end{split}
    \end{equation*} Recall the true $\mathscr{L}_f$-eigenfunctions are precisely given by $\varphi_1(s) = C_1s^{-\gamma_-}$ and $\varphi_2(s) = C_2s^{-\gamma_-} - C_{2,2}s^{2-\gamma_-}$. Notice: \begin{equation*}
        \langle \varphi_2, \overline{\varphi}_2 \rangle_{L^2(\mu_f)} = \langle \varphi_2, \varphi_2 - (C_2/C_1)\varphi_1 \rangle_{L^2(\mu_f)} = \|\varphi_2\|_{L^2(\mu_f)}^2 - (C_2/C_1)\cancel{\langle \varphi_2, \varphi_1\rangle_{L^2(\mu_f)}} = 1,
    \end{equation*} which follows from the $L^2(\mu_f)$-orthonormality of $\varphi_1, \varphi_2$. In particular, we can deduce: \begin{equation*}
        \begin{split}
            \langle \phi_{2, \varrho(\tau)}, \varphi_2 \rangle_{L^2(\mu_f)} & = \langle \phi_{2, \varrho(\tau)} - \overline{\varphi}_2, \varphi_2 \rangle_{L^2(\mu_f)} + \langle \overline{\varphi}_2, \varphi_2 \rangle_{L^2(\mu_f)} \\
            & \geqslant \underbrace{\langle \overline{\varphi}_2, \varphi_2 \rangle_{L^2(\mu_f)}}_{ = 1} - \|\phi_{2, \varrho(\tau)} - \overline{\varphi}_2\|_{L^2(\mu_f)}\underbrace{\|\varphi_2\|_{L^2(\mu_f)}}_{=1} = 1-\mathcal{O}(\varrho(\tau)^2) \geqslant \frac{1}{5},
        \end{split}
    \end{equation*} which holds for all $\tau \leqslant \tau_0$ once we choose $\tau_0 \ll -1$ sufficiently small.
\end{proof}
\begin{cor}\label{cor:cutoffphi2L2Est}
    up to picking smaller $\tau_0 \ll -1$, we have for all $\tau \leqslant \tau_0$, $\|\eta\phi_{2, \varrho(\tau)}\|_{L^2(\mu_{h_{\varrho(\tau)}})} = \mathcal{O}(1)$ and: \begin{equation}
        \begin{split}
            |\langle \eta\phi_{2, \varrho(\tau)}, \varphi_1 \rangle_{L^2(\mu_f)}| = \mathcal{O}(1); \quad \frac{1}{7} \leqslant |\eta\phi_{2, \varrho(\tau)}, \varphi_2 \rangle_{L^2(\mu_f)}| \leqslant \mathcal{O}(1).
        \end{split}
    \end{equation}
\end{cor}
\begin{proof}
    The first part is clear since $\eta = \eta_{\varrho(\tau)^{-\delta}}$ is $[0,1]$-valued and thus we can deduce by the Cauchy-Schwarz inequality: \begin{equation*}
        |\langle \eta \phi_{2, \varrho(\tau)}, \varphi_i \rangle_{L^2(\mu_f)}| \leqslant \|\eta\phi_{2, \varrho(\tau)}\|_{L^2(\mu_f)}\|\varphi_i\|_{L^2(\mu_f)} \lesssim_{p,q} \|\eta\phi_{2, \varrho(\tau)}\|_{L^2(\mu_{h_{\varrho(\tau)}})} \leqslant \|\phi_{2, \varrho(\tau)}\|_{L^2(\mu_{h_{\varrho(\tau)}})} = \mathcal{O}(1),
    \end{equation*} which holds for $i = 1,2$. Now notice $\eta = \eta_{\varrho(\tau)^{-\delta}} \equiv 1$ on $[0, \varrho(\tau_0)^{-\delta}]$ for all $\tau \leqslant \tau_0$. Thus we have: \begin{equation}
        \begin{split}
            \|\eta\phi_{2, \varrho(\tau)} - \phi_{2, \varrho(\tau)}\|_{L^2(\mu_f)} & = \int (1-\eta)^2|\phi_{2, \varrho(\tau)}|^2\, d\mu_f \\
            & \lesssim_{p,q, s_2, R} \int \chi_{[\varrho(\tau_0)^{-\delta}, \infty)}s^2(\varrho(\tau)+s)^{-\gamma_-}\, d\mu_f(s) \\
            & \lesssim_{p,q} \int \chi_{[\varrho(\tau_0)^{-\delta}, \infty)}s^{n-1-2\gamma_-}e^{-\frac{n-1}{p-1}\frac{s^2}{4}}\, d\mathcal{L}^1(s) \overset{\tau_0 \downarrow -\infty}{\longrightarrow} 0,
        \end{split}
    \end{equation} which follows from the dominated convergence theorem and Lemma \ref{psi11boundGlobal}. Now following a similar strategy as the above proof, we have: \begin{equation*}
        \begin{split}
            \langle \eta\phi_{2, \varrho(\tau)}, \varphi_2 \rangle_{L^2(\mu_f)} & = \langle \eta\phi_{2, \varrho(\tau)} - \phi_{2, \varrho(\tau)}, \varphi_2 \rangle_{L^2(\mu_f)} + \langle \phi_{2, \varrho(\tau)}, \varphi_2 \rangle_{L^2(\mu_f)} \\
            & \geqslant \underbrace{\langle \phi_{2, \varrho(\tau)}, \varphi_2 \rangle_{L^2(\mu_f)}}_{\geqslant \frac{1}{5}} - \|\eta\phi_{2, \varrho(\tau)} - \phi_{2, \varrho(\tau)}\|_{L^2(\mu_f)} \geqslant \frac{1}{7},
        \end{split}
    \end{equation*} where we have picked $\tau_0 \ll -1$ at least as small as from the above lemma. 
\end{proof}


\begin{lemma}[Non-degeneracy of $D$]\label{lemma:detLowerBound}
    Let $D(\tau) = D^{\varrho}(\tau) := \langle \phi_{1,\varrho(\tau)}, \varphi_1 \rangle\langle \eta\phi_{2, \varrho(\tau)}, \varphi_2 \rangle - \langle \phi_{1,\varrho(\tau)}, \varphi_2 \rangle\langle \eta\phi_{2, \varrho(\tau)}, \varphi_1 \rangle$. Then there exists some $\tau_0 \ll -1$ sufficiently small such that $D(\tau) \geqslant c > 0$ for all $\tau \in (-\infty, \tau_0]$.
\end{lemma}
\begin{proof}
    This is now a straight-forward consequence from the above $L^2$ estimates for the $\varphi_i$-smoothings. Indeed, we have: \begin{equation*}
        D(\tau) = \langle \phi_{1, \varrho(\tau)}, \varphi_1 \rangle\langle \eta\phi_{2,\varrho(\tau)}, \varphi_2 \rangle - \langle \eta\phi_{2, \varrho(\tau)}, \varphi_1 \rangle\langle \phi_{1, \varrho(\tau)}, \varphi_2 \rangle \geqslant \frac{35}{72}\cdot \frac{1}{7} - \mathcal{O}(\varrho(\tau_0)) = \frac{5}{72} - \mathcal{O}(\varrho(\tau_0)),
    \end{equation*} which follows from the previous lemmas. up to choosing smaller $\tau_0 \ll -1$, we can ensure $D(\tau) \geqslant 1/36$ for all $\tau \leqslant \tau_0$.
\end{proof}

\begin{prop}[Preservation of orthogonality conditions]\label{prop:OGCondition12}
    Let $\delta' \in (0,-\lambda_2)$. Suppose $u \in L^2_{\delta'}H^2(\mu_h) \cap H^1_{\delta'}L^2(\mu_h)$ and $g \in L^2_{\delta'}L^2(\mu_h)$ satisfy the equation (\ref{eqn9.4}) in the $L^2$ sense with: \begin{equation}\label{eqn9.9}
        \begin{split}
            d_1(u, \tau) & := \frac{1}{D(\tau)}\left( \langle (\mathscr{L}_{h_{\varrho(\tau)}} - \mathscr{L}_f)u, \varphi_1 \rangle \langle \eta\phi_{2, \varrho(\tau)}, \varphi_2 \rangle - \langle (\mathscr{L}_{h_{\varrho(\tau)}} - \mathscr{L}_f)u, \varphi_2 \rangle\langle \eta\phi_{2, \varrho(\tau)}, \varphi_1 \rangle \right); \\
            d_2(u, \tau) & := \frac{1}{D(\tau)}\left( \langle(\mathscr{L}_{h_{\varrho(\tau)}} - \mathscr{L}_f)u, \varphi_2 \rangle\left\langle \phi_{1,\varrho(\tau)}, \varphi_1 \right\rangle - \langle (\mathscr{L}_{h_{\varrho(\tau)}} - \mathscr{L}_f)u, \varphi_1 \rangle \left\langle \phi_{1, \varrho(\tau)}, \varphi_2 \right\rangle\right)
        \end{split}
    \end{equation} where $D(\tau) = D^{\varrho}(\tau)$. Suppose further that $g$ satisfies the orthogonality condition (\ref{eqn:OGcondition12}). Then $u$ must also satisfy the same orthogonality condition, i.e. $u(\cdot, \tau) \perp_{L^2(\mu_f)} \varphi_1, \, \varphi_2$ for a.e. $\tau \leqslant \tau_0$.
\end{prop}
\begin{proof}
    Our choice of the non-local coefficients $d_i(u, \tau)$ comes from a formal computation. Indeed, assuming both $u,g$ satisfy (\ref{eqn:OGcondition12}), we can take the inner product of (\ref{eqn9.4cone}) with the true eigenfunctions $\varphi_i$ to deduce the following: \begin{equation*}
        \begin{split}
            \langle \phi_{1,\varrho(\tau)}, \varphi_1 \rangle_{L^2(\mu_f)} d_1(u, \tau) + \langle \eta\phi_{2, \varrho(\tau)}, \varphi_1 \rangle_{L^2(\mu_f)}d_2(u,\tau) = \left\langle \left(\mathscr{L}_{h_{\varrho(\tau)}} - \mathscr{L}_f\right)u, \varphi_1 \right\rangle_{L^2(\mu_f)}; \\
            \langle \phi_{1, \varrho(\tau)}, \varphi_2 \rangle_{L^2(\mu_f)} d_1(u, \tau) + \langle  \eta\phi_{2, \varrho(\tau)}, \varphi_2 \rangle_{L^2(\mu_f)}d_2(u, \tau) = \left\langle \left(\mathscr{L}_{h_{\varrho(\tau)}} - \mathscr{L}_f\right)u, \varphi_2 \right\rangle_{L^2(\mu_f)}.
        \end{split}
    \end{equation*} Then (\ref{eqn9.9}) corresponds to precisely the solution to the above linear system, which in particular gives us: \begin{equation*}
        \langle (\mathscr{L}_{h_{\varrho(\tau)}} - \mathscr{L}_f)u - C_{\varrho(\tau)}(u), \varphi_i \rangle_{L^2(\mu_f)} = 0 \quad \textit{ for }\,\, i = 1,2.
    \end{equation*} Now to deduce the orthogonality conditions for $u$, we first notice $u(\cdot, \tau) \in L^2(\mu_{h_{\varrho(\tau)}}) \hookrightarrow L^2(\mu_f)$ for a.e. $\tau \leqslant \tau_0$. Thus we can write $u(\cdot, \tau) = \sum_{k \in \mathbb{N}} u_k(\tau)\varphi_k$. Taking (\ref{eqn9.4cone}) with the unstable eigenfunctions $\varphi_i$ gives us by construction: \begin{equation*}
        \Dot{u}_i(\tau) + \lambda_iu_i(\tau) = \left\langle \left(\frac{\partial}{\partial \tau} - \mathscr{L}_f\right)u, \varphi_i \right\rangle = \underbrace{\langle g, \varphi_i \rangle}_{=0} + \underbrace{\langle (\mathscr{L}_{h_{\varrho(\tau)}} - \mathscr{L}_f)u - C_{\varrho(\tau)}(u), \varphi_i \rangle}_{=0} = 0,
    \end{equation*} which yields $u_i(\tau) = u_i(0)e^{-\lambda_i\tau}$ for $i = 1,2$. However, since $u \in L^2_{\delta'}L^2(\mu_h)$: \begin{equation*}
        \infty > \int_{-\infty}^{\tau_0} e^{-2\delta'\tau}\|u(\cdot, \tau)\|_{L^2(\mu_{h_{\varrho(\tau)}})}^2\, d\tau \gtrsim_{p,q} \int_{-\infty}^{\tau_0} e^{-2\delta'\tau}\|u(\cdot, \tau)\|_{L^2(\mu_f)}^2\, d\tau \geqslant \int_{-\infty}^{\tau_0} u_i^2(0) e^{-2(\delta' + \lambda_i)\tau}\, d\tau,
    \end{equation*} which then forces $u_i(0) = 0$ since $\delta' < -\lambda_2 < -\lambda_1$ and thus $u_i(\tau) \equiv 0$ for $i = 1,2$. This gives exactly (\ref{eqn:OGcondition12}) for $u$.
\end{proof}

\subsection{Decay estimates for linearisation difference and orthogonality correction}\label{section7.3}

We will derive pointwise decay estimates for the difference between the linearised rescaled mean curvature at the HS profile $h = h_{\varrho(\tau)}$ and the cone profile $f = f_{\mathbf{C}_{p,q}}$. These will then be used to control the full non-local correction term $C_{\varrho(\tau)}(u)$ by (\ref{eqn9.9}). For convenience, we introduce the following short-hand notations for the coefficients of the difference operator $\mathscr{L}_{h_{\varrho(\tau)}} - \mathscr{L}_f$: \begin{equation}
    \begin{split}
        A_2(s, \tau) & := \frac{1}{1 + (h')^2} - \frac{1}{1 + (f')^2}; \quad
        A_1(s, \tau) := \frac{-2h''h'}{(1 + (h')^2)^2} - \left(\frac{s+h'h}{2(1 + (h')^2)} - \frac{s}{2}\right); \quad
        A_0(s, \tau) := \frac{q-1}{h^2} - \frac{q-1}{f^2};
    \end{split}
\end{equation} 

\begin{lemma}[Second-order coefficient]
    For any $(s, \tau) \in [0, \infty) \times (-\infty, \tau_0]$, we have for the second-order coefficient: \begin{equation}\label{eqn9.12}
        \left|A_2(s, \tau) \right| = \left| \frac{1}{1 + (h_{\varrho(\tau)}')^2} - \frac{1}{1 + (f')^2} \right| \lesssim_{p,q} \varrho(\tau)^{1 + \gamma_-} (\varrho(\tau) + s)^{-(1 + \gamma_-)} \leqslant \varrho(\tau) s^{-1} \left( \frac{\varrho(\tau)}{\varrho(\tau) + s} \right)^{\gamma_-}.
    \end{equation}
\end{lemma}
\begin{proof}
    This simply follows from the asymptotic behaviour (\ref{eqn5.18}) of the profile perturbation term $v_{\varrho}$: \begin{equation*}
        \begin{split}
            \left|\frac{1}{1 + (h')^2} - \frac{1}{1 + (f')^2} \right| & = \frac{|(h')^2 - (f')^2|}{(1 + (h')^2)(1 + (f')^2)}\\
            & \lesssim_{p,q} |(h')^2 - (f')^2| \lesssim_{p,q} |h'- f'|(|h'| + |f'|) \lesssim_{p,q} \varrho^{1 + \gamma_-}(\varrho + s)^{-(1+\gamma_-)},
        \end{split}
    \end{equation*} where the last inequality follows since $h_{\varrho}'(s) = h_1'(\frac{s}{\varrho})$ is uniformly bounded by smoothness and its asymptotic behaviour.
\end{proof}

\begin{lemma}[First-order coefficients]
    For any $(s, \tau) \in [0, \infty) \times (-\infty, \tau_0]$, the following estimate holds: \begin{equation}\label{eqn9.14}
        |A_1(s, \tau)| \lesssim_{p,q} \varrho(\tau)^{1 + \gamma_-}(\varrho(\tau) + s)^{-(2 + \gamma_-)} + \varrho(\tau)^{1 + \gamma_-}(\varrho(\tau) + s)^{-\gamma_-} \leqslant \left( 1 + s^{-2} \right)\varrho(\tau) \left( \frac{\varrho(\tau)}{\varrho(\tau) + s} \right)^{\gamma_-}.
    \end{equation}
\end{lemma}
\begin{proof}
    It is convenient to split the difference in coefficients into three parts as follows: \begin{equation*}
        \left|A_1(s, \tau)\right| \leqslant \left| \frac{-2h''h'}{(1 + (h')^2)^2}\right| + \left|\frac{1}{1 + (h')^2}\left( \frac{s}{2} + \frac{h'h}{2} \right) - \frac{s}{2} \right| =: I_1 + I_2.
    \end{equation*} Using the fact that the Hardt-Simon profile has uniformly bounded derivative, i.e. $h_{\varrho}'(s) = h_1'(\frac{s}{\varrho}) \leqslant \|h_1'\|_{\infty} < \infty$, we can easily deduce alongside with the global decay estimate (\ref{eqn5.18}) on higher order derivatives: \begin{equation*}
        I_1 \lesssim \frac{|h''||h'|}{(1 + (h')^2)^2} \lesssim |h''||h'| \lesssim_{p,q} |h''| = |v_{\varrho}''| \lesssim_{p,q} \varrho^{1 + \gamma_-}(\varrho + s)^{-(2 + \gamma_-)} \leqslant \varrho s^{-2}\left(\frac{\varrho}{\varrho + s}\right)^{\gamma_-}.
    \end{equation*} Similarly, we obtain the following estimate for $I_2$ from the global decay estimate (\ref{eqn5.18}) and uniform boundedness of $h_{\varrho}'$: \begin{equation*}
        \begin{split}
            I_2 & \lesssim \left| \cancel{\frac{s}{2}} + \frac{h'h}{2} - \frac{s}{2}(\cancel{1} + (h')^2) \right| = \frac{|h'|}{2}\left|h - sh'\right| \lesssim_{p,q} \left|h_{\varrho} - sh_{\varrho}'\right| = \left|v_{\varrho} - sv_{\varrho}'\right| \\
            & \lesssim |v_{\varrho}| + s|v_{\varrho}'| \lesssim_{p,q} \varrho^{1 + \gamma_-}(\varrho + s)^{-\gamma_-} + \varrho^{1 + \gamma_-}s(\varrho + s)^{-(1 + \gamma_-)} \lesssim \varrho^{1 + \gamma_-}(\varrho + s)^{-\gamma_-}.
        \end{split}
    \end{equation*} Combining the above gives us the required estimate in the statement.
\end{proof}

\begin{lemma}[Zeroth-order coefficients]
    For any $(s, \tau) \in [0, \infty) \times (-\infty, \tau_0]$, the following pointwise estimate holds: \begin{equation}\label{eqn9.16}
        |A_0(s, \tau)| \lesssim_{p,q} s^{-3}\varrho(\tau)^{1 + \gamma_-}(\varrho(\tau) + s)^{-\gamma_-}.
    \end{equation}
\end{lemma}
\begin{proof}
    Using the global profile bound (\ref{eqn:5.23}) and the decay estimate (\ref{eqn5.18}) for the perturbation term $v_{\varrho}$, we can see: \begin{equation*}
        \begin{split}
            |A_0(s, \tau)| & \lesssim_q \left|\frac{1}{h^2} - \frac{1}{f^2}\right| = \frac{|h^2 - f^2|}{h^2f^2} = \frac{|h - f|(|h| + |f|)}{h^2f^2} \\
            & \lesssim_{p,q} \frac{|v_{\varrho}|(\varrho + s)}{(\varrho + s)^2s^2} \lesssim_{p,q} s^{-2}\varrho^{1+\gamma_-}(\varrho + s)^{-(1+\gamma_-)} \leqslant \varrho s^{-3}\left(\frac{\varrho}{\varrho + s}\right)^{\gamma_-},
        \end{split}
    \end{equation*} where we could also instead use $h_{\varrho} > f_{\mathbf{C}_{p,q}}$ since each Hardt-Simon leaf lies strictly on one side of the cone.
\end{proof}

\begin{prop}
    For any $\tau \leqslant \tau_0$, $s \in (0, \infty)$ and $u \in H^2(\mu_f)$, the following pointwise estimate holds: \begin{equation}\label{eqn9.18}
    \left|\left(\mathscr{L}_{h_{\varrho(\tau)}} - \mathscr{L}_{f_{\mathbf{C}_{p,q}}}\right)u\right| \lesssim_{p,q} \varrho(\tau)\left(\frac{\varrho(\tau)}{\varrho(\tau) + s}\right)^{\gamma_-}\left(s^{-1}|u''| + (1+s^{-2})|u'| + s^{-3}|u|\right).
\end{equation}
\end{prop}

\begin{proof}
    This follows from combining the above estimates in (\ref{eqn9.12}), (\ref{eqn9.14}) and (\ref{eqn9.16}) via the triangle inequality.
\end{proof}

\noindent We will need the following global reverse Poincar\'{e} inequality for eigenfunctions of the linearisation operator $\mathscr{L}_f$.

\begin{lemma}
    Let $\varphi_1, \varphi_2 \in H^1(\mu_f)$ be the unstable eigenfunctions of $\mathscr{L}_f$, i.e. $\mathscr{L}_f\varphi_i = -\lambda_i\varphi_i$ on $(0, \infty)$ with $\lambda_1 < \lambda_2 < 0$. Then: \begin{equation}\label{eqn:revPIEigenmodes}
        \int (\varphi_i')^2 \, d\mu_f \leqslant C(p,q,n) \int \varphi_i^2\, d\mu_f = C(p,q,n) \quad \text{ for both }\,\, i = 1,2.
    \end{equation}
\end{lemma}
\begin{proof}
    This is essentially a consequence of the Hardy-type inequality (\ref{eqn3.1}) and the weak formulation of the eigenvalue equation. Indeed, since $\varphi_i \in H^1(\mu_f)$ is a valid test function, we can deduce using the divergence form of $\mathscr{L}_f$: \begin{equation*}
        - \int \frac{(\varphi_i')^2}{1+(f')^2} \,d\mu_f + \int \left(\frac{p-1}{s^2} + \frac{1}{2}\right)\varphi_i^2\, d\mu_f = -\lambda_i \int \varphi_i^2\, d\mu_f \geqslant 0,
    \end{equation*} where the inequality follows since we are working with unstable eigenmodes, rearranging the above and applying (\ref{eqn3.1}) gives: \begin{equation*}
        \frac{p-1}{n-1}\int (\varphi_i')^2\, d\mu_f \leqslant \frac{1}{2}\int \varphi_i^2\, d\mu_f + (p-1) \int \frac{\varphi_i^2}{s^2}\, d\mu_f \leqslant \left(\frac{1}{2} + \frac{n-1}{n-2}\right) \int \varphi_i^2\, d\mu_f + \frac{4(p-1)}{(n-2)^2}\int (\varphi_i')^2\, d\mu_f,
    \end{equation*} which can be rearranged as follows: \begin{equation*}
        (p-1)\left(\frac{1}{n-1} - \frac{4}{(n-2)^2}\right)\int (\varphi_i')^2\, d\mu_f \leqslant \left(\frac{1}{2} + \frac{n-1}{n-2}\right) \int \varphi_i^2\, d\mu_f,
    \end{equation*} where we notice $\frac{1}{n-1} - \frac{4}{(n-2)^2} > 0$ since $n^2 - 8n + 8 > 1 > 0$ whenever $n \geqslant 8$.
\end{proof}
\begin{rmk}[Higher global regularity of eigenfunctions]
    By interior regularity theory, we can show that any eigenfunction $\varphi_j$ for the cone operator is smooth away from the origin. Notice that this is a local property. On the other hand, due to the blow-up behaviour near the origin, i.e. $\varphi_j(s) \sim s^{-\gamma_-}$ near $s = 0$ for all $j \in \mathbb{N}$, we can expect in general (for $n \geqslant 8$) at most $\varphi_j \in H^2(\mu_f)$. The growth of at most polynomial order near infinity is controlled by the Gaussian tail.
\end{rmk}

\begin{lemma}\label{lemma9.4}
    Let $u \in H^2(\mu_f)$. Then the following estimate holds for both $i = 1, 2$ at any $\tau \leqslant \tau_0$: \begin{equation}\label{eqn9.21}
        \left| \left\langle \left( \mathscr{L}_{h_{\varrho(\tau)}} - \mathscr{L}_{f_{\mathbf{C}_{p,q}}} \right)u, \varphi_i \right\rangle_{L^2(\mu_f)} \right| \lesssim_{p,q,n} \varrho(\tau) \|u\|_{H^2(\mu_f)}.
    \end{equation}
\end{lemma}
\begin{proof}
    The idea is to split off some degeneracy in (\ref{eqn9.18}) to the eigenfunctions and then apply the Hardy-type inequality (\ref{eqn3.1}) to obtain a uniform control by the $H^2(\mu_f)$ norm. Using equation (\ref{eqn9.18}), we can split the inner product as follows: \begin{equation*}
        \begin{split}
           \left| \left\langle \left( \mathscr{L}_{h_{\varrho}} - \mathscr{L}_{f_{\mathbf{C}_{p,q}}} \right)u, \varphi_i \right\rangle_{L^2(\mu_f)} \right| & \lesssim_{p,q}  \varrho \int \left( \frac{\varrho}{\varrho + s} \right)^{\gamma_-} \frac{|\varphi_i|}{s}|u''| \, d\mu_f \\
           & \qquad + \varrho \int \left( \frac{\varrho}{\varrho + s} \right)^{\gamma_-}(1 + s^{-2})|\varphi_i| |u'|\, d\mu_f \\
           & \qquad + \varrho \int \left( \frac{\varrho}{\varrho + s} \right)^{\gamma_-}s^{-3}|\varphi_i||u|\, d\mu_f =: I_1 + I_2 + I_3.
        \end{split}
    \end{equation*} Using the Cauchy-Schwarz inequality, Hardy-type inequality (\ref{eqn3.1}) and reverse Poincar\'{e} inequality (\ref{eqn:revPIEigenmodes}), we can see: \begin{equation*}
        I_1 \leqslant \varrho \left( \int \frac{\varphi_i^2}{s^2}\,d\mu_f \right)^{\frac{1}{2}}\left(\int (u'')^2\, d\mu_f \right)^{\frac{1}{2}} \lesssim_{p,q} \varrho\|\varphi_i\|_{H^1(\mu_f)}\|u''\|_{L^2(\mu_f)} \lesssim_{p,q} \varrho\underbrace{\|\varphi_i\|_{L^2(\mu_f)}}_{=1}\|u''\|_{L^2(\mu_f)}.
    \end{equation*} By an entirely analogous method based on the Hardy-type inequality (\ref{eqn3.1}), we have by splitting the $\frac{1}{s^2}$ blow-up factor: \begin{equation*}
            I_2 \leqslant \varrho \left( \|\varphi_i\|_{L^2(\mu_f)}\|u'\|_{L^2(\mu_f)} + \left(\int \frac{\varphi_i^2}{s^2} \, d\mu_f\right)^{\frac{1}{2}}\left( \int \frac{(u')^2}{s^2}\, d\mu_f\right)^{\frac{1}{2}} \right) \lesssim_{p,q} \varrho\underbrace{\|\varphi_i\|_{L^2(\mu_f)}}_{=1}\left( \|u''\|_{L^2(\mu_f)} + \|u'\|_{L^2(\mu_f)} \right).
    \end{equation*} For the final integral, we need to use Lemma \ref{lemma3.1} twice to obtain a non-degenerate estimate. Indeed, we have: \begin{equation*}
        \begin{split}
            I_3 \leqslant \varrho \left(\int \frac{\varphi_i^2}{s^2}\, d\mu_f\right)^{\frac{1}{2}}\left(\int \frac{u^2}{s^4} \, d\mu_f \right)^{\frac{1}{2}} \lesssim_{p,q,n} \varrho \left(\int \frac{u^2}{s^4} \, d\mu_f \right)^{\frac{1}{2}}
        \end{split}
    \end{equation*} Now by repeatedly applying the Hardy-type inequality (\ref{eqn3.1}) and Young's inequality, we obtain: \begin{equation*}
        \begin{split}
            \int \left(\frac{u}{s^2}\right)^2\, d\mu_f & = \int \frac{(\frac{u}{s})^2}{s^2}\, d\mu_f \leqslant \frac{4}{(n-2)^2} \int \left( \frac{d}{ds}\left( \frac{u}{s} \right) \right)^2 d\mu_f + \frac{n-1}{(n-2)(p-1)}  \int \frac{u^2}{s^2}\, d\mu_f \\
            & \leqslant \frac{4}{(n-2)^2} \int \frac{u^2}{s^4} + \frac{(u')^2}{s^2} + 2\frac{|u|}{s^2}\frac{|u'|}{s}\, d\mu_f + \frac{n-1}{(n-2)(p-1)} \int \frac{u^2}{s^2}\, d\mu_f \\
            & \leqslant \frac{4(1 + \varepsilon)}{(n-2)^2} \int \frac{u^2}{s^4} \, d\mu_f + \frac{4(1 + \varepsilon^{-1})}{(n-2)^2} \int \frac{|u'|^2}{s^2}\, d\mu_f + \frac{n-1}{(n-2)(p-1)}\int \frac{u^2}{s^2}\, d\mu_f.
        \end{split}
    \end{equation*} Notice under the dimension constraint $n \geqslant 7$, since $x \mapsto x^2 - 4x$ is increasing on $[2, \infty)$, we have: \begin{equation*}
        (n-2)^2 - 4 = n^2 - 4n \geqslant 7^2 - 4\cdot 7 = 21 > 0 \, \Longrightarrow \, \frac{4(1 + \varepsilon)}{(n-2)^2} < 1 \,\,\text{ for all }\, \varepsilon \in \left( 0, \frac{21}{4} \right). 
    \end{equation*} Thus we can choose say $\varepsilon(n) = \frac{1}{2} > 0$. Rearranging above and applying the Hardy-type inequality again (\ref{eqn3.1}) gives us: \begin{equation*}
        \int \left( \frac{u}{s^2} \right)^2\, d\mu_f \lesssim_n \int \frac{u^2}{s^2}\, d\mu_f + \int \frac{|u'|^2}{s^2}\, d\mu_f \lesssim_n \int u^2 + |u'|^2 + |u''|^2\, d\mu_f \lesssim \|u\|_{H^2(\mu_f)}^2.
    \end{equation*} Combining all the estimates above gives us $I_3 \lesssim_{p,q,n} \varrho\|u\|_{H^2(\mu_f)}$ and thus (\ref{eqn9.21}) holds.
\end{proof}

\noindent Using (\ref{eqn9.22}), we can deduce $H^k(\mu_h)\hookrightarrow H^k(\mu_f)$ at any scale or more precisely $\|\cdot\|_{L^2(\mu_f)} \lesssim_{p,q} \|\cdot\|_{L^2(\mu_h)}$. In particular, we can rephrase Lemma \ref{lemma9.4} using $\|\cdot\|_{H^2(\mu_h)}$ over a Hardt-Simon leaf at any scale $\varrho \in (0, \infty)$.

\begin{cor}
    Let $u \colon [0, \infty) \times (-\infty, \tau_0] \rightarrow \mathbb{R}$ such that $u(\cdot, \tau) \in H^2(\mu_{h_{\varrho(\tau)}})$ for a.e. $\tau \leqslant \tau_0$. Then we have for $i = 1,2$: \begin{equation}\label{eqn:innerProdErrEst}
        \left| \left\langle \left( \mathscr{L}_{h_{\varrho(\tau)}} - \mathscr{L}_{f_{\mathbf{C}_{p,q}}}\right)u, \varphi_i \right\rangle_{L^2(\mu_f)} \right| \lesssim_{p,q} \varrho(\tau) \|u(\cdot, \tau)\|_{H^2(\mu_{h_{\varrho(\tau)}})} \quad \text{ for a.e. }\,\, \tau \leqslant \tau_0.
    \end{equation}    
\end{cor}

\noindent We can now formulate the decay estimate for the full orthogonality correction term.

\begin{prop}[Time decay of correction term]\label{prop:OGCorrectionTimeDecayL2}
    Let $\varrho = \varrho(\tau)$ satisfy Assumption \ref{asumpn:TimeParameter}. Then there exists $\tau_0 \ll -1$ such that for any $u \colon [0, \infty) \times (-\infty, \tau_0] \rightarrow \mathbb{R}$ with $u(\cdot, \tau) \in H^2(\mu_{h_{\varrho(\tau)}})$ for a.e. $\tau \leqslant \tau_0$, we have: \begin{equation}\label{eqn9.24}
        \|C_{\varrho(\tau)}(u)\|_{L^2(\mu_{h_{\varrho(\tau)}})} \lesssim_{p,q} \varrho(\tau)\|u(\cdot, \tau)\|_{H^2(\mu_{h_{\varrho(\tau)}})} \quad \text{ for a.e. }\,\, \tau \in (-\infty, \tau_0].
    \end{equation}
\end{prop}
\begin{proof}
    Notice first by combining the estimates from Lemma \ref{lemma:detLowerBound}, (\ref{eqn:innerProdErrEst}), (\ref{eqn:phi1decay}) and (\ref{eqn:phi2decay}), we can deduce: \begin{equation*}
        \begin{split}
            |d_1(u, \tau)| & = \frac{1}{D(\tau)}\left( |\langle \eta\phi_{2, \varrho(\tau)}, \varphi_2 \rangle| |\langle (\mathscr{L}_{h_{\varrho(\tau)}} - \mathscr{L}_f)u, \varphi_1 \rangle| + |\langle \eta\phi_{2, \varrho(\tau)}, \varphi_1 \rangle||\langle (\mathscr{L}_{h_{\varrho(\tau)}} - \mathscr{L}_f)u, \varphi_2 \rangle|\right)\\
            & \lesssim_{p,q} \mathcal{O}(1) \left( |\langle (\mathscr{L}_{h_{\varrho(\tau)}} - \mathscr{L}_f)u, \varphi_1 \rangle| + |\langle (\mathscr{L}_{h_{\varrho(\tau)}} - \mathscr{L}_f)u, \varphi_2 \rangle| \right) \lesssim_{p,q} \varrho(\tau)\|u(\cdot, \tau)\|_{H^2(\mu_h)}; \\
            |d_2(u, \tau)| & = \frac{1}{D(\tau)} \left(|\langle \phi_{1, \varrho(\tau)}, \varphi_1 \rangle||\langle (\mathscr{L}_{h_{\varrho(\tau)}} - \mathscr{L}_f)u, \varphi_1 \rangle| + |\langle \phi_{1,\varrho(\tau)}, \varphi_2 \rangle||\langle (\mathscr{L}_{h_{\varrho(\tau)}} - \mathscr{L}_f)u, \varphi_2 \rangle|\right) \\
            & \lesssim_{p,q}\mathcal{O}(1)\left(\left(|\langle (\mathscr{L}_{h_{\varrho(\tau)}} - \mathscr{L}_f)u, \varphi_1 \rangle| + |\langle (\mathscr{L}_{h_{\varrho(\tau)}} - \mathscr{L}_f)u, \varphi_2 \rangle|\right)\right) \lesssim_{p,q} \varrho(\tau)\|u(\cdot, \tau)\|_{L^2(\mu_h)}.
        \end{split}
    \end{equation*} Now using the above estimates, we have by applying (\ref{eqn:phi1decay}) and (\ref{eqn:phi2decay}): \begin{equation*}
        \begin{split}
            \|C_{\varrho(\tau)}(u)\|_{L^2(\mu_{h_{\varrho(\tau)}})} \leqslant |d_1(u, \tau)|\|\phi_{1,\varrho(\tau)}\|_{L^2(\mu_{h_{\varrho(\tau)}})} + |d_2(u, \tau)|\|\phi_{2, \varrho(\tau)}\|_{L^2(\mu_{h_{\varrho(\tau)}})} \lesssim_{p,q} \varrho(\tau)\|u(\cdot,\tau)\|_{H^2(\mu_{h_{\varrho(\tau)}})},
        \end{split}
    \end{equation*} which is the required estimate for a.e. $\tau \in (-\infty, \tau_0]$.
\end{proof}

\subsection{A priori $L^2$ estimates}

We will first establish a priori energy estimates for solutions to the non-local equation (\ref{eqn9.4}). The estimates from Proposition \ref{prop:OGCorrectionTimeDecayL2} implies that, by picking smaller $\tau_0 \ll -1$, the non-local correction term $C_{\varrho(\tau)}(u)$ can be made small in the $L^2(\mu_{h_{\varrho(\tau)}})$ sense whenever $u(\cdot, \tau) \in H^2(\mu_{h_{\varrho(\tau)}})$. In particular, it suffices to first consider the following equation for given $g \colon [0, \infty) \times (-\infty, \tau_0] \rightarrow \mathbb{R}$: \begin{equation}\label{eqn:localLinearEqn}
    \frac{\partial u}{\partial \tau} = \mathscr{L}_{h_{\varrho(\tau)}}u + g.
\end{equation} Multiplying both sides of (\ref{eqn:localLinearEqn}) by $u$ and integrating with respect to $\mu_{h_{\varrho(\tau)}}$ gives us using the divergence form (\ref{eqn:linMCFopDivForm}): \begin{equation}
    \frac{1}{2} \int \frac{\partial(u^2)}{\partial \tau}\, W_hd\mathcal{L}^1 = \int u\frac{\partial u}{\partial \tau}\, d\mu_h = - \int \frac{(u')^2}{1+(h')^2}\, d\mu_h + \int \left(\frac{q-1}{h^2} + \frac{1}{2}\right)u^2\, d\mu_h + \int ug\, d\mu_h,
\end{equation} where we write $h^{(j)} = h^{(j)}_{\varrho(\tau)}$ for each $j = 0,1,2$ for brevity.

\begin{lemma}[Evolution of density function]
    Let $\varrho = \varrho(\tau)$ satisfy Assumption \ref{asumpn:TimeParameter}. Then the density $W_{h_{\varrho(\tau)}}$ satisfies: \begin{equation}\label{eqn9.26}
        \frac{\partial W_{h_{\varrho(\tau)}}}{\partial \tau} = \frac{\Dot{\varrho}(\tau)}{\varrho(\tau)} \left( \frac{sh''h'}{1 + (h')^2} + \left( \frac{q-1}{h} - \frac{h}{2} \right) \left( h - sh' \right) \right)W_{h_{\varrho(\tau)}}.
    \end{equation}
\end{lemma}
\begin{proof}
    This is simply an application of the Leibniz rule and chain rule using \ref{eqn5.20}.
\end{proof}

Using (\ref{eqn9.26}), (\ref{eqn5.18}), (\ref{eqn:5.23}) Young's inequality and the fact that $\frac{\Dot{\varrho}(\tau)}{\varrho(\tau)} \sim_{r_1} 1$ by Assumption \ref{asumpn:TimeParameter}, we obtain: \begin{equation}\label{eqn:EnergyEstI}
   \begin{split}
        \frac{1}{2}\frac{\partial}{\partial \tau}\left( \int u^2\, d\mu_h\right) & \leqslant -\int \frac{(u')^2}{1+(h')^2}\, d\mu_h + (q-1)\int \frac{u^2}{h^2}\,d \mu_h + \int u^2\, d\mu_h + \frac{1}{2}\int g^2\, d\mu_h \\
        & \qquad + C(r_1)\int \left(\frac{sh''h'}{1+(h')^2} + \left(\frac{q-1}{h} - \frac{h}{2}\right)(h-sh')\right)u^2 \, d\mu_h \\
        & \leqslant -\int \frac{(u')^2}{1+(h')^2}\, d\mu_h + (q-1)\int \frac{u^2}{h^2}\,d \mu_h + \int u^2\, d\mu_h + \frac{1}{2}\int g^2\, d\mu_h \\
        & \qquad + C(p,q,r_1) \int \left(\frac{s\varrho(\tau)^{1+\gamma_-}}{(\varrho(\tau)+s)^{2+\gamma_-}} + \frac{\varrho(\tau)^{1+\gamma_-}}{(\varrho(\tau)+s)^{\gamma_-}}\left(\frac{1}{\varrho(\tau)+s} + \varrho(\tau)+s\right)\right)u^2\, d\mu_h \\
        & \leqslant -\int \frac{(u')^2}{1+(h')^2}\, d\mu_h + (q-1)\int \frac{u^2}{h^2}\,d \mu_h + C(p,q,r_1)\int u^2\, d\mu_h + \frac{1}{2}\int g^2\, d\mu_h.
   \end{split}
\end{equation}

\begin{lemma}[Ecker-Sobolev type inequality]\label{lemma9.6}
    Let $\varrho \in (0, \infty)$ be arbitrary and $u \in H^1(\mu_{h_{\varrho}})$. Then $su \in L^2(\mu_{h_{\varrho}})$ and: \begin{equation}\label{eqn9.30}
        \int s^2u^2 \, d\mu_{h_{\varrho}} \leqslant 16 \int (u')^2\, d\mu_{h_{\varrho}} + 4n\int u^2\, d\mu_{h_{\varrho}}.
    \end{equation}
\end{lemma}
\begin{proof}
    This essentially follows from integrating by parts. Indeed, we first notice using (\ref{eqn:MinSurfpq}): \begin{equation}\label{eqn9.31}
        \frac{W_{h_{\varrho}}'(s)}{W_{h_{\varrho}}(s)} = \frac{\partial W_{h_{\varrho}}}{\partial s} =  \frac{-h_{\varrho}''h_{\varrho}'}{1 + (h_{\varrho}')^2} + \frac{p-1}{s} + \frac{q-1}{h_{\varrho}}h_{\varrho}' - \frac{s+h_{\varrho}'h_{\varrho}}{2} = \frac{p-1}{s}(1+(h_{\varrho}')^2) - \frac{s+h_{\varrho}'h_{\varrho}}{2}.
    \end{equation} Now recalling by $\mu_{h_{\varrho}} = W_{h_{\varrho}} \cdot\mathcal{L}^1$, for some constant $\varepsilon > 0$ to be chosen later, the following holds: \begin{equation*}
        0 \leqslant \int (u' - \varepsilon su)^2\, d\mu_{h_{\varrho}} = \int (u')^2\, d\mu_{h_{\varrho}} + \varepsilon^2 \int s^2u^2\, d\mu_{h_{\varrho}} - \varepsilon \int \frac{\partial}{\partial s}(u^2)sW_{h_{\varrho}}\, d\mathcal{L}^1. 
    \end{equation*} Using Corollary \ref{cor:HSProfileGradientBound}, we can rewrite the last term above by integrating by parts: \begin{equation*}
        \begin{split}
            -\int \frac{\partial}{\partial s}(u^2)sW_{h_{\varrho}}\, d\mathcal{L}^1 & = \int \left(1 + s\frac{W_{h_{\varrho}}'}{W_{h_{\varrho}}}\right)u^2\, d\mu_{h_{\varrho}} = \int \left(1 + (p-1)(1+(h_{\varrho}')^2) - \frac{s^2 + h_{\varrho}'h_{\varrho}s}{2}\right)u^2\, d\mu_{h_{\varrho}} \\
            & \leqslant \left(1 + (p-1)\frac{n-1}{p-1}\right) \int u^2\, d\mu_{h_{\varrho}} - \frac{1}{2}\int s^2u^2\, d\mu_{h_{\varrho}} = n \int u^2\, d\mu_{h_{\varrho}} - \frac{1}{2} \int s^2u^2\, d\mu_{h_{\varrho}}.
        \end{split}
    \end{equation*} In particular, combining the above inequalities and then rearranging gives us: \begin{equation*}
        \varepsilon\left(\frac{1}{2} - \varepsilon\right) \int s^2u^2\, d\mu_{h_{\varrho}} \leqslant \int (u')^2\, d\mu_{h_{\varrho}} + \varepsilon n\int u^2\, d\mu_{h_{\varrho}},
    \end{equation*} whence choosing $\varepsilon = \frac{1}{4} > 0$ gives us the required estimate.
\end{proof}

We will also need a weaker variant of Hardy's inequality over $S_{\varrho(\tau)}$, which can be derived using the one-sidedness of the HS leaves and the fact that $h = h_{\varrho}$ is a solution to the MSE (\ref{eqn5.2}).

\begin{lemma}[Hardy-type inequality II]\label{lemma9.9}
    Let $\varrho \in (0, \infty)$ be arbitrary and $u \in H^1(\mu_{h_{\varrho}})$. Then $u/h_{\varrho} \in L^2(\mu_{h_{\varrho}})$ and we have for some constant $C(p,q) \in (0, \infty)$: \begin{equation}\label{eqn9.33}
        \int \frac{u^2}{h_{\varrho}^2}\, d\mu_{h_{\varrho}} \leqslant \mathfrak{K}_{p,q} \int (u')^2\, d\mu_{h_{\varrho}} + C(p,q)\int u^2\, d\mu_{h_{\varrho}},
    \end{equation} where $\mathfrak{K}_{p,q} := \frac{p-1}{q-1}\frac{4}{(n-2)^2}\chi_{p \leqslant q+1} + \frac{1}{(q-1)(q-2)}\chi_{q > p+1} > 0$.
\end{lemma}
\begin{proof}
    This will follow a similar strategy as in Lemma \ref{lemma9.6}. Let $\varepsilon > 0$ to be chosen later, we have: \begin{equation*}
        0 \leqslant \int \left(u' + \varepsilon \frac{h_{\varrho}'}{h_{\varrho}}u\right)^2\, d\mu_{h_{\varrho}} = \int (u')^2\, d\mu_{h_{\varrho}} + \varepsilon^2 \int (h_{\varrho}')^2 \frac{u^2}{h_{\varrho}^2}\,d \mu_{h_{\varrho}} + \varepsilon \int \frac{\partial}{\partial s}(u^2)\frac{h_{\varrho}'}{h_{\varrho}}W_{h_{\varrho}}\, d\mathcal{L}^1.
    \end{equation*} Now again integration by parts using (\ref{eqn:MinSurfpq}) and (\ref{eqn9.31}), we obtain: \begin{equation*}
        \begin{split}
            \int \frac{\partial}{\partial s}(u^2)\frac{h_{\varrho}'}{h_{\varrho}}W_{h_{\varrho}}\, d\mathcal{L}^1 
            & = - \int \left((h_{\varrho}h_{\varrho}'' + h_{\varrho}\frac{p-1}{s}h_{\varrho}'(1+(h_{\varrho}')^2) - (h_{\varrho}')^2\right)\frac{u^2}{h_{\varrho}^2}\, d\mu_{h_{\varrho}} + \frac{1}{2}\int \left((h_{\varrho}')^2 + h_{\varrho}'\frac{s}{h_{\varrho}}\right)u^2\, d\mu_{h_{\varrho}} \\
            & \leqslant - \int \left(h_{\varrho}\frac{q-1}{h_{\varrho}}(1+(h_{\varrho}')^2) - (h_{\varrho}')^2\right)\frac{u^2}{h_{\varrho}^2}\,d\mu_{h_{\varrho}} + \frac{1}{2}\int  \left(\frac{q-1}{p-1} + 1\right)u^2\, d\mu_{h_{\varrho}} \\
            & \leqslant - \int (q-1 + (q-2)(h_{\varrho}')^2)\frac{u^2}{h_{\varrho}^2}\, d\mu_{h_{\varrho}} + \frac{1}{2}\frac{n-1}{p-1} \int u^2 \, d\mu_{h_{\varrho}}.
        \end{split}
    \end{equation*} Now combining the above inequalities, we have from using (\ref{eqn:5.23}), Corollary \ref{cor:HSProfileGradientBound} and $h_{\varrho}(s) \geqslant f_{\mathbf{C}_{p,q}}(s)$ for all $s \geqslant 0$: \begin{equation*}
        \varepsilon\int \left((q-1) + (q-2 - \varepsilon)(h_{\varrho}')^2\right) \frac{u^2}{h_{\varrho}^2}\, d\mu_{h_{\varrho}} \leqslant \int (u')^2\, d\mu_{h_{\varrho}} + \frac{1}{2}\frac{n-1}{p-1}\int u^2\, d\mu_{h_{\varrho}}.
    \end{equation*} Now it remains to choose $\varepsilon = \frac{n-2}{2}$ if $q \leqslant p+1$ and $\varepsilon = q-2$ if $q \geqslant p+1$ to conclude.
\end{proof}
\begin{rmk}\label{rmk:strictStability}
    Let $\varrho \in (0, \infty)$, $n \geqslant 7$, $p \geqslant 3$ and $q \geqslant 2$ with $n+1 = p+q$. Then applying (\ref{eqn9.33}) and Corollary \ref{cor:HSProfileGradientBound} gives: \begin{equation}
        - \int \frac{(u')^2}{1+(h_{\varrho})^2}\, d\mu_{h_{\varrho}} + (q-1)\int \frac{u^2}{h_{\varrho}^2}\, d\mu_{h_{\varrho}} \leqslant -\left(\frac{p-1}{n-1} - (q-1)\mathfrak{K}_{p,q}\right)\int (u')^2\, d\mu_{h_{\varrho}} + C(p,q)\int u^2\, d\mu_{h_{\varrho}},
    \end{equation} where we can consider the two cases depending on the value of $p,q$: \begin{equation}
        \mathfrak{C}_{p,q} := \frac{p-1}{n-1} - (q-1)\mathfrak{K}_{p,q} = \begin{dcases*}
            \frac{p-1}{n-1}\frac{4}{(n-2)^2}\left(\left(\frac{n-2}{2}\right)^2 - (n-1)\right) > 0, \qquad \text{ if }\,\, q \leqslant p+1; \\
            \frac{p-1}{n-1} - \frac{1}{q-2} = \frac{(p-1)(q-3) - (q-1)}{(n-1)(q-1)} > 0, \quad \text{ if }\,\, q > p+1.
        \end{dcases*}
    \end{equation}
\end{rmk}

\begin{lemma}[Energy estimate I]
    Let $u$ be a solution to (\ref{eqn:localLinearEqn}) where $u(\cdot, \tau) \in H^1(\mu_{h_{\varrho(\tau)}})$ for a.e. $\tau \leqslant \tau_0$. Then: \begin{equation}\label{eqn9.34}
        \frac{\partial}{\partial \tau} \|u(\cdot, \tau)\|_{L^2(\mu_{h_{\varrho(\tau)}})}^2 + \|u'(\cdot, \tau)\|_{L^2(\mu_{h_{\varrho(\tau)}})}^2 \lesssim_{p,q, r_1} \|u(\cdot, \tau)\|_{L^2(\mu_{h_{\varrho(\tau)}})}^2 + \|g(\cdot \tau)\|_{L^2(\mu_{h_{\varrho(\tau)}})}^2.
    \end{equation}
\end{lemma}
\begin{proof}
    Applying the Hardy-type inequality (\ref{eqn9.33}), or more precisely Remark \ref{rmk:strictStability}, to (\ref{eqn:EnergyEstI}), we obtain: \begin{equation*}
        \begin{split}
            \frac{1}{2}\frac{\partial}{\partial \tau}\left(\int u^2\, d\mu_h\right) + \underbrace{\left(\frac{p-1}{n-1} - (q-1)\mathfrak{K}_{p,q}\right)}_{ = \mathfrak{C}_{p,q}} \int (u')^2\, d\mu_h \lesssim_{p,q,r_1} \int u^2\, d\mu_h + \int g^2\, d\mu_h
        \end{split}
    \end{equation*} Now rearranging the multiplicative constants gives us the required estimates.
\end{proof}

Now multiplying both sides of (\ref{eqn:localLinearEqn}) by $\frac{\partial u}{\partial \tau}$ and again integrating by parts with respect to $\mu_{h_{\varrho(\tau)}}$ gives us: \begin{equation}\label{eqn:H1L2Start}
    \int \left(\frac{\partial u}{\partial \tau}\right)^2 d\mu_h = \frac{-1}{2} \int \frac{\partial}{\partial \tau}((u')^2)\frac{W_h}{1+(h')^2}\, d\mathcal{L}^1 + \frac{1}{2}\int \left( \frac{q-1}{h^2} + \frac{1}{2}\right)\frac{\partial}{\partial \tau}(u^2)\, d\mu_h + \int g\frac{\partial u}{\partial \tau}\, d\mu_h.
\end{equation} Using (\ref{eqn9.26}) and an argument similar to (\ref{eqn:EnergyEstI}), we can rewrite the first two terms as follows: \begin{equation}\label{eqn9.35}
    \begin{split}
        \int \frac{\partial}{\partial \tau}((u')^2)\frac{W_h}{1+(h')^2}\, d\mathcal{L}^1
        & = \frac{\partial}{\partial \tau}\left( \int \frac{(u')^2}{1+(h')^2}\, d\mu_h\right) - C(r_1)\int\left(\frac{sh''h'}{(1+(h')^2)^2} + \left(\frac{q-1}{h} - \frac{h}{2}\right)\frac{h-sh'}{1+(h')^2}\right)(u')^2\, d\mu_h \\
        & \geqslant \frac{\partial}{\partial \tau}\left( \int \frac{(u')^2}{1+(h')^2}\, d\mu_h\right) - C(p,q,r_1) \int (u')^2\, d\mu_h; \\
        \int \left(\frac{q-1}{h^2} + \frac{1}{2}\right)\frac{\partial}{\partial \tau}(u^2)\, d\mu_h
        & \leqslant \frac{\partial}{\partial \tau}\left(\int \left(\frac{q-1}{h^2} + \frac{1}{2}\right)u^2\, d\mu_h\right) + C(p,q, r_1) \left(\int \frac{u^2}{h^2}\, d\mu_h + \int u^2\, d\mu_h\right).
    \end{split}
\end{equation}
Now applying Young's inequality to the last term in (\ref{eqn:H1L2Start}), we can deduce from the estimates (\ref{eqn9.34}) and (\ref{eqn9.35}): \begin{equation}\label{eqn9.36}
    \frac{1}{4}\int \left(\frac{\partial u}{\partial \tau}\right)^2 \, d\mu_h + \frac{\partial}{\partial \tau}\left( \int \frac{(u')^2}{1+(h')^2}\, d\mu_h - (q-1)\int \frac{u^2}{h^2}\, d\mu_h \right)\lesssim_{p,q,r_1} \int u^2\, d\mu_h + \int g^2\, d\mu_h.
\end{equation} Using Remark \ref{rmk:strictStability}, we can integrate (\ref{eqn9.34}) and (\ref{eqn9.36}) with respect to a suitable time weight to get $L^2_{\tau}H^1_s$ and $H^1_{\tau}L^2_s$ estimates for a solution to the linear parabolic equation (\ref{eqn:localLinearEqn}).

\begin{lemma}[Parabolic energy estimate I]\label{lemma:parabolicEnergyEstH1H1}
    Let $\delta' \in (0, -\lambda_2)$, $I := [T, \tau_0] \subset \subset (-\infty, 0)$, $u \in L^2_{\delta', I}H^2(\mu_h) \cap H^1_{\delta', I}L^2(\mu_h)$ and $g \in L^2_{\delta', I}L^2(\mu_h)$ satisfying (\ref{eqn:localLinearEqn}) in the weak $L^2(\mu_h)$ sense. Then assuming $u(\cdot, T) = 0$ in the $L^2(\mu_{h_{\varrho(T)}})$ sense: \begin{equation}\label{eqn:parabolicEnergyEstH1H1}
        \sup_{\tau \in [T, \tau_0]} e^{-2\delta'\tau}\|u(\cdot, \tau)\|_{H^1(\mu_{h_{\varrho(\tau)}})}^2 + \|u\|_{L^2_{\delta', I}H^1(\mu_h)}^2 + \left\|\frac{\partial u}{\partial \tau}\right\|_{L^2_{\delta', I}L^2(\mu_h)}^2 \lesssim_{p,q, \delta', r_1} \|u\|_{L^2_{\delta', I}L^2(\mu_h)}^2 + \|g\|_{L^2_{\delta', I}L^2(\mu_h)}^2.
    \end{equation}
\end{lemma}
\begin{rmk}[Notations]
    We stress that $\delta' \in (0, -\lambda_2)$ here is not related to $\delta \ll 1$.
\end{rmk}
\begin{proof}
    First notice for each time $\tau \in [T, \tau_0]$, we first multiply both sides of (\ref{eqn9.34}) by $e^{-2\delta'\tau}$ and apply the Leibniz rule in time. Then integrating in time over $I = [T, \tau_0]$ gives us with the zero initial data: \begin{equation}\label{eqn:partI614}
        \sup_{\tau \in I} e^{-2\delta'\tau}\|u(\cdot, \tau)\|_{L^2(\mu_h)}^2 + \int_T^{\tau_0} e^{-2\delta'\tau}\|u(\cdot, \tau)\|_{H^1(\mu_h)}^2 \, d\tau \lesssim_{p,q,\delta', r_1} \int_T^{\tau_0} e^{-2\delta'\tau}\left(\|u(\cdot, \tau)\|_{L^2(\mu_h)}^2+ \|g(\cdot, \tau)\|_{L^2(\mu_h)}^2\right)d\tau.
    \end{equation} A similar computation with (\ref{eqn9.36}) allows us to deduce: \begin{equation*}
        \int_T^{\tau_0} e^{-2\delta'\tau}\left\|\frac{\partial u}{\partial \tau}\right\|_{L^2(\mu_h)}^2 d\tau + \sup_{\tau \in I} e^{-2\delta'\tau}\left(\int \frac{(u')^2}{1+(h')^2}\, d\mu_h - (q-1)\int \frac{u^2}{h^2}\, d\mu_h\right) \lesssim_{p,q,\delta', r_1} \|u\|_{L^2_{\delta', I}L^2(\mu_h)}^2 + \|g\|_{L^2_{\delta', I}L^2(\mu_h)}^2,
    \end{equation*} while on a pointwise level in time, we can deduce from Remark \ref{rmk:strictStability}: \begin{equation*}
        \begin{split}
            e^{-2\delta'\tau}&\left(\int \frac{(u')^2}{1+(h')^2} d\mu_h - (q-1)\int \frac{u^2}{h^2}\, d\mu_h\right) \geqslant \mathfrak{C}_{p,q}e^{-2\delta'\tau}\int (u')^2\, d\mu_h - C(p,q,r_1)e^{-2\delta'\tau}\int u^2\, d\mu_h \\
            & \qquad \geqslant \mathfrak{C}_{p,q}e^{-2\delta'\tau}\int (u')^2\, d\mu_h - C(p,q,\delta',r_1)(\|u\|_{L^2_{\delta', I}L^2(\mu_h)}^2 + \|g\|_{L^2_{\delta', I}L^2(\mu_h)}^2),
        \end{split}
    \end{equation*} where the second line follows from (\ref{eqn:partI614}). Combining the two inequalities above gives us the required parabolic estimates.
\end{proof}

Since the non-local correction term in (\ref{eqn9.4}) is second-order in space, we will also need a $L^2_{\delta', I}H^2(\mu_h)$ estimate for strong $L^2(\mu_h)$ solutions to (\ref{eqn:localLinearEqn}), which should follow from estimates on the lower order terms in the equation. Indeed, we obtain by taking the $L^2(\mu_h)$ norm on both sides of (\ref{eqn:localLinearEqn}) and applying the triangle inequality: \begin{equation}\label{eqn:secondOrderL2Space}
    \|u''\|_{L^2(\mu_h)} \lesssim_{p,q} \left\|\frac{\partial u}{\partial \tau}\right\|_{L^2(\mu_h)} + \left\|\frac{u'}{s}\right\|_{L^2(\mu_h)} + \left\| \frac{u}{h^2} \right\|_{L^2(\mu_h)} + \|su'\|_{L^2(\mu_h)} + \|u\|_{H^1(\mu_h)} + \left\| g \right\|_{L^2(\mu_h)},
\end{equation} where we have repeatedly applied the pointwise estimates (\ref{eqn5.20}), (\ref{eqn:5.23}) on the HS profiles. Notice $su', u/h^2 \in L^2(\mu_{\varrho(\tau)})$ whenever $u \in H^2(\mu_{h_{\varrho(\tau)}})$. 
We shall first derive yet another version of Hardy's inequality over a HS leaf below, from which we can see $u'/s \in L^2(\mu_{h_{\varrho(\tau)}})$ for a.e. $\tau \leqslant \tau_0$.

\begin{lemma}[Hardy-type inequality III]
    Let $p \geqslant 3$ and $\varrho \in (0, 1)$. Then $u/s \in L^2(\mu_{h_{\varrho}})$ whenever $u \in H^1(\mu_{h_{\varrho}})$. Moreover: \begin{equation}\label{eqn9.51}
        \int \frac{u^2}{s^2}\, d\mu_{h_{\varrho}} \lesssim_{p,q} \int (u')^2\, d\mu_{h_{\varrho}} + \int u^2\, d\mu_{h_{\varrho}}.
    \end{equation}
\end{lemma}
\begin{rmk}
    We will always work with a parameter $\varrho$ satisfying Assumption \ref{asumpn:TimeParameter}. Thus up to picking $\tau_0 \ll -1$ sufficiently negative, we can guarantee $\varrho(\tau) \leqslant \varrho(\tau_0) \leqslant 1$.
\end{rmk}
\begin{proof}
    Let $\varepsilon > 0$ to be determined later and notice via an analogous argument as in Lemma \ref{lemma9.6}: \begin{equation*}
        0 \leqslant \int \left(u' + \varepsilon\frac{u}{s}\right)^2\, d\mu_{h_{\varrho}} = \int (u')^2\, d\mu_{h_{\varrho}} + \varepsilon^2 \int \frac{u^2}{s^2}\, d\mu_{h_{\varrho}} + \varepsilon \int \frac{\partial}{\partial s}(u^2) \frac{W_{h_{\varrho}}}{s}\, d\mathcal{L}^1,
    \end{equation*} where, via integration by parts, we have by Young's inequality and (\ref{eqn9.31}): \begin{equation*}
        \begin{split}
            \int \frac{\partial}{\partial s}&(u^2) \frac{W_{h_{\varrho}}}{s}\, d\mathcal{L}^1 = - \int \left(\frac{-1}{s^2} + \frac{p-1}{s^2}(1+(h_{\varrho}')^2) - \frac{1+h_{\varrho}'\frac{h_{\varrho}}{s}}{2}\right)u^2\, d\mu_{h_{\varrho}} \\
            & \leqslant -(p-2-1/4)\int \frac{u^2}{s^2}\, d\mu_{h_{\varrho}} + C(p,q)\int (1+s^2)u^2\, d\mu_{h_{\varrho}} \leqslant -\underbrace{(p-2-1/4)}_{>0} \int \frac{u^2}{s^2}\, d\mu_{h_{\varrho}} + C(p,q)\|u\|_{H^1(\mu_{h_{\varrho}})}^2,
        \end{split}
    \end{equation*} where we have used (\ref{eqn:5.23}) and (\ref{eqn9.30}) to deduce the last line. Now combining the two inequalities above and rearranging gives us the required estimate.
\end{proof}

Using the above estimates, we observe the following estimate on the zeroth order term $u/h^2$.

\begin{lemma}\label{lemma:zerothOrderh2}
    Let $I = [T, \tau_0] \subset \subset (-\infty, 0)$, $u \colon [0, \infty) \times I \rightarrow \mathbb{R}$ a strong $L^2(\mu_h)$ solution to (\ref{eqn:localLinearEqn}). Then for a.e. $\tau \in I$: \begin{equation}
        \int \frac{u^2}{h^4}\, d\mu_h \lesssim_{p,q} \|u(\cdot, \tau)\|_{H^1(\mu_h)}^2 + \int \left(\frac{\partial u}{\partial \tau}\right)^2\, d\mu_h + \int g^2\, d\mu_h.
    \end{equation}
\end{lemma}
\begin{proof}
    Fix some arbitrary $0 < \upsilon \ll 1$ and a smooth cut-off function $\eta \in C^{\infty}([0,\infty); [0,1])$ which satisfies $\eta \equiv 1$ on $[0, 1]$, $\eta' \leqslant 0$ everywhere and $\operatorname{supp} \eta \subset [0, 2]$. Set $\eta_{\upsilon}(s) := \eta(s/\upsilon)$. Notice first $(1-\eta_{\upsilon})\frac{u}{h^2} \in L^2(\mu_h)$ by applying (\ref{eqn9.33}) twice, where clearly $(1-\eta_{\upsilon})\frac{u}{h^2}$ admits a weak derivative: \begin{equation*}
        \frac{\partial}{\partial s}\left((1-\eta_{\upsilon})\frac{u}{h^2}\right) = -\upsilon^{-1}\eta'\frac{u}{h^2} + (1-\eta_{\upsilon})\left(\frac{u'}{h} - 2h'\frac{u}{h^3}\right) \in L^2(\mu_h),
    \end{equation*} which follows since we are working with a Gaussian measure away from the origin. Thus testing $(1-\eta_{\upsilon})\frac{u}{h^2} \in H^1(\mu_h)$ in the weak formulation of (\ref{eqn:localLinearEqn}) gives us: \begin{equation}\label{eqn:TestZerothOrderh}
        \begin{split}
            \int \frac{\partial u}{\partial \tau}(1-\eta_{\upsilon})\frac{u}{h^2}\, d\mu_h & = - \int \frac{1-\eta_{\upsilon}}{1+(h')^2}\left(\frac{(u')^2}{h^2} - 2h'\frac{u'u}{h^3}\right)d\mu_h - \int \frac{|\eta'(\cdot/\upsilon)|}{\upsilon}\frac{u'}{1+(h')^2}\frac{u}{h^2}\, d\mu_h  \\
            & \qquad + (q-1)\int (1-\eta_{\upsilon})\frac{u^2}{h^4}\, d\mu_h + \frac{1}{2}\int (1-\eta_{\upsilon}) \frac{u^2}{h^2}\, d\mu_h + \int (1-\eta_{\upsilon})g\frac{u}{h^2}\, d\mu_h.
        \end{split}
    \end{equation} Now notice using the Leibniz rule, we can rewrite the first term on RHS as follows: \begin{equation*}
        \begin{split}
            - \int \frac{1-\eta_{\upsilon}}{1+(h')^2}\left(\frac{(u')^2}{h^2} - 2h'\frac{u'u}{h^3}\right)d\mu_h & = -\int (1-\eta_{\upsilon})\frac{((u/h)')^2}{1+(h')^2}\, d\mu_h + \int (1-\eta_{\upsilon})\frac{(h')^2}{1+(h')^2}\frac{u^2}{h^4}\, d\mu_h \\
            & \leqslant - \int (1-\eta_{\upsilon})\frac{((u/h)')^2}{1+(h')^2}\, d\mu_h +  \int (1-\eta_{\upsilon})\frac{u^2}{h^4}\, d\mu_h.
        \end{split}
    \end{equation*} 
    \begin{claim}
        Let $\mathrm{u} \in H^1(\mu_{h_{\varrho}})$. Let $\mathfrak{K}_{p,q}, C(p,q) \in (0, \infty)$ be as given in Lemma \ref{lemma9.9}. Then for any $\upsilon > 0$: \begin{equation}
            \int (1-\eta_{\upsilon})\frac{\mathrm{u}^2}{h_{\varrho}^2}\, d\mu_{h_{\varrho}} \leqslant \mathfrak{K}_{p,q} \int (1-\eta_{\upsilon})(\mathrm{u}')^2\, d\mu_{h_{\varrho}} + C(p,q)\int (1-\eta_{\upsilon})\mathrm{u}^2\, d\mu_{h_{\varrho}}.
        \end{equation}
    \end{claim}
    \begin{proof}[Proof of Claim]
        Following exactly the same approach as in the proof of Lemma \ref{lemma9.9}, we obtain : \begin{equation*}
            0 \leqslant \int (1-\eta_{\upsilon})\left(\mathrm{u}' + \varepsilon_0\frac{\mathrm{u}}{h_{\varrho}}\right)^2 d\mu_{h_{\varrho}} = \int (\mathrm{u}')^2\, d\mu_{h_{\varrho}} + \varepsilon_0^2 \int (1-\eta_{\upsilon}) \frac{\mathrm{u}^2}{h_{\varrho}^2}\, d\mu_{h_{\varrho}} + \varepsilon_0 \int (1-\eta_{\upsilon})\frac{h_{\varrho}'}{h_{\varrho}}\frac{\partial}{\partial s}(\mathrm{u}^2)\, d\mu_{h_{\varrho}},
        \end{equation*} where $\varepsilon_0 > 0$ is some constant to be determined later. Since $\eta' \leqslant 0$ everywhere, we can rearrange the above to see: \begin{equation*}
            \varepsilon_0 \int ((q-1)+(q-2-\varepsilon_0)(h_{\varrho}')^2) (1-\eta_{\upsilon})\frac{\mathrm{u}^2}{h_{\varrho}^2}\, d\mu_{h_{\varrho}} \leqslant \int (1-\eta_{\upsilon})(\mathrm{u}')^2\, d\mu_{h_{\varrho}} + \varepsilon_0\int \frac{(h_{\varrho}')^2 + (h_{\varrho}')s/h_{\varrho}}{2}(1-\eta_{\upsilon})\mathrm{u}^2\, d\mu_{h_{\varrho}}.
        \end{equation*} Now it remains to choose $\varepsilon_1 = \frac{n-2}{2}$ if $q \leqslant p+1$ or $\varepsilon_0 = q-2$ if $q \geqslant p+1$.
    \end{proof}
    Applying the above claim to $u/h \in H^1(\mu_h)$ and using (\ref{eqn9.33}), we can deduce for some $C = C(p,q) \in (0, \infty)$: \begin{equation*}
        -\int (1-\eta_{\upsilon})\frac{((u/h)')^2}{1+(h')^2}\, d\mu_h + (q-1) \int \frac{u^2}{h^4}\, d\mu_h \leqslant -\mathfrak{C}_{p,q}\int (1-\eta_{\upsilon})((u/h)')^2\, d\mu_h + C \|u(\cdot, \tau)\|_{H^1(\mu_h)}^2.
    \end{equation*} On the other hand, applying Young's inequality with $\varepsilon_1, \varepsilon_2, \varepsilon_3 > 0$ to be chosen later, we obtain: \begin{equation*}
        \int (1-\eta_{\upsilon})g\frac{u}{h^2}\, d\mu_h -\int \frac{\partial u}{\partial \tau}(1-\eta_{\upsilon})\frac{u}{h^2}\,d\mu_h \leqslant (\varepsilon_1 + \varepsilon_2)\int (1-\eta_{\upsilon})\frac{u^2}{h^4}\, d\mu_h + \frac{1}{\varepsilon_1}\int \left|\frac{\partial u }{\partial \tau}\right|^2\, d\mu_h + \frac{1}{\varepsilon_2}\int g^2\, d\mu_h.
    \end{equation*} Similarly, using Young's inequality with some $\varepsilon_3 > 0$ and the fact that $\operatorname{supp}(\eta'(\cdot/\upsilon)) \subset [\upsilon, 2\upsilon]$, we can see: \begin{equation*}
        \begin{split}
            - \int \frac{|\eta'(\cdot/\upsilon)|}{\upsilon}&\frac{u'}{1+(h')^2}\frac{u}{h^2}\, d\mu_h \leqslant \|\eta'\|_{C^0([0, \infty))}\int \frac{|u'|}{\upsilon}\frac{|u|}{h^2}\, d\mu_h \\
            & \leqslant \frac{\|\eta'\|_{C^0([0, \infty))}^2}{\varepsilon_3} \int_{\upsilon}^{2\upsilon} \frac{(u')^2}{\upsilon^2}\, d\mu_h + \varepsilon_3 \int \frac{u^2}{h^4}\, d\mu_h \leqslant \frac{\|\eta'\|_{C^0([0, \infty))}^2}{\varepsilon_3} \int \chi_{[\upsilon, 2\upsilon]} \frac{(u')^2}{s^2}\, d\mu_h + \varepsilon_3 \int \frac{u^2}{h^4}\, d\mu_h.
        \end{split} 
    \end{equation*} Substituting the above inequalities into (\ref{eqn:TestZerothOrderh}), we obtain the following estimate on the zeroth order term $u/h^2$: \begin{equation*}
        \begin{split}
            \left(\mathfrak{C}_{p,q} - (\varepsilon_1+\varepsilon_2+\varepsilon_3)\right)\int (1-\eta_{\upsilon})\frac{u^2}{h^4}\, d\mu_h & \leqslant \frac{1}{\varepsilon_1}\int \left|\frac{\partial u }{\partial \tau}\right|^2\, d\mu_h + \frac{1}{\varepsilon_2}\int g^2\, d\mu_h \\
            & \qquad + C(p,q)\|u(\cdot, \tau)\|_{H^1(\mu_h)}^2 +  \frac{\|\eta'\|_{C^0([0, \infty))}^2}{\varepsilon_3} \int \chi_{[\upsilon, 2\upsilon]} \frac{(u')^2}{s^2}\, d\mu_h, 
        \end{split}
    \end{equation*} where we pick $0 < \varepsilon_1(p,q), \varepsilon_2(p,q), \varepsilon_3(p,q) \ll 1$ such that the coefficient on LHS is positive. Thus we obtain: \begin{equation*}
        \begin{split}
            \int \frac{u^2}{h^4}\, d\mu_h \leqslant \liminf_{\upsilon \downarrow 0} \int (1-\eta_{\upsilon})\frac{u^2}{h^4}\, d\mu_h \lesssim_{p,q, \|\eta\|_{C^0}} \int \left|\frac{\partial u}{\partial \tau} \right|^2 d\mu_h + \|u(\cdot, \tau)\|_{H^1(\mu_h)}^2 + \int g^2\, d\mu_h + \underbrace{\lim_{\upsilon \downarrow 0}\int \chi_{[\upsilon, 2\upsilon]}\frac{(u')^2}{s^2}\, d\mu_h}_{=0},
        \end{split}
    \end{equation*} which follows from applying Fatou's lemma with respect to $\mu_{h_{\varrho(\tau)}}$ at a.e. fixed time $\tau \in I$ since $u'/s \in L^2(\mu_h)$ by (\ref{eqn9.51}) and $\chi_{[\nu, 2\nu]}, \eta_{\upsilon} \rightarrow 0$ pointwise a.e. on $[0, \infty)$. The dependence on $\eta$ can be removed once it is fixed.
\end{proof}

\begin{lemma}\label{lemma:firstOrderES1}
     Let $I = [T, \tau_0] \subset \subset (-\infty, 0)$, $u \colon [0, \infty) \times I \rightarrow \mathbb{R}$ a strong $L^2(\mu_h)$ solution to (\ref{eqn:localLinearEqn}). Then for a.e. $\tau \in I$: \begin{equation}
         \int s^2(u')^2\, d\mu_h \lesssim_{p,q} \|u(\cdot, \tau)\|_{H^1(\mu_h)}^2 + \int \frac{u^2}{h^4}\, d\mu_h + \int \left|\frac{\partial u}{\partial \tau}\right|^2 d\mu_h + \int g^2\, d\mu_h.
     \end{equation}
\end{lemma}
\begin{proof}
    Notice by assumption, we can deduce $su' \in H^1(\mu_{h_{\varrho(\tau)}})$ for a.e. $\tau \leqslant \tau_0$ via (\ref{eqn9.30}). In particular, we can multiply by $\frac{su'}{1+(h')^2} \in H^1(\mu_{h_{\varrho(\tau)}})$ on both sides of (\ref{eqn:localLinearEqn}) and integrating in space gives: \begin{equation}\label{eqn:firstOrdersu}
        \int \frac{\partial u}{\partial \tau}\frac{su'}{1+(h')^2}\, d\mu_h = \int \frac{1}{W_h}\frac{\partial}{\partial s}\left(\frac{W_h}{1+(h')^2}u'\right)\frac{su'}{1+(h')^2}\, d\mu_h + \int \left(\left(\frac{q-1}{h^2} + \frac{1}{2}\right)u + g\right)\frac{su'}{1+(h')^2}\, d\mu_h.
    \end{equation} Now observe that using the Leibniz rule, Corollary \ref{cor:HSProfileGradientBound}, (\ref{eqn:5.23}) and (\ref{eqn9.31}), the first term on RHS can be estimated as follows: \begin{equation*}
        \begin{split}
            \int \frac{1}{W_h}&\frac{\partial}{\partial s}\left(\frac{W_h}{1+(h')^2}u'\right)\frac{su'}{1+(h')^2}\, d\mu_h = \frac{1}{2}\int \frac{\partial}{\partial s}\left(\left(\frac{u'}{1+(h')^2}\right)^2\right) sW_hd\mathcal{L}^1 + \int \frac{sW_h'}{W_h}\left(\frac{u'}{1+(h')^2}\right)^2 d\mu_h \\
            & = \frac{1}{2} \int \left(\frac{sW_h'}{W_h} - 1\right)\left(\frac{u'}{1+(h')^2}\right)^2d\mu_h = \frac{1}{2}\left((p-1)(1+(h')^2) - \frac{s^2+h'hs}{2} - 1\right)\left(\frac{u'}{1+(h')^2}\right)^2d\mu_h \\
            & \leqslant \frac{-1}{4} \int \left(\frac{su'}{1+(h')^2}\right)^2d\mu_h + \frac{p-1}{2}\frac{n-1}{p-1}\int (u')^2\, d\mu_h = \frac{-1}{4} \int \left(\frac{u'}{1+(h')^2}\right)^2 d\mu_h + \frac{n-1}{2} \int (u')^2\, d\mu_h.
        \end{split} 
    \end{equation*} Similar to the proof of Lemma \ref{lemma:zerothOrderh2}, substituting the above into (\ref{eqn:firstOrdersu}), we can deduce by Young's inequality: \begin{equation*}
        \begin{split}
            \frac{1}{4} \int \left(\frac{su'}{1+(h')^2}\right)^2d\mu_h & \leqslant \frac{n-1}{2} \int (u')^2\, d\mu_h + \int \left|\frac{\partial u}{\partial \tau}\right|\left|\frac{su'}{1+(h')^2}\right|d\mu_h + \int \left(\left(\frac{q-1}{h^2} + \frac{1}{2}\right)u + g\right)\frac{su'}{1+(h')^2}\, d\mu_h \\
            & \leqslant C(p,q)\int \left(\left|\frac{\partial u}{\partial \tau}\right|^2 + (u')^2 + \frac{u^2}{h^4} + u^2 + g^2\right)d\mu_h + \frac{1}{8} \int \left(\frac{su'}{1+(h')^2}\right)^2d\mu_h.
        \end{split}
    \end{equation*} Rearranging the above inequality and applying Corollary \ref{cor:HSProfileGradientBound}, we obtain the required estimate on $su'$.
\end{proof}

\begin{lemma}\label{lemma:firstOrderHardyS}
    Let $I = [T, \tau_0] \subset \subset (-\infty, 0)$, $u \colon [0, \infty) \times I \rightarrow \mathbb{R}$ a strong $L^2(\mu_h)$ solution to (\ref{eqn:localLinearEqn}). Then for a.e. $\tau \in I$: \begin{equation}\label{eqn:firstOrderHardyS}
         \int \frac{(u')^2}{s^2}\, d\mu_h \lesssim_{p,q} \int u^2\, d\mu_h + \int \frac{u^2}{h^4}\, d\mu_h + \int \left|\frac{\partial u}{\partial \tau}\right|^2 d\mu_h + \int g^2\, d\mu_h.
     \end{equation}
\end{lemma}
\begin{proof}
    This is almost analogous to the proof of Lemma \ref{lemma:firstOrderES1}. One first notices that for a fixed $\upsilon > 0$, $(1-\eta_{\upsilon})\frac{u'/s}{1+(h')^2} \in H^1(\mu_h)$ is an admissible test function. Then following the same computation as in the proof of Lemma \ref{lemma:firstOrderES1}, we can control $(1-\eta_{\upsilon})\frac{u'}{s}$ in the $L^2(\mu_h)$ sense by RHS of (\ref{eqn:firstOrderHardyS}) from which the result follows by Fatou's lemma.
\end{proof}

\begin{prop}[Parabolic energy estimate II]\label{prop:parabolicEnergyEstH1H2}
    Let $\delta' \in (0, -\lambda_2)$ and $-\infty < T < \tau_0 \leqslant 0$. Consider the following IVP: \begin{equation}\label{eqn:IVPNoOGCor}
        \begin{dcases*}
            \quad\,\, \frac{\partial u}{\partial \tau} = \mathscr{L}_{h_{\varrho(\tau)}} u + g \quad \text{ on }\, (0, \infty) \times (T, \tau_0); \\
            u(\cdot, T) = 0 \qquad \qquad \quad\,\,\, \text{ on }\, (0, \infty).
        \end{dcases*}
    \end{equation} Let $u, g \colon [0, \infty) \times [T, \tau_0] \rightarrow \mathbb{R}$ solve the above IVP. Then writing $I = [T, \tau_0]$, we have: \begin{equation}\label{eqn9.59}
        \|u\|_{L^2_{\delta', I}H^2(\mu_h)} + \left\|\frac{\partial u}{\partial \tau}\right\|_{L^2_{\delta', I}L^2(\mu_h)} \lesssim_{p,q, \delta', r_1} \|u\|_{L^2_{\delta', I}L^2(\mu_h)} + \|g\|_{L^2_{\delta', I}L^2(\mu_h)}.
    \end{equation}
\end{prop}
\begin{proof}
    Applying Lemmas \ref{lemma:zerothOrderh2}, \ref{lemma:firstOrderES1}, \ref{lemma:firstOrderHardyS} to (\ref{eqn:secondOrderL2Space}) and integrating in time against $e^{-2\delta'\tau}$, this now follows by (\ref{eqn:parabolicEnergyEstH1H1}).
\end{proof}

\noindent Using (\ref{eqn9.24}), we can incorporate the orthogonality correction term into the energy estimate, which we briefly describe below.

\begin{prop}[Parabolic energy estimate for non-local equation]
     There exists some $\overline{\tau}_0 = \overline{\tau}_0(p,q, \delta', r_1) \ll -1$ such that the following holds. Let $\delta' \in (0, -\lambda_2)$ and $-\infty < T < \tau_0 \leqslant \overline{\tau}_0$. Consider the IVP associated to (\ref{eqn9.4}) on the time interval $[T, \tau_0] \subset \subset (-\infty, 0]$: \begin{equation}\label{eqn:IVPNonLocal}
        \begin{dcases*}
            \quad\,\, \frac{\partial u}{\partial \tau} = \mathscr{L}_{h_{\varrho(\tau)}} u + \left(g - C_{\varrho(\tau)}(u) \right) \quad \text{ on }\, (0, \infty) \times (T, \tau_0); \\
            u(\cdot, T) = 0 \qquad \qquad \qquad \qquad\quad\qquad\,\,\, \text{ on }\, (0, \infty);
        \end{dcases*}
    \end{equation} where $C_{\varrho(\tau)}(u)$ is given as in (\ref{eqn9.8}) and (\ref{eqn9.9}). Let $u, g \colon [0, \infty) \times [T, \tau_0] \rightarrow \mathbb{R}$ solve the above IVP in the strong $L^2(\mu_h)$ sense. Then writing $I = [T, \tau_0]$ as usual, the following energy estimate holds: \begin{equation}\label{eqn:fullParabolicL2EnergyEst}
        \|u\|_{L^2_{\delta', I}H^2(\mu_h)} + \left\|\frac{\partial u}{\partial \tau}\right\|_{L^2_{\delta', I}L^2(\mu_h)} \lesssim_{p,q, \delta', r_1} \|u\|_{L^2_{\delta', I}L^2(\mu_h)} + \|g\|_{L^2_{\delta', I}L^2(\mu_h)}.
    \end{equation}
\end{prop}
\begin{proof}
    This follows from applying the above estimate (\ref{eqn9.59}) with inhomogeneity $g - C_{\varrho(\tau)}(u)$ and (\ref{eqn9.24}). Indeed: \begin{equation*}
        \begin{split}
            \int_T^{\tau_0} e^{-2\delta'\tau}\left( \left\| \frac{\partial u}{\partial \tau}\right\|_{L^2(\mu_h)}^2 + \left\|u\right\|_{H^2(\mu_h)}^2 \right) d\tau & \leqslant C(p,q, \delta',r_1) \int_T^{\tau_0} e^{-2\delta'\tau}\left( \|u\|_{L^2(\mu_h)}^2 + \|g(\cdot, \tau) - C_{\varrho(\tau)}(u)\|_{L^2(\mu_h)}^2 \right)d\tau \\
            \leqslant C(p,q, \delta', r_1) & \int_T^{\tau_0} e^{-2\delta'\tau}\left( \|u\|_{L^2(\mu_h)}^2 + \|g\|_{L^2(\mu_h)}^2 + \varrho^2(\tau)\|u\|_{H^2(\mu_h)}^2 \right)d\tau.
        \end{split}
    \end{equation*} Since $\varrho$ satisfies Assumption \ref{asumpn:TimeParameter}, $\varrho$ is monotone non-decreasing and $\varrho(\tau) \searrow 0$ as $\tau \searrow -\infty$, which implies that it suffices to choose $\overline{\tau}_0(p,q,\delta', r_1) \ll -1$ such that the $L^2_{\delta,I}H^2(\mu_h)$ term can be absorbed into LHS.
\end{proof}

\subsubsection{$L^2$ nonconcentration estimate and full a priori energy estimates}

To obtain an a priori estimate for the solution to the linearised equation (\ref{eqn9.4}), we will need to derive an $L^2$ non-concentration inequality to manage the blow-up behaviour near the conical singularity at $s = 0$. Let $\zeta \colon [0, \infty) \rightarrow [0,1]$ be a smooth, non-increasing cut-off function such that: \begin{equation*}
    \zeta \equiv 1 \,\,\,\text{ on }\,\, [0, \theta] \quad \text{and} \quad \operatorname{supp} \zeta \subset [0, 2\theta].
\end{equation*} where we choose $0 < \theta= \theta(n) \ll 1$ using Proposition \ref{prop:MinSurfAsympSummary} such that $h_1(s) = 1 + \frac{q-1}{2p}s^2 + \mathcal{O}(s^4)$ for all $s \in [0, 2\theta]$. Now the rescaled cut-off $\zeta_{\varrho}(s) := \zeta(\frac{s}{\varrho})$ by an arbitrary $\varrho \in (0, \infty)$ satisfies: \begin{equation}
    \zeta_{\varrho} \equiv 1\,\,\, \text{ on }\,\, [0,\varrho\theta]; \quad \operatorname{supp}\zeta_{\varrho} \subset [0, 2\theta\varrho]; \quad |\zeta_{\varrho}'(s)| = \frac{1}{\varrho}|\zeta'| \lesssim_{n} \frac{1}{\varrho},
\end{equation} 

\begin{lemma}
    For all $\varrho \in (0, \infty)$ and $u \in H^1(\mu_{h_{\varrho}})$, the following Poincar\'{e}-type inequality holds: \begin{equation}\label{eqn:MVPoincare}
        \int \zeta_{\varrho}^2u^2\, d\mu_{h_{\varrho}} \leqslant C(p,q)\left(\int_{\theta\varrho}^{2\theta\varrho} u^2\, d\mu_{h_{\varrho}} + \varrho^2 \int \zeta_{\varrho}^2(u')^2\, d\mu_{h_{\varrho}}\right).
    \end{equation}   
\end{lemma}
\begin{proof}
    This is essentially a direct consequence of the Poincar\'{e} inequality on balls. Indeed, rescaling the asymptotics near the origin, we can deduce that $W_{h_{\varrho}}$ is uniformly equivalent to $\varrho^{q-1}s^{p-1}$ on small scales. More precisely, we have by our choice of $0 < \theta(n) \ll 1$: \begin{equation*}
       \varrho^{q-1}s^{p-1} \lesssim_{p,q} \frac{s^{p-1}\varrho^{q-1}}{\sqrt{1 + \|h_1'\|_{\infty}^2}} e^{-\theta^2\varrho_0(0)^2} \leqslant W_{h_{\varrho}}(s) = \frac{s^{p-1}h_{\varrho}(s)^{q-1}}{\sqrt{1 + h_{\varrho}'(s)^2}}e^{-\frac{s^2 + h_{\varrho}(s)^2}{4}} \lesssim_{p,q} \varrho^{q-1}s^{p-1}  \quad \text{ for all }\,\, s \in [0, 2\theta\varrho],
    \end{equation*} which holds for any $\varrho \leqslant \varrho_0(0)$. In particular, we obtain $\mu_{h_{\varrho}} \sim_{p,q} \varrho^{q-1}s^{p-1}\mathcal{L}^1$ restricted to $[0, 2\theta\varrho]$. Now identifying $u$ and $\zeta$ with some radially symmetric functions over $\mathbb{R}^p$ as in Appendix \ref{appendix:RadialLiftRp}, we have via the coarea formula: \begin{equation*}
        \begin{split}
            \int_{B^p_{2\varrho}(0)} u^2 + |\nabla^{\mathbb{R}^p} u|^2\, dx & = \int_0^{2\varrho} \int_{\partial B^p_{s}(0)} u^2(|y|) + u'(|y|)^2 \,d\mathcal{H}^{p-1}(y)\, d\mathcal{L}^1(s) \\
            & = \omega_{p-1}\int_0^{2\varrho} (u^2(s) + u'(s)^2) \, s^{p-1}d\mathcal{L}^1(s) \lesssim_{p,q} \varrho^{1-q} \int_0^{2\varrho} (u^2 + (u')^2)\, d\mu_{h_{\varrho}} \leqslant \varrho^{1-q} \|u\|_{H^1(\mu_{h_{\varrho}})}^2,
        \end{split}
    \end{equation*} which gives $u \in H^1(B^p_{2\theta\varrho}(0))$. Now the trace theorem implies $\zeta_{\varrho} u \in H^1_0(B^p_{2\theta\varrho}(0))$ whose integral over $B^p_{2\theta\varrho}(0)$ must vanish, say by Stokes' theorem. The mean-value Poincar\'{e} inequality over the ball $B^p_{2\theta\varrho}(0)$ therefore gives us: \begin{equation*}
        \begin{split}
            \int_{B^p_{2\theta\varrho}(0)} \zeta_{\varrho}^2u^2\, dx & \leqslant 4\theta^2 C(p)\varrho^2 \int_{B^p_{2\theta\varrho}(0)} |\nabla^{\mathbb{R}^p}(\zeta_{\varrho} u)|^2\, dx \leqslant C(p,q)\varrho^2 \int_{B^p_{2\theta\varrho}(0)} \left(|\nabla^{\mathbb{R}^p} \zeta_{\varrho}|^2 u^2 + \zeta_{\varrho}^2|\nabla^{\mathbb{R}^p} u|^2\right) dx \\
            & \leqslant C(p,q)\varrho^2 \int_{B^p_{2\theta\varrho}(0)} \left(\zeta_{\varrho}'(|x|)^2u^2 + \zeta_{\varrho}^2|\nabla^{\mathbb{R}^p}u|^2\right) dx \\
            & \leqslant C(p,q)\|\zeta'\|_{\infty}\int_{A^p_{\theta\varrho, 2\theta\varrho}(0)} u^2 dx + C(p,q)\varrho^2 \int_{B^p_{2\theta\varrho}(0)} \zeta_{\varrho}^2|\nabla^{\mathbb{R}^p}u|^2\, dx,
        \end{split}
    \end{equation*} where the last inequality follows from the properties of the cut-off $\zeta_{\varrho}$. Using the coarea formula over a ball in $\mathbb{R}^p$ again gives: \begin{equation*}
        \begin{split}
            \int_0^{2\theta\varrho} \zeta_{\varrho}^2 u^2\, d\mu_{h_{\varrho}} & \leqslant C(p,q)\varrho^{q-1}\int_{B^p_{2\theta\varrho}(0)} \zeta_{\varrho}^2u^2 \, dx \leqslant C(p,q)\varrho^{q-1}\|\zeta'\|_{\infty} \int_{A^p_{\theta\varrho, 2\theta\varrho}(0)} u^2\, dx + \varrho^{q+1}\int_{B^p_{2\theta\varrho}(0)} \zeta_{\varrho}^2|\nabla^{\mathbb{R}^p}u|^2\, dx \\
            & \leqslant C(p,q, \|\zeta'\|_{\infty})\int_{\theta\varrho}^{2\theta\varrho} u^2\, d\mu_{h_{\varrho}} + C(p,q)\varrho^2 \int \zeta_{\varrho}^2(u')^2\, d\mu_{h_{\varrho}} \qedhere
        \end{split}
    \end{equation*}
\end{proof}

Now we rescale the cut-off near the conical singularity by our scaling parameter $\varrho = \varrho(\tau)$ satisfying Assumption \ref{asumpn:TimeParameter} and write $\zeta = \zeta_{\varrho(\tau)}$ for brevity. Notice we have: \begin{equation}
    \zeta(\cdot, \tau) \equiv 1 \,\text{ on }\, [0, \varrho(\tau)\theta]; \quad \operatorname{supp} \zeta(\cdot, \tau) \subset [0, 2\varrho(\tau)\theta); \quad \zeta'(\cdot, \tau) = \frac{1}{\varrho(\tau)}\zeta'\left(\frac{s}{\varrho(\tau)}\right); \quad \frac{\partial \zeta}{\partial \tau} = \frac{-s}{\varrho(\tau)}\frac{\Dot{\varrho}(\tau)}{\varrho(\tau)}\zeta'\left(\frac{s}{\varrho(\tau)}\right).
\end{equation} This cut-off will allow us to localise the $L^2$ energy estimates and work away from the tip region.

\begin{prop}[$L^2$ non-concentration inequality]\label{prop:L2NCIneq}
    Let $\delta' \in (0, -\lambda_2)$. There exists some $\overline{\tau}_0(p,q,\delta',r_1) \ll -1$ such that the following holds. Let $I = [T, \tau_0] \subset \subset (-\infty, \overline{\tau}_0]$, $g \in L^2_{\delta', I}L^2(\mu_h)$ and $u \in H^1_{\delta', I}L^2(\mu_h) \cap L^2_{\delta', I}H^2(\mu_h)$ a strong $L^2$ solution to the initial value problem (\ref{eqn:IVPNoOGCor}). Then we have near the tip region: \begin{equation}\label{eqn:L^2NCIneq}
        \int_T^{\tau_0} e^{-2\delta'\tau} \int_0^{\varrho(\tau)\theta} u^2(\cdot, \tau)\, d\mu_{h_{\varrho(\tau)}}\, d\tau \lesssim_{p,q, \delta', r_1} \int_T^{\tau_0} e^{-2\delta'\tau}\int_{\varrho(\tau)\theta}^{2\varrho(\tau)\theta} u^2(\cdot, \tau)\, d\mu_{h_{\varrho(\tau)}}\, d\tau + \int_T^{\tau_0} e^{2\delta'\tau}\|g(\cdot, \tau)\|_{L^2(\mu_{h_{\varrho(\tau)}})}^2\, d\tau.
    \end{equation}
\end{prop}
\begin{proof}
    Notice $(\zeta^2u)(\cdot, \tau) \in H^1(\mu_{h_{\varrho(\tau)}})$ for each time $\tau \in [T, \tau_0]$. Testing in the weak formulation gives: \begin{equation*}
        \int \zeta^2u\frac{\partial u}{\partial \tau} \, d\mu_h = - \int \frac{(\zeta^2u)'u'}{1 + (h')^2}\, d\mu_h + \int \left(\frac{q-1}{h^2} + \frac{1}{2}\right)\zeta^2u^2\, d\mu_h + \int \zeta^2ug\, d\mu_h.
    \end{equation*} Essentially using the Leibniz rule in time, we can rewrite the LHS as follows: \begin{equation*}
        \int \zeta^2u\frac{\partial u}{\partial \tau} \, d\mu_h = \frac{1}{2}\frac{\partial}{\partial \tau}\left( \int \zeta^2u^2\,d\mu_h \right) - \int \zeta\frac{\partial \zeta}{\partial \tau} u^2\, d\mu_h - \frac{1}{2}\int W_h^{-1}\frac{\partial W_h}{\partial \tau}\zeta^2u^2\, d\mu_h,
    \end{equation*} whereas using the construction of the cut-off function $\zeta$ and the fact that $\zeta'(\cdot, \tau)$ is supported over an annulus: \begin{equation*}
        \int \zeta\frac{\partial \zeta}{\partial \tau} u^2\, d\mu_h \leqslant \int_{\varrho(\tau)\theta}^{2\varrho(\tau)\theta} \zeta(\cdot, \tau)\frac{\Dot{\varrho}(\tau)}{\varrho(\tau)} \underbrace{\frac{s}{\varrho(\tau)}}_{\sim 1} |\zeta'(\cdot, \tau)|u^2(s, \tau)\, d\mu_{h_{\varrho(\tau)}}(s) \leqslant C(p,q, r_1) \int_{\varrho(\tau)\theta}^{2\varrho(\tau)\theta} u^2(\cdot, \tau)\, d\mu_{h_{\varrho(\tau)}}.
    \end{equation*} Moreover, using Corollary \ref{cor:HSProfileGradientBound}, Young's inequality with some $\varepsilon_1 > 0$, (\ref{eqn9.33}) and Remark \ref{rmk:strictStability}, we obtain: \begin{equation*}
        \begin{split}
            - \int \frac{(\zeta^2u)'u'}{1 + (h')^2}\,& d\mu_h + (q-1)\int \frac{\zeta^2u^2}{h^2}\, d\mu_h = -\int \frac{\zeta^2(u')^2}{1 + (h')^2}\, d\mu_h + (q-1)\int \frac{\zeta^2u^2}{h^2}\, d\mu_h + \int |\zeta'|\zeta \frac{u'u}{1 + (h')^2}\, d\mu_h \\
            & \leqslant -\left(\frac{p-1}{n-1} - \frac{q-1}{2}\mathfrak{K}_{p,q} - \frac{\varepsilon_1}{2} \right) \int \zeta^2(u')^2\, d\mu_h + C(p,q,\varepsilon_1)\int (\zeta')^2u^2\, d\mu_h + C(p,q) \int \zeta^2u^2\, d\mu_h \\
            & \leqslant -\underbrace{\left(\frac{p-1}{n-1} - (q-1)\mathfrak{K}_{p,q}\right)}_{ = \mathfrak{C}_{p,q} > 0}\int \zeta^2(u')^2\, d\mu_h + C(p,q)\left(\int \zeta^2u^2\, d\mu_h + \int_{\theta\varrho(\tau)}^{2\theta\varrho(\tau)} u^2\, d\mu_h \right),
        \end{split}
    \end{equation*} where the last line follows by picking $\varepsilon_1(p,q) = (q-1)\mathfrak{K}_{p,q} > 0$. Now a computation analogous to (\ref{eqn:EnergyEstI}) gives: \begin{equation*}
        \int \left(\frac{1}{2} + W_h^{-1}\frac{\partial W_h}{\partial \tau} \right)\zeta^2u^2\, d\mu_h + \int \zeta^2ug\, d\mu_h  \leqslant C(p,q, r_1)\int \zeta^2u^2\, d\mu_h + \frac{1}{2}\int g^2\, d\mu_h.
    \end{equation*} In particular, combining all the above inequalities, we obtain by applying (\ref{eqn:MVPoincare}): \begin{equation*}
        \begin{split}
            \frac{\partial}{\partial \tau}\left(\int\zeta^2u^2\, d\mu_h\right) & + \int \zeta^2(u')^2\, d\mu_h \leqslant C(p,q,r_1)\left( \int_{\theta\varrho(\tau)}^{2\theta\varrho(\tau)} u^2\, d\mu_h + \int \zeta^2u^2\, d\mu_h + \int g^2\, d\mu_h\right) \\
            & \leqslant C(p,q, \zeta, r_1) \left(\int_{\theta\varrho(\tau)}^{2\theta\varrho(\tau)} u^2 \,d\mu_h + \varrho(\tau)^2\int \zeta^2(u')^2\, d\mu_h + \int (\zeta')^2u^2\, d\mu_h + \int g^2\, d\mu_h \right).
        \end{split}
    \end{equation*} More concretely, we pick $\tau_0 \ll -1$ to absorb second term above into the LHS. Multiplying both sides of the above inequality by $\varrho(\tau)^2$ and using $\frac{\Dot{\varrho}(\tau)}{\varrho(\tau)} \sim_{r_1} 1$, as well as the Poincar\'{e}-type inequality (\ref{eqn:MVPoincare}), we can deduce: \begin{equation*}
        \begin{split}
           \frac{\partial}{\partial \tau}\left( \varrho(\tau)^2\int \zeta^2u^2\, d\mu_h \right) + \int \zeta^2u^2\, d\mu_h  & \leqslant 2\varrho(\tau_0)^2\frac{\Dot{\varrho}(\tau)}{\varrho(\tau)} \int \zeta^2u^2\, d\mu_h + \varrho(\tau)^2\frac{\partial}{\partial \tau}\left(\int \zeta^2u^2\, d\mu_h\right) \\
           & \qquad + C(p,q)\left(\int_{\theta\varrho(\tau)}^{2\theta\varrho(\tau)} u^2\, d\mu_h + \varrho(\tau)^2 \int \zeta^2(u')^2\, d\mu_h\right) \\
           & \lesssim_{p,q,r_1} \varrho(\tau_0)^2 \int \zeta^2u^2\, d\mu_h + \int_{\theta\varrho(\tau)}^{2\theta\varrho(\tau)} u^2\, d\mu_h + \int g^2\, d\mu_h
        \end{split}
    \end{equation*} where we pick $\overline{\tau}_0(p,q,r_1) \ll -1$ such that the first term can be absorbed into LHS. Now multiplying both sides of the resulting inequality by $e^{-2\delta'\tau}$, we obtain by a similar computation: \begin{equation*}
        \frac{\partial}{\partial \tau}\left(e^{-2\delta'\tau}\varrho(\tau)^2\int \zeta^2u^2\, d\mu_h\right) + e^{-2\delta'\tau}\int \zeta^2u^2\, d\mu_h \lesssim \varrho(\tau)^2e^{-2\delta'\tau}\int \zeta^2u^2\, d\mu_h + e^{-2\delta'\tau} \int g^2\, d\mu_h + e^{-2\delta'\tau}\int_{\theta\varrho(\tau)}^{2\theta\varrho(\tau)} u^2\, d\mu_h,
    \end{equation*} where the implicit constant now depends on $p,q,\delta', r_1$. up to picking smaller $\overline{\tau}_0(p,q, \delta', r_1) \ll -1$, we can again absorb the first term into LHS. Then integrating the above, we get the required estimate from the properties of $\zeta$.
\end{proof}

\begin{prop}
    Let $\delta' \in (0, -\lambda_2)$. There exists some $\overline{\tau}_0(p,q,\delta',r_1) \ll -1$ sufficiently small such that the following holds. Let $I = [T, \tau_0] \subset \subset (-\infty, \overline{\tau}_0]$, $g \in L^2_{\delta', I}L^2(\mu_h)$ and $u \in H^1_{\delta', I}L^2(\mu_h) \cap L^2_{\delta', I}H^2(\mu_h)$ satisfying (\ref{eqn:OGcondition12}). If $u,g$ solve the IVP (\ref{eqn:IVPNoOGCor}), then the following estimate holds: \begin{equation}\label{eqn:L2NonConcentrationIneqOGCond}
        \int_T^{\tau_0} e^{-2\delta'\tau}\|u(\cdot, \tau)\|_{L^2(\mu_f)}^2\, d\tau \lesssim_{p,q, \delta', r_1} \int_T^{\tau_0} e^{-2\delta'\tau} \|g(\cdot, \tau)\|_{L^2(\mu_h)}^2\, d\tau.
    \end{equation} In particular, if $g$ satisfies (\ref{eqn:OGcondition12}) and $u$ solves (\ref{eqn:IVPNonLocal}), then $u$ automatically satisfies (\ref{eqn:OGcondition12}) and the same energy estimate holds.
\end{prop}
\begin{proof}
    By (\ref{eqn9.22}) and the initial condition, we have $\|u(\cdot, T)\|_{L^2(\mu_f)} \lesssim_{p,q} \|u(\cdot, T)\|_{L^2(\mu_{h_{\varrho(T)}})} = 0$. Now notice: \begin{equation*}
        \begin{split}
           \frac{1}{2} \frac{\partial}{\partial \tau} \|u(\cdot, \tau)\|_{L^2(\mu_f)}^2 & = \left\langle \frac{\partial u}{\partial \tau}, u(\cdot, \tau) \right\rangle_{L^2(\mu_f)} = \left\langle \mathscr{L}_{h_{\varrho(\tau)}}u + g, u(\cdot, \tau) \right\rangle_{L^2(\mu_f)}\\
            & = \left\langle \mathscr{L}_{f_{\mathbf{C}_{p,q}}}u, u(\cdot, \tau) \right\rangle_{L^2(\mu_f)} +  \left\langle \left(\mathscr{L}_{h_{\varrho(\tau)}} - \mathscr{L}_{f_{\mathbf{C}_{p,q}}}\right)u, u(\cdot, \tau) \right\rangle_{L^2(\mu_f)} + \langle g, u \rangle_{L^2(\mu_f)}.
        \end{split}
    \end{equation*} Since $u$ satisfies the orthogonality condition (\ref{eqn:OGcondition12}), we can write $u(\cdot, \tau) = \sum_{i \geqslant 3} u_i(\tau)\varphi_i$ and thus: \begin{equation*}
        \left\langle \mathscr{L}_{f_{\mathbf{C}_{p,q}}}u, u(\cdot, \tau) \right\rangle_{L^2(\mu_f)} = \sum_{i,j \geqslant 2} u_i(\tau)u_j(\tau) \left\langle \mathscr{L}_{f_{\mathbf{C}_{p,q}}}\varphi_i, \varphi_j \right\rangle_{L^2(\mu_f)} = -\sum_{i \geqslant 3}\lambda_iu_i^2(\tau) \leqslant 0.
    \end{equation*} In what follows, any implicit constants only depend on $p,q, \delta', r_1$. Now by the Cauchy-Schwarz inequality and (\ref{eqn9.18}): \begin{equation*}
        \begin{split}
            \left|\left\langle \left(\mathscr{L}_{h_{\varrho(\tau)}} - \mathscr{L}_{f_{\mathbf{C}_{p,q}}}\right)u, u(\cdot, \tau) \right\rangle_{L^2(\mu_f)}\right| & \lesssim \varrho(\tau) \int \left(s^{-1}|u''| + (1 + s^{-2})|u'| + (s + s^{-1} + s^{-3})|u|\right)|u|\, d\mu_f \\
            \lesssim \varrho(\tau)&\left( \left\|\frac{u}{s}\right\|_{L^2(\mu_f)}\|u''\|_{L^2(\mu_f)} + \left\|\frac{u'}{s}\right\|_{L^2(\mu_f)}\left\|\frac{u}{s}\right\|_{L^2(\mu_f)} + \|u'\|_{L^2(\mu_f)}\|u\|_{L^2(\mu_f)} \right) \\
            + &\varrho(\tau)\left(\|su\|_{L^2(\mu_f)}\|u\|_{L^2(\mu_f)} + \left\|\frac{u}{s}\right\|_{L^2(\mu_f)}\|u\|_{L^2(\mu_f)} + \left\|\frac{u}{s^2}\right\|_{L^2(\mu_f)}\left\|\frac{u}{s}\right\|_{L^2(\mu_f)}\right),
        \end{split}
    \end{equation*} whereas from using (\ref{eqn:ESineqCone}) and (\ref{eqn3.1}) (see also Remark \ref{rmk:HardyExtension}), the RHS is bounded by $\varrho(\overline{\tau}_0)\|u(\cdot, \tau)\|_{H^2(\mu_f)}^2$. By Young's inequality: \begin{equation*}
        \left|\langle g, u(\cdot, \tau) \rangle_{L^2(\mu_f)}\right| \leqslant \frac{1}{2\varepsilon}\|g(\cdot, \tau)\|_{L^2(\mu_f)}^2 + 2\varepsilon\|u(\cdot, \tau)\|_{L^2(\mu_f)}^2.
    \end{equation*} Notice if $u,g$ solve (\ref{eqn:IVPNonLocal}), then we also need the following estimate on the correction term: \begin{equation*}
        |\langle C_{\varrho(\tau)}(u), u \rangle_{L^2(\mu_f)}| \lesssim \sum_{i,j=1,2} |d_i^{\varrho}(u, \tau)|\langle \phi_{j, \varrho(\tau)}, u \rangle_{L^2(\mu_f)}| \lesssim \varrho(\overline{\tau}_0)\|u(\cdot, \tau)\|_{H^2(\mu_f)}^2.
    \end{equation*} Now combining the above inequalities, we can find $C = C(p,q,\delta', r_1) \in (0, \infty)$ such that:\begin{equation*}
        \begin{split}
            \frac{1}{2}\frac{\partial}{\partial \tau}\left(e^{-2\delta'\tau}\|u(\cdot, \tau)\|_{L^2(\mu_f)}\right) \leqslant -2(\delta' - \varepsilon)e^{-2\delta'\tau}\|u\|_{L^2(\mu_f)}^2 + C\left(\frac{1}{2\varepsilon}e^{-2\delta'\tau}\|g\|_{L^2(\mu_{h_{\varrho(\tau)}})}^2 + \varrho(\overline{\tau}_0)e^{-2\delta'\tau}\|u\|_{H^2(\mu_{h_{\varrho(\tau)}})}^2\right),
        \end{split}
    \end{equation*} Integrating in time and applying (\ref{eqn:fullParabolicL2EnergyEst}) gives us for some constant $\overline{C}_0 = \overline{C}_0(p,q,\delta', r_1) \in (0, \infty)$: \begin{equation*}
        \begin{split}
            0 \leqslant e^{-2\delta'\tau_0}\|u(\cdot, \tau_0)\|_{L^2(\mu_f)}^2 & \leqslant -(2(\delta'-\varepsilon) - C\varrho(\overline{\tau}_0)) \int_T^{\tau_0} e^{-2\delta'\tau}\|u(\cdot, \tau)\|_{L^2(\mu_f)}^2\, d\tau + \overline{C}_0\int_T^{\tau_0} e^{-2\delta'\tau}\|g(\cdot, \tau)\|_{L^2(\mu_{h_{\varrho(\tau)}})}^2\, d\tau,
        \end{split}
    \end{equation*} Since $\delta' \in (0, -\lambda_2)$, it remains to pick $\varepsilon \ll 1$, $\overline{\tau}_0 \ll -1$ sufficiently small, depending only on $p,q,\delta',r_1$.
\end{proof}

\begin{cor}[Parabolic energy estimate II]\label{cor:FullParabolicEnergyEst}
    Let $\delta' \in (0, -\lambda_2)$. There exists some $\overline{\tau}_0(p,q,\delta', r_1) \ll -1$ such that the following holds. Let $I = [T, \tau_0] \subset \subset (-\infty, \overline{\tau}_0]$, $g \in L^2_{\delta', I}L^2(\mu_h)$ and $u \in L^2_{\delta', I}H^2(\mu_h) \cap H^1_{\delta', I}L^2(\mu_h)$ satisfying (\ref{eqn:OGcondition12}). If $u,g$ solve (\ref{eqn:IVPNoOGCor}), then we have: \begin{equation}\label{eqn:L2nonConcentration}
        \int_T^{\tau_0} e^{-2\delta'\tau}\|u(\cdot, \tau)\|_{L^2(\mu_{h_{\varrho(\tau)}})}^2\, d\tau \lesssim_{p,q,\delta, \varphi} \int_T^{\tau_0} e^{-2\delta'\tau} \|g(\cdot, \tau)\|_{L^2(\mu_{h_{\varrho(\tau)}})}^2\, d\tau.
    \end{equation} In particular, the following a priori estimate holds for any solution to the linear problem (\ref{eqn:IVPNoOGCor}): \begin{equation}\label{eqn:fullAPriori0}
        \int_T^{\tau_0} e^{-2\delta'\tau}\left(\left\|\frac{\partial u}{\partial \tau}\right\|_{L^2(\mu_{h_{\varrho(\tau)}})}^2 + \|u(\cdot, \tau)\|_{H^2(\mu_{h_{\varrho(\tau)}})}^2\right)d\tau \lesssim_{p,q,\delta', \varphi} \int_T^{\tau_0} e^{-2\delta'\tau} \|g(\cdot, \tau)\|_{L^2(\mu_{h_{\varrho(\tau)}})}^2\, d\tau.
    \end{equation} Moreover, if $u,g$ solve the non-local problem (\ref{eqn:IVPNonLocal}), then the same estimate holds as above.
\end{cor}
\begin{proof}
    By (\ref{eqn:ConeHSRhoDensityComparisonII}) on $[\varrho(\tau)\theta, \infty)$, we can use (\ref{eqn:L2NonConcentrationIneqOGCond}) and the $L^2$ non-concentration estimate (\ref{eqn:L^2NCIneq}) to deduce: \begin{equation*}
        \begin{split}
            \int_T^{\tau_0} e^{-2\delta'\tau}\|u\|_{L^2(\mu_{h_{\varrho(\tau)}})}^2\, d\tau & = \int_T^{\tau_0} e^{-2\delta'\tau}\left(\int_0^{\varrho(\tau)\theta} u^2\, d\mu_{h_{\varrho(\tau)}} + \int_{\varrho(\tau)\theta}^{\infty} u^2\, d\mu_{h_{\varrho(\tau)}} \right) d\tau \\
            & \lesssim_{p,q,\delta', r_1} \int_T^{\tau_0} e^{-2\delta'\tau} \int_{\varrho(\tau)\theta}^{\infty} u^2\, d\mu_{h_{\varrho(\tau)}}\, d\tau + \int_T^{\tau_0} e^{-2\delta'\tau}\|g\|_{L^2(\mu_{h_{\varrho(\tau)}})}^2\, d\tau \\
            & \lesssim_{p,q} \int_T^{\tau_0} e^{-2\delta'\tau}\left(\|u\|_{L^2(\mu_f)}^2 + \|g\|_{L^2(\mu_{h_{\varrho(\tau)}})}^2\right) d\tau \lesssim_{p,q,\delta', r_1} \int_T^{\tau_0} e^{-2\delta'\tau}\|g\|_{L^2(\mu_{h_{\varrho(\tau)}})}^2\,d\tau,  
        \end{split}
    \end{equation*} where we remark that $-\infty < T < \tau_0 \leqslant \overline{\tau}_0 \ll -1$ are chosen as in Proposition \ref{prop:L2NCIneq}.
\end{proof}

\subsection{Existence of ancient $L^2$ solution to the non-local linearised problem} 

\begin{defn}[Weak formulation]
    Let $g \in L^2_{\delta'}L^2(\mu_h)$, $\Omega \subset (0, \infty)$ open, $I \subset (-\infty, 0]$ an interval and the equation: \begin{equation}\label{eqn:linearEqn0}
        \frac{\partial u}{\partial \tau} = \mathscr{L}_{h_{\varrho(\tau)}}u + g \quad \text{ on }\,\, \Omega \times I \subset [0, \infty) \times (-\infty, 0].
    \end{equation} We say $u \in L^2_{\delta'}H^1(\mu_h) \cap H^1_{\delta'}L^2(\mu_h)$ defines a weak solution to (\ref{eqn:linearEqn0}) if for all $\psi \in C^{\infty}_c(\Omega \times I)$: \begin{equation} \label{eqn:weakFormh}
        \int_I \int_{\Omega} \psi \frac{\partial u}{\partial \tau} \, d\mu_{h_{\varrho(\tau)}}\, d\tau = - \int_I \int_{\Omega} \frac{\psi'u'}{1 + (h')^2}\, d\mu_{h_{\varrho(\tau)}}\, d\tau + \int_I \int_{\Omega} \psi\left( \left(\frac{q-1}{h^2} + \frac{1}{2}\right)u + g\right)\, d\mu_{h_{\varrho(\tau)}}\, d\tau 
    \end{equation} 
\end{defn}
\begin{rmk}
    Using the Cauchy-Schwarz inequality and the Hardy-type inequality (\ref{eqn9.33}), we can see that (\ref{eqn:weakFormh}) induces continuous bilinear forms in $u,\psi$ with respect to the following parabolic Sobolev norms over $\Omega \times I$, i.e. for each $k \geqslant 0$: \begin{equation*}
        \|v\|_{k, \Omega, I}^2 := \int_I e^{-2\delta'\tau}\left( \sum_{i \leqslant k} \int_{\Omega} (v^{(i)})^2 \, d\mu_{h_{\varrho(\tau)}} + \int_{\Omega} \left|\frac{\partial v}{\partial \tau}\right|^2 \right) d\tau.
    \end{equation*}
\end{rmk}

To invoke the standard short-time existence results for parabolic equations and compactness theory, one needs to work with respect to a fixed underlying space. We will now show that any nearby HS leaves of strictly positive scale are uniformly comparable, whence one can equivalently work with the weak formulation on the scale-$1$ leaf.

\begin{lemma}[Local comparison with scale-$1$ Hardt-Simon]\label{lemma:locUnifEqui920}
    Let $\rho_1, \rho_2 \in (0, \infty)$. Then the weighted Gaussian density $W_{h_{\varrho}}$ is uniformly equivalent to the density at scale-$1$ $W_{h_1}$, i.e. we have: \begin{equation}
        0 < c_{p,q,\rho_1, \rho_2} \leqslant \frac{W_{h_{\varrho}}(s)}{W_{h_1}(s)} \leqslant C_{p,q,\rho_1,\rho_2} < \infty \quad \text{ for all }\,\, (\varrho, s) \in [\rho_1, \rho_2] \times [0, \infty).
    \end{equation}
\end{lemma}
\begin{proof}
    Notice via a straight-forward computation, we can deduce for all $(\varrho, s) \in [\rho_1, \rho_2] \times [0,\infty)$: \begin{equation*}
        \frac{W_{h_{\varrho}}(s)}{W_{h_1}(s)} = \sqrt{\frac{1 + h_1'(s)^2}{1 + h_1'(\frac{s}{\varrho})^2}}\left(\frac{h_{\varrho}(s)}{h_1(s)}\right)^{q-1}\exp\left(\frac{1}{4}\left(h_1^2(s) - h_{\varrho}^2(s)\right)\right).
    \end{equation*}
    Using (\ref{eqn5.13}), the first factor is uniformly bounded from above and below away from zero depending only on $p,q$. Since $h_{\varrho}$ is asymptotically conical for any fixed $\varrho$, the second factor is asymptotically close to $1$. Thus we can find some $\mathfrak{s}_* = \mathfrak{s}_*(p,q) \gg 1$ where $h_{\varrho}(s)/h_1(s) \in (1/2, 2)$ for all $s \geqslant \mathfrak{s}_*$. By Corollary \ref{cor:HSRescaledProfileEst} and the one-sidedness of HS profiles, $h_{\varrho}/h_1$ is also uniformly bounded from above and below by some positive constant depending on $\varrho_1, \mathfrak{s}_*(p,q)$.
    Now again by Lemma \ref{prop:MinSurfAsympSummary}, we obtain: \begin{equation*}
        |h_{\varrho}^2(s) - h_1^2(s)| \leqslant (|h_{\varrho}(s)| + |h_1(s)|)(|h_{\varrho}(s) - f(s)| + |h_1(s) - f(s)|) \lesssim_{p,q,\varrho_1, \varrho_2} (1+s)^{1-\gamma_-} + (1+s)^{-2\gamma_-} \lesssim_n (1+s)^{1-\gamma_-},
    \end{equation*} which is monotone non-increasing and bounded near $s = 0$. Thus the exponential term is also bounded non-degenerate.
\end{proof}

Let $g \in L^2_{\delta'}L^2(\mu_h)$ be fixed. Notice by (\ref{eqn5.18}) and (\ref{eqn:5.23}), the coefficients of the operator $\mathscr{L}_{h_{\varrho(\tau)}}$ are bounded in the $C^1$ sense over any bounded parabolic cylinder.

Standard short-time existence and uniqueness theory for parabolic equations implies for each $R \in (0, \infty)$ and $T \ll \overline{\tau}_0$, there exists some $t_{R, T} > 0$ and $u^{R, T} \in L^2([T, T + t_{R, T}]; H^1(\mu_{h_1})) \cap H^1([T, T+t_{R, T}]; L^2(\mu_{h_1}))$ which, after extension by zero in space, defines a weak solution to the Dirichlet problem: \begin{equation}\label{eqn:localisedDirichlet1}
    \begin{dcases*}
        \, \frac{\partial u}{\partial \tau} = \mathscr{L}_{h_{\varrho(\tau)}} u + g \quad \text{ on }\,\, (R^{-1}, R) \times (T, T+t_{R, T}); \\
        \quad u = 0 \qquad \qquad \quad\,\,\, \text{ on }\,\, \left( (R^{-1}, R) \times \{T\} \right) \cup \left( \{R^{-1}, R\} \times [T, T+t_{R, T}] \right).
    \end{dcases*}
\end{equation} 

Following the same strategy as in the proof of Lemma \ref{lemma:parabolicEnergyEstH1H1}, we obtain similar a priori energy estimates for solutions to (\ref{eqn:localLinearEqn}) over $(R^{-1}, R) \times (t_1, t_2)$ where $|t_1 - t_2| \ll 1$. For brevity, we will adopt the short-hand notation in the following lemma: \begin{equation*}
    \|v(\cdot, \tau)\|_{k,R,\varrho(\tau)}^2 = \int_{\frac{1}{R}}^R \sum_{j = 0}^k (v^{(k)})^2\, d\mu_{h_{\varrho(\tau)}} \quad \text{ for all }\,\, k \in \mathbb{N}_0.
\end{equation*}

\begin{prop}[Local-in-spacetime existence]\label{prop:localExistenceL2}
    Let $g \in L^2_{\delta'}L^2(\mu_h)$. There exists some $0 < \widetilde{\tau}_0 = \widetilde{\tau}_0(p,q,\delta',r_1) \ll 1$ such that the following holds: for any $-\infty < T+1 < \overline{\tau}_0$ with $\overline{\tau}_0 \ll -1$ as in Corollary \ref{cor:FullParabolicEnergyEst}, denoting by $I = [T, T + \widetilde{\tau}_0]$ and $\Omega_{R, T} := (R^{-1}, R) \times I$ as usual, there exists some strong $L^2$ solution $u_{R, T}$ to the following IVP: \begin{equation}
        \begin{dcases*}
        \, \frac{\partial u_{R, T}}{\partial \tau} = \mathscr{L}_{h_{\varrho(\tau)}} u_{R,T} + g \quad \text{ on }\, \Omega_{R, T}; \\
        \quad u_{R, T} = 0 \qquad \qquad \qquad\quad \text{ on }\,\, \partial_P \Omega_{R, T}.
    \end{dcases*}
    \end{equation}
\end{prop}
\begin{proof}
    Suppose for now $g$ is a smooth forcing. By standard parabolic theory, there exists some $t_{R, T} \in (0, 1/2)$ (up to truncation) and a smooth solution $u_{R, T}$ to (\ref{eqn:localLinearEqn}) on $(R^{-1}, R) \times (T, T+t_{R, T})$ where $u_{R, T}(\cdot, T) = 0$ on $(R^{-1}, R)$ and $u_{R, T} = 0$ on the lateral boundary $\{R^{-1}, R\} \times (T, T+t_{R, T})$. We claim that the following a priori energy estimate holds.

    \begin{claim}[$H^1_{\tau}L^2_s$, $L^{\infty}_{\tau}H^1_s$ and $L^2_{\tau}H^1_s$ estimates]
        There exists some $\mathfrak{c} = \mathfrak{c}(p,q,\delta', r_1) \ll 1$ such that the following holds. Let $t_1,t_2 \leqslant \overline{\tau}_0$ such that $|t_1-t_2| < \mathfrak{c}$. Let $u_R$ be a weak solution to (\ref{eqn:localLinearEqn}) on $\Omega_R = (R^{-1}, R) \times (t_1, t_2)$ where $u_R = 0$ on the lateral boundary $\{R^{-1}, R\} \times [t_1, t_2]$. Then writing $I = [t_1, t_2]$, we have: \begin{equation}\label{eqn:aprioriEstLoc921}
            \begin{split}
                \sup_{\tau \in I} e^{-2\delta'\tau}\|u_R(\cdot, \tau)\|_{1, R, \varrho(\tau)}^2 + & \int_I e^{-2\delta'\tau}\left(\|u_R(\cdot, \tau)\|_{1, R, \varrho(\tau)}^2 + \left\|\frac{\partial u_R}{\partial \tau}\right\|_{0, R, \varrho(\tau)}^2\right)d\tau \\
                & \lesssim_{p,q, \delta', r_1} e^{-2\delta't_1}\|u_R(\cdot, t_1)\|_{1, R, \varrho(t_1)}^2 + \int_I e^{-2\delta'\tau}\|g(\cdot, \tau)\|_{L^2(\mu_{h_{\varrho(\tau)}})}^2\, d\tau.
            \end{split}
        \end{equation} 
    \end{claim}
    \begin{proof}[Proof of claim]
        Indeed, notice $\frac{\partial u_R}{\partial \tau}$ also vanishes on the lateral boundary of $\Omega_R := (R^{-1}, R) \times (t_1, t_2)$. Then multiplying both sides of (\ref{eqn:localLinearEqn}) by $u_R$ and/or $\frac{\partial u_R}{\partial \tau}$ and integrating by parts, we have by a similar computation as in the proof of Lemma \ref{lemma:parabolicEnergyEstH1H1} using (\ref{eqn9.30}) and (\ref{eqn9.33}): \begin{equation*}
            \begin{split}
                \sup_{\tau \in [t_1, t_2]} e^{-2\delta'\tau}&\|u_R\|_{1, R, \varrho(\tau)}^2 + \int_{t_1}^{t_2} e^{-2\delta'\tau}\left(\|u_R\|_{1, R, \varrho(\tau)}^2 + \left\|\frac{\partial u_R}{\partial \tau}\right\|_{0, R, \varrho(\tau)}^2\right) d\tau \lesssim \int_{t_1}^{t_2} e^{-2\delta'\tau}(\|u_R\|_{0,R,\varrho(\tau)}^2 + \|g\|_{L^2(\mu_h)}^2)\, d\tau \\
                & \lesssim |t_1 - t_2|\sup_{\tau \in [t_1, t_2]} e^{-2\delta'\tau}\|u_R(\cdot, \tau)\|_{0, R, \varrho(\tau)}^2 + \int_{t_1}^{t_2} e^{-2\delta'\tau}\|g(\cdot, \tau)\|_{L^2(\mu_h)}^2\, d\tau + e^{-2\delta't_1}\|u_R(\cdot, t_1)\|_{1, R, \varrho(t_1)}^2.
            \end{split} 
        \end{equation*} In particular, we can absorb the $L^{\infty}_{\tau}L^2_s$ term into LHS by picking $\mathfrak{c} = \mathfrak{c}(p,q,\delta',r_1) \ll 1$ sufficiently small.
    \end{proof}
    
    Up to truncation again, we can assume without loss of generality $t_{R, T} \leqslant \mathfrak{c}$ and set $\widetilde{\tau}_0 = \min\{\mathfrak{c}, 1\} > 0$. Since the weights $e^{\delta'\tau}$ and $W_{h_{\varrho(\tau)}}$ are uniformly bounded on compact sets, the uniform energy estimate (\ref{eqn:aprioriEstLoc921}) allows us to restart the linear flow at time $\tau = T+t_{R, T} - \epsilon$ with $\epsilon \ll 1$ and extend the flow as long as the solution remains bounded in the $L^2_{\tau}H^1_s$ and $H^1_{\tau}L^2_s$ sense. In particular, for all $R \in (0, \infty)$ and $T+1 < \overline{\tau}_0$, the solution $u_{R, T}$ can be extended to time $[T, T+\widetilde{\tau}_0]$ satisfying (\ref{eqn:aprioriEstLoc921}) on $[T, T+\tau_0]$. Standard interior parabolic regularity theory implies that $u_{R, T}$ is smooth up to time $\tau = T+\tau_0$.
    
    For a general $g \in L^2_{\delta'}L^2(\mu_h)$, identifying $g$ with the extension by zero of its restriction to $\Omega_{R, T} = (R^{-1}, R) \times [T, T+\widetilde{\tau}_0]$, we obtain a smooth approximation $g_j \rightarrow g$ in $L^2((0, \infty) \times \mathbb{R})$. For each $j \in \mathbb{N}$, the initial value problem associated with (\ref{eqn:localLinearEqn}) with forcing term $g_j$ admits a smooth solution $u_{R, T}^j$ on $\Omega_{R, T}$ satisfying (\ref{eqn:aprioriEstLoc921}). Now using Lemma \ref{lemma:locUnifEqui920} and the energy estimate, we can extract a weak subsequential limit $u_{R, T}^j \rightharpoonup u_{\infty}$ in $L^2([T, T+\widetilde{\tau}_0]; H^1(\mu_{h_1})) \cap H^1([T, T+\widetilde{\tau}_0]; L^2(\mu_{h_1}))$. Passing the weak formulation to the limit, $u_{\infty}$ solves (\ref{eqn:localLinearEqn}) in the weak sense and satisfies the same energy estimate.
\end{proof}

\begin{cor}[Local-in-time existence]
    For any $-\infty<T+1 \leqslant \overline{\tau}_0$, writing $I = [T, T+\widetilde{\tau}_0]$ with $\widetilde{\tau}_0 \ll 1$ as above, there exists a solution $u_T \in L^2_{\delta', I}H^2(\mu_h) \cap H^1_{\delta', I}L^2(\mu_h)$ to (\ref{eqn:localLinearEqn}) on $(0, \infty) \times [T, T+\widetilde{\tau}_0]$.
\end{cor}
\begin{proof}
    For each $R \in (0, \infty)$, there exists a strong $L^2$ solution $u_{R, T}$ to (\ref{eqn:localLinearEqn}) on $\Omega_{R,T}$ whose extension by zero satisfies $u_{R, T} \in L^2_{\delta', I}H^1(\mu_h) \cap H^1_{\delta', I}L^2(\mu_h)$ by the trace theorem. The energy estimate (\ref{eqn:aprioriEstLoc921}) on $I = [T, T+\widetilde{\tau}_0]$ implies: \begin{equation}\label{eqn:unifREst}
        \sup_{\tau \in I} e^{-2\delta'\tau}\|u_{R, T}(\cdot, \tau)\|_{L^2(\mu_{h_{\varrho(\tau)}})}^2 + \int_I e^{-2\delta'\tau}\left(\|u_{R, T}\|_{H^1(\mu_h)}^2 + \left\|\frac{\partial u_{R, T}}{\partial \tau}\right\|_{L^2(\mu_h)}^2 \right) d\tau \lesssim_{p,q,r_1, \delta'} \int_I e^{-2\delta'\tau}\|g\|_{L^2(\mu_h)}^2\, d\tau.
    \end{equation} By Lemma \ref{lemma:locUnifEqui920}, we have $\mu_{h_{\varrho(\tau)}} \sim_{p,q,T} \mu_{h_1}$ for all $\tau \in [T, T+\widetilde{\tau}_0]$. Thus the uniform-in-$R$ energy estimate above allows us to pass to a weak subsequential limit $u_{R, T} \rightharpoonup u_T$ in $L^2_{\delta', I}H^1(\mu_{h_1}) \cap H^1_{\delta', I}L^2(\mu_{h_1})$ as $R \rightarrow \infty$. In particular, passing the weak formulation to the limit gives us that $u_T$ defines a weak solution to (\ref{eqn:localLinearEqn}) on $(0, \infty) \times [T, T+\widetilde{\tau}_0]$. Now by standard interior regularity theory, we can see that $u_T(\cdot, \tau) \in H^2_{loc}((0, \infty))$ for a.e. $\tau \in I$. We can therefore carry out the same computation as in the proof of Proposition \ref{prop:parabolicEnergyEstH1H2} using (\ref{eqn9.51}) to see for some implicit constant depending on $p,q,r_1,\delta', T$: \begin{equation*}
        \begin{split}
            \int_I e^{-2\delta'\tau}\|u_T''(\cdot, \tau)\|_{L^2(\mu_h)}^2\, d\tau \lesssim \int_I e^{-2\delta'\tau}\left(\|u_T(\cdot, \tau)\|_{H^1(\mu_h)}^2 + \|g\|_{L^2(\mu_h)}^2\right)d\tau \lesssim \int_I e^{-2\delta'\tau}\|g(\cdot, \tau)\|_{L^2(\mu_h)}^2\, d\tau,
        \end{split}
    \end{equation*} which follows from passing (\ref{eqn:unifREst}) to the limit by weak lower-semicontinuity and Lemma \ref{lemma:locUnifEqui920}, thus $u_T \in L^2_{\delta', I}H^2(\mu_h)$.
\end{proof}

\noindent For brevity, we will introduce the following short-hand notation for the remainder of this section: \begin{equation}
    \begin{split}
        \|u\|_{1,k,I}^2 := \int_I e^{-2\delta'\tau} \left( \left\|\frac{\partial u}{\partial \tau}\right\|_{L^2(\mu_h)}^2 + \|u(\cdot, \tau)\|_{H^k(\mu_h)}^2 \right)d\tau; \qquad
        \|u\|_{0, k, I}^2 := \int_I e^{-2\delta'\tau} \|u(\cdot, \tau)\|_{H^k(\mu_h)}^2\, d\tau;
    \end{split}
\end{equation} where $k \in \mathbb{N}_0$ and $I \subset (-\infty, 0]$ is any arbitrary time interval. We write $H^0(\mu_h) = L^2(\mu_h)$ for convenience.

\begin{prop}[Existence up to fixed terminal time]
    Let $g \in L^2_{\delta'}L^2(\mu_h)$ satisfy (\ref{eqn:OGcondition12}). Let $\overline{\tau}_0 \ll -1$ be as in Corollary \ref{cor:FullParabolicEnergyEst} and $-\infty < T+1 < \tau_0 \leqslant \overline{\tau}_0$. Then writing $I = [T, \tau_0]$, there exists a strong $L^2$ solution $u \in L^2_{\delta', I}H^2(\mu_h) \cap H^1_{\delta', I}L^2(\mu_h)$ to the following IVP: \begin{equation}
        \begin{dcases*}
            \quad\,\,\, \frac{\partial u}{\partial \tau} = \mathscr{L}_{h_{\varrho(\tau)}} u + \left(g - C_{\varrho(\tau)}(u) \right) \quad \text{ on }\, (0, \infty) \times (T, \tau_0); \\
            u(\cdot, T) = 0 \qquad \qquad \qquad \qquad\qquad\quad\,\,\, \text{ on }\, (0, \infty);
        \end{dcases*}
    \end{equation}
\end{prop}
\begin{proof}
    Fix $T < \overline{\tau}_0 - \widetilde{\tau}_0 - 1$ with $\widetilde{\tau}_0 > 0$ from Proposition \ref{prop:localExistenceL2}. Then for any $\widetilde{g} \in L^2_{\delta'}L^2(\mu_h)$, we can find a solution $\mathscr{S}^T[\widetilde{g}] \in L^2_{\delta', I_T}H^2(\mu_h) \cap H^1_{\delta', I_T}L^2(\mu_h)$ to (\ref{eqn:localLinearEqn}) with $\mathscr{S}^T[\widetilde{g}](\cdot, T) = 0$, which gives rise to a well-defined solution operator $\mathscr{S}^T$. Now fix $g \in L^2_{\delta'}L^2(\mu_h)$ and consider the following mapping: \begin{equation*}
        \mathscr{A}^T \colon L^2_{\delta', I_T}H^2(\mu_{h_1}) \cap H^1_{\delta', I_T}L^2(\mu_{h_1}) \longrightarrow L^2_{\delta', I_T}H^2(\mu_{h_1}) \cap H^1_{\delta', I_T}L^2(\mu_{h_1}), \quad u \mapsto \mathscr{S}^T(g - C_{\varrho(\tau)}(u)),
    \end{equation*} which is well-defined by (\ref{eqn9.24}) and the measure equivalence $\mu_{h_{\varrho(\tau)}} \sim_{T, \tau} \mu_{h_1}$ for $\tau \in [T, T+t_0]$. A solution to the non-local equation (\ref{eqn9.4}) for $[T, T+t_0]$ with zero initial data corresponds to a fixed point of $\mathscr{A}^T$. 
    
    Denote by $X_c = \{u \in L^2_{\delta'}H^2(\mu_{h_1}) \cap H^1_{\delta'}L^2(\mu_{h_1}) \mid \|u\|_{1,2,h}^2 \leqslant c\}$ where $c = 2\|g\|_{0,0,h}^2$. Notice by (\ref{eqn:fullAPriori0}), for all $u \in X_c$: \begin{equation*}
        \begin{split}
            \|\mathscr{A}^T(u)\|_{1,2,h}^2 = \|\mathscr{S}^T(g - C_{\varrho(\tau)}(u))\|_{1,2,h}^2 & \lesssim_{p,q,\delta', r_1} \|g - C_{\varrho(\tau)}(u)\|_{0,0,h}^2 \leqslant \frac{1}{2}\left(\|g\|_{0,0,h}^2 + \|C_{\varrho(\tau)}(u)\|_{0,0,h}^2\right) \\
            & \lesssim_{p,q, r_1} \|g\|_{0,0,h}^2 + \varrho(\tau_0)^2 \|u\|_{0,2,h}^2 \lesssim_{p,q,\delta', r_1} (1 + \varrho(\overline{\tau}_0)^2)\|g\|_{0,0,h}^2.
        \end{split}
    \end{equation*} Thus up to picking smaller $\overline{\tau}_0(p,q,\delta',r_1) \ll -1$, we have $\mathscr{A}^T(X_c) \subset X_c$.
    Again using Lemma \ref{lemma:locUnifEqui920}, it suffices to show that $\mathscr{A}^T$ defines a contraction in $\|\cdot\|_{1,2,h}$ to get the existence of a strong $L^2$ solution. For all $u_1, u_2 \in L^2_{\delta', I_T}H^2(\mu_h) \cap H^1_{\delta', I_T}L^2(\mu_h)$: \begin{equation*}
        \begin{split}
            \|\mathscr{A}^T(u_1) - \mathscr{A}^T(u_2)\|_{1,2,h}^2 & = \|\mathscr{S}^T((g-C_{\varrho(\tau)}(u_1)) - (g-C_{\varrho(\tau)}(u_2)))\|_{1,2,h}^2 = \|\mathscr{S}(C_{\varrho(\tau)}(u_1 - u_2))\|_{1,2,h}^2 \\
            & \lesssim_{p,q,\delta', r_1} \|C_{\varrho(\tau)}(u_1 - u_2)\|_{0,0,h}^2 \lesssim_{p,q,r_1} \varrho(\tau_0)^2\|u_1 - u_2\|_{0,2,h}^2 \leqslant \varrho(\tau_0)^2\|u_1 - u_2\|_{1,2,h}^2,
        \end{split}
    \end{equation*} which follows from linearity of $u \mapsto C_{\varrho(\tau)}(u)$ and (\ref{eqn:fullAPriori0}). Since $\varrho(\overline{\tau}_0) \ll 1$, standard fixed point theorem gives us a weak solution $u_* \in X_c$ to (\ref{eqn9.4}) for time $[T, T+t_0]$, whence $u_*$ also satisfies (\ref{eqn:OGcondition12}). Since $g \in L^2_{\delta'}L^2(\mu_h)$, (\ref{eqn:fullAPriori0}) implies the solution can be extended up to time $\tau = \overline{\tau}_0$ while preserving the orthogonality condition.
\end{proof}

\noindent By using a diagonal argument and weak compactness restricted to any compact time interval, we can deduce the existence of a weak ancient solution to the linearised non-local problem.

\begin{thm}[Existence of ancient solution to non-local problem]\label{thm:existAncientSoln}
    Let $\overline{\tau}_0 \ll -1$ be as in Corollary \ref{cor:FullParabolicEnergyEst} $g \in L^2_{\delta'}L^2(\mu_h)$ satisfy (\ref{eqn:OGcondition12}). Then there exists a strong $L^2$ solution $u \in L^2_{\delta'}H^2(\mu_h) \cap H^1_{\delta'}L^2(\mu_h)$ to the following non-local equation: \begin{equation}\label{eqn:globalNonLocalEqn}
        \frac{\partial u}{\partial \tau} = \mathscr{L}_{h_{\varrho(\tau)}}u + (g - C_{\varrho(\tau)}(u)) \quad \text{ on }\,\, (0, \infty) \times (-\infty, \tau_0).
    \end{equation} Furthermore, the weak solution satisfies (\ref{eqn:OGcondition12}) and the following energy estimate holds: \begin{equation}\label{eqn:globalInTimeEnergyEst}
        \int_{-\infty}^{\tau_0} e^{-2\delta'\tau}\left(\left\|\frac{\partial u}{\partial \tau}\right\|_{L^2(\mu_h)}^2 + \|u(\cdot, \tau)\|_{H^2(\mu_h)}^2\right)d\tau \lesssim_{p,q,\delta'} \int_{-\infty}^{\tau_0} e^{-2\delta'\tau}\|g(\cdot, \tau)\|_{L^2(\mu_{h_{\varrho(\tau)}})}^2\,d\tau
    \end{equation}
\end{thm}
\begin{proof}
    Take a sequence $T_j \leqslant \tau_0 - \widetilde{\tau_0} - 1$ with $T_j \searrow -\infty$. Then for all $j \in \mathbb{N}$, there exists some $u_j \in L^2_{\delta'}H^2(\mu_h) \cap H^1L^2(\mu_h)$ which solves the following initial value problem in the weak sense: \begin{equation*}
        \begin{dcases*}
            \quad \,\,\,\, \frac{\partial u_j}{\partial \tau} = \mathscr{L}_{h_{\varrho(\tau)}} u_j + (g - C_{\varrho(\tau)}u) \quad \text{ on }\, (0, \infty) \times (T_j, \tau_0); \\
            u_j(\cdot, T_j) = 0 \qquad\qquad\qquad\qquad\qquad\,\,\,\,\, \text{ on }\, (0, \infty).
        \end{dcases*}
    \end{equation*} For a fixed, arbitrary $T < \tau_0$, for all large $j \in \mathbb{N}$, we have by using Lemma \ref{lemma:locUnifEqui920} and (\ref{eqn:fullAPriori0}): \begin{equation*}
        \int_T^{\tau_0} e^{-2\delta'\tau}\left(\left\|\frac{\partial u_j}{\partial \tau}\right\|_{L^2(\mu_{h_1})}^2 + \|u_j(\cdot, \tau)\|_{H^2(\mu_{h_1})}^2 \right)d\tau \lesssim_{p,q,\delta', T} \int_{-\infty}^{\tau_0} e^{-2\delta'\tau}\|g(\cdot, \tau)\|_{L^2(\mu_h)}^2\, d\tau.
    \end{equation*} Thus we obtain a uniform $L^2_{\delta', I_T}H^2(\mu_h) \cap H^1_{\delta', I_T}L^2(\mu_h)$ bound for $(u_j)$, where $I_T = [T, \tau_0]$. By a standard diagonalisation argument, we can extract a weak subsequential limit $u_j \rightharpoonup u_{\infty}$ in $L^2_{\tau, loc}H^2(\mu_{h_1}) \cap H^1_{\tau, loc}L^2(\mu_{h_1})$, which is sufficient for us to pass (\ref{eqn:weakFormh}) to the limit. Thus $u_{\infty}$ solves (\ref{eqn:globalNonLocalEqn}) in the weak sense. Furthermore, since $u_j$ satisfies (\ref{eqn:OGcondition12}), we can pass to the weak limit to see: \begin{equation*}
        0 = \frac{1}{|\varsigma|}\int_t^{t+\varsigma} \langle \varphi_i, u_j(\cdot, \tau) \rangle_{L^2(\mu_f)}\, d\mu_f \overset{j \rightarrow \infty}{\longrightarrow} \frac{1}{|\varsigma|} \int_t^{t+\varsigma} \langle \varphi_i, u_{\infty}(\cdot, \tau) \rangle_{L^2(\mu_f)}\, d\tau \quad \text{ for all }\,\, |\varsigma| \ll 1 \,\, \text{ and } \,\, i = 1,2,
    \end{equation*} where $\varphi_i \in L^2(\mu_f) \hookrightarrow L^2(\mu_{h_1})^*$ (\ref{eqn9.22}). Now sending $|\varsigma| \searrow 0$, we obtain by Lebesgue's differentiation theorem: \begin{equation*}
        \langle \varphi_i, u_{\infty}(\cdot, t) \rangle_{L^2(\mu_f)} = 0 \quad \text{ for a.e. }\,\, t \in (-\infty, \tau_0] \,\,\text{ and }\,\, i = 1,2,
    \end{equation*} It remains to show that $u_{\infty}$ satisfies the global-in-time estimate (\ref{eqn:globalInTimeEnergyEst}).
    Let $\eta \colon [0, \infty) \rightarrow [0,1]$ be a smooth cut-off satisfying: \begin{equation*}
        \eta \equiv 1 \,\text{ on }\,\, [0,1]; \quad \operatorname{supp} \eta \subset [0, 2]; \quad \eta' \leqslant 0  \,\text{ everywhere on }\, [0, \infty).
    \end{equation*} Given an arbitrary time $T < \tau_0$, we consider the following choice of cut-off in time: \begin{equation*}
        \eta_T \colon (-\infty, \tau_0] \longrightarrow [0, 1], \quad \eta_T(\tau) := \eta\left(\frac{\tau - \tau_0}{T}\right),
    \end{equation*} where it is straight-forward to check that $\eta_T$ satisfies the following properties: \begin{equation*}
        \eta_T = 1 \,\,\text{ on }\,\, [T+\tau_0, \tau_0]; \quad \operatorname{supp} \eta_T \subset [2T+\tau_0, \tau_0]; \quad \eta_T'(\tau) = \frac{1}{T}\eta'\left(\frac{\tau - \tau_0}{T}\right)n \sim \frac{1}{|T|} \geqslant 0.
    \end{equation*} Consider for each $T < \tau_0$, the following truncation of $u_{\infty}$ in time: \begin{equation*}
        u_T \colon (0, \infty) \times (-\infty, \tau_0] \longrightarrow \mathbb{R}, \quad u_T(s, \tau) := \eta_T(\tau)u_{\infty}(s, \tau),
    \end{equation*} which satisfies $u_T \in L^2_{\delta'}H^2(\mu_h) \cap H^1_{\delta'}L^2(\mu_h)$ by construction since $\eta_T$ is compactly supported in time. We can compute: \begin{equation*}
        u_T^{(k)}(s, \tau) = \eta_T(\tau)u_{\infty}^{(k)}(s, \tau); \qquad \frac{\partial u_T}{\partial \tau}(s, \tau) = \eta_T'(\tau)u_{\infty}(s, \tau) + \eta_T(\tau)\frac{\partial u_{\infty}}{\partial \tau}(s, \tau),
    \end{equation*} for all $(s, \tau) \in (0, \infty) \times (-\infty, \tau_0]$ and $k \in \mathbb{N}_0$. Evoking the $L^2_{\delta'}H^2(\mu_h)$ weak convergence on $(0, \infty) \times [2T+\tau_0, \tau_0]$ and weak lower-semicontinuity of the $L^2_{\delta'}H^2(\mu_h)$ norm, we have since $\eta_T$ is $[0,1]$-valued: \begin{equation*}
        \begin{split}
            \int_{-\infty}^{\tau_0} e^{-2\delta'\tau}\|u_T(\cdot, \tau)\|_{H^2(\mu_h)}^2\, d\tau & = \int_{-\infty}^{\tau_0} e^{-2\delta'\tau}\eta_T(\tau)^2 \|u_{\infty}(\cdot, \tau)\|_{H^2(\mu_h)}^2\, d\tau \leqslant \int_{2T+\tau_0}^{\tau_0} e^{-2\delta'\tau}\|u_{\infty}(\cdot, \tau)\|_{H^2(\mu_h)}^2\, d\tau \\
            \leqslant \liminf_{j \rightarrow \infty} & \int_{2T+\tau_0}^{\tau_0} e^{-2\delta'\tau}\|u_j(\cdot, \tau)\|_{H^2(\mu_h)}^2\, d\tau \lesssim_{p,q,\delta'} \int_{-\infty}^{\tau_0} e^{-2\delta'\tau}\|g(\cdot,\tau)\|_{L^2(\mu_h)}^2\, d\tau < \infty.
        \end{split}
    \end{equation*} Since $\eta_T \nearrow 1$ pointwise a.e. on $(-\infty, \tau_0]$ as $T \rightarrow -\infty$, we have Fatou's lemma $\tau \mapsto e^{-2\delta'\tau}\eta_T(\tau)^2\|u_{\infty}(\cdot, \tau)\|_{H^2(\mu_h)}^2$: \begin{equation*}
        \int_{-\infty}^{\tau_0} e^{-2\delta'\tau} \|u_{\infty}(\cdot, \tau)\|_{H^2(\mu_h)}^2\, d\tau \leqslant \liminf_{T \downarrow -\infty} \int_{-\infty}^{\tau_0} e^{-2\delta'\tau}\|u_T(\cdot,\tau)\|_{H^2(\mu_h)}^2\, d\tau \lesssim_{p,q,\delta'} \int_{-\infty}^{\tau_0} e^{-2\delta'\tau}\|g(\cdot,\tau)\|_{L^2(\mu_h)}^2\, d\tau < \infty.
    \end{equation*} Thus we obtain $u_{\infty} \in L^2_{\delta'}H^2(\mu_h)$. Similarly, we have for all $T< \tau_0$: \begin{equation*}
        \int_{-\infty}^{\tau_0} e^{-2\delta'\tau} \left\|\frac{\partial u_T}{\partial \tau}\right\|_{L^2(\mu_h)}^2 d\tau \lesssim \int_{-\infty}^{\tau_0} e^{-2\delta'\tau} \eta_T'(\tau)^2\|u_{\infty}\|_{L^2(\mu_h)}^2\, d\tau + \int_{-\infty}^{\tau_0} e^{-2\delta'\tau}\eta_T(\tau)^2\left\|\frac{\partial u_{\infty}}{\partial \tau}\right\|_{L^2(\mu_h)}^2 d\tau  =: I_1(T) + I_2(T).
    \end{equation*}
    Notice since $u_{\infty} \in L^2_{\delta'}L^2(\mu_h)$ and $|\eta_T'| \lesssim |T|^{-1} \rightarrow 0$, we can see that $I_1(T) \rightarrow 0$ as follows: \begin{equation*}
        \begin{split}
            I_1(T) & = \int_{-\infty}^{\tau_0} e^{-2\delta'\tau}\eta_T'(\tau)^2\|u_{\infty}(\cdot, \tau)\|_{L^2(\mu_h)}^2\, d\tau  \lesssim \frac{1}{|T|} \int_{2T+\tau_0}^{\tau_0} e^{-2\delta'\tau}\|u_{\infty}(\cdot, \tau)\|_{L^2(\mu_h)}^2\, d\tau \\
            & \lesssim_{p,q,\delta'} \frac{1}{|T|}\int_{-\infty}^{\tau_0} e^{-2\delta'\tau}\|g(\cdot, \tau)\|_{L^2(\mu_h)}^2\, d\tau \lesssim |T|^{-1} \overset{T \downarrow -\infty}{\longrightarrow} 0.
        \end{split}
    \end{equation*}
    Again using the fact that $0 \leqslant \eta_T(\tau) \leqslant 1$ for a.e. $\tau \in (-\infty, \tau]$, we can use the above to deduce: \begin{equation*}
       \begin{split}
          \int_{-\infty}^{\tau_0} e^{-2\delta'\tau}\left\|\frac{\partial u_{\infty}}{\partial \tau}\right\|_{L^2(\mu_h)}^2\, d\tau & = \int_{-\infty}^{\tau_0} \int_0^{\infty} \left|\frac{\partial u_{\infty}}{\partial \tau}\right|^2 \, d\mu_{h_{\varrho(\tau)}}(s) \otimes e^{-2\delta'\tau}d\mathcal{L}^1(\tau) = \int_{-\infty}^{\tau_0} \int_0^{\infty} \left|\frac{\partial u_{\infty}}{\partial \tau}\right|^2 \, d\zeta(s, \tau) \\
          & \leqslant \liminf_{T \downarrow -\infty} \int_{-\infty}^{\tau_0} \int_0^{\infty} \left|\frac{\partial u_T}{\partial \tau}\right|^2 \, d\zeta(s, \tau) = \liminf_{T \downarrow -\infty} \int_{-\infty}^{\tau_0} e^{-2\delta'\tau} \left\|\frac{\partial u_T}{\partial \tau}\right\|_{L^2(\mu_h)}^2\, d\tau \\
          & \leqslant \liminf_{T \downarrow -\infty} \int_{-\infty}^{\tau_0} e^{-2\delta'\tau}\eta_T(\tau)^2\left\|\frac{\partial u_{\infty}}{\partial \tau}\right\|_{L^2(\mu_h)}^2\, d\tau \lesssim_{p,q,\delta'} \int_{-\infty}^{\tau_0} e^{-2\delta'\tau}\|g(\cdot, \tau)\|_{L^2(\mu_h)}^2\, d\tau < \infty,
       \end{split}
    \end{equation*} where we used Fatou's lemma with respect to the measure $\zeta(s,\tau) = \mu_{h_{\varrho(\tau)}}(s) \otimes e^{-2\delta'\tau}\mathcal{L}^1(\tau)$ and the pointwise convergence of time derivatives $\frac{\partial u_T}{\partial \tau} = \eta_T\frac{\partial u_{\infty}}{\partial \tau} + \eta'_Tu_{\infty} \rightarrow \frac{\partial u_{\infty}}{\partial \tau}$ for $\zeta$-a.e. $(s, \tau) \in (0, \infty) \times (-\infty, \tau_0]$.
\end{proof}

\begin{cor}\label{cor:decayL2}
    Let $u \in L^2_{\delta'}H^2(\mu_h) \cap H^1_{\delta'}L^2(\mu_h)$ be as constructed in Theorem \ref{thm:existAncientSoln}. Then: \begin{equation}
       \liminf_{\tau \downarrow -\infty} e^{-\delta'\tau}\|u(\cdot, \tau)\|_{L^2(\mu_{h_{\varrho(\tau)}})} = 0.
    \end{equation}
\end{cor}
\begin{proof}
    This is a more general property for $L^2_{\delta'}L^2(\mu_h)$ functions, which can be formulated as vanishing of tail integral in time. Indeed, notice first from Theorem \ref{thm:existAncientSoln}, we have $\tau \mapsto e^{-\delta'\tau}\|u(\cdot, \tau)\|_{L^2(\mu_{h_{\varrho(\tau)}})}$ lies in $L^2((-\infty, \tau_0])$. Arguing by contradiction, we find some $L > 0$ and $-\infty < \tau_1 \ll \tau_0$ such that up to $\mathcal{L}^1$-negligible subsets, we have: \begin{equation*}
        e^{-2\delta'\tau}\|u(\cdot, \tau)\|_{L^2(\mu_{h_{\varrho(\tau)}})}^2 \geqslant L \quad \text{ for all }\,\, \tau \leqslant \tau_1.
    \end{equation*} In particular, integrating the above inequality in time over $(-\infty, \tau_1]$ gives us: \begin{equation*}
        \infty > \int_{-\infty}^{\tau_0} e^{-2\delta'\tau}\|u(\cdot, \tau)\|_{L^2(\mu_{h_{\varrho(\tau)}})}^2\, d\tau \geqslant \int_{-\infty}^{\tau_1} e^{-2\delta'\tau}\|u(\cdot, \tau)\|_{L^2(\mu_{h_{\varrho(\tau)}})}^2\, d\tau \geqslant L\int_{-\infty}^{\tau_1}\,d\tau = \infty,
    \end{equation*} which contradicts the integrability assumption on the solution $u \in L^2_{\delta'}L^2(\mu_h)$.
\end{proof}

\section{Linear Schauder theory and existence of solution with prescribed asymptotics}\label{section:schauder}

We develop a weighted Schauder theory for solutions to the linear equation (\ref{eqn:localLinearEqn}). The non-compact domain is covered by overlapping regions, namely the \textit{inner region} $0 \leqslant s \ll 1$, \textit{parabolic region} $s \sim 1$ and \textit{outer region} $s \gtrsim 1$. In order to prescribe a blow-up behaviour near the origin and growth rate near infinity for the full rescaled flow, we assign different weights over the inner and outer regions mirroring the asymptotics of the second unstable eigenmode and the smoothing effect of the HS leaves near the origin. Throughout this section, we fix an arbitrary choice of $\varrho = \varrho(\tau)$ satisfying Assumption \ref{asumpn:TimeParameter}.


\subsection{Weighted estimates near the conical singularity at the origin}

We consider the following choice of weighted H\"{o}lder norm over the inner region, which prescribes the regularity of the solution and its degeneration in time as $\tau \searrow -\infty$. The weight $\sqrt{\varrho(\tau)^2 + s^2}$ is comparable to the ambient distance to the origin along the scale-$\varrho(\tau)$ HS leaf.

\begin{defn}[Weighted H\"{o}lder norm I]
    Let $I \subset \mathbb{R}$ be an interval, $-\infty< T <\tau_0 \leqslant 0$ and $\beta \in \mathbb{R}$. We define the $\beta$-weighted norm in space for a given function $u \colon I \times (T, \tau_0) \rightarrow \mathbb{R}$ as follows: \begin{equation}
        \|u(\cdot, \tau)\|_{C^m_{\beta}(I)}^{HS} := \sup_{s \in I} \sum_{k = 0}^m \sqrt{\varrho(\tau)^2 + s^2}^{\beta+k} |u^{(k)}(s, \tau)| \quad \text{ for all }\,\, \tau \in (T, \tau_0).
    \end{equation} Analogously, for any given $\alpha \in (0,1)$, we can define a notion of $\beta$-weighted H\"{o}lder semi-norm as follows: \begin{equation}
        [u(\cdot, \tau)]_{C^{0, \alpha}_{\beta}(I)}^{HS} := \sup_{s_1 \neq s_2 \in I} \min \{\Lambda_{\tau}(s_1)^{\beta + \alpha}, \Lambda_{\tau}(s_2)^{\beta + \alpha}\} \frac{|u(s_1,\tau) - u(s_2, \tau)|}{|s_1 - s_2|^{\alpha}},
    \end{equation} where we write $\Lambda_{\tau}(s) = \sqrt{\varrho(\tau)^2 + s^2}$ for each fixed $\tau \in (T, \tau_0)$. The associated $\beta$-weighted $C^{k, \alpha}$ norm is defined as follows: \begin{equation}
        \|u(\cdot, \tau)\|_{C^{k, \alpha}_{\beta}(I)}^{HS} := \|u(\cdot, \tau)\|_{C^k_{\beta}(I)}^{HS} + [u^{(k)}(\cdot, \tau)]_{C^{0, \alpha}_{\beta+k}(I)}^{HS} = \sum_{j = 0}^k \|u^{(j)}(\cdot, \tau)\|_{C^0_{\beta+j}(I)}^{HS} + [u^{(k)}(\cdot, \tau)]_{C^{0, \alpha}_{\beta+k}(I)}^{HS}.
    \end{equation}
\end{defn}

\begin{thm}[Non-standard interior Schauder estimates, \cite{brandt1969interior}]\label{thm:brandt}
    Let $B_2 \subset \mathbb{R}^n$ and $a^{ij}, b^i, c \colon B_2 \times [-2, 0] \rightarrow \mathbb{R}$ such that the following uniform ellipticity condition holds: \begin{equation}
        \sup_{t \in [-2, 0]} \left( \|a^{ij}(\cdot, t)\|_{C^{0, \alpha}(B_1)} + \|b^i(\cdot, t)\|_{C^{0, \alpha}(B_1)} + \|c(\cdot, t)\|_{C^{0, \alpha}(B_1)} \right) \leqslant \Lambda \quad \text{ and } \quad a^{ij}(x, t)\xi_i\xi_j \geqslant \lambda |\xi|^2 \text{ for all } \xi \in \mathbb{R}^n \setminus\{0\}.
    \end{equation}
    Let $g \colon B_2 \times [-2, 0] \rightarrow \mathbb{R}$ such that $g(\cdot, t) \in C^{0,\alpha}(B_2)$ for all $t \in [-2, 0]$. Suppose $u$ is a classical solution to the following: \begin{equation}
        \frac{\partial u}{\partial t} - \left( a^{ij}D_iD_ju + b^iD_iu + cu \right) = g \,\,\text{ on }\,\, B_2 \times (-2, 0).
    \end{equation} Then for all $T \in (-1, 0]$, we have: \begin{equation}
        \sup_{t \in (-1, T]} \|u(\cdot, t)\|_{C^{2, \alpha}(B_1)} \lesssim_{\lambda, \Lambda, n, \alpha} \sup_{t \in (-2, T]} \left( \|u(\cdot, t)\|_{C^0(B_2)} + \|g(\cdot, t)\|_{C^{0, \alpha}(B_2)} \right).
    \end{equation} 
\end{thm}



We derive a weighted interior-in-spacetime Schauder estimate for solutions to (\ref{eqn:localLinearEqn}) over the inner region, whose proof is an adaptation of the rescaling method in \cite[Lemma 3.5]{ccms24_generic} and \cite[Proposition 4.11]{stolarski2026finitetimesingularitieslagrangianmean}. We remark that our choice of weighting is analogous to the one used in \cite{stolarski2026finitetimesingularitieslagrangianmean}, which again reflects the analogy between working near the Hardt-Simon foliation for a quadratic cone and the Lawlor necks near a pair of planes in the Lagrangian setting. 

\begin{thm}[Weighted Schauder estimates I: Inner region]\label{thm9.6}
    Let $\varrho = \varrho(\tau)$ satisfy Assumption \ref{asumpn:TimeParameter}. Let $\beta > 0$ and fix some $0 < s_0 \ll 1$, $\overline{\tau}_0 \ll -1$ such that $2+\varrho^2(\tau_0) + s_0^2 < e$. Let $T+1 < \tau_0$ and $u,g \colon [0, \infty) \times [T, \tau_0] \rightarrow \mathbb{R}$ such that $u$ is a classical solution to: \begin{equation}
        \frac{\partial u}{\partial \tau} = \mathscr{L}_{h_{\varrho(\tau)}}u + g \quad \text{ on }\,\, (0, s_0) \times (T, \tau_0).
    \end{equation} Then for any given $\alpha \in (0, 1)$ and $\kappa > 0$, the following weighted Schauder estimate holds: \begin{equation}
        \sup_{\tau \in [T+1, \tau_0]} e^{-\kappa\tau}\|u(\cdot, \tau)\|_{C^{2, \alpha}_{\beta}([0, \frac{s_0}{2}])}^{HS} \lesssim_{p,q, r_1, \alpha, \kappa, s_0, \tau_0} \sup_{\tau \in [T, \tau_0]} e^{-\kappa\tau}\|u(\cdot, \tau)\|_{C^0_{\beta}([0, s_0])}^{HS} + \sup_{\tau \in [T, \tau_0]} e^{-\kappa\tau}\|g(\cdot, \tau)\|_{C^{0, \alpha}_{\beta+2}([0, s_0])}^{HS}.
    \end{equation} Moreover if $u,g$ are ancient solutions to the same equation, then we also obtain a weighted estimate for ancient solutions: \begin{equation}
        \sup_{\tau \leqslant \tau_0} e^{-\kappa\tau}\|u(\cdot, \tau)\|_{C^{2, \alpha}_{\beta}([0, \frac{s_0}{2}])}^{HS} \lesssim_{p,q,r_1, \alpha, \kappa, s_0, \tau_0} \sup_{\tau \leqslant \tau_0} e^{-\kappa\tau}\|u(\cdot, \tau)\|_{C^0_{\beta}([0, s_0])}^{HS} + \sup_{\tau \leqslant \tau_0} e^{-\kappa\tau}\|g(\cdot, \tau)\|_{C^{0, \alpha}_{\beta+2}([0, s_0])}^{HS}.
    \end{equation}
\end{thm}
\begin{proof}
    \begin{proofparts}
        \item \textbf{Rescaling to MCF level over unit-scale HS leaf:} Fix some arbitrary $(s_*, \tau_*) \in [0, s_0] \times [T+1, \tau_0]$ satisfying $s_* \leqslant \varrho(\tau_*)$. Denote by $\Lambda_* := \sqrt{\varrho(\tau_*)^2 + s_*^2}$ and consider the following parabolic rescaling by $\Lambda_*$ to see an equation over the scale-$1$ Hardt-Simon leaf: \begin{equation*}
            \begin{split}
                \overline{u} \colon \left[0, \sqrt{\frac{-\tau}{2}}s_0\right] \times \left[ \frac{-2}{\Lambda_*^2}e^{\tau_* - T}, \frac{-2}{\Lambda_*^2}e^{\tau_* - \tau_0}\right] \longrightarrow \mathbb{R}&, \quad \overline{u}(s, \tau) := \left(\frac{-\tau}{2}\right)\cdot u\left( \frac{s}{\sqrt{-\tau/2}}, \tau_* - \log\left(\frac{-\Lambda_*^2\tau}{2}\right) \right); \\
                \overline{g} \colon \left[0, \sqrt{\frac{-\tau}{2}}s_0\right] \times \left[ \frac{-2}{\Lambda_*^2}e^{\tau_* - T}, \frac{-2}{\Lambda_*^2}e^{\tau_* - \tau_0}\right] \longrightarrow \mathbb{R}&, \quad \overline{g}(s, \tau) := g\left( \frac{s}{\sqrt{-\tau/2}}, \tau_* - \log\left(\frac{-\Lambda_*^2\tau}{2}\right) \right).
            \end{split}
        \end{equation*} Notice $e^{\tau_* - \tau_0} \geqslant 1$ since $\tau_* \leqslant \tau_0$ and thus if $\tau_0 \ll 1$ is sufficiently small, we have by construction for any $\tau_* \in [T+1, \tau_0]$: \begin{equation*}
            \begin{split}
                \frac{-2}{\Lambda_*^2}e^{\tau_* - \tau_0} & \geqslant \frac{-2}{\Lambda_*^2} > \frac{-4}{\Lambda_*^2} - 2 = \frac{-2}{\Lambda_*^2}(2+ \Lambda_*^2)  = \frac{-2}{\Lambda_*^2}(2+\varrho^2(\tau_*) + s_*^2) > \frac{-2}{\Lambda_*^2}e \geqslant \frac{-2}{\Lambda_*^2}e^{\tau_*-T}; \\
                \sqrt{\frac{-\tau}{2}}s_0 & \geqslant \sqrt{\frac{-1}{2}\frac{-2}{\Lambda_*^2}}s_0 = \frac{s_0}{\Lambda_*} = \sqrt{\frac{s_0^2}{s_*^2 + \varrho(\tau_*)^2}} \geqslant \sqrt{\frac{s_0^2}{s_0^2 + \varrho(\tau_0)^2}} \geqslant \frac{1}{2} \quad \text{ for all }\,\, \tau \in \left[\frac{-4}{\Lambda_*^2} - 2, \frac{-2}{\Lambda_*^2}\right].
            \end{split}
        \end{equation*} Thus $\overline{u}, \overline{g}$ are both defined on the time-independent cylinder $[0, \frac{1}{2}] \times [\frac{-4}{\Lambda_*^2} - 2, \frac{-2}{\Lambda_*^2}]$. For brevity, writing $\overline{h}(s, \tau) = h_{\varrho_*(\tau)}(s)$ with $\varrho_*(\tau) = \varrho(\tau_* - \log(\frac{-\Lambda_*^2\tau}{2}))\sqrt{\frac{-\tau}{2}}$ we obtain via a straight-forward computation, an equation solved by the rescaled functions: \begin{equation}\label{eqn:linMCF171}
            \frac{\partial \overline{u}}{\partial \tau} = \frac{1}{2}L_{h_{\varrho_*(\tau)}}\overline{u} + \frac{1}{2(-\tau)}\left(s - \frac{s+\overline{h}'\overline{h}}{1+(\overline{h}')^2}\right)\overline{u}' + \frac{1}{2(-\tau)}\left((\overline{h} - s\overline{h}')\left(\frac{q-1}{\overline{h}} - \frac{\overline{h}}{(-\tau)}\right) - \frac{1}{2}\right)\overline{u} + \frac{1}{2}\overline{g}, 
        \end{equation} where $L_{h_{\varrho_*(\tau)}}$ is the operator given by (\ref{eqn:linMCFMinSurf}) at scale $\varrho_*(\tau)$ and after lifting by radial symmetry to $\mathbb{R}^p$: \begin{equation*}
            L_{\varrho_*(\tau)}\overline{u} = \frac{\overline{u}}{1+(\overline{h}')^2} + \left(\frac{p-1}{s} - \frac{2\overline{h}''\overline{h}'}{(1+(\overline{h}')^2)}\right)\overline{u}' + \frac{q-1}{\overline{h}^2}\overline{u} = \operatorname{div}_{\mathbb{R}^p}\left(\frac{\nabla \overline{u}}{1+|\nabla \overline{h}|^2}\right) + \frac{q-1}{\overline{h}^2}\overline{u}.
        \end{equation*} We can easily check that since $s_* \leqslant \varrho(\tau_*)$ at the HS scale, for all $(s_*, \tau_*) \in [0, s_0] \times [T, \tau_0]$ and $\tau \in [\frac{-4}{\Lambda_*^2}-2, \frac{-2}{\Lambda_*^2}]$: \begin{equation*}
            \begin{split}
                \frac{1}{(-\tau)} & \leqslant \frac{1}{2/\Lambda_*^2} = \frac{\Lambda_*^2}{2} = \frac{\varrho(\tau_*)^2 + s_*^2}{2} \leqslant \frac{\varrho(\tau_0)^2 + s_0^2}{2} < \infty; \\
                \varrho_*(\tau) & = \varrho\left(\tau_* - \log\left(\frac{-\Lambda_*^2\tau}{2} \right)\right)\sqrt{\frac{-\tau}{2}} \geqslant \frac{1}{\Lambda_*} \varrho\left(\tau_* - \log\left( -\frac{-\Lambda_*^2}{2}\left(\frac{-4}{\Lambda_*^2} - 2\right)\right)\right) \\
                & \gtrsim_{p,q,r_1} \frac{\varrho(\tau_*)}{\sqrt{\varrho(\tau_*)^2 + s_*^2}}(2+\Lambda_*^2)^{\frac{\lambda_2}{1+\gamma_-}} \geqslant \frac{\sqrt{2}}{2}(2+\varrho(\tau_0)^2 + s_0^2)^{\frac{\lambda_2}{1+\gamma_-}} \geqslant c(p,q,r_1,\tau_0) > 0;
            \end{split}
        \end{equation*} where we notice $\frac{\lambda_2}{1+\gamma_-} < 0$. In particular, after lifting (\ref{eqn:linMCF171}) to $\mathbb{R}^p$, we can see that the coefficients are uniformly bounded in $(s_*, \tau_*)$ using the asymptotics of the HS profiles near the origin. In particular, the non-standard interior Schauder estimate \ref{thm:brandt} applies, which gives us unweighted estimates on the rescaled functions, i.e. for each $j \in \mathbb{N}_0$, we have:\begin{equation*}
            \|\overline{u}(\cdot, -2/\Lambda_*^2)\|_{C^{2, \alpha}(B^p_{\frac{1}{4}}(0))} \lesssim_{p,q,\alpha} \sup_{\frac{-4}{\Lambda_*^2} - 2 \leqslant \tau \leqslant \frac{-2}{\Lambda_*^2}} \|\overline{u}(\cdot, \tau)\|_{C^0(B^p_{\frac{1}{2}}(0))} + \sup_{\frac{-4}{\Lambda_*^2} - 2 \leqslant \tau \leqslant \frac{-2}{\Lambda_*^2}} \|\overline{g}(\cdot, \tau)\|_{C^{0, \alpha}(B^p_{\frac{1}{2}}(0))}.
        \end{equation*} Notice $t = \tau_* - \log(\frac{-\tau}{2})$ gives us $\tau = -2e^{\tau_* - t}$, where we have $\tau_* - \log(2+\Lambda_*^2) \leqslant t \leqslant \tau_*$ whenever $\tau \in -4-2\Lambda_*^2 \leqslant \tau \leqslant -2$. Thus undoing the rescaling allows us to reformulate the above as weighted norms: \begin{equation*}
            \begin{split}
                \sup_{\substack{s \in [0, \frac{1}{2}]; \\ 
                \frac{-4}{\Lambda_*^2} - 2 \leqslant\tau \leqslant \frac{-2}{\Lambda_*^2}}} |\overline{u}^{(j)}(s, \tau)| & = \sup_{\substack{s \in [0, \frac{1}{2}]; \\ 
                \frac{-4}{\Lambda_*^2} - 2 \leqslant\tau \leqslant \frac{-2}{\Lambda_*^2}}} \frac{1}{\Lambda_*^{2-j}}\left(\frac{-\Lambda_*^2\tau}{2}\right)^{1-\frac{j}{2}} \left|u^{(j)} \left( \frac{\Lambda_*s}{\sqrt{-\Lambda_*^2\tau/2}}, \tau_* - \log\left( \frac{-\Lambda_*^2\tau}{2} \right) \right) \right| \\
                & = \sup_{\substack{s \in [0, \frac{\Lambda_*}{2}]; \\
                -4-2\Lambda_*^2 \leqslant \tau \leqslant -2}} \Lambda_*^{j-2} \left(\frac{-\tau}{2}\right)^{1-\frac{j}{2}} \left|u^{(j)}\left(\frac{s}{\sqrt{-\tau/2}}, \tau_* - \log\left(\frac{-\tau}{2}\right)\right) \right| \\
                & = \sup_{\substack{0 \leqslant s \leqslant \frac{\Lambda_*}{2} e^{\frac{\tau - \tau_*}{2}}; \\
                    \tau_* - \log(2+\Lambda_*^2) \leqslant \tau \leqslant \tau_*}} \Lambda_*^{j-2} \left(e^{\tau_* - \tau}\right)^{1-\frac{j}{2}} |u^{(j)}(s, \tau)|.
            \end{split}
        \end{equation*}
        Now notice by monotonicity, we can deduce for any $\tau_* - \log(2+\Lambda_*^2) \leqslant \tau \leqslant \tau_*$: \begin{equation*}
            0 < 1 = e^{\tau_* - \tau_*} \leqslant e^{\tau_* - \tau} \leqslant e^{\tau_* - (\tau_* - \log(2+\Lambda_*^2))} = e^{\log(2+\Lambda_*^2)} = 2+\Lambda_*^2 \leqslant 2+\varrho(\tau_0)^2+s_0^2 < \infty, 
        \end{equation*} which gives us the following basic estimate by substituting into the above equation: \begin{equation*}
            \Lambda_*^{j-2} \sup_{ \substack{s \in [0, \frac{\Lambda_*^2}{2}]; \\ \tau_* - \log(2+\Lambda_*^2) \leqslant \tau \leqslant \tau_*} } |u^{(j)}(s, \tau)| \leqslant \sup_{\substack{s \in [0, \frac{1}{2}]; \\ 
                    \frac{-4}{\Lambda_*^2} - 2 \leqslant\tau \leqslant \frac{-2}{\Lambda_*^2}}} |\overline{u}^{(j)}(s, \tau)| \leqslant C_{p,q,\tau_0, s_0}\Lambda_*^{j-2} \sup_{\substack{0 \leqslant s \leqslant C\Lambda_*^2; \\ \tau_* - \log(2+\Lambda_*^2) \leqslant \tau \leqslant \tau_*}} |u^{(j)}(s, \tau)|.
        \end{equation*} Similarly, notice $\overline{u}(s, \frac{-2}{\Lambda_*^2}) = u(\Lambda_*s, \tau_*)$ for all $(s, \tau)$, we can rewrite the unweighted H\"{o}lder semi-norm as a weighted estimate: \begin{equation*}
            \begin{split}
                \sup_{s_1 \neq s_2 \in [0, \frac{1}{2}]} \frac{|\overline{u}''(s_1, \frac{-2}{\Lambda_*^2}) - \overline{u}''(s_2, \frac{-2}{\Lambda_*^2})|}{|s_1 - s_2|^{\alpha}} & = \Lambda_*^{\alpha} \sup_{s_1 \neq s_2 \in [0, \frac{\Lambda_*}{2}]} \frac{|u''(s_1, \tau_*) - u''(s_2, \tau_*)|}{|s_1 - s_2|^{\alpha}}; \\
                \sup_{\substack{s_1 \neq s_2 \in [0, 1] \\
                \frac{-4}{\Lambda_*^2} - 2 \leqslant \tau \leqslant \frac{-2}{\Lambda_*^2}}} \frac{|\overline{g}(s_1, \tau) - \overline{g}(s_2, \tau)|}{|s_1 - s_2|^{\alpha}} & = \Lambda_*^{\alpha}\sup_{\substack{s_1 \neq s_2 \in [0, \Lambda_*] \\
                \tau_* - \log(2+\Lambda_*^2) \leqslant \tau \leqslant \tau_*}} \frac{|g(s_1, \tau) - g(s_2, \tau)|}{|s_1-s_2|^{\alpha}}.
            \end{split}
        \end{equation*} In particular, substituting into the above non-standard Schauder estimate gives us for some $C \in (\frac{1}{2}, \frac{s_0}{2(\varrho(\tau_0)^2+s_0^2)})$: \begin{equation}
            \begin{split}
                \sum_{j = 0}^2 \Lambda_*^{j-2} \sup_{s \in [0, \frac{\Lambda_*}{4}]} & |u^{(j)}(s, \tau)| + \sup_{s_1 \neq s_2 \in [0, \frac{\Lambda_*}{4}]} \Lambda^{\alpha} \frac{|u''(s_1, \tau) - u''(s_2, \tau)|}{|s_1-s_2|^{\alpha}} 
                    \leqslant \|\overline{u}(\cdot, -2/\Lambda_*^2)\|_{C^{2, \alpha}(B^p_{\frac{1}{4}}(0))} \\
                    & \lesssim_{p,q,\alpha, \tau_0, s_0} \sup_{\tau_* - \log(2+\Lambda_*^2) \leqslant \tau \leqslant \tau_*} \Lambda_*^{-2}\|u(\cdot, \tau)\|_{C^0([0, C\Lambda_*])} \\
                    & \qquad \qquad \qquad + \sup_{\tau_* - \log(2+\Lambda_*^2) \leqslant \tau \leqslant \tau_*} \left(\|g(\cdot, \tau)\|_{C^0([0, C\Lambda_*])} + \Lambda_*^{\alpha}[g(\cdot, \tau)]_{C^{0,\alpha}([0, C\Lambda_*])} \right).
            \end{split}
        \end{equation} Now it remains to multiply both sides of the above inequality by $e^{-\kappa\tau_*}\Lambda_*^{\beta+2}$ to deduce: \begin{equation}\label{eqn:9.173}
            \begin{split}
                e^{-\kappa\tau_*}\sum_{j = 0}^2 \Lambda_*^{j + \beta} & \sup_{s \in [0, \frac{\Lambda_*}{4}]} |u^{(j)}(s, \tau)| + \sup_{s_1 \neq s_2 \in [0, \frac{\Lambda_*}{4}]} \Lambda_*^{\alpha + \beta+2} \frac{|u''(s_1, \tau) - u''(s_2, \tau)|}{|s_1-s_2|^{\alpha}} \\
                & \lesssim_{p,q,\alpha, \tau_0, s_0} \sup_{\tau_* - \log(2+\Lambda_*^2) \leqslant \tau \leqslant \tau_*} \|u(\cdot, \tau)\|_{C^0_{\beta}([0, C\Lambda_*])}^{HS} + \sup_{\tau_* - \log(2+\Lambda_*^2) \leqslant \tau \leqslant \tau_*} \|g(\cdot, \tau)\|_{C^{0, \alpha}_{\beta+2}([0, C\Lambda_*])}^{HS}.
            \end{split}
        \end{equation} 
        \item \textbf{Rescaling to MCF level over quadratic cone:}\label{thm9.6partII} Let $(s_*, \tau_*) \in [0, s_0] \times [T+1, \tau_0]$ such that $s_* \in [\frac{1}{4}\varrho(\tau_*), \frac{s_0}{2}]$. Consider: \begin{equation*}
            \begin{split}
                \widetilde{u} \colon \left[0, \sqrt{\frac{-\tau}{2}}s_0\right] \times \left[ \frac{-2}{s_*^2}e^{\tau_* - T}, \frac{-2}{s_*^2}e^{\tau_* - \tau_0}\right] \longrightarrow \mathbb{R}&, \quad \widetilde{u}(s, \tau) := \left(\frac{-\tau}{2}\right)\cdot u\left( \frac{s}{\sqrt{-\tau/2}}, \tau_* - \log\left(\frac{-s_*^2\tau}{2}\right) \right); \\
                \widetilde{g} \colon \left[0, \sqrt{\frac{-\tau}{2}}s_0\right] \times \left[ \frac{-2}{s_*^2}e^{\tau_* - T}, \frac{-2}{s_*^2}e^{\tau_* - \tau_0}\right] \longrightarrow \mathbb{R}&, \quad \widetilde{g}(s, \tau) := g\left( \frac{s}{\sqrt{-\tau/2}}, \tau_* - \log\left(\frac{-s_*^2\tau}{2}\right) \right).
            \end{split}
        \end{equation*} Again by choosing $\tau_0 \ll -1$ and $s_0 \ll 1$ small enough, we have for all $\tau \in [\frac{-4}{s_*^2} - 2, -\frac{2}{s_*^2}]$ and $s_* \leqslant \frac{s_0}{2}$: \begin{equation*}
           \frac{-4}{s_*^2} - 2 = \frac{-2}{s_*^2}(2+s_*^2) \geqslant \frac{-2}{s_*^2}e \geqslant \frac{-2}{s_*^2}e^{\tau_*  -T}; \quad s_0\sqrt{\frac{-\tau}{2}} \geqslant s_0 \sqrt{\frac{-1}{2}\frac{-2}{s_*^2}} = \frac{s_0}{s_*} \geqslant \frac{s_0}{s_0/2} = 2.
        \end{equation*} In particular, $\widetilde{u},\widetilde{g}$ are defined over a non-degenerate cylinder $[\frac{1}{2}, 2] \times [\frac{-4}{s_*^2}-2, \frac{-2}{s_*^2}]$. Now a similar computation as before shows: \begin{equation}\label{eqn:9.175}
            \frac{\partial \widetilde{u}}{\partial \tau} = \frac{1}{2}L_{h_{\varrho^*(\tau)}}\widetilde{u} + \frac{1}{2(-\tau)}\left(s - \frac{s+\widetilde{h}'\widetilde{h}}{1+(\widetilde{h}')^2}\right)\widetilde{u}' + \frac{1}{2(-\tau)}\left( (\widetilde{h} - s\widetilde{h}')\left(\frac{q-1}{\widetilde{h}} - \frac{\widetilde{h}}{(-\tau)}\right) - \frac{1}{2} \right)\widetilde{u} + \frac{1}{2}\widetilde{g},
        \end{equation} where $\varrho^*(\tau) := \varrho(\tau_* - \log(\frac{-s_*^2\tau}{2}))\sqrt{\frac{-\tau}{2}}$ and $\widetilde{h}(s, \tau) := h_{\varrho^*(\tau)}(s)$. Now notice using (\ref{eqn:5.23}), we can deduce: \begin{equation*}
            \widetilde{h}(s, \tau) = h_{\varrho^*(\tau)}(s) \geqslant c\left(\varrho\left(\tau_* - \log\left(\frac{-s_*^2\tau}{2}\right)\right)\sqrt{\frac{-\tau}{2}} + s^2 \right) \geqslant \frac{c}{36} > 0 \quad \text{ for all }\,\, (s, \tau) \in \left[\frac{1}{6}, 2\right] \times \left[\frac{-4}{s_*^2} - 2, \frac{-2}{s_*^2} \right].
        \end{equation*} Since $ -\tau \geqslant \frac{2}{s_*^2} \geqslant \frac{4}{s_0} > 0$ and HS profiles are well-approximated by the cone away from the origin, we can deduce that the coefficients in (\ref{eqn:9.175}) are uniformly bounded in $(s_*, \tau_*)$ over $[\frac{1}{2}, 2] \times [\tau_1, \frac{-2}{s_*^2}]$. In particular, Theorem \ref{thm:brandt} applies after lifting the equation to $\mathbb{R}^p$. The resulting unweighted estimate for the rescaled functions reads as follows: \begin{equation*}
            \|\widetilde{u}(\cdot, -2/s_*^2)\|_{C^{2, \alpha}(A^p_{\frac{1}{5}, \frac{3}{2}}(0))} \lesssim_{p,q,\alpha, s_0, \tau_0}   \sup_{\frac{-4}{s_*^2} - 2 \leqslant \tau \leqslant \frac{-2}{s_*^2}} \|\widetilde{u}(\cdot, \tau)\|_{C^0(A^p_{\frac{1}{6}, 2}(0))} + \sup_{\frac{-4}{s_*^2} - 2 \leqslant \tau \leqslant \frac{-2}{s_*^2}} \|\widetilde{g}(\cdot, \tau)\|_{C^{0, \alpha}(A^p_{\frac{1}{6}, 2}(0))}. 
        \end{equation*} We can again undo the rescaling to rewrite the above into weighted estimates. Notice first: \begin{equation*}
            \begin{split}
                \sup_{\frac{-4}{s_*^2} - 2 \leqslant \tau \leqslant \frac{-2}{s_*^2}} \|\widetilde{u}(\cdot, \tau)&\|_{C^0(A^p_{\frac{1}{6}, 2}(0))} = \sup_{\substack{\frac{1}{6} \leqslant s \leqslant 2; \\
                \frac{-4}{s_*^2}-2 \leqslant \tau \leqslant \frac{-2}{s_*^2}}} \frac{1}{s_*^2}\left(\frac{-s_*^2\tau}{2}\right) \left|u\left( \frac{s_*s}{\sqrt{-s_*^2\tau/2}}, \tau_* - \log\left(\frac{-s_*^2\tau}{2}\right) \right) \right| \\
                & = \sup_{\substack{\frac{s_*}{6} \leqslant s \leqslant 2s_* ; \\
                -4-2s_*^2 \leqslant\tau \leqslant -2 }} s_*^{-2} \left(\frac{-\tau}{2}\right) \left|u\left(\frac{s}{\sqrt{-\tau/2}}, \tau_* - \log\left(\frac{-\tau}{2}\right) \right) \right| \\
                & \leqslant (2+s_0^2) \sup_{ \substack{\frac{s_*}{6\sqrt{2+s_*^2}} \leqslant s \leqslant 2s_*; \\
                \tau_* - \log(2+s_*^2) \leqslant \tau \leqslant \tau_* }} s_*^{-2}|u(s, \tau)| \lesssim_{s_0} \sup_{\tau_* - \log(2+s_*^2) \leqslant \tau \leqslant \tau_*} s_*^{-2}\|u(\cdot, \tau)\|_{C^0([\frac{s_*}{6\sqrt{2+s_*^2}}, 2s_*])}.
            \end{split}
        \end{equation*} Now an analogous computation allows us to rewrite estimates for the higher-order terms: \begin{equation*}
            \begin{split}
                \sup_{\frac{-4}{s_*^2} \leqslant \tau \leqslant \frac{-2}{s_*^2}} \|\widetilde{g}(\cdot, \tau)\|_{C^{0, \alpha}(A^p_{\frac{1}{6}, 2}(0))} \lesssim_{p,q,s_0, \tau_0} \sup_{\tau_* - \log(2+s_*^2) \leqslant \tau \leqslant \tau_*} \left( \|g(\cdot, \tau)\|_{C^0([\frac{s_*}{6\sqrt{2+s_*^2}}, 2s_*])} + s_*^{\alpha}[g(\cdot, \tau)]_{C^{0, \alpha}([\frac{s_*}{6\sqrt{2+s_*^2}}, 2s_*])} \right); \\
                \sup_{A^p_{\frac{1}{5}, \frac{3}{2}}(0)} |\widetilde{u}^{(j)}(\cdot, -2/s_*^2)| = \sup_{s \in [\frac{1}{5}, \frac{3}{2}]} s_*^{j-2} |u^{(j)}(s, \tau_*)| = \sup_{s \in [\frac{s_*}{5}, \frac{3s_*}{2}]} s_*^{j-2}|u^{(j)}(s, \tau_*)| = s_*^{j-2} \|u^{(j)}(\cdot, \tau_*)\|_{C^0([\frac{s_*}{5}, \frac{3s_*}{2}])}; \\
                \sup_{s_1\neq s_2 \in [\frac{1}{5}, \frac{3}{2}]} \frac{|\widetilde{u}''(s_1, -2/s_*^2) - \widetilde{u}''(s_2, -2/s_*^2)|}{|s_1 - s_2|^{\alpha}} = s_*^{\alpha} \sup_{s_1 \neq s_2 \in [\frac{s_*}{5}, \frac{3s_*}{2}]} \frac{|u''(s_1, \tau_*) - u''(s_2, \tau_*)|}{|s_1 - s_2|^{\alpha}} = s_*^{\alpha}[u''(\cdot, \tau_*)]_{C^{0, \alpha}([\frac{s_*}{5}, \frac{3s_*}{2}])}.
            \end{split}
        \end{equation*} In particular, substituting the above into the non-standard interior estimate and multiplying both sides by $e^{-\kappa\tau_*}s_*^{\beta+2}$ gives: \begin{equation}
            \begin{split}
                \sum_{j = 0}^2 e^{-\kappa\tau_*}&s_*^{\beta+j} \|u^{(j)}(\cdot, \tau_*)\|_{C^0([\frac{s_*}{5}, \frac{3s_*}{2}])} + e^{-\kappa\tau_*}s_*^{\beta + 2 + \alpha} [u''(\cdot, \tau_*)]_{C^{0, \alpha}([\frac{s_*}{5}, \frac{3s_*}{2}])} \\
                & \lesssim_{p,q, s_0, \tau_0, \alpha} e^{-\kappa\tau_*}s_*^{\beta} \left( s_*^{-2}\sup_{\tau_* - \log(2+s_*^2) \leqslant \tau \leqslant \tau_*} \|u(\cdot, \tau)\|_{C^0([\frac{s_*}{6\sqrt{2+s_*^2}}, 2s_*])} \right. \\
                & \qquad \qquad \qquad \qquad \quad \left. + \sup_{\tau_* - \log(2+s_*^2) \leqslant \tau \leqslant \tau_*} \left( \|g(\cdot, \tau)\|_{C^0([\frac{s_*}{6\sqrt{2+s_*^2}}, 2s_*])} + s_*^{\alpha}[g(\cdot, \tau)]_{C^{0, \alpha}([\frac{s_*}{6\sqrt{2+s_*^2}}, 2s_*])} \right) \right) \\
                & \lesssim_{p,q,s_0, \tau_0, \alpha} \sup_{\tau_* - \log(2+s_*^2) \leqslant \tau \leqslant \tau_*} e^{-\kappa\tau_*} \Lambda_*^{\beta+2}\left( \Lambda_*^{-2}\sup_{\tau_* - \log(2+s_*^2) \leqslant \tau \leqslant \tau_*} \|u(\cdot, \tau)\|_{C^0([\frac{s_*}{6\sqrt{2+s_*^2}}, 2s_*])} \right. \\
                & \qquad \qquad \qquad \qquad \quad \left. + \sup_{\tau_* - \log(2+s_*^2) \leqslant \tau \leqslant \tau_*} \left( \|g(\cdot, \tau)\|_{C^0([\frac{s_*}{6\sqrt{2+s_*^2}}, 2s_*])} + \Lambda_*^{\alpha}[g(\cdot, \tau)]_{C^{0, \alpha}([\frac{s_*}{6\sqrt{2+s_*^2}}, 2s_*])} \right) \right) \\
                & \lesssim_{p,q,s_0,\tau_0, \alpha} \sup_{\tau_* - \log(2+s_*^2) \leqslant \tau \leqslant \tau_*} e^{-\kappa\tau}\|u(\cdot, \tau)\|_{C^0_{\beta}([\frac{s_*}{6\sqrt{2+s_*^2}}, 2s_*])}^{HS} + \sup_{\tau_* - \log(2+s_*^2) \leqslant \tau \leqslant \tau_*} e^{-\kappa\tau}\|g(\cdot, \tau)\|_{C^{0, \alpha}_{\beta+2}([\frac{s_*}{6\sqrt{2+s_*^2}}, 2s_*])}^{HS},
            \end{split}
        \end{equation} where we have used $\Lambda_* \sim s_*$ for any $s_* \in [\frac{1}{4}\varrho(\tau_*), \frac{s_0}{2}]$. Now taking supremum over $s_* \in [\frac{1}{4}\varrho(\tau_*), \frac{s_0}{2}]$ and $\tau_* \in [T, \tau_0]$ gives: \begin{equation}\label{eqn:9.177}
            \sup_{\tau \in [T, \tau_0]} e^{-\kappa\tau}\|u(\cdot, \tau)\|_{C^{2, \alpha}_{\beta}([\frac{\varrho(\tau_*)}{20}, \frac{3s_0}{4}])}^{HS} \lesssim_{p,q,\alpha, s_0, \tau_0} \sup_{\tau \in [T, \tau_0]} e^{-\kappa\tau}\|u(\cdot, \tau)\|_{C^0_{\beta}([\frac{s_*}{6}, s_0])}^{HS} + \sup_{\tau \in [T, \tau_0]} e^{-\kappa\tau}\|g(\cdot, \tau)\|_{C^{0, \alpha}_{\beta+2}([\frac{s_*}{6}, s_0])}^{HS}.
        \end{equation}
    \end{proofparts} \noindent Now it remains to combine (\ref{eqn:9.173}) and (\ref{eqn:9.177}) to get estimate over $[0, \frac{s_0}{2}]$. The weighted estimate for ancient solutions follows from the weighted interior-in-spacetime estimates. Indeed, notice first for any $T \leqslant \tau_0-1$, we have: \begin{equation*}
       \begin{split}
            \sup_{\tau \in [T+1, \tau_0]} e^{-\kappa\tau}\|u(\cdot, \tau)\|_{C^{2, \alpha}_{\beta}([0, \frac{s_0}{2}])}^{HS} & \lesssim_{p,q,s_0, \tau_0, \kappa, \alpha} \sup_{\tau \in [T, \tau_0]} e^{-\kappa\tau}\|u(\cdot, \tau)\|_{C^0_{\beta}([0, s_0])}^{HS} + \sup_{\tau \in [T, \tau_0]} e^{-\kappa\tau}\|g(\cdot, \tau)\|_{C^{0, \alpha}_{\beta+2}([0,s_0])}^{HS} \\
            & \leqslant \sup_{\tau \leqslant \tau_0} e^{-\kappa\tau}\|u(\cdot, \tau)\|_{C^0_{\beta}([0, s_0])}^{HS} + \sup_{\tau \leqslant \tau_0} e^{-\kappa\tau}\|g(\cdot, \tau)\|_{C^{0, \alpha}_{\beta+2}([0,s_0])}^{HS}.
       \end{split}
    \end{equation*} Now simply sending $T \searrow -\infty$ and noting that RHS is independent of $T$ gives us the estimate for ancient solutions.
\end{proof}


To later propagate the control of the inner region to the simpler estimates over the parabolic region, we establish an $L^{\infty}$ nonconcentration inequality for ancient solutions, which relies on Liouville-type results for ancient solutions to the parabolic Jacobi equations over our blow-up models as developed in Section \ref{section:blowupHS1} and \ref{section:blowupCone}.

\begin{thm}[Tip region $L^{\infty}$ non-concentration inequality for ancient solutions]\label{thm:LInftyNonConcentrationAncientSoln}
    Let $s_0 \ll 1$ be as in Theorem \ref{thm9.6}, $\beta = \gamma_- + \varepsilon$ with $\varepsilon \ll 1$ and $\kappa > \frac{-\lambda_2}{1+\gamma_-}\beta > 0$. Then there exists some $\tau_0^* \ll -1$ sufficiently small such that for all $\tau_0 \leqslant \tau_0^*$ the following holds. Let $\varrho = \varrho(\tau)$ satisfy Assumption \ref{asumpn:TimeParameter} and $u, g \colon [0, s_0] \times (-\infty, \tau_0] \rightarrow \mathbb{R}$ such that $u$ is a classical ancient solution to: \begin{equation}
        \frac{\partial u}{\partial \tau} = \mathscr{L}_{h_{\varrho(\tau)}}u + g \quad \text{ on }\,\, (0, s_0) \times (-\infty, \tau_0).
    \end{equation}
    Then the following non-concentration inequality holds for some fixed $s_0^- \in (0, s_0)$: \begin{equation}
        \sup_{\tau \leqslant \tau_0} e^{-\kappa\tau}\|u(\cdot, \tau)\|_{C^0_{\beta}([0, s_0])}^{HS} \lesssim_{\kappa, p, q, r_1, s_0, \varepsilon} \sup_{\tau \leqslant \tau_0} e^{-\kappa\tau}\|u(\cdot, \tau)\|_{C^0_{\beta}([s_0^-, s_0])}^{HS} + \sup_{\tau \leqslant \tau_0} e^{-\kappa\tau}\|g(\cdot, \tau)\|_{C^{0, \alpha}_{\beta+2}([0, s_0])}^{HS}.
    \end{equation}
\end{thm}
\begin{proof}
    \begin{proofparts}
        \item \textbf{Modulation parameters} Suppose otherwise for contradiction. Then we can find some $t_k \searrow -\infty$, $(0, s_0) \ni s_k \searrow 0$ and $u_k, g_k \colon [0, s_0] \times (-\infty, t_k] \rightarrow \mathbb{R}$ satisfying: \begin{equation*}
            \frac{\partial u_k}{\partial \tau} = \mathscr{L}_{h_{\varrho(\tau)}}u_k + g_k \quad \text{ on }\,\, (0, \infty) \times (-\infty, t_k).
        \end{equation*} Moreover, up to rescaling to normalise the sequence, we can assume the following bounds for all $k \in \mathbb{N}$: \begin{equation*}
            \sup_{\tau \leqslant t_k} e^{-\kappa\tau}\|u_k(\cdot, \tau)\|_{C^0_{\beta}([0,s_0])}^{HS} = 1; \quad \sup_{\tau \leqslant t_k} e^{-\kappa\tau}\|u_k(\cdot, \tau)\|_{C^0_{\beta}([s_k, s_0])}^{HS} + \sup_{\tau \leqslant t_k} e^{-\kappa\tau}\|g_k(\cdot, \tau)\|_{C^{0, \alpha}_{\beta+2}([0, s_0])}^{HS} \leqslant \frac{1}{k}.
        \end{equation*} Using the above, we can find $(\sigma_k, \tau_k) \in (0, s_0) \times (-\infty, t_k)$ such that: \begin{equation}\label{eqn:lowerBoundAncientSoln}
            e^{-\kappa\tau_k}\sqrt{\varrho^2(\tau_k)+\sigma_k^2}^{\beta}|u_k(\sigma_k, \tau_k)| \geqslant \frac{1}{2} \quad \text{ for all }\,\, k \in \mathbb{N}.
        \end{equation}
        Notice by the decay away from the tip region and the uniform lower bound on the weighted $C^0$ norm, we must have $\sigma_k \rightarrow 0$. Indeed, if otherwise, then since $s_k \searrow 0$, we have $\sigma_k \in (s_k, s_0)$ for large $k$, which contradicts the decay on $[s_k, s_0]$.
        \item \textbf{Blow-up to parabolic Jacobi equation on the scale-$1$ HS leaf:} Suppose $\limsup_{k \rightarrow \infty} \frac{\sigma_k}{\varrho_k} = c < \infty$, whence up to deleting finitely many terms, we have $\sigma_k \leqslant c\varrho_k$ for all $k$. Now consider the following choice of parabolic rescalings: \begin{equation*}
            \begin{split}
                \overline{u}_k \colon \left[ 0, \frac{s_0}{\varrho_k} \right] \times \left( -\infty, \frac{t_k-\tau_k}{\varrho_k^2} \right] \longrightarrow \mathbb{R}, \quad & \overline{u}_k(s, \tau) := e^{-\kappa\tau_k}\varrho_k^{\beta}u_k(\varrho_ks, \tau_k+\varrho_k^2\tau); \\
                \overline{g}_k \colon \left[0, \frac{s_0}{\varrho_k}\right] \times \left( -\infty, \frac{t_k-\tau_k}{\varrho_k^2} \right] \longrightarrow \mathbb{R}, \quad & \overline{g}_k(s, \tau) := e^{-\kappa\tau_k}\varrho_k^{\beta+2}g_k(\varrho_ks, \tau_k+\varrho_k^2\tau),
            \end{split}
        \end{equation*} which then, writing $q_k(\tau) = \varrho(\tau_k+\varrho_k^2\tau)/\varrho_k$, solves the following equation: \begin{equation} \label{eqn:rescaledEqnHS1AncientSoln} 
            \frac{\partial \overline{u}_k}{\partial \tau} = L_{h_{q_k(\tau)}}\overline{u}_k + \varrho_k^2\mathscr{D}_{h_{q_k(\tau)}}\overline{u}_k + \overline{g}_k \quad \text{ on }\,\, \left(0, \frac{s_0}{\varrho_k} \right) \times \left(-\infty, \frac{t_k-\tau_k}{\varrho_k^2} \right).
        \end{equation} Now since $\kappa > \frac{-\lambda_2}{1+\gamma_-}\beta$ and $\varrho(\tau) \sim_{r_1} \varrho_0(\tau)$, we have for any $s, s_1, s_2 \in (0, \frac{s_0}{\varrho_k})$ and $\tau \leqslant 0 \leqslant \frac{t_k-\tau_k}{\varrho_k^2}$: \begin{equation}\label{eqn:decayConditionHS1AncientSoln}
            \begin{split}
                |\overline{u}_k(s, \tau)| & \leqslant C e^{\kappa\varrho_k^2\tau}\left(\frac{\varrho(\tau_k)}{\varrho(\tau_k + \varrho_k^2\tau) + \varrho(\tau_k)s}\right)\sup_{t \leqslant t_k} e^{-\kappa t}\|u_k(\cdot, t)\|_{C^0_{\beta}([0, s_0])}^{HS} \\
                & \leqslant Ce^{\kappa\varrho_k^2\tau}(q_k(\tau)+s)^{-\beta} \leqslant C(p,q,r_2)\varrho(\varrho_k^2\tau)^{\beta}(\varrho(\varrho_k^2\tau)+s)^{-\beta} \leqslant C(p,q,r_1)(1+s)^{-\beta}; \\
                |\overline{g}_k(s,\tau)| & \leqslant Ce^{\kappa\varrho_k^2\tau}(q_k(\tau)+s)^{-(\beta+2)}\sup_{t \leqslant t_k} e^{-\kappa t}\|g_k(\cdot, t)\|_{C^{0, \alpha}_{\beta+2}([0, s_0])}^{HS} \leqslant Ck^{-1}q_k(\tau)^{-(\beta+2)}; \\
                \frac{|\overline{g}_k(s_1, \tau) - \overline{g}_k(s_2, \tau)|}{|s_1-s_2|^{\alpha}} & \leqslant Ce^{\kappa\varrho_k^2\tau}(q_k(\tau)+\min\{s_1,s_2\})^{-(\beta+2+\alpha)}\sup_{t \leqslant t_k} e^{-\kappa t}\|g_k(\cdot, t)\|_{C^{0, \alpha}_{\beta+2}([0, s_0])}^{HS} \\
                & \leqslant C(q_k(\tau)+\min\{s_1,s_2\})^{-(\beta+2+\alpha)}.
            \end{split}
        \end{equation} For any fixed $T > 0$, we can deduce $q_k(\tau) \rightarrow 1$ uniformly on $[-T, 0]$, i.e. we have: \begin{equation*}
            |\log q_k(\tau)| = |\log\varrho(\tau_k+\varrho_k^2\tau) - \log\varrho(\tau_k)| \leqslant \|\Dot{\varrho}\|_{0, \frac{-\lambda_2}{1+\gamma_-}, \overline{\tau}_0} |\varrho_k^2\tau| \leqslant r_1\varrho_k^2|T| \overset{k \rightarrow \infty}{\longrightarrow} 0,
        \end{equation*} which holds for all $\tau \in [-T, 0]$. In particular, for any $L > 0$ and $T > 2$, over the compact cylinder $[0, L] \times [-T, 0]$, we obtain from above: \begin{equation*}
            \sup_{\tau \in [-T, 0]} \|\overline{u}_k(\cdot, \tau)\|_{C^0([0, L])} + \sup_{\tau \in [-T, 0]} \|\overline{g}_k(\cdot, \tau)\|_{C^{0, \alpha}([0, L])} \leqslant C(p,q,r_1, \beta, T) < \infty,
        \end{equation*} for all $k \gg 1$ sufficiently large. Notice by lifting relevant functions to radially symmetric functions on $\mathbb{R}^p$, we obtain uniform boundedness of coefficients in (\ref{eqn:rescaledEqnHS1AncientSoln}). Thus Brandt's non-standard Schauder estimates gives us: \begin{equation}
            \begin{split}
                \sup_{\tau \in [T+1, 0]} \|\overline{u}_k(\cdot, \tau)\|_{C^{2, \alpha}([0, L])} & \leqslant C(p,q,\alpha, T, L) \left( \sup_{\tau \in [T, 0]} \|\overline{u}_k(\cdot, \tau)\|_{C^0([0, L])} + \sup_{\tau \in [T, 0]} \|\overline{g}_k(\cdot, \tau)\|_{C^{0, \alpha}([0, L])} \right) \\
                & \leqslant C(p,q,\alpha, T,L, \beta, r_1) < \infty,
            \end{split}
        \end{equation} for any $T > 2$ and $L > 0$. Notice now by (\ref{eqn:lowerBoundAncientSoln}), we can deduce each $\overline{u}_k$ is necessarily non-trivial. Indeed, for all $k \in \mathbb{N}$: \begin{equation}\label{eqn:HS1NontrivialLimit}
            |\overline{u}_k(\sigma_k/\varrho_k, 0)| = e^{-\kappa\tau_k}\varrho_k^{\beta}|u_k(\sigma_k, \tau_k)| = \frac{\varrho_k^{\beta}}{\sqrt{\varrho_k^2+\sigma_k^2}} e^{-\kappa\tau_k}\sqrt{\varrho_k^2 + \sigma_k^2}^{\beta}|u_k(\sigma_k, \tau_k)| \geqslant \frac{1}{2}\frac{1}{\sqrt{1+\sigma_k^2/\varrho_k^2}^{\beta}} \geqslant \frac{1}{2\sqrt{1+c^2}^{\beta}} > 0.
        \end{equation} Now up to passing to subsequence, a diagonal argument allows us to get $\overline{u}_k \rightarrow \overline{u}$ in $C^2_{loc}$ and $\overline{g}_k \rightarrow 0$ in $C^0_{loc}$ on $[0, \infty) \times (-\infty,0]$, such that passing (\ref{eqn:rescaledEqnHS1AncientSoln}) to the limit, $\overline{u}$ defines an ancient solution to: \begin{equation*}
            \frac{\partial \overline{u}}{\partial \tau} = L_{h_1}\overline{u} \quad \text{ on }\,\, (0, \infty) \times (-\infty, 0),
        \end{equation*} where the ancient solution $\overline{u}$ satisfies the decay condition $|\overline{u}(s, \tau)| \leqslant C(p,q,r_2)(1+s)^{-\beta}$ by passing (\ref{eqn:decayConditionHS1AncientSoln}) to the limit. Now the Liouville-type theorem from Proposition \ref{thm:impLiouvilleS1} gives us a contradiction since $\overline{u}$ is non-trivial by (\ref{eqn:HS1NontrivialLimit}).
        \item \textbf{Blow-up to the parabolic Jacobi equation on the cone:} Assume now $\limsup_{k\rightarrow \infty} \frac{\sigma_k}{\varrho_k} = \infty$ and consider: \begin{equation*}
            \begin{split}
                \widetilde{u}_k \colon \left[0, \frac{s_0}{\sigma_k}\right] \times \left( -\infty, \frac{t_k-\tau_k}{\sigma_k^2}\right] \longrightarrow \mathbb{R}, & \quad \widetilde{u}_k(s, \tau) := e^{-\kappa\tau_k}\sigma_k^{\beta}u_k(\sigma_ks, \tau_k+\sigma_k^2\tau); \\
                \widetilde{g}_k \colon \left[0, \frac{s_0}{\sigma_k}\right] \times \left( -\infty, \frac{t_k-\tau_k}{\sigma_k^2}\right] \longrightarrow \mathbb{R}, & \quad \widetilde{g}_k(s, \tau) := e^{-\kappa\tau_k}\sigma_k^{\beta+2}g_k(\sigma_ks, \tau_k+\sigma_k^2\tau).
            \end{split}
        \end{equation*} Writing $\ell_k(\tau) = \frac{\varrho(\tau_k+\sigma_k^2\tau)}{\sigma_k}$, via a straight-forward computation, we observe that $\widetilde{u}_k, \widetilde{g}_k$ satisfy: \begin{equation}\label{eqn:rescaledEqnConeAncientSoln}
            \frac{\partial \widetilde{u}_k}{\partial \tau} = L_{h_{\ell_k(\tau)}}\widetilde{u}_k + \sigma_k^2\mathscr{D}_{h_{\ell_k(\tau)}} \widetilde{u}_k + \widetilde{g}_k \quad \text{ on }\,\, \left(0, \frac{s_0}{\sigma_k}\right) \times \left(-\infty, \frac{t_k-\tau_k}{\sigma_k^2}\right),
        \end{equation} as well as the following estimates for each $s,s_1,s_2 \in (0, \frac{s_0}{\sigma_k})$ and $\tau \leqslant 0\leqslant\frac{t_k-\tau_k}{\sigma_k^2}$: \begin{equation}\label{eqn:RescaledConeEstAncientSoln}
            \begin{split}
                |\widetilde{u}_k(s, \tau)| & \leqslant Ce^{\kappa\sigma_k^2\tau}(\ell_k(\tau)+s)^{-\beta} \leqslant Cs^{-\beta}; \\
                |\widetilde{g}_k(s, \tau)| & \leqslant Ck^{-1}e^{\kappa\sigma_k^2\tau}(\ell_k(\tau)+s)^{-(\beta+2)} \leqslant Ck^{-1}s^{-\beta+2}; \\
                \frac{|\widetilde{g}_k(s_1, \tau) - \widetilde{g}_k(s_2, \tau)|}{|s_1-s_2|^{\alpha}} & \leqslant Ck^{-1}(\ell_k(\tau)+\min\{s_1,s_2\})^{-(\beta+2+\alpha)} \leqslant Ck^{-1}(\min\{s_1, s_2\})^{-(\beta+2+\alpha)}.
            \end{split}
        \end{equation} Now notice since $\varrho$ is necessarily monotone non-decreasing by Assumption \ref{asumpn:TimeParameter}, we have $|\ell_k(\tau)| \leqslant \frac{\varrho(\tau_k)}{\sigma_k} \rightarrow 0$ uniformly in time on $(-\infty, 0]$. In particular, again lifting (\ref{eqn:rescaledEqnConeAncientSoln}) to a radially symmetric equation on $\mathbb{R}^p$, the resulting equation has locally uniformly bounded coefficients away from the origin. Brandt's non-standard estimate now gives: \begin{equation*}
            \begin{split}
                \sup_{\tau \in I} \|\widetilde{u}_k(\cdot, \tau)\|_{C^{2, \alpha}(J)} & \leqslant C(p,q,\alpha,I,I',J, J')\left(\sup_{\tau \in I'} \|\widetilde{u}_k(\cdot, \tau)\|_{C^0(J')}+ \sup_{\tau \in I'} \|\widetilde{g}_k(\cdot, \tau)\|_{C^{0, \alpha}(J')} \right) \\
                & \leqslant C(p,q,\alpha,I,I',J, J', \beta) < \infty,
            \end{split}
        \end{equation*} for any $I \subset \subset I' \subset \subset (-\infty, 0)$ and $J \subset \subset J' \subset \subset (0, \infty)$. A diagonal argument again gives us $\widetilde{u}_k \rightarrow \widetilde{u}$ in the $C^2_{loc}$ sense and $\widetilde{g}_k \rightarrow 0$ in the $C^0_{loc}$ sense, where $\widetilde{u}$ defines an ancient solution to the parabolic Jacobi equation over the cone: \begin{equation*}
            \frac{\partial \widetilde{u}}{\partial \tau} = L_f\widetilde{u} \quad \text{ on } \,\, (0, \infty) \times (-\infty, 0).
        \end{equation*} Moreover, the usual argument using (\ref{eqn:lowerBoundAncientSoln}) and the fact $\frac{\varrho_k}{\sigma_k} \rightarrow 0$ gives us: \begin{equation*}
            |\widetilde{u}(1, 0)| = \lim_{k \rightarrow \infty} |\widetilde{u}_k(1, 0)| \geqslant \limsup_{k \rightarrow \infty} \frac{\sigma_k^{\beta}}{\sqrt{\varrho(\tau_k)^2 + \sigma_k^2}^{\beta}} e^{-\kappa\tau_k}\sqrt{\varrho_k^2+\sigma_k^2}^{\beta}|u_k(\sigma_k, \tau_k)| \geqslant \frac{1}{2}\limsup_{k \rightarrow \infty} \sqrt{\frac{\varrho_k^2}{\sigma_k^2} + 1}^{-\beta} \geqslant \frac{1}{4} > 0.
        \end{equation*} Since $|\widetilde{u}(s, \tau)| \leqslant \liminf_{k \rightarrow \infty} |\widetilde{u}_k(s, \tau)| \leqslant Cs^{-\beta}$ everywhere by (\ref{eqn:RescaledConeEstAncientSoln}), we obtain a contradiction by Theorem \ref{thm3.4}. \qedhere
    \end{proofparts}
\end{proof}

\subsection{Barriers and weighted estimates near spatial infinity}

The homogeneously weighted H\"{o}lder norm below is analogous to \cite[(3.22), (3.23), (3.24)]{ccms24_generic}, which prescribes a precise decay/growth rate near spatial infinity relative to the cone distance. We remark that the flow we construct in this article should be dominated by the cone dynamics near infinity. The homogeneous weight can be seen as the distance function $d_{\mathbb{R}^{n+1}}(\cdot, 0)$ along the cone up to a multiplicative constant, which should be comparable with the distance function along each time-slice of our flow.

\begin{defn}[Weighted H\"{o}lder norm II]
    Let $\tau_0 \in (-\infty, 0]$. On any interval $I \subset (0, \infty)$, we define the $\varpi$-homogeneously weighted $C^k$ norms for functions $u \colon I \rightarrow \mathbb{R}$: \begin{equation}
        \|u\|_{C^0_{\varpi}(I)}^{hom} := \sup_{s \in I} s^{-\varpi}|u(s)| \quad \text{and} \quad \|u\|_{C^k_{\varpi}(I)}^{hom} := \sum_{j = 0}^k \|u^{(j)}\|_{C^0_{\varpi - j}(I)}^{hom} = \sum_{j = 0}^k \sup_{s \in I} s^{-\varpi+j}|u^{(j)}(s)|.
    \end{equation} For any $\alpha \in (0,1)$, we define the $\varpi$-homogeneously weighted H\"{o}lder semi-norm as follows: \begin{equation}
        [u]_{C^{0, \alpha}_{\varpi}(I)}^{hom} := \sup_{s \in I} s^{-\varpi + \alpha} \sup_{s_1, s_2 \in [s/2, 3s/2]} \frac{|u(s_1) - u(s_2)|}{|s_1 - s_2|^{\alpha}}.
    \end{equation} The full $\varpi$-homogeneously weighted $C^{k, \alpha}$ norm is given by $\|u\|_{C^{k, \alpha}_{\varpi}(I)}^{hom} := \|u\|_{C^k_{\varpi}(I)}^{hom} + [u^{(k)}]_{C^{0, \alpha}_{\varpi - k}(I)}^{hom}$.
\end{defn}
\begin{rmk}
    We work with $\varpi = 2-\gamma_-+\nu$ where $\nu \in (0, \gamma_--1)$, which yields faster growth than any unstable components.
\end{rmk}

The usual rescaling argument again gives us a weighted estimate over the outer region, which is analogous to Theorem \ref{thm9.6}.

\begin{thm}[Weighted Schauder estimate near infinity]\label{thm9.7}
    Let $-\infty < T < \tau_0 \leqslant 0$, $\mathfrak{w} > 0$ and $R \gg 1$. Let $u, g$ satisfy : \begin{equation}
        \frac{\partial u}{\partial \tau} = \mathscr{L}_{h_{\varrho(\tau)}}u + g \quad \text{ on }\,\, (R, \infty) \times (T, \tau_0).
    \end{equation} Then for any $\alpha \in (0,1)$ and $\varpi = 2-\gamma_-+\nu$, for any fixed choice of $\varepsilon_0 > 0$, the following weighted interior-in-spacetime estimate holds for all $T < \tau_0-\varepsilon_0$: \begin{equation}
        \sup_{\tau \in [T+\varepsilon_0, \tau_0]} e^{-\mathfrak{w}\tau}\|u(\cdot, \tau)\|_{C^{2, \alpha}_{\varpi}([2R, \infty))}^{hom} \lesssim_{p,q,\alpha, \mathfrak{w}, R} \sup_{\tau \in [T, \tau_0]} e^{-\mathfrak{w}\tau}\|u(\cdot, \tau)\|_{C^0_{\varpi}([R, \infty))}^{hom} + \sup_{\tau \in [T, \tau_0]} e^{-\mathfrak{w}\tau}\|g(\cdot, \tau)\|_{C^{0, \alpha}_{\varpi - 2}([R, \infty))}^{hom}.
    \end{equation} In particular, we obtain an estimate for ancient solutions by taking the supremum over all $T + \varepsilon_0 < \tau_0$ for fixed $\varepsilon_0 > 0$: \begin{equation}
        \sup_{\tau \leqslant \tau_0} e^{-\mathfrak{w}\tau}\|u(\cdot, \tau)\|_{C^{2, \alpha}_{\varpi}([2R, \infty))}^{hom} \lesssim_{p,q, \alpha, \mathfrak{w}, R} \sup_{\tau \leqslant \tau_0} e^{-\mathfrak{w}\tau}\|u(\cdot, \tau)\|_{C^0_{\varpi}([R, \infty))}^{hom} + \sup_{\tau \leqslant \tau_0} e^{-\mathfrak{w}\tau}\|g(\cdot, \tau)\|_{C^{0, \alpha}_{\varpi-2}([R, \infty))}^{hom}.
    \end{equation}
\end{thm}
\begin{proof}
    Fix some arbitrary $(s_*, \tau_*) \in [2R, \infty) \times (-\infty, \tau_0]$. We consider the following choice of rescalings: \begin{equation*}
        \begin{split}
            \overline{u} \colon \left[\sqrt{\frac{-\tau}{2}}R, \infty\right) \times \left[\frac{-2}{s_*^2}e^{\tau_* - T}, \frac{-2}{s_*^2}e^{\tau_* - \tau_0}\right] \longrightarrow \mathbb{R}&, \quad \overline{u}(s, \tau) := \left(\frac{-\tau}{2}\right)\cdot u\left( \frac{s}{\sqrt{-\tau/2}}, \tau_* - \log\left(\frac{-s_*^2}{2}\tau\right) \right); \\
            \overline{g} \colon \left[\sqrt{\frac{-\tau}{2}}R, \infty\right) \times \left[\frac{-2}{s_*^2}e^{\tau_* - T}, \frac{-2}{s_*^2}e^{\tau_* - \tau_0}\right] \longrightarrow \mathbb{R}&, \quad \overline{g}(s, \tau) := g\left( \frac{s}{\sqrt{-\tau/2}}, \tau_* - \log\left(\frac{-s_*^2\tau}{2}\right) \right).
        \end{split}
    \end{equation*} Now notice we have as in the proof of Theorem \ref{thm9.6}: \begin{equation*}
           \frac{-2}{s_*^2}e^{\tau_*-\tau_0} \geqslant \frac{-2}{s_*^2} \geqslant \frac{-4}{s_*^2} \geqslant \frac{-2}{s_*^2}e^{\tau_*-T}; \quad \sqrt{\frac{-\tau}{2}}R \leqslant \sqrt{2}\frac{R}{s_*}\leqslant \frac{\sqrt{2}}{2} \quad \text{ for all }\,\, \tau \in \left[\frac{-4}{s_*^2}, \frac{-2}{s_*^2}\right].
    \end{equation*} Thus we can see that $\overline{u}, \overline{g}$ are defined on the fixed space-time cylinder $[\frac{\sqrt{2}}{2}, 2] \times [\frac{-4}{s_*^2}, \frac{-2}{s_*^2}]$. The rescaled functions are solutions to the following equation on the level of linearised mean curvature flow: \begin{equation}\label{eqn:9.188}
        \frac{\partial \overline{u}}{\partial \tau} = \frac{1}{2}L_{h_{\varrho_*(\tau)}}\overline{u} + \frac{1}{2(-\tau)}\left(\left(s - \frac{s + \overline{h}'\overline{h}}{1+(\overline{h}')^2}\right)\overline{u}' + \left((\overline{h}-s\overline{h}')\left(\frac{q-1}{\overline{h}} - \frac{\overline{h}}{(-\tau)}\right) -\frac{1}{2} \right)\overline{u} \right) + \frac{1}{2}\overline{g},
    \end{equation} where we have denoted by $\varrho_*(\tau) := \sqrt{\frac{-\tau}{2}}\varrho(\tau_* - \log(\frac{-s_*^2\tau}{2}))$ and $\overline{h}(s, \tau) = h_{\varrho_*(\tau)}(s)$. Lifting the equation to $\mathbb{R}^p$ as usual by radial symmetry, we can see: \begin{equation*}
        L_{h_{\varrho_*(\tau)}}\overline{u} = \frac{\overline{u}''}{1+(\overline{h}')^2} + \left(\frac{p-1}{s} - \frac{2\overline{h}''\overline{h}'}{(1+(\overline{h}')^2)^2}\right)\overline{u}' + \frac{q-1}{\overline{h}^2}\overline{u} = \operatorname{div}_{\mathbb{R}^p}\left(\frac{\nabla \overline{u}}{1+|\nabla \overline{h}|^2}\right) + \frac{q-1}{\overline{h}^2}\overline{u},
    \end{equation*} whose coefficients are uniformly bounded in the $C^0_{\tau}C^1_x$ sense since the Hardt-Simon leaves can be approximated by the cone profile away from the origin and the following non-degeneracy estimate on the time variable: \begin{equation*}
        \begin{split}
            (-\tau) \geqslant \frac{2}{s_*^2} \geqslant \frac{1}{2R^2} > 0 \quad \text{ for all }\,\, (s_*,\tau) \in [2R, \infty) \times \left[\frac{-4}{s_*^2}, \frac{-2}{s_*^2}\right].
        \end{split}
    \end{equation*} Therefore, the non-standard interior estimate in Theorem \ref{thm:brandt} applies. In either case, we can follow the argument in the proof of Theorem \ref{thm9.6} \ref{thm9.6partII} verbatim (except we multiply by $e^{-\mathfrak{w}\tau_*}s_*^{-\varpi+2}$ after undoing the rescaling in the unweighted estimate), which gives us the required estimates.
\end{proof}

We will now derive a barrier estimate for the linear equation (\ref{eqn:localLinearEqn}) near spatial infinity, which relies on the Ecker-Sobolev type inequality (\ref{eqn9.30}) over varying HS leaves and the well approximation of HS leaves by the cone on the linear level. The main strategy here is an adaptation of the proof of \cite[Lemma 3.4]{ccms24_generic}, whereas the choice of our barrier is motivated by \cite[Lemma 4.3]{stolarski2026finitetimesingularitieslagrangianmean}.
Only in the remainder of this subsection, we will denote by $\alpha$ a constant to be specified below, which should not be confused with the H\"{o}lder exponent used throughout the article.

Let $u \colon [0, \infty) \times (-\infty, \tau_0] \rightarrow \mathbb{R}$ be a solution to the following equation for some $g \in L^2_{\delta'}L^2(\mu_h)$: \begin{equation*}
    \frac{\partial u}{\partial \tau} = \mathscr{L}_{h_{\varrho(\tau)}}u + g \quad \text{ on }\,\, (0, \infty) \times (-\infty, \tau_0).
\end{equation*} Consider for some $R \gg 1$ sufficiently large and $\nu \in (0, \gamma_-(n) - 1)$, the following choice of non-negative constants:  \begin{equation}
    \begin{split}
        \alpha & := R^{\gamma_- - \nu} \sup_{s \geqslant R; \tau \leqslant \tau_0} e^{-\mathfrak{w}\tau}|g(s, \tau)| + 3R^{-2+\gamma_- - \nu}\sup_{s \in [\frac{R}{2}, 2R]; \tau \leqslant \tau_0} e^{-\mathfrak{w}\tau}|u(s,\tau)|; \\
        \beta & := 4R^{\gamma_- - \nu}\sup_{s \geqslant R; \tau \leqslant \tau_0} e^{-\mathfrak{w}\tau}|g(s, \tau)| + \frac{1}{2}R^{-2+\gamma_--\nu}\sup_{s \in [\frac{R}{2}, 2R]; \tau \leqslant \tau_0} e^{-\mathfrak{w}\tau}|u(s, \tau)|;
    \end{split}
\end{equation} We will use $\phi(s,\tau) := e^{\mathfrak{w}\tau}(s^{2-\gamma_-+\nu}\alpha - s^{1-\gamma_-+\nu}\beta)$ as a barrier for solutions to the linearised equation. Notice whenever $s \geqslant R > 4$ and $u,g$ are non-trivial, this choice of barrier function has a sign: \begin{equation*}
    \phi(s, \tau) = e^{\mathfrak{w}\tau}s^{2-\gamma_-+\nu}\left(1 - \frac{4}{s}\right)R^{\gamma_--\nu}\sup_{s, \tau}e^{-\mathfrak{w}\tau}|g(s, \tau)| + e^{\mathfrak{w}\tau}(s/R)^{2-\gamma_-+\nu}\left(3 - \frac{1}{2s}\right) \sup_{s\in [\frac{R}{2}, 2R]; \tau \leqslant \tau_0} e^{-\mathfrak{w}\tau}|u(s, \tau)| \geqslant 0.
\end{equation*} For convenience, we also list the derivatives of the barrier $\phi$ up to second order in space and first order in time: \begin{equation}\label{eqn:derivativesBarrier}
    \begin{split}
        \frac{\partial \phi}{\partial \tau} & = \mathfrak{w}\phi = \mathfrak{w} e^{\mathfrak{w}\tau}s^{-\gamma_-+\nu}\left(s^2\alpha - s\beta\right); \\
        \phi(s, \tau) & = e^{\mathfrak{w}\tau}s^{-\gamma_-+\nu}\left(s^2\alpha - s\beta\right); \\
        \phi'(s, \tau) & = e^{\mathfrak{w}\tau}s^{-\gamma_-+\nu}\left((2-\gamma_-+\nu)s\alpha - (1-\gamma_-+\nu)\beta\right); \\
        \phi''(s, \tau) & = (1-\gamma_-+\nu)e^{\mathfrak{w}\tau}s^{-\gamma_-}\left((2-\gamma_-+\nu)\alpha +(\gamma_--\nu)s^{-1}\beta\right) \leqslant 0;
    \end{split}
\end{equation} where we notice if $R \gg 1$ is sufficiently large, we can also deduce $\frac{\partial \phi}{\partial \tau}, \phi, \phi' > 0$ everywhere on $[R, \infty)$.

\begin{rmk}[Growth rate in space]
    The choice $\varpi = -\gamma_- + 2$ corresponds to precisely the asymptotic behaviour of the second unstable mode $\varphi_2 \in L^2(\mu_f)$ as $s \rightarrow \infty$. This degenerates into a constant perturbation from the cone near infinity in the critical dimension $n=7$. If $\varpi = 1$, this is analogous to the choice of affine barrier used in \cite{ccms24_generic}.
\end{rmk}
\noindent Now setting $\psi := u - \phi$, heuristically, we can expect to get: \begin{equation*}
    \left(\frac{\partial}{\partial \tau} - \mathscr{L}_{h_{\varrho(\tau)}}\right)\psi \leqslant 0 \quad \text{ on }\,\, [R, \infty) \times (-\infty, \tau_0].
\end{equation*} Then multiplying the above equation by $\psi_{\pm}$ and integrating over $[R, \infty)$ with respect to $\mu_{h_{\varrho(\tau)}}$, we should be able to deduce that $\psi_{\pm} \equiv 0$ via the Ecker-Sobolev inequality. Then unpacking the definition, we obtain for all $s \gg 1$ sufficiently large: \begin{equation*}
    e^{-\mathfrak{w}\tau}s^{-2+\gamma_--\nu}|u(s, \tau)| \leqslant \alpha - s^{-1}\beta \leqslant \alpha \leqslant \sup_{s, \tau}e^{-\mathfrak{w}\tau}s^{\gamma_--\nu}|g(s, \tau)| + \sup_{s\sim R; \tau \leqslant \tau_0} e^{-\mathfrak{w}\tau}s^{-2+\gamma_--\nu}|u(s, \tau)|,
\end{equation*} which gives us the required barrier estimate near infinity.


\begin{prop}[Weighted $C^0$ estimate near infinity]\label{thm:barrierInfty}
    Let $\mathfrak{m} \in (-\lambda_2\frac{\gamma_-+\varepsilon}{1+\gamma_-}, -\lambda_2)$ such that $e^{-\mathfrak{m}\tau} \sim_{r_1} e^{\lambda_2\tau}\varrho_0(\tau)^{2\delta}$ with $\varepsilon, \delta \ll 1$ and $\delta' \in (0, \mathfrak{m}) \subset (0, -\lambda_2)$. Let $\tau_0 \in (-\infty, 0]$, $u \in L^2_{\delta'}H^2(\mu_h) \cap H^1_{\delta'}L^2(\mu_h)$, $g \in L^2_{\delta'}L^2(\mu_h)$ such that the following equation is satisfied: \begin{equation}\label{eqn:linEqn169}
        \frac{\partial u}{\partial \tau} = \mathscr{L}_{h_{\varrho(\tau)}}u + g \quad \text{ on }\,\, (0, \infty) \times (-\infty, \tau_0].
    \end{equation} Suppose $\|u(\cdot, \tau)\|_{L^2(\mu_{h_{\varrho(\tau)}})} \rightarrow 0$ as $\tau \searrow -\infty$. Then for all $\mathfrak{w} \geqslant \mathfrak{m}$, $R \gg 1$ large and $\varpi = 2-\gamma_-+\nu$ for some $\nu \in (0, \gamma_-(n)-1) \subset (0, 1)$, we have: \begin{equation}\label{eqn:barrierInfty}
        \begin{split}
            \sup_{\tau \leqslant \tau_0} e^{-\mathfrak{w}\tau} \|u(\cdot, \tau)\|_{C^0_{\varpi}([R, \infty))}^{hom} & \leqslant C(p,q,R)\left( \sup_{\tau \leqslant \tau_0} e^{-\mathfrak{w}\tau} \|u(\cdot, \tau)\|_{C^0_{\varpi}([\frac{R}{2}, 2R])}^{hom} + \sup_{\tau \leqslant \tau_0} e^{-\mathfrak{w}\tau}\|g(\cdot, \tau)\|_{C^0_{\varpi - 2}([R, \infty))}^{hom} \right) \\
            & \leqslant C(p,q,R)\left( \sup_{\tau \leqslant \tau_0} e^{-\mathfrak{w}\tau} \|u(\cdot, \tau)\|_{C^0([\frac{R}{2}, 2R])} + \sup_{\tau \leqslant \tau_0} e^{-\mathfrak{w}\tau}\|g(\cdot, \tau)\|_{C^0_{\varpi - 2}([R, \infty))}^{hom} \right)
        \end{split}
    \end{equation}
\end{prop}
\begin{proof}
    We will first show that $\phi$ is a super-solution for the linearised parabolic operator $\frac{\partial}{\partial \tau} - \mathscr{L}_{h_{\varrho(\tau)}}$. First consider: \begin{equation*}
        \left(\frac{\partial}{\partial \tau} - \mathscr{L}_{h_{\varrho(\tau)}}\right)\phi = \left(\frac{\partial}{\partial \tau} - \mathscr{L}_{f_{\mathbf{C}_{p,q}}}\right)\phi - \left(\mathscr{L}_{h_{\varrho(\tau)}} - \mathscr{L}_{f_{\mathbf{C}_{p,q}}}\right)\phi.
    \end{equation*} This allows us to evoke the fact that $h_{\varrho(\tau)}$ can be approximated by the cone profile $f_{\mathbf{C}_{p,q}}$ near infinity. Indeed, we have: \begin{equation*}
        \begin{split}
            \left(\mathscr{L}_{h_{\varrho(\tau)}} - \mathscr{L}_{f_{\mathbf{C}_{p,q}}}\right)\phi & = \left(\frac{1}{1+(h')^2} - \frac{1}{1+(f')^2}\right)\phi'' + \left(-\frac{2h''h'}{(1+(h')^2)^2} - \left(\frac{1}{1+(h')^2} \left(\frac{s}{2} + \frac{h'h}{2}\right) - \frac{s}{2}\right)\right)\phi' \\
            & \qquad + \left(\frac{q-1}{h^2} - \frac{p-1}{s^2} + \frac{1}{2}(h-sh')\left(\frac{q-1}{h} - \frac{h}{2}\right)\right)\phi =: A_2(s, \tau)\phi'' + A_1(s, \tau)\phi' + A_0(s, \tau)\phi.
        \end{split}
    \end{equation*} Using (\ref{eqn:derivativesBarrier}) and the asymptotics of the Hardt-Simon profiles near spatial infinity, we can deduce as $s \rightarrow \infty$: \begin{equation*}
        \begin{split}
          A_2(s, \tau)\phi'' & \lesssim_{p,q} (|h'| + |f'|)|h'-f'|(\gamma_- - 1)e^{\mathfrak{w}\tau}s^{-\gamma_-+\nu}((2-\gamma_-)\alpha + \gamma_-s^{-1}\beta) = e^{\mathfrak{w}\tau}s^{-\gamma_-+\nu}\left( \mathcal{O}(1)\alpha + \mathcal{O}(s^{-1})\beta\right); \\
          A_1(s, \tau)\phi' & \leqslant \left|\frac{1}{1+(h')^2} \left(\frac{s}{2} + \frac{h'h}{2}\right) - \frac{s}{2}\right|e^{\mathfrak{w}\tau}s^{-\gamma_-+\nu}((2-\gamma_- + \nu)s\alpha - (1-\gamma_- +\nu)\beta) + \underbrace{\frac{-2h''h'}{(1+(h')^2)^2}\phi'}_{\leqslant 0} \\
          & \leqslant C_{p,q}|h - sh'|e^{\mathfrak{w}\tau}
          ((2-\gamma_-+\nu)s^{1-\gamma_-+\nu}\alpha -(1-\gamma_- +\nu)s^{-\gamma_-+\nu}\beta) \\
          & \leqslant \varrho(\tau_0)^{1+\gamma_-}e^{\mathfrak{w}\tau}s^{-\gamma_-+\nu}\left( \mathcal{O}(s^{1-\gamma_-})\alpha + \mathcal{O}(s^{-\gamma_-})\beta \right); \\
          A_0(s, \tau)\phi & = \left(\frac{q-1}{h^2} - \frac{q-1}{f^2}\right)e^{\mathfrak{w}\tau}s^{-\gamma_-+\nu}(s^2\alpha - s\beta) \\
          & \leqslant C\varrho(\tau)s^{-3}e^{\mathfrak{w}\tau}s^{-\gamma_-+\nu} \left( s^2\alpha + s\beta \right) \leqslant e^{\mathfrak{w}\tau}s^{-\gamma_-+\nu}\left( \mathcal{O}(s^{-1})\alpha + \mathcal{O}(s^{-2})\beta \right);
        \end{split}
    \end{equation*} where we have used that $h_{\varrho(\tau)}$ degenerates to the cone profile near infinity. In particular, summing up the above, we obtain an estimate for the linearisation error at main orders as $s \rightarrow \infty$: \begin{equation*}
        \left(\mathscr{L}_{h_{\varrho(\tau)}} - \mathscr{L}_{f_{\mathbf{C}_{p,q}}}\right)\phi \leqslant e^{\mathfrak{w}\tau}s^{-\gamma_-+\nu}(\mathcal{O}(1)\alpha + \mathcal{O}(s^{-1})\beta).
    \end{equation*} Now notice a direct computation using $\mathscr{L}_{f_{\mathbf{C}_{p,q}}} = \frac{p-1}{n-1}\frac{\partial^2}{\partial s^2} + (\frac{p-1}{s} - \frac{s}{2})\frac{\partial}{\partial s} + (\frac{p-1}{s^2} + \frac{1}{2})$ gives us: \begin{equation*}
        \begin{split}
            \left(\frac{\partial}{\partial \tau} - \mathscr{L}_{f_{\mathbf{C}_{p,q}}}\right)&\phi = \mathfrak{w}\phi - \frac{p-1}{n-1}\phi'' - \left(\frac{p-1}{s} - \frac{s}{2}\right)\phi' - \left(\frac{p-1}{s^2} + \frac{1}{2}\right)\phi  \\
            = e^{\mathfrak{w}\tau}s^{-\gamma_-}&\alpha\left(\mathfrak{w} s^2 - \frac{p-1}{n-1}(1-\gamma_-+\nu)(2-\gamma_-+\nu) - \left(\frac{p-1}{s} - \frac{s}{2}\right)(2-\gamma_-+\nu)s - \left(\frac{p-1}{s^2}+\frac{1}{2}\right)s^2\right) \\
            & \,\,\, + e^{\mathfrak{w}\tau}s^{-\gamma_-+\nu}\beta\left( - \mathfrak{w} s + \frac{p-1}{n-1}(\gamma_- - \nu)(1-\gamma_- +\nu) + \left(\frac{p-1}{s} - \frac{s}{2}\right)(1-\gamma_- +\nu) + \left(\frac{p-1}{s^2} + \frac{1}{2}\right)s\right) \\
            \geqslant e^{\mathfrak{w}\tau}s^{-\gamma_-}&\left(\left(-\mathcal{O}(1) + \left(\mathfrak{w} + \frac{2-\gamma_-+\nu}{2} - \frac{1}{2} \right)s^2\right)\alpha - \mathcal{O}(s)\beta \right).
        \end{split}
    \end{equation*} Now recalling the exact expression for the second unstable eigenvalue $\lambda_2 = \frac{-1}{2}(1+\gamma_-) + 1$, we can deduce for $\mathfrak{w} \geqslant -\lambda_2 + \frac{2\delta\lambda_2}{1+\gamma_-}$ with $\delta \ll 1$ such that $\frac{\nu}{2} + \frac{2\delta\lambda_2}{1+\gamma_-} > 0$: \begin{equation*}
      \widetilde{\mathfrak{w}} := \mathfrak{w} + \frac{2-\gamma_-+\nu}{2} - \frac{1}{2} \geqslant -\lambda_2 + \frac{2-\gamma_-}{2} - \frac{1}{2} + \underbrace{\left(\frac{\nu}{2} + \frac{2\delta\lambda_2}{1+\gamma_-} \right)}_{>0} > \frac{\gamma_- - 1}{2} + \frac{2-\gamma_-}{2} - \frac{1}{2} = 0.
    \end{equation*} In particular, substituting this into the above inequality, we obtain at main orders: \begin{equation*}
        \left(\frac{\partial}{\partial \tau} - \mathscr{L}_{f_{\mathbf{C}_{p,q}}}\right)\phi \geqslant e^{\mathfrak{w}\tau}s^{-\gamma_-}\left( \left( \widetilde{\mathfrak{w}}s^2 -\mathcal{O}(1) \right)\alpha -\mathcal{O}(s)\beta \right).
    \end{equation*} Now combining the above estimates, we can deduce that $\phi$ indeed defines an upper barrier near spatial infinity: \begin{equation*}
        \begin{split}
            \left(\frac{\partial}{\partial \tau} - \mathscr{L}_{h_{\varrho(\tau)}}\right)\phi & \geqslant e^{\mathfrak{w}\tau}s^{-\gamma_-+\nu}\left( \left( \widetilde{\mathfrak{w}}s^2 - \mathcal{O}(1)\right)\alpha -\left(\mathcal{O}(s) + \mathcal{O}(s^{-1})\right)\beta\right) 
            \\
            & \geqslant ce^{\mathfrak{w}\tau}\mathcal{O}(s^{2-\gamma_-+\nu})R^{\gamma_- - \nu}\sup_{s, \tau}e^{-\mathfrak{w}\tau}|g(s, \tau)| \geqslant c\mathcal{O}(R^2)\sup_{s, \tau} |g(s, \tau)| > 0,
        \end{split}
    \end{equation*} which holds for all $s \geq R$ with $R \gg 4$ sufficiently large. In particular, for all $R > 4$: \begin{equation*}
        \left(\frac{\partial}{\partial \tau} - \mathscr{L}_{h_{\varrho(\tau)}}\right)\psi = \left(\frac{\partial}{\partial \tau} - \mathscr{L}_{h_{\varrho(\tau)}}\right)u - \left(\frac{\partial}{\partial \tau} - \mathscr{L}_{h_{\varrho(\tau)}}\right)\phi \leqslant g - \mathcal{O}(R^2)\sup_{s, \tau} |g(s, \tau)| \leqslant 0 \quad \text{ on }\,\, [R, \infty) \times (-\infty, \tau_0],
    \end{equation*} where we have set $\psi := u - \phi \in H^1(\mu_h)$. Notice $\mu_h$-integrability holds over $[R, \infty)$ since $\phi$ has at most polynomial growth at infinity. Now multiplying the above inequality by $\psi_+\chi_{[R, \infty)} \in H^1(\mu_h)$ and integrating with respect to $\mu_h$ gives us: \begin{equation*}
        \frac{1}{2}\int_R^{\infty} \frac{\partial}{\partial \tau}(\psi_+^2)\, d\mu_{h_{\varrho(\tau)}} + \int_R^{\infty} \frac{(\psi_+')^2}{1+(h')^2}\, d\mu_{h_{\varrho(\tau)}} + \left( \frac{W_{h_{\varrho(\tau)}}(R)}{1+h_{\varrho(\tau)}'(R)^2}\psi_+'(R, \tau)\psi_+(R, \tau) \right) \leqslant \int_R^{\infty} \left(\frac{q-1}{h^2} + \frac{1}{2}\right)\psi_+^2\, d\mu_{h_{\varrho(\tau)}},
    \end{equation*} where $\psi_+ = \max \{\psi, 0\}$. Now notice by construction, we can deduce for all $(s, \tau) \in [\frac{R}{2}, 2R] \times (-\infty, \tau_0]$ with $R > 8$: \begin{equation}\label{eqn:boundaryEstLowerBarrierL2}
        \begin{split}
            \phi(s, \tau) & = e^{\mathfrak{w}\tau}(s/R)^{2-\gamma_-+\nu}\left(3 - \frac{1}{2s}\right)\sup_{s \in [\frac{R}{2}, 2R]; \tau \leqslant \tau_0} e^{-\mathfrak{w}\tau}|u(s, \tau)| + e^{\mathfrak{w}\tau}s^{2-\gamma_-+\nu}R^{\gamma_- - \nu}\left(1-\frac{4}{s}\right)\sup_{s \geqslant R; \tau \leqslant \tau_0} e^{-\mathfrak{w}\tau}|g(s, \tau)| \\
            & \geqslant e^{\mathfrak{w}\tau}\underbrace{(s/R)^{2-\gamma_-+\nu}}_{\geqslant 2^{\gamma_- - 2-\nu} \geqslant \frac{1}{2}}(3-R^{-1})\sup_{s \in [\frac{R}{2}, 2R]; \tau \leqslant \tau_0} e^{-\mathfrak{w}\tau}|u(s, \tau)| + \underbrace{ e^{\mathfrak{w}\tau}(s/R)^{\gamma_--\nu}\frac{R^2}{4}(1-2/R)\sup_{s \geqslant R; \tau \leqslant \tau_0} e^{-\mathfrak{w}\tau}|g(s, \tau)|}_{\geqslant 0} \\
            & \geqslant e^{\mathfrak{w}\tau} \frac{1}{2}(3-R^{-1})\sup_{s \in [\frac{R}{2}, 2R]; \tau \leqslant \tau_0} e^{-\mathfrak{w}\tau}|u(s, \tau)| \geqslant e^{\mathfrak{w}(\tau - \tau_0)} \sup_{s \in [\frac{R}{2}, 2R]; \tau \leqslant 
            \tau_0} |u(s, \tau)| \geqslant \sup_{s \in [\frac{R}{2}, 2R]; \tau \leqslant \tau_0} |u(s, \tau)|,
        \end{split}
    \end{equation} which in particular implies $\psi(R, \tau) = u(R, \tau) - \phi(R, \tau) \leqslant 0$ and thus $\psi_+(R, \tau) = 0$ for all $\tau \leqslant \tau_0$. Now recall by the Leibniz rule and (\ref{eqn9.26}), we can rewrite the time derivative as follows: \begin{equation*}
       \int_R^{\infty} \frac{\partial}{\partial \tau}(\psi_+^2)\, d\mu_{h_{\varrho(\tau)}} =  \frac{\partial}{\partial \tau}\left( \int_R^{\infty} \psi_+^2\, d\mu_{h_{\varrho(\tau)}}\right) - \frac{\Dot{\varrho}(\tau)}{\varrho(\tau)} \int_R^{\infty} \left(\frac{sh''h'}{1+(h')^2} + (h-sh')\left(\frac{q-1}{h} - \frac{h}{2}\right)\right)\psi_+^2\, d\mu_{h_{\varrho(\tau)}}.
    \end{equation*} Using the asymptotics of the Hardt-Simon profiles near infinity, we can deduce: \begin{equation*}
        \begin{split}
            \frac{q-1}{h^2}+\frac{1}{2} & \leqslant \mathcal{O}(R^{-2}) + \frac{1}{2} \leqslant \mathcal{O}(1); \\
            \frac{\Dot{\varrho}(\tau)}{\varrho(\tau)}\left(\frac{sh''h'}{1+(h')^2} + (h-sh')\left(\frac{q-1}{h} - \frac{h}{2}\right)\right) & \leqslant \mathcal{O}(R^{-(1+\gamma_-)}) + \mathcal{O}(R^{1-\gamma_-}) + \mathcal{O}(R^{-(1+\gamma_-)}) \leqslant \mathcal{O}(R^{1-\gamma_-}).
        \end{split}
    \end{equation*} Using the Ecker-Sobolev inequality (\ref{eqn9.30}) over Hardt-Simon leaves and asymptotics near infinity, we can see: \begin{equation*}
        \begin{split}
            \int_R^{\infty} \frac{(\psi_+')^2}{1+(h')^2}\, d\mu_{h_{\varrho(\tau)}} & \geqslant c_{p,q} \int_R^{\infty} (\psi_+')^2\, d\mu_{h_{\varrho(\tau)}} \\
            \geqslant C_{p,q}\int_R^{\infty} & s^2\psi_+^2\, d\mu_{h_{\varrho(\tau)}} - \widetilde{C}_{p,q} \int_R^{\infty} \psi_+^2\, d\mu_{h_{\varrho(\tau)}} \geqslant (\mathcal{O}(R^2) - \widetilde{C}_{p,q}) \int_R^{\infty} \psi_+^2\, d\mu_{h_{\varrho(\tau)}}.
        \end{split}
    \end{equation*} Now combining the above inequalities and rearranging gives us for sufficiently large $R \gg 1$: \begin{equation*}
        \frac{\partial}{\partial \tau}\left(\int_R^{\infty} \psi_+^2\, d\mu_{h_{\varrho(\tau)}} \right) \leqslant \left(-\mathcal{O}(R^2) + \mathcal{O}(1) + \mathcal{O}(R^{1-\gamma_-})\right)\int_R^{\infty} \psi_+^2\, d\mu_{h_{\varrho(\tau)}} \leqslant 0.
    \end{equation*} By Corollary \ref{cor:decayL2} and non-negativity of the barrier $\phi$ on $[R, \infty) \times (-\infty, \tau_0]$, we can deduce: \begin{equation*}
        \int_R^{\infty} \psi_+^2\, d\mu_{h_{\varrho(\tau)}} \overset{\tau \downarrow -\infty}{\longrightarrow} 0.
    \end{equation*} Now integrating the above estimate in time over $(-\infty, \tau_0]$ gives us $\psi_+ \equiv 0$ on $[R,\infty) \times (-\infty, \tau_0]$. Unpacking the definitions of $\psi$ gives us one-sided weighted estimate on $u$, whereas now it suffices to repeat the same argument for $\psi_- := \max\{-\psi, 0\}$ as above to deduce a two-sided weighted estimate.
\end{proof}


\subsection{Linear global Schauder theory} 

We define a global H\"{o}lder norm, which will be crucial in our fixed point argument. Throughout this section, we shall work with $\overline{\tau}_0 \ll -1$ given as in Corollary \ref{cor:FullParabolicEnergyEst}, Theorems \ref{thm9.6}, \ref{thm:LInftyNonConcentrationAncientSoln}.

\begin{defn}[Global weighted H\"{o}lder space]\label{defn:GlobalWeightedHoelder}
    Let $\mathfrak{w} > 0, \beta \in (\gamma_-, 2+\gamma_+)$, $\varpi > 0$ and $\alpha \in (0, 1)$. Given a function $u \colon [0, \infty) \times (-\infty, \tau_0] \rightarrow \mathbb{R}$, for fixed $0 < s_0 < s_1 < \infty$, we define its global $(\mathfrak{w}, \beta, \varpi)$-weighted $C^{k, \alpha}$-norm as follows: \begin{equation}\label{eqn:globalHoelderNorm}
        \|u\|_{k, \alpha}^{\mathfrak{w}, \beta, \varpi} := \sup_{\tau \leqslant \tau_0} e^{-\mathfrak{w}\tau}\|u(\cdot, \tau)\|_{C^{k, \alpha}_{\beta}([0, 2s_0])}^{HS} +\sup_{\tau \leqslant \tau_0} e^{-\mathfrak{w}\tau}\|u(\cdot, \tau)\|_{C^{k, \alpha}([s_0, 2s_1])} + \sup_{\tau \leqslant \tau_0} e^{-\mathfrak{w}\tau}\|u(\cdot, \tau)\|_{C^{k, \alpha}_{\varpi}([s_1, \infty))}^{hom}.
    \end{equation} We define the global $(\mathfrak{w}, \beta, \varpi)$-weighted $C^{k, \alpha}$ H\"{o}lder space, denoted by $\mathcal{CHS}^{k, \alpha}_{\mathfrak{w}, \beta, \varpi}([0, \infty) \times (-\infty, \tau_0])$, to be the collection of continuous functions $u$ on $[0, \infty) \times (-\infty, \tau_0]$ satisfying $u(\cdot, \tau) \in C^{k, \alpha}_{loc}([0, \infty))$ with finite $\|\cdot\|_{k, \alpha}^{\mathfrak{w}, \beta, \varpi}$ norm: \begin{equation}
        \mathcal{CHS}^{k, \alpha}_{\mathfrak{w}, \beta, \varpi}([0, \infty) \times (-\infty, \tau_0]) := \{u \in C^0_{loc}([0, \infty) \times (-\infty, \tau_0]) \mid u(\cdot, \tau) \in C^{k, \alpha}_{loc}([0, \infty)), \, \|u\|_{k, \alpha}^{\mathfrak{w}, \beta, \varpi} < \infty\}.
    \end{equation} For convenience, we shall also define a global-in-space weighted $C^{k,\alpha}$ norm over a time interval $I \subset (-\infty, \tau_0]$ as follows: \begin{equation}
        \|u\|_{k, \alpha, I}^{\mathfrak{w}, \beta, \varpi} := \sup_{\tau \in I}e^{-\mathfrak{w}\tau}\|u(\cdot, \tau)\|_{C^{k, \alpha}_{\beta}([0, 2s_0])}^{HS} + \sup_{\tau \in I} e^{-\mathfrak{w}\tau}\|u(\cdot, \tau)\|_{C^{k, \alpha}([s_0, 2s_1])} + \sup_{t\in I} e^{-\mathfrak{w}\tau}\|u(\cdot, \tau)\|_{C^{k, \alpha}_{\varpi}([s_1, \infty))}^{hom}.
    \end{equation}
\end{defn}
\begin{rmk}
    One can check that the above indeed defines a Banach space, which should be standard albeit tedious.
\end{rmk}
\begin{rmk}
    Notice the globally weighted norm in (\ref{eqn:globalHoelderNorm}) depends on the choice of $s_0 \ll 1$ and $s_1 \gg 1$. Throughout the remainder of the article, we will often need to work with a different choice of the parabolic region $[s_0', 2s_1']$ with $0 < s_0' \leqslant s_0 \ll s_1 \leqslant s_1' <\infty$. We remark that, up to some constants depending only on $s_0, s_0', s_1, s_1'$, the resulting weighted H\"{o}lder norms over each region and thus the globally weighted norms are equivalent.
\end{rmk}

\begin{lemma}\label{lemma:origin}
    There exists $\varepsilon \ll 1$ such that the following holds for all $n \geqslant 8$. Let $\beta = \gamma_- + \varepsilon \in (\gamma_-, 2+\gamma_+)$. Then for all $\tau_0 \leqslant \overline{\tau}_0$, if $g \colon [0, 2s_0] \times (-\infty, \tau_0] \rightarrow \mathbb{R}$ with $g(\cdot, \tau) \in C^0_{\beta+2}([0, 2s_0])$ for a.e. $\tau \leqslant \tau_0$, we have: \begin{equation}
        \left(\int_0^{2s_0} g^2(\cdot, \tau)\, d\mu_{h_{\varrho(\tau)}} \right)^{\frac{1}{2}} \lesssim_{p,q, r_1,s_0} \|g(\cdot, \tau)\|^{HS}_{C^0_{\beta+2}([0, 2s_0])} \quad \text{ for a.e. }\,\, \tau \leqslant \tau_0.
    \end{equation}
\end{lemma}
\begin{proof}
    Using the global profile bound (\ref{eqn:5.23}) to estimate the Gaussian density $W_{h_{\varrho(\tau)}}$ near the origin, we have: \begin{equation*}
        \begin{split}
            \int_0^{2s_0} g^2(\cdot, \tau)\, d\mu_{h_{\varrho(\tau)}} & = \int_0^{2s_0} g^2(s, \tau) \frac{s^{p-1}h_{\varrho(\tau)}(s)^{q-1}}{\sqrt{1+h_{\varrho(\tau)}'(s)^2}}e^{-\frac{s^2+h_{\varrho(\tau)}^2(s)}{4}}d\mathcal{L}^1(s) \\
            & \lesssim_{p,q, r_1} \|g(\cdot, \tau)\|_{C^0_{\beta+2}}^2\int_0^{2s_0} \frac{s^{p-1}(\varrho(\tau) + s)^{q-1}}{\sqrt{\varrho(\tau)^2+s^2}^{2\beta+4}}\, d\mathcal{L}^1(s) \\
            & \leqslant \|g(\cdot, \tau)\|_{C^0_{\beta+2}}^2 \int_0^{2s_0} \frac{d\mathcal{L}^1(s)}{(\varrho(\tau)+s)^{2\beta+4-n+1}} \lesssim_{s_0} \varrho(\tau)^{-(2\beta+4-n)}\|g(\cdot, \tau)\|_{C^0_{\beta+2}}^2,
        \end{split}
    \end{equation*} where we have denoted by $\|\cdot\|_{C^0_{\beta+2}} = \|\cdot\|_{C^0_{\beta+2}([0, 2s_0])}^{HS}$ for brevity. Now it suffices to notice for $\beta = \gamma_- + \varepsilon$: \begin{equation*}
        \begin{split}
            2\beta + 4 - n & = (n-2) - 2\sqrt{\left(\frac{n-2}{2}\right)^2 - (n-1)} +  2\varepsilon + 4 - n \\
            & = 2\left( 1+\varepsilon - \sqrt{\left(\frac{n-2}{2}\right)^2 - (n-1)} \right) \leqslant 2(1+\varepsilon - \sqrt{((8-2)/2)^2 - (8-1)}) = 2(1-\sqrt{2}+\varepsilon),
        \end{split}
    \end{equation*} where $n \mapsto \sqrt{(\frac{n-2}{2})^2 - (n-1)}$ is increasing for $n \geqslant 8$. It remains to pick $\varepsilon \in (0, \sqrt{2}-1)$ so that RHS is negative.
\end{proof}

\begin{lemma}\label{lemma:9.27}
    Let $\delta' \in (0, \mathfrak{m})$ and $\varepsilon \ll 1$. Let $\kappa > -\lambda_2$ such that $e^{(\kappa+\lambda_2)\tau} \sim_{p,q} \varrho_0(\tau)^{\sigma}$ for some $\sigma > 0$. Then picking $\beta = \gamma_- + \varepsilon$ and $\tau_0 \ll \overline{\tau}_0$, we obtain for all $\alpha \in (0,1)$ the following embedding of weighted H\"{o}lder spaces: \begin{equation}
        \mathcal{CHS}^{0, \alpha}_{\kappa, \beta+2, -\gamma_-+\nu}([0, \infty) \times (-\infty, \tau_0]) \hookrightarrow L^2_{\delta'}L^2(\mu_h).
    \end{equation} More precisely, let $g \in \mathcal{CHS}^{0, \alpha}_{\kappa, \beta+2, -\gamma_-+\nu}([0, \infty) \times (-\infty, \tau_0])$ be arbitrary, we have for all $\tau \leqslant \tau_0$: \begin{equation}
        e^{-\delta'\tau} \|g(\cdot, \tau)\|_{L^2(\mu_{h_{\varrho(\tau)}})} \lesssim_{p,q,r_1,s_0,s_1} \varrho(\tau)^{\sigma} \|g\|_{0, \alpha}^{\kappa,\beta+2,-\gamma_-+\nu}.
    \end{equation}
\end{lemma}
\begin{proof}
    Given any $g \in \mathcal{CHS}_{\kappa, \beta+2, -\gamma_-}^{0, \alpha}([0, \infty) \times (-\infty, \tau_0])$, we estimate the integral over different regions: \begin{equation*}
        e^{-2\delta'\tau}\|g(\cdot, \tau)\|_{L^2(\mu_{h_{\varrho(\tau)}})}^2 = e^{-2\delta'\tau}\int_0^{2s_0} g^2\, d\mu_{h_{\varrho(\tau)}} + e^{-2\delta'\tau}\int_{s_0}^{2s_1} g^2\, d\mu_{h_{\varrho(\tau)}} + e^{-2\delta'\tau}\int_{s_1}^{\infty} g^2\, d\mu_{h_{\varrho(\tau)}} =: I_1 + I_2 + I_3.
    \end{equation*} Over the parabolic and outer regions, using the weighted H\"{o}lder norms and asymptotics of the HS profiles, it is easy to see: \begin{equation*}
        \begin{split}
            I_2 & \lesssim_{p,q,s_0, s_1} e^{2(\kappa - \delta')\tau}(\|g\|_{0, \alpha}^{\kappa, \beta+2, -\gamma_-+\nu})^2 \mu_{h_{\varrho(\tau)}}([s_0, 2s_1]) \\
            & \lesssim_{p,q} e^{2(\kappa + \lambda_2)\tau} (\|g\|_{0, \alpha}^{\kappa, \beta+2, -\gamma_-+\nu})^2 = \varrho(\tau)^{2\sigma}(\|g\|_{0, \alpha}^{\kappa, \beta+2, -\gamma_-+\nu})^2; \\
            I_3 & \lesssim_{p,q,s_1} e^{2(\kappa-\delta')\tau} \int_{s_1}^{\infty} (\|g\|_{0, \alpha}^{\kappa,\beta+2,-\gamma_-+\nu})^2\, s^{n-1-2\gamma_- +2\nu}e^{-\frac{s^2}{4}}d\mathcal{L}^1(s) \lesssim_{p,q} \varrho(\tau)^{2\sigma}(\|g\|_{0, \alpha}^{\kappa, \beta+2, -\gamma_-+\nu})^2.
        \end{split}
    \end{equation*} Now using Lemma \ref{lemma:origin}, we can deduce the following uniform-in-time bound near the origin: \begin{equation*}
        \begin{split}
            I_1 \lesssim_{p,q,s_0} e^{-2\delta'\tau}(\|g(\cdot, \tau)\|_{C^0_{\beta+2}([0, 2s_0])}^{HS})^2 \leqslant e^{2(\kappa - \delta')\tau} (\|g\|_{0, \alpha}^{\kappa, \beta+2, -\gamma_-+\nu})^2 \leqslant \varrho(\tau)^{2\sigma}(\|g\|_{0, \alpha}^{\kappa, \beta+2, -\gamma_-+\nu})^2,
        \end{split}
    \end{equation*} which decays in time as $\tau \rightarrow -\infty$. This implies the inequalities and the embedding in the statement.
\end{proof}

\begin{cor}\label{cor:9.9}
    Continuing in the above setting, we have the following embedding of weighted H\"{o}lder spaces for all $\alpha \in (0, 1)$: \begin{equation}
        \mathcal{CHS}_{\kappa, \beta, 2-\gamma_-+\nu}^{2, \alpha}([0, \infty) \times (-\infty, \tau_0]) \hookrightarrow L^2_{\delta'}H^2(\mu_h).
    \end{equation} Similarly, we also have for all $u \in \mathcal{CHS}^{2, \alpha}_{\kappa, \beta, 2-\gamma_-+\nu}([0, \infty) \times (-\infty, \tau_0])$, i.e. for all $\tau \leqslant \tau_0$, $j=0,1,2$: \begin{equation}\label{eqn:9.192}
        \|u^{(j)}(\cdot, \tau)\|_{L^2(\mu_{h_{\varrho(\tau)}})} \lesssim_{p,q,s_0,s_1} e^{\kappa\tau}\|u\|_{2,\alpha}^{\kappa, \beta, 2-\gamma_-+\nu}.
    \end{equation}
\end{cor} 
\begin{proof}
    The proof strategy is entirely analogous. Indeed, notice for $j = 0,1,2$, we can derive a basic estimate: \begin{equation*}
        \begin{split}
            \|u^{(j)}&(\cdot, \tau)\|_{L^2(\mu_{h_{\varrho(\tau)}})}^2 \leqslant \int_0^{2s_0} |u^{(j)}|^2\, d\mu_{h_{\varrho(\tau)}} + \int_{s_0}^{2s_1} |u^{(j)}|^2\, d\mu_{h_{\varrho(\tau)}} + \int_{s_1}^{\infty} |u^{(j)}|^2\, d\mu_{h_{\varrho(\tau)}} \\
            & \lesssim_{p,q} e^{2\kappa\tau}\|u\|_{2,\alpha}^2\left(\int_0^{2s_0} \frac{d\mathcal{L}^1(s)}{(\varrho(\tau) + s)^{2(\beta + j) - n+1}} + \mu_{h_{\varrho(\tau)}}([s_0, 2s_1]) + \int_{s_1}^{\infty} s^{n-1-2(2-j-\gamma_-)}e^{-\frac{n-1}{p-1}\frac{s^2}{4}}d\mathcal{L}^1(s) \right) \\
            & \lesssim_{p,q,s_0,s_1} e^{2\kappa\tau}\|u\|_{2, \alpha}^2 \left(1 + \int_0^{2s_0} \frac{d\mathcal{L}^1(s)}{(\varrho(\tau) + s)^{2(\beta + j) - n+1}}\right) \lesssim_{p,q} e^{2\kappa\tau}\|u\|_{2, \alpha}^2\left(1 + \varrho(\tau)^{-2(\beta+j-\frac{n}{2})}\right), 
        \end{split}
    \end{equation*} where we have again used the global $C^0$ bound (\ref{eqn:5.23}) and denoted by $\|\cdot\|_{2, \alpha} = \|\cdot\|_{2, \alpha}^{\kappa, \beta, 2-\gamma_-}$ for brevity. Now it suffices to observe that, for $j = 0,1,2$ and $\beta = \gamma_- + \varepsilon$, we have $\beta+j-\frac{n}{2} \leqslant \beta + 2-\frac{n}{2} < 0$ if $\varepsilon < \sqrt{2}-1$ as in the above proof.
\end{proof}

We summarise the weighted estimates over the inner, outer and parabolic regions for our choice of $\varphi_i$-smoothings.

\begin{lemma}
    Let $\tau_0 \leqslant \overline{\tau}_0$, $\nu \in (0, \gamma_--1)$ and $\beta = \gamma_- + \varepsilon$ with $\varepsilon \ll 1$ sufficiently small. Then for fixed $\delta \in (0,1)$ we have the following weighted estimates for the approximate unstable eigenfunctions at each $\tau \in (-\infty, \tau_0]$: \begin{equation}\label{eqn:9.193}
        \begin{split}
           \textit{Inner region }:& \qquad \|\phi_{1, \varrho(\tau)}\|_{C^{0, \alpha}_{\beta+2}([0, 2s_0])}\lesssim \mathcal{O}(1) \quad \text{ and } \qquad \|\eta\phi_{2, \varrho(\tau)}\|_{C^{0, \alpha}_{\beta+2}([0,2s_0])} \lesssim \mathcal{O}(1); \\
           \textit{Parabolic region}:& \qquad \|\phi_{1,\varrho(\tau)}\|_{C^{0, \alpha}([s_0, 2s_1])} \lesssim \mathcal{O}(1) \quad \text{ and } \qquad \|\eta\phi_{2, \varrho(\tau)}\|_{C^{0, \alpha}([s_0, 2s_1])} \lesssim \mathcal{O}(1); \\
           \textit{Outer region }:& \quad \|\phi_{1, \varrho(\tau)}\|_{C^{0, \alpha}_{-\gamma_-+\nu}([s_1, \infty))} \lesssim \mathcal{O}(1) \quad \text{ and } \quad \|\eta\phi_{2, \varrho(\tau)}\|_{C^{0, \alpha}_{-\gamma_-+\nu}([s_1, \infty))} \lesssim \mathcal{O}(\varrho(\tau)^{-\delta(2-\nu)}),
        \end{split}
    \end{equation} where the implicit constants above depend on $p,q,s_0,s_1, s_2, R, \alpha$.
\end{lemma}
\begin{proof}
    The statement essentially follows from the global bound (\ref{eqn5.20}) and (\ref{eqn:phi2decay}). Indeed we have: \begin{equation*}
        \begin{split}
            \sqrt{\varrho(\tau)^2 + s^2}^{\beta+2}|\phi_{1, \varrho(\tau)}(s)| & = \sqrt{\varrho(\tau)^2 + s^2}^{\beta+2}\frac{(1+\gamma_-)^{-1}}{\varrho(\tau)^{1+\gamma_-}}\left|h_{\varrho(\tau)}(s) - sh_{\varrho(\tau)}'(s)\right| \\
        & \lesssim_{p, q} \varrho(\tau)^{1+\gamma_-}\frac{1}{\varrho(\tau)^{1+\gamma_-}}\underbrace{(\varrho(\tau) + s)^{\beta+2-\gamma_-}}_{< \infty} \lesssim_{p,q,s_0} \mathcal{O}(1) \quad \text{ for all }\,\, s \in [0, 2s_0].
        \end{split}
    \end{equation*} Similarly, using the global $C^0$ bound (\ref{eqn:phi2decay}) obtained via an interpolation argument, we can deduce: \begin{equation*}
        \begin{split}
            \sqrt{\varrho(\tau)^2 + s^2}^{\beta+2}|\phi_{2, \varrho(\tau)}(s)| & \lesssim_{p,q} (\varrho(\tau) + s)^{\beta+2} \frac{1}{\varrho(\tau)^{1+\gamma_-}}\varrho(\tau)^3|\psi_{1,1}(s/\varrho(\tau))|\\
            \lesssim_{p,q} (\varrho(\tau)+s)^{\beta+2}&\frac{1}{\varrho(\tau)}(s/\varrho(\tau))^2(1+s/\varrho(\tau))^{-\gamma_-} \lesssim (\varrho(\tau) + s)^{\beta+2-\gamma_-}s_0^2 < \infty \quad \text{ for all }\,\, s \in [0, 2s_0],
        \end{split}
    \end{equation*} where we have used the fact that $\beta+2-\gamma_- > 0$. Note we can pick $\tau_0 \ll -1$ sufficiently small such that $\varrho(\tau_0)^{-\delta} > 2s_1$, i.e. $\eta_{\varrho(\tau)^{-\delta}}\phi_{2, \varrho(\tau)} \equiv \phi_{2, \varrho(\tau)}$ over the inner and parabolic regions. Unweighted $C^{0, \alpha}$-estimate on the compact parabolic region $[s_0, 2s_1]$ follows since the approximations for both unstable eigenmodes are smooth away from the origin. More precisely, using the global profile estimate (\ref{eqn5.20}), we can deduce for all $s \in [s_0, 2s_1]$: \begin{equation*}
        \begin{split}
            |\phi_{1, \varrho(\tau)}(s)| & = \frac{(1+\gamma_-)^{-1}}{\varrho(\tau)^{1+\gamma_-}}\left|h_{\varrho(\tau)}(s) - sh_{\varrho(\tau)}'(s)\right| \lesssim_{p,q}  (\varrho(\tau) + s)^{-\gamma_-} \leqslant s_0^{-\gamma_-} \lesssim_{p,q,s_0} \mathcal{O}(1); \\
            |\phi_{2, \varrho(\tau)}(s)| & \lesssim_{p,q} \varrho(\tau)^{2-\gamma_-}|\psi_{1,1}(s/\varrho(\tau))| \lesssim_{p,q} s^2(\varrho(\tau) + s)^{-\gamma_-} (2s_1)^{2-\gamma_-} \lesssim_{p,q,s_1} \mathcal{O}(1).
        \end{split}
    \end{equation*} Over the outer region $[s_1, \infty)$, we can again use the global $C^0$ bounds from (\ref{psi11boundGlobal}) and (\ref{eqn:5.23}) to deduce: \begin{equation*}
        \begin{split}
            s^{\gamma_--\nu}|\phi_{1, \varrho(\tau)}(s)| &  \lesssim_{p,q} s^{\gamma_--\nu} \frac{\varrho(\tau)^{1+\gamma_-}(\varrho(\tau) + s)^{-\gamma_-}}{\varrho(\tau)^{1+\gamma_-}} \leqslant \left(\frac{s}{\varrho(\tau) + s}\right)^{\gamma_-}s^{-\nu} = \mathcal{O}(1); \\
            s^{\gamma_--\nu}|\eta_{\varrho(\tau)^{-\delta}}\phi_{2, \varrho(\tau)}(s)| & 
            \leqslant s^{\gamma_--\nu}\chi_{s \leqslant \varrho(\tau)^{-\delta}}|\phi_{2, \varrho(\tau)}(s)| \\
            & \lesssim_{p,q, s_2, R, n} s^{\gamma_--\nu}\chi_{s \leqslant \varrho(\tau)^{-\delta}}s^{2-\gamma_-} = s^{2-\nu}\chi_{s \leqslant \varrho(\tau)^{-\delta}} = \mathcal{O}(\varrho(\tau)^{-\delta(2-\nu)});
        \end{split}
    \end{equation*} which holds for all $s \in [s_1, \infty)$ over the outer region. This gives us the required weighted estimates over three regions.
\end{proof}

\begin{cor}[Estimate for orthogonality correction]\label{cor:OGCorrectionSchauderEst}
    Continuing as above, for all $u \in \mathcal{CHS}^{2, \alpha}_{\kappa, \beta, 2-\gamma_-+\nu}([0, \infty) \times (-\infty, \tau_0])$ and $\tau\leqslant \tau_0$, we have: \begin{equation}
        \|C_{\varrho(\tau)}(u)\|_{0, \alpha}^{\kappa, \beta+2, -\gamma_-+\nu} \lesssim_{p,q,s_0,s_1,r_1,s_2,R} \varrho(\tau_0)^{1-\delta(2-\nu)}\|u\|_{2, \alpha}^{\kappa, \beta, 2-\gamma_-+\nu},
    \end{equation} where we pick $\delta = \delta(\nu) \ll 1$ sufficiently small such that $\delta(2-\nu)< 1$.
\end{cor}
\begin{proof}
    The result here follows from the above estimates on the $\varphi_i$-smoothings. Indeed, using (\ref{eqn:9.192}) and (\ref{eqn:9.193}), we have: \begin{equation*}
        \begin{split}
            e^{-\kappa\tau}\|C_{\varrho(\tau)}(u)\|_{C^{0, \alpha}_{\beta+2}([0, 2s_0])}^{HS} & \leqslant e^{-\kappa\tau}|d_1(u, \tau)|\|\phi_{1, \varrho(\tau)}\|_{C^{0, \alpha}_{\beta+2}([0, 2s_2])}^{HS} + e^{-\kappa\tau}|d_2(u, \tau)|\|\phi_{2, \varrho(\tau)}\|_{C^{0, \alpha}_{\beta+2}([0, 2s_2])}^{HS} \\
            & \lesssim_{p,q, s_0}  e^{-\kappa\tau}\varrho(\tau)\|u(\cdot, \tau)\|_{H^2(\mu_h)}\mathcal{O}(1) \lesssim_{p,q} \varrho(\tau)\|u\|_{2, \alpha}^{\kappa, \beta, 2-\gamma_-+\nu}; \\
            e^{-\kappa\tau}\|C_{\varrho(\tau)}(u)\|_{C^{0, \alpha}([s_0, 2s_1])} & \leqslant e^{-\kappa\tau}|d_1(u, \tau)|\|\phi_{1, \varrho(\tau)}\|_{C^{0,\alpha}([s_0, 2s_1])} + e^{-\kappa\tau}|d_2(u, \tau)|\|\phi_{2, \varrho(\tau)}\|_{C^{0, \alpha}([s_0, 2s_1])} \\
            & \lesssim_{p,q, s_0, s_1} e^{-\kappa\tau}\varrho(\tau)\|u(\cdot, \tau)\|_{H^2(\mu_h)} \mathcal{O}(1) \lesssim_{p,q} \varrho(\tau) \|u\|_{2, \alpha}^{\kappa, \beta, 2-\gamma_-+\nu}; \\
            e^{-\kappa\tau}\|C_{\varrho(\tau)}(u)\|_{C^{0, \alpha}_{-\gamma_-}([s_1, \infty))}^{hom} & \leqslant e^{-\kappa\tau}|d_1(u, \tau)|\|\phi_{1, \varrho(\tau)}\|_{C^{0, \alpha}_{-\gamma_-}([s_1, \infty))}^{hom} + e^{-\kappa \tau}|d_2(u, \tau)|\|\eta_{\varrho(\tau)^{-\delta}}\phi_{2,\varrho(\tau)}\|_{C^{0, \alpha}_{-\gamma_-}([s_1, \infty))}^{hom} \\
            & \lesssim_{p,q,s_0, s_1, s_2, R} e^{-\kappa\tau}\varrho(\tau)\|u(\cdot, \tau)\|_{H^2(\mu_h)}\left(1+\mathcal{O}(\varrho(\tau)^{-\delta(2-\nu)})\right) \lesssim \varrho(\tau)^{1-\delta(2-\nu)}\|u\|_{2,\alpha}^{\kappa, \beta, 2-\gamma_-+\nu};
        \end{split}
    \end{equation*} where by picking $\delta \ll 1$ sufficiently small with $\delta(2-\nu)<1$ to obtain decay of the correction term in time.
\end{proof}

\begin{lemma}[A priori estimate over parabolic region]\label{lemma:DeGenC0EstLin}
    Let $\tau_0 \leqslant \overline{\tau}_0$, $\nu \in (0, \gamma_--1)$, $\beta = \gamma_- + \varepsilon$ with $\varepsilon, \delta \ll 1$ sufficiently small as before. Let $0 < s_* < s^* < \infty$ be arbitrary. Suppose $u,g \colon [0, \infty) \rightarrow \mathbb{R}$ solve the non-local equation: \begin{equation}
        \left(\frac{\partial}{\partial \tau} - \mathscr{L}_{h_{\varrho(\tau)}} \right)u = g - C_{\varrho(\tau)}(u) \quad \text{ on }\,\, (0, \infty) \times (-\infty, \tau_0).
    \end{equation} Let $g \in \mathcal{CHS}^{0, \alpha}_{\kappa, \beta+2, -\gamma_-+\nu}([0, \infty) \times (-\infty, \tau_0])$. Then we have for all $\tau \leqslant \tau_0$: \begin{equation}
        e^{-\kappa\tau}\|u(\cdot, \tau)\|_{C^0([s_*, s^*])} \lesssim_{p,q,s_*, s^*, r_1, \zeta} \|g\|_{0, \alpha}^{\kappa, \beta+2, -\gamma_-+\nu}.
    \end{equation}
\end{lemma}
\begin{proof}
    Over the parabolic region, the density $W_{h_{\varrho(\tau)}}$ is uniformly bounded from above and below away from zero by smoothness and approximation of HS leaves by the cone. Thus $\mu_{h_{\varrho(\tau)}} \sim_{p,q,s_*,s^*} \mathcal{L}^1$ on $[s_*, s^*]$ and by the $1$-dimensional Sobolev inequality, we have for $\tau \leqslant \tau_0$: \begin{equation*}
        \|u(\cdot, \tau)\|_{C^0([s_*,s^*])} \lesssim_{p,q,s_*,s^*} \left( \int_{s_0}^{2s_1} \left(u^2 + (u')^2\right)d\mu_{h_{\varrho(\tau)}} \right)^{\frac{1}{2}} \leqslant \|u(\cdot, \tau)\|_{H^1(\mu_{h_{\varrho(\tau)}})}.
    \end{equation*} Multiplying the above by $e^{-\kappa\tau}$, we now apply the energy estimates (\ref{eqn:parabolicEnergyEstH1H1}) and (\ref{eqn:fullParabolicL2EnergyEst}) to see: \begin{equation*}
        \begin{split}
            e^{-2\kappa\tau}\|u(\cdot, \tau)&\|_{C^0([s_0, 2s_1])}^2 \lesssim_{p,q,s_*,s^*} e^{-2(\kappa - \delta')\tau}e^{-2\delta'\tau}\|u(\cdot, \tau)\|_{H^1(\mu_{h_{\varrho(\tau)}})}^2 \\
            & \lesssim_{p,q, r_1, \delta'} e^{-2(\kappa - \delta')\tau} \int_{-\infty}^{\tau} e^{-2\delta'\sigma}\left(\|u(\cdot, \sigma)\|_{L^2(\mu_{h_{\varrho(\sigma)}})}^2 + \|g - C_{\varrho(\sigma)}(u)\|_{L^2(\mu_{h_{\varrho(\sigma)}})}^2\right)d\sigma \\
            & \lesssim_{p,q, \delta',r_1} e^{-2(\kappa - \delta')\tau} \int_{-\infty}^{\tau} e^{-2\delta'\sigma}\left(\|u(\cdot, \sigma)\|_{L^2(\mu_{h_{\varrho(\sigma)}})}^2 + \|g(\cdot, \sigma)\|_{L^2(\mu_{h_{\varrho(\sigma)}})}^2  +\varrho(\tau_0)^2\|u(\cdot, \sigma)\|_{H^2(\mu_{h_{\varrho(\sigma)}})}^2 \right)d\sigma \\
            & \lesssim_{p,q,r_1,\delta', \zeta} e^{-2(\kappa-\delta')\tau} \int_{-\infty}^{\tau} e^{-2\delta'\sigma}\|g(\cdot, \sigma)\|_{L^2(\mu_{h_{\varrho(\sigma)}})}^2\, d\sigma.
        \end{split}
    \end{equation*} Now it remains to use Lemma \ref{lemma:9.27} to see: \begin{equation*}
        \begin{split}
            e^{-2\kappa\tau}\|u(\cdot, \tau)\|_{C^0([s_0, 2s_1])}^2 & \lesssim_{p,q,s_*,s^*,\delta', r_1,\zeta} e^{-2(\kappa-\delta')\tau} \int_{-\infty}^{\tau} e^{-2\delta'\sigma}\|g(\cdot, \sigma)\|_{L^2(\mu_{h_{\varrho(\sigma)}})}^2\, d\sigma \\
            & \lesssim_{p,q,r_1,s_*,s^*} e^{-2(\kappa -\delta')\tau} \int_{-\infty}^{\tau} e^{2(\kappa-\delta')\sigma} \left(\|g\|_{0, \alpha}^{\kappa, \beta+2, -\gamma_-+\nu}\right)^2d\sigma \\
            & \leqslant \left(\|g\|_{0, \alpha}^{\kappa, \beta+2, -\gamma_-+\nu}\right)^2 e^{-2(\kappa -\delta')\tau} \int_{-\infty}^{\tau}  e^{2(\kappa-\delta')\sigma}\, d\sigma  \lesssim_{\kappa, \delta'} \left(\|g\|_{0, \alpha}^{\kappa, \beta+2, -\gamma_-+\nu}\right)^2. \,\, \qedhere
        \end{split}
    \end{equation*}
\end{proof}

We now have all the ingredients to establish a full a priori weighted Schauder estimate for the non-local equation (\ref{eqn:globalNonLocalEqn}). Combined with our embedding theorem for the globally weighted H\"{o}lder spaces, we can derive the existence of an ancient solution whenever the forcing term has sufficiently fast decay in time as $\tau \rightarrow -\infty$.

\begin{thm}[Linear existence theory]\label{thm:existenceSchauder}
    Let $\kappa > -\lambda_2$, $\nu \in (0, \gamma_--1)$ and $\beta = \gamma_- + \varepsilon$, where we pick $\delta, \varepsilon \ll 1$ sufficiently small as Lemma \ref{lemma:origin} and Corollary \ref{cor:OGCorrectionSchauderEst}. Let $g \in \mathcal{CHS}^{0, \alpha}_{\kappa, \beta+2, -\gamma_-+\nu}([0,\infty) \times (-\infty, \tau_0])$ such that $g$ satisfies (\ref{eqn:OGcondition12}). Then up to modifying $\overline{\tau}_0(p,q,s_0,s_1,s_2,R,\alpha,\varepsilon, \kappa, \nu) \ll -1$, for $\tau_0 \leqslant \overline{\tau}_0$, there exists an ancient solution $u \colon [0, \infty) \times (-\infty, \tau_0] \rightarrow \mathbb{R}$ to: \begin{equation}\label{eqn:NonLocalLinearEqnFinal}
        \left(\frac{\partial}{\partial \tau} - \mathscr{L}_{h_{\varrho(\tau)}}\right)u = g - C_{\varrho(\tau)}(u) \quad \text{ on }\,\, (0, \infty) \times (-\infty, \tau_0).
    \end{equation} Moreover, an ancient solution satisfies $u \in \mathcal{CHS}^{2,\alpha}_{\kappa, \beta, 2-\gamma_-+\nu}([0,\infty) \times (-\infty, \tau_0])$ and the following a priori estimate: \begin{equation}\label{eqn:fullAPrioriEstSchauder}
        \|u\|_{2, \alpha}^{\kappa,\beta, 2-\gamma_-+\nu} \lesssim_{p,q,s_0,s_1,s_2,R,\kappa,\varepsilon, \nu} \|g\|_{0, \alpha}^{\kappa, \beta+2, -\gamma_-+\nu}.
    \end{equation}
\end{thm}
\begin{proof}
    Fix some arbitrary $\delta' \in (0, -\lambda_2)$ and notice $\mathcal{CHS}^{0, \alpha}_{\kappa, \beta+2, -\gamma_-+\nu}([0, \infty) \times (-\infty, \tau_0]) \hookrightarrow L^2_{\delta'}L^2(\mu_h)$ by Lemma \ref{lemma:9.27}. Thus Theorem \ref{thm:existAncientSoln} gives us the existence of a weak solution $u \in H^1_{\delta'}L^2(\mu_h) \cap L^2_{\delta'}H^2(\mu_h)$ to our non-local equation. Standard parabolic theory implies in addition $u(\cdot, \tau) \in C^{2, \alpha}_{loc}((0, \infty))$ and $\frac{\partial u}{\partial \tau}(\cdot, \tau) \in C^{0, \alpha}_{loc}((0, \infty))$ for each $\tau \leqslant \tau_0$. Now we shall upgrade the weighted Schauder estimates from Theorem \ref{thm9.6}, \ref{thm9.7} to true a priori estimates. Indeed, first observe by applying the $L^{\infty}$ nonconcentration inequality in Theorem \ref{thm:LInftyNonConcentrationAncientSoln} over the inner region, we have for all $\tau \leqslant \tau_0$: \begin{equation*}
        \begin{split}
            e^{-\kappa\tau}\|u(\cdot, \tau)\|_{C^{2, \alpha}_{\beta}([0, 2s_0])}^{HS} & \lesssim_{p,q, r_1, s_0, s_1, s_2, R \alpha, \kappa, \tau_0} \sup_{\tau \leqslant \tau_0} e^{-\kappa\tau}\|u(\cdot, \tau)\|_{C^0_{\beta}([0, \frac{5}{2}s_0])}^{HS} + \sup_{\tau \leqslant \tau_0}e^{-\kappa\tau}\|g(\cdot, \tau)\|_{C^{0, \alpha}_{\beta+2}([0, \frac{5}{2}s_0])}^{HS}\\
            & \lesssim_{p,q, s_0, \kappa, r_1, \varepsilon} \sup_{\tau \leqslant \tau_0} e^{-\kappa\tau}\|u(\cdot, \tau)\|_{C^0_{\beta}([\widetilde{s}_0, \frac{5}{2}s_0])}^{HS} + \sup_{\tau \leqslant \tau_0} e^{-\kappa\tau}\|g(\cdot, \tau)\|_{C^{0, \alpha}_{\beta+2}([0, \frac{5}{2}s_0])}^{HS} \\
            & \lesssim_{p,q,s_0, \widetilde{s}_0} \sup_{\tau \leqslant \tau_0} e^{-\kappa\tau}\|u(\cdot, \tau)\|_{C^0([\widetilde{s}_0, \frac{5}{2}s_0])} + \sup_{\tau \leqslant \tau_0} e^{-\kappa\tau}\|g(\cdot, \tau)\|_{C^{0, \alpha}_{\beta+2}([0, \frac{5}{2}s_0])}^{HS},
        \end{split}
    \end{equation*} for some choice of $\widetilde{s}_0 = \widetilde{s_0}(p,q,s_0, \alpha, \kappa, \varepsilon) \in (0, \frac{5}{2}s_0)$, where we have used Corollary \ref{cor:OGCorrectionSchauderEst} with $\overline{\tau}_0 \ll -1$ to absorb the correction term into LHS. Notice the weighted norm $\|\cdot\|_{C^0_{\beta}}^{HS}$ is uniformly equivalent to the standard unweighted $C^0$ norm over any compact set away from the origin. Similarly, Theorem \ref{thm9.7} and (\ref{eqn:barrierInfty}) gives us: \begin{equation*}
        \begin{split}
            e^{-\kappa\tau}\|u(\cdot, \tau)\|_{C^{2, \alpha}_{2-\gamma_-+\nu}([s_1, \infty))}^{hom} & \lesssim_{p,q,\alpha, \kappa, s_1, \nu} \sup_{\tau \leqslant \tau_0} e^{-\kappa\tau}\|u(\cdot, \tau)\|_{C^0_{2-\gamma_-+\nu}([\frac{s_1}{2}, \infty))}^{hom} + \sup_{\tau \leqslant \tau_0} e^{-\kappa\tau}\|g(\cdot, \tau)\|_{C^{0, \alpha}_{-\gamma_-+\nu}([\frac{s_1}{2}, \infty))}^{hom} \\
            & \lesssim_{p,q,s_1} \sup_{\tau \leqslant \tau_0} e^{-\kappa\tau}\|u(\cdot, \tau)\|_{C^0([\frac{s_1}{6}, 2s_1]))} + \sup_{\tau \leqslant \tau_0} e^{-\kappa\tau}\|g(\cdot, \tau)\|_{C^{0, \alpha}_{-\gamma_-+\nu}([\frac{s_1}{2}, \infty))}^{hom}.
        \end{split}
    \end{equation*} Now it remains to apply Lemma \ref{lemma:DeGenC0EstLin} to control the $C^0$ pieces over $[\widetilde{s}_0, 2s_1]$ and combine the above estimates.
\end{proof}

\section{Fixed point argument and gluing of weighted regions}

Given the $L^2$ theory and weighted Schauder estimates over different regions from the previous section, we can now tackle the non-linear problem via several applications of a fixed point argument. First, for fixed $(\varrho, a_2)$ satisfying Assumption \ref{asumpn:TimeParameter}, one develops a non-linear existence theory given that the unstable components of the non-linear error is projected away, whence the linear existence theory applies. Then we will show that one can make a particular choice of the parameters such that the error, depending on $(\varrho, a_2)$, automatically satisfies (\ref{eqn:OGcondition12}). In particular, inserting the solution for the projected non-linear equation with this choice of parameters into our main ansatz, we obtain a solution to (\ref{eqn:RMCFpq}) with prescribed asymptotics.

\subsection{Error projection onto the stable $\mathscr{L}_f$-eigenspaces}

Linearising at the degenerating HS profiles $h_{\varrho(\tau)}$ with an orthogonality correction term, the rescaled flow equation, with our ansatz $U(\cdot, \tau) = h_{\varrho(\tau)} + \widetilde{u}(\cdot, \tau)$, is equivalent to: \begin{equation}
    \left(\frac{\partial}{\partial \tau} - \mathscr{L}_{h_{\varrho(\tau)}}\right)u = \mathscr{E}_{\tau}(\widetilde{u}) - C_{\varrho(\tau)}(u) = \left(\mathscr{Q}_{\tau}(\widetilde{u}) - \Xi(\tau) + C_{\varrho(\tau)}(u)\right) - C_{\varrho(\tau)}(u),
\end{equation} where $\widetilde{u}(\cdot, \tau) = \Phi_2^{\varrho, a_2} + u(\cdot, \tau)$ is the deviation of the full profile from the scale-$\varrho(\tau)$ HS leaf. The non-linear error consists of terms which are quadratic in $\widetilde{u}$ and remainder errors along the unstable eigenmodes at main orders, which are given by: \begin{equation}\label{eqn:errorSplit}
    \begin{split}
        \mathscr{Q}_{\tau}(\widetilde{u}) & = \mathscr{Q}_{\tau}^{\varrho, a_2}(\widetilde{u}) = \mathscr{H}(h_{\varrho(\tau)} + \widetilde{u}(\cdot, \tau)) - \mathscr{H}(h_{\varrho(\tau)}) - \mathscr{L}_{h_{\varrho(\tau)}}\widetilde{u}; \\
        \Xi(\cdot, \tau) & = \Xi^{\varrho, a_2}(\cdot, \tau) = \mathscr{H}(h_{\varrho(\tau)}) - \frac{\partial h_{\varrho(\tau)}}{\partial \tau} + \left(\frac{\partial}{\partial \tau} - \mathscr{L}_{h_{\varrho(\tau)}}\right)\Phi_2^{\varrho, a_2} \\
        & = \overline{c}_0\left((1+\gamma_-)\frac{\Dot{\varrho}(\tau)}{\varrho(\tau)} + \lambda_1 + \frac{\overline{c}}{\overline{c}_0}\frac{a_2(\tau)}{\varrho(\tau)^{1+\gamma_-}}\right)\varrho(\tau)^{1+\gamma_-}\phi_{1, \varrho(\tau)} + \left(\frac{\Dot{a}_2(\tau)}{a_2(\tau)} + \lambda_2\right)a_2(\tau)\eta\phi_{2, \varrho(\tau)} + E_2(\cdot, \tau); \\
        E_2(\cdot, \tau) & = E_2^{\varrho,a_2}(\cdot, \tau) = (1-\eta)\left(\frac{\partial}{\partial \tau} - \mathscr{L}_{h_{\varrho(\tau)}}\right)(e^{-\lambda_2\tau}\overline{\varphi}_2) + \eta F_2^{\varrho, a_2}(s,\tau) - \overline{c}a_2(\tau)(1-\eta)\phi_{1,\varrho(\tau)} + \mathcal{E}_{com}^{\varrho, a_2}(\cdot, \tau);
    \end{split}
\end{equation} where $\mathcal{E}_{com}^{\varrho, a_2}$ is the commutator error supported over a region $s \sim \varrho(\tau)^{-\delta}$ as given in (\ref{eqn:commutatorErr}) and $\overline{c} = \frac{C_{2,2}}{C_{1,1}}(1+\gamma_-)$.
We first work a non-linear equation with projected error: \begin{equation}\label{eqn:projRMCF}
    \left(\frac{\partial}{\partial \tau} - \mathscr{L}_{h_{\varrho(\tau)}}\right)u = \Pi_{>0}\mathscr{E}_{\tau}(\widetilde{u}) - C_{\varrho(\tau)}(u),
\end{equation} where $\mathscr{E}_{\tau}(\widetilde{u}) := \mathscr{Q}_{\tau}(\widetilde{u}) + C_{\varrho(\tau)}(u) - \Xi(\tau)$ is the full error with its projection onto the stable $\mathscr{L}_f$-eigenspaces: \begin{equation}\label{eqn:projError}
    \begin{split}
        \Pi_{>0}\mathscr{E}_{\tau}(\widetilde{u}) & = \mathscr{E}_{\tau}(\widetilde{u}) - \Pi_{<0}\mathscr{E}_{\tau}(\widetilde{u}) = \mathscr{E}_{\tau}(\widetilde{u}) - \frac{\langle \eta\phi_{2, \varrho(\tau)}, \varphi_2\rangle \langle \mathscr{E}_{\tau}(\widetilde{u}), \varphi_1 \rangle - \langle \eta\phi_{2,\varrho(\tau)}, \varphi_1 \rangle\langle \mathscr{E}_{\tau}(\widetilde{u}), \varphi_2 \rangle}{\langle \phi_{1, \varrho(\tau)}, \varphi_1 \rangle \langle \eta\phi_{2, \varrho(\tau)}, \varphi_2 \rangle - \langle \eta\phi_{2,\varrho(\tau)}, \varphi_1 \rangle\langle \phi_{1,\varrho(\tau)}, \varphi_2 \rangle}\phi_{1, \varrho(\tau)} \\
         & \qquad \qquad \qquad \qquad \qquad \qquad\quad  - \frac{\langle \phi_{1, \varrho(\tau)}, \varphi_1\rangle \langle \mathscr{E}_{\tau}(\widetilde{u}), \varphi_2 \rangle - \langle \phi_{1,\varrho(\tau)}, \varphi_2 \rangle\langle \mathscr{E}_{\tau}(\widetilde{u}), \varphi_1 \rangle}{\langle \phi_{1, \varrho(\tau)}, \varphi_1 \rangle \langle \eta\phi_{2, \varrho(\tau)}, \varphi_2, \rangle - \langle \eta\phi_{2,\varrho(\tau)}, \varphi_1 \rangle\langle \phi_{1,\varrho(\tau)}, \varphi_2 \rangle} \eta\phi_{2, \varrho(\tau)},
    \end{split}
\end{equation} where we notice $\Pi_{>0} = \Pi_{>0}^{\varrho, a_2} \colon L^2(\mu_f) \rightarrow L^2(\mu_f)$ induces a well-defined linear map. Note $\Pi_{<0}^{\varrho} \colon L^2(\mu_f) \rightarrow L^2(\mu_f)$ can be viewed as a reparametrisation of the unstable $\mathscr{L}_f$-eigenspaces either from a formal computation or the following lemma.

\begin{lemma}[Nullity and orthogonality of $\varphi_i$-smoothings]\label{lemma:nullity}
    Let $\Pi_{>0} \colon L^2(\mu_f) \rightarrow L^2(\mu_f)$ be the projection map as given above in (\ref{eqn:projError}). Then we have $\Pi_{>0}\phi_{1,\varrho(\tau)} = 0 = \Pi_{>0}(\eta\phi_{2,\varrho(\tau)})$. In particular, we have $\operatorname{span}(\{\phi_{1, \varrho(\tau)}, \eta\phi_{2,\varrho(\tau)}\}) \subset \ker \Pi_{>0}$. Furthermore, let $g \in L^2(\mu_f)$ be arbitrary. Then $\Pi_{>0}g \perp_{L^2(\mu_f)} \varphi_1, \varphi_2$.
\end{lemma}
\begin{proof}
    This follows from some straight-forward computation using the linearity of $\Pi_{>0}$.
\end{proof}
\begin{cor}[Stable part of non-linear error]\label{cor:StableError}
    Continuing in the above setting, we can deduce under the projection map: \begin{equation}
        \Pi_{>0}\mathscr{E}_{\tau}(\widetilde{u}) = \Pi_{>0}\mathscr{Q}_{\tau}(\widetilde{u}) - \Pi_{>0}\Xi(\cdot, \tau) = \Pi_{>0}\mathscr{Q}_{\tau}(\widetilde{u}) - \Pi_{>0}E_2(\cdot, \tau).
    \end{equation}
\end{cor}
\begin{proof}
    This follows from the above lemma with (\ref{eqn:errorSplit}) and noticing $C_{\varrho(\tau)}(u) \in \operatorname{span}(\{\phi_{1, \varrho(\tau)}, \eta\phi_{2, \varrho(\tau)}\})$.
\end{proof}

\begin{lemma}\label{lemma:SchauderToL2}
    Let $g \in \mathcal{CHS}^{0, \alpha}_{\kappa, \beta+2, -\gamma_-+\nu}([0, \infty) \times (-\infty, \tau_0])$ with parameters chosen as in Theorem \ref{thm:existenceSchauder}. Then for $i = 1,2$: \begin{equation}
        |\langle g(\cdot, \tau), \varphi_i \rangle| \lesssim_{p,q,s_0,s_1,\kappa, \nu} e^{\kappa\tau}\left(\|g(\cdot, \tau)\|_{C^{0,\alpha}_{\beta+2}([0, 2s_0])}^{HS} + \|g(\cdot, \tau)\|_{C^{0, \alpha}([s_0, 2s_1])} + \|g(\cdot, \tau)\|_{C^{0, \alpha}_{-\gamma_-+\nu}([s_1, \infty))}^{hom}\right) \text{ for all } \tau \leqslant \tau_0.
    \end{equation}
\end{lemma}
\begin{proof}
    The proof will follows a similar strategy as in Lemma \ref{lemma:9.27}. We first split the estimates into three parts, i.e. for $i=1,2$: \begin{equation*}
        \begin{split}
            |\langle g(\cdot, \tau), \varphi_i \rangle| \leqslant \int_0^{2s_0} |g(\cdot, \tau)||\varphi_i| \, d\mu_f + \int_{s_0}^{2s_1} |g(\cdot, \tau)||\varphi_i|\, d\mu_f + \int_{s_1}^{\infty} |g(\cdot, \tau)||\varphi_i|\, d\mu_f =: I_{1,i} + I_{2,i} + I_{3,i}.
        \end{split}
    \end{equation*} For brevity, we shall suppress the dependence of the implicit multiplicative constants on $p,q, r_1, \kappa, s_0, s_1, \nu,\varepsilon$ below. Notice first over the inner region, we can obtain since $\varepsilon \ll 1$: \begin{equation*}
        \begin{split}
            I_{1,1} & \leqslant e^{\kappa\tau}\|g(\cdot, \tau)\|_{C^{0, \alpha}_{\beta+2}([0, 2s_0])}^{HS} \int_0^{2s_0} \frac{|\varphi_1(s)|}{\sqrt{\varrho^2(\tau) + s^2}^{\beta+2}}\,d\mu_f(s) \lesssim e^{\kappa\tau}\|g(\cdot, \tau)\|_{C^{0, \alpha}_{\beta+2}([0, 2s_0])}^{HS} \int_0^{2s_0} \frac{s^{n-1-\gamma_-}}{(\varrho(\tau) + s)^{\gamma_-+\varepsilon+2}}\, d\mathcal{L}^1(s) \\
            & \lesssim e^{\kappa\tau}\|g(\cdot, \tau)\|_{C^{0, \alpha}_{\beta+2}([0, 2s_0])}^{HS} \int_0^{2s_0} s^L\underbrace{\left(\frac{s}{\varrho(\tau) + s}\right)^{\gamma_-+\varepsilon+2}}_{\leqslant 1}\, d\mathcal{L}^1(s) \lesssim e^{\kappa\tau}\|g(\cdot, \tau)\|_{C^{0, \alpha}_{\beta+2}([0, 2s_0])}^{HS} \underbrace{\int_0^{2s_0} s^{-\varepsilon}d\mathcal{L}^1(s)}_{<\infty}; \\
            I_{1,2} & \lesssim e^{\kappa\tau}\|g(\cdot, \tau)\|_{C^{0, \alpha}_{\beta+2}([0, 2s_0])}^{HS} \int_0^{2s_0} \frac{s^{-\gamma_-} + s^{2-\gamma_-}}{\sqrt{\varrho^2(\tau) + s^2}^{\beta+2}}\,d\mu_f(s) \lesssim  e^{\kappa\tau}\|g(\cdot, \tau)\|_{C^{0, \alpha}_{\beta+2}([0, 2s_0])}^{HS} \int_0^{2s_0} \frac{s^{n-1-\gamma_-} + s^{n+1-\gamma_-}}{(\varrho(\tau) + s)^{\gamma_-+\varepsilon+2}}\, d\mathcal{L}^1(s) \\
            & \lesssim e^{\kappa\tau}\|g(\cdot, \tau)\|_{C^{0,\alpha}_{\beta+2}([0, 2s_0])}^{HS} \int_0^{2s_0} s^L(1+s^2) \underbrace{\left(\frac{s}{\varrho(\tau) + s}\right)^{\gamma_-+\varepsilon+2}}_{\leqslant 1}\, d\mathcal{L}^1(s) \lesssim e^{\kappa\tau}\|g(\cdot, \tau)\|_{C^{0, \alpha}_{\beta+2}([0, 2s_0])}^{HS};
        \end{split}
    \end{equation*} where we have used $L = n-3-2\gamma - \varepsilon \geqslant 8-3-2\cdot 2 - \varepsilon = 1-\varepsilon$ since $\gamma_-(n) \in (1, 2)$ for all $n \geqslant 8$. Similarly: \begin{equation*}
        \begin{split}
            I_{2,i} & \leqslant e^{\kappa\tau}\|g(\cdot, \tau)\|_{C^{0, \alpha}([s_0, 2s_1])} \int_{s_0}^{2s_1} |\varphi_i(s)|\, d\mu_f(s) \\
            & \leqslant e^{\kappa\tau}\|g(\cdot, \tau)\|_{C^{0, \alpha}([s_0, 2s_1])} \mu_f((0, \infty)) \|\varphi_i\|_{L^2(\mu_f)} \lesssim e^{\kappa\tau}\|g(\cdot, \tau)\|_{C^{0, \alpha}([s_0, 2s_1])}; \\
            I_{3, i} & \leqslant e^{\kappa\tau}\|g(\cdot, \tau)\|_{C^{0, \alpha}_{-\gamma_-+\nu}([s_1, \infty))}^{hom} \int_{s_1}^{\infty} s^{-\gamma_-+\nu}|\varphi_i(s)|\, d\mu_f(s)  \\
            & \lesssim e^{\kappa\tau}\|g(\cdot, \tau)\|_{C^{0, \alpha}_{-\gamma_-+\nu}([s_1, \infty))}^{hom}\left(\int_{s_1}^{\infty} s^{n-1-\gamma_-+\nu}e^{-\frac{n-1}{p-1}\frac{s^2}{4}}\, d\mathcal{L}^1(s)\right)^{\frac{1}{2}}\|\varphi_i\|_{L^2(\mu_f)} \leqslant e^{\kappa\tau}\|g(\cdot, \tau)\|_{C^{0, \alpha}_{-\gamma_-+\nu}([s_1, \infty))}^{hom};
        \end{split}
    \end{equation*} for $i = 1,2$ by the Cauchy-Schwarz inequality, which gives us the integral estimates over the outer and the parabolic region. 
\end{proof}

Now we have all the ingredients to state a more precise, PDE version of our main theorem, from which Theorem \ref{thm:informal} follows.

\begin{thm}[Existence of solution to non-linear equation]\label{thm:PDEMain}
    Let $p \geqslant 3$, $q \geqslant 2$, $n \geqslant 8$ such that $n+1 = p+q$. Let $\alpha \in (0,1)$, $\nu \in (0, \gamma_-(n)-1) \subset (0,1)$, $0 < s_0, s_2 \ll 1$, $s_1, R \gg 1$ be arbitrary. Then there exists some sufficiently small $0 < \varepsilon < \sigma < \delta \ll 1$ and sufficiently negative $\overline{\tau}_0 \ll -1$, all depending only on $p,q,s_0,s_1,s_2,R$, such that the following holds for any $\tau_0 \leqslant \overline{\tau}_0$. Let $\beta = \gamma_-+\varepsilon$, $\kappa >-\lambda_2$ such that $e^{(\kappa+\lambda_2)\tau} \sim_{p,q} \varrho_0(\tau)^{\sigma}$. Then there exists some $w \in C^1_{\frac{-\delta\lambda_2}{1+\gamma_-}}((-\infty, \tau_0])$, $\widetilde{a}_2 \in C^1_{\kappa_0}((-\infty, \tau_0])$ and $u \in \mathcal{CHS}^{2, \alpha}_{\kappa, \beta, 2-\gamma_-+\nu}([0, \infty) \times (-\infty, \tau_0])$ solving the following non-local equation: \begin{equation}\label{eqn:RMCFNonLinearUnProj}
        \left( \frac{\partial}{\partial \tau} - \mathscr{L}_{h_{\varrho(\tau)}} \right)u = \mathscr{E}_{\tau}^{\varrho, a_2}(\widetilde{u}) - C_{\varrho(\tau)}(u) \quad \text{ on } \,\, (0, \infty) \times (-\infty, \tau_0),
    \end{equation} where $\varrho(\tau) = \varrho[w](\tau)$ and $a_2(\tau) = e^{-\lambda_2\tau} + \widetilde{a}_2(\tau)$ are as given in Assumption \ref{asumpn:TimeParameter}. In particular, writing $\Phi_2 = \Phi_2^{\varrho, a_2}$ as in (\ref{eqn:Phi2AnsatzGluingMode}) with the above choice of parameters $(\varrho, a_2)$, we obtain a solution $U$ to the RMCF equation (\ref{eqn:RMCFpq}) given by (\ref{eqn:RMCFAnsatzRhoA2}).
\end{thm}

\subsection{Weighted non-linear H\"{o}lder estimates}\label{section:SolnOpEst}

For fixed pair of parameters $(\varrho, a_2)$ satisfying Assumption \ref{asumpn:TimeParameter}, we derive weighted estimates for the projected non-linear error $\Pi_{>0}\mathscr{E}_{\tau}(\widetilde{u}) = \Pi_{>0}^{\varrho}\mathscr{E}_{\tau}^{\varrho, a_2}(\widetilde{u})$. Combined with our linear existence theory for the non-local equation (\ref{eqn:NonLocalLinearEqnFinal}), we show the well-definedness of a solution operator $\mathscr{S} = \mathscr{S}[\varrho, a_2]$ for the projected non-linear equation (\ref{eqn:projRMCF}). Let $\sigma > 0$ to be determined later and we pick $\kappa = \kappa(\sigma) > -\lambda_2$ such that $e^{(\kappa+\lambda_2)\tau} \sim_{p,q} \varrho_0(\tau)^{\sigma}$. For brevity, we also introduce the following short-hand notation, i.e. for any $u \colon [0, \infty) \times (-\infty, \tau_0] \rightarrow \mathbb{R}$: \begin{equation}
    \begin{split}
        \textit{Inner region: } & \quad \|u\|_{2, \alpha, \beta}^{(\mathfrak{w})} := \sup_{\tau \leqslant \tau_0} e^{-\mathfrak{w}\tau}\|u(\cdot, \tau)\|_{C^{2, \alpha}_{\beta}([0, 2s_0])}^{HS}; \\ 
        \textit{Parabolic region: } & \quad \|u\|_{2, \alpha, P}^{(\mathfrak{w})} := \sup_{\tau \leqslant \tau_0} e^{-\mathfrak{w}\tau}\|u(\cdot, \tau)\|_{C^{2, \alpha}([s_0, 2s_1])}; \\ 
        \textit{Outer region: } & \quad \|u\|_{2, \alpha, 2-\gamma_-+\nu}^{\mathfrak{w}} := \sup_{\tau \leqslant \tau_0} e^{-\mathfrak{w}\tau}\|u(\cdot, \tau)\|_{C^{2, \alpha}_{2-\gamma_-+\nu}([s_1, \infty))}^{hom};
    \end{split}
\end{equation} where $\mathfrak{w} > \frac{-\lambda_2}{1+\gamma_-}\beta$ and $\tau_0 \leqslant \overline{\tau}_0$ with $\overline{\tau}_0 \ll -1$ to be corrected later. Similarly, we write $\|\cdot\|_{2, \alpha}^{(\mathfrak{w})} = \|\cdot\|_{2, \alpha}^{\mathfrak{w}, \beta, 2-\gamma_-+\nu}$ for the global H\"{o}lder norm. We also write $\|\cdot\|_{0, \alpha}^{(\mathfrak{w})} = \|\cdot\|_{0, \alpha}^{\mathfrak{w}, \beta+2, -\gamma_-+\nu}$ and $\|\cdot\|_{0, \alpha, \beta+2}^{(\mathfrak{w})}, \|\cdot\|_{0, \alpha, P}^{(\mathfrak{w})}, \|\cdot\|_{0, \alpha, -\gamma_-+\nu}^{(\mathfrak{w})}$ for the global and local weighted $C^{0, \alpha}$ norms over each region respectively. We may occasionally need to take the supremum over a different time interval $I \subset (-\infty, \tau_0]$, where we shall write $\|\cdot\|_{2, \alpha}^{(\mathfrak{w}); I}, \|\cdot\|_{2, \alpha, \beta}^{(\mathfrak{w}; I)}, \|\cdot\|_{2, \alpha, P}^{(\mathfrak{w}; I}, \|\cdot\|_{2, \alpha, 2-\gamma_-+\nu}^{(\mathfrak{w}); I}$ instead and similarly for the weighted $C^{0, \alpha}$ norms. Throughout Section \ref{section:SolnOpEst}, we only work with $\mathfrak{w} = \kappa$ and will henceforth drop the superscript $(\kappa)$. We will also a pointwise estimate on the approximate growing mode $\Phi_2^{\varrho, a_2}$ and its derivatives.

\begin{lemma}\label{lemma:PHI2BOUNDs}
    Let $\varrho = \varrho(\tau), a_2 = a_2(\tau)$ such that Assumption \ref{asumpn:TimeParameter} is satisfied. Let $\Phi_2^{\varrho, a_2}$ be as given in (\ref{eqn:Phi2AnsatzGluingMode}). Then for all $(s,\tau) \in [0, \infty) \times (-\infty, \tau_0]$: \begin{equation}
        \begin{split}
            |\Phi_2^{\varrho, a_2}(s, \tau)| & \lesssim a_2(\tau)\chi_{s \leqslant 2\varrho(\tau)^{-\delta}}s^2(\varrho(\tau)+s)^{-\gamma_-} + e^{-\lambda_2\tau}\chi_{s \geqslant \varrho(\tau)^{-\delta}}s^{2-\gamma_-}; \\
            |\partial_s\Phi_2^{\varrho, a_2}(s, \tau)| & \lesssim a_2(\tau)\chi_{s \leqslant 2\varrho(\tau)^{-\delta}}s(\varrho(\tau)+s)^{-\gamma_-} + e^{-\lambda_2\tau}\chi_{s \geqslant \varrho(\tau)^{-\delta}}s^{1-\gamma_-} \\
            & \qquad\qquad\quad + \chi_{\varrho(\tau)^{-\delta} \leqslant s \leqslant 2\varrho(\tau)^{-\delta}}e^{-\lambda_2\tau}\varrho_0(\tau)^{\delta\gamma_-}\mathcal{O}(s^{-\gamma_-}); \\
            |\partial_s^2\Phi_2^{\varrho, a_2}(s, \tau)| & \lesssim a_2(\tau)\chi_{s \leqslant 2\varrho(\tau)^{-\delta}}(\varrho(\tau)+s)^{-\gamma_-} + e^{-\lambda_2\tau}\chi_{s \geqslant \varrho(\tau)^{-\delta}}s^{-\gamma_-} \\
            & \qquad\qquad\quad + \chi_{\varrho(\tau)^{-\delta} \leqslant s \leqslant 2\varrho(\tau)^{-\delta}}e^{-\lambda_2\tau}\varrho_0(\tau)^{\delta\gamma_-}\mathcal{O}(s^{-\gamma_-}).
        \end{split}
    \end{equation}
\end{lemma}
\begin{proof}
    This is a straight-forward computation using (\ref{eqn:Phi2GluingModeDerivatives}), Lemma \ref{psi11boundGlobal} and decay rates of the parameters $a_2(\tau) = \mathcal{O}(e^{-\lambda_2\tau})$, $\widetilde{a}_2(\tau) = \mathcal{O}(e^{-\lambda_2\tau}\varrho_0(\tau)^{\delta(1+\gamma_-)})$ and the fact that $s \sim_{p,q,r_1} \varrho_0(\tau)^{-\delta}$ on $\operatorname{supp}(\eta_{\varrho(\tau)^{-\delta}}^{(j)})$ for each $j \geqslant 1$.
\end{proof}

\subsubsection{Almost quadratic error}

We first work with the almost quadratic part $\mathscr{Q}_{\tau}(\widetilde{u})$ of the non-linear error, which is given by: \begin{equation}
    \begin{split}
        \mathscr{Q}_{\tau}(\widetilde{u}) & := \mathscr{H}(h_{\varrho(\tau)} + \widetilde{u}(\cdot, \tau)) - \mathscr{H}(h_{\varrho(\tau)}) - \mathscr{L}_{h_{\varrho(\tau)}}\widetilde{u} = \mathscr{Q}_{1,\tau}(\widetilde{u}) + \mathscr{Q}_{2, \tau}(\widetilde{u}) + \mathscr{Q}_{3, \tau}(\widetilde{u}) + \mathscr{Q}_{lin, \tau}(\widetilde{u}) \\
        & := \left( \frac{h_{\varrho(\tau)}''}{1+(h_{\varrho(\tau)}' + \widetilde{u}')^2} - \frac{h_{\varrho(\tau)}''}{1+(h_{\varrho(\tau)}')^2} + \frac{2h_{\varrho(\tau)}''h_{\varrho(\tau)}'}{(1+(h_{\varrho(\tau)}')^2)^2}\widetilde{u}' \right) + \left(\frac{\widetilde{u}''}{1+(h_{\varrho(\tau)}' + \widetilde{u}')^2} - \frac{\widetilde{u}''}{1+(h_{\varrho(\tau)}')^2}\right) \\
        & \qquad - \left(\frac{q-1}{h_{\varrho(\tau)} + \widetilde{u}} - \frac{q-1}{h_{\varrho(\tau)}} +\frac{q-1}{h_{\varrho(\tau)}^2}\widetilde{u}\right) + \left(\frac{s}{2} - \frac{1}{1+(h_{\varrho(\tau)}')^2}\left(\frac{s}{2} + \frac{h_{\varrho(\tau)}'h_{\varrho(\tau)}}{2}\right)\right)\widetilde{u}' 
    \end{split}
\end{equation} We will first need the following technical lemmas to see that the non-linear part of $\mathscr{Q}_{\tau}(\widetilde{u})$ is quadratic in $\widetilde{u}$ and its derivatives.

\begin{lemma}\label{lemma:smallnessSchauder}
    Let $\varrho, a_2$ satisfy Assumption \ref{asumpn:TimeParameter}. There exists $0 < R_0 = R_0(p,q,\delta,s_0,s_1,s_2,R) \ll 1$ and some possibly smaller $\overline{\tau}_0 = \overline{\tau}_0(p,q,\delta,s_0,s_1,s_2,R) \ll -1$ such that for any $\tau_0 \leqslant \overline{\tau}_0$, if $\|u\|_{2, \alpha}^{\kappa, \beta, 2-\gamma_-+\nu} \leqslant R_0$, then: \begin{equation}
        \begin{dcases*}
            \left|\frac{1}{1+(h_{\varrho(\tau)}'+\widetilde{u}')^2} - \frac{1}{1+(h_{\varrho(\tau)}')^2} + \frac{2h_{\varrho(\tau)}'}{(1+(h_{\varrho(\tau)}')^2)^2}\widetilde{u}' \right| \lesssim |\widetilde{u}'|^2; \\
            \qquad \qquad \qquad \qquad \qquad \quad \,\, \left|\frac{1}{h_{\varrho(\tau)} + \widetilde{u}} - \frac{1}{h_{\varrho(\tau)}} + \frac{\widetilde{u}}{h_{\varrho(\tau)}^2} \right| \lesssim \frac{\widetilde{u}^2}{h_{\varrho(\tau)}^3};
        \end{dcases*} \quad \text{ everywhere on }\,\, (0,\infty) \times (-\infty, \tau_0].
    \end{equation} 
\end{lemma}
\begin{proof}
    Write $h^{(j)} = h_{\varrho(\tau)}^{(j)}$ for brevity. By recalling the power series expansion of $x \mapsto \frac{1}{1+x}$: \begin{equation*}
        \begin{split}
            \frac{1}{1+(h'+\widetilde{u}')^2} & = \frac{1}{1+(h')^2}\frac{1}{1+\frac{2h'\widetilde{u}'+(\widetilde{u}')^2}{1+(h')^2}} = \frac{1}{1+(h')^2}\left(1 - \frac{2h'\widetilde{u}'+(\widetilde{u}')^2}{1+(h')^2} + \mathcal{O}\left(\left(\frac{2h'\widetilde{u}'+(\widetilde{u}')^2}{1+(h')^2}\right)^2\right) \right) \\
            & = \frac{1}{1+(h')^2}\left(1 - \frac{2h'}{1+(h')^2}\widetilde{u}' + \mathcal{O}(|\widetilde{u}'|^2) \right) \quad \text{ if } \,\, \left|\frac{2h'\widetilde{u}'+(\widetilde{u}')^2}{1+(h')^2}\right| < 1,
        \end{split}
    \end{equation*} which holds $|\widetilde{u}'| < \frac{1}{3\|h_1'\|_{\infty}}$ and $|\widetilde{u}'|^2 < \frac{1}{3}$. For brevity, we drop the implicit constants depending on $p,q,\delta,s_0,s_1,s_2,R$ in the estimates below. Now for all $\tau \leqslant \tau_0$, a straight-forward computation using the definition of the weighted norms: \begin{equation*}
        \begin{split}
            |\widetilde{u}'(s, \tau)| & \leqslant a_2(\tau)|\phi_{2,\varrho(\tau)}'(s)| + |u'(s, \tau)| \lesssim \frac{\varrho(\tau)^{1+\gamma_-}s}{(\varrho(\tau)+s)^{\gamma_-}} + \frac{e^{\kappa\tau}\|u\|_{2, \alpha, \beta}}{(\varrho(\tau)+s)^{1+\beta}} \lesssim \varrho(\tau)^2 + \varrho_0(\tau)^{\sigma-\varepsilon}\|u\|_{2, \alpha, \beta} \quad s \in [0, 2s_0]; \\
            |\widetilde{u}'(s, \tau)| & \leqslant a_2(\tau)|\phi_{2,\varrho(\tau)}'(s)| + |u'(s, \tau)| \lesssim \frac{\varrho(\tau)^{1+\gamma_-}s}{(\varrho(\tau)+s)^{\gamma_-}} + e^{\kappa\tau}\|u\|_{2, \alpha, P} \lesssim_{s_0} \varrho(\tau)^{1+\gamma_-} + e^{\kappa\tau}\|u\|_{2, \alpha, P} \quad s \in [s_0, 2s_1]; \\
            |\widetilde{u}'(s, \tau)| & \lesssim \chi_{s \leqslant 2\varrho(\tau)^{-\delta}}\frac{a_2(\tau)s}{(\varrho(\tau)+s)^{\gamma_-}} + \chi_{s \geqslant \varrho(\tau)^{-\delta}}e^{-\lambda_2\tau}s^{1-\gamma_-} \\
            & \qquad  + \chi_{\varrho(\tau)^{-\delta} \leqslant s \leqslant 2\varrho(\tau)^{-\delta}}e^{-\lambda_2\tau}\mathcal{O}(\varrho^2(\tau)s^{-(1+\gamma_-)}) + e^{\kappa\tau}s^{1-\gamma_- +\nu}\|u\|_{2, \alpha, 2-\gamma_-+\nu} \\
            & \lesssim e^{-\lambda_2\tau}\left( s^{1-\gamma_-} + \mathcal{O}(\varrho^2(\tau)s^{-(1+\gamma_-)}) \right) + e^{\kappa\tau}\|u\|_{2, \alpha, 2-\gamma_-+\nu} \lesssim e^{-\lambda_2\tau} + e^{\kappa\tau}\|u\|_{2, \alpha, 2-\gamma_-+\nu} \quad s \in [s_1, \infty),
        \end{split}
    \end{equation*} where the RHS can be made arbitrarily small by picking $\tau_0 \ll -1$ and $\|u\|_{2, \alpha}^{\kappa,\beta, 2-\gamma_-} \leqslant R_0 \ll 1$. Similarly we have: \begin{equation*}
        \frac{1}{h+\widetilde{u}} = \frac{1}{h}\frac{1}{1+\frac{\widetilde{u}}{h}} = \frac{1}{h}\left(1-\frac{\widetilde{u}}{h} + \mathcal{O}\left(\frac{\widetilde{u}^2}{h^2}\right)\right) = \frac{1}{h} - \frac{\widetilde{u}}{h^2} + \mathcal{O}\left(\frac{\widetilde{u}}{h^3}\right) \quad \text{ if }\,\, \left|\frac{\widetilde{u}}{h}\right| < 1,
    \end{equation*} which would follows since for all $\tau \leqslant \tau_0$, we have: \begin{equation*}
        \begin{split}
            |\widetilde{u}(s,\tau)| & \leqslant a_2(\tau)|\phi_{2, \varrho(\tau)}| + |u(s, \tau)| \lesssim \frac{a_2(\tau)s^2}{(\varrho(\tau)+s)^{\gamma_-}} + \frac{e^{\kappa\tau}\|u\|_{2,\alpha, \beta}}{(\varrho(\tau) + s)^{\beta}} \\
            & \lesssim \varrho^3(\tau) + \varrho(\tau)^{1+\sigma-\varepsilon}\|u\|_{2, \alpha, \beta} < h_{\varrho(\tau)}(s) \quad s \in [0, 2s_0]; \\
            |\widetilde{u}(s, \tau)| & \leqslant a_2(\tau)|\phi_{2, \varrho(\tau)}(s)| + |u(s, \tau)| \lesssim a_2(\tau)s_1^{2-\gamma_-} + e^{\kappa\tau}\|u\|_{2,\alpha, P} < h_{\varrho(\tau)}(s) \quad s \in [s_0, 2s_1]; \\
            |\widetilde{u}(s, \tau)| & \lesssim \chi_{s \leqslant 2\varrho(\tau)^{-\delta}}\frac{a_2(\tau)s^2}{(\varrho(\tau)+s)^{\gamma_-}} + \chi_{s \geqslant \varrho(\tau)^{-\delta}}e^{-\lambda_2\tau}s^{2-\gamma_-} + e^{\kappa\tau}s^{2-\gamma_-+\nu}\|u\|_{2, \alpha, 2-\gamma_-+\nu} \\
            & \lesssim e^{-\lambda_2\tau}s^{2-\gamma_-} + e^{\kappa\tau}s^{2-\gamma_-+\nu}\|u\|_{2, \alpha, 2-\gamma_-+\nu} < h_{\varrho(\tau)}(s) \quad s \in [s_1, \infty);
        \end{split}
    \end{equation*} where we notice $0 < 2-\gamma_-(n) < 2-\gamma_-(n) +\nu < 1$ for all $n \geqslant 8$ and the last step in all three inequalities above follows by choosing $\tau_0 \ll -1$ and $R_0 \ll 1$.
\end{proof}

For the remaining estimates on the almost quadratic error, for brevity, we shall omit the dependence of a multiplicative constant depending on $p,q,\delta,s_0,s_1,s_2,R,R_0,\varepsilon,\nu$. Using Lemma \ref{lemma:smallnessSchauder} and the estimate (\ref{eqn9.14}) for the linear part of $\mathscr{Q}_{\tau}(\widetilde{u})$, we can deduce whenever $\tau_0 \leqslant \overline{\tau}_0$ and $\|u\|_{2, \alpha}^{\kappa, \beta, 2-\gamma_-} \leqslant R_0$: \begin{equation} \label{eqn:errorSplitSmallness}
    \begin{split}
        \left|\frac{h_{\varrho(\tau)}''}{1+(h_{\varrho(\tau)}' + \widetilde{u}')^2} - \frac{h_{\varrho(\tau)}''}{1+(h_{\varrho(\tau)}')^2} + \frac{2h_{\varrho(\tau)}''h_{\varrho(\tau)}'}{(1+(h_{\varrho(\tau)}')^2)^2}\widetilde{u}'\right| & \lesssim |h_{\varrho(\tau)}''||\widetilde{u}'(\cdot, \tau)|^2 \lesssim |h_{\varrho(\tau)}''|\left(|\partial_s\Phi_2^{\varrho, a_2}(\cdot, \tau)|^2 + |u'(\cdot, \tau)|^2\right); \\
        \left|\frac{\widetilde{u}''}{1+(h_{\varrho(\tau)}' + \widetilde{u}')^2} - \frac{\widetilde{u}''}{1+(h_{\varrho(\tau)}')^2}\right| & \lesssim |\widetilde{u}''||\widetilde{u}'| \lesssim \left(|u''|+ |\partial_s^2\Phi_2^{\varrho, a_2}|\right)\left(|u'| + |\partial_s\Phi_2^{\varrho, a_2}|\right); \\
        \left| \frac{q-1}{h_{\varrho(\tau)} + \widetilde{u}} - \frac{q-1}{h_{\varrho(\tau)}} +\frac{q-1}{h_{\varrho(\tau)}^2}\widetilde{u} \right| & \lesssim \frac{\widetilde{u}^2(\cdot, \tau)}{h_{\varrho(\tau)}^3} \lesssim \frac{1}{h_{\varrho(\tau)}^3}\left(|\Phi_2^{\varrho, a_2}|^2 + u^2(\cdot,\tau)\right); \\
        \left|\left(\frac{s}{2} - \frac{1}{1+(h_{\varrho(\tau)}')^2}\left(\frac{s}{2} + \frac{h_{\varrho(\tau)'h_{\varrho(\tau)}}}{2}\right)\right)\widetilde{u}'\right| & \lesssim \varrho(\tau)^{1+\gamma_-}(\varrho(\tau)+s)^{-\gamma_-}\left(|\partial_s\Phi_2^{\varrho, a_2}| + |u'(\cdot, \tau)|\right).
    \end{split}
\end{equation}

\begin{lemma}\label{lemma:QuadErrorEst1}
    Let $\overline{\tau}_0 \ll -1$ and $R_0 \ll 1$ be chosen as in Lemma \ref{lemma:smallnessSchauder}. Writing $\widetilde{u}(\cdot, \tau) = \Phi_2^{\varrho, a_2} + u(\cdot, \tau)$, we denote by: \begin{equation}
        \mathscr{Q}_{1, \tau}(\widetilde{u}) := \frac{h_{\varrho(\tau)}''}{1+(h_{\varrho(\tau)}' + \widetilde{u}')^2} - \frac{h_{\varrho(\tau)}''}{1+(h_{\varrho(\tau)}')^2} + \frac{2h_{\varrho(\tau)}''h_{\varrho(\tau)}'}{(1+(h_{\varrho(\tau)}')^2)^2}\widetilde{u}'.
    \end{equation} Then for all $\tau_0 \leqslant \overline{\tau}_0$ and $u \in \mathcal{CHS}^{2, \alpha}_{\kappa, \beta, 2-\gamma_-+\nu}([0, \infty) \times (-\infty, \tau_0])$ such that $\|u\|_{2, \alpha}^{\kappa, \beta, 2-\gamma_-+\nu} \leqslant R_0$, we have for every $\tau \leqslant \tau_0$: \begin{equation}
        \begin{split}
            e^{-\kappa\tau}\|\mathscr{Q}_{1, \tau}(\widetilde{u})\|_{C^{0, \alpha}_{\beta+2}([0, 2s_0])}^{HS} & \lesssim \varrho_0(\tau)^{\sigma-\varepsilon}\|u\|_{2, \alpha, \beta}^2 + \varrho_0(\tau)^{4+\varepsilon-\sigma}; \\
            e^{-\kappa\tau}\|\mathscr{Q}_{1, \tau}(\widetilde{u})\|_{C^{0, \alpha}([s_0, 2s_1])} & \lesssim \varrho_0(\tau)^{2(1+\gamma_-)+\sigma}\|u\|_{2, \alpha, P}^2 + \varrho_0(\tau)^{2(1+\gamma_-) - \sigma}; \\
            e^{-\kappa\tau}\|\mathscr{Q}_{1, \tau}(\widetilde{u})\|_{C^{0, \alpha}_{-\gamma_-+\nu}([s_1, \infty))}^{hom} & \lesssim \varrho_0(\tau)^{2(1+\gamma_-) + \sigma} \|u\|_{2, \alpha, 2-\gamma_-+\nu}^2 + \varrho_0(\tau)^{2(1+\gamma_-)-\sigma}.
        \end{split}
    \end{equation}
\end{lemma}
\begin{proof}
    This is a straight-forward consequence of (\ref{eqn:errorSplitSmallness}), (\ref{eqn5.18}), (\ref{eqn:5.23}) and Lemma \ref{psi11boundGlobal}. Indeed, for all $s \in [0, 2s_0]$: \begin{equation*}
        \begin{split}
            e^{-\kappa\tau}&\sqrt{\varrho^2(\tau) + s^2}^{\beta+2}|\mathscr{Q}_{1,\tau}(\widetilde{u})| \lesssim e^{-\kappa\tau}(\varrho(\tau)+s)^{\beta+2}|h_{\varrho(\tau)}''(s)|\left(a_2^2(\tau)\phi_{2, \varrho(\tau)}'(s)^2 + |u'(s, \tau)|^2\right) \\
            & \lesssim e^{-\kappa\tau}(\varrho(\tau)+s)^{\beta+2}\frac{\varrho(\tau)^{1+\gamma_-}}{(\varrho(\tau)+s)^{2+\gamma_-}} \left(\frac{e^{2\kappa\tau}\|u\|_{2, \alpha, \beta}^2}{(\varrho(\tau) + s)^{2(\beta+1)}} + a_2^2(\tau)s^2(\varrho(\tau)+s)^{-2\gamma_-}\right) \\
            & \lesssim \frac{\varrho_0(\tau)^{2(1+\gamma_-)+\sigma} \|u\|_{2,\alpha, \beta}^2}{(\varrho(\tau) + s)^{2(2+\gamma_-)+ \varepsilon}} + \frac{\varrho_0(\tau)^{1+\gamma_- -\sigma}a_2(\tau)s^2}{(\varrho(\tau)+s)^{2\gamma_- - \varepsilon}} \\
            & \leqslant \varrho_0(\tau)^{\sigma-\varepsilon}\|u\|_{2,\alpha, \beta}^2 + \varrho_0(\tau)^{4+\varepsilon -\sigma}\left(\frac{s}{\varrho(\tau)+s}\right)^2\left(\frac{\varrho(\tau)}{\varrho(\tau)+s}\right)^{2\gamma_- - 2-\varepsilon} \leqslant \varrho_0(\tau)^{\sigma-\varepsilon}\|u\|_{2,\alpha, \beta}^2 + \varrho_0(\tau)^{4+\varepsilon -\sigma},
        \end{split}
    \end{equation*} where we have used (\ref{eqn5.18}) and the estimate from Lemma \ref{psi11boundGlobal}. Over the parabolic region, we have: \begin{equation*}
        \begin{split}
            e^{-\kappa\tau}|\mathscr{Q}_{1, \tau}(\widetilde{u})| & \lesssim e^{-\kappa\tau}\frac{\varrho(\tau)^{1+\gamma_-}}{(\varrho(\tau)+s)^{2+\gamma_-}}\left(a_2^2(\tau)s^2(\varrho(\tau)+s)^{-2\gamma_-} + e^{2\kappa\tau}\|u\|_{2, \alpha, P}^2\right) \\
            & \lesssim \varrho_0(\tau)^{1+\gamma_- - \sigma}a_2(\tau)s_0^{-3\gamma_-} + e^{\kappa\tau}\varrho(\tau)^{1+\gamma_-}s_0^{-(2+\gamma_-)}\|u\|_{2,\alpha,P}^2 \\
            & \lesssim \varrho_0(\tau)^{2(1+\gamma_-)+\sigma}\|u\|_{2, \alpha, P}^2 + \varrho_0(\tau)^{2(1+\gamma_-) - \sigma} \quad \text{ for all }\,\, s \in [s_0, 2s_1]; 
        \end{split}
    \end{equation*} where we used the asymptotics of the HS profiles and Lemma \ref{psi11boundGlobal}. Similarly, using the bounds on $\Phi_2^{\varrho, a_2}$, we have: \begin{equation*}
        \begin{split}
            e^{-\kappa\tau}s^{\gamma_- - \nu}|\mathscr{Q}_{1, \tau}(\widetilde{u})| & \lesssim e^{-\kappa\tau}s^{\gamma_--\nu}\varrho(\tau)^{1+\gamma_-}s^{-(2+\gamma_-)}e^{2\kappa\tau}s^{2(1-\gamma_-+\nu)}\|u\|_{2, \alpha, 2-\gamma_- + \nu}^2  \\
            & \qquad + e^{-\kappa\tau}s^{-(2+\nu)}\varrho(\tau)^{1+\gamma_-}e^{-2\lambda_2\tau}\left(s^{1-\gamma_-} + \chi_{\varrho(\tau)^{-\delta} \leqslant s \leqslant 2\varrho(\tau)^{-\delta}}\mathcal{O}(\varrho(\tau)^{\delta\gamma_-}s^{-\gamma_-} \right)^2 \\
            & \lesssim e^{\kappa\tau}\varrho(\tau)^{1+\gamma_-}s^{-(2\gamma_-+\nu)}\|u\|_{2, \alpha, 2-\gamma_-+\nu}^2 + \varrho_0(\tau)^{2(1+\gamma_-) - \sigma}s^{-(2\gamma_- + \nu)} \\
            & \lesssim  e^{\kappa\tau}\varrho(\tau)^{1+\gamma_-}\|u\|_{2, \alpha, 2-\gamma_-+\nu}^2 + \varrho_0(\tau)^{2(1+\gamma_-) - \sigma} \quad \text{ for all }\,\, s \in [s_1, \infty),
        \end{split}
    \end{equation*} from which gives us the weighted $C^0$ estimates. The H\"{o}lder estimates follow via an analogous computation and hence omitted.
\end{proof}
\begin{cor}[$L^2$ non-linear error estimates I]\label{cor:L2QuadErrEstI}
    up to picking $\varepsilon = \varepsilon(n) \ll 1$ sufficiently small, we can deduce for $i=1,2$: \begin{equation}
        e^{-\kappa\tau}|\langle \mathscr{Q}_{1, \tau}(\widetilde{u}), \varphi_i \rangle_{L^2(\mu_f)}| \lesssim \varrho_0(\tau)^{1+\gamma_--\sigma} + e^{\kappa\tau}\|u\|_{2, \alpha}^2 \quad \text{ for all }\,\, \tau \leqslant \tau_0.
    \end{equation}
\end{cor}
\begin{proof}
    Similar to the proof of Lemma \ref{lemma:9.27}, we will split the $L^2(\mu_f)$-inner product estimate into three parts over the inner, parabolic and outer regions respectively. Notice first we have over the inner region: \begin{equation*}
        \begin{split}
            e^{-\kappa\tau}&\int_0^{2s_0} |\mathscr{Q}_{1, \tau}(\widetilde{u})| |\varphi_1| \, d\mu_f \lesssim e^{-\kappa\tau}\int_0^{2s_0} |h_{\varrho(\tau)}''|(a_2^2(\tau)|\phi_{2, \varrho(\tau)}'(s)|^2 + |u'(s, \tau)|^2)s^{-\gamma_-}\, d\mu_f(s) \\
            & \lesssim e^{-\kappa\tau}\int_0^{2s_0} \frac{\varrho(\tau)^{1+\gamma_-}}{(\varrho(\tau)+s)^{2+\gamma_-}}\left( \frac{a_2^2(\tau)s^2}{(\varrho(\tau)+s)^{2\gamma_-}} + \frac{e^{2\kappa\tau}\|u\|_{2, \alpha, \beta}^2}{(\varrho(\tau) + s)^{2\gamma_-+2+2\varepsilon}} \right)\, s^{n-1-\gamma_-}e^{-\frac{n-1}{p-1}\frac{s^2}{4}}\, d\mathcal{L}^1(s); \\
            & \leqslant \varrho_0(\tau)^{1+\gamma_--\sigma} \int_0^{2s_0} \frac{s^{n+1-\gamma_-}}{(\varrho(\tau)+s)^{2\gamma_-}}e^{-\frac{n-1}{p-1}\frac{s^2}{4}}\, d\mathcal{L}^1(s) + e^{\kappa\tau}\|u\|_{2, \alpha, \beta}^2 \int_0^{2s_0} \frac{s^{n-1-\gamma_-}}{(\varrho(\tau)+s)^{2\gamma_-+3+2\varepsilon}}e^{-\frac{n-1}{p-1}\frac{s^2}{4}}\, d\mathcal{L}^1(s) \\
            & \lesssim \varrho_0(\tau)^{1+\gamma_--\sigma}\underbrace{\int_0^{2s_0} s^{n+1-3\gamma_-}\,d\mathcal{L}^1}_{< \infty} + e^{\kappa\tau}\|u\|_{2, \alpha, \beta}^2 \underbrace{\int_0^{2s_0}s^{n-1-(3\gamma_-+3+2\varepsilon)}\, d\mathcal{L}^1}_{< \infty} \lesssim \varrho_0(\tau)^{1+\gamma_--\sigma} + e^{\kappa\tau}\|u\|_{2, \alpha, \beta}^2;\\
        \end{split}
    \end{equation*} where the last line in the above inequality follows from noticing $n-1-(3\gamma_-(n) + 3+2\varepsilon) \geqslant 3\sqrt{2}-5-2\varepsilon > -0.8-2\varepsilon>-1$ whenever we have $n \geqslant 8$ and $\varepsilon(n) \ll 1$ sufficiently small. Similarly, we have over the parabolic region: \begin{equation*}
        \begin{split}
            e^{-\kappa\tau}\int_{s_0}^{2s_1} |\mathscr{Q}_{1, \tau}(\widetilde{u})||\varphi_1|\, d\mu_f & \lesssim e^{-\kappa\tau}\int_{s_0}^{2s_1} \varrho(\tau)^{1+\gamma_-}s^{-2(1+\gamma_-)}(a_2^2(\tau)s^{2-2\gamma_-} + e^{2\kappa\tau}\|u\|_{2, \alpha, P}^2)\, d\mu_f \\
            & \lesssim \varrho_0(\tau)^{2(1+\gamma_-)-\sigma} \int_{s_0}^{2s_1} s^{-4\gamma_-}\, d\mu_f + e^{\kappa\tau}\varrho(\tau)^{1+\gamma_-}\|u\|_{2,\alpha, P}^2\int_{s_0}^{2s_1} s^{-2(1+\gamma_-)}\, d\mu_f \\ 
            & \lesssim \varrho_0(\tau)^{2(1+\gamma_-)-\sigma} + e^{\kappa\tau}\varrho(\tau)^{1+\gamma_-}\|u\|_{2, \alpha, P}^2;
        \end{split}
    \end{equation*} as well as integral estimates over the outer region following an analogous method: \begin{equation*}
        \begin{split}
            e^{-\kappa\tau}&\int_{s_1}^{\infty} |\mathscr{Q}_{1, \tau}(\widetilde{u})||\varphi_1|\, d\mu_f \lesssim e^{-\kappa\tau}\int_{s_1}^{\infty} \varrho(\tau)^{1+\gamma_-}s^{-2(1+\gamma_-)}(e^{-2\lambda_2\tau}s^{2-2\gamma_-} + e^{2\kappa\tau}s^{2(1-\gamma_-+\nu)}\|u\|_{2, \alpha, P}^2)\, d\mu_f \\
            & \lesssim \varrho_0(\tau)^{2(1+\gamma_-)-\sigma} \int_{s_1}^{\infty} s^{n-1-4\gamma_-}e^{-\frac{n-1}{p-1}\frac{s^2}{4}}\, d\mathcal{L}^1 + e^{\kappa\tau}\varrho(\tau)^{1+\gamma_-}\|u\|_{2, \alpha, 2-\gamma_-+\nu}^2\int_{s_1}^{\infty} s^{n-1-4\gamma_-}e^{-\frac{n-1}{p-1}\frac{s^2}{4}}\, d\mathcal{L}^1 \\
            & \lesssim \varrho_0(\tau)^{2(1+\gamma_-)-\sigma} + e^{\kappa\tau}\varrho(\tau)^{1+\gamma_-}\|u\|_{2, \alpha, 2-\gamma_-+\nu}^2.
        \end{split}
    \end{equation*} The estimates for $L^2(\mu_f)$-inner product against $\varphi_2$ is entirely analogous and hence omitted.
\end{proof}


\begin{lemma}\label{lemma:QuadErrorEst2}
     Let $\overline{\tau}_0 \ll -1$ and $R_0 \ll 1$ be chosen as in Lemma \ref{lemma:smallnessSchauder}. Writing $\widetilde{u}(\cdot, \tau) = \Phi_2^{\varrho, a_2} + u(\cdot, \tau)$, we denote by: \begin{equation}
        \mathscr{Q}_{2, \tau}(\widetilde{u}) := \frac{\widetilde{u}''}{1+(h_{\varrho(\tau)}' + \widetilde{u}')^2} - \frac{\widetilde{u}''}{1+(h_{\varrho(\tau)}')^2}.
    \end{equation} Then for all $\tau_0 \leqslant \overline{\tau}_0$ and $u \in \mathcal{CHS}^{2, \alpha}_{\kappa, \beta, 2-\gamma_-}([0, \infty) \times (-\infty, \tau_0])$ such that $\|u\|_{2, \alpha}^{\kappa, \beta, 2-\gamma_-} \leqslant R_0$, we have for every $\tau \leqslant \tau_0$: \begin{equation}
        \begin{split}
            e^{-\kappa\tau}\|\mathscr{Q}_{2, \tau}(\widetilde{u})\|_{C^{0,\alpha}_{\beta+2}([0, 2s_0])}^{HS} & \lesssim \varrho_0(\tau)^{\sigma-\varepsilon}\|u\|_{2,\alpha, \beta}^2 + \varrho_0(\tau)\|u\|_{2, \alpha, \beta} + \varrho_0(\tau)^{1+\gamma_- - \sigma}; \\
            e^{-\kappa\tau}\|\mathscr{Q}_{2, \tau}(\widetilde{u})\|_{C^{0, \alpha}([s_0, 2s_1])} & \lesssim \varrho_0(\tau)^{1+\gamma_-+\sigma}\|u\|_{2,\alpha,P}^2 + e^{-\lambda_2\tau}\|u\|_{2, \alpha, P} + \varrho_0(\tau)^{1+\gamma_- - \sigma}; \\
            e^{-\kappa\tau}\|\mathscr{Q}_{2, \tau}(\widetilde{u})\|_{C^{0, \alpha}_{-\gamma_-+\nu}([s_1, \infty))}^{hom} & \lesssim \varrho_0(\tau)^{1+\gamma_-+\sigma}\|u\|_{2, \alpha, 2-\gamma_-+\nu}^2 + \varrho_0(\tau)^{1+\gamma_-}\|u\|_{2, \alpha, 2-\gamma_-+\nu} + \varrho_0(\tau)^{1+\gamma_- - \sigma}.
        \end{split}
    \end{equation}
\end{lemma}
\begin{proof}
    This follows analogous computations as in the proof of Lemma \ref{lemma:QuadErrorEst1} using (\ref{eqn:errorSplitSmallness}) and Lemmas \ref{psi11boundGlobal}, \ref{lemma:PHI2BOUNDs}. 
\end{proof}
\begin{cor}[$L^2$ non-linear error estimate II]\label{cor:L2QuadErrEstII}
    up to picking $\varepsilon = \varepsilon(n) \ll 1$ sufficiently small, we can deduce for $i=1,2$: \begin{equation}
        e^{-\kappa\tau}|\langle \mathscr{Q}_{2, \tau}(\widetilde{u}), \varphi_i \rangle_{L^2(\mu_f)}| \lesssim_{p,q, s_0, s_1, \delta, \nu} \varrho_0(\tau)^{1+\gamma_--\sigma} + e^{-\lambda_2\tau}\|u\|_{2, \alpha}^{\kappa, \beta, 2-\gamma_-+\nu} + e^{\kappa\tau}\left(\|u\|_{2, \alpha}^{\kappa, \beta, 2-\gamma_-+\nu} \right)^2 \quad \text{ for all }\,\, \tau \leqslant \tau_0.
    \end{equation}
\end{cor}
\begin{proof}
    This follows from analogous computations as in Corollary \ref{cor:L2QuadErrEstI}, again following Lemma \ref{lemma:9.27} splitting the inner products into three regions and estimating using (\ref{eqn5.18}), (\ref{eqn:5.23}), the definition of our weighted H\"{o}lder norms and Lemma \ref{lemma:PHI2BOUNDs} over each region. 
\end{proof}

\begin{lemma}\label{lemma:QuadErrorEst3}
     Let $\overline{\tau}_0 \ll -1$ and $C \ll 1$ be chosen as in Lemma \ref{lemma:smallnessSchauder}. Writing $\widetilde{u}(\cdot, \tau) = \Phi_2^{\varrho, a_2} + u(\cdot, \tau)$, we denote by: \begin{equation}
        \mathscr{Q}_{3, \tau}(\widetilde{u}) := -\left(\frac{q-1}{h_{\varrho(\tau)} + \widetilde{u}} - \frac{q-1}{h_{\varrho(\tau)}} +\frac{q-1}{h_{\varrho(\tau)}^2}\widetilde{u}\right).
    \end{equation} Then for all $\tau_0 \leqslant \overline{\tau}_0$ and $u \in \mathcal{CHS}^{2, \alpha}_{\kappa, \beta, 2-\gamma_-}([0, \infty) \times (-\infty, \tau_0])$ with $\|u\|_{2, \alpha}^{\kappa, \beta, 2-\gamma_-+\nu} \leqslant R_0$, we have for every $\tau \leqslant \tau_0$: \begin{equation}
        \begin{split}
            e^{-\kappa\tau}\|\mathscr{Q}_{3, \tau}(\widetilde{u})\|_{C^{0, \alpha}_{\beta+2}([0, 2s_0])}^{HS} & \lesssim \varrho_0(\tau)^{\sigma-\varepsilon}\|u\|_{2, \alpha, \beta}^2 + \varrho_0(\tau)^{2\gamma_-+\varepsilon-\sigma}; \\
            e^{-\kappa\tau}\|\mathscr{Q}_{3, \tau}(\widetilde{u})\|_{C^{0, \alpha}([s_0, 2s_1])} & \lesssim \varrho_0(\tau)^{1+\gamma_-+\sigma}\|u\|_{2, \alpha, P}^2 + \varrho_0(\tau)^{1+\gamma_- - \sigma}; \\
            e^{-\kappa\tau}\|\mathscr{Q}_{3, \tau}(\widetilde{u})\|_{C^{0, \alpha}_{-\gamma_-+\nu}([s_1, \infty))}^{hom} & \lesssim \varrho_0(\tau)^{1+\gamma_-+\sigma}\|u\|_{2, \alpha, 2-\gamma_-+\nu}^2 + \varrho_0(\tau)^{1+\gamma_- - \sigma}.
        \end{split}
    \end{equation}
\end{lemma}
\begin{proof}
    The proof is entirely analogous to Lemma \ref{lemma:QuadErrorEst1}.
\end{proof}
\begin{cor}[$L^2$ non-linear error estimates III]\label{cor:L2QuadErrEstIII}
    up to picking $\varepsilon = \varepsilon(n) \ll 1$ sufficiently small, we can deduce for $i=1,2$: \begin{equation}
        e^{-\kappa\tau}|\langle \mathscr{Q}_{3, \tau}(\widetilde{u}), \varphi_i \rangle_{L^2(\mu_f)}| \lesssim_{p,q, s_0, s_1, \delta, \nu} \varrho_0(\tau)^{1+\gamma_--\sigma} + e^{\kappa\tau}\left(\|u\|_{2, \alpha}^{\kappa, \beta, 2-\gamma_-+\nu} \right)^2 \quad \text{ for all }\,\, \tau \leqslant \tau_0.
    \end{equation}
\end{cor}
\begin{proof}
    The proof again follows from analogous computations as in the proof of Corollary \ref{cor:L2QuadErrEstI}.
\end{proof}

\begin{lemma}\label{lemma:LinearErrorEst}
    Let $\overline{\tau}_0 \ll -1$ and $C \ll 1$ be chosen as in Lemma \ref{lemma:smallnessSchauder}. Writing $\widetilde{u}(\cdot, \tau) = \Phi_2^{\varrho, a_2} + u(\cdot, \tau)$, we denote by: \begin{equation}
        \mathscr{Q}_{lin, \tau}(\widetilde{u}) := \left(\frac{s}{2} - \frac{1}{1+(h_{\varrho(\tau)}')^2}\left(\frac{s}{2} + \frac{h_{\varrho(\tau)}'h_{\varrho(\tau)}}{2}\right)\right)\widetilde{u}'.
    \end{equation} Then for all $\tau_0 \leqslant \overline{\tau}_0$ and $u \in \mathcal{CHS}^{2, \alpha}_{\kappa, \beta, 2-\gamma_-}([0, \infty) \times (-\infty, \tau_0])$, we have for every $\tau \leqslant \tau_0$: \begin{equation}
        \begin{split}
            e^{-\kappa\tau}\|\mathscr{Q}_{lin, \tau}(\widetilde{u})\|_{C^{0, \alpha}_{\beta+2}([0, 2s_0])}^{HS} & \lesssim \varrho_0(\tau)^2\|u\|_{2, \alpha, \beta} + \varrho_0(\tau)^{1+\gamma_- -\sigma}; \\
            e^{-\kappa\tau}\|\mathscr{Q}_{lin, \tau}(\widetilde{u})\|_{C^{0, \alpha}([s_0, 2s_1])} & \lesssim \varrho(\tau)^{1+\gamma_-}\|u\|_{2, \alpha, P} + \varrho_0(\tau)^{1+\gamma_- - \sigma}; \\
            e^{-\kappa\tau}\|\mathscr{Q}_{lin, \tau}(\widetilde{u})\|_{C^{0, \alpha}_{-\gamma_-+\nu}([s_1, \infty))}^{hom} & \lesssim \varrho(\tau)^{1+\gamma_-}\|u\|_{2, \alpha, 2-\gamma_-+\nu} + \varrho_0(\tau)^{1+\gamma_- - \sigma}.
        \end{split}
    \end{equation}
\end{lemma}
\begin{proof}
    The estimate for the linear part is simpler. Indeed, following a similar argument as in the derivation of (\ref{eqn9.14}): \begin{equation*}
        \left|\frac{s}{2} - \frac{1}{1+(h_{\varrho(\tau)}')^2}\left(\frac{s}{2} + \frac{h_{\varrho(\tau)'h_{\varrho(\tau)}}}{2}\right)\right| = \frac{h_{\varrho(\tau)}'}{1+(h_{\varrho(\tau)}')^2} \frac{|h_{\varrho(\tau)} - sh_{\varrho(\tau)}'|}{2} \lesssim_{p,q} \varrho(\tau)^{1+\gamma_-}(\varrho(\tau)+s)^{-\gamma_-},
    \end{equation*} which holds for all $(s, \tau) \in [0, \infty) \times (-\infty, \tau_0]$. Now the estimate follows by linearity of $\widetilde{u} \mapsto \mathscr{Q}_{lin, \tau}(\widetilde{u})$ and Lemma \ref{lemma:PHI2BOUNDs}.
\end{proof}
\begin{cor}[$L^2$ estimates for linear errors]\label{cor:L2LinearErrEst}
    up to picking $\varepsilon = \varepsilon(n) \ll 1$ sufficiently small, we can deduce for $i=1,2$: \begin{equation}
        e^{-\kappa\tau}|\langle \mathscr{Q}_{lin, \tau}(\widetilde{u}), \varphi_i \rangle_{L^2(\mu_f)}| \lesssim_{p,q, s_0, s_1, \delta, \nu} \varrho_0(\tau)^{1+\gamma_--\sigma} + \varrho(\tau)^{1+\gamma_-}\|u\|_{2, \alpha}^{\kappa, \beta, 2-\gamma_-+\nu} \quad \text{ for all }\,\, \tau \leqslant \tau_0.
    \end{equation}
\end{cor}
\begin{proof}
    This follows from the pointwise estimate for the linear part above and an analogous computation as in Lemma \ref{lemma:9.27}.
\end{proof}

\begin{prop}[Global error estimate]\label{prop:QuadErrEstGlobal}
    Let $\overline{\tau}_0 \ll -1$, $R_0 \ll 1$, $\varepsilon \ll 1$ be chosen as in Lemma \ref{lemma:smallnessSchauder} and Corollary \ref{cor:L2QuadErrEstI}. Then for each $\tau_0 \leqslant \overline{\tau}_0$ and $\|u\|_{2,\alpha}^{\kappa, \beta, 2-\gamma_-} \leqslant R_0$: \begin{equation}
        \begin{split}
            e^{-\kappa\tau}\|\mathscr{Q}_{\tau}(\widetilde{u})\|_{C^{0, \alpha}_{\beta+2}([0, 2s_0])}^{HS} & \lesssim \varrho_0(\tau)^{\sigma - \varepsilon} \|u\|_{2, \alpha, \beta}^2 + \varrho_0(\tau)\|u\|_{2, \alpha, \beta} + \varrho_0(\tau)^{1+\gamma_- - \sigma}; \\
            e^{-\kappa\tau}\|\mathscr{Q}_{\tau}(\widetilde{u})\|_{C^{0, \alpha}([s_0, 2s_1])} & \lesssim \varrho_0(\tau)^{1+\gamma_-+\sigma}\|u\|_{2, \alpha, P}^2 + \varrho_0(\tau)^{1+\gamma_-}\|u\|_{2, \alpha, P} + \varrho_0(\tau)^{1+\gamma_- - \sigma}; \\
            e^{-\kappa\tau}\|\mathscr{Q}_{\tau}(\widetilde{u})\|_{C^{0, \alpha}_{-\gamma_-+\nu}([s_1, \infty))}^{hom} & \lesssim \varrho_0(\tau)^{1+\gamma_- + \sigma}\|u\|_{2, \alpha, 2-\gamma_-+\nu}^2 + \varrho_0(\tau)^{1+\gamma_-}\|u\|_{2, \alpha, 2-\gamma_-+\nu} + \varrho_0(\tau)^{1+\gamma_--\sigma}.
        \end{split}
    \end{equation} In particular, the above can be reformulated into a more succinct global estimate: \begin{equation}
        \|\mathscr{Q}_{\tau}(\widetilde{u})\|_{0, \alpha}^{\kappa, \beta+2, -\gamma_-+\nu} \lesssim \varrho_0(\tau_0)^{\sigma-\varepsilon}\|u\|_{2, \alpha}^2 + \varrho_0(\tau_0)\|u\|_{2, \alpha} + \varrho_0(\tau_0)^{1+\gamma_--\sigma}.
    \end{equation}
    Moreover, we have the following estimates on the $L^2(\mu_f)$ inner products against the unstable eigenmodes, i.e. for $i=1,2$: \begin{equation} \label{eqn:L2InnerProdQuadErrorFullKappa}
        e^{-\kappa\tau}|\langle \mathscr{Q}_{\tau}(\widetilde{u}), \varphi_i \rangle_{L^2(\mu_f)}| \lesssim \varrho_0(\tau)^{1+\gamma_--\sigma} + e^{-\lambda_2\tau}\|u\|_{2,\alpha} + e^{\kappa\tau}\|u\|_{2, \alpha}^2 \quad \text{ for all }\,\, \tau \leqslant \tau_0.
    \end{equation}
\end{prop}
\begin{proof}
    This follows by combining Lemmas \ref{lemma:QuadErrorEst1}, \ref{lemma:QuadErrorEst2}, \ref{lemma:QuadErrorEst3} and \ref{lemma:LinearErrorEst} and Corollaries \ref{cor:L2QuadErrEstI}, \ref{cor:L2QuadErrEstII}, \ref{cor:L2QuadErrEstIII} and \ref{cor:L2LinearErrEst}. 
\end{proof}

\subsubsection{Non-linear error along unstable modes}

It remains to derive estimates for the unstable components of the error. By Corollary \ref{cor:StableError}, it suffices to estimate $E_2^{\varrho, a_2}(\cdot, \tau)$ over each region. For brevity, we omit the dependence of a multiplicative constant depending on $p,q,\delta,s_0, s_1,s_2,R,\varepsilon, \nu$ in the weighted estimates below.

\begin{lemma}\label{lemma:EstInftyvarphi2}
    Let $\overline{\varphi}_2(s) = -C_{2,2}s^{2-\gamma_-}$ as usual. Then we have: \begin{equation}
        \left(\frac{\partial}{\partial \tau}- \mathscr{L}_{f_{\mathbf{C}_{p,q}}}\right)\left(e^{-\lambda_2\tau}\overline{\varphi}_2\right) = C(p,q,n)e^{-\lambda_2\tau}s^{-\gamma_-},
    \end{equation} where $C(p,q,n) = (p-1)(\frac{(2-\gamma_-)(\gamma_- - 1)}{n-1} - (2-\gamma_-) - 1)$. Moreover, for any arbitrary $\varrho = \varrho(\tau)$ satisfying Assumption \ref{asumpn:TimeParameter}: \begin{equation}
        \left|\left(\mathscr{L}_{h_{\varrho(\tau)}} - \mathscr{L}_f\right)\overline{\varphi}_2\right| \lesssim_{p,q} \varrho(\tau)^{1+\gamma_-}\left(s^{-(1+2\gamma_-)} + s^{1-2\gamma_-}\right) \quad \text{ for all }\,\, (s, \tau) \in (0, \infty) \times (-\infty, \tau_0].
    \end{equation}
\end{lemma}
\begin{proof}
    The first part follows from noting $-\lambda_2 + \frac{2-\gamma_-}{2} - \frac{1}{2} = 0$. The second part is a computation using (\ref{eqn9.18}).
\end{proof}

\begin{lemma}\label{lemma:unstableErrorEstNoU}
    Let $E_2^{\varrho, a_2} = E_2^{\varrho, a_2}(s, \tau)$ be given as in (\ref{eqn:errorSplit}). Then by picking $\sigma = \sigma(\delta, \nu) \in (0, \delta\nu)$, we obtain the following decay estimates for all $\tau \leqslant \tau_0$: \begin{equation}
        \begin{split}
            e^{-\kappa\tau}\|E_2^{\varrho, a_2}(\cdot, \tau)\|_{C^{0, \alpha}_{\beta+2}([0, 2s_0])}^{HS} & \lesssim \varrho_0(\tau)^{2-\sigma}; \\
            e^{-\kappa\tau}\|E_2^{\varrho, a_2}(\cdot, \tau)\|_{C^{0, \alpha}([s_0, 2s_1])} & \lesssim \varrho_0(\tau)^{2-\sigma}; \\
            e^{-\kappa\tau}\|E_2^{\varrho, a_2}(\cdot, \tau)\|_{C^{0, \alpha}_{-\gamma_-+\nu}([s_1, \infty))}^{hom} & \lesssim \varrho_0(\tau)^{\delta\nu-\sigma}.
        \end{split}
    \end{equation} In particular, for any fixed $(\varrho, a_2)$ satisfying Assumption \ref{asumpn:TimeParameter}, we have $\|E_2^{\varrho, a_2}\|_{0, \alpha} \lesssim \varrho_0(\tau_0)^{\delta\nu-\sigma}$.
\end{lemma}
\begin{proof}
    Notice over the inner and parabolic regions, we have $E_2(\cdot, \tau) \equiv F_2(\cdot, \tau)$ for each time $\tau \leqslant \tau_0$. Thus we have: \begin{equation*}
        \begin{split}
            e^{-\kappa\tau}\sqrt{\varrho^2(\tau) + s^2}^{\beta+2}|E_2(s, \tau)| & = e^{-\kappa\tau}\sqrt{\varrho^2(\tau) + s^2}^{\beta+2}|F_2(s, \tau)| \lesssim e^{-\kappa\tau}(\varrho(\tau)+s)^{\gamma_-+\varepsilon+2}\frac{\varrho^2(\tau)a_2(\tau)s^2}{(\varrho(\tau)+s)^{\gamma_-+2}} \\
            & \leqslant \varrho_0(\tau)^{2-\sigma}s^2(\varrho(\tau)+s)^{\varepsilon} \lesssim \varrho_0(\tau)^{2-\sigma} \quad s \in [0, 2s_0]; \\
            e^{-\kappa\tau}|E_2(s, \tau)| & = e^{-\kappa\tau}|F_2(s, \tau)| \lesssim e^{-\kappa\tau}\varrho^2(\tau)a_2(\tau)s^{-\gamma_-} \lesssim \varrho_0(\tau)^{2-\sigma} \quad s \in [s_0, 2s_1]; 
        \end{split}
    \end{equation*} where we have used the global estimate on the error term $F_2 = F_2^{\varrho, a_2}$ from Lemma \ref{lemma:NonLinearError2}. Now $F_2$ also satisfies for all $\tau \leqslant \tau_0$: \begin{equation*}
        e^{-\kappa\tau}s^{\gamma_--\nu}|F_2(s, \tau)| \lesssim e^{-\kappa\tau}s^{\gamma_--\nu}\varrho(\tau)^{3+\gamma_-}s^2(\varrho(\tau)+s)^{-(\gamma_-+2)} \lesssim \varrho(\tau)^{2(1+\gamma_-)} \quad s \in [s_1, \infty),
    \end{equation*}
    which again follows from using Lemma \ref{lemma:NonLinearError2}. Now notice over the outer region: \begin{equation*}
        \begin{split}
            e^{-\kappa\tau}s^{\gamma_--\nu}&\left|(1-\eta)\left(\left(\frac{\partial}{\partial \tau} - \mathscr{L}_f\right)(e^{-\lambda_2\tau}\overline{\varphi}_2) - \widetilde{c}_{1,1}(1+\gamma_-)a_2(\tau)\phi_{1, \varrho(\tau)} \right)\right| \lesssim e^{-\kappa\tau}s^{\gamma_--\nu}\chi_{s \geqslant \varrho(\tau)^{-\delta}}e^{-\lambda_2\tau}s^{-\gamma_-} \\
            &\lesssim e^{-(\kappa+\lambda_2)\tau}s^{-\nu}\chi_{s \geqslant \varrho(\tau)^{-\delta}} \leqslant \varrho_0(\tau)^{-\sigma}\varrho(\tau)^{\delta\nu} \lesssim \varrho_0(\tau)^{\delta\nu -\sigma} \qquad \quad s \in [s_1, \infty),
        \end{split}
    \end{equation*} which decays in time if $\sigma \in (0, \delta\nu)$. This fixes a choice of $\sigma \ll 1$ (or equivalently $\kappa > -\lambda_2$), i.e. we can take, say $\sigma = \sigma(\delta, \nu) < \frac{\delta\nu}{2}$. Now we can use (\ref{eqn:phi2InftyAsymp}) and (\ref{eqn5.20}) to deduce over the outer region: \begin{equation*}
        \begin{split}
            e^{-\kappa\tau}s^{\gamma_--\nu}&\left|\left(\delta \frac{\Dot{\varrho}(\tau)}{\varrho(\tau)}\frac{s}{\varrho(\tau)^{-\delta}} + \frac{1}{\varrho(\tau)^{-\delta}}\frac{s+h_{\varrho(\tau)}'h_{\varrho(\tau)}}{2(1+(h_{\varrho(\tau)}')^2)}\right)\eta'(a_2(\tau)\phi_{2, \varrho(\tau)} - e^{-\lambda_2\tau}\overline{\varphi}_2) \right| \\
            & \qquad \lesssim e^{-\kappa\tau}s^{\gamma_--\nu}\mathcal{O}(1)\chi_{\varrho(\tau)^{-\delta} \leqslant s \leqslant 2\varrho(\tau)^{-\delta}}\left(e^{-\lambda_2\tau}|\phi_{2,\varrho(\tau)} - \overline{\varphi}_2| + \widetilde{a}_2(\tau)|\phi_{2, \varrho(\tau)}|\right) \\
            & \qquad \lesssim e^{-\kappa\tau}s^{\gamma_--\nu}\chi_{\varrho(\tau)^{-\delta} \leqslant s \leqslant 2\varrho(\tau)^{-\delta}}e^{-\lambda_2\tau}(\mathcal{O}(\varrho(\tau)^2s^{-\gamma_-}) + \varrho_0(\tau)^{\delta(1+\gamma_-)}s^{2-\gamma_-}) \\
            & \qquad \lesssim \varrho(\tau)^{\delta\nu-\sigma}(\varrho(\tau)^2 + \varrho_0(\tau)^{\delta(1+\gamma_--2)}) \lesssim \varrho_0(\tau)^{\delta\nu-\sigma}; \\
            e^{-\kappa\tau}s^{\gamma_--\nu}&\left|\frac{2}{1+(h_{\varrho(\tau)}')^2}\frac{\eta'}{\varrho(\tau)^{-\delta}}\right||a_2(\tau)\phi_{2, \varrho(\tau)}' - e^{-\lambda_2\tau}\overline{\varphi}_2'| \\
            & \qquad \lesssim e^{-\kappa\tau}s^{\gamma_--\nu}\frac{1}{\varrho(\tau)^{-\delta}}\chi_{\varrho(\tau)^{-\delta} \leqslant s \leqslant 2\varrho(\tau)^{-\delta}} (e^{-\lambda_2\tau}\mathcal{O}(\varrho^2(\tau)s^{-(1+\gamma_-)}) + \widetilde{a}_2(\tau)|\phi_{2,\varrho(\tau)}'|) \\
            & \qquad \lesssim e^{-\kappa\tau}s^{\gamma_--1-\nu}\chi_{\varrho(\tau)^{-\delta} \leqslant s \leqslant 2\varrho(\tau)^{-\delta}}e^{-\lambda_2\tau}\left(\mathcal{O}(\varrho^2(\tau)s^{-(1+\gamma_-)}) + \varrho_0(\tau)^{\delta(1+\gamma_-)}s^{1-\gamma_-}\right) \\
            & \qquad \lesssim \varrho_0(\tau)^{\delta\nu-\sigma}(\varrho_0(\tau)^{\delta(1+\gamma_-)} + \mathcal{O}(\varrho^2(\tau)s^{-2})) \lesssim \varrho_0(\tau)^{\delta(1+\gamma_-+\nu)-\sigma}; \\
            e^{-\kappa\tau}s^{\gamma_--\nu}&\left|\frac{1}{1+(h_{\varrho(\tau)}')^2}\frac{\eta''}{\varrho(\tau)^{-2\delta}} + \left(\frac{p-1}{s} - \frac{2h_{\varrho(\tau)}''h_{\varrho(\tau)}'}{(1+(h_{\varrho(\tau)}')^2)^2}\right)\frac{\eta'}{\varrho(\tau)^{-\delta}}\right||a_2(\tau)\phi_{2, \varrho(\tau)} - e^{-\lambda_2\tau}\overline{\varphi}_2| \\
            & \qquad \lesssim e^{-\kappa\tau}s^{\gamma_--\nu}\chi_{\varrho(\tau)^{-\delta} \leqslant s \leqslant 2\varrho(\tau)^{-\delta}} \mathcal{O}(s^{-2})e^{-\lambda_2\tau}(\mathcal{O}(\varrho^2(\tau)s^{-(2+\gamma_-)}) + \varrho_0(\tau)^{\delta(1+\gamma_-)}s^{2-\gamma_-}) \\
            & \qquad \lesssim \varrho_0(\tau)^{\delta\nu-\sigma}(\mathcal{O}(\varrho^2(\tau)s^{-4}) + \varrho_0(\tau)^{\delta(1+\gamma_-)}) \lesssim \varrho_0(\tau)^{\delta(1+\gamma_-+\nu)-\sigma};
        \end{split}
    \end{equation*} since $s \sim \varrho(\tau)^{-\delta}$ on $\operatorname{supp}\eta'$. The implicit constants above depend on $p,q, s_2, R, s_1$. Now by Lemma \ref{lemma:EstInftyvarphi2}, for all $s \geqslant s_1$: \begin{equation*}
        \begin{split}
            e^{-\kappa\tau}s^{\gamma_--\nu}\left|(1-\eta)e^{-\lambda_2\tau}(\mathscr{L}_{h_{\varrho(\tau)}} - \mathscr{L}_f)\overline{\varphi}_2\right| & \lesssim e^{-\kappa\tau}s^{\gamma_--\nu}e^{-\lambda_2\tau}\varrho(\tau)^{1+\gamma_-}(s^{-(1+2\gamma_-)} + s^{1-2\gamma_-}) \\
            & \lesssim e^{-(\kappa+ \lambda_2)\tau}\varrho(\tau)^{1+\gamma_-}(s^{-(1+\gamma_-+\nu)} + s^{1-\gamma_--\nu}) \lesssim \varrho_0(\tau)^{1+\gamma_--\sigma} \qedhere
        \end{split}
    \end{equation*}
\end{proof}
\begin{cor}[$L^2$ estimate for unstable error]
    Let $E_2(\cdot, \tau) = E_2^{\varrho, a_2}(\cdot, \tau)$ be given as in (\ref{eqn:errorSplit}). Then for $i = 1,2$: \begin{equation}
        |\langle E_2(\cdot, \tau), \varphi_i \rangle| \lesssim e^{-\lambda_2\tau}\varrho_0(\tau)^{2\delta\gamma_-} \quad \text{ for all }\,\, \tau \leqslant \tau_0.
    \end{equation} 
\end{cor}
\begin{proof}
    This follows from some straight-forward computations using (\ref{eqn5.18}), (\ref{psi11boundGlobal}) and Lemmas \ref{lemma:NonLinearError2}, \ref{lemma:EstInftyvarphi2}. Notice first: \begin{equation*}
        \begin{split}
            \left|\left\langle (1-\eta)\left(\frac{\partial}{\partial \tau} - \mathscr{L}_f\right)(e^{-\lambda_2\tau}\overline{\varphi}_2), \varphi_i \right\rangle\right| & \lesssim \int \chi_{s \geqslant \varrho(\tau)^{-\delta}} e^{-\lambda_2\tau}s^{-\gamma_-}|\varphi_i(s)|\, d\mu_f(s) \\
            & \leqslant e^{-\lambda_2\tau}\varrho(\tau)^{\delta(2+\gamma_-)} \int s^2|\varphi_i(s)|\, d\mu_f(s) \lesssim e^{-\lambda_2\tau}\varrho(\tau)^{\delta(2+\gamma_-)}; \\
            \left| \langle \widetilde{c}_{1,1}(1+\gamma_-)(1-\eta)a_2(\tau)\phi_{1, \varrho(\tau)}, \varphi_i \rangle \right| & \lesssim \int \chi_{s \geqslant \varrho(\tau)^{-\delta}}a_2(\tau)s^{-\gamma_-}|\varphi_i(s)|\, d\mu_f(s) \\
            & \leqslant a_2(\tau)\varrho(\tau)^{\delta(2+\gamma_-)} \int s^2|\varphi_i(s)|\, d\mu_f(s) \lesssim a_2(\tau)\varrho(\tau)^{\delta(2+\gamma_-)};
        \end{split}
    \end{equation*} since we are working with a Gaussian measure $\mu_f$. Similarly, for the $L^2(\mu_f)$ estimates on the remaining parts in $E_2^{\varrho, a_2}$, we can use the pointwise estimates from the above proof and Lemma \ref{lemma:NonLinearError2} to deduce: \begin{equation*}
        \begin{split}
            |\langle \mathcal{E}_{com}^{\varrho, a_2}(\cdot, \tau), \varphi_i\rangle| & \lesssim \int \chi_{\varrho(\tau)^{-\delta} \leqslant s \leqslant 2\varrho(\tau)^{-\delta}} e^{-\lambda_2\tau}(s^{-\gamma_-} + s^{2-\gamma_-})|\varphi_i(s)|\, d\mu_f(s) \\
            & \leqslant e^{-\lambda_2\tau}\int \chi_{\varrho(\tau)^{-\delta} \leqslant s \leqslant 2\varrho(\tau)^{-\delta}} \varrho(\tau)^{2\delta\gamma_-}(1+s^2)^2\, d\mu_f(s) \lesssim e^{-\lambda_2\tau}\varrho(\tau)^{2\delta\gamma_-}; \\
            |\langle \eta F_2^{\varrho, a_2}(\cdot, \tau), \varphi_i \rangle| & \leqslant \int |F_2^{\varrho, a_2}(\cdot,\tau)||\varphi_i|\, d\mu_f \lesssim \int \varrho(\tau)^2a_2(\tau)s^2(\varrho(\tau)+s)^{-(2+\gamma_-)}|\varphi_i(s)|\, d\mu_f(s) \\
            & \lesssim \varrho(\tau)^2a_2(\tau) \|\varphi_1\|_{L^2(\mu_f)}\|\varphi_i\|_{L^2(\mu_f)} = \varrho(\tau)^2a_2(\tau); \\
            |\langle (1-\eta)(\mathscr{L}_{h_{\varrho(\tau)}} - \mathscr{L}_f)&(e^{-\lambda_2\tau}\overline{\varphi}_2),\varphi_i \rangle| \lesssim e^{-\lambda_2\tau}\varrho(\tau)^{1+\gamma_-} \int \chi_{s \geqslant \varrho(\tau)^{-\delta}}(s^{-(1+2\gamma_-)} + s^{1-2\gamma_-})|\varphi_i(s)|\, d\mu_f(s) \\
            & \lesssim e^{-\lambda_2\tau}\varrho(\tau)^{1+\gamma_-} \varrho(\tau)^{2\delta} \int (s^{1-2\gamma_-} + s^{3-2\gamma_-})|\varphi_i(s)|\, d\mu_f(s) \lesssim e^{-\lambda_2\tau}\varrho(\tau)^{1+\gamma_-} \varrho(\tau)^{2\delta}.
        \end{split}
    \end{equation*} Now combining the above gives us the required $L^2$ estimates. 
\end{proof}


\begin{thm}[Well-definedness of solution operator]\label{thm:SolnOperatorDefn}
    Let $\overline{\tau}_0 \ll -1$ and $R_0 \ll 1$ be chosen as in Lemma \ref{lemma:smallnessSchauder}. Let $\varepsilon < \sigma < \delta\nu$ and $\varepsilon < \delta \ll 1$ sufficiently small as in Lemma \ref{lemma:unstableErrorEstNoU}. Let $(\varrho, a_2)$ be an arbitrary fixed pair of parameters satisfying Assumption \ref{asumpn:TimeParameter}. For each $\tau_0 \leqslant \overline{\tau}_0$ and $u \in \mathcal{CHS}^{2, \alpha}_{\kappa, \beta, 2-\gamma_-}([0, \infty) \times (-\infty, \tau_0])$ such that $\|u\|_{2, \alpha}^{\kappa, \beta, 2-\gamma_-} \leqslant R_0$, there exists an ancient solution $\mathscr{S}(u) = \mathscr{S}[\varrho, a_2](u) \in \mathcal{CHS}^{2, \alpha}_{\kappa, \beta, 2-\gamma_-}([0, \infty) \times (-\infty, \tau_0])$ to the following non-local equation: \begin{equation}\label{eqn:LinearisedNonLinearNonLocalEqn}
        \left(\frac{\partial}{\partial \tau} - \mathscr{L}_{h_{\varrho(\tau)}}\right)\mathscr{S}(u) = \Pi_{>0}\mathscr{E}_{\tau}(\widetilde{u}) - C_{\varrho(\tau)}(\mathscr{S}(u)) \quad \text{ on }\,\, (0, \infty) \times (-\infty, \tau_0).
    \end{equation} Moreover, $\mathscr{S}(u)(\cdot, \tau) \perp_{L^2(\mu_f)} \varphi_1, \varphi_2$ for all $\tau \leqslant \tau_0$ and the following estimate holds for $\mathscr{S}(u)$ whenever $\|u\|_{2, \alpha}^{\kappa, \beta, 2-\gamma_-} \leqslant R_0$: \begin{equation}
        \|\mathscr{S}(u)\|_{2, \alpha}^{\kappa, \beta, 2-\gamma_-} \lesssim \varrho_0(\tau_0)^{\delta\nu-\sigma} + \varrho_0(\tau_0)^{1+\gamma_--2\delta}\|u\|_{2,\alpha} + \varrho_0(\tau_0)^{1+\gamma_--2\delta + \sigma +\delta\nu}\|u\|_{2, \alpha}^2. 
    \end{equation} In particular, up to choosing smaller $R_0 \ll 1$ and $\overline{\tau}_0 \ll -1$, we have $\|\mathscr{S}(u)\|_{2, \alpha} \leqslant R_0$ and the following solution operator, mapping a given $u$ to a solution $\mathscr{S}[\varrho, a_2](u)$ of (\ref{eqn:LinearisedNonLinearNonLocalEqn}) is well-defined: \begin{equation}
        \mathscr{S} = \mathscr{S}[\varrho, a_2] \colon \overline{B}_X(0, R_0) \longrightarrow \overline{B}_X(0, R_0), \quad u \longmapsto \mathscr{S}[\varrho, a_2](u),
    \end{equation} where $X = \mathcal{CHS}^{2, \alpha}_{\kappa, \beta, 2-\gamma_-+\nu}([0, \infty) \times (-\infty, \tau_0])$ is the global weighted H\"{o}lder space given as in Definition \ref{defn:GlobalWeightedHoelder} and $\overline{B}_X(0, R_0)$ is a $\|\cdot\|_{2, \alpha}^{\kappa, \beta, 2-\gamma_-+\nu}$-ball of radius $R_0 > 0$ centred at the origin in $X$.
\end{thm}
\begin{proof}
    We would like to apply our linear existence theory and a priori estimates from Theorem \ref{thm:existenceSchauder}. Notice first, writing $\Pi_{<0}E_2(s, \tau) := E_2(s, \tau) - \Pi_{>0}E_2(s, \tau)$, we have for all $\tau \leqslant \tau_0$: \begin{equation*}
        \begin{split}
            e^{-\kappa\tau}\|\Pi_{<0}E_2(\cdot, \tau)\|_{C^{0, \alpha}_{\beta+2}([0, 2s_0])}^{HS} & \lesssim e^{-\kappa\tau}\left(\|\phi_{1,\varrho(\tau)}\|_{C^{0, \alpha}_{\beta+2}([0, 2s_0])}^{HS} + \|\eta\phi_{2, \varrho(\tau)}\|_{C^{0, \alpha}_{\beta+2}([0, 2s_0])}^{HS}\right) \sum_{i=1,2} |\langle E_2(\cdot, \tau), \varphi_i \rangle_{L^2(\mu_f)}| \\
            \lesssim e^{-\kappa\tau}\mathcal{O}(1)&\left(e^{-\lambda_2\tau}(\varrho(\tau)^{1+\gamma_-+2\delta} + \varrho(\tau)^{2\delta\gamma_-} + \varrho(\tau)^{\delta(2+\gamma_-)}) + a_2(\tau)(\varrho(\tau)^2 + \varrho(\tau)^{\delta(2+\gamma_-)}) \right) \\
            \lesssim e^{-(\kappa +\lambda_2)\tau} &\left( \varrho(\tau)^{\delta(2+\gamma_-)} + \varrho(\tau)^{2\delta\gamma_-}\right) \lesssim \varrho_0(\tau)^{2\delta\gamma_- - \sigma} + \varrho_0(\tau)^{\delta(2+\gamma_-) - \sigma}; \\
            e^{-\kappa\tau}\|\Pi_{<0}E_2(\cdot, \tau)\|_{C^{0, \alpha}([s_0, 2s_1])} & \lesssim e^{-\kappa\tau}\left(\|\phi_{1, \varrho(\tau)}\|_{C^{0, \alpha}([s_0, 2s_1])} + \|\eta\phi_{2, \varrho(\tau)}\|_{C^{0, \alpha}([s_0, 2s_1])}\right) \sum_{i=1,2} |\langle E_2(\cdot, \tau), \varphi_i \rangle_{L^2(\mu_f)}| \\
            \lesssim e^{-(\kappa +\lambda_2)\tau} &\left( \varrho(\tau)^{\delta(2+\gamma_-)} + \varrho(\tau)^{2\delta\gamma_-}\right) \lesssim \varrho_0(\tau)^{2\delta\gamma_- - \sigma} + \varrho_0(\tau)^{\delta(2+\gamma_-) - \sigma}; \\
            e^{-\kappa\tau}\|\Pi_{<0}E_2(\cdot, \tau)\|_{C^{0, \alpha}_{-\gamma_-+\nu}([s_1, \infty))}^{hom} & \lesssim e^{-\kappa\tau}\left(\|\phi_{1, \varrho(\tau)}\|_{C^{0, \alpha}_{-\gamma_- + \nu}([s_1, \infty))}^{hom} + \|\eta\phi_{2, \varrho(\tau)}\|_{C^{0, \alpha}_{-\gamma_-+\nu}([s_1, \infty))}^{hom}\right)\sum_{i=1, 2} |\langle E_2(\cdot, \tau), \varphi_i \rangle_{L^2(\mu_f)}| \\
            \lesssim e^{-\kappa\tau}(\mathcal{O}(1&)+\mathcal{O}(\varrho(\tau)^{-\delta(2-\nu)}))\left(e^{-\lambda_2\tau}(\varrho(\tau)^{\delta(2+\gamma_-)} + \varrho(\tau)^{2\delta\gamma_-})\right)  \\
            \lesssim e^{-(\kappa+\lambda_2)\tau}&\varrho(\tau)^{\delta\nu} \mathcal{O}(\varrho(\tau)^{-2\delta})\left(\varrho(\tau)^{\delta(2+\gamma_-)} + \varrho(\tau)^{2\delta\gamma_-}\right) \lesssim \varrho(\tau)^{\delta\gamma_-} + \varrho(\tau)^{2\delta(\gamma_--1)}.
        \end{split}
    \end{equation*} Similarly, writing $\Pi_{<0}\mathscr{Q}_{\tau}(\widetilde{u}) = \mathscr{Q}_{\tau}(\widetilde{u}) - \Pi_{>0}\mathscr{Q}_{\tau}(\widetilde{u})$, we have for any $\tau \leqslant \tau_0$: \begin{equation*}
        \begin{split}
            e^{-\kappa\tau}\|\Pi_{<0}\mathscr{Q}_{\tau}(\widetilde{u})&\|_{C^{0,\alpha}_{\beta+2}([0, 2s_0])}^{HS} \lesssim e^{-\kappa\tau}\left(\|\phi_{1, \varrho(\tau)}\|_{C^{0, \alpha}_{\beta+2}([0, 2s_0])}^{HS} + \|\eta\phi_{2, \varrho(\tau)}\|_{C^{0, \alpha}_{\beta+2}([0, 2s_0])}^{HS}\right) \sum_{i=1,2} |\langle \mathscr{Q}_{\tau}(\widetilde{u}), \varphi_i \rangle_{L^2(\mu_f)}| \\
            & \lesssim e^{-\kappa\tau}\mathcal{O}(1)e^{\kappa\tau}\|\mathscr{Q}_{\tau}(\widetilde{u})\|_{0, \alpha} \lesssim \varrho_0(\tau)^{1+\gamma_--\sigma} + e^{-\lambda_2\tau}\|u\|_{2,\alpha} + e^{\kappa\tau}\|u\|_{2, \alpha}^2 \\
            e^{-\kappa\tau}\|\Pi_{<0}\mathscr{Q}_{\tau}(\widetilde{u})&\|_{C^{0,\alpha}([s_0, 2s_1])} \lesssim e^{-\kappa\tau}\left(\|\phi_{1, \varrho(\tau)}\|_{C^{0, \alpha}([s_0, 2s_1])} + \|\eta\phi_{2, \varrho(\tau)}\|_{C^{0, \alpha}([s_0, 2s_1])}\right) \sum_{i=1,2} |\langle \mathscr{Q}_{\tau}(\widetilde{u}), \varphi_i \rangle_{L^2(\mu_f)}| \\
            & \lesssim e^{-\kappa\tau}\mathcal{O}(1)e^{\kappa\tau}\|\mathscr{Q}_{\tau}(\widetilde{u})\|_{0, \alpha} \lesssim \varrho_0(\tau)^{1+\gamma_--\sigma} + e^{-\lambda_2\tau}\|u\|_{2,\alpha} + e^{\kappa\tau}\|u\|_{2, \alpha}^2 \\
            e^{-\kappa\tau}\|\Pi_{<0}\mathscr{Q}_{\tau}(\widetilde{u})&\|_{C^{0,\alpha}_{-\gamma_-+\nu}([s_1, \infty))}^{hom} \lesssim e^{-\kappa\tau}\left(\|\phi_{1, \varrho(\tau)}\|_{C^{0,\alpha}_{-\gamma_-+\nu}([s_1, \infty))}^{hom} + \|\eta\phi_{2, \varrho(\tau)}\|_{C^{0,\alpha}_{-\gamma_-+\nu}([s_1, \infty))}^{hom}\right) \sum_{i=1,2} |\langle \mathscr{Q}_{\tau}(\widetilde{u}), \varphi_i \rangle_{L^2(\mu_f)}| \\
            & \lesssim e^{-\kappa\tau}(\mathcal{O}(1)+\mathcal{O}(\varrho(\tau)^{-\delta(2-\nu)}))e^{\kappa\tau}\|\mathscr{Q}_{\tau}(\widetilde{u})\|_{0, \alpha} \\
            & \lesssim \mathcal{O}(\varrho(\tau)^{-\delta(2-\nu)})\left(\varrho_0(\tau)^{1+\gamma_--\sigma} + e^{-\lambda_2\tau}\|u\|_{2,\alpha} + e^{\kappa\tau}\|u\|_{2, \alpha}^2 \right) \\ 
            & \lesssim \varrho_0(\tau)^{1+\gamma_- - 2\delta +\frac{\delta\nu}{2}} + \varrho_0(\tau)^{1+\gamma_--2\delta+\delta\nu}\|u\|_{2,\alpha} + \varrho_0(\tau)^{1+\gamma_--2\delta + \sigma +\delta\nu}\|u\|_{2, \alpha}^2;
        \end{split}
    \end{equation*} where the coefficients on the RHS are decaying as $\tau \rightarrow -\infty$ if we pick $\delta \ll 1$. In particular, combining the above estimates with Proposition \ref{prop:QuadErrEstGlobal} and Lemma \ref{lemma:unstableErrorEstNoU}, we have by Corollary \ref{cor:StableError}: \begin{equation*}
        \begin{split}
            \|\Pi_{>0}\mathscr{E}_{\tau}(\widetilde{u})&\|_{0,\alpha} \leqslant \|\Pi_{>0}\mathscr{Q}_{\tau}(\widetilde{u})\|_{0, \alpha} + \|\Pi_{>0}E_2\|_{0, \alpha} \\ 
            & \leqslant \|\mathscr{Q}_{\tau}(\widetilde{u})\|_{0, \alpha} + \|E_2\|_{0, \alpha} + \|\Pi_{<0}\mathscr{Q}_{\tau}(\widetilde{u})\|_{0, \alpha} + \|\Pi_{<0}E_2\|_{0, \alpha} \\
            & \lesssim \varrho_0(\tau_0)^{1+\gamma_--\sigma} + e^{-\lambda_2\tau_0}\|u\|_{2,\alpha} + e^{\kappa\tau_0}\|u\|_{2, \alpha}^2 + \varrho_0(\tau_0)^{\delta\nu-\sigma} + \varrho_0(\tau_0)^{2\delta(\gamma_--1)} + \varrho_0(\tau_0)^{\delta\gamma_-} \\
            & \quad + \varrho_0(\tau_0)^{1+\gamma_- - 2\delta +\frac{\delta\nu}{2}} + \varrho_0(\tau_0)^{1+\gamma_--2\delta+\delta\nu}\|u\|_{2,\alpha} + \varrho_0(\tau_0)^{1+\gamma_--2\delta + \sigma +\delta\nu}\|u\|_{2, \alpha}^2 \\
            & \lesssim \varrho_0(\tau_0)^{\delta\nu-\sigma} + \varrho_0(\tau_0)^{1+\gamma_--2\delta+\delta\nu}\|u\|_{2,\alpha} + \varrho_0(\tau_0)^{1+\gamma_--2\delta + \sigma +\delta\nu}\|u\|_{2, \alpha}^2.
        \end{split}
    \end{equation*} Now notice the existence of a weak solution $\mathscr{S}(u)$ is guaranteed by Theorem \ref{thm:existAncientSoln}, where we necessarily have $\mathscr{S}(u)(\cdot, \tau) \in C^{2, \alpha}_{loc}((0, \infty))$ again by interior parabolic regularity. The orthogonality condition also follows from Theorem \ref{thm:existAncientSoln} as we are working with the projected error, i.e. $\Pi_{>0}\mathscr{E}_{\tau}(\widetilde{u}) \perp \varphi_1, \varphi_2$ by construction by Lemma \ref{lemma:nullity}. The a priori Schauder estimate follows from Theorem \ref{thm:existenceSchauder}.
\end{proof}
\begin{rmk}
    Notice the choice of $R_0 \ll 1$ and $\overline{\tau}_0 \ll -1$ in Theorem \ref{thm:SolnOperatorDefn} depends only on $p,q,r_1,s_0, s_1, s_2, R, \varepsilon, \nu,\delta,\sigma$ and is independent of the choice of parameters $(\varrho, a_2)$ satisfying Assumption \ref{asumpn:TimeParameter}.
\end{rmk}

\subsection{Lipschitz estimates for the solution operator}

For any fixed $(\varrho, a_2)$ satisfying Assumption \ref{asumpn:TimeParameter}, we will show that $\mathscr{S} = \mathscr{S}[\varrho, a_2]$ is $\|\cdot\|_{2, \alpha}^{\kappa,\beta,2-\gamma_-+\nu}$-contracting over $\overline{B}_X(0, R_0)$, which then necessarily admits a fixed point $u = \mathscr{S}(u)$ by standard fixed point theorems. To this end, observe that for any $u_1, u_2 \in \overline{B}_X(0, R_0)$, by linearity: \begin{equation}\label{eqn:FullNonLocalDiff}
    \left(\frac{\partial}{\partial \tau} - \mathscr{L}_{h_{\varrho(\tau)}}\right)(\mathscr{S}(u_1)-\mathscr{S}(u_2)) = \Pi_{>0}\left(\mathscr{E}_{\tau}(\widetilde{u}_1) - \mathscr{E}_{\tau}(\widetilde{u}_2)\right) - C_{\varrho(\tau)}(\mathscr{S}(u_1) - \mathscr{S}(u_2)), 
\end{equation} where $\widetilde{u}_i(\cdot, \tau) = a_2(\tau)\phi_{2, \varrho(\tau)} + u_i(\cdot, \tau)$ for $i=1,2$. Now the difference in the non-linear error can be explicitly given: \begin{equation*}
    \mathscr{E}_{\tau}(\widetilde{u}_1) - \mathscr{E}_{\tau}(\widetilde{u}_2) = \mathscr{Q}_{\tau}(\widetilde{u}_1) + C_{\varrho(\tau)}(\mathscr{S}(u_1)) - \Xi(s, \tau) = \left(\mathscr{Q}_{\tau}(\widetilde{u}_1) - \mathscr{Q}_{\tau}(\widetilde{u}_2)\right) + C_{\varrho(\tau)}(\mathscr{S}(u_1) - \mathscr{S}(u_2)),
\end{equation*} whence we obtain $\Pi_{>0}(\mathscr{E}_{\tau}(\widetilde{u}_1) - \mathscr{E}_{\tau}(\widetilde{u}_2)) = \Pi_{>0}(\mathscr{Q}_{\tau}(\widetilde{u}_1) - \mathscr{Q}_{\tau}(\widetilde{u}_2))$. More precisely, we have: \begin{equation}
    \mathscr{Q}_{\tau}(\widetilde{u}_1) - \mathscr{Q}_{\tau}(\widetilde{u}_2) = \sum_{i=1}^3 \left(\mathscr{Q}_{i, \tau}(\widetilde{u}_1) - \mathscr{Q}_{i, \tau}(\widetilde{u}_2)\right) + \mathscr{Q}_{lin, \tau}(\widetilde{u}_1) - \mathscr{Q}_{lin, \tau}(\widetilde{u}_2).
\end{equation} Throughout the remainder of this section, we fix some arbitrary $\tau_0 \leqslant \overline{\tau}_0$ with $\overline{\tau}_0 \ll -1$ given as in Theorem \ref{thm:SolnOperatorDefn} unless said otherwise. Moreover, we fix $0 < \varepsilon < \sigma < \delta\nu < \delta \ll 1$ with $\nu \in (0, \gamma_--1)\subset (0,1)$ such that $n-1-(3\gamma_-+3+3\varepsilon) > -1$ and $\varepsilon < \sqrt{2}-1$, as well as $\kappa > -\lambda_2$ such that $e^{(\kappa+\lambda_2)\tau} \sim_{p,q} \varrho(\tau)^{\sigma}$. For brevity, we omit the positive multiplicative constants depending only on $p,q,r_1, s_0,s_1,s_2,R,R_0,\varepsilon,\delta,\nu$ appearing in the Lipschitz estimates below. 

\begin{lemma}\label{lemma:QuadErrorLipschitz1}
    Let $u_1, u_2 \in \overline{B}_X(0, R_0)$ be arbitrary. Then we have for all $\tau \leqslant \tau_0$: \begin{equation}
        \begin{split}
            e^{-\kappa\tau}\|\mathscr{Q}_{1, \tau}(\widetilde{u}_1) - \mathscr{Q}_{1, \tau}(\widetilde{u}_2)\|_{C^{0, \alpha}_{\beta+2}([0, 2s_0])}^{HS} & \lesssim (\varrho_0(\tau)^{2+\varepsilon}+\varrho_0(\tau)^{\sigma-\varepsilon}(\|u_1\|_{2, \alpha, \beta} + \|u_2\|_{2, \alpha, \beta}))\|u_1-u_2\|_{2, \alpha, \beta}; \\
            e^{-\kappa\tau}\|\mathscr{Q}_{1, \tau}(\widetilde{u}_1) - \mathscr{Q}_{1, \tau}(\widetilde{u}_2)\|_{C^{0, \alpha}([s_0, 2s_1])} & \lesssim \varrho_0(\tau)^{2(1+\gamma_-)}(1+\|u_1\|_{2, \alpha, P} + \|u_2\|_{2, \alpha, P})\|u_1-u_2\|_{2, \alpha, P}; \\
            e^{-\kappa\tau}\|\mathscr{Q}_{1, \tau}(\widetilde{u}_1) - \mathscr{Q}_{1, \tau}(\widetilde{u}_2)\|_{C^{0, \alpha}_{-\gamma_-+\nu}([s_1, \infty))}^{hom} & \lesssim \varrho_0(\tau)^{2(1+\gamma_-)}(1+\|u_1\|_{2, \alpha, 2-\gamma_-+\nu} + \|u_2\|_{2, \alpha, 2-\gamma_-+\nu})\|u_1-u_2\|_{2, \alpha, 2-\gamma_-+\nu};
        \end{split}
    \end{equation} where $\mathscr{Q}_{1, \tau}(\widetilde{u}_i)$ is as given in Lemma \ref{lemma:QuadErrorEst1}.
\end{lemma}
\begin{proof}
    By applying the mean value theorem twice to $F\colon x \mapsto \frac{1}{1+x^2}$ and noting $|\frac{d^2}{dx^2}(\frac{1}{1+x^2})| = |\frac{6x^2-2}{(1+x^2)^3}| \leqslant 5$ for all $x \in \mathbb{R}$, we obtain the following pointwise bound on the difference: \begin{equation*}
        \begin{split}
            |\mathscr{Q}_{1, \tau}&(\widetilde{u}_1) - \mathscr{Q}_{1, \tau}(\widetilde{u}_2)| \leqslant |h_{\varrho(\tau)}''|\left(\sup_{\mathbb{R}} |F''|\right)\left(|\widetilde{u}_1'| + |\widetilde{u}_2'|\right)|u_1' - u_2'| \\
            &\lesssim |h_{\varrho(\tau)}''|\left(|u_1'| + |u_2'| + a_2(\tau)\eta|\phi_{2, \varrho(\tau)}'| + e^{-\lambda_2\tau}(1-\eta)|\overline{\varphi}_2'| + \frac{|\eta'|}{\varrho(\tau)^{-\delta}}|a_2(\tau)\phi_{2, \varrho(\tau)} - e^{-\lambda_2\tau}\overline{\varphi}_2|\right)|u_1' - u_2'|.
        \end{split}
    \end{equation*} Now following the same strategy as in Lemma \ref{lemma:QuadErrorEst1}, we can deduce an analogous weighted estimate over the inner region: \begin{equation*}
        \begin{split}
            e^{-\kappa\tau}&\sqrt{\varrho^2(\tau) + s^2}^{\beta+2}|\mathscr{Q}_{1, \tau}(\widetilde{u}_1) - \mathscr{Q}_{1, \tau}(\widetilde{u}_2)| \lesssim e^{-\kappa\tau}(\varrho(\tau)+s)^{\beta+2}|h_{\varrho(\tau)}''|\left(|u_1'| + |u_2'| + a_2(\tau)|\phi_{2, \varrho(\tau)}'|\right)|u_1' - u_2'| \\
            & \lesssim \left( \frac{\varrho_0(\tau)^{2(1+\gamma_-)+\sigma}(\|u_1\|_{2, \alpha, \beta} + \|u_2\|_{2, \alpha, \beta})}{(\varrho(\tau)+s)^{2(1+\gamma_-)+\varepsilon}} + \frac{a_2(\tau)s(\varrho(\tau)+s)^{\beta+2}}{(\varrho(\tau)+s)^{2+2\gamma_-}} \right)\|u_1 - u_2\|_{2,\alpha, \beta} \\
            & \lesssim \left(\varrho_0(\tau)^{\sigma-\varepsilon}(\|u_1\|_{2, \alpha, \beta} + \|u_2\|_{2, \alpha, \beta}) + \varrho_0(\tau)^{2+\varepsilon}\right)\|u_1 - u_2\|_{2,\alpha, \beta} \quad \text{ on }\,\, [0, 2s_0] \times (-\infty, \tau_0], 
        \end{split}
    \end{equation*} as well as the weighted estimates over the parabolic region: \begin{equation*}
        \begin{split}
            e^{-\kappa\tau}|\mathscr{Q}_{1, \tau}&(\widetilde{u}_1) - \mathscr{Q}_{1, \tau}(\widetilde{u}_2)| \lesssim e^{-\kappa\tau}|h_{\varrho(\tau)}''|\left(|u_1'| + |u_2'| + a_2(\tau)|\phi_{2, \varrho(\tau)}'|\right)|u_1' - u_2'| \\
            & \lesssim \frac{\varrho(\tau)^{1+\gamma_-}}{s^{2+\gamma_-}}\left(\varrho_0(\tau)^{1+\gamma_-+\sigma}(\|u_1\|_{2, \alpha, P} + \|u_2\|_{2, \alpha, P}) + a_2(\tau)s^{1-\gamma_-} \right)\|u_1 - u_2\|_{2,\alpha, P} \\
            & \lesssim \left(\varrho_0(\tau)^{2(1+\gamma_-)+\sigma}(\|u_1\|_{2, \alpha, P} + \|u_2\|_{2, \alpha, P}) + \varrho_0(\tau)^{2(1+\gamma_-)}\right)\|u_1 - u_2\|_{2,\alpha, P} \,\, \text{ on }\,\, [s_0, 2s_1] \times (-\infty, \tau_0];
        \end{split}
    \end{equation*} and since $s \sim \varrho(\tau)^{-\delta}$ on $\operatorname{supp} \eta_{\varrho(\tau)^{-\delta}}$, we have over the outer region, i.e. for all $s \in [s_1, \infty)$: \begin{equation*}
        \begin{split}
            e^{-\kappa\tau}s^{\gamma_--\nu}&|\mathscr{Q}_{1, \tau}(\widetilde{u}_1) - \mathscr{Q}_{1, \tau}(\widetilde{u}_2)| \lesssim e^{-\kappa\tau}s^{\gamma_--\nu}|h_{\varrho(\tau)}''|\left(|u_1'| + |u_2'| + e^{-\lambda_2\tau}s^{1-\gamma_-}\right)|u_1' - u_2'| \\
            \lesssim &\frac{\varrho(\tau)^{1+\gamma_-}}{s^{1+\gamma_-}}\left( \varrho_0(\tau)^{1+\gamma_-+\sigma}s^{1-\gamma_-+\nu}(\|u_1\|_{2, \alpha, 2-\gamma_-+\nu} + \|u_2\|_{2, \alpha, 2-\gamma_-+\nu}) + e^{-\lambda_2\tau}s^{1-\gamma_-} \right)\|u_1 - u_2\|_{2,\alpha, 2-\gamma_-+\nu} \\
            \lesssim & \left(\varrho_0(\tau)^{2(1+\gamma_-)+\sigma}(\|u_1\|_{2, \alpha, 2-\gamma_-+\nu} + \|u_2\|_{2, \alpha, 2-\gamma_-+\nu}) + \varrho_0(\tau)^{2(1+\gamma_-)}\right)\|u_1 - u_2\|_{2,\alpha, 2-\gamma_-+\nu}.
        \end{split}
    \end{equation*} This completes the proof of the statement.
\end{proof}
\begin{cor}\label{cor:L2QuadErrorLipschitz1}
    Let $u_1, u_2 \in \overline{B}_X(0, R_0)$ be arbitrary. Then for each $i=1,2$, we have: \begin{equation}
        e^{-\kappa\tau}|\langle \mathscr{Q}_{1,\tau}(\widetilde{u}_1) - \mathscr{Q}_{1, \tau}(\widetilde{u}_2), \varphi_i\rangle_{L^2(\mu_f)}| \lesssim (\varrho_0(\tau)e^{-\lambda_2\tau} + e^{\kappa\tau}(\|u_1\|_{2, \alpha} + \|u_2\|_{2, \alpha}))\|u_1-u_2\|_{2, \alpha} \quad \text{ for all }\,\, \tau \leqslant \tau_0.
    \end{equation}
\end{cor}
\begin{proof}
    This follows a similar strategy as in Corollary \ref{cor:L2QuadErrEstI}. Indeed, notice first: \begin{equation*}
        \begin{split}
            e^{-\kappa\tau}\int_0^{2s_0} & |\mathscr{Q}_{1, \tau}(\widetilde{u}_1) - \mathscr{Q}_{1, \tau}(\widetilde{u}_2)||\varphi_1|\, d\mu_f \lesssim e^{-\kappa\tau} \int_0^{2s_0} |h_{\varrho(\tau)}''|(|u_1'|+|u_2'|+a_2(\tau)|\phi_{2, \varrho(\tau)}'|)|u_1'-u_2'| s^{-\gamma_-}\, d\mu_f \\
            & \lesssim \int_0^{2s_0} \frac{\varrho(\tau)^{1+\gamma_-}}{(\varrho(\tau)+s)^{2+\gamma_-}} \left(\frac{e^{\kappa\tau}(\|u_1\|_{2, \alpha, \beta}+\|u_2\|_{2, \alpha, \beta})}{(\varrho(\tau)+s)^{\gamma_-+1+\varepsilon}} + \frac{a_2(\tau)s}{(\varrho(\tau)+s)^{\gamma_-}}\right)\frac{\|u_1-u_2\|_{2, \alpha, \beta}}{(\varrho(\tau)+s)^{\gamma_-+1+\varepsilon}}s^{n-1-\gamma_-}\, d\mathcal{L}^1 \\
            & \lesssim e^{\kappa\tau}(\|u_1\|_{2,\alpha, \beta}+\|u_2\|_{2, \alpha, \beta})\|u_1-u_2\|_{2,\alpha, \beta} \int_0^{2s_0} \frac{\varrho(\tau)^{1+\gamma_-}}{(\varrho(\tau)+s)^{2+\gamma_-}}\frac{s^{n-1-\gamma_-}}{(\varrho(\tau)+s)^{2\gamma_-+2+2\varepsilon}}\,d\mathcal{L}^1 \\
            & \qquad + a_2(\tau)\|u_1-u_2\|_{2, \alpha, \beta} \int_0^{2s_0} \frac{\varrho(\tau)^{1+\gamma_-}}{(\varrho(\tau)+s)^{2+\gamma_-}}\frac{s^{n-\gamma_-}}{(\varrho(\tau)+s)^{2\gamma_-+1+\varepsilon}}\,d\mathcal{L}^1 \\
            & \lesssim \left(e^{\kappa\tau}(\|u_1\|_{2,\alpha, \beta}+\|u_2\|_{2, \alpha, \beta}) + a_2(\tau)\varrho(\tau)\right)\|u_1-u_2\|_{2, \alpha, \beta}\underbrace{\int_0^{2s_0} (s^{n-1-(3\gamma_-+3+2\varepsilon)} + s^{n-(3\gamma_-+3+\varepsilon)})\,d \mathcal{L}^1}_{< \infty} \\
            & \lesssim \left(e^{\kappa\tau}(\|u_1\|_{2,\alpha, \beta}+\|u_2\|_{2, \alpha, \beta}) + a_2(\tau)\varrho(\tau)\right)\|u_1-u_2\|_{2, \alpha, \beta},
        \end{split}
    \end{equation*} where the penultimate inequality follows since we have chosen $\varepsilon \ll 1$ such that $n-1-(3\gamma_- + 3 + 2\varepsilon) \geqslant 3\sqrt{2} - 5-2\varepsilon > -1$ for all $n \geqslant 8$. Now we can similarly deduce integral estimates over the parabolic and outer regions: \begin{equation*}
        \begin{split}
            e^{-\kappa\tau}& \int_{s_0}^{2s_1} |\mathscr{Q}_{1, \tau}(\widetilde{u}_1) - \mathscr{Q}_{1, \tau}(\widetilde{u}_2)||\varphi_1|\, d\mu_f \\
            & \lesssim \int_{s_0}^{2s_1} \frac{\varrho(\tau)^{1+\gamma_-}}{s^{2+\gamma_-}}\left(e^{\kappa\tau}(\|u_1\|_{2, \alpha, P}+\|u_2\|_{2, \alpha, P}) + a_2(\tau)s^{1-\gamma_-}\right)\|u_1-u_2\|_{2, \alpha, P} s^{n-1-\gamma_-}\, d\mathcal{L}^1 \\
            & \lesssim \varrho(\tau)^{1+\gamma_-}(e^{\kappa\tau}(\|u_1\|_{2, \alpha, P}+\|u_2\|_{2, \alpha, P}) + a_2(\tau))\|u_1-u_2\|_{2, \alpha, P}; \\
            e^{-\kappa\tau}&\int_{s_1}^{\infty} |\mathscr{Q}_{1, \tau}(\widetilde{u}_1) - \mathscr{Q}_{1, \tau}(\widetilde{u}_2)||\varphi_1|\, d\mu_f \\
            & \lesssim \int_{s_1}^{\infty} \varrho(\tau)^{1+\gamma_-}(e^{\kappa\tau}(\|u_1\|_{2, \alpha, 2-\gamma_-+\nu}+\|u_2\|_{2, \alpha, 2-\gamma_-+\nu}) + e^{-\lambda_2\tau})\|u_1-u_2\|_{2, \alpha, 2-\gamma_-+\nu} s^{n-1-4\gamma_-+\nu}e^{-\frac{n-1}{p-1}\frac{s^2}{4}}\,d\mathcal{L}^1 \\
            & \lesssim \varrho(\tau)^{1+\gamma_-}(e^{\kappa\tau}(\|u_1\|_{2, \alpha, 2-\gamma_-+\nu}+\|u_2\|_{2, \alpha, 2-\gamma_-+\nu}) + e^{-\lambda_2\tau})\|u_1-u_2\|_{2, \alpha, 2-\gamma_-+\nu}.
        \end{split}
    \end{equation*} The integral estimates for the $L^2(\mu_f)$ inner product with $\varphi_2$ is entirely analogous.
\end{proof}

\begin{lemma}\label{lemma:QuadErrorLipschitz2}
    Let $u_1, u_2 \in \overline{B}_X(0, R_0)$ be arbitrary.  Then we have for all $\tau \leqslant \tau_0$: \begin{equation}
        \begin{split}
            e^{-\kappa\tau}\|\mathscr{Q}_{2, \tau}(\widetilde{u}_1) - \mathscr{Q}_{2, \tau}(\widetilde{u}_2)\|_{C^{0, \alpha}_{\beta+2}([0,2s_0])}^{HS} & \lesssim (\varrho_0(\tau)^2 + \varrho_0(\tau)^{\sigma-\varepsilon}(\|u_1\|_{2, \alpha, \beta} + \|u_2\|_{2, \alpha, \beta}))\|u_1-u_2\|_{2, \alpha, \beta};\\
            e^{-\kappa\tau}\|\mathscr{Q}_{2, \tau}(\widetilde{u}_1) - \mathscr{Q}_{2, \tau}(\widetilde{u}_2)\|_{C^{0, \alpha}([s_0, 2s_1])} & \lesssim e^{-\lambda_2\tau}(1+\|u_1\|_{2, \alpha, P} + \|u_2\|_{2, \alpha, P})\|u_1-u_2\|_{2, \alpha, P}\\
            e^{-\kappa\tau}\|\mathscr{Q}_{2, \tau}(\widetilde{u}_1) - \mathscr{Q}_{2, \tau}(\widetilde{u}_2)\|_{C^{0, \alpha}_{-\gamma_-+\nu}([s_1, \infty))}^{hom} & \lesssim e^{-\lambda_2\tau}(1+\|u_1\|_{2, \alpha, 2-\gamma_-+\nu} + \|u_2\|_{2, \alpha, 2-\gamma_-+\nu})\|u_1-u_2\|_{2, \alpha, 2-\gamma_-+\nu};
        \end{split}
    \end{equation} where $\mathscr{Q}_{2, \tau}(\widetilde{u}_i)$ is as given in Lemma \ref{lemma:QuadErrorEst2}.
\end{lemma}
\begin{proof}
    Again by applying the mean value theorem and noticing $\sup_{x \in \mathbb{R}} |\frac{d}{dx}(\frac{-2x}{(1+x^2)^2})| < \infty$, a pointwise estimate holds: \begin{equation*}
        \begin{split}
            |\mathscr{Q}_{2, \tau}&(\widetilde{u}_1) - \mathscr{Q}_{2, \tau}(\widetilde{u}_2)| \leqslant |u_1''- u_2''|\left|\frac{1}{1+(h_{\varrho(\tau)}' + \widetilde{u}_1')^2} - \frac{1}{1+(h_{\varrho(\tau)}')^2}\right| + |\widetilde{u}_2''|\left|\frac{1}{1+(h_{\varrho(\tau)}' + \widetilde{u}_1')^2} - \frac{1}{1+(h_{\varrho(\tau)}' + \widetilde{u}_2')^2}\right| \\
            & \lesssim |u_1'' - u_2''||\widetilde{u}_1'| + |\widetilde{u}_2''||(h_{\varrho(\tau)}' + \widetilde{u}_1') - (h_{\varrho(\tau)}' + \widetilde{u}_2')| \\
            & \lesssim \left(a_2(\tau)\eta|\phi_{2, \varrho(\tau)}'| + e^{-\lambda_2\tau}(1-\eta)\overline{\varphi}_2' + |u_1'| \right)|u_1'' - u_2''| + \left(a_2(\tau)\eta|\phi_{2, \varrho(\tau)}''| + e^{-\lambda_2\tau}(1-\eta)\overline{\varphi}_2'') + |u_2''| \right)|u_1' - u_2'| \\
            & \qquad + \frac{|\eta'|}{\varrho(\tau)^{-\delta}}(a_2(\tau)\phi_{2, \varrho(\tau)} - e^{-\lambda_2\tau}\overline{\varphi}_2)|u_1'' - u_2''|\\
            & \qquad + \left(\frac{2|\eta'|}{\varrho(\tau)^{-\delta}}(a_2(\tau)\phi_{2, \varrho(\tau)}' - e^{-\lambda_2\tau}\overline{\varphi}_2') + \frac{|\eta''|}{\varrho(\tau)^{-2\delta}}(a_2(\tau)\phi_{2, \varrho(\tau)} - e^{-\lambda_2\tau}\overline{\varphi}_2)\right)|u_1' - u_2'|.
        \end{split}
    \end{equation*} Now the estimates follow by carrying out an analogous computation as in the proof of Lemmas \ref{lemma:QuadErrorEst2}, \ref{lemma:QuadErrorLipschitz1}. 
\end{proof}
\begin{cor}\label{cor:L2QuadErrorLipschitz2}
    Let $u_1, u_2 \in \overline{B}_X(0, R_0)$ be arbitrary. Then for each $i=1,2$, we have: \begin{equation}
        e^{-\kappa\tau}|\langle \mathscr{Q}_{2,\tau}(\widetilde{u}_1) - \mathscr{Q}_{2, \tau}(\widetilde{u}_2), \varphi_i\rangle_{L^2(\mu_f)}| \lesssim_{p,q,s_0,s_1, \nu, s_2, R} (e^{-\lambda_2\tau} + 2R_0e^{\kappa\tau})\|u_1-u_2\|_{2, \alpha}^{\kappa, \beta, 2-\gamma_-+\nu}.
    \end{equation}
\end{cor}
\begin{proof}
    This follows from a routine computation analogous to the proof of Corollaries \ref{cor:L2QuadErrEstII} and \ref{cor:L2QuadErrorLipschitz1}, hence omitted.
\end{proof}

\begin{lemma}\label{lemma:QuadErrorLipschitz3}
     Let $u_1, u_2 \in \overline{B}_X(0, R_0)$ be arbitrary.  Then we have for all $\tau \leqslant \tau_0$: \begin{equation}
        \begin{split}
            e^{-\kappa\tau}\|\mathscr{Q}_{3, \tau}(\widetilde{u}_1) - \mathscr{Q}_{3, \tau}(\widetilde{u}_2)\|_{C^{0, \alpha}_{\beta+2}([0, 2s_0])}^{HS} & \lesssim (\varrho_0(\tau)^2 + \varrho_0(\tau)^{\sigma-\varepsilon}(\|u_1\|_{2, \alpha, \beta} + \|u_2\|_{2, \alpha, \beta}))\|u_1-u_2\|_{2, \alpha, \beta}; \\
            e^{-\kappa\tau}\|\mathscr{Q}_{3, \tau}(\widetilde{u}_1) - \mathscr{Q}_{3, \tau}(\widetilde{u}_2)\|_{C^{0,\alpha}([s_0, 2s_1])} & \lesssim e^{-\lambda_2\tau}(1+\|u_1\|_{2, \alpha, P} + \|u_2\|_{2, \alpha, P})\|u_1-u_2\|_{2, \alpha, P};\\
            e^{-\kappa\tau} \|\mathscr{Q}_{3, \tau}(\widetilde{u}_1) - \mathscr{Q}_{3, \tau}(\widetilde{u}_2)\|_{C^{0,\alpha}_{-\gamma_-+\nu}([s_1, \infty))}^{hom} & \lesssim e^{-\lambda_2\tau}(1+\|u_1\|_{2, \alpha, 2-\gamma_-+\nu} + \|u_2\|_{2, \alpha, 2-\gamma_-+\nu})\|u_1-u_2\|_{2, \alpha, 2-\gamma_-+\nu};
        \end{split}
     \end{equation} where $\mathscr{Q}_{3, \tau}(\widetilde{u}_i)$ is as given in Lemma \ref{lemma:QuadErrorEst3}.
\end{lemma}
\begin{proof}
    We apply the mean value theorem to the function $x \mapsto \frac{x^2}{y^2(x+y)}$ for fixed $y \in \mathbb{R}$ to see: \begin{equation*}
        \begin{split}
            |\mathscr{Q}_{3, \tau}(\widetilde{u}_1) - \mathscr{Q}_{3, \tau}(\widetilde{u}_2)| & = \left|\frac{\widetilde{u}_1^2}{h_{\varrho(\tau)}^2(h_{\varrho(\tau)}+\widetilde{u}_1)} - \frac{\widetilde{u}_2^2}{h_{\varrho(\tau)}^2(h_{\varrho(\tau)}+\widetilde{u}_2)} \right| \lesssim \frac{|\widetilde{u}_1| + \widetilde{u}_2}{h_{\varrho(\tau)}^3}|u_1 - u_2| \\
            & \lesssim \frac{|u_1|+|u_2|+a_2(\tau)\eta|\phi_{2, \varrho(\tau)}| + (1-\eta)e^{-\lambda_2\tau}\overline{\varphi}_2}{h_{\varrho(\tau)}^3}|u_1-u_2|,
        \end{split}
    \end{equation*} where we have used the assumption that $|\widetilde{u}| < h_{\varrho(\tau)}$ everywhere whenever $\|u\|_{2, \alpha}^{\kappa,\beta, 2-\gamma_-+\nu} \leqslant C$ as in the proof of Lemma \ref{lemma:smallnessSchauder}. Now we can deduce the required estimates following a similar strategy as in Lemmas \ref{lemma:QuadErrorEst3}, \ref{lemma:QuadErrorLipschitz1}.
\end{proof}
\begin{cor}\label{cor:L2QuadErrorLipschitz3}
    Let $u_1, u_2 \in \overline{B}_X(0, R_0)$ be arbitrary. Then for each $i=1,2$, we have: \begin{equation}
        e^{-\kappa\tau}|\langle \mathscr{Q}_{3,\tau}(\widetilde{u}_1) - \mathscr{Q}_{3, \tau}(\widetilde{u}_2), \varphi_i\rangle_{L^2(\mu_f)}| \lesssim (e^{-\lambda_2\tau} + e^{\kappa\tau}(\|u_1\|_{2, \alpha} + \|u_2\|_{2, \alpha}))\|u_1-u_2\|_{2, \alpha} \quad \text{ for all }\,\, \tau \leqslant \tau_0.
    \end{equation}
\end{cor}
\begin{proof}
    The proof again follows from entirely analogous computations as in Corollaries \ref{cor:L2QuadErrEstIII}, \ref{cor:L2QuadErrorLipschitz3}.
\end{proof}

\begin{lemma}\label{lemma:LinearErrorLipschitz}
    Let $u_1, u_2 \in \overline{B}_X(0, R_0)$ be arbitrary.  Then we have for all $\tau \leqslant \tau_0$: \begin{equation}
        \begin{split}
            e^{-\kappa\tau}\|\mathscr{Q}_{lin, \tau}(\widetilde{u}_1) - \mathscr{Q}_{lin, \tau}(\widetilde{u}_2)\|_{C^{0, \alpha}_{\beta+2}([0, 2s_0])}^{HS} & \lesssim \varrho_0(\tau)^2\|u_1-u_2\|_{2, \alpha, \beta}; \\
            e^{-\kappa\tau}\|\mathscr{Q}_{lin, \tau}(\widetilde{u}_1) - \mathscr{Q}_{lin, \tau}(\widetilde{u}_2)\|_{C^{0, \alpha}([s_0, 2s_1])} & \lesssim e^{-\lambda_2\tau}\|u_1-u_2\|_{2, \alpha, P}; \\
            e^{-\kappa\tau}\|\mathscr{Q}_{lin, \tau}(\widetilde{u}_1) - \mathscr{Q}_{lin, \tau}(\widetilde{u}_2)\|_{C^{0, \alpha}_{-\gamma_-+\nu}([s_1, \infty))}^{hom} & \lesssim e^{-\lambda_2\tau}\|u_1-u_2\|_{2, \alpha, 2-\gamma_-+\nu};
        \end{split}
     \end{equation} where $\mathscr{Q}_{lin, \tau}(\widetilde{u}_i)$ is as given in Lemma \ref{lemma:LinearErrorEst}.
\end{lemma}
\begin{proof}
    This follows from the same estimate as in Lemma \ref{lemma:LinearErrorEst} and linearity of $\widetilde{u} \mapsto \mathscr{Q}_{lin, \tau}(\widetilde{u})$.
\end{proof}
\begin{cor}\label{cor:L2LinearErrorLipschitz}
    Let $u_1, u_2 \in \overline{B}_X(0, R_0)$ be arbitrary and $\varepsilon \ll 1$ sufficiently small. Then for each $i=1,2$, we have: \begin{equation}
        e^{-\kappa\tau}|\langle \mathscr{Q}_{lin,\tau}(\widetilde{u}_1) - \mathscr{Q}_{lin, \tau}(\widetilde{u}_2), \varphi_i\rangle_{L^2(\mu_f)}| \lesssim_{p,q,s_0,s_1, \nu, s_2, R} \varrho(\tau)^{1+\gamma_-}\|u_1-u_2\|_{2, \alpha}^{\kappa, \beta, 2-\gamma_-+\nu}.
    \end{equation}
\end{cor}
\begin{proof}
    This is entirely analogous to the proof of Corollary \ref{cor:L2LinearErrEst} by linearity of $\widetilde{u} \mapsto \mathscr{Q}_{lin, \tau}(\widetilde{u})$.
\end{proof}

\begin{thm}[Existence of ancient solution]\label{thm:existenceFixedParam}
    Let $\kappa > -\lambda_2$, $\nu \in (0, \gamma_--1)$, $\delta \in (0, 1)$, $\beta = \gamma_- + \varepsilon$. Then there exists $\overline{\tau}_0 \ll -1$ and $R_0 \ll 1$ sufficiently small, depending only on $p,q,r_1,s_0, s_1,s_2,R,R_0,\varepsilon,\delta,\nu$, such that for each fixed parameter pair $(\varrho, a_2)$ satisfying Assumption \ref{asumpn:TimeParameter}, $\mathscr{S}[\varrho, a_2] \colon \overline{B}_X(0, R_0) \rightarrow \overline{B}_X(0, R_0)$ defines a $\|\cdot\|_{2, \alpha}^{\kappa, \beta, 2-\gamma_-+\nu}$-contraction, which thus admits a fixed point $u = \mathscr{S}(u)$.
    In particular, $u \in \overline{B}_X(0, R_0) \subset \mathcal{CHS}^{2, \alpha}_{\kappa, \beta, 2-\gamma_-+\nu}([0, \infty) \times (-\infty, \tau_0])$ defines a solution to: \begin{equation}\label{eqn:NonLinearNonLocalPrjectedError}
        \left(\frac{\partial}{\partial \tau} - \mathscr{L}_{h_{\varrho(\tau)}}\right)u = \Pi_{>0}\mathscr{E}_{\tau}(\widetilde{u}) - C_{\varrho(\tau)}(u) \quad \text{ on }\,\, (0, \infty) \times (-\infty, \tau_0),
    \end{equation} where we also have $u(\cdot, \tau) \perp_{L^2(\mu_f)} \varphi_1, \varphi_2$ for all $\tau \leqslant \tau_0$.
\end{thm}
\begin{rmk}
    Note the choice of $\tau_0 \ll -1$, $R_0 \ll 1$, $\delta, \varepsilon \ll 1$, $\nu \in (0, \gamma_--1)$, $\sigma > 0$ should depend only on $(\varrho_0, a_{2,0})$ while independent of the specific pair of parameters $(\varrho, a_2)$ satisfying Assumption \ref{asumpn:TimeParameter}.
\end{rmk}
\begin{proof}
    Writing $\Pi_{<0}(\mathscr{Q}_{\tau}(\widetilde{u}_1) - \mathscr{Q}_{\tau}(\widetilde{u}_2)) = (\mathscr{Q}_{\tau}(\widetilde{u}_1) - \mathscr{Q}_{\tau}(\widetilde{u}_2)) - \Pi_{>0}(\mathscr{Q}_{\tau}(\widetilde{u}_1) - \mathscr{Q}_{\tau}(\widetilde{u}_2))$, we have for all $\tau \leqslant \tau_0$: \begin{equation*}
        \begin{split}
           \|\Pi_{<0}(\mathscr{Q}_{\tau}(\widetilde{u}_1) - \mathscr{Q}_{\tau}(\widetilde{u}_2))\|_{C^{0, \alpha}_{\beta+2}([0, 2s_0])}^{HS}
           & \lesssim \mathcal{O}(1)e^{\kappa\tau}(e^{-\lambda_2\tau} + 2R_0e^{\kappa\tau})\|u_1-u_2\|_{2, \alpha}; \\
           \|\Pi_{<0}(\mathscr{Q}_{\tau}(\widetilde{u}_1) - \mathscr{Q}_{\tau}(\widetilde{u}_2))\|_{C^{0, \alpha}([s_0, 2s_1])} 
           & \lesssim \mathcal{O}(1)e^{\kappa\tau}(e^{-\lambda_2\tau} + 2R_0e^{\kappa\tau})\|u_1-u_2\|_{2, \alpha}; \\
           \|\Pi_{<0}(\mathscr{Q}_{\tau}(\widetilde{u}_1) - \mathscr{Q}_{\tau}(\widetilde{u}_2))\|_{C^{0, \alpha}_{-\gamma_-+\nu}([s_1, \infty))}^{hom} 
           & \lesssim (\mathcal{O}(1)+\mathcal{O}(\varrho(\tau)^{-\delta(2-\nu)}))e^{\kappa\tau}(e^{-\lambda_2\tau} + 2R_0e^{\kappa\tau})\|u_1-u_2\|_{2, \alpha}^{\kappa, \beta, 2-\gamma_-+\nu} \\
           & \lesssim e^{\kappa\tau}\varrho_0(\tau)^{1+\gamma_-+\delta\nu - 2\delta}(1 + 2R_0)\|u_1-u_2\|_{2, \alpha};
        \end{split}
    \end{equation*} which follows from a similar computation as in the proof of Theorem \ref{thm:SolnOperatorDefn} as a consequence of Corollaries \ref{cor:L2QuadErrorLipschitz1}, \ref{cor:L2QuadErrorLipschitz2}, \ref{cor:L2QuadErrorLipschitz3}, \ref{cor:L2LinearErrorLipschitz}. Now using Lemmas \ref{lemma:QuadErrorLipschitz1}, \ref{lemma:QuadErrorLipschitz2}, \ref{lemma:QuadErrorLipschitz3}, \ref{lemma:LinearErrorLipschitz}, we obtain: \begin{equation*}
        \|\mathscr{Q}_{\tau}(\widetilde{u}_1)-\mathscr{Q}_{\tau}(\widetilde{u}_2)\|_{0, \alpha} \lesssim (\varrho_0(\tau_0)^2 + 2R_0\varrho_0(\tau_0)^{\sigma-\varepsilon})\|u_1-u_2\|_{2, \alpha}.
    \end{equation*} Now combining the above estimates for the non-linear error term, we have by (\ref{eqn:FullNonLocalDiff}) and Theorem \ref{thm:existenceSchauder}: \begin{equation*}
        \begin{split}
            \|\mathscr{S}(u_1) - \mathscr{S}(u_2)\|_{2, \alpha} & \lesssim \|\Pi_{>0}(\mathscr{Q}_{\tau}(\widetilde{u}_1)-\mathscr{Q}_{\tau}(\widetilde{u}_2))\|_{0, \alpha} \lesssim \|\mathscr{Q}_{\tau}(\widetilde{u}_1)-\mathscr{Q}_{\tau}(\widetilde{u}_2)\|_{0, \alpha} + \|\Pi_{<0}(\mathscr{Q}_{\tau}(\widetilde{u}_1)-\mathscr{Q}_{\tau}(\widetilde{u}_2))\|_{0, \alpha} \\
            & \lesssim (\varrho_0(\tau_0)^2 + 2R_0\varrho_0(\tau_0)^{\sigma-\varepsilon} + \varrho_0(\tau_0)^{1+\gamma_-+\delta\nu - 2\delta}(1 + 2R_0))\|u_1-u_2\|_{2, \alpha}.
        \end{split}
    \end{equation*} Now notice from above and Theorem \ref{thm:SolnOperatorDefn}, by picking $\overline{\tau}_0 = \overline{\tau}_0(p,q,r_1,s_0, s_1,s_2,R,R_0,\varepsilon,\delta,\nu) \ll -1$ sufficiently negative, the solution operator $\mathscr{S}$ defines a contraction of the closed ball $\overline{B}_X(0, R_0) \subset \mathcal{CHS}^{2, \alpha}_{\kappa, \beta, 2-\gamma_-+\nu}([0, \infty) \times (-\infty, \tau_0])$ for all $\tau_0 \leqslant \overline{\tau}_0$. Now standard fixed point theorem guarantees the existence of a fixed point $u = \mathscr{S}[\varrho, a_2](u) \in \overline{B}_X(0, R_0)$, which defines a solution to (\ref{eqn:globalNonLocalEqn}) and satisfies (\ref{eqn:OGcondition12}) by Proposition \ref{prop:OGCondition12}.  Moreover, smoothness of the solution $u$ on $[0, \infty) \times (-\infty, \tau_0]$ follows from standard interior parabolic regularity theory.
\end{proof}

\subsection{Lipschitz estimates for time parameters}\label{section:nonlinearParam}

So far we have seen that for any given pair of parameters $(\varrho, a_2)$ satisfying Assumption \ref{asumpn:TimeParameter}, the associated solution operator $\mathscr{S} = \mathscr{S}[\varrho, a_2]$ admits a fixed point, which defines an ancient solution to (\ref{eqn:NonLinearNonLocalPrjectedError}). Now we aim to find a pair of admissible parameters $(\varrho, a_2)$ such that the fixed point $u = \mathscr{S}[\varrho, a_2](u)$ of the associated solution operator in fact solves: \begin{equation}
    \left(\frac{\partial}{\partial \tau} - \mathscr{L}_{h_{\varrho(\tau)}}\right)u = \mathscr{E}_{\tau}^{\varrho, a_2}(\widetilde{u}) - C_{\varrho(\tau)}(u) \quad \text{ on }\,\, (0, \infty) \times (-\infty, \tau_0).
\end{equation} In particular, $U(\cdot, \tau) = h_{\varrho(\tau)} + \Phi_2^{\varrho, a_2} + u(\cdot, \tau)$ would then solve the full rescaled flow equation (\ref{eqn:RMCFpq}), where we recall $\Phi_2^{\varrho, a_2}$ is given by (\ref{eqn:Phi2AnsatzGluingMode}). It suffices to find a parameter pair $(\varrho, a_2)$ such that $\Pi_{>0}^{\varrho}(\mathscr{E}_{\tau}^{\varrho, a_2}(\widetilde{u})) = \mathscr{E}_{\tau}^{\varrho, a_2}(\widetilde{u})$, which is equivalent to: \begin{equation*}
    \langle \mathscr{E}_{\tau}^{\varrho,a_2}(\widetilde{u}), \varphi_1 \rangle_{L^2(\mu_f)} = \langle \mathscr{E}_{\tau}^{\varrho, a_2}(\widetilde{u}), \varphi_2 \rangle_{L^2(\mu_f)} = 0 \quad \text{ for all }\,\, \tau \leqslant \tau_0.
\end{equation*}
Using (\ref{eqn:errorSplit}), a parameter pair $(\varrho, a_2)$ satisfying the above orthogonality condition can arise as solution to the following ODEs: \begin{equation}\label{eqn:TimeParamODE}
    \begin{split}
        \overline{c}_0\left((1+\gamma_-)\frac{\Dot{\varrho}(\tau)}{\varrho(\tau)} + \lambda_1\right)\varrho(\tau)^{1+\gamma_-} & = -\overline{c}a_2(\tau) + \frac{1}{\langle \phi_{1, \varrho(\tau)}, \varphi_1 \rangle}F_1[\varrho, \Dot{\varrho}, a_2, \Dot{a}_2, u](\tau); \\
        \Dot{a}_2(\tau) + \lambda_2a_2(\tau) = \left( \frac{\Dot{a}_2(\tau)}{a_2(\tau)} + \lambda_2 \right)a_2(\tau) & = \frac{1}{\langle \eta\phi_{2,\varrho(\tau)}, \varphi_2 \rangle}F_2[\varrho, \Dot{\varrho}, a_2, u](\tau);
    \end{split}
\end{equation} where $\overline{c} = \frac{C_{2,2}}{C_{1,1}}(1+\gamma_-) > 0$ is a constant and writing $E_2^{\varrho, a_2}$ as in Corollary \ref{cor:StableError}: \begin{equation}\label{eqn:ODEErrorF12}
    \begin{split}
        F_1[\varrho, \Dot{\varrho}, a_2, \Dot{a}_2, u](\tau) & := \langle \mathscr{Q}_{\tau}^{\varrho, a_2}(\widetilde{u}) + (\mathscr{L}_{h_{\varrho(\tau)}} - \mathscr{L}_f)u, \varphi_1 \rangle - \left(\frac{\Dot{a}_2(\tau)}{a_2(\tau)} + \lambda_2\right)a_2(\tau)\langle \eta\phi_{2, \varrho(\tau)}, \varphi_1 \rangle - \langle E_2^{\varrho, a_2}(\cdot, \tau), \varphi_1 \rangle; \\
        F_2[\varrho, \Dot{\varrho}, a_2, \Dot{a}_2, u](\tau) & := \langle \mathscr{Q}_{\tau}^{\varrho, a_2}(\widetilde{u}) + (\mathscr{L}_{h_{\varrho(\tau)}} - \mathscr{L}_f)u, \varphi_2 \rangle \\
        & \qquad - \langle E_2^{\varrho, a_2}(\cdot, \tau), \varphi_2 \rangle - \left(\overline{c}_0\left((1+\gamma_-)\frac{\Dot{\varrho}(\tau)}{\varrho(\tau)} + \lambda_1\right)\varrho(\tau)^{1+\gamma_-} + \overline{c}a_2(\tau)\right)\langle \phi_{1, \varrho(\tau)}, \varphi_2\rangle.
    \end{split}
\end{equation}
Throughout the subsection, we omit multiplicative positive constants depending only on $p,q,r_1, r_2, s_0, s_1,s_2,R,R_0,\alpha,\varepsilon,\delta,\nu$ appearing in the Lipschitz estimates below. We first derive Lipschitz estimates for the non-linear error along unstable modes. up to adjusting $0 < R_0 \ll 1$ by a constant depending on $r_1,r_2 > 0$, we can assume that, for any $(\varrho, a_2)$ satisfying the ansatz in Assumption \ref{asumpn:TimeParameter} and $u \in \overline{B}_X(0, R_0)$, we have $|\Phi_2^{\varrho, a_2} + u(\cdot, \tau)| \leqslant \frac{1}{2}\max\{h_{\varrho(\tau)}, h_{\varrho_0(\tau)}\}$ everywhere.

\subsubsection{Lipschitz estimates in $a_2$}

Fix some arbitrary scaling parameter $\varrho = \varrho(\tau)$ satisfying Assumption \ref{asumpn:TimeParameter}. Recall that $a_2$ is a perturbation of $a_{2,0}(\tau) = e^{-\lambda_2\tau}$ by a faster-decaying term $\widetilde{a}_2 \in \overline{B}(0, r_2) \subset C^0_{\kappa_0}((-\infty, \tau_0])$ for some $r_2>0$, where: \begin{equation*}
    \Dot{a}_{2,0}(\tau) + \lambda_2a_{2,0}(\tau) = 0.
\end{equation*} In particular, the linear perturbative ansatz $a_2(\tau) = a_{2,0}(\tau) + \widetilde{a}_2(\tau)$ in Assumption \ref{asumpn:TimeParameter} gives: \begin{equation}\label{eqn:a2perturbNonLinear}
    \Dot{\widetilde{a}}_2(\tau) + \lambda_2\widetilde{a}_2(\tau) = \frac{1}{\langle \eta\phi_{2,\varrho(\tau)} \rangle}F_2[\varrho, \Dot{\varrho}, a_2, u](\tau) \quad \text{ on }\,\, (-\infty, \tau_0],
\end{equation} where it is straight-forward to see that a solution to the above equation corresponds to a fixed point of the following map: \begin{equation}\label{eqn:A2FixRhoSolnOp}
    A^{\varrho}_2 \colon \overline{B}(0, r_2) \longrightarrow \overline{B}(0, r_2), \quad A^{\varrho}_2[\widetilde{a}_2](\tau) := \int_{-\infty}^{\tau} e^{-\lambda_2(\tau-t)}\frac{F_2[\varrho, \Dot{\varrho}, a_2, u](t)}{\langle \eta\phi_{2,\varrho(t)}, \varphi_2 \rangle}\, dt.
\end{equation} To derive a contraction estimate for the above solution operator $A_2^{\varrho}$, we need to work with a different scale of time decay to first obtain Lipschitz estimates for $\mathscr{S}^{\varrho}$. To this end, we fix $\mathfrak{m} \in (-\lambda_2\frac{\gamma_-+\varepsilon}{1+\gamma_-}, -\lambda_2)$ such that $e^{-\mathfrak{m}\tau} \sim_{p,q,r_1} e^{\lambda_2\tau} \varrho_0(\tau)^{2\delta}$ for any $\tau \leqslant 0$ with $\varepsilon, \delta \ll 1$ sufficiently small as chosen in Theorem \ref{thm:existenceFixedParam}.

Consider the following induced mapping, which is again well-defined thanks to Theorem \ref{thm:existenceFixedParam}: \begin{equation*}
    \mathscr{S}^{\varrho} \colon \overline{B}(0, r_2) \subset C^0_{\kappa_0}((-\infty, \tau_0]) \longrightarrow \overline{B}_X(0, R_0) \subset \mathcal{CHS}^{2, \alpha}_{\kappa, \beta, 2-\gamma_-+\nu}([0, \infty) \times (-\infty, \tau_0]),
\end{equation*} which maps $\widetilde{a}_2$ to the fixed point $\mathscr{S}^{\varrho}(\widetilde{a}_2) = u = \mathscr{S}[\varrho, a_2](u)$ with $a_2 = a_{2,0} + \widetilde{a}_2$, i.e. a solution to the non-linear equation (\ref{eqn:projRMCF}) satisfying (\ref{eqn:OGcondition12}). We will first derive Lipschitz estimate for the map $\mathscr{S}^{\varrho}$ for an arbitrary, fixed scaling parameter $\varrho = \varrho(\tau)$ satisfying Assumption \ref{asumpn:TimeParameter}. To this end, given any arbitrary parameters $\widetilde{a}_{2,1}, \widetilde{a}_{2,2} \in \overline{B}(0, r_2)$, we write $a_{2,i} = a_{2,0} + \widetilde{a}_{2,i}$ and denote by $u_i = \mathscr{S}^{\varrho}(\widetilde{a}_{2,i}) = \mathscr{S}(\varrho, a_{2,i})(u_i)$ the fixed points of the solution operators associated with $(\varrho, a_{2,i})$. In particular, the scale of the Hardt-Simon leaves is fixed and by linearity: \begin{equation}\label{eqn:a2LipschitzNonLocal}
    \left(\frac{\partial}{\partial \tau} - \mathscr{L}_{h_{\varrho(\tau)}}\right)(u_1-u_2) = \Pi_{>0}^{\varrho}(\mathscr{E}_{\tau}^{\varrho, a_{2,1}}(\widetilde{u}_1) - \mathscr{E}_{\tau}^{\varrho, a_{2,2}}(\widetilde{u}_2)) - C_{\varrho(\tau)}(u_1-u_2) \quad \text{ on }\,\, (0, \infty) \times (-\infty, \tau_0),
\end{equation} where we write $\widetilde{u}_i(\cdot, \tau) = \Phi_2^{\varrho, a_{2,i}} + u_i(\cdot, \tau)$ and $\eta = \eta_{\varrho(\tau)^{-\delta}}$ as usual. For brevity, for the remainder of this subsection, we shall drop the dependence on $\varrho$ everywhere and write $\Pi\mathscr{E}^i_{\tau}(\widetilde{u}_i) = \Pi_{>0}^{\varrho}\mathscr{E}_{\tau}^{\varrho, a_{2,i}}(\widetilde{u}_i)$ for instance. Notice first: \begin{equation*}
    \Pi(\mathscr{E}_{\tau}^1(\widetilde{u}_1) - \mathscr{E}_{\tau}^2(\widetilde{u}_2)) = \Pi(\mathscr{Q}_{\tau}^1(\widetilde{u}_1) - \mathscr{Q}_{\tau}^2(\widetilde{u}_2)) + \Pi(E_2^1(\cdot, \tau)-E_2^2(\cdot, \tau)),
\end{equation*} where we have by linearity: \begin{equation*}
        \Pi((E_2^1 - E_2^2)(\cdot, \tau)) = \Pi(\eta(F_{2,1} - F_{2,2})(\cdot, \tau))) + \Pi((\mathcal{E}^1_{com} - \mathcal{E}^2_{com})(\cdot, \tau)) - \overline{c}\Pi((\widetilde{a}_{2, 1}(\tau) - \widetilde{a}_{2,2}(\tau))(1-\eta)\phi_{1,\varrho(\tau)}).
\end{equation*}

\begin{prop}\label{prop:UnstableErrorEsts}
     Let $\widetilde{a}_{2,1}, \widetilde{a}_{2,2} \in \overline{B}(0, r_2) \subset C^0_{\kappa_0}((-\infty, \tau_0])$ be arbitrary. Then we have: \begin{equation}
         \begin{split}
            e^{-\mathfrak{m}\tau}\|\Pi(E_2^1 - E_2^2)(\cdot, \tau)\|_{C^{0, \alpha}_{\beta+2}([0, 2s_0])}^{HS} & \lesssim \varrho_0(\tau)^{2+\delta(3+\gamma_-)}\|\widetilde{a}_{2,1}-\widetilde{a}_{2,2}\|_{0, \kappa_0, \tau_0} ; \\
            e^{-\mathfrak{m}\tau}\|\Pi(E_2^1 - E_2^2)(\cdot, \tau)\|_{C^{0, \alpha}([s_0, 2s_1])} & \lesssim \varrho_0(\tau)^{2+\delta(3+\gamma_-)}\|\widetilde{a}_{2,1}-\widetilde{a}_{2,2}\|_{0, \kappa_0, \tau_0}; \\
            e^{-\mathfrak{m}\tau}\|\Pi(E_2^1 - E_2^2)(\cdot, \tau)\|_{C^{0, \alpha}_{-\gamma_-+\nu}([s_1, \infty))}^{hom} & \lesssim \varrho_0(\tau)^{\delta(1+\gamma_-+\nu)}\|\widetilde{a}_{2,1}-\widetilde{a}_{2,2}\|_{0, \kappa_0, \tau_0}.
         \end{split}
     \end{equation} Moreover, the following $L^2$-estimate holds for all $\tau \leqslant \tau_0$: \begin{equation}
         \begin{split}
             \|\Pi(E_2^1 - E_2^2)(\cdot, \tau)\|_{L^2(\mu_{h_{\varrho(\tau)}})} + \sum_{i=1,2}|\langle (E_2^1-E_2^2)(\cdot, \tau), \varphi_i \rangle_{L^2(\mu_f)}| & \lesssim e^{\kappa_0\tau}\varrho(\tau)^{\delta\gamma_-}\|\widetilde{a}_{2,1}-\widetilde{a}_{2,2}\|_{0, \kappa_0, \tau_0}.
         \end{split}
     \end{equation}
\end{prop}
\begin{proof}
     Recall first from the proof of Lemma \ref{lemma:NonLinearError2}, more precisely from Claim \ref{claim7.1}, we have: \begin{equation*}
        \begin{split}
            |F_{2,1}(s, \tau) - F_{2,2}(s, \tau)| & = \left|\widetilde{c}_{1,1}\frac{\widetilde{a}_{2,1}(\tau) - \widetilde{a}_{2,2}(\tau)}{\varrho(\tau)^{1+\gamma_-}}\varrho^3(\tau) F_2^{1, \varrho}(s/\varrho(\tau), \tau)\right| \\
            & \lesssim e^{\kappa_0\tau}\varrho^2(\tau)s^2(\varrho(\tau)+s)^{-(2+\gamma_-)}\|\widetilde{a}_{2,1}-\widetilde{a}_{2,2}\|_{0, \kappa_0, \tau_0} \\
            & \lesssim e^{\mathfrak{m}\tau}\varrho_0(\tau)^{\delta(3+\gamma_-)}s^2(\varrho(\tau)+s)^{-(2+\gamma_-)}\|\widetilde{a}_{2,1} - \widetilde{a}_{2,2}\|_{0, \kappa_0, \tau_0},
        \end{split}
    \end{equation*} where $F_2^{1,\varrho}$ is given as in Claim \ref{claim7.1}. Notice the remaining terms are only supported over the outer region and we can first estimate for all $(s, \tau) \in [s_1, \infty) \times (-\infty, \tau_0]$: \begin{equation*}
        \begin{split}
            e^{-\mathfrak{m}\tau}s^{\gamma_--\nu}|(\widetilde{a}_{2,1}(\tau) - \widetilde{a}_{2,2}(\tau))(1-\eta)\phi_{1,\varrho(\tau)}| & \lesssim e^{(\kappa_0-\mathfrak{m})\tau}\|\widetilde{a}_{2,1}-\widetilde{a}_{2,2}\|_{0, \kappa_0, \tau_0}\chi_{s \geqslant \varrho(\tau)^{-\delta}}s^{-\nu} \\
            & \leqslant \varrho_0(\tau)^{\delta(3+\gamma_-+\nu)}\|\widetilde{a}_{2,1}-\widetilde{a}_{2,2}\|_{0, \kappa_0, \tau_0}.
        \end{split}
    \end{equation*} Now notice also that the difference between the commutator errors can be written as follows: \begin{equation*}
        \begin{split}
            (\mathcal{E}_{com}^1 - \mathcal{E}_{com}^2)(s, \tau) & = \left(\delta\frac{\Dot{\varrho}(\tau)}{\varrho(\tau)}\frac{s}{\varrho(\tau)^{-\delta}} + \frac{1}{\varrho(\tau)^{-\delta}}\frac{s+h_{\varrho(\tau)}'h_{\varrho(\tau)}}{2(1+(h_{\varrho(\tau)}')^2)}\right)\eta'(\widetilde{a}_{2,1}(\tau) - \widetilde{a}_{2,2}(\tau))\phi_{2,\varrho(\tau)} \\
            & \quad + \frac{2}{1+(h_{\varrho(\tau)}')^2}\frac{\eta'}{\varrho(\tau)^{-\delta}}(\widetilde{a}_{2,1}(\tau) - \widetilde{a}_{2,2}(\tau))\phi_{2, \varrho(\tau)}' \\
            & \quad + \left(\frac{1}{1+(h_{\varrho(\tau)}')^2}\frac{\eta''}{\varrho(\tau)^{-2\delta}} + \left(\frac{p-1}{s} - \frac{2h_{\varrho(\tau)}''h_{\varrho(\tau)}'}{(1+(h_{\varrho(\tau)}')^2)^2}\right)\frac{\eta'}{\varrho(\tau)^{-\delta}} \right)(\widetilde{a}_{2,1}(\tau) - \widetilde{a}_{2,2}(\tau))\phi_{2, \varrho(\tau)}.
        \end{split}
    \end{equation*} Using (\ref{psi11boundGlobal}) and (\ref{eqn5.20}) near infinity, we can deduce for all $(s, \tau) \in [s_1, \infty) \times (-\infty, \tau_0]$: \begin{equation*}
        \begin{split}
            e^{-\mathfrak{m}\tau}s^{\gamma_--\nu}|(\mathcal{E}_{com}^1 - \mathcal{E}_{com}^2)(s, \tau)| & \lesssim e^{(\kappa_0 - \mathfrak{m})\tau}s^{\gamma_--\nu}\mathcal{O}(1)\chi_{\varrho^{\delta}(\tau)s \in [1,2]}s^{2-\gamma_-}\|\widetilde{a}_{2,1}-\widetilde{a}_{2,2}\|_{0, \kappa_0, \tau_0} \\
            & \qquad \quad + e^{(\kappa_0-\mathfrak{m})\tau}s^{\gamma_--\nu}\chi_{\varrho^{\delta}(\tau)s\in [1,2]}\mathcal{O}(\varrho(\tau)^{-\delta})\frac{s^{1-\gamma_-}}{\varrho(\tau)^{-\delta}}\|\widetilde{a}_{2,1}-\widetilde{a}_{2,2}\|_{0, \kappa_0, \tau_0} \\
            & \qquad \quad + e^{(\kappa_0-\mathfrak{m})\tau}s^{\gamma_--\nu}\chi_{\varrho^{\delta}(\tau)s\in [1,2]} \mathcal{O}(\varrho(\tau)^{-2\delta}) \frac{s^{2-\gamma_-}}{\varrho(\tau)^{-2\delta}} \|\widetilde{a}_{2,1}-\widetilde{a}_{2,2}\|_{0, \kappa_0, \tau_0} \\
            \lesssim \varrho_0(\tau)^{\delta(3+\gamma_-)}(\varrho(\tau)^{-\delta(2-\nu)} & + \varrho(\tau)^{\delta\nu})\|\widetilde{a}_{2,1} - \widetilde{a}_{2,2}\|_{0, \kappa_0, \tau_0} \lesssim \varrho_0(\tau)^{\delta(1+\gamma+\nu)}\|\widetilde{a}_{2,1}-\widetilde{a}_{2,2}\|_{0, \kappa_0, \tau_0}.
        \end{split}
    \end{equation*} On the other hand, since the commutator error is concentrated near infinity, we obtain for $i=1,2$: \begin{equation*}
        \begin{split}
            |\langle (\mathcal{E}_{com}^1 - \mathcal{E}_{com}^2)(\cdot,& \tau), \varphi_i\rangle_{L^2(\mu_f)}| \lesssim \int |(\mathcal{E}_{com}^1 - \mathcal{E}_{com}^2)(\cdot, \tau)|s^{2-\gamma_-}\, d\mu_f \\
            & \lesssim e^{\kappa_0\tau}\|\widetilde{a}_{2,1}-\widetilde{a}_{2,2}\|_{0, \kappa_0, \tau_0} \int \chi_{\varrho(\tau)^{\delta}s \in [1,2]} (s^{2-2\gamma_-} + s^{4-2\gamma_-})\, d\mu_f \\
            & \lesssim e^{\kappa_0\tau}\|\widetilde{a}_{2,1}-\widetilde{a}_{2,2}\|_{0, \kappa_0, \tau_0} \int_{\varrho(\tau)^{-\delta}}^{\varrho(\tau)^{-2\delta}} s^{n+3-2\gamma_-}e^{-\frac{n-1}{p-1}\frac{s^2}{4}}\, d\mathcal{L}^1 \\
            & \lesssim e^{\kappa_0\tau}\|\widetilde{a}_{2,1}-\widetilde{a}_{2,2}\|_{0, \kappa_0, \tau_0} \varrho(\tau)^{-\delta(n+4-2\gamma_-)}e^{-\frac{n-1}{p-1}\frac{\varrho(\tau)^{-2\delta}}{4}} = \mathcal{O}(\varrho(\tau)^{k\delta})\|\widetilde{a}_{2,1}-\widetilde{a}_{2,2}\|_{0, \kappa_0, \tau_0},
        \end{split}
    \end{equation*} where the last line holds for all $k \in \mathbb{N}$. Now we can see from (\ref{eqn:5.23}) for the remaining terms: \begin{equation*}
        \begin{split}
            |\langle (\widetilde{a}_{2,1}(\tau) - \widetilde{a}_{2,2}(\tau))(1-\eta)\phi_{1,\varrho(\tau)}, \varphi_i \rangle_{L^2(\mu_f)}| & \leqslant e^{\kappa_0\tau}\|\widetilde{a}_{2,1}-\widetilde{a}_{2,2}\|_{0, \kappa_0, \tau_0} |\langle (1-\eta)\phi_{1,\varrho(\tau)}, \varphi_i \rangle_{L^2(\mu_f)}| \\
            & \lesssim e^{\kappa_0\tau}\|\widetilde{a}_{2,1}-\widetilde{a}_{2,2}\|_{0, \kappa_0, \tau_0} \int \chi_{s \geqslant \varrho(\tau)^{-\delta}} s^{-\gamma_-}|\varphi_i|\, d\mu_f \\
            & \lesssim e^{\kappa_0\tau}\varrho(\tau)^{\delta\gamma_-}\|\widetilde{a}_{2,1}-\widetilde{a}_{2,2}\|_{0, \kappa_0, \tau_0}\underbrace{\mu_f^{\frac{1}{2}}((0, \infty))\|\varphi_i\|_{L^2(\mu_f)}}_{< \infty}; \\
            |\langle \eta(F_{2,1} - F_{2,2})(\cdot, \tau), \varphi_i \rangle_{L^2(\mu_f)}| & \lesssim e^{\kappa_0\tau}\|\widetilde{a}_{2,1}-\widetilde{a}_{2,2}\|_{0, \kappa_0, \tau_0} \int \frac{\varrho^2(\tau)s^2}{(\varrho(\tau)+s)^{-(2+\gamma_-)}}|\varphi_i|\, d\mu_f \\
            & \lesssim \varrho^2(\tau)e^{\kappa_0\tau}\|\widetilde{a}_{2,1}-\widetilde{a}_{2,2}\|_{0, \kappa_0, \tau_0}\underbrace{ \|\varphi_1\|_{L^2(\mu_f)}\|\varphi_i\|_{L^2(\mu_f)}}_{=1} \\
            & \leqslant \varrho^2(\tau)e^{\kappa_0\tau}\|\widetilde{a}_{2,1}-\widetilde{a}_{2,2}\|_{0, \kappa_0, \tau_0}.
        \end{split}
    \end{equation*} Now it remains to proceed as in the proof of Theorem \ref{thm:existenceFixedParam} to obtain the $L^2(\mu_h)$ estimates for the projected error $\Pi(E_2^1 - E_2^2)$. For the $L^2(\mu_h)$ estimate, notice first from the above inner product estimates, we have: \begin{equation*}
        \begin{split}
            \|\Pi&(E_2^1 - E_2^1)(\cdot, \tau))\|_{L^2(\mu_{h_{\varrho(\tau)}})} \lesssim \|(E_2^1 - E_2^2)(\cdot, \tau)\|_{L^2(\mu_{h_{\varrho(\tau)}})} + \|\Pi_{<0}^{\varrho}(E_2^1 - E_2^2)(\cdot, \tau))\|_{L^2(\mu_{h_{\varrho(\tau)}})} \\
            & \lesssim \|(E_2^1 - E_2^2)(\cdot, \tau)\|_{L^2(\mu_{h_{\varrho(\tau)}})} + \sum_{i=1,2} |\langle E_2^1 - E_2^2, \varphi_i \rangle_{L^2(\mu_f)}|(\|\phi_{1,\varrho(\tau)}\|_{L^2(\mu_{h_{\varrho(\tau)}})} + \|\eta\phi_{2,\varrho(\tau)}\|_{L^2(\mu_{h_{\varrho(\tau)}})})\\
            & \lesssim \|(E_2^1 - E_2^2)(\cdot, \tau)\|_{L^2(\mu_{h_{\varrho(\tau)}})} + e^{\kappa_0\tau}\varrho(\tau)^{\delta\gamma_-}\|\widetilde{a}_{2,1} - \widetilde{a}_{2,2}\|_{0, \kappa_0, \tau_0}.
        \end{split}
    \end{equation*} Following a similar approach as above, we can get the $L^2(\mu_h)$ estimate for the projected unstable error $E_2^i = E_2^{\varrho, a_{2,i}}$: \begin{equation*}
        \begin{split}
            \int (\mathcal{E}_{com}^1 - \mathcal{E}_{com}^2)^2\, d\mu_{h_{\varrho(\tau)}} & \lesssim e^{2\kappa_0\tau}\|\widetilde{a}_{2,1}-\widetilde{a}_{2,2}\|_{0, \kappa_0, \tau_0}^2 \int \chi_{\varrho(\tau)^{\delta}s\in [1,2]}(s^{2-\gamma_-})^2\, d\mu_f \\
            & \lesssim e^{2\kappa_0\tau}\|\widetilde{a}_{2,1}-\widetilde{a}_{2,2}\|_{0, \kappa_0, \tau_0}^2 \int_{\varrho(\tau)^{-\delta}}^{2\varrho(\tau)^{-\delta}} s^{n+3-2\gamma_-}e^{-\frac{n-1}{p-1}\frac{s^2}{4}}\, d\mathcal{L}^1 \\
            & \lesssim \mathcal{O}(\varrho(\tau)^{2k\delta})\|\widetilde{a}_{2,1}-\widetilde{a}_{2,2}\|_{0, \kappa_0, \tau_0}^2 \quad \text{ for all }\, k \in \mathbb{N}_0;\\
            \int ((\widetilde{a}_{2,1}(\tau)- \widetilde{a}_{2,2}(\tau))(1-\eta)\phi_{1, \varrho(\tau)})^2\, d\mu_{h_{\varrho(\tau)}} & \lesssim e^{2\kappa_0\tau}\|\widetilde{a}_{2,1}-\widetilde{a}_{2,2}\|_{0, \kappa_0, \tau_0}^2 \int \chi_{s \geqslant \varrho(\tau)^{-\delta}}s^{-2\gamma_-}\, d\mu_f \\
            & \lesssim e^{2\kappa_0\tau}\varrho(\tau)^{2\delta\gamma_-}\|\widetilde{a}_{2,1}-\widetilde{a}_{2,2}\|_{0, \kappa_0, \tau_0}^2 \mu_f((0, \infty)) \\
            & \lesssim e^{2\kappa_0\tau}\varrho(\tau)^{2\delta\gamma_-}\|\widetilde{a}_{2,1}-\widetilde{a}_{2,2}\|_{0, \kappa_0, \tau_0}^2; \\
            \int (\eta(F_{2,1} - F_{2,2})(\cdot, \tau))^2\, d\mu_{h_{\varrho(\tau)}} & \lesssim e^{2\kappa_0\tau}\|\widetilde{a}_{2,1}-\widetilde{a}_{2,2}\|_{0, \kappa_0, \tau_0}^2 \int \frac{\varrho^4(\tau)s^4}{(\varrho(\tau)+s)^{2\gamma_-}}\, d\mu_{h_{\varrho(\tau)}} \\
            & \lesssim e^{2\kappa_0\tau}\varrho^4(\tau)\|\widetilde{a}_{2,1}-\widetilde{a}_{2,2}\|_{0, \kappa_0, \tau_0}^2 \underbrace{\int \left(\frac{s^2}{(\varrho(\tau)+s)^{\gamma_-}}\right)^2\, d\mu_{h_{\varrho(\tau)}}}_{< \infty};
        \end{split}
    \end{equation*} where we have used the fact that $\mu_{h_{\varrho(\tau)}} \sim \mu_f$ are uniformly equivalent measures in time near spatial infinity.
\end{proof}

Now we shall give the Lipschitz estimates in $\widetilde{a}_2$ for the almost quadratic error. We first need the following technical lemma.

\begin{lemma}\label{lemma:Phi2PointwiseBoundContractiona2}
    Let $\widetilde{a}_{2,1}, \widetilde{a}_{2,2} \in \overline{B}(0, r_2)$ be arbitrary. Then we have for $j=0,1,2$: \begin{equation}
       \begin{split}
           |\partial_s^j\Phi_2^{a_{2,1}} - \partial_s^j\Phi_2^{a_{2,2}}| & \lesssim |\widetilde{a}_{2,1}(\tau) - \widetilde{a}_{2,2}(\tau)|\chi_{s \leqslant 2\varrho(\tau)^{-\delta}}s^{2-j}(\varrho(\tau)+s)^{-\gamma_-} \\
           & \leqslant \|\widetilde{a}_{2,1}-\widetilde{a}_{2,2}\|_{0, \kappa_0, \tau_0} \chi_{s \leqslant 2\varrho(\tau)^{-\delta}}e^{\kappa_0\tau}s^{2-j}(\varrho(\tau)+s)^{-\gamma_-}
       \end{split}\,\,\,\text{ for all }\,\, (s, \tau) \in [0, \infty) \times (-\infty, \tau_0].
    \end{equation}
\end{lemma}
\begin{proof}
    This follows from some straight-forward computations using Lemma \ref{lemma:PHI2BOUNDs}.
\end{proof}

\begin{lemma}\label{lemma:a2LipschitzQuadError1}
    Let $\widetilde{a}_{2,1}, \widetilde{a}_{2,2} \in \overline{B}(0, r_2)$ be arbitrary. Then we have for all $\tau \leqslant \tau_0$: \begin{equation}
        \begin{split}
            e^{-\mathfrak{m}\tau}\|\mathscr{Q}_1^1(\widetilde{u}_1) - \mathscr{Q}_1^2(\widetilde{u}_2)\|_{C^{0,\alpha}_{\beta+2}([0, 2s_0])}^{HS} & \lesssim ( \varrho_0(\tau)^{\sigma-\varepsilon}(\|u_1\|_{2, \alpha, \beta}^{(\kappa)} + \|u_2\|_{2, \alpha, \beta}^{(\kappa)}) + \varrho_0^2(\tau) )\|u_1-u_2\|_{2, \alpha, \beta}^{(\mathfrak{m})} \\
            & \quad + \varrho_0(\tau)^{2+\sigma+\delta(3+\gamma_-)}(\|u_1\|_{2, \alpha, \beta}^{(\kappa)} + \|u_2\|_{2, \alpha, \beta}^{(\kappa)})\|\widetilde{a}_{2,1} - \widetilde{a}_{2,2}\|_{0, \kappa_0, \tau_0} \\
            & \quad + \varrho_0(\tau)^{4+\varepsilon+\delta(3+\gamma_-)}\|\widetilde{a}_{2,1}-\widetilde{a}_{2,2}\|_{0, \kappa_0, \tau_0}; \\
            e^{-\mathfrak{m}\tau}\|\mathscr{Q}_1^1(\widetilde{u}_1) - \mathscr{Q}_1^2(\widetilde{u}_2)\|_{C^{0,\alpha}([s_0, 2s_1])} & \lesssim \varrho(\tau)^{1+\gamma_-}e^{\kappa\tau}(\|u_1\|_{2, \alpha, P}^{(\kappa)} + \|u_1\|_{2, \alpha, P}^{(\kappa)})\|u_1-u_2\|_{2, \alpha, P}^{(\mathfrak{m})} \\
            & \quad + e^{(-\lambda_2+\kappa)\tau}\varrho_0^{\delta(3+\gamma_-)}(\tau)(\|u_1\|_{2, \alpha, P}^{(\kappa)} + \|u_2\|_{2,\alpha, P}^{(\kappa)})\|\widetilde{a}_{2,1}-\widetilde{a}_{2,2}\|_{0, \kappa_0, \tau_0} \\
            & \quad + e^{-\lambda_2\tau}\varrho(\tau)^{1+\gamma_-}(\|u_1-u_2\|_{2, \alpha, P}^{(\mathfrak{m})} + \varrho_0(\tau)^{\delta(3+\gamma_-)}\|\widetilde{a}_{2,1}-\widetilde{a}_{2,2}\|_{0, \kappa_0, \tau_0}); \\
            e^{-\mathfrak{m}\tau}\|\mathscr{Q}_1^1(\widetilde{u}_1) - \mathscr{Q}_1^2(\widetilde{u}_2)\|_{C^{0, \alpha}_{-\gamma_-+\nu}([s_1, \infty))}^{hom} & \lesssim \varrho(\tau)^{1+\gamma_-}e^{\kappa\tau}(\|u_1\|_{2, \alpha, 2-\gamma_-+\nu}^{(\kappa)} + \|u_1\|_{2, \alpha, 2-\gamma_-+\nu}^{(\kappa)})\|u_1-u_2\|_{2, \alpha, 2-\gamma_-+\nu}^{(\mathfrak{m})}  \\
            & \quad + e^{(-\lambda_2+\kappa)\tau}\varrho_0^{\delta(3+\gamma_-)}(\tau)(\|u_1\|_{2, \alpha, 2-\gamma_-+\nu}^{(\kappa)} + \|u_2\|_{2, \alpha, 2-\gamma_-+\nu}^{(\kappa)})\|\widetilde{a}_{2,1}-\widetilde{a}_{2,2}\|_{0, \kappa_0, \tau_0}  \\
            & \quad + e^{-\lambda_2\tau}\varrho(\tau)^{1+\gamma_-}(\|u_1-u_2\|_{2, \alpha, 2-\gamma_-+\nu}^{(\mathfrak{m})} + \varrho_0^{\delta(3+\gamma_-)}(\tau)\|\widetilde{a}_{2,1}-\widetilde{a}_{2,2}\|_{0, \kappa_0, \tau_0});
        \end{split}
    \end{equation} where $\mathscr{Q}_1^i(\widetilde{u}_i) = \mathscr{Q}_{1, \tau}^{\varrho, a_{2,i}}(\widetilde{u}_i)$ is as given in Lemma \ref{lemma:QuadErrorEst1}.
\end{lemma}
\begin{proof}
    Notice first using Lemma \ref{lemma:Phi2PointwiseBoundContractiona2}, we obtain via a similar computation as in the proof of Lemma \ref{lemma:QuadErrorLipschitz1}: \begin{equation*}
        \begin{split}
            |\mathscr{Q}_{1,\tau}^1(\widetilde{u}_1) - \mathscr{Q}_{1,\tau}^2(\widetilde{u}_2)| & \lesssim |h_{\varrho}''|(|u_1'|+|u_2'|+|\partial_s\Phi_2^{a_{2,1}}| + |\partial_s\Phi_2^{a_{2,2}}|)(|u_1' - u_2'| + |\partial_s\Phi_2^{a_{2,1}} - \partial_s\Phi_2^{a_{2,2}}|) \\
            & \lesssim |h_{\varrho}''|(|u_1'|+|u_2'|+|\partial_s\Phi_2^{a_{2,1}}| + |\partial_s\Phi_2^{a_{2,2}}|)|u_1' - u_2'| \\
            & \quad + |h_{\varrho}''|(|u_1'|+|u_2'|+|\partial_s\Phi_2^{a_{2,1}}| + |\partial_s\Phi_2^{a_{2,2}}|)\chi_{s\leqslant 2\varrho(\tau)^{-\delta}}\frac{e^{\kappa_0\tau}s}{(\varrho(\tau)+s)^{\gamma_-}}\|\widetilde{a}_{2,1}-\widetilde{a}_{2,2}\|_{0, \kappa_0, \tau_0}.
        \end{split}
    \end{equation*} The result now follows from an analogous computation with Lemma \ref{lemma:Phi2PointwiseBoundContractiona2} as in the proof of Lemma \ref{lemma:QuadErrorLipschitz1}.
\end{proof}
\begin{cor}\label{cor:a2LipschitzQuadError1L2}
    up to picking smaller $\varepsilon \ll 1$, we obtain for $i=1,2$ and any $\tau \leqslant \tau_0$: \begin{equation}
        \begin{split}
            e^{-\mathfrak{m}\tau}|\langle \mathscr{Q}_{1,\tau}^1(\widetilde{u}_1) - \mathscr{Q}_{1,\tau}^2(\widetilde{u}_2), \varphi_i \rangle| & \lesssim (e^{\kappa\tau}(\|u_1\|_{2, \alpha}^{\kappa, \beta, 2-\gamma_-+\nu} + \|u_2\|_{2, \alpha}^{\kappa, \beta, 2-\gamma_-+\nu}) + \varrho(\tau)e^{-\lambda_2\tau})\|u_1-u_2\|_{2, \alpha}^{\mathfrak{m},\beta, 2-\gamma_-+\nu} \\
            & \quad + \varrho_0(\tau)^{\delta(3+\gamma_-)}(e^{\kappa\tau}(\|u_1\|_{2, \alpha}^{\kappa, \beta, 2-\gamma_-+\nu} + \|u_2\|_{2, \alpha}^{\kappa, \beta, 2-\gamma_-+\nu}) + e^{-\lambda_2\tau})\|\widetilde{a}_{2,1}-\widetilde{a}_{2,2}\|_{0, \kappa_0, \tau_0}.
        \end{split}
    \end{equation}
\end{cor}

\begin{lemma}\label{lemma:a2LipschitzQuadError2}
    Let $\widetilde{a}_{2,1}, \widetilde{a}_{2,2} \in \overline{B}(0, r_2)$ be arbitrary. Then we have for all $\tau \leqslant \tau_0$: \begin{equation}
        \begin{split}
            e^{-\mathfrak{m}\tau}\|\mathscr{Q}_2^1(\widetilde{u}_1) - \mathscr{Q}_2^2(\widetilde{u}_2)\|_{C^{0,\alpha}_{\beta+2}([0, 2s_0])}^{HS} & \lesssim (\varrho_0(\tau)^{\sigma-\varepsilon}(\|u_1\|_{2, \alpha, \beta}^{(\kappa)} + \|u_2\|_{2, \alpha, \beta}^{(\kappa)}) + \varrho_0^2(\tau))\|u_1 - u_2\|_{2, \alpha, \beta}^{(\mathfrak{m})} \\
            & \quad + \varrho_0(\tau)^{2+\delta(3+\gamma_-)}(\varrho_0^{\sigma}(\tau)(\|u_1\|_{2, \alpha, \beta}^{(\kappa)} + \|u_2\|_{2, \alpha, \beta}^{(\kappa)}) + 1)\|\widetilde{a}_{2,1}-\widetilde{a}_{2,2}\|_{0, \kappa_0, \tau_0}; \\
            e^{-\mathfrak{m}\tau}\|\mathscr{Q}_2^1(\widetilde{u}_1) - \mathscr{Q}_2^2(\widetilde{u}_2)\|_{C^{0,\alpha}([s_0, 2s_1])} & \lesssim (e^{\kappa\tau}(\|u_1\|_{2, \alpha, P}^{(\kappa)} + \|u_2\|_{2, \alpha, P}^{(\kappa)}) + e^{-\lambda_2\tau})\|u_1-u_2\|_{2, \alpha, P}^{(\mathfrak{m})} \\
            & \quad + \varrho_0(\tau)^{\delta(3+\gamma_-)}(e^{\kappa\tau}(\|u_1\|_{2, \alpha, P}^{(\kappa)} + \|u_2\|_{2, \alpha, P}^{(\kappa)}) + \varrho_0(\tau)^{1+\gamma_-})\|\widetilde{a}_{2,1}-\widetilde{a}_{2,2}\|_{0, \kappa_0, \tau_0}; \\
            e^{-\mathfrak{m}\tau}\|\mathscr{Q}_2^1(\widetilde{u}_1) - \mathscr{Q}_2^2(\widetilde{u}_2)\|_{C^{0, \alpha}_{-\gamma_-+\nu}([s_1, \infty))}^{hom} & \lesssim e^{\kappa\tau}(\|u_1\|_{2, \alpha, 2-\gamma_-+\nu}^{(\kappa)} + \|u_2\|_{2, \alpha, 2-\gamma_-+\nu}^{(\kappa)})\|u_1-u_2\|_{2, \alpha, 2-\gamma_-+\nu}^{(\mathfrak{m})} \\
            & \quad + \varrho_0(\tau)^{\delta(3+\gamma_-)}e^{\kappa\tau}(\|u_1\|_{2, \alpha, 2-\gamma_-+\nu}^{(\kappa)} + \|u_2\|_{2, \alpha, 2-\gamma_-+\nu}^{(\kappa)})\|\widetilde{a}_{2,1}-\widetilde{a}_{2,2}\|_{0, \kappa_0, \tau_0} \\
            & \quad + e^{-\lambda_2\tau}(\|u_1-u_2\|_{2, \alpha, 2-\gamma_-+\nu}^{(\mathfrak{m})} + \varrho_0(\tau)^{\delta(3+\gamma_-)}\|\widetilde{a}_{2,1}-\widetilde{a}_{2,2}\|_{0, \kappa_0, \tau_0});
        \end{split}
    \end{equation} where $\mathscr{Q}_2^i(\widetilde{u}_i) = \mathscr{Q}_{2, \tau}^{\varrho, a_{2,i}}(\widetilde{u}_i)$ is as given in Lemma \ref{lemma:QuadErrorEst2}.
\end{lemma}
\begin{proof}
    Via a similar computation as in the proof of Lemma \ref{lemma:QuadErrorLipschitz2} using Lemma \ref{lemma:Phi2PointwiseBoundContractiona2}, we can deduce: \begin{equation*}
        \begin{split}
            |\mathscr{Q}_{2,\tau}^1(\widetilde{u}_1) - \mathscr{Q}_{2,\tau}^2(\widetilde{u}_2)| & \lesssim |\widetilde{u}_1'' - \widetilde{u}_2''||\widetilde{u}_1'| + |\widetilde{u}_2''||\widetilde{u}_1' - \widetilde{u}_2'| \\
            & \lesssim (|u_1'|+|\partial_s\Phi_2^{a_{2,1}}|)|u_1'' - u_2''| + (|u_2''| + |\partial_s^2\Phi_2^{a_{2,2}}|)|u_1' - u_2'| \\
            & \quad + (|u_1'|+|\partial_s\Phi_2^{a_{2,1}}|)\chi_{s \leqslant 2\varrho(\tau)^{-\delta}}\frac{e^{-\lambda_2\tau}}{(\varrho(\tau)+s)^{\gamma_-}}\|\widetilde{a}_{2,1} - \widetilde{a}_{2,2}\|_{0, -\lambda_2, \tau_0} \\
            & \quad + (|u_2''| + |\partial_s^2\Phi_2^{a_{2,2}}|)\chi_{s \leqslant 2\varrho(\tau)^{-\delta}}\frac{e^{-\lambda_2\tau}s}{(\varrho(\tau)+s)^{\gamma_-}}\|\widetilde{a}_{2,1} - \widetilde{a}_{2,2}\|_{0, -\lambda_2, \tau_0}.
        \end{split}
    \end{equation*} Now the result follows from Lemma \ref{lemma:Phi2PointwiseBoundContractiona2} via a tedious computation similar to the proof of Lemma \ref{lemma:QuadErrorLipschitz1}
\end{proof}
\begin{cor}\label{cor:a2LipschitzQuadError2L2}
     Continuing in the above setting, for any $i=1,2$ and $\tau \leqslant \tau_0$: \begin{equation}
        \begin{split}
            e^{-\mathfrak{m}\tau}|\langle \mathscr{Q}_{2,\tau}^1(\widetilde{u}_1) - \mathscr{Q}_{2,\tau}^2(\widetilde{u}_2), \varphi_i \rangle| & \lesssim (e^{\kappa\tau}(\|u_1\|_{2, \alpha}^{\kappa, \beta, 2-\gamma_-+\nu} + \|u_2\|_{2, \alpha}^{\kappa, \beta, 2-\gamma_-+\nu}) + e^{-\lambda_2\tau})\|u_1-u_2\|_{2, \alpha}^{\mathfrak{m},\beta, 2-\gamma_-+\nu} \\
            & \quad + \varrho_0^{\delta(3+\gamma_-)}(\tau)(e^{\kappa\tau}(\|u_1\|_{2, \alpha}^{\kappa, \beta, 2-\gamma_-+\nu} + \|u_2\|_{2, \alpha}^{\kappa, \beta, 2-\gamma_-+\nu}) + e^{-\lambda_2\tau})\|\widetilde{a}_{2,1} - \widetilde{a}_{2,2}\|_{0, \kappa_0, \tau_0}.
        \end{split}
    \end{equation}
\end{cor}

\begin{lemma}\label{lemma:a2LipschitzQuadError3}
    Let $\widetilde{a}_{2,1}, \widetilde{a}_{2,2} \in \overline{B}(0, r_2)$ be arbitrary. Then we have for all $\tau \leqslant \tau_0$: \begin{equation}
        \begin{split}
            e^{-\mathfrak{m}\tau}\|\mathscr{Q}_3^1(\widetilde{u}_1) - \mathscr{Q}_3^2(\widetilde{u}_2)\|_{C^{0,\alpha}_{\beta+2}([0, 2s_0])}^{HS} & \lesssim \varrho_0(\tau)^{\sigma-\varepsilon}(\|u_1\|_{2, \alpha, \beta}^{(\kappa)} + \|u_2\|_{2, \alpha, \beta}^{(\kappa)})\|u_1-u_2\|_{2, \alpha, \beta}^{(\mathfrak{m})} \\
            & \quad + \varrho_0(\tau)^{1+\sigma+\delta(3+\gamma_-)}(\|u_1\|_{2, \alpha, \beta}^{(\kappa)} + \|u_2\|_{2, \alpha, \beta}^{(\kappa)})\|\widetilde{a}_{2,1} - \widetilde{a}_{2,2}\|_{0, \kappa_0, \tau_0} \\
            & \quad + \varrho_0^2(\tau)(\|u_1-u_2\|_{2, \alpha, \beta}^{(\mathfrak{m})} + \varrho_0^{2\delta}(\tau)\|\widetilde{a}_{2,1} - \widetilde{a}_{2,2}\|_{0, \kappa_0, \tau_0}); \\
            e^{-\mathfrak{m}\tau}\|\mathscr{Q}_3^1(\widetilde{u}_1) - \mathscr{Q}_3^2(\widetilde{u}_2)\|_{C^{0,\alpha}([s_0, 2s_1])} & \lesssim e^{\kappa\tau}(\|u_1\|_{2, \alpha, P}^{(\kappa)} + \|u_2\|_{2, \alpha, P}^{(\kappa)})\|u_1-u_2\|_{2, \alpha, P}^{(\mathfrak{m}))} \\
            & \quad + \varrho_0(\tau)^{\delta(3+\gamma_-)}e^{\kappa\tau}(\|u_1\|_{2, \alpha, P}^{(\kappa)} + \|u_2\|_{2, \alpha, P}^{(\kappa)})\|\widetilde{a}_{2,1} - \widetilde{a}_{2,2}\|_{0, \kappa_0, \tau_0} \\
            & \quad + e^{-\lambda_2\tau}(\|u_1-u_2\|_{2, \alpha, P}^{(\mathfrak{m})} + \varrho_0(\tau)^{\delta(3+\gamma_-)}\|\widetilde{a}_{2,1} - \widetilde{a}_{2,2}\|_{0, \kappa_0, \tau_0}); \\
            e^{-\mathfrak{m}\tau}\|\mathscr{Q}_3^1(\widetilde{u}_1) - \mathscr{Q}_3^2(\widetilde{u}_2)\|_{C^{0, \alpha}_{-\gamma_-+\nu}([s_1, \infty))}^{hom} & \lesssim e^{\kappa\tau}(\|u_1\|_{2, \alpha, 2-\gamma_-+\nu}^{(\kappa)} + \|u_2\|_{2, \alpha,2-\gamma_-+\nu}^{(\kappa)})\|u_1-u_2\|_{2, \alpha, 2-\gamma_-+\nu}^{(\mathfrak{m}))}\\
            & \quad + \varrho_0(\tau)^{\delta(3+\gamma_-)}e^{\kappa\tau}(\|u_1\|_{2, \alpha, 2-\gamma_-+\nu}^{(\kappa)} + \|u_2\|_{2, \alpha,2-\gamma_-+\nu}^{(\kappa)})\|\widetilde{a}_{2,1} - \widetilde{a}_{2,2}\|_{0, \kappa_0, \tau_0} \\
            & \quad + e^{-\lambda_2\tau}(\|u_1-u_2\|_{2, \alpha, 2-\gamma_-+\nu}^{(\mathfrak{m})} + \varrho_0(\tau)^{\delta(3+\gamma_-)}\|\widetilde{a}_{2,1} - \widetilde{a}_{2,2}\|_{0, \kappa_0, \tau_0});
        \end{split}
    \end{equation} where $\mathscr{Q}_{3, \tau}^i(\widetilde{u}_i) = \mathscr{Q}_{3, \tau}^{\varrho, a_{2,i}}(\widetilde{u}_i)$ is as given in Lemma \ref{lemma:QuadErrorEst3}.
\end{lemma}
\begin{proof}
    Again via a similar computation as the above Lipschitz estimates, we obtain by Lemma \ref{lemma:Phi2PointwiseBoundContractiona2} and (\ref{eqn:5.23}): \begin{equation*}
        \begin{split}
            |\mathscr{Q}_{3,\tau}^1(\widetilde{u}_1) - \mathscr{Q}_{3,\tau}^2(\widetilde{u}_2)| & \lesssim \frac{|\widetilde{u}_1| + |\widetilde{u}_2|}{h_{\varrho(\tau)}^3}|\widetilde{u}_1 - \widetilde{u}_2| \\
             & \lesssim \frac{|u_1| + |u_2| + |\Phi_2^{a_{2,1}}| + |\Phi_2^{a_{2,2}}|}{(\varrho(\tau)+s)^3}\left(|u_1 - u_2| + e^{\kappa_0\tau}\|\widetilde{a}_{2,1}-\widetilde{a}_{2,2}\|_{0, \kappa_0, \tau_0} \eta|\phi_{2, \varrho(\tau)}| \right).
        \end{split}
    \end{equation*} The estimate as claimed again follows from an analogous computation as in Lemma \ref{lemma:QuadErrorLipschitz3}.
\end{proof}
\begin{cor}\label{cor:a2LipschitzQuadError3L2}
     up to picking smaller $\varepsilon \ll 1$, we obtain for $i=1,2$ and any $\tau \leqslant \tau_0$: \begin{equation}
        \begin{split}
            e^{-\mathfrak{m}\tau}|\langle \mathscr{Q}_3^1(\widetilde{u}_1) - \mathscr{Q}_{3,\tau}^2(\widetilde{u}_2), \varphi_i \rangle| & \lesssim (e^{\kappa\tau}(\|u_1\|_{2, \alpha}^{\kappa, \beta, 2-\gamma_-+\nu} + \|u_2\|_{2, \alpha}^{\kappa, \beta, 2-\gamma_-+\nu}) + e^{-\lambda_2\tau})\|u_1-u_2\|_{2, \alpha}^{\mathfrak{m},\beta, 2-\gamma_-+\nu} \\
            & \quad + \varrho_0(\tau)^{\delta(3+\gamma_-)}(e^{\kappa\tau}(\|u_1\|_{2, \alpha}^{\kappa, \beta, 2-\gamma_-+\nu} + \|u_2\|_{2, \alpha}^{\kappa, \beta, 2-\gamma_-+\nu}) + e^{-\lambda_2\tau})\|\widetilde{a}_{2,1}-\widetilde{a}_{2,2}\|_{0, \kappa_0, \tau_0}.
        \end{split}
    \end{equation}
\end{cor}

\begin{lemma}\label{lemma:a2LipschitzLinError}
     Let $\widetilde{a}_{2,1}, \widetilde{a}_{2,2} \in \overline{B}(0, r_2)$ be arbitrary. Then we have for all $\tau \leqslant \tau_0$: \begin{equation}
         \begin{split}
             e^{-\mathfrak{m}\tau}\|\mathscr{Q}_{lin, \tau}^1(\widetilde{u}_1) - \mathscr{Q}_{lin, \tau}^2(\widetilde{u}_2)\|_{C^{0, \alpha}_{\beta+2}([0, 2s_0])}^{hom} & \lesssim \varrho^2(\tau)\|u_1-u_2\|_{2, \alpha, \beta}^{(\mathfrak{m})} + \varrho_0(\tau)^{1+\gamma_-+\delta(3+\gamma_-)}\|\widetilde{a}_{2,1}-\widetilde{a}_{2,2}\|_{0, \kappa_0, \tau_0}; \\
             e^{-\mathfrak{m}\tau}\|\mathscr{Q}_{lin, \tau}^1(\widetilde{u}_1) - \mathscr{Q}_{lin, \tau}^2(\widetilde{u}_2)\|_{C^{0, \alpha}([s_0, 2s_1])} & \lesssim \varrho(\tau)^{1+\gamma_-}\left(\|u_1-u_2\|_{2, \alpha, P}^{(\mathfrak{m})} + \varrho_0(\tau)^{\delta(3+\gamma_-)}\|\widetilde{a}_{2,1}-\widetilde{a}_{2,2}\|_{0, \kappa_0, \tau_0}\right); \\
             e^{-\mathfrak{m}\tau}\|\mathscr{Q}_{lin, \tau}^1(\widetilde{u}_1) - \mathscr{Q}_{lin, \tau}^2(\widetilde{u}_2)\|_{C^{0, \alpha}_{-\gamma_-+\nu}([s_1, \infty))}^{hom} & \lesssim \varrho(\tau)^{1+\gamma_-} \left( \|u_1-u_2\|_{2, \alpha, 2-\gamma_-+\nu}^{(\mathfrak{m})} + \varrho_0(\tau)^{\delta(3+\gamma_-)}\|\widetilde{a}_{2,1}-\widetilde{a}_{2,2}\|_{0, \kappa_0, \tau_0}\right);
         \end{split}
     \end{equation} where $\mathscr{Q}_{lin, \tau}^i(\widetilde{u}_i) = \mathscr{Q}_{lin, \tau}^{\varrho, a_{2,i}}(\widetilde{u}_i)$ is as given in Lemma \ref{lemma:LinearErrorLipschitz}. 
\end{lemma}
\begin{proof}
    This follows from an analogous computation by linearity as in the proof of Lemma \ref{lemma:LinearErrorLipschitz} using Lemma \ref{lemma:Phi2PointwiseBoundContractiona2}.
\end{proof}
\begin{cor}\label{cor:a2LipschitzLinErrorL2}
     Continuing in the above setting, we have for $i=1,2$ and any $-\infty < T \leqslant \tau \leqslant \tau_0$: \begin{equation}
        \begin{split}
            e^{-\mathfrak{m}\tau}|\langle \mathscr{Q}_{lin,\tau}^1(\widetilde{u}_1) - \mathscr{Q}_{lin,\tau}^2(\widetilde{u}_2), \varphi_i \rangle| & \lesssim \varrho(\tau)^{1+\gamma_-}\left(\|u_1-u_2\|_{2, \alpha}^{\mathfrak{m},\beta, 2-\gamma_-+\nu} + \varrho_0(\tau)^{\delta(3+\gamma_-)}\|\widetilde{a}_{2,1}-\widetilde{a}_{2,2}\|_{0, \kappa_0, \tau_0}\right).
        \end{split}
    \end{equation}
\end{cor}

\begin{prop}[$\widetilde{a}_2$-Lipschitz estimate]\label{prop:LipA2solution}
    Fix an arbitrary $\varrho$ satisfying Assumption \ref{asumpn:TimeParameter}. Let $\widetilde{a}_{2,1}, \widetilde{a}_{2,2} \in \overline{B}(0, r_2)$ be arbitrary. For $i=1,2$, denote by $u_i = \mathscr{S}^{\varrho}(\widetilde{a}_{2,i}) = \mathscr{S}[\varrho, a_{2,i}](u_i)$ a fixed point to the solution operator associated to the parameter pair $(\varrho, a_{2,i})$. Then up to picking smaller $\overline{\tau}_0 = \overline{\tau}_0(p,q,r_1, r_2, s_0, s_1,s_2,R,R_0,\alpha,\varepsilon,\delta,\nu) \ll -1$, we have for all $\tau \leqslant \tau_0$: \begin{equation}\label{eqn:QuadErrorA2LipMathFrakM}
        \begin{split}
            e^{-\mathfrak{m}\tau}\|\Pi(\mathscr{Q}_{\tau}^1(\widetilde{u}_1) - \mathscr{Q}_{\tau}^2(\widetilde{u}_2))\|_{C^{0, \alpha}_{\beta+2}([0, 2s_0])}^{HS} & \lesssim \varrho_0(\tau)^{\sigma-\varepsilon}\|u_1-u_2\|_{2, \alpha, \beta}^{(\mathfrak{m})} + \varrho_0(\tau)^{1+\gamma_-}\|u_1-u_2\|_{2, \alpha}^{\mathfrak{m},\beta, 2-\gamma_-+\nu}  \\
            & \qquad + \varrho_0(\tau)^{1+\sigma+\delta(3+\gamma_-)}\|\widetilde{a}_{2,1}-\widetilde{a}_{2,2}\|_{0, \kappa_0, \tau_0}; \\
            e^{-\mathfrak{m}\tau}\|\Pi(\mathscr{Q}_{\tau}^1(\widetilde{u}_1) - \mathscr{Q}_{\tau}^2(\widetilde{u}_2))\|_{C^{0, \alpha}([s_0, 2s_1])} & \lesssim \varrho_0(\tau)^{1+\gamma_-}\left(\|u_1-u_2\|_{2, \alpha}^{\mathfrak{m}, \beta, 2-\gamma_-+\nu} + \varrho_0(\tau)^{\delta(3+\gamma_-)}\|\widetilde{a}_{2,1}-\widetilde{a}_{2,2}\|_{0, \kappa_0, \tau_0} \right); \\
            e^{-\mathfrak{m}\tau}\|\Pi(\mathscr{Q}_{\tau}^1(\widetilde{u}_1) - \mathscr{Q}_{\tau}^2(\widetilde{u}_2))\|_{C^{0, \alpha}_{-\gamma_-+\nu}([s_1, \infty))}^{hom} & \lesssim \varrho_0(\tau)^{1+\gamma_-}\left(\|u_1-u_2\|_{2, \alpha}^{\mathfrak{m}, \beta, 2-\gamma_-+\nu} + \varrho_0(\tau)^{\delta(3+\gamma_-)}\|\widetilde{a}_{2,1}-\widetilde{a}_{2,2}\|_{0, \kappa_0, \tau_0}\right).
        \end{split}
    \end{equation} Similarly, for $i=1,2$, we also have the $L^2(\mu_f)$ inner product estimates: \begin{equation}\label{eqn:L2InnerProdEstQuadErrorA2LipMathFrakM}
        e^{-\mathfrak{m}\tau}|\langle \mathscr{Q}_{\tau}^1(\widetilde{u}_1) - \mathscr{Q}_{\tau}^2(\widetilde{u}_2), \varphi_i \rangle| \lesssim \varrho_0(\tau)^{1+\gamma_-}(\|u_1 - u_2\|_{2, \alpha}^{\mathfrak{m}, \beta, 2-\gamma_-+\nu} + \varrho_0(\tau)^{\delta(3+\gamma_-)}\|\widetilde{a}_{2,1} - \widetilde{a}_{2,2}\|_{0, -\lambda_2, \tau_0}).
    \end{equation} Furthermore, the following weighted Lipschitz estimate holds for the induced mapping $\mathscr{S}^{\varrho}$: \begin{equation}
       \|\mathscr{S}^{\varrho}(\widetilde{a}_{2,1}) - \mathscr{S}^{\varrho}(\widetilde{a}_{2,1})\|_{2, \alpha}^{(\mathfrak{m})} = \|u_1-u_2\|_{2, \alpha}^{(\mathfrak{m})} \lesssim \varrho_0(\tau_0)^{\delta(1+\gamma_-+\nu)}\|\widetilde{a}_{2,1} - \widetilde{a}_{2,2}\|_{0, \kappa_0, \tau_0}.
    \end{equation}
\end{prop}
\begin{proof}
    (\ref{eqn:QuadErrorA2LipMathFrakM}) and (\ref{eqn:L2InnerProdEstQuadErrorA2LipMathFrakM}) follow from Lemmas \ref{lemma:a2LipschitzQuadError1}, \ref{lemma:a2LipschitzQuadError2}, \ref{lemma:a2LipschitzQuadError3}, \ref{lemma:a2LipschitzLinError} and Corollaries \ref{cor:a2LipschitzQuadError1L2}, \ref{cor:a2LipschitzQuadError2L2}, \ref{cor:a2LipschitzQuadError3L2}, \ref{cor:a2LipschitzLinErrorL2}, where we argue as in the proof of Theorem \ref{thm:existenceFixedParam}. Notice first $u_1-u_2$ solves (\ref{eqn:a2LipschitzNonLocal}) and fix some $\delta' \in (0, \mathfrak{m}) \subset (0, -\lambda_2)$. Arguing as in the proof of Lemma \ref{lemma:DeGenC0EstLin}, using the $1$-D Sobolev inequality, (\ref{eqn9.59}) (\ref{eqn:parabolicEnergyEstH1H1}) and (\ref{eqn:L2nonConcentration}), we obtain for all $\tau \leqslant \tau_0$: \begin{equation*}
        \begin{split}
            e^{-\mathfrak{m}\tau}\|(u_1-u_2)(\cdot, \tau)\|_{C^0([s_*, s^*])} & \lesssim e^{-(\mathfrak{m}-\delta')\tau} \left(\int_{-\infty}^{\tau} e^{-2\delta't}\|\Pi(\mathscr{E}_t^1(\widetilde{u}_1) - \mathscr{E}_t^2(\widetilde{u}_2))\|_{L^2(\mu_{h_{\varrho(t)}})}^2\, dt \right) \\
            & \lesssim e^{-(\mathfrak{m} - \delta')\tau} \left(\int_{-\infty}^{\tau} e^{-2\delta't}\|\Pi(E_2^1 - E_2^2)\|_{L^2(\mu_{h_{\varrho(t)}})}^2\, dt \right)  \\
            & \quad + e^{-(\mathfrak{m} - \delta')\tau} \left(\int_{-\infty}^{\tau} e^{-2\delta't}\|\Pi(\mathscr{Q}_t^1(\widetilde{u}_1) - \mathscr{Q}_t^2(\widetilde{u}_2))\|_{L^2(\mu_{h_{\varrho(t)}})}^2\, dt \right).
        \end{split}
    \end{equation*} Using Proposition \ref{prop:UnstableErrorEsts}, we can deduce: \begin{equation*}
        e^{-(\mathfrak{m} - \delta')\tau} \left(\int_{-\infty}^{\tau} e^{-2\delta't}\|\Pi(E_2^1 - E_2^2)\|_{L^2(\mu_{h_{\varrho(t)}})}^2\, dt \right)^{\frac{1}{2}} \lesssim \varrho_0(\tau)^{\delta(3+2\gamma_-)}\|\widetilde{a}_{2,1}-\widetilde{a}_{2,2}\|_{0, \kappa_0, \tau_0}.
    \end{equation*} On the other hand, again arguing as in the proof of Lemmas \ref{lemma:origin} and \ref{lemma:9.27}, we can deduce for any $t \leqslant \tau$: \begin{equation*}
        \begin{split}
            e^{-\mathfrak{m}t}&\|\Pi(\mathscr{Q}_t^1(\widetilde{u}_1) - \mathscr{Q}_t^2(\widetilde{u}_2))\|_{L^2(\mu_{h_{\varrho(t)}})} \lesssim \|\Pi(\mathscr{Q}_t^1(\widetilde{u}_1) - \mathscr{Q}_t^2(\widetilde{u}_2))\|_{0, \alpha, \beta}^{(\mathfrak{m}); (-\infty, \tau]}\\
            & \qquad \qquad \qquad \qquad \qquad \qquad \qquad \quad  + \|\Pi(\mathscr{Q}_t^1(\widetilde{u}_1) - \mathscr{Q}_t^2(\widetilde{u}_2))\|_{0, \alpha, P}^{(\mathfrak{m}); (-\infty, \tau]} +\|\Pi(\mathscr{Q}_t^1(\widetilde{u}_1) - \mathscr{Q}_t^2(\widetilde{u}_2))\|_{0, \alpha, -\gamma_-+\nu}^{(\mathfrak{m}); (-\infty, \tau]} \\
            & \lesssim \varrho_0(\tau)^{\sigma-\varepsilon} \|u_1-u_2\|_{2, \alpha, \beta}^{(\mathfrak{m}); (-\infty, \tau]} + \varrho_0(\tau)^{1+\sigma+\delta(3+\gamma_-)}\|\widetilde{a}_{2,1}-\widetilde{a}_{2,2}\|_{0, \kappa_0, \tau_0} + \varrho_0(\tau)^{1+\gamma_-}\|u_1-u_2\|_{2, \alpha}^{(\mathfrak{m}); (-\infty, \tau]} \\
            & \quad + \varrho_0(\tau)^{1+\gamma_-}\left( \|u_1-u_2\|_{2, \alpha}^{(\mathfrak{m}); (-\infty, \tau]} + \varrho_0(\tau)^{\delta(3+\gamma_-)}\|\widetilde{a}_{2,1}-\widetilde{a}_{2,2}\|_{0, \kappa_0, \tau_0} \right) \\
            & \lesssim \varrho_0(\tau)^{\sigma-\varepsilon}\|u_1-u_2\|_{2, \alpha, \beta}^{(\mathfrak{m})} + \varrho_0(\tau)^{1+\sigma+\delta(3+\gamma_-)}\|\widetilde{a}_{2,1}-\widetilde{a}_{2,2}\|_{0, \kappa_0, \tau_0} + \varrho_0(\tau)^{1+\gamma_-}\|u_1-u_2\|_{2, \alpha}^{(\mathfrak{m})},
        \end{split}
    \end{equation*} which follows from the first part of the statement. Using the first part of the statement, we obtain an improved estimate over the inner region by applying Theorem \ref{thm9.6} and \ref{thm:LInftyNonConcentrationAncientSoln}, i.e. for any $\tau \leqslant \tau_0$: \begin{equation*}
       \begin{split}
           e^{-\mathfrak{m}\tau}&\|(u_1-u_2)(\cdot, \tau)\|_{C^{2, \alpha}_{\beta}([0, 2s_0])}^{HS} \lesssim \|\Pi(\mathscr{E}_{\tau}^1(\widetilde{u}_1) - \mathscr{E}_{\tau}^2(\widetilde{u}_2))\|_{0, \alpha, \beta+2}^{(\mathfrak{m})} + \sup_{\tau \leqslant \tau_0} e^{-\mathfrak{m}\tau}\|(u_1-u_2)(\cdot, \tau)\|_{C^0([s_*, s^*])} \\
           & \lesssim \varrho_0(\tau_0)^{\sigma-\varepsilon}\|u_1-u_2\|_{2, \alpha, \beta}^{(\mathfrak{m})} + \varrho_0(\tau_0)^{1+\sigma}\|\widetilde{a}_{2,1}-\widetilde{a}_{2,2}\|_{0, \kappa_0, \tau_0} + \varrho_0(\tau_0)^{1+\gamma_-}\|u_1-u_2\|_{2, \alpha}^{(\mathfrak{m})},
       \end{split}
    \end{equation*} where we can take the supremum over $\tau \in (-\infty, \tau_0]$ above and rearranging gives us: \begin{equation*}
        \|u_1-u_2\|_{2, \alpha, \beta}^{(\mathfrak{m})} \lesssim \varrho_0(\tau_0)^{1+\sigma}\|\widetilde{a}_{2,1} - \widetilde{a}_{2,2}\|_{0, \kappa_0, \tau_0} + \varrho_0(\tau_0)^{1+\gamma_-}\|u_1-u_2\|_{2, \alpha}^{(\mathfrak{m})}.
    \end{equation*}  By an analogous argument, using the above estimate, by applying the interior-in-spacetime estimates from Theorem \ref{thm9.7} and Proposition \ref{thm:barrierInfty}, we can deduce the following estimate over the outer region, i.e. for all $\tau \leqslant \tau_0$: \begin{equation*}
        \begin{split}
            e^{-\mathfrak{m}\tau} \|(u_1-u_2)(\cdot, \tau)\|_{C^{2, \alpha}_{2-\gamma_-+\nu}([\frac{s_1}{2}, \infty))}^{hom} \lesssim \varrho_0(\tau_0)^{1+\gamma_-}\|u_1-u_2\|_{2, \alpha}^{(\mathfrak{m})} + \varrho_0(\tau_0)^{\delta(1+\gamma_-+\nu)}\|\widetilde{a}_{2,1}-\widetilde{a}_{2,2}\|_{0, \kappa_0, \tau_0}.
        \end{split}
    \end{equation*} Now it remains to check that over the parabolic region, we have for any $\tau \leqslant \tau_0$: \begin{equation*}
        \begin{split}
            e^{-\mathfrak{m}\tau}\|(u_1-u_2)(\cdot, \tau)\|_{C^{2,\alpha}([s_0/2, 3s_1])} & \lesssim \|\Pi(\mathscr{E}_{\tau}^1(\widetilde{u}_1) - \mathscr{E}_{\tau}^2(\widetilde{u}_2))\|_{0, \alpha, P}^{(\mathfrak{m})} + \sup_{\tau \leqslant \tau_0} e^{-\mathfrak{m}\tau}\|(u_1-u_2)(\cdot, \tau)\|_{C^0([s_0/6, 5s_1])} \\
            & \lesssim \|\Pi(\mathscr{E}_{\tau}^1(\widetilde{u}_1) - \mathscr{E}_{\tau}^2(\widetilde{u}_2))\|_{0, \alpha, P}^{(\mathfrak{m})} + \|\Pi(\mathscr{E}_{\tau}^1(\widetilde{u}_1) - \mathscr{E}_{\tau}^2(\widetilde{u}_2))\|_{0, \alpha}^{(\mathfrak{m})} \\
            & \lesssim \varrho_0(\tau_0)^{1+\gamma_-}\|u_1-u_2\|_{2, \alpha}^{(\mathfrak{m})} + e^{-\lambda_2\tau_0}\varrho_0(\tau_0)^{\delta(3+\gamma_-)} \|\widetilde{a}_{2,1} - \widetilde{a}_{2,2}\|_{0, \kappa_0, \tau_0}.
        \end{split}
    \end{equation*} up to picking $\overline{\tau}_0 \ll -1$ smaller, combining the above estimates and rearranging gives us the second part of the statement.
\end{proof}

\subsubsection{Lipschitz estimates in scaling parameter $\varrho$}

Fix an arbitrary decay parameter $a_2 = a_2(\tau)$ satisfying Assumption \ref{asumpn:TimeParameter} throughout. By Theorem \ref{thm:existenceFixedParam}, we obtain a well-defined mapping: \begin{equation*}
    \overline{B}(\varrho_0, r_1) \subset C^1_{\frac{-\lambda_2}{1+\gamma_-}}((-\infty, \tau_0]) \longrightarrow \overline{B}_X(0, R_0) \subset \mathcal{CHS}_{\kappa, \beta, 2-\gamma_-+\nu}^{2, \alpha}([0, \infty) \times (-\infty, \tau_0]),
\end{equation*} which takes $\varrho$ to the fixed point $u = \mathscr{S}[\varrho, a_2](u)$. Fixing constants $\varepsilon, \delta, \sigma \ll 1$ and $\nu \in (0, \gamma_--1)$ as in Theorem \ref{thm:existenceFixedParam}, we shall establish that this induced mapping admits a Lipschitz constant $<1$ up to choosing $\overline{\tau}_0 \ll -1$ sufficiently negative.

Let $\varrho_1 = \varrho_1(\tau), \varrho_2 = \varrho_2(\tau)$ be arbitrary scaling parameters such that Assumption \ref{asumpn:TimeParameter} is satisfied. By Theorem \ref{thm:existenceFixedParam}, there exists some $\overline{\tau}_0 \ll -1$ small such that for any fixed $\tau_0 \leqslant \overline{\tau}_0$, we find $u_i = \mathscr{S}[\varrho, a_2](u_i) \in \mathcal{CHS}_{\kappa, \beta, 2-\gamma_-+\nu}^{2, \alpha}([0, \infty) \times (-\infty, \tau_0])$ corresponding to the fixed points of the solution operators $\mathscr{S}[\varrho_i, a_2]$ such that: \begin{equation*}
    \left(\frac{\partial}{\partial \tau} - \mathscr{L}_{h_{\varrho_i(\tau)}}\right)u_i = \Pi_{>0}^{\varrho_i}\mathscr{E}_{\tau}^{\varrho_i, a_2}(\widetilde{u}_i) - C_{\varrho_i(\tau)}(u_i) \quad \text{ on }\,\, (0, \infty) \times (-\infty, \tau_0),
\end{equation*} where $\widetilde{u}_i(\cdot, \tau) = \Phi_2^{\varrho_i, a_2} + u_i(\cdot, \tau) = a_2(\tau)\eta_i\phi_{2, \varrho_i(\tau)} + (1-\eta_i)e^{-\lambda_2\tau}\overline{\varphi}_2 + u_i(\cdot, \tau)$ and $\eta_i = \eta_{\varrho_i(\tau)^{-\delta}}$. By linearity, we have: \begin{equation}\label{eqn:FullLinearEqnFixedA2}
    \left(\frac{\partial}{\partial \tau} - \mathscr{L}_{h_{\varrho_1(\tau)}} \right)(u_1-u_2) = \left(\Pi_{>0}^{\varrho_1}\mathscr{E}_{\tau}^{\varrho_1, a_2}(\widetilde{u}_1) - \Pi_{>0}^{\varrho_2}\mathscr{E}_{\tau}^{\varrho_2, a_2}(\widetilde{u}_2) \right) - \left(\mathscr{L}_{h_{\varrho_2(\tau)}} - \mathscr{L}_{h_{\varrho_1(\tau)}}\right)u_2 - \left(C_{\varrho_1(\tau)}(u_1) - C_{\varrho_2(\tau)}(u_2)\right).
\end{equation} 


We will first need the following technical lemma, which allows us to work with a fixed, uniformly comparable reference scale of HS leaves. Later, we shall use this to establish Lipschitz estimates in varying the scaling parameters.

\begin{lemma}[Comparability of weights over inner region]\label{lemma:comparableWeightsInner}
    Let $s_0 > 0$, $\varrho \in C^1_{\frac{-\lambda_2}{1+\gamma_-}}((-\infty, \tau_0])$ such that $\varrho(\tau) \sim \varrho_0(\tau)$ uniformly in $\tau \leqslant \tau_0$. Then up to picking smaller $\tau_0 \ll -1$, we can find some uniform constants $0< c \leqslant C < \infty$ such that: \begin{equation}
        c(\varrho_0(\tau) + s) \leqslant \varrho_1(\tau) + s \leqslant C(\varrho_0(\tau)+s) \quad \text{ for all }\,\, s \in[0, 2s_0].
    \end{equation}
\end{lemma}
\begin{proof}
    This follows from some straight-forward computation. By construction, we can find $0<c_1<c_2$ with $\frac{\varrho(\tau)}{\varrho_0(\tau)} \in [c_1, c_2]$ for all $\tau \leqslant \tau_0$. Thus we can deduce for all $s \geqslant 0$ and $\tau \leqslant \tau_0$: \begin{equation*}
        \min\{1, c_1\}\leqslant \frac{c_1\varrho_0(\tau)+s}{\varrho_0(\tau)+s} \leqslant \frac{\varrho(\tau)+s}{\varrho_0(\tau) + s} \leqslant \frac{c_2\varrho_0(\tau)}{\varrho_0(\tau)+s} + \frac{s}{\varrho_0(\tau)+s} \leqslant c_2+1. \qedhere
    \end{equation*} 
\end{proof}

\begin{lemma}\label{lemma:BasisScalingContraction}
    Let $\varrho_1, \varrho_2$ satisfy Assumption \ref{asumpn:TimeParameter}. Then we have for all $j = 0,1,2$ and $(s,\tau) \in [0, \infty) \times (-\infty, \tau_0]$: \begin{equation}\label{eqn:RhoLipschitzEstBasis}
        \begin{split}
            |h_{\varrho_1(\tau)}^{(j)}(s) - h_{\varrho_2(\tau)}^{(j)}(s)| & \lesssim_{p,q,j, r_1} \varrho_0(\tau)^{1+\gamma_-}(\varrho_0(\tau)+s)^{-(j+\gamma_-)}\|\varrho_1-\varrho_2\|_{0, \frac{-\lambda_2}{1+\gamma_-}, \tau_0};\\
            |\phi_{1, \varrho_1(\tau)}^{(j)}(s) - \phi_{1, \varrho_2(\tau)}^{(j)}(s)| & \lesssim_{p,q,j,r_1} \varrho_0(\tau)(\varrho_0(\tau)+s)^{-(\gamma_-+1+j)} \|\varrho_1 - \varrho_2\|_{0, \frac{-\lambda_2}{1+\gamma_-}, \tau_0};\\
            |\phi_{2, \varrho_1(\tau)}^{(j)}(s) - \phi_{2, \varrho_2(\tau)}^{(j)}(s)| & \lesssim_{p,q,j, s_2, r_1, R} \varrho_0(\tau)^2s^{2-j}(\varrho_0(\tau) + s)^{-(2+\gamma_-)} \|\varrho_1 - \varrho_2\|_{0, \frac{-\lambda_2}{1+\gamma_-}, \tau_0};\\
            |\eta_1^{(j)}(s) - \eta_2^{(j)}(s)| & \lesssim_{\|\eta\|_{C^3}, j, \delta, r_1} \|\varrho_1-\varrho_2\|_{0, \frac{-\lambda_2}{1+\gamma_-}, \tau_0}.
        \end{split}
    \end{equation} In particular, there exists $C = C(p,q,s_2, \delta, r_1, R, j, \|\eta\|_{C^3}) \in (0, \infty)$ where for all $j = 0,1,2$ and $(s,\tau) \in [0, \infty) \times (-\infty, \tau_0]$: \begin{equation}\label{eqn:Phi2RhoLipschitzEst}
        |\partial_s^j\Phi_2^{\varrho_1, a_2}(s, \tau) - \partial_s^j\Phi_2^{\varrho_2, a_2}(s, \tau)| \leqslant Ce^{-\lambda_2\tau}\left(\frac{\varrho_0(\tau)^2s^{2-j}}{(\varrho_0(\tau)+s)^{\gamma_-}}\chi_{s \lesssim \varrho_0(\tau)^{-\delta}} + s^{2-\gamma_--j}\chi_{s \sim \varrho_0(\tau)^{-\delta}} \right)\|\varrho_1-\varrho_2\|_{0, \frac{-\lambda_2}{1+\gamma_-}, \tau_0}
    \end{equation}
\end{lemma}
\begin{proof}
    In order to derive (\ref{eqn:RhoLipschitzEstBasis}), it suffices to estimate the $\varrho$-derivatives of $h_{\varrho}^{(j)}, \phi_{1,\varrho}^{(j)}, \phi_{2, \varrho}^{(j)}, \eta_{\varrho^{-\delta}}^{(j)}$ by the mean value theorem. The estimate for $\varrho$-derivatives of $h_{\varrho}^{(j)}$ and follows from an analogous computation as in (\ref{eqn5.20}). Using $s \sim_{r_2} \varrho^{-\delta}$ for all $s \in \operatorname{supp} \eta_{\varrho^{-\delta}}^{(j+1)}$, we can easily deduce: \begin{equation*}
        \left|\frac{\partial}{\partial \varrho}\left(\eta_{\varrho^{-\delta}}^{(j)}(s)\right)\right| = \frac{1}{\varrho}\left|j\delta\eta_{\varrho^{-\delta}}^{(j)}(s) + \delta s \eta_{\varrho^{-\delta}}^{(j+1)}(s)\right| \lesssim_{\|\eta\|_{C^3}, j, \delta} \varrho^{-1}.
    \end{equation*} Furthermore, for each $j = 0,1,2$, we can compute using Lemma \ref{psi11boundGlobal} and Remark \ref{rmk:globalC3psi11}: \begin{equation*}
        \begin{split}
            \frac{\partial}{\partial \varrho}\left(\phi_{1, \varrho}^{(j)}(s)\right) 
            & = \frac{C_1}{C_h(1+\gamma_-)}\frac{-1}{\varrho^{j+1+\gamma_-}}\left((\gamma_-+j)\psi_{0,1}^{(j)}\left(\frac{s}{\varrho}\right) + \frac{s}{\varrho}\psi_{0,1}^{(j+1)}\left(\frac{s}{\varrho}\right)\right) =: \frac{C_1}{C_h(1+\gamma_-)}\frac{-1}{\varrho^{j+1+\gamma_-}}\mathcal{F}_{1,j}\left(\frac{s}{\varrho}\right); \\
            \frac{\partial}{\partial \varrho}\left(\phi_{2,\varrho}^{(j)}(s)\right) & = \frac{-C_{2,2}}{C_{1,1}}\varrho^{1-j-\gamma_-}\left((2-j-\gamma_-)\psi_{1,1}^{(j)}\left(\frac{s}{\varrho}\right) + \frac{s}{\varrho}\psi_{1,1}^{(j+1)}\left(\frac{s}{\varrho}\right)\right) =: \frac{-C_{2,2}}{C_{1,1}}\varrho^{1-j-\gamma_-}\mathcal{F}_{2,j}\left(\frac{s}{\varrho}\right).
        \end{split}
    \end{equation*}
    \begin{claim}
        For all $s \in [0, \infty)$ and $j = 0,1,2$, we have $|\mathcal{F}_{1,j}(s)| \lesssim (1+s)^{-(1+j+\gamma_-)}$ and $|\mathcal{F}_{2,j}(s)| \lesssim s^{2-j}(1+s)^{-(2+\gamma_-)}$.
    \end{claim}
    \begin{proof}[Proof of claim]
        Notice first that, using the expansion of $\psi_{0,1}, \psi_{1,1}$ near the origin, we have: \begin{equation*}
            \begin{dcases*}
                |F_{1,j}(s)| \lesssim |\psi_{0,1}^{(j)}(s)| + s|\psi_{0,1}^{j+1}(s)| \lesssim s^j = \mathcal{O}(1); \\
                |F_{2,j}(s)| \lesssim |\psi_{1,1}^{(j)}(s)| + s|\psi_{1,1}^{(j+1)}(s)| \lesssim s^{2-j};
            \end{dcases*} \quad \text{ near }\,\, s = 0.
        \end{equation*} On the other hand, we can deduce using the asymptotic expansion of $\psi_{0,1}, \psi_{1,1}$ near infinity: \begin{equation*}
            \begin{split}
                F_{1,j}(s) & = (\gamma_-+j)\left(C_h\frac{d^j}{ds^j}(s^{-\gamma_-}) + \mathcal{O}(s^{-(1+j+\gamma_-)})\right) + s\left(C_h\frac{d^{j+1}}{ds^{j+1}}(s^{-\gamma_-}) + \mathcal{O}(s^{-(j+1+\gamma_-)})\right) = \mathcal{O}(s^{-(j+1+\gamma_-)})\\
                F_{2,j}(s) & = (2-\gamma_--j)\left(C_{1,1}\frac{d^j}{ds^j}(s^{2-\gamma_-}) + \mathcal{O}(s^{-(\gamma_-+j)})\right) + s\left(\frac{d^{j+1}}{ds^{j+1}}(s^{2-\gamma_-}) + \mathcal{O}(s^{-(j+1+\gamma_-)})\right) = \mathcal{O}(s^{-(j+\gamma_-)}).
            \end{split}
        \end{equation*} Now the claim follows from an interpolation argument similar to Claim \ref{claim7.1}.
    \end{proof} Scaling the global estimates from the above claim gives us the Lipschitz-in-$\varrho$ estimates for $\phi_{i, \varrho_j(\tau)}$.
    It remains to derive a Lipschitz estimate in the scaling parameter between the approximate growing modes $\Phi_2^{\varrho,a_2}$ as follows: \begin{equation}
        \begin{split}
            |\Phi_2^{\varrho_1, a_2}(s, \tau) - \Phi_2^{\varrho_2, a_2}(s, \tau)| & \lesssim a_2(\tau)\chi_{s \lesssim \varrho_0(\tau)^{-\delta}}|\phi_{2, \varrho_1(\tau)}(s) - \phi_{2,\varrho_2(\tau)}(s)| + e^{-\lambda_2\tau}s^{2-\gamma_-}|\eta_1(s) - \eta_2(s)| \\
            & \lesssim e^{-\lambda_2\tau}\left(\frac{\varrho_0(\tau)^2s^2}{(\varrho_0(\tau)+s)^{\gamma_-}}\chi_{s \lesssim \varrho_0(\tau)^{-\delta}} + s^{2-\gamma_-}\chi_{s \sim \varrho_0(\tau)^{-\delta}} \right)\|\varrho_1-\varrho_2\|_{0, \frac{-\lambda_2}{1+\gamma_-}, \tau_0}; \\ 
            |\partial_s\Phi_2^{\varrho_1, a_2}(s, \tau) - \partial_s\Phi_2^{\varrho_2, a_2}(s, \tau)| & \lesssim a_2(\tau)\chi_{s \lesssim \varrho_0(\tau)^{-\delta}}|\phi_{2, \varrho_1(\tau)}'(s) - \phi_{2,\varrho_2(\tau)}'(s)| + e^{-\lambda_2\tau}s^{1-\gamma_-}|\eta_1(s) - \eta_2(s)| \\
            & \qquad + \frac{\chi_{s \sim \varrho_0(\tau)^{-\delta}}}{\varrho_0(\tau)^{-\delta}}a_2(\tau)|\phi_{2, \varrho_1(\tau)}(s) - \phi_{2, \varrho_2(\tau)}(s)| + \frac{e^{-\lambda_2\tau}s^{2-\gamma_-}}{\varrho_0(\tau)^{-\delta}}|\eta_1'(s) - \eta_2'(s)| \\
            & \lesssim e^{-\lambda_2\tau}\left(\frac{\varrho_0(\tau)^2s}{(\varrho_0(\tau)+s)^{\gamma_-}}\chi_{s \lesssim \varrho_0(\tau)^{-\delta}} + s^{1-\gamma_-} \chi_{s \sim \varrho_0(\tau)^{-\delta}} \right)\|\varrho_1 - \varrho_2\|_{0, \frac{-\lambda_2}{1+\gamma_-}, \tau_0}; \\
            |\partial_s^2\Phi_2^{\varrho_1, a_2}(s, \tau) - \partial_s^2\Phi_2^{\varrho_2, a_2}(s, \tau)| & \lesssim a_2(\tau)\chi_{s \lesssim \varrho_0(\tau)^{-\delta}}|\phi_{2, \varrho_1(\tau)}''(s) - \phi_{2,\varrho_2(\tau)}''(s)| + e^{-\lambda_2\tau}s^{-\gamma_-}|\eta_1(s) - \eta_2(s)| \\
            & \qquad + \frac{\chi_{s \sim \varrho_0(\tau)^{-\delta}}}{\varrho_0(\tau)^{-\delta}}a_2(\tau)\left(|\phi_{2, \varrho_1(\tau)}'(s) - \phi_{2, \varrho_2(\tau)}'(s)| + \frac{|\phi_{2, \varrho_1(\tau)}(s) - \phi_{2, \varrho_2(\tau)}(s)|}{\varrho_0(\tau)^{-\delta}}\right) \\
            & \qquad + \frac{\chi_{s \sim \varrho_0(\tau)^{-\delta}}}{\varrho_0(\tau)^{-\delta}}e^{-\lambda_2\tau}\left(s^{1-\gamma_-}|\eta_1'(s) - \eta_2'(s)| + \frac{s^{2-\gamma_-}}{\varrho_0(\tau)^{\delta}}|\eta_1(s) - \eta_2(s)|\right) \\
            & \lesssim e^{-\lambda_2\tau}\left(\frac{\varrho_0(\tau)^2s}{(\varrho_0(\tau)+s)^{\gamma_-}}\chi_{s \lesssim \varrho_0(\tau)^{-\delta}} + s^{1-\gamma_-} \chi_{s \sim \varrho_0(\tau)^{-\delta}} \right)\|\varrho_1 - \varrho_2\|_{0, \frac{-\lambda_2}{1+\gamma_-}, \tau_0};
        \end{split}
    \end{equation} which follows from the estimates in the first part. Note the implicit constants above depend on $p,q,s_2, R, \delta, j, r_1$ and $\|\eta\|_{C^3}$.
\end{proof}

\begin{lemma}\label{lemma:BasisScalingContractionL2}
    Let $\varrho_1, \varrho_2$ satisfy Assumption \ref{asumpn:TimeParameter} for some $r_1>0$. Then we have for all $\tau \leqslant \tau_0$: \begin{equation}
        \begin{split}
            |\langle \phi_{1, \varrho_1(\tau)} - \phi_{1, \varrho_2(\tau)}, \varphi_i \rangle_{L^2(\mu_f)}| & \lesssim_{p,q,r_1} \varrho_0(\tau)\|\varrho_1-\varrho_2 \|_{0, \frac{-\lambda_2}{1+\gamma_-}, \tau_0}\\
            |\langle \phi_{2, \varrho_1(\tau)} - \phi_{2, \varrho_2(\tau)}, \varphi_i \rangle_{L^2(\mu_f)}| & \lesssim_{p,q,r_1} \varrho_0(\tau)^2\|\varrho_1-\varrho_2\|_{0, \frac{-\lambda_2}{1+\gamma_-}, \tau_0}.
        \end{split}
    \end{equation} In particular, denoting by $\eta_i = \eta_{\varrho_i(\tau)^{-\delta}} = \eta(\varrho_i(\tau)^{\delta}\cdot)$, we have for all $\tau \leqslant \tau_0$: \begin{equation}
        |\langle \eta_1\phi_{2, \varrho_1(\tau)} - \eta_2\phi_{2, \varrho_2(\tau)}, \varphi_i \rangle_{L^2(\mu_f)}| \lesssim_{p,q,\delta, r_1} \varrho_0(\tau)^2\|\varrho_1 - \varrho_2\|_{0, \frac{-\lambda_2}{1+\gamma_-}, \tau_0}.
    \end{equation}
\end{lemma}
\begin{proof}
    From the above lemma, we can deduce $L^2(\mu_f)$ estimates on the difference between $\varphi_i$-smoothings at different scales: \begin{equation*}
       \begin{split}
           \int |\phi_{1, \varrho_1(\tau)} - \phi_{1, \varrho_2(\tau)}|^2\, d\mu_f & \lesssim_{p,q,r_1} \left(\int (\varrho_0(\tau)+s)^{-2\gamma_-}\, d\mu_f \right) \varrho_0(\tau)\|\varrho_1-\varrho_2\|_{0, \frac{-\lambda_2}{1+\gamma_-}, \tau_0}^2 \\
           & \lesssim_{p,q} \varrho_0(\tau)^2\|\varphi_1\|_{L^2(\mu_f)}^2\|\varrho_1-\varrho_2\|_{0, \frac{-\lambda_2}{1+\gamma_-}, \tau_0}^2 = \varrho_0(\tau)^2\|\varrho_1-\varrho_2\|_{0, \frac{-\lambda_2}{1+\gamma_-}, \tau_0}^2; \\
           \int |\phi_{2, \varrho_1(\tau)} - \phi_{2, \varrho_2(\tau)}|^2\, d\mu_f & \lesssim_{p,q,r_1} \left( \int (\varrho_0(\tau)^4s^2(\varrho_0(\tau)+s)^{-\gamma_-})^2 d\mu_f \right) \|\varrho_1-\varrho_2\|_{0, \frac{-\lambda_2}{1+\gamma_-}, \tau_0}^2 \lesssim_{p,q} \varrho_0(\tau)^4\|\varrho_1-\varrho_2\|_{0, \frac{-\lambda_2}{1+\gamma_-}, \tau_0}^2; 
       \end{split}
    \end{equation*} which gives us the first part of the lemma by the Cauchy-Schwarz inequality. Now notice: \begin{equation*}
        \begin{split}
            |\langle \eta_1\phi_{2, \varrho_1(\tau)} - \eta_2\phi_{2, \varrho_2(\tau)}, \varphi_i \rangle_{L^2(\mu_f)}| & \leqslant \int \eta_1|\phi_{2, \varrho_1(\tau)} - \phi_{2, \varrho_2(\tau)}||\varphi_i|\, d\mu_f + \int |\eta_1 - \eta_2||\phi_{2, \varrho_2(\tau)}||\varphi_i|\, d\mu_f \\
            & \lesssim_{p,q,r_1} \int \frac{\varrho_0(\tau)^2s^2}{(\varrho_0(\tau)+s)^{\gamma_-}}\|\varrho_1-\varrho_2\|_{0, \frac{-\lambda_2}{1+\gamma_-}, \tau_0}s^{-\gamma_-}\, d\mu_f \\
            & \qquad \quad + \|\varrho_1-\varrho_2\|_{0, \frac{-\lambda_2}{1+\gamma_-}, \tau_0} \int \chi_{s \sim \varrho_0(\tau)^{-\delta}} \frac{s^{2-\gamma_-}}{(\varrho_0(\tau) + s)^{\gamma_-}}(1+s^2)\, d\mu_f \\
            & \lesssim_{p,q,k} (\varrho_0(\tau)^2 + \mathcal{O}(\varrho_0^{\delta k}(\tau)))\|\varrho_1-\varrho_2\|_{0, \frac{-\lambda_2}{1+\gamma_-}, \tau_0} \quad \text{ for all }\,\, k \in \mathbb{N},
        \end{split}
    \end{equation*} where it suffices to pick $k = k(\delta) = k(p,q) \gg 1$ large with $\delta k \geqslant 2$.
\end{proof}

\begin{lemma}\label{lemma:LinearDiffContractions}
    Let $\varrho_1, \varrho_2$ satisfy Assumption \ref{asumpn:TimeParameter} for some $r_1>0$ and $u \in \overline{B}_X(0, R_0)$. Then: \begin{equation}
        \begin{split}
            e^{-\mathfrak{m}\tau}\|(\mathscr{L}_{h_{\varrho_2(\tau)}}-\mathscr{L}_{h_{\varrho_1(\tau)}})u\|_{C^{0, \alpha}_{\beta+2}([0, 2s_0])}^{HS} & \lesssim_{p,q,r_2} \varrho_0(\tau)^{\sigma+2\delta}\|u\|_{2, \alpha, \beta}^{(\kappa)}\|\varrho_1-\varrho_2\|_{0, \frac{-\lambda_2}{1+\gamma_-}, \tau_0}; \\
            e^{-\mathfrak{m}\tau}\|(\mathscr{L}_{h_{\varrho_2(\tau)}}-\mathscr{L}_{h_{\varrho_1(\tau)}})u\|_{C^{0, \alpha}([s_0, 2s_1])} & \lesssim_{p,q,s_2} \varrho_0(\tau)^{2\delta}e^{\kappa\tau}\|u\|_{2, \alpha, P}^{(\kappa)}\|\varrho_1-\varrho_2\|_{0, \frac{-\lambda_2}{1+\gamma_-}, \tau_0} ; \\
            e^{-\mathfrak{m}\tau}\|(\mathscr{L}_{h_{\varrho_2(\tau)}}-\mathscr{L}_{h_{\varrho_1(\tau)}})u\|_{C^{0, \alpha}_{-\gamma_-+\nu}([s_1, \infty))}^{hom} & \lesssim_{p,q,s_2} \varrho_0(\tau)^{2\delta}e^{\kappa\tau}\|u\|_{2, \alpha, 2-\gamma_-+\nu}^{(\kappa)}\|\varrho_1-\varrho_2\|_{0, \frac{-\lambda_2}{1+\gamma_-}, \tau_0}.
        \end{split}
    \end{equation} Moreover, we have the following inner product estimates for $i = 1,2$: \begin{equation}
        e^{-\mathfrak{m}\tau}|\langle (\mathscr{L}_{h_{\varrho_1(\tau)}} - \mathscr{L}_{h_{\varrho_2(\tau)}})u, \varphi_i \rangle_{L^2(\mu_f)}| \lesssim\varrho_0(\tau)^{2\delta}e^{\kappa\tau}\|u\|_{2, \alpha}^{(\kappa)}\|\varrho_1 - \varrho_2\|_{0,\frac{-\lambda_2}{1+\gamma_-}, \tau_0}.
    \end{equation}
\end{lemma}
\begin{proof}
    Notice first via a straight-forward computation similar to in Section \ref{section7.3}, we obtain: \begin{equation*}
        \begin{split}
            |(\mathscr{L}_{h_{\varrho_1(\tau)}} - &\mathscr{L}_{h_{\varrho_2(\tau)}})u| \leqslant \left|\frac{1}{1+(h_{\varrho_1(\tau)}')^2} - \frac{1}{1+(h_{\varrho_2(\tau)}')^2} \right||u''| + \left| \frac{-2h_{\varrho_1(\tau)}''h_{\varrho_1(\tau)}'}{(1+(h_{\varrho_1(\tau)}')^2)^2} - \frac{-2h_{\varrho_2(\tau)}''h_{\varrho_2(\tau)}'}{(1+(h_{\varrho_2(\tau)}')^2)^2} \right||u'| \\
            & \qquad \qquad \quad +\left|\frac{s+h_{\varrho_2(\tau)}'h_{\varrho_2(\tau)}}{2(1+(h_{\varrho_2(\tau)})^2)} - \frac{s+h_{\varrho_1(\tau)}'h_{\varrho_1(\tau)}}{2(1+(h_{\varrho_1(\tau)}')^2)}\right||u'| + \left|\frac{q-1}{h_{\varrho_1(\tau)}^2} - \frac{q-1}{h_{\varrho_2(\tau)}^2}\right||u| \\
            & \leqslant C(p,q,r_2)\left( |h_{\varrho_1(\tau)}'-h_{\varrho_2(\tau)}'||u''| + \left(|h_{\varrho_1(\tau)}'' - h_{\varrho_2(\tau)}''| + |h_{\varrho_1(\tau)} - h_{\varrho_2(\tau)}|\right)|u'| + \frac{|h_{\varrho_1(\tau)} - h_{\varrho_2(\tau)}|}{(\varrho_0(\tau)+s)^3}|u| \right),
        \end{split}
    \end{equation*} which follows from using the uniform-in-$\varrho$ bound on $h_{\varrho}'$ and the fact that $\varrho_i(\tau) \sim_{r_2} \varrho_0(\tau)$ uniformly for all $\tau \leqslant \tau_0$. Given Lemma \ref{lemma:BasisScalingContraction}, it remains to proceed as in the proof of Lemma \ref{lemma:QuadErrorLipschitz1} and Corollary \ref{cor:L2LinearErrorLipschitz} to get the required estimates. 
\end{proof}

\begin{lemma}\label{lemma:OGCorrectionLipEst}
    Let $\varrho_1, \varrho_2$ satisfy Assumption \ref{asumpn:TimeParameter} and $u_1, u_2 \in \overline{B}_X(0, R_0)$. Then we have: \begin{equation}
        \begin{split}
            e^{-\mathfrak{m}\tau}\|C_{\varrho_1(\tau)}(u_1) - C_{\varrho_2(\tau)}(u_2)\|_{C^{0, \alpha}_{\beta+2}([0, 2s_0])}^{HS} & \lesssim \varrho_1(\tau)\left(\|u_1-u_2\|_{2, \alpha}^{(\mathfrak{m})} + \|u_2\|_{2, \alpha}^{(\kappa)}\|\varrho_1-\varrho_2\|_{0, \frac{-\lambda_2}{1+\gamma_-}, \tau_0} \right); \\
            e^{-\mathfrak{m}\tau}\|C_{\varrho_1(\tau)}(u_1) - C_{\varrho_2(\tau)}(u_2)\|_{C^{0, \alpha}([s_0, 2s_1])} & \lesssim \varrho_1(\tau)\left(\|u_1-u_2\|_{2, \alpha}^{(\mathfrak{m})} + \|u_2\|_{2, \alpha}^{(\kappa)}\|\varrho_1-\varrho_2\|_{0, \frac{-\lambda_2}{1+\gamma_-}, \tau_0} \right); \\
            e^{-\mathfrak{m}\tau}\|C_{\varrho_1(\tau)}(u_1) - C_{\varrho_2(\tau)}(u_2)\|_{C^{0, \alpha}_{-\gamma_-+\nu}([s_1, \infty))}^{hom} & \lesssim \varrho_0(\tau)^{1-\delta(2-\nu)}\left(\|u_1-u_2\|_{2, \alpha}^{(\mathfrak{m})} +  \|u_2\|_{2, \alpha}^{(\kappa)} \|\varrho_1-\varrho_2\|_{0, \frac{-\lambda_2}{1+\gamma_-}, \tau_0} \right).
        \end{split}
    \end{equation}
\end{lemma}
\begin{proof}
    Notice first we have: \begin{equation*}
        |C_{\varrho_1(\tau)}(u_1) - C_{\varrho_2(\tau)}(u_2)| \leqslant |C_{\varrho_1(\tau)}(u_1-u_2)| + |C_{\varrho_1(\tau)}(u_2) - C_{\varrho_2(\tau)}(u_2)|.
    \end{equation*} Now by Corollary \ref{cor:OGCorrectionSchauderEst}, or more precisely the proof of which, we can deduce for all $\tau \leqslant \tau_0$: \begin{equation*}
        \begin{split}
            e^{-\mathfrak{m}\tau}\|C_{\varrho_1(\tau)}(u_1-u_2)\|_{0, \alpha, \beta+2} & \lesssim_{p,q,s_0} \varrho_1(\tau)\|u_1-u_2\|_{2, \alpha}^{(\mathfrak{m})}; \\
            e^{-\mathfrak{m}\tau}\|C_{\varrho_1(\tau)}(u_1-u_2)\|_{0, \alpha, P} & \lesssim_{p,q,s_0, s_1} \varrho_1(\tau)\|u_1-u_2\|_{2, \alpha}^{(\mathfrak{m}))}; \\
            e^{-\mathfrak{m}\tau}\|C_{\varrho_1(\tau)}(u_1-u_2)\|_{0, \alpha, -\gamma_-+\nu} & \lesssim_{p,q,s_0,s_1,s_2, R} \varrho_1(\tau)^{1-\delta(2-\nu)}\|u_1-u_2\|_{2, \alpha}^{(\mathfrak{m})}.
        \end{split}
    \end{equation*} The difference between orthogonality correction of $u_2$ at different scales $\varrho_i(\tau)$ can be estimated as follows: \begin{equation*}
        \begin{split}
            |C_{\varrho_1(\tau)}(u_2)-C_{\varrho_2(\tau)}(u_2)| & \leqslant |d_1^{\varrho_1}(u_2, \tau)||\phi_{1,\varrho_1(\tau)} - \phi_{1, \varrho_2(\tau)}| + |d_1^{\varrho_1}(u_2, \tau) - d_1^{\varrho_2}(u_2, \tau)||\phi_{1, \varrho_2(\tau)}| \\
            & \qquad \quad + |d_2^{\varrho_1}(u_2, \tau)||\eta_1\phi_{2, \varrho_1(\tau)} - \eta_2\phi_{2,\varrho_2(\tau)}| + |d_2^{\varrho_1}(u_2, \tau) - d_2^{\varrho_2}(u_2, \tau)||\eta_2\phi_{2, \varrho_2(\tau)}|,
        \end{split}
    \end{equation*} where we can use Lemma \ref{lemma:BasisScalingContraction} and an analogous argument as in the proof of (\ref{eqn9.24}) with Lemma \ref{lemma:9.27} to deduce:\begin{equation*}
        \begin{split}
            e^{-\mathfrak{m}\tau}&\sqrt{\varrho_0(\tau)^2+s^2}^{\beta+2}\left(|d_1^{\varrho_1}(u_2, \tau)||\phi_{1,\varrho_1(\tau)} - \phi_{1, \varrho_2(\tau)}| + |d_2^{\varrho_1}(u_2, \tau)||\eta_1\phi_{2, \varrho_1(\tau)} - \eta_2\phi_{2,\varrho_2(\tau)}|\right) \\
            & \qquad \lesssim \varrho_1(\tau)e^{(\kappa-\mathfrak{m})\tau}\|u_2\|_{2, \alpha}^{(\kappa)} (\varrho_0(\tau)+s)^{\beta+2}\left(\frac{\varrho_0(\tau)}{(\varrho_0(\tau)+s)^{\gamma_-+1}} + \frac{\varrho_0(\tau)^2s^2}{(\varrho_0(\tau)+s)^{2+\gamma_-}}\right)\|\varrho_1-\varrho_2\|_{0, \frac{-\lambda_2}{1+\gamma_-}, \tau_0} \\
            & \qquad \lesssim \varrho_0(\tau)^{2+\sigma+2\delta}\|u_2\|_{2, \alpha}^{(\kappa)}\|\varrho_1-\varrho_2\|_{0, \frac{-\lambda_2}{1+\gamma_-}, \tau_0} \quad \text{ for }\,\, s \in [0, 2s_0]; \\
            e^{-\mathfrak{m}\tau}&\left(|d_1^{\varrho_1}(u_2, \tau)||\phi_{1,\varrho_1(\tau)} - \phi_{1, \varrho_2(\tau)}| + |d_2^{\varrho_1}(u_2, \tau)||\eta_1\phi_{2, \varrho_1(\tau)} - \eta_2\phi_{2,\varrho_2(\tau)}|\right) \\
            & \qquad \lesssim \varrho_0(\tau)^{1+\sigma+2\delta}\|u_2\|_{2, \alpha}^{(\kappa)}(\varrho_0(\tau) + \varrho_0^2(\tau))\|\varrho_1-\varrho_2\|_{0, \frac{-\lambda_2}{1+\gamma_-}, \tau_0} \quad \text{ for }\,\, s \in [s_0, 2s_1]; \\
            e^{-\mathfrak{m}\tau}&s^{\gamma_--\nu}\left(|d_1^{\varrho_1}(u_2, \tau)||\phi_{1,\varrho_1(\tau)} - \phi_{1, \varrho_2(\tau)}| + |d_2^{\varrho_1}(u_2, \tau)||\eta_1\phi_{2, \varrho_1(\tau)} - \eta_2\phi_{2,\varrho_2(\tau)}|\right) \\
            & \quad \lesssim \varrho_1(\tau)e^{(\kappa-\mathfrak{m})\tau}\|u_2\|_{2, \alpha}^{(\kappa)}s^{\gamma_--\nu}\left(\frac{\varrho_0(\tau)}{(\varrho_0(\tau)+s)^{\gamma_-+1}} + \frac{\chi_{s \lesssim \varrho_0(\tau)^{-\delta}}\varrho_0^2(\tau)s^2}{(\varrho_0(\tau)+s)^{\gamma_-+2}} + \frac{\chi_{s \sim \varrho_0(\tau)^{-\delta}}s^2}{(\varrho_0(\tau)+s)^{\gamma_-}}\right)\|\varrho_1-\varrho_2\|_{0, \frac{-\lambda_2}{1+\gamma_-}, \tau_0} \\
            & \quad \lesssim \varrho_0(\tau)^{1+2\delta}\|u_2\|_{2, \alpha}^{(\kappa)}s^{2-\nu}\chi_{s \sim \varrho_0(\tau)^{-\delta}}\|\varrho_1-\varrho_2\|_{0, \frac{-\lambda_2}{1+\gamma_-}} \lesssim \varrho_0(\tau)^{1+\delta\nu}\|u_2\|_{2, \alpha}^{(\kappa)}\|\varrho_1-\varrho_2\|_{0, \frac{-\lambda_2}{1+\gamma_-}} \quad \text{ for }\,\, s \in [s_1, \infty).
        \end{split}
    \end{equation*} Now via a straight-forward but tedious computation, we can deduce: \begin{equation*}
        \begin{split}
            |d_1^{\varrho_1}(u_2, \tau) - d_1^{\varrho_2}(u_2, \tau)| & \lesssim \sum_{i,j=1,2}\frac{1}{D^{\varrho_1}(\tau)}|\langle \eta_1\phi_{2, \varrho_1(\tau)}-\eta_2\phi_{2, \varrho_2(\tau)}, \varphi_i \rangle||\langle (\mathscr{L}_{h_{\varrho_1(\tau)}} - \mathscr{L}_f)u_2, \varphi_j \rangle_{L^2(\mu_f)}| \\
            & \qquad \quad + \sum_{i,j,k=1,2}\frac{1}{D^{\varrho_1}(\tau)}|\langle \eta_i\phi_{2, \varrho_i(\tau)}, \varphi_j \rangle||\langle (\mathscr{L}_{h_{\varrho_1(\tau)}} - \mathscr{L}_{h_{\varrho_2(\tau)}})u_2, \varphi_k \rangle_{L^2(\mu_f)}| \\
            & \qquad \quad + \sum_{i=1,2} \left|\frac{1}{D^{\varrho_1}(\tau)} - \frac{1}{D^{\varrho_2}(\tau)}\right||\langle (\mathscr{L}_{h_{\varrho_2(\tau)}} - \mathscr{L}_f)u_2, \varphi_i \rangle_{L^2(\mu_f)}| \\
            \lesssim \varrho_1(\tau)&e^{\kappa\tau}\|u_2\|_{2, \alpha}^{(\kappa)} \|\varrho_1-\varrho_2\|_{0, \frac{-\lambda_2}{1+\gamma_-}, \tau_0} + \varrho_0(\tau)^{1+\gamma_-}e^{\kappa\tau}\|u_2\|_{2, \alpha}^{(\kappa)} \|\varrho_1-\varrho_2\|_{0, \frac{-\lambda_2}{1+\gamma_-}, \tau_0},
        \end{split}
    \end{equation*} where we have used Lemmas \ref{lemma:detLowerBound}, \ref{lemma:BasisScalingContractionL2}, \ref{lemma:LinearDiffContractions}, \ref{lemma:phi1L2estimate} and Corollary \ref{cor:cutoffphi2L2Est} above. The estimate for $|d_2^{\varrho_1}(u_2, \tau) - d_2^{\varrho_2}(u_2, \tau)|$ is entirely analogous hence omitted. Again using the same method as in the proof of Corollary \ref{cor:OGCorrectionSchauderEst}, we can deduce the required weighted H\"{o}lder estimates for the remaining terms measuring the deviation in $d_i^{\varrho_j}(u_2, \tau)$.
\end{proof}

We shall show the Lipschitz property of the projected non-linear error $\Pi_{>0}^{\varrho}\mathscr{E}_{\tau}^{\varrho,a_2}(\widetilde{u})$ with respect to $\varrho$. First recall: \begin{equation*}
    \Pi_{>0}^{\varrho}\mathscr{E}_{\tau}^{\varrho}(\widetilde{u}) = \Pi_{>0}^{\varrho}\mathscr{Q}_{\tau}^{\varrho}(\widetilde{u}) + \Pi_{>0}^{\varrho}E_2^{\varrho}(s, \tau).
\end{equation*}

\begin{lemma}\label{lemma:QuadErrorLipParam1FixA2}
    Let $\varrho_1, \varrho_2$ satisfy Assumption \ref{asumpn:TimeParameter} and $u_1, u_2 \in \overline{B}_X(0, R_0)$. Then for all $\tau \leqslant \tau_0$:
    \begin{equation}
        \begin{split}
            e^{-\mathfrak{m}\tau}\|\mathscr{Q}_{1, \tau}^{\varrho_1}(\widetilde{u}_1) - \mathscr{Q}_{1, \tau}^{\varrho_2}(\widetilde{u}_2)\|_{C^{0, \alpha}_{\beta+2}([0, 2s_0])}^{HS} & \lesssim (\varrho_0(\tau)^{\sigma-\varepsilon}(\|u_1\|_{2, \alpha, \beta}^{(\kappa)} + \|u_2\|_{2,\alpha, \beta}^{(\kappa)}) + \varrho_0(\tau)^2)\|u_1-u_2\|_{2, \alpha, \beta}^{(\mathfrak{m})} \\
            & \qquad + \varrho_0(\tau)^{2\delta+2\sigma-\varepsilon}(\|u_2\|_{2, \alpha, \beta}^{(\kappa)})^2\|\varrho_1-\varrho_2\|_{0, \frac{-\lambda_2}{1+\gamma_-}, \tau_0} \\
            & \qquad + \varrho_0(\tau)^{2\delta}(\varrho_0(\tau)^{1+\sigma}(\|u_1\|_{2, \alpha, \beta}^{(\kappa)} + \|u_2\|_{2,\alpha, \beta}^{(\kappa)}) + \varrho_0(\tau)^{4+\varepsilon})\|\varrho_1-\varrho_2\|_{0, \frac{-\lambda_2}{1+\gamma_-}, \tau_0};\\
            e^{-\mathfrak{m}\tau}\|\mathscr{Q}_{1, \tau}^{\varrho_1}(\widetilde{u}_1) - \mathscr{Q}_{1, \tau}^{\varrho_2}(\widetilde{u}_2)\|_{C^{0, \alpha}([s_0, 2s_1])} & \lesssim \varrho_1(\tau)^{1+\gamma_-}(e^{\kappa\tau}(\|u_1\|_{2, \alpha, P}^{(\kappa)} + \|u_2\|_{2,\alpha, P}^{(\kappa)}) + a_2(\tau))\|u_1-u_2\|_{2,\alpha, P}^{(\mathfrak{m})} \\
            & \qquad + \varrho_0(\tau)^{2\delta}e^{2\kappa\tau}(\|u_2\|_{2, \alpha, P}^{(\kappa)})^2\|\varrho_1-\varrho_2\|_{0, \frac{-\lambda_2}{1+\gamma_-}, \tau_0} \\
            & \qquad + \varrho_0(\tau)^{2\delta}(e^{\kappa\tau}(\|u_1\|_{2, \alpha, P}^{(\kappa)} + \|u_2\|_{2,\alpha, P}^{(\kappa)}) + \varrho_0(\tau)^{3+\gamma_-})\|\varrho_1-\varrho_2\|_{0, \frac{-\lambda_2}{1+\gamma_-}, \tau_0}; \\
            e^{-\mathfrak{m}\tau}\|\mathscr{Q}_{1, \tau}^{\varrho_1}(\widetilde{u}_1) - \mathscr{Q}_{1, \tau}^{\varrho_2}(\widetilde{u}_2)\|_{C^{0, \alpha}_{-\gamma_-+\nu}([s_1, \infty))}^{hom} & \lesssim \varrho_1(\tau)^{1+\gamma_-}(e^{\kappa\tau}(\|u_1\|_{2, \alpha, 2-\gamma_-+\nu}^{(\kappa)} + \|u_2\|_{2, \alpha, 2-\gamma_-+\nu}^{(\kappa)}) + e^{-\lambda_2\tau})\|u_1-u_2\|_{2, \alpha, 2-\gamma_-+\nu}^{(\mathfrak{m})} \\
            & \qquad + \varrho_0(\tau)^{1+\gamma_-+2\delta}e^{\kappa\tau}(\|u_1\|_{2, \alpha, 2-\gamma_-+\nu}^{(\kappa)} + \|u_2\|_{2, \alpha, 2-\gamma_-+\nu}^{(\kappa)})\|\varrho_1-\varrho_2\|_{0, \frac{-\lambda_2}{1+\gamma_-}, \tau_0} \\
            & \qquad + \varrho_0(\tau)^{2\delta}(e^{2\kappa\tau}(\|u_2\|_{2, \alpha, 2-\gamma_-+\nu}^{(\kappa)})^2 + e^{-2\lambda_2\tau})\|\varrho_1-\varrho_2\|_{0, \frac{-\lambda_2}{1+\gamma_-}, \tau_0};
        \end{split}
    \end{equation} where $\mathscr{Q}_{1,\tau}^{\varrho_i}(\widetilde{u}_i) = \mathscr{Q}_{1, \tau}^{\varrho_i, a_2}(\widetilde{u}_i)$ is as given in Lemma \ref{lemma:QuadErrorEst1}.
\end{lemma}
\begin{proof}
    The non-linear error $\mathscr{Q}_{1, \tau}^{\varrho, a_2}(\widetilde{u})$ can be seen as the product of the $2$-jet of the function $b_1(x) = \frac{1}{1+x^2}$ from $h_{\varrho(\tau)}'$ at a pointwise level. A computation gives us $\sup_{\mathbb{R}}(|b_1''|+|b_1'''|) < \infty$. Thus repeatedly using the mean-value theorem yields: \begin{equation*}
        \begin{split}
            |\mathscr{Q}_{1, \tau}^{\varrho_1}(\widetilde{u_1}) - \mathscr{Q}_{1, \tau}^{\varrho_2}(\widetilde{u}_2)| & \leqslant |\mathscr{Q}_{1, \tau}^{\varrho_1}(\widetilde{u}_1) - \mathscr{Q}_{1, \tau}^{\varrho_1}(\widetilde{u}_2)| + |\mathscr{Q}_{1, \tau}^{\varrho_1}(\widetilde{u}_2) - \mathscr{Q}_{1, \tau}^{\varrho_2}(\widetilde{u}_2)| \\
            & \lesssim |h_{\varrho_1(\tau)}''|(|\widetilde{u}_1'| + |\widetilde{u}_2'|)|\widetilde{u}_1' - \widetilde{u}_2'| + |h_{\varrho_1(\tau)}'' - h_{\varrho_2(\tau)}''||\widetilde{u}_2'|^2 + |h_{\varrho_2(\tau)}''||\widetilde{u}_2'|^2|h_{\varrho_1(\tau)}' - h_{\varrho_2(\tau)}'| \\
            & \lesssim |h_{\varrho_1(\tau)}''|(|u_1'|+|u_2'|+|\partial_s\Phi_2^{\varrho_1}| + |\partial_s\Phi_2^{\varrho_2}|)(|u_1' - u_2'| + |\partial_s\Phi_2^{\varrho_1} - \partial_s\Phi_2^{\varrho_2}|)  \\
            & \quad + |h_{\varrho_1(\tau)}'' - h_{\varrho_2(\tau)}''|(|u_2'|^2+|\partial_s\Phi_2^{\varrho_2}|^2) + |h_{\varrho_2(\tau)}''|(|u_2'|^2+|\partial_s\Phi_2^{\varrho_2}|^2)|h_{\varrho_1(\tau)}' - h_{\varrho_2(\tau)}'|.
        \end{split}
    \end{equation*} Now the estimates follow from a tedious computation using Lemmas \ref{lemma:BasisScalingContraction}, \ref{lemma:PHI2BOUNDs}, \ref{lemma:BasisScalingContraction} and (\ref{eqn5.20}), (\ref{eqn:5.23}).
\end{proof}

\begin{cor}\label{cor:QuadErrorLipParam1L2FixA2}
    Continuing as above, the following inner product estimates hold for $i=1,2$ and any $\tau \leqslant \tau_0$: \begin{equation}
        \begin{split}
            e^{-\mathfrak{m}\tau}|\langle \mathscr{Q}_{1, \tau}^{\varrho_1}(\widetilde{u}_1) - \mathscr{Q}_{1, \tau}^{\varrho_2}(\widetilde{u}_2), \varphi_i \rangle| & \lesssim (e^{\kappa\tau}(\|u_1\|_{2, \alpha}^{(\kappa)} + \|u_2\|_{2, \alpha}^{(\kappa))}) + e^{-\lambda_2\tau})\|u_1-u_2\|_{2, \alpha}^{(\mathfrak{m})} \\
            & \qquad + \varrho_0(\tau)^{2\delta}(e^{\kappa\tau}(\|u_1\|_{2, \alpha}^{(\kappa)} + \|u_2\|_{2, \alpha}^{(\kappa)} + (\|u_2\|_{2, \alpha}^{(\kappa)})^2) + e^{-\lambda_2\tau})\|\varrho_1-\varrho_2\|_{0, \frac{-\lambda_2}{1+\gamma_-}, \tau_0}
        \end{split}
    \end{equation}
\end{cor}

\begin{lemma}\label{lemma:QuadErrorLipParam2FixA2}
    Let $\varrho_1, \varrho_2$ satisfy Assumption \ref{asumpn:TimeParameter} and $u_1, u_2 \in \overline{B}_X(0, R_0)$. Then for all $\tau \leqslant \tau_0$: 
    \begin{equation}
        \begin{split}
            e^{-\mathfrak{m}\tau}\|\mathscr{Q}_{2, \tau}^{\varrho_1}(\widetilde{u}_1) - \mathscr{Q}_{2, \tau}^{\varrho_2}(\widetilde{u}_2)\|_{C^{0, \alpha}_{\beta+2}([0, 2s_0])}^{HS} & \lesssim (\varrho_0(\tau)^{\sigma-\varepsilon}(\|u_1\|_{2, \alpha, \beta}^{(\kappa)} + \|u_2\|_{2, \alpha, \beta}^{(\kappa)}) + \varrho_0(\tau)^2)\|u_1-u_2\|_{2, \alpha, \beta}^{(\mathfrak{m})} \\
            & \qquad + \varrho_0(\tau)^{2+2\delta+\sigma}(\|u_1\|_{2, \alpha, \beta}^{(\kappa)} + \|u_2\|_{2, \alpha, \beta}^{(\kappa)})\|\varrho_1-\varrho_2\|_{0, \frac{-\lambda_2}{1+\gamma_-}, \tau_0} \\
            & \qquad + \varrho_0(\tau)^{2\delta}(\varrho_0(\tau)^{2\sigma-\varepsilon}(\|u_2\|_{2, \alpha, \beta}^{(\kappa)})^2 + \varrho_0(\tau)^{4+\varepsilon})\|\varrho_1-\varrho_2\|_{0, \frac{-\lambda_2}{1+\gamma_-}, \tau_0}; \\
            e^{-\mathfrak{m}\tau}\|\mathscr{Q}_{2, \tau}^{\varrho_1}(\widetilde{u}_1) - \mathscr{Q}_{2, \tau}^{\varrho_2}(\widetilde{u}_2)\|_{C^{0, \alpha}([s_0, 2s_1])} & \lesssim (e^{\kappa\tau}(\|u_1\|_{2, \alpha, P}^{(\kappa)} + \|u_2\|_{2, \alpha, P}^{(\kappa)}) + a_2(\tau)\varrho_0(\tau)^2)\|u_1-u_2\|_{2, \alpha, P}^{(\mathfrak{m})} \\
            & \qquad + \varrho_0(\tau)^{2+2\delta}(\|u_1\|_{2, \alpha, P}^{(\kappa)} + \|u_2\|_{2, \alpha, P}^{(\kappa)})\|\varrho_1-\varrho_2\|_{0, \frac{-\lambda_2}{1+\gamma_-}, \tau_0} \\
            & \qquad + \varrho_0(\tau)^{2\delta}(e^{2\kappa\tau}(\|u_2\|_{2, \alpha, P}^{(\kappa)})^2 + a_2(\tau)\varrho_0(\tau)^4)\|\varrho_1-\varrho_2\|_{0, \frac{-\lambda_2}{1+\gamma_-}, \tau_0}; \\
            e^{-\mathfrak{m}\tau}\|\mathscr{Q}_{2, \tau}^{\varrho_1}(\widetilde{u}_1) - \mathscr{Q}_{2, \tau}^{\varrho_2}(\widetilde{u}_2)\|_{C^{0, \alpha}_{-\gamma_-+\nu}([s_1, \infty))}^{hom} & \lesssim (e^{\kappa\tau}(\|u_1\|_{2, \alpha, 2-\gamma_-+\nu}^{(\kappa)} + \|u_2\|_{2, \alpha, 2-\gamma_-+\nu}^{(\kappa)}) + e^{-\lambda_2\tau})\|u_1-u_2\|_{2, \alpha, 2-\gamma_-+\nu}^{(\mathfrak{m})} \\
            & \qquad + \varrho_0(\tau)^{1+\gamma_-+2\delta}e^{2\kappa\tau}(\|u_2\|_{2, \alpha, 2-\gamma_-+\nu}^{(\kappa)})^2\|\varrho_1-\varrho_2\|_{0, \frac{-\lambda_2}{1+\gamma_-}, \tau_0} \\
            & \qquad + \varrho_0(\tau)^{2\delta}(e^{\kappa\tau}(\|u_1\|_{2, \alpha, 2-\gamma_-+\nu}^{(\kappa)} + \|u_2\|_{2, \alpha, 2-\gamma_-+\nu}^{(\kappa)}) + e^{-\lambda_2\tau})\|\varrho_1-\varrho_2\|_{0, \frac{-\lambda_2}{1+\gamma_-}, \tau_0};
        \end{split}
    \end{equation} where $\mathscr{Q}_{2, \tau}^{\varrho_i}(\widetilde{u}_i) = \mathscr{Q}_{2, \tau}^{\varrho_i, a_2}(\widetilde{u}_i)$ is as given in Lemma \ref{lemma:QuadErrorEst2}.
\end{lemma}
\begin{proof}
    Similar to the proof of Lemma \ref{lemma:QuadErrorLipParam1FixA2}, we can think of $\mathscr{Q}_{2, \tau}^{\varrho, a_2}(\widetilde{u})$ as the $1$-jet for $b_1$ from $h_{\varrho(\tau)}'$. It suffices to consecutively apply the mean-value theorem to deduce: \begin{equation*}
        \begin{split}
            |\mathscr{Q}_{2, \tau}^{\varrho_1, a_2}(\widetilde{u}_1) - \mathscr{Q}_{2, \tau}^{\varrho_2, a_2}(\widetilde{u}_2)| & \leqslant |\mathscr{Q}_{2, \tau}^{\varrho_1, a_2}(\widetilde{u}_1) - \mathscr{Q}_{2, \tau}^{\varrho_1, a_2}(\widetilde{u}_2)| + |\mathscr{Q}_{2, \tau}^{\varrho_1, a_2}(\widetilde{u}_2) - \mathscr{Q}_{2, \tau}^{\varrho_2, a_2}(\widetilde{u}_2)| \\
            & \lesssim |\widetilde{u}_1'||\widetilde{u}_1'' - \widetilde{u}_2''| + |\widetilde{u}_2''||\widetilde{u}_1' - \widetilde{u}_2'| + |\widetilde{u}_2''||\widetilde{u}_2'||h_{\varrho_1(\tau)}' - h_{\varrho_2(\tau)}'| \\
            & \lesssim (|u_1'| + |\partial_s\Phi_2^{\varrho_1, a_2}|)(|u_1''-u_2''| + |\partial_s^2\Phi_2^{\varrho_1, a_2} - \partial_s^2\Phi_2^{\varrho_2, a_2}|) \\
            & \qquad \quad + (|u_2''| + |\partial_s^2\Phi_2^{\varrho_2, a_2}|)(|u_1'-u_2'| + |\partial_s\Phi_2^{\varrho_1, a_2} - \partial_s\Phi_2^{\varrho_2, a_2}|) \\
            & \qquad \quad + (|u_2''| + |\partial_s^2\Phi_2^{\varrho_2, a_2}|)(|u_2'| + |\partial_s\Phi_2^{\varrho_2, a_2}|)|h_{\varrho_1(\tau)}' - h_{\varrho_2(\tau)}'|.
        \end{split}
    \end{equation*} Using Lemmas \ref{lemma:BasisScalingContraction}, \ref{lemma:PHI2BOUNDs}, \ref{lemma:BasisScalingContraction} and (\ref{eqn5.20}), (\ref{eqn:5.23}) allows us to estimate each term above over different regions.
\end{proof}
\begin{cor}\label{cor:QuadErrorLipParam2L2FixA2}
    Continuing in the above setting, we obtain for $i=1,2$ and any $\tau \leqslant \tau_0$: \begin{equation}
        \begin{split}
            e^{-\mathfrak{m}\tau}|\langle \mathscr{Q}_{2, \tau}^{\varrho_1}(\widetilde{u}_1) - \mathscr{Q}_{2, \tau}^{\varrho_2}(\widetilde{u}_2), \varphi_i \rangle| & \lesssim (e^{\kappa\tau}(\|u_1\|_{2, \alpha}^{(\kappa)} + \|u_2\|_{2, \alpha}^{(\kappa))}) + e^{-\lambda_2\tau})\|u_1-u_2\|_{2, \alpha}^{(\mathfrak{m})} \\
            & \qquad + \varrho_0(\tau)^{2\delta}(e^{\kappa\tau}(\|u_1\|_{2, \alpha}^{(\kappa)} + \|u_2\|_{2, \alpha}^{(\kappa)} + (\|u_2\|_{2, \alpha}^{(\kappa)})^2) + e^{-\lambda_2\tau})\|\varrho_1-\varrho_2\|_{0, \frac{-\lambda_2}{1+\gamma_-}, \tau_0}.
        \end{split}
    \end{equation}
\end{cor}

\begin{lemma}\label{lemma:QuadErrorLipParam3FixA2}
    Let $\varrho_1, \varrho_2$ satisfy Assumption \ref{asumpn:TimeParameter} and $u_1, u_2 \in \overline{B}_X(0, R_0)$. Then for all $\tau \leqslant \tau_0$:
    \begin{equation}
        \begin{split}
            e^{-\mathfrak{m}\tau}\|\mathscr{Q}_{3, \tau}^{\varrho_1}(\widetilde{u}_1) - \mathscr{Q}_{3, \tau}^{\varrho_2}(\widetilde{u}_2)\|_{C^{0, \alpha}_{\beta+2}([0, 2s_0])}^{HS} & \lesssim (\varrho_0(\tau)^{\sigma-\varepsilon}(\|u_1\|_{2, \alpha, \beta}^{(\kappa)} + \|u_2\|_{2, \alpha, \beta}^{(\kappa)}) + \varrho_0(\tau)^2)\|u_1-u_2\|_{2, \alpha, \beta}^{\mathfrak{m}} \\
            & \qquad + \varrho_0(\tau)^{2+2\delta}(\|u_1\|_{2, \alpha, \beta}^{(\kappa)} + \|u_2\|_{2, \alpha, \beta}^{(\kappa)})\|\varrho_1-\varrho_2\|_{0, \frac{-\lambda_2}{1+\gamma_-}, \tau_0} \\
            & \qquad + \varrho_0(\tau)^{2\delta}(\varrho_0(\tau)^{\sigma-\varepsilon}(\|u_2\|_{2, \alpha, \beta}^{(\kappa)})^2) + \varrho_0(\tau)^{4+\varepsilon})\|\varrho_1-\varrho_2\|_{0, \frac{-\lambda_2}{1+\gamma_-}, \tau_0}; \\
            e^{-\mathfrak{m}\tau}\|\mathscr{Q}_{3, \tau}^{\varrho_1}(\widetilde{u}_1) - \mathscr{Q}_{3, \tau}^{\varrho_2}(\widetilde{u}_2)\|_{C^{0, \alpha}([s_0, 2s_1])} & \lesssim (e^{\kappa\tau}(\|u_1\|_{2, \alpha, P}^{(\kappa)} + \|u_2\|_{2, \alpha, P}^{(\kappa)}) + a_2(\tau))\|u_1-u_2\|_{2, \alpha, P}^{(\mathfrak{m})} \\
            & \qquad + \varrho_0(\tau)^{2+2\delta}e^{\kappa\tau}(\|u_1\|_{2, \alpha, P}^{(\kappa)} + \|u_2\|_{2, \alpha, P}^{(\kappa)})\|\varrho_1-\varrho_2\|_{0, \frac{-\lambda_2}{1+\gamma_-}, \tau_0} \\
            & \qquad + \varrho_0(\tau)^{2\delta}(e^{2\kappa\tau}(\|u_2\|_{2, \alpha, P}^{(\kappa)})^2 + a_2(\tau)\varrho_0(\tau)^2)\|\varrho_1-\varrho_2\|_{0, \frac{-\lambda_2}{1+\gamma_-}, \tau_0}; \\
            e^{-\mathfrak{m}\tau}\|\mathscr{Q}_{3, \tau}^{\varrho_1}(\widetilde{u}_1) - \mathscr{Q}_{3, \tau}^{\varrho_2}(\widetilde{u}_2)\|_{C^{0, \alpha}_{-\gamma_-+\nu}([s_1, \infty))}^{hom} & \lesssim (e^{\kappa\tau}(\|u_1\|_{2, \alpha, 2-\gamma_-+\nu}^{(\kappa)} + \|u_2\|_{2, \alpha, 2-\gamma_-+\nu}^{(\kappa)}) + e^{-\lambda_2\tau})\|u_1-u_2\|_{2, \alpha, 2-\gamma_-+\nu}^{(\mathfrak{m})} \\
            & \qquad + \varrho_0(\tau)^{2\delta}e^{\kappa\tau}(\|u_1\|_{2, \alpha, 2-\gamma_-+\nu}^{(\kappa)} + \|u_2\|_{2, \alpha, 2-\gamma_-+\nu}^{(\kappa)})\|\varrho_1-\varrho_2\|_{0, \frac{-\lambda_2}{1+\gamma_-}, \tau_0} \\
            & \qquad + \varrho_0(\tau)^{2\delta}(e^{2\kappa\tau}(\|u_2\|_{2, \alpha, 2-\gamma_-+\nu}^{(\kappa)})^2 + e^{-\lambda_2\tau})\|\varrho_1-\varrho_2\|_{0, \frac{-\lambda_2}{1+\gamma_-}, \tau_0};
        \end{split}
    \end{equation} where $\mathscr{Q}_{3, \tau}^{\varrho_i}(\widetilde{u}_i) = \mathscr{Q}_{3, \tau}^{\varrho_i, a_2}(\widetilde{u}_i)$ is as given in Lemma \ref{lemma:QuadErrorEst3}.
\end{lemma}
\begin{proof}
    Using the mean-value theorem in each variable on the function $B_3(x,y) = \frac{x^2}{y^2(x+y)}$, we obtain: \begin{equation*}
        \begin{split}
            |\mathscr{Q}_{3, \tau}^{\varrho_1, a_2}(&\widetilde{u}_1) - \mathscr{Q}_{3, \tau}^{\varrho_2, a_2}(\widetilde{u}_2)| \leqslant |\mathscr{Q}_{3, \tau}^{\varrho_1, a_2}(\widetilde{u}_1) - \mathscr{Q}_{3, \tau}^{\varrho_1, a_2}(\widetilde{u}_2)| + |\mathscr{Q}_{3, \tau}^{\varrho_1, a_2}(\widetilde{u}_2) - \mathscr{Q}_{3, \tau}^{\varrho_2, a_2}(\widetilde{u}_2)| \\
            & \lesssim \frac{|\widetilde{u}_1|+|\widetilde{u}_2|}{h_{\varrho_1(\tau)}^3}|\widetilde{u}_1 - \widetilde{u}_2| + \frac{|\widetilde{u}_2|^2}{h_{\varrho_0(\tau)}^4}|h_{\varrho_1(\tau)} - h_{\varrho_2(\tau)}| \\
            & \lesssim \frac{|u_1|+|u_2|+|\Phi_2^{\varrho_1, a_2}| + |\Phi_2^{\varrho_2, a_2}|}{h_{\varrho_1(\tau)}^3}(|u_1-u_2| + |\Phi_2^{\varrho_1, a_2} - \Phi_2^{\varrho_2, a_2}|) + \frac{|u_2|^2+|\Phi_2^{\varrho_2, a_2}|^2}{h_{\varrho_0(\tau)}^4}|h_{\varrho_1(\tau)} - h_{\varrho_2(\tau)}|,
        \end{split}
    \end{equation*} where we notice $|\widetilde{u}_i| < \frac{1}{2}h_{\varrho_0(\tau)}$ everywhere. The estimate now follows from a straight-forward computation.
\end{proof}
\begin{cor}\label{cor:QuadErrorLipParam3L2FixA2}
    Continuing in the above setting, we obtain for $i=1,2$ and any $\tau \leqslant \tau_0$: \begin{equation}
        \begin{split}
            e^{-\mathfrak{m}\tau}|\langle \mathscr{Q}_{3, \tau}^{\varrho_1}(\widetilde{u}_1) - \mathscr{Q}_{3, \tau}^{\varrho_2}(\widetilde{u}_2), \varphi_i \rangle| & \lesssim (e^{\kappa\tau}(\|u_1\|_{2, \alpha}^{(\kappa)} + \|u_2\|_{2, \alpha}^{(\kappa))}) + e^{-\lambda_2\tau})\|u_1-u_2\|_{2, \alpha}^{(\mathfrak{m})} \\
            & \qquad + \varrho_0(\tau)^{2\delta}(e^{\kappa\tau}(\|u_1\|_{2, \alpha}^{(\kappa)} + \|u_2\|_{2, \alpha}^{(\kappa)} + (\|u_2\|_{2, \alpha}^{(\kappa)})^2) + e^{-\lambda_2\tau})\|\varrho_1-\varrho_2\|_{0, \frac{-\lambda_2}{1+\gamma_-}, \tau_0}.
        \end{split}
    \end{equation} 
\end{cor}

\begin{lemma}\label{lemma:LinearErrorParamFixA2}
     Let $\varrho_1, \varrho_2$ satisfy Assumption \ref{asumpn:TimeParameter} and $u_1, u_2 \in \overline{B}_X(0, R_0)$. Then for all $\tau \leqslant \tau_0$:
     \begin{equation}
         \begin{split}
             e^{-\mathfrak{m}\tau}\|\mathscr{Q}_{lin, \tau}^{\varrho_1}(\widetilde{u}_1) - \mathscr{Q}_{lin, \tau}^{\varrho_2}(\widetilde{u}_2)\|_{C^{0, \alpha}_{\beta+2}([0, 2s_0])}^{HS} & \lesssim \varrho_1(\tau)^2\|u_1-u_2\|_{2, \alpha, \beta}^{(\mathfrak{m})} \\
             & \qquad + \varrho_0(\tau)^{2\delta}(\varrho_0(\tau)^{2+\sigma}\|u_2\|_{2, \alpha, \beta} + a_2(\tau)))\|\varrho_1 - \varrho_2\|_{0, \frac{-\lambda_2}{1+\gamma_-}, \tau_0}; \\
             e^{-\mathfrak{m}\tau}\|\mathscr{Q}_{lin, \tau}^{\varrho_1}(\widetilde{u}_1) - \mathscr{Q}_{lin, \tau}^{\varrho_2}(\widetilde{u}_2)\|_{C^{0, \alpha}([s_0, 2s_1])} & \lesssim \varrho_1(\tau)^{1+\gamma_-}\|u_1-u_2\|_{2, \alpha, P}^{(\mathfrak{m})} \\
             & \qquad + \varrho_0(\tau)^{2+2\delta}(e^{\kappa\tau}\|u_1\|_{2, \alpha, P}^{(\kappa)} + e^{-\lambda_2\tau})\|\varrho_1 - \varrho_2\|_{0, \frac{-\lambda_2}{1+\gamma_-}, \tau_0} ;\\
             e^{-\mathfrak{m}\tau}\|\mathscr{Q}_{lin, \tau}^{\varrho_1}(\widetilde{u}_1) - \mathscr{Q}_{lin, \tau}^{\varrho_2}(\widetilde{u}_2)\|_{C^{0, \alpha}_{-\gamma_-+\nu}([s_1, \infty))}^{hom} & \lesssim \varrho_1(\tau)^{1+\gamma_-}\|u_1-u_2\|_{2, \alpha, 2-\gamma_-+\nu}^{(\mathfrak{m})} \\
             & \qquad + \varrho_0(\tau)^{2\delta}(e^{\kappa\tau}\|u_1\|_{2, \alpha, 2-\gamma_-+\nu}^{(\kappa)} + e^{-\lambda_2\tau})\|\varrho_1 - \varrho_2\|_{0, \frac{-\lambda_2}{1+\gamma_-}, \tau_0};
         \end{split}
     \end{equation} where $\mathscr{Q}_{lin, \tau}^{\varrho_i}(\widetilde{u}_i) = (\mathscr{Q}_{lin, \tau}^{\varrho_i, a_2}(\widetilde{u}_i)$ is as given in Lemma \ref{lemma:LinearErrorEst}.
\end{lemma}
\begin{proof}
    Using linearity of $\widetilde{u} \mapsto \mathscr{Q}_{lin, \tau}(\widetilde{u})$, we can deduce the following pointwise estimate: \begin{equation*}
        \begin{split}
            |\mathscr{Q}_{lin, \tau}^{\varrho_1, a_2}&(\widetilde{u}_1) - \mathscr{Q}_{lin, \tau}^{\varrho_2, a_2}(\widetilde{u}_2)| \leqslant |\mathscr{Q}_{lin, \tau}^{\varrho_1, a_2}(\widetilde{u}_1) - \mathscr{Q}_{lin, \tau}^{\varrho_1, a_2}(\widetilde{u}_2)| + |\mathscr{Q}_{lin, \tau}^{\varrho_1, a_2}(\widetilde{u}_2) - \mathscr{Q}_{lin, \tau}^{\varrho_2, a_2}(\widetilde{u}_2)| \\
            & \lesssim \frac{\varrho_1(\tau)^{1+\gamma_-}}{(\varrho_1(\tau)+s)^{\gamma_-}}(|u_1'-u_2'| + |\partial_s\Phi_2^{\varrho_1, a_2} - \partial_s\Phi_2^{\varrho_2, a_2}|) + \frac{\varrho_0(\tau)^{1+\gamma_-}}{(\varrho_0(\tau)+s)^{\gamma_-}}(|u_2'| + |\partial_s\Phi_2^{\varrho_2, a_2}|)\|\varrho_1-\varrho_2\|_{0, \frac{-\lambda_2}{1+\gamma_-}, \tau_0},
        \end{split}
    \end{equation*} which follows from repeatedly applying Lemma \ref{lemma:BasisScalingContraction} and (\ref{eqn:5.23}). The usual argument gives us the required estimates.
\end{proof}
\begin{cor}\label{cor:LinearErrorParamL2FixA2}
    Continuing in the above setting, we obtain for $i=1,2$ and any $\tau \leqslant \tau_0$: \begin{equation}
        \begin{split}
            e^{-\mathfrak{m}\tau}|\langle \mathscr{Q}_{lin, \tau}^{\varrho_1}(\widetilde{u}_1) - \mathscr{Q}_{lin, \tau}^{\varrho_2}(\widetilde{u}_2), \varphi_i \rangle| \lesssim \varrho_1(\tau)^{1+\gamma_-}\|u_1-u_2\|_{2, \alpha}^{(\mathfrak{m})} + \varrho_0(\tau)^{1+\gamma_-+2\delta}(1+\|u_2\|_{2, \alpha}^{(\kappa)})\|\varrho_1-\varrho_2\|_{0, \frac{-\lambda_2}{1+\gamma_-}, \tau_0}.
        \end{split}
    \end{equation}
\end{cor}

Recall that the difference between the non-linear error along unstable modes can be written as follows: \begin{equation}\label{eqn:FixedA2ContractionRhoUnstableError}
    \begin{split}
        (E_2^{\varrho_1}-E_2^{\varrho_2})(\cdot, \tau) & := \left((1-\eta_1)\left(\frac{\partial}{\partial \tau} - \mathscr{L}_{h_{\varrho_1(\tau)}}\right)(e^{-\lambda_2\tau}\overline{\varphi}_2) - (1-\eta_2)\left(\frac{\partial}{\partial \tau} - \mathscr{L}_{h_{\varrho_2(\tau)}}\right)(e^{-\lambda_2\tau}\overline{\varphi}_2)\right) \\
        & \quad + (\eta_1F_2^{\varrho_1} - \eta_2F_2^{\varrho_2})(\cdot, \tau) - \overline{c}a_2(\tau)((1-\eta_1)\phi_{1, \varrho_1(\tau)} - (1-\eta_2)\phi_{1, \varrho_2(\tau)}) + (\mathcal{E}_{com}^{\varrho_1}-\mathcal{E}_{com}^{\varrho_2})(\cdot, \tau),
    \end{split}
\end{equation} where we drop the dependence on the fixed parameter $a_2$ and write $E_2^{\varrho_i} = E_2^{\varrho_i, a_2}, \mathcal{E}^{\varrho_i}_{com} = \mathcal{E}^{\varrho_i, a_2}_{com}$.

\begin{prop}\label{prop:UnstableErrFixA2}
    Let $\varrho_1, \varrho_2$ satisfy Assumption \ref{asumpn:TimeParameter}. Then up to picking smaller $\overline{\tau}_0 \ll -1$, we have for all $\tau \leqslant \tau_0 \leqslant \overline{\tau}_0$: \begin{equation}
        \begin{split}
            e^{-\mathfrak{m}\tau}\|(E_2^{\varrho_1} - E_2^{\varrho_2})(\cdot, \tau)\|_{C^{0, \alpha}_{\beta+2}([0, 2s_0])}^{HS} & \lesssim \varrho_0(\tau)^{2\delta}\|\varrho_1-\varrho_2\|_{1, \frac{-\lambda_2}{1+\gamma_-}, \tau_0}; \\
            e^{-\mathfrak{m}\tau}\|(E_2^{\varrho_1}-E_2^{\varrho_2})(\cdot, \tau)\|_{C^{0, \alpha}([s_0, 2s_1])} & \lesssim \varrho_0(\tau)^{2\delta}\|\varrho_1-\varrho_2\|_{1, \frac{-\lambda_2}{1+\gamma_-}, \tau_0}; \\
            e^{-\mathfrak{m}\tau}\|(E_2^{\varrho_1} - E_2^{\varrho_2})(\cdot, \tau)\|_{C^{0, \alpha}_{-\gamma_-+\nu}([s_1, \infty))}^{hom} & \lesssim \varrho_0(\tau)^{\delta\nu}\|\varrho_1-\varrho_2\|_{1, \frac{-\lambda_2}{1+\gamma_-}, \tau_0}.
        \end{split}
    \end{equation}
\end{prop}
\begin{proof}
    This again follows from some straight-forward but tedious computations. Notice over the inner and parabolic regions, we have $|(E_2^{\varrho_1}- E_2^{\varrho_2})(\cdot,\tau)| = |(\eta_1F_2^{\varrho_1} - \eta_2F_2^{\varrho_2})(\cdot, \tau)|$. Now it remains to notice from a computation: \begin{equation*}
        \begin{split}
            |\eta_1-\eta_2|&|F_2^{\varrho_1}(s, \tau)| \lesssim \chi_{s \sim \varrho_0(\tau)^{-\delta}}\frac{e^{-\lambda_2\tau}\varrho_1(\tau)^2s^2}{(\varrho_0(\tau)+s)^{2+\gamma_-}}\|\varrho_1-\varrho_2\|_{0, \frac{-\lambda_2}{1+\gamma_-}, \tau_0}; \\
            |(F_2^{\varrho_1}-&F_2^{\varrho_2})(s, \tau)| \leqslant (2-\gamma_-)\left|\frac{\Dot{\varrho}_1(\tau)}{\varrho_1(\tau)} - \frac{\Dot{\varrho}_2(\tau)}{\varrho_2(\tau)}\right|a_2(\tau)|\phi_{2,\varrho_1(\tau)}| + \left| \frac{s+h_{\varrho_2(\tau)}'h_{\varrho_2(\tau)}}{2(1+(h_{\varrho_2(\tau)}')^2)} - \frac{\Dot{\varrho}_2(\tau)}{\varrho_2(\tau)}s\right|a_2(\tau)|\phi_{2,\varrho_1(\tau)}'|  \\
            & \qquad \qquad \qquad + \left|(2-\gamma_-)\frac{\Dot{\varrho}_2(\tau)}{\varrho_2(\tau)} - \frac{1}{2} - \lambda_2\right|a_2(\tau)|\phi_{2, \varrho_1(\tau)} - \phi_{2, \varrho_2(\tau)}| \\
            & \qquad \qquad \qquad + \left(\left|\frac{s+h_{\varrho_1(\tau)}'h_{\varrho_1(\tau)}}{2(1+(h_{\varrho_1(\tau)}')^2)} - \frac{s+h_{\varrho_2(\tau)}'h_{\varrho_2(\tau)}}{2(1+(h_{\varrho_2(\tau)}')^2)}\right| + \left|\frac{\Dot{\varrho}_1(\tau)}{\varrho_1(\tau)} - \frac{\Dot{\varrho}_2(\tau)}{\varrho_2(\tau)}\right|s\right)a_2(\tau)|\phi_{2, \varrho_1(\tau)}'| \\
            & \lesssim \frac{a_2(\tau)s}{(\varrho_0(\tau)+s)^{\gamma_--1}}\|\varrho_1-\varrho_2\|_{1, \frac{-\lambda_2}{1+\gamma_-}, \tau_0} + \left(\frac{\varrho_0(\tau)^{1+\gamma_-}a_2(\tau)s}{(\varrho_0(\tau)+s)^{2\gamma_-}} + \frac{a_2(\tau)\varrho_0(\tau)^2s^2}{(\varrho_0(\tau)+s)^{2+\gamma_-}}\right)\|\varrho_1-\varrho_2\|_{0, \frac{-\lambda_2}{1+\gamma_-}, \tau_0}. 
        \end{split}
    \end{equation*} Thus the weighted estimates over the inner and parabolic regions follow. Over the outer region, we have: \begin{equation*}
        \begin{split}
            (F_2^{\varrho_1} - F_2^{\varrho_2})(s, \tau) & = \left((2-\gamma_-)\frac{\Dot{\varrho}_1(\tau)}{\varrho_1(\tau)} -\frac{1}{2} - \lambda_2 \right)a_2(\tau)\phi_{2, \varrho_1(\tau)} + \left(\frac{s+h_{\varrho_1(\tau)}'h_{\varrho_1(\tau)}}{2(1+(h_{\varrho_1(\tau)}')^2)} - \frac{\Dot{\varrho}_1(\tau)}{\varrho_1(\tau)}s\right)a_2(\tau)\phi_{2, \varrho_1(\tau)}' \\
            & \qquad - \left(\left((2-\gamma_-)\frac{\Dot{\varrho}_2(\tau)}{\varrho_2(\tau)} -\frac{1}{2} - \lambda_2 \right)a_2(\tau)\phi_{2, \varrho_2(\tau)} + \left(\frac{s+h_{\varrho_2(\tau)}'h_{\varrho_2(\tau)}}{2(1+(h_{\varrho_2(\tau)}')^2)} - \frac{\Dot{\varrho}_2(\tau)}{\varrho_2(\tau)}s\right)a_2(\tau)\phi_{2, \varrho_2(\tau)}'\right) \\
            & = a_2(\tau)\left( \mathcal{O}(\varrho_1(\tau)^2s^{-\gamma_-}) - \mathcal{O}(\varrho_2(\tau)^2s^{-\gamma_-}) \right) = a_2(\tau)\mathcal{O}(s^{-\gamma_-})(|\varrho_1(\tau)| + |\varrho_2(\tau)|)|\varrho_1(\tau) - \varrho_2(\tau)|,
        \end{split}
    \end{equation*} where we pick $\tau_0 \ll -1$ small such that $\varrho_0(\tau_0)(1+r_1)s_2 \leqslant s_1 < \infty$, i.e. $[\varrho_i(\tau)s_2, \infty)$ covers in the outer region. Thus: \begin{equation*}
        e^{-\mathfrak{m}\tau}s^{\gamma_--\nu}|(\eta_1F_2^{\varrho_1} - \eta_2F_2^{\varrho_2})(s, \tau)| \lesssim \varrho_0(\tau)^{2\delta}s^{-\nu}\varrho_0(\tau)^2\|\varrho_1-\varrho_2\|_{0, \frac{-\lambda_2}{1+\gamma_-}, \tau_0} \lesssim \varrho_0(\tau)^{2+2\delta}\|\varrho_1-\varrho_2\|_{0, \frac{-\lambda_2}{1+\gamma_-}, \tau_0} \quad s \in [s_1, \infty).
    \end{equation*} Using Lemma \ref{lemma:LinearDiffContractions}, we can estimate the other parts in the unstable error (\ref{eqn:FixedA2ContractionRhoUnstableError}): \begin{equation*}
        \begin{split}
            e^{-\mathfrak{m}\tau}s^{\gamma_--\nu}&\left|(1-\eta_1)\left(\frac{\partial}{\partial \tau} - \mathscr{L}_{h_{\varrho_1(\tau)}}\right)(e^{-\lambda_2\tau}\overline{\varphi}_2) - (1-\eta_2)\left(\frac{\partial}{\partial \tau} - \mathscr{L}_{h_{\varrho_2(\tau)}}\right)(e^{-\lambda_2\tau}\overline{\varphi}_2)\right| \\
            & \lesssim e^{-\mathfrak{m}\tau}s^{\gamma_--\nu}|\eta_1-\eta_2|\left|\left(\frac{\partial}{\partial \tau} - \mathscr{L}_f\right)(e^{-\lambda_2\tau}\overline{\varphi}_2)\right| + \left|(\mathscr{L}_{h_{\varrho_1(\tau)}} - \mathscr{L}_f)(e^{-\lambda-2\tau}\overline{\varphi}_2)\right| \\
            & \qquad + e^{-\mathfrak{m}\tau}s^{\gamma_--\nu}(1-\eta_2)\left|\left(\mathscr{L}_{h_{\varrho_1(\tau)}} - \mathscr{L}_{h_{\varrho_2(\tau)}}\right)(e^{-\lambda_2\tau}\overline{\varphi}_2)\right| \\
            & \lesssim \varrho_0(\tau)^{2\delta}\chi_{s \sim \varrho_0(\tau)^{-\delta}}(\varrho_0(\tau)^{\delta\nu} + \varrho_1(\tau)^{1+\gamma_-} + \varrho_0(\tau)^{(1+\gamma_-)(1+\delta)})\|\varrho_1 - \varrho_2\|_{0, \frac{-\lambda_2}{1+\gamma_-}, \tau_0}; \\
            e^{-\mathfrak{m}\tau}s^{\gamma_--\nu}& \overline{c}a_2(\tau)|(1-\eta_1)\phi_{1, \varrho_1(\tau)} - (1-\eta_2)\phi_{1, \varrho_2(\tau)}| \\
            & \lesssim \varrho_0(\tau)^{2\delta}s^{\gamma_--\nu}\left((1-\eta_1)|\phi_{1, \varrho_1(\tau)} - \phi_{1, \varrho_2(\tau)}| + |\eta_2-\eta_1||\phi_{1, \varrho_2(\tau)}|\right) \\
            & \lesssim \varrho_0(\tau)^{2\delta}\left(\chi_{s\geqslant \varrho_1(\tau)^{-\delta}} + \chi_{s \sim \varrho_0(\tau)^{-\delta}}\right)\frac{s^{\gamma_--\nu}\|\varrho_1-\varrho_2\|_{0, \frac{-\lambda_2}{1+\gamma_-}, \tau_0}}{(\varrho_0(\tau)+s)^{\gamma_-}} \lesssim \varrho_0(\tau)^{\delta(2+\nu)}\|\varrho_1-\varrho_2\|_{0, \frac{-\lambda_2}{1+\gamma_-}, \tau_0}.
        \end{split}
    \end{equation*} Furthermore, via a similarly tedious computation, we obtain a Lipschitz estimate for the commutator error over the outer region: \begin{equation*}
        \begin{split}
            e^{-\mathfrak{m}\tau}s^{\gamma_--\nu}|(\mathcal{E}_{com}^{\varrho_1} - \mathcal{E}_{com}^{\varrho_2})(s, \tau)| &\lesssim e^{-(\lambda_2+\mathfrak{m})\tau}\chi_{s\sim \varrho_0(\tau)^{-\delta}}\left(s^{2-\nu} + \varrho_0(\tau)^{\delta(1+\gamma_-)}s^{-\nu} + \mathcal{O}(\varrho_0^2(\tau)s^{-(2+\nu)}) \right) \|\varrho_1-\varrho_2\|_{0, \frac{-\lambda_2}{1+\gamma_-}, \tau_0} \\
            & \lesssim \varrho_0(\tau)^{2\delta}\left(\varrho_0(\tau)^{-\delta(2-\nu)} + \varrho_0(\tau)^{\delta(1+\gamma_-+\nu)} + \varrho_0(\tau)^{2+\delta(2+\nu)}\right)\|\varrho_1-\varrho_2\|_{0, \frac{-\lambda_2}{1+\gamma_-}, \tau_0} \\
            & \lesssim (\varrho_0(\tau)^{\delta\nu} + \varrho_0(\tau)^{\delta(3+\gamma_-+\nu)} + \varrho_0(\tau)^{2+\delta(4+\nu)})\|\varrho_1-\varrho_2\|_{0, \frac{-\lambda_2}{1+\gamma_-}, \tau_0}.
        \end{split} 
    \end{equation*} Now combining the above gives us the Lipschitz estimate for the full unstable error $E_2^{\varrho_i}$ over the outer region.
\end{proof}
\begin{cor}\label{cor:UnstableErrL2FixA2}
    Continuing in the above setting, we can deduce for each $i=1,2$ and $\tau \leqslant \tau_0$: \begin{equation}
        e^{-\mathfrak{m}\tau}|\langle (E_2^{\varrho_1}-E_2^{\varrho_2})(\cdot, \tau), \varphi_i \rangle| \lesssim \varrho_0(\tau)^{2+2\delta}\|\varrho_1-\varrho_2\|_{1, \frac{-\lambda_2}{1+\gamma_-}, \tau_0}.
    \end{equation}
\end{cor}
\begin{proof}
    Notice from the proof of the above proposition, $E_2^{\varrho_1}-E_2^{\varrho_2}$ splits into $\eta_1(F_2^{\varrho_1} - F_2^{\varrho_2})$ and errors over the transition region $s \sim \varrho_0(\tau)^{-\delta}$. Indeed, since we are working with a Gaussian measure, we have for any $k \in \mathbb{N}$: \begin{equation*}
        \begin{split}
            &\left|\left\langle (1-\eta_1)\left(\frac{\partial}{\partial \tau} - \mathscr{L}_{h_{\varrho_1(\tau)}}\right)(e^{-\lambda_2\tau}\overline{\varphi}_2) - (1-\eta_2)\left(\frac{\partial}{\partial \tau} - \mathscr{L}_{h_{\varrho_2(\tau)}}\right)(e^{-\lambda_2\tau}\overline{\varphi}_2), \varphi_i \right\rangle \right| \\
            & \qquad \quad \lesssim \int \chi_{s \sim \varrho_0(\tau)^{-\delta}} e^{-\lambda_2\tau}s^{-\gamma_-}(s^{-\gamma_-} + s^{2-\gamma_-})\|\varrho_1-\varrho_2\|_{0, \frac{-\lambda_2}{1+\gamma_-}, \tau_0}\, d\mu_f \\
            & \qquad \quad \lesssim e^{-\lambda_2\tau}\varrho_0(\tau)^{k\delta}\|\varrho_1-\varrho_2\|_{0, \frac{-\lambda_2}{1+\gamma_-}, \tau_0} \int \chi_{s \sim \varrho_0(\tau)^{-\delta}} s^{n+1+k}e^{-\frac{n-1}{p-1}\frac{s^2}{4}}\, d\mathcal{L}^1 = \mathcal{O}(e^{-\lambda_2\tau}\varrho_0(\tau)^{k\delta})\|\varrho_1-\varrho_2\|_{0, \frac{-\lambda_2}{1+\gamma_-}, \tau_0}; \\
            & |\langle \overline{c}a_2(\tau)((1-\eta_1)\phi_{1, \varrho_1(\tau)} - (1-\eta_2))\phi_{1, \varrho_2(\tau)}, \varphi_i \rangle| \\
            & \qquad \quad \lesssim \int \chi_{s \gtrsim \varrho_0(\tau)^{-\delta}} e^{-\lambda_2\tau}s^{-\gamma_-}\|\varrho_1-\varrho_2\|_{0, \frac{-\lambda_2}{1+\gamma_-}, \tau_0}\, d\mu_f = \mathcal{O}(e^{-\lambda_2\tau}\varrho_0(\tau)^{k\delta})\|\varrho_1-\varrho_2\|_{0, \frac{-\lambda_2}{1+\gamma_-}, \tau_0}; \\
            & |\langle (\mathcal{E}_{com}^{\varrho_1} - \mathcal{E}_{com}^{\varrho_2})(\cdot, \tau), \varphi_i \rangle| \lesssim \int \chi_{s \sim \varrho_0(\tau)^{-\delta}}e^{-\lambda_2\tau}s^{2-\gamma_-}\|\varrho_1-\varrho_2\|_{0, \frac{-\lambda_2}{1+\gamma_-}, \tau_0}\, d\mu_f = \mathcal{O}(e^{-\lambda_2\tau}\varrho_0(\tau)^{k\delta})\|\varrho_1-\varrho_2\|_{0, \frac{-\lambda_2}{1+\gamma_-}, \tau_0}.
        \end{split}
    \end{equation*} Following a similar argument as in the proof above, we obtain Lipschitz estimates for the $F_2^{\varrho}$ term: \begin{equation*}
        \begin{split}
            |\langle (\eta_1&F_2^{\varrho_1}-\eta_2F_2^{\varrho_2})(\cdot, \tau), \varphi_i \rangle| \leqslant |\langle (\eta_1-\eta_2)F_2^{\varrho_1}, \varphi_i \rangle| + |\langle \eta_2(F_2^{\varrho_1}-F_2^{\varrho_2}), \varphi_i \rangle| \\
            & \lesssim \int \chi_{s \sim \varrho_0(\tau)^{-\delta}}\|\varrho_1-\varrho_2\|_{0, \frac{-\lambda_2}{1+\gamma_-}, \tau_0}|F_2^{\varrho_1}||\varphi_i|\, d\mu_f + \int_0^{\varrho_0(\tau)s_4} |F_2^{\varrho_1} - F_2^{\varrho_2}||\varphi_i|\, d\mu_f + \int_{\varrho_0(\tau)s_4}^{\infty} |F_2^{\varrho_1} - F_2^{\varrho_2}||\varphi_i|\, d\mu_f \\
            & \lesssim \mathcal{O}(e^{-\lambda_2\tau}\varrho_0(\tau)^{k\delta})\|\varrho_1-\varrho_2\|_{0, \frac{-\lambda_2}{1+\gamma_-}, \tau_0} \\
            & \qquad + \int_0^{\varrho_0(\tau)s_4} e^{-\lambda_2\tau}\|\varrho_1-\varrho_2\|_{0, \frac{-\lambda_2}{1+\gamma_-}, \tau_0} s^{n-1-2\gamma_-}\, d\mathcal{L}^1 + \int_{\varrho_0(\tau)s_4}^{\infty} e^{-\lambda_2\tau}\varrho_0(\tau)^2\|\varrho_1-\varrho_2\|_{0, \frac{-\lambda_2}{1+\gamma_-}, \tau_0}s^{-\gamma_-}|\varphi_i|\, d\mu_f \\
            & \lesssim \left(\mathcal{O}(e^{-\lambda_2\tau}\varrho_0(\tau)^{k\delta}) + e^{-\lambda_2\tau}\varrho_0(\tau)^{n-2\gamma_-} + e^{-\lambda_2\tau}\varrho_0(\tau)^2\right)\|\varrho_1-\varrho_2\|_{0, \frac{-\lambda_2}{1+\gamma_-}, \tau_0},
        \end{split}
    \end{equation*} where we notice $n-2\gamma_- > 4$ and pick $s_4 > 0$ such that $\varrho_0(\tau_0)s_4 \geqslant \varrho_i(\tau_0)s_2$ for both $i = 1,2$, e.g. $s_4 = (1+r_2)s_2$.
\end{proof}

\begin{lemma}\label{lemma:DiffProjScaling}
    Let $\varrho_1, \varrho_2$ satisfy Assumption \ref{asumpn:TimeParameter}. Let $g \colon [0, \infty) \times (-\infty, \tau_0] \rightarrow \mathbb{R}$ be arbitrary. Then for all $\tau \leqslant \tau_0$: \begin{equation}
        |(\Pi_{>0}^{\varrho_1} - \Pi_{>0}^{\varrho_2})g| \lesssim \left( \frac{\varrho_0(\tau) + \varrho_0^2(\tau)s^2}{(\varrho_0(\tau) + s)^{\gamma_-}}\chi_{s \lesssim \varrho_0(\tau)^{-\delta}} + \frac{\chi_{s \sim \varrho_0(\tau)^{-\delta}}s^2}{(\varrho_0(\tau)+s)^{\gamma_-}} \right)\left(|\langle g, \varphi_1 \rangle| + |\langle g, \varphi_2 \rangle| \right)\|\varrho_1-\varrho_2\|_{0, \frac{-\lambda_2}{1+\gamma_-}, \tau_0}.
    \end{equation}
\end{lemma}
\begin{proof}
    This is again a straight-forward but tedious computation. Notice first: \begin{equation*}
        \begin{split}
            |(\Pi_{>0}^{\varrho_1} - \Pi_{>0}^{\varrho_2})g(s, \tau)| & \leqslant \left|\frac{\langle \eta_1\phi_{2, \varrho_1(\tau)}, \varphi_2 \rangle}{D_1(\tau)}\phi_{1,\varrho_1(\tau)} - \frac{\langle \eta_2\phi_{2, \varrho_2(\tau)}, \varphi_2 \rangle}{D_2(\tau)}\phi_{1,\varrho_2(\tau)}\right| |\langle g(\cdot, \tau), \varphi_1 \rangle| \\
            & \qquad + \left|\frac{\langle \eta_1\phi_{2, \varrho_1(\tau)}, \varphi_1 \rangle}{D_1(\tau)}\phi_{1,\varrho_1(\tau)} - \frac{\langle \eta_2\phi_{2, \varrho_2(\tau)}, \varphi_1 \rangle}{D_2(\tau)}\phi_{1, \varrho_2(\tau)}\right||\langle g(\cdot, \tau), \varphi_2 \rangle| \\
            & \qquad + \left|\frac{\langle \phi_{1, \varrho_1(\tau)}, \varphi_2 \rangle}{D_1(\tau)}\eta_1\phi_{2, \varrho_1(\tau)} - \frac{\langle \phi_{1, \varrho_2(\tau)}, \varphi_1 \rangle}{D_2(\tau)}\eta_2\phi_{2, \varrho_2(\tau)}\right||\langle g(\cdot, \tau), \varphi_1 \rangle| \\
            & \qquad + \left|\frac{\langle \phi_{1, \varrho_1(\tau)}, \varphi_1 \rangle}{D_1(\tau)}\eta_1\phi_{2, \varrho_1(\tau)} - \frac{\langle \phi_{1, \varrho_2(\tau)}, \varphi_1 \rangle}{D_2(\tau)} \eta_2\phi_{2, \varrho_2(\tau)}\right||\langle g(\cdot, \tau), \varphi_2 \rangle|.
        \end{split}
    \end{equation*} We can use Lemmas \ref{lemma:BasisScalingContraction} and \ref{lemma:BasisScalingContractionL2} to deduce for instance: \begin{equation*}
        \begin{split}
            \left|\frac{\langle \phi_{1, \varrho_1(\tau)}, \varphi_1 \rangle}{D_1(\tau)}\eta_1\phi_{2, \varrho_1(\tau)} - \frac{\langle \phi_{1, \varrho_2(\tau)}, \varphi_1 \rangle}{D_2(\tau)} \eta_2\phi_{2, \varrho_2(\tau)}\right| & \lesssim \frac{|D_1(\tau) - D_2(\tau)|}{D_1(\tau)D_2(\tau)}|\langle \phi_{1,\varrho_1(\tau)}, \varphi_1 \rangle||\eta_1\phi_{2, \varrho_1(\tau)}| \\
            & \qquad + \frac{|\langle \phi_{1, \varrho_1(\tau)} - \phi_{1, \varrho_2(\tau)}, \varphi_1 \rangle|}{D_2(\tau)}|\eta_1\phi_{2, \varrho_1(\tau)}| \\
            & \qquad + \frac{|\langle \phi_{1, \varrho_2(\tau)}, \varphi_1 \rangle|}{D_2(\tau)}|\eta_1\phi_{2, \varrho_1(\tau)} - \eta_2\phi_{2, \varrho_2(\tau)}|,
        \end{split}
    \end{equation*} where we have: \begin{equation*}
        \begin{split}
            \frac{|D_1(\tau) - D_2(\tau)|}{D_1(\tau)D_2(\tau)}|\langle\phi_{1,\varrho_1(\tau)}, \varphi_1 \rangle|& 
            |\eta_1\phi_{2, \varrho_1(\tau)}| \lesssim \mathcal{O}(1)|D_1(\tau) - D_2(\tau)|\frac{\chi_{s \leqslant 2\varrho_1(\tau)}s^2}{(\varrho_1(\tau)+s)^{\gamma_-}} \\
            & \lesssim \frac{\chi_{s \leqslant 2\varrho_1(\tau)}s^2}{(\varrho_1(\tau)+s)^{\gamma_-}}\sum_{i=1,2}\left(|\langle \phi_{1, \varrho_1(\tau)} - \phi_{1, \varrho_2(\tau)}, \varphi_i \rangle| + |\langle \eta_1\phi_{2,\varrho_1(\tau)} - \eta_2\phi_{2, \varrho_2(\tau)}, \varphi_i \rangle|\right) \\
            & \lesssim \frac{\chi_{s \lesssim \varrho_0(\tau)^{-\delta}}\varrho_0(\tau)s^2}{(\varrho_0(\tau)+s)^{\gamma_-}}\|\varrho_1 - \varrho_2\|_{0, \frac{-\lambda_2}{1+\gamma_-}, \tau_0}; \\
            \frac{|\langle \phi_{1, \varrho_1(\tau)} - \phi_{1, \varrho_2(\tau)}, \varphi_1 \rangle|}{D_2(\tau)}&|\eta_1\phi_{2, \varrho_1(\tau)}|  \lesssim \frac{\chi_{s \leqslant 2\varrho_1(\tau)^{-\delta}}s^2}{(\varrho_1(\tau)+s)^{\gamma_-}}\varrho_0(\tau)\|\varrho_1-\varrho_2\|_{0, \frac{-\lambda_2}{1+\gamma_-}, \tau_0}; \\
            \frac{|\langle \phi_{1, \varrho_1(\tau)}, \varphi_1 \rangle|}{D_2(\tau)}|\eta_1\phi_{2, \varrho_1(\tau)} - &\,\eta_2\phi_{2,\varrho_2(\tau)}| \lesssim \mathcal{O}(1)\left(\frac{\chi_{s\sim \varrho_0(\tau)^{-\delta}}s^2}{(\varrho_0(\tau)^{\gamma_-})} + \frac{\chi_{s \lesssim \varrho_0(\tau)^{-\delta}}\varrho_0^2(\tau)s^2}{(\varrho_0(\tau)+s)^{\gamma_-}}\right)\|\varrho_1-\varrho_2\|_{0, \frac{-\lambda_2}{1+\gamma_-}, \tau_0}.
        \end{split}
    \end{equation*} The other terms can be estimated by entirely analogous method.
\end{proof}

\begin{prop}[$\varrho$-Lipschitz estimate]\label{prop:LipScalingEstimate}
    Let $\varrho_1, \varrho_2$ satisfy Assumption \ref{asumpn:TimeParameter} and $u_1, u_2 \in \overline{B}_X(0, R_0)$. Then for all $\tau \leqslant \tau_0$: \begin{equation}\label{eqn:FullErrorFixA2MathFrakMSchauderEst}
        \begin{split}
            e^{-\mathfrak{m}\tau}\|\Pi_{>0}^{\varrho_1}\mathscr{E}_{\tau}^{\varrho_1}(\widetilde{u}_1) - \Pi_{>0}^{\varrho_2}\mathscr{E}_{\tau}^{\varrho_2}(\widetilde{u}_2)\|_{C^{0, \alpha}_{\beta+2}([0,2s_0])}^{HS} & \lesssim \varrho_0(\tau)^{\sigma-\varepsilon}\|u_1-u_2\|_{2, \alpha, \beta}^{(\mathfrak{m})} \\
            & \qquad + \varrho_0(\tau)^{1+\gamma_--2\delta}\|u_1-u_2\|_{2, \alpha}^{(\mathfrak{m})} + \varrho_0(\tau)^{2\delta}\|\varrho_1-\varrho_2\|_{1, \frac{-\lambda_2}{1+\gamma_-}, \tau_0}; \\
            e^{-\mathfrak{m}\tau}\|\Pi_{>0}^{\varrho_1}\mathscr{E}_{\tau}^{\varrho_1}(\widetilde{u}_1) - \Pi_{>0}^{\varrho_2}\mathscr{E}_{\tau}^{\varrho_2}(\widetilde{u}_2)\|_{C^{0, \alpha}([s_0, 2s_1])} & \lesssim \varrho_0(\tau)^{1+\gamma_--2\delta}\|u_1-u_2\|_{2, \alpha}^{(\mathfrak{m})} + \varrho_0(\tau)^{2\delta}\|\varrho_1-\varrho_2\|_{1, \frac{-\lambda_2}{1+\gamma_-}, \tau_0}; \\
            e^{-\mathfrak{m}\tau}\|\Pi_{>0}^{\varrho_1}\mathscr{E}_{\tau}^{\varrho_1}(\widetilde{u}_1) - \Pi_{>0}^{\varrho_2}\mathscr{E}_{\tau}^{\varrho_2}(\widetilde{u}_2)\|_{C^{0, \alpha}_{-\gamma_-+\nu}([s_1, \infty))}^{hom} & \lesssim \varrho_0(\tau)^{1+\gamma_--2\delta}\|u_1-u_2\|_{2, \alpha}^{(\mathfrak{m})} + \varrho_0(\tau)^{\delta\nu}\|\varrho_1-\varrho_2\|_{1, \frac{-\lambda_2}{1+\gamma_-}, \tau_0}.
        \end{split}
    \end{equation} In particular, denoting by $u_i = \mathscr{S}[\varrho_i, a_2](u_i)$ the fixed point of the solution operator associated with $(\varrho_i, a_2)$, we have: \begin{equation}
        \|\mathscr{S}[\varrho_1, a_2](u_1) - \mathscr{S}[\varrho_2, a_2](u_2)\|_{2, \alpha}^{(\mathfrak{m})} = \|u_1-u_2\|_{2, \alpha}^{(\mathfrak{m})} \lesssim \varrho_0(\tau_0)^{\delta\nu}\|\varrho_1-\varrho_2\|_{1, \frac{-\lambda_2}{1+\gamma_-}, \tau_0}.
    \end{equation}
\end{prop}
\begin{proof}
    This is similar to the proof of Proposition \ref{prop:LipA2solution}. Combining Proposition \ref{prop:UnstableErrFixA2} and Lemmas \ref{lemma:QuadErrorLipParam1FixA2}, \ref{lemma:QuadErrorLipParam2FixA2}, \ref{lemma:QuadErrorLipParam3FixA2}, \ref{lemma:LinearErrorParamFixA2} yields: \begin{equation*}
        \begin{split}
            \|\mathscr{E}_{\tau}^{\varrho_1}(\widetilde{u}_1) - \mathscr{E}_{\tau}^{\varrho_2}(\widetilde{u}_2)\|_{0, \alpha, \beta+2}^{(\mathfrak{m})} & \lesssim \varrho_0(\tau)^{\sigma-\varepsilon}\|u_1-u_2\|_{2, \alpha, \beta}^{(\mathfrak{m})} + \varrho_0(\tau)^{2\delta}\|\varrho_1-\varrho_2\|_{1, \frac{-\lambda_2}{1+\gamma_-}, \tau_0}; \\
            \|\mathscr{E}_{\tau}^{\varrho_1}(\widetilde{u}_1) - \mathscr{E}_{\tau}^{\varrho_2}(\widetilde{u}_2)\|_{0, \alpha, P}^{(\mathfrak{m})} & \lesssim e^{-\lambda_2\tau}\|u_1-u_2\|_{2, \alpha, P} + \varrho_0(\tau)^{2\delta}\|\varrho_1-\varrho_2\|_{1, \frac{-\lambda_2}{1+\gamma_-}, \tau_0}; \\
            \|\mathscr{E}_{\tau}^{\varrho_1}(\widetilde{u}_1) - \mathscr{E}_{\tau}^{\varrho_2}(\widetilde{u}_2)\|_{0, \alpha, -\gamma_-+\nu}^{(\mathfrak{m})} & \lesssim e^{-\lambda_2\tau}\|u_1-u_2\|_{2, \alpha, 2-\gamma_-+\nu}^{(\mathfrak{m})} + \varrho_0(\tau)^{\delta\nu}\|\varrho_1-\varrho_2\|_{1, \frac{-\lambda_2}{1+\gamma_-}, \tau_0}.
        \end{split}
    \end{equation*} Now observe that, by linearity, we have on a pointwise level: \begin{equation*}
        |\Pi_{>0}^{\varrho_1}\mathscr{E}_{\tau}^{\varrho_1}(\widetilde{u}_1) - \Pi_{>0}^{\varrho_2}\mathscr{E}_{\tau}^{\varrho_2}(\widetilde{u}_2)| \leqslant |\Pi_{>0}^{\varrho_1}(\mathscr{E}_{\tau}^{\varrho_1}(\widetilde{u}_1) - \mathscr{E}_{\tau}^{\varrho_2}(\widetilde{u}_2))| + |(\Pi_{>0}^{\varrho_1} - \Pi_{>0}^{\varrho_2})\mathscr{E}_{\tau}^{\varrho_2}(\widetilde{u}_2)|.
    \end{equation*} Using Corollaries \ref{cor:QuadErrorLipParam1L2FixA2}, \ref{cor:QuadErrorLipParam2L2FixA2}, \ref{cor:QuadErrorLipParam3L2FixA2}, \ref{cor:LinearErrorParamL2FixA2}, \ref{cor:UnstableErrL2FixA2} and the estimates above for the unprojected error, we obtain weighted estimates for the first term above on the RHS. The second term above can be estimated using the proof of Theorem \ref{thm:SolnOperatorDefn} and Lemma \ref{lemma:DiffProjScaling}, from which (\ref{eqn:FullErrorFixA2MathFrakMSchauderEst}) follows. 
    Now by Theorems \ref{thm9.6}, \ref{thm:LInftyNonConcentrationAncientSoln}, we find $0 < s_* < s^* < \infty$ so that over the inner and outer regions: \begin{equation*}
        \begin{split}
            \|u_1-u_2\|_{2, \alpha, \beta}^{(\mathfrak{m})} & \lesssim \|\Pi_{>0}^{\varrho_1}\mathscr{E}_{\tau}^{\varrho_1}(\widetilde{u}_1) - \Pi_{>0}^{\varrho_2}\mathscr{E}_{\tau}^{\varrho_2}(\widetilde{u}_2)\|_{0, \alpha, \beta+2}^{(\mathfrak{m})} + \|(\mathscr{L}_{h_{\varrho_1(\tau)}} - \mathscr{L}_{h_{\varrho_2(\tau)}})u_2\|_{0, \alpha, \beta+2}^{(\mathfrak{m})} \\
            & \qquad + \|C_{\varrho_1(\tau)}(u_1) - C_{\varrho_2(\tau)}(u_2)\|_{0, \alpha, \beta+2}^{(\mathfrak{m})} + \sup_{\tau \leqslant \tau_0} e^{-\mathfrak{m}\tau}\|(u_1-u_2)(\cdot, \tau)\|_{C^0([s_*, s^*])}; \\
            \|u_1-u_2\|_{2, \alpha, 2-\gamma_-+\nu}^{(\mathfrak{m})} & \lesssim \|\Pi_{>0}^{\varrho_1}\mathscr{E}_{\tau}^{\varrho_1}(\widetilde{u}_1) - \Pi_{>0}^{\varrho_2}\mathscr{E}_{\tau}^{\varrho_2}(\widetilde{u}_2)\|_{0, \alpha, -\gamma_-+\nu}^{(\mathfrak{m})} + \|(\mathscr{L}_{h_{\varrho_1(\tau)}} - \mathscr{L}_{h_{\varrho_2(\tau)}})u_2\|_{0, \alpha, -\gamma_-+\nu}^{(\mathfrak{m})} \\
            & \qquad + \|C_{\varrho_1(\tau)}(u_1) - C_{\varrho_2(\tau)}(u_2)\|_{0, \alpha, -\gamma_-+\nu}^{(\mathfrak{m})} + \sup_{\tau \leqslant \tau_0} e^{-\mathfrak{m}\tau}\|(u_1-u_2)(\cdot, \tau)\|_{C^0([s_*, s^*])}.
        \end{split}
    \end{equation*} Notice by construction, $u_1, u_2$ necessarily satisfy the orthogonality conditions (\ref{eqn:OGcondition12}). Thus the $L^2$-nonconcentration inequality (\ref{eqn:L2NonConcentrationIneqOGCond}), by picking $\delta' \in (0, \mathfrak{m}) \subset (0, -\lambda_2)$, applies to $u_1-u_2$. For brevity, here we write the RHS of (\ref{eqn:FullLinearEqnFixedA2}) as follows: \begin{equation*}
        \mathfrak{E}(\cdot, \tau) = \Pi_{>0}^{\varrho_1}\mathscr{E}_{\tau}^{\varrho_1}(\widetilde{u}_1) - \Pi_{>0}^{\varrho_2}\mathscr{E}_{\tau}^{\varrho_2}(\widetilde{u}_2) + (\mathscr{L}_{h_{\varrho_2(\tau)}} - \mathscr{L}_{h_{\varrho_1(\tau)}})u_2 + (C_{\varrho_1(\tau)}(u_1) - C_{\varrho_2(\tau)}(u_2)).
    \end{equation*} Now using an argument similar to Lemma \ref{lemma:DeGenC0EstLin} and Theorem \ref{thm:existenceSchauder}, we obtain a $C^0$ estimate over the parabolic region: \begin{equation*}
        \begin{split}
            e^{-\mathfrak{m}\tau}\|(u_1-u_2)(\cdot,& \tau)\|_{C^0([s_*, s^*])} \lesssim e^{-\mathfrak{m}\tau}\|(u_1-u_2)(\cdot,\tau)\|_{H^1(\mu_{h_{\varrho_0(\tau)}})} \\
            & \lesssim e^{-(\mathfrak{m} - \delta')\tau} \left(\int_{-\infty}^{\tau} e^{-2\delta't}\|\mathfrak{E}(\cdot, t)\|_{L^2(\mu_{h_{\varrho_0(t)}})}^2\, dt\right)^{\frac{1}{2}} \lesssim \|\mathfrak{E}\|_{0, \alpha, \beta}^{(\mathfrak{m})} + \|\mathfrak{E}\|_{0, \alpha, P}^{(\mathfrak{m})} + \|\mathfrak{E}\|_{0, \alpha, -\gamma_-+\nu}^{(\mathfrak{m})}
        \end{split}
    \end{equation*} where we have picked an arbitrary $\delta' \in (0, \mathfrak{m})$. Substituting the above into the estimate over the inner region gives us: \begin{equation*}
        \begin{split}
            \|u_1-u_2\|_{2, \alpha, \beta}^{(\mathfrak{m})} & \lesssim \|\Pi_{>0}^{\varrho_1}\mathscr{E}_{\tau}^{\varrho_1}(\widetilde{u}_1) - \Pi_{>0}^{\varrho_2}\mathscr{E}_{\tau}^{\varrho_2}(\widetilde{u}_2)\|_{0, \alpha}^{(\mathfrak{m})} + \|(\mathscr{L}_{h_{\varrho_1(\tau)}} - \mathscr{L}_{h_{\varrho_2(\tau)}})u_2\|_{0, \alpha}^{(\mathfrak{m})} + \|C_{\varrho_1(\tau)}(u_1) - C_{\varrho_2(\tau)}(u_2)\|_{0, \alpha}^{(\mathfrak{m})} \\
            & \lesssim \varrho_0(\tau_0)^{\sigma-\varepsilon}\|u_1-u_2\|_{2, \alpha, \beta} + \varrho_0(\tau_0)^{1+\gamma_--2\delta}\|u_1-u_2\|_{2, \alpha}^{(\mathfrak{m})} + \varrho_0(\tau_0)^{\delta\nu}\|\varrho_1-\varrho_2\|_{1, \frac{-\lambda_2}{1+\gamma_-}, \tau_0} \\
            & \quad + \varrho_0(\tau_0)^{\sigma+2\delta}\|u_2\|_{2, \alpha}^{(\kappa)}\|\varrho_1-\varrho_2\|_{0, \frac{-\lambda_2}{1+\gamma_-}, \tau_0} + \varrho_0(\tau_0)^{1-\delta(2-\nu)}(\|u_1-u_2\|_{2, \alpha}^{\mathfrak{m}} + \|u_2\|_{2, \alpha}^{(\kappa)}\|\varrho_1-\varrho_2\|_{0, \frac{-\lambda_2}{1+\gamma_-}, \tau_0}) \\
            & \lesssim \varrho_0(\tau_0)^{\sigma-\varepsilon}\|u_1-u_2\|_{2, \alpha, \beta}^{(\mathfrak{m})} + \varrho_0(\tau)^{1-2\delta}\|u_1-u_2\|_{2, \alpha}^{(\mathfrak{m})} + \varrho_0(\tau_0)^{\delta\nu}\|\varrho_1-\varrho_2\|_{1, \frac{-\lambda_2}{1+\gamma_-}, \tau_0},
        \end{split}
    \end{equation*} where up to picking sufficiently small $\tau_0 \ll -1$, the above can be rearranged to give us: \begin{equation*}
        \|u_1-u_2\|_{2, \alpha, \beta}^{(\mathfrak{m})} \lesssim \varrho_0(\tau)^{1-2\delta}\|u_1-u_2\|_{2, \alpha}^{(\mathfrak{m})} + \varrho_0(\tau_0)^{\delta\nu}\|\varrho_1-\varrho_2\|_{1, \frac{-\lambda_2}{1+\gamma_-}, \tau_0}.
    \end{equation*} Arguing as above over the parabolic and outer regions, we obtain the required global estimate.
\end{proof}

\subsection{Proof of the main theorem}\label{section:MainProof}

We first derive the existence of solution $\widetilde{a}_2$ to (\ref{eqn:a2perturbNonLinear}) with an arbitrary, fixed scaling parameter.

\begin{thm}\label{thm:A2Existence}
    Fix $\varrho = \varrho(\tau)$ satisfying Assumption \ref{asumpn:TimeParameter}. Let $A_2^{\varrho}$ be given by (\ref{eqn:A2FixRhoSolnOp}). Then for $\widetilde{a}_2 \in \overline{B}(0, r_2) \subset C^1_{\kappa_0}((-\infty, \tau_0])$: \begin{equation*}
        \|A_2^{\varrho}[\widetilde{a}_2]\|_{1, \kappa_0, \tau_0} \lesssim \varrho_0(\tau_0)^{(1+\sigma)(1-\delta)}R_0 + \varrho_0(\tau_0)^{\delta}.
    \end{equation*} Moreover, for any $\widetilde{a}_{2,1}, \widetilde{a}_{2,2} \in \overline{B}(0, r_2) \subset C^1_{\kappa_0}((-\infty, \tau_0])$, we can deduce the following Lipschitz estimate: \begin{equation}
        \|A_2^{\varrho}[\widetilde{a}_{2,1}] - A_2^{\varrho}[\widetilde{a}_{2,2}]\|_{1, \kappa_0, \tau_0} \lesssim \varrho_0(\tau_0)^{2\delta\gamma_-}\|\widetilde{a}_{2,1} - \widetilde{a}_{2,2}\|_{0, \kappa_0, \tau_0}.
    \end{equation} In particular, up to picking smaller $\overline{\tau}_0 \ll -1$, the solution operator $A_2^{\varrho}$ defines a contraction of $\overline{B}(0,r_2)$ and thus admits a fixed point $\widetilde{a}_2 = A^{\varrho}_2[\widetilde{a}_2]$, which necessarily defines a solution to (\ref{eqn:a2perturbNonLinear}).
\end{thm}
\begin{proof}
     Writing $a_2 = a_{2,0} + \widetilde{a}_2$ and $u = \mathscr{S}^{\varrho}(\widetilde{a}_2) = \mathscr{S}[\varrho, a_2](u)$ as usual, by (\ref{eqn:L2InnerProdQuadErrorFullKappa}) and Lemma \ref{lemma9.4}, we have for all $\tau \leqslant \tau_0$: \begin{equation*}
        \begin{split}
            e^{\lambda_2\tau}|\langle \mathscr{Q}_{\tau}^{\varrho, a_2}(u), \varphi_2 \rangle| & \lesssim e^{-\lambda_2\tau} + e^{\kappa\tau}(\|u\|_{2, \alpha}^{\kappa, \beta, 2-\gamma_-+\nu} + (\|u\|_{2, \alpha}^{\kappa, \beta, 2-\gamma_-+\nu})^2) \lesssim e^{-\lambda_2\tau} + e^{\kappa\tau}R_0(1+R_0); \\
            e^{\lambda_2\tau}|\langle (\mathscr{L}_{h_{\varrho(\tau)}} - \mathscr{L}_f)u, \varphi_2 \rangle| & \lesssim e^{\lambda_2\tau}\varrho(\tau)\|u(\cdot, \tau)\|_{H^2(\mu_{h_{\varrho(\tau)}})} \lesssim e^{(\kappa+\lambda_2)\tau}\varrho(\tau)\|u\|_{2, \alpha}^{\kappa, \beta, 2-\gamma_-+\nu} \lesssim \varrho_0(\tau)^{1+\sigma}R_0.
        \end{split}
    \end{equation*} Furthermore, from the proof of Theorem \ref{thm:SolnOperatorDefn}, we can deduce: \begin{equation*}
        e^{\lambda_2\tau}|\langle E_2^{\varrho, a_2}(\cdot, \tau), \varphi_2 \rangle| \lesssim \varrho(\tau)^{\delta(2+\gamma_-)}(1+\varrho(\tau)^2+\varrho(\tau)^{1+\gamma_-}) + \varrho(\tau)^2 \lesssim \varrho(\tau)^2 + \varrho(\tau)^{\delta(2+\gamma_-)}.
    \end{equation*} Combining the above estimates on the $L^2(\mu_f)$ inner products, we obtain a pointwise estimate for $A^{\varrho}_2[\widetilde{a}_2]$, i.e. for $\tau \leqslant \tau_0$: \begin{equation*}
        \begin{split}
            e^{-\kappa_0\tau}|A_2^{\varrho}[\widetilde{a}_2](\tau)| & \leqslant e^{-(\kappa_0+\lambda_2)\tau} \int_{-\infty}^{\tau} e^{\lambda_2t}\frac{|F_2[\varrho, \Dot{\varrho}, a_2, u](t)|}{\langle \eta\phi_{2, \varrho(t)}, \varphi_2 \rangle}\, dt \lesssim \varrho_0(\tau)^{-\delta(1+\gamma_-)}\int_{-\infty}^{\tau} e^{\lambda_2t}|F_2[\varrho, \Dot{\varrho}, a_2, u](t)|\, dt \\
            & \lesssim \varrho_0(\tau)^{-\delta(1+\gamma_-)}\int_{-\infty}^{\tau} \left( \varrho_0(t)^{1+\sigma}R_0 + \varrho(t)^2 + \varrho(t)^{\delta(2+\gamma_-)} + e^{-\lambda_2t} + e^{\kappa t}R_0(1+R_0) \right) dt \\
            & \lesssim \varrho_0(\tau)^{1+\sigma-\delta(1+\gamma_-)}R_0 + \varrho_0(\tau)^{\delta} \leqslant \varrho_0(\tau_0)^{1+\sigma-\delta(1+\gamma_-)}R_0 + \varrho_0(\tau_0)^{\delta}; \\
            e^{-\kappa_0\tau}\left|\frac{\partial}{\partial \tau}(A_2^{\varrho}[\widetilde{a}_2](\tau))\right| & \leqslant e^{-\kappa_0\tau}\left(|\lambda_2|\int_{-\infty}^{\tau} e^{-\lambda_2(\tau-t)}\frac{|F_2[\varrho, \Dot{\varrho}, a_2, u](t)|}{\langle \eta\phi_{2, \varrho(t)}, \varphi_2 \rangle}\, dt + \frac{|F_2[\varrho, \Dot{\varrho}, a_2, u](\tau)|}{\langle \eta\phi_{2, \varrho(\tau)}, \varphi_2 \rangle}\right) \\
            & \lesssim \varrho_0(\tau_0)^{1+\sigma-\delta(1+\gamma_-)}R_0 + \varrho_0(\tau_0)^{\delta} + \varrho_0(\tau)^{-\delta(1+\gamma_-)}(e^{\lambda_2\tau}|F_2[\varrho, \Dot{\varrho}, a_2, u](\tau)|) \\
            & \lesssim \varrho_0(\tau_0)^{1+\sigma-\delta(1+\gamma_-)}R_0 + \varrho_0(\tau_0)^{\delta};
        \end{split}
    \end{equation*} where we have used (\ref{cor:cutoffphi2L2Est}) to deduce the above estimates. Thus picking $\overline{\tau}_0 \ll -1$ gives, for any $\tau_0 \leqslant \overline{\tau}_0$, $\|A_2^{\varrho}[\widetilde{a}_2]\|_{1, \kappa_0, \tau_0} \leqslant r_2$ whenever $\widetilde{a}_2 \in \overline{B}(0, r_2) \subset C^0_{\kappa_0}((-\infty, \tau_0])$. Now notice by Theorem \ref{thm:existenceFixedParam}, Propositions \ref{prop:LipA2solution}, \ref{prop:UnstableErrorEsts} and Lemma \ref{lemma:phi1L2estimate}: \begin{equation*}
        \begin{split}
            e^{\lambda_2\tau}|(F_2[\varrho, \Dot{\varrho}, & a_{2,1}, u_1] - F_2[\varrho, \Dot{\varrho}, a_{2,2}, u_2])(\tau)| \lesssim e^{\lambda_2\tau}|\langle (E_2^{a_{2,1}} - E_2^{a_{2,2}})(\cdot, \tau), \varphi_2 \rangle| + e^{\lambda_2\tau}\overline{c}|\widetilde{a}_{2,1}(\tau)-\widetilde{a}_{2,2}(\tau)||\langle \phi_{2,\varrho(\tau)}, \varphi_1 \rangle| \\
            & \qquad \qquad \qquad \qquad \qquad \qquad \quad + e^{\lambda_2\tau}|\langle (\mathscr{Q}_{\tau}^1(\widetilde{u}_1) - \mathscr{Q}_{\tau}^2(\widetilde{u}_2)) + (\mathscr{L}_{h_{\varrho(\tau)}} - \mathscr{L}_f)(u_1-u_2), \varphi_2 \rangle| \\
            & \lesssim (\varrho_0(\tau)^{2+\delta(1+\gamma_-)} + \varrho_0(\tau)^{\delta(1+3\gamma_-)})\|\widetilde{a}_{2,1} - \widetilde{a}_{2,2}\|_{0, \kappa_0, \tau_0} + \mathcal{O}(\varrho(\tau_0))\varrho_0(\tau)^{\delta(3+\gamma_-)}\|\widetilde{a}_{2,1} - \widetilde{a}_{2,2}\|_{0, \kappa_0, \tau_0} \\
            & \quad + \varrho_0(\tau_0)^{1+\gamma_--2\delta}(\|u_1 - u_2\|_{2, \alpha}^{\mathfrak{m}, \beta, 2-\gamma_-+\nu} + \varrho_0(\tau_0)^{\delta(3+\gamma_-)}\|\widetilde{a}_{2,1} - \widetilde{a}_{2,2}\|_{0, \kappa_0, \tau_0}) \\
            & \quad + e^{\lambda_2\tau}\varrho(\tau)\|(u_1-u_2)(\cdot, \tau)\|_{H^2(\mu_{h_{\varrho(\tau)}})} \\
            & \lesssim (\varrho_0(\tau)^{\delta(1+3\gamma_-)} + \varrho_0(\tau)^{\delta(3+\gamma_-)}\mathcal{O}(\varrho(\tau_0)))\|\widetilde{a}_{2,1}-\widetilde{a}_{2,2}\|_{0, \kappa_0, \tau_0} + \varrho_0(\tau)^{1-2\delta}\|u_1-u_2\|_{2, \alpha}^{\mathfrak{m}, \beta, 2-\gamma_-+\nu} \\
            & \lesssim (\varrho_0(\tau)^{\delta(1+3\gamma_-)} + \varrho_0(\tau)^{\delta(3+\gamma_-)}\mathcal{O}(\varrho(\tau_0)))\|\widetilde{a}_{2,1}-\widetilde{a}_{2,2}\|_{0, \kappa_0, \tau_0} + \varrho_0(\tau)^{1+\delta(\gamma_--1+\nu)}\|\widetilde{a}_{2,1} - \widetilde{a}_{2,2}\|_{0, \kappa_0, \tau_0} \\
            & \lesssim (\varrho_0(\tau)^{\delta(1+3\gamma_-)} + \varrho_0(\tau)^{\delta(3+\gamma_-)}\mathcal{O}(\varrho(\tau_0)))\|\widetilde{a}_{2,1}-\widetilde{a}_{2,2}\|_{0, \kappa_0, \tau_0},
        \end{split}
    \end{equation*} which in particular gives us: \begin{equation*}
        \begin{split}
            e^{-\kappa_0\tau}|(A_2^{\varrho}[\widetilde{a}_{2,1}] - A_2^{\varrho}&[\widetilde{a}_{2,2}])(\tau)| \lesssim \varrho_0(\tau)^{-\delta(1+\gamma_-)} \int_{-\infty}^{\tau} e^{\lambda_2t}|F_2[\varrho, \Dot{\varrho}, a_{2,1}, u](t) - F_2[\varrho, \Dot{\varrho}, a_{2,2}, u](t)|\,dt \\
            & \lesssim (\varrho_0(\tau)^{2\delta\gamma_-} + \varrho_0(\tau)^{2\delta}\mathcal{O}(\varrho(\tau_0)))\|\widetilde{a}_{2,1}-\widetilde{a}_{2,2}\|_{0, \kappa_0, \tau_0} \lesssim \varrho_0(\tau_0)^{2\delta\gamma_-}\|\widetilde{a}_{2,1}-\widetilde{a}_{2,2}\|_{0, \kappa_0, \tau_0}.
        \end{split}
    \end{equation*} Again using the Lipschitz estimate on $F_2[\varrho, \Dot{\varrho}, \cdot, \mathscr{S}[\varrho, \cdot](u)]$, an analogous computation gives us: \begin{equation*}
        e^{-\kappa_0\tau}\left|\frac{\partial}{\partial \tau}(A_2^{\varrho}[\widetilde{a}_{2,1}](\tau)) - \frac{\partial}{\partial \tau}(A_2^{\varrho}[\widetilde{a}_{2,1}](\tau))\right| \lesssim \varrho_0(\tau_0)^{2\delta\gamma_-}\|\widetilde{a}_{2,1} - \widetilde{a}_{2,2}\|_{0, \kappa_0, \tau_0},
    \end{equation*} whence up to picking smaller $\tau_0 \ll -1$, $A_2^{\varrho}$ defines a contraction of $\overline{B}(0, r_2) \subset C^1_{\kappa_0}((-\infty, \tau_0])$. Now the existence of a fixed point $\widetilde{a}_2 = A_2^{\varrho}(\widetilde{a}_2)$ follows from standard fixed point theorem, which then necessarily defines a solution to (\ref{eqn:a2perturbNonLinear}).
\end{proof}

By Theorem \ref{thm:A2Existence}, for each fixed $\varrho$ satisfying Assumption \ref{asumpn:TimeParameter}, there exists a solution $\widetilde{a}_2 \in \overline{B}(0, r_2) \subset C^0_{\kappa_0}((-\infty, \tau_0])$ to the equation (\ref{eqn:a2perturbNonLinear}). We will adapt the following abuse of notation and write for the thereby induced mapping: \begin{equation}
    \widetilde{a}_2 \colon \overline{B}(\varrho_0, r_1) \subset C^1_{\frac{-\lambda_2}{1+\gamma_-}}((-\infty, \tau_0]) \longrightarrow \overline{B}(0, r_2) \subset C^0_{-\lambda_2}((-\infty, \tau_0]),
\end{equation} which sends each admissible $\varrho$ to the fixed point $\widetilde{a}_2[\varrho] = A_2^{\varrho}[\widetilde{a}_2]$. By proving a Lipschitz estimate for the induced mapping and using similar argument as in the proof of Theorem \ref{thm:A2Existence}, one can derive the existence of an admissible pair $(\varrho, a_2)$ solving (\ref{eqn:TimeParamODE}), which thus guarantees the orthogonality condition (\ref{eqn:OGcondition12}) for the full non-linear error $\mathscr{E}_{\tau}^{\varrho, a_2}(u)$ with $u = \mathscr{S}[\varrho, a_2](u)$. Notice first the following improved estimate on the deviation between linearisations.

\begin{lemma}[Improved linear estimate]
    Let $\mathfrak{w} \in (-\lambda_2\frac{\gamma_-+\varepsilon}{1+\gamma_-}, \kappa]$ and $u \in \mathcal{CHS}^{2, \alpha}_{\mathfrak{w}, \beta, 2-\gamma_-+\nu}([0, \infty) \times (-\infty, \tau_0])$. Then: \begin{equation}
        e^{-\mathfrak{w}\tau}|\langle (\mathscr{L}_{h_{\varrho(\tau)}} - \mathscr{L}_f)u, \varphi_i \rangle_{L^2(\mu_f)}| \lesssim \varrho(\tau)^{1+\gamma_-}\|u\|_{2, \alpha}^{(\mathfrak{w})} \quad \text{ for all }\,\, \tau \leqslant \tau_0.
    \end{equation}
\end{lemma}
\begin{proof}
    This follows from a straight-forward computation. Notice first by splitting into different regions: \begin{equation*}
        |\langle (\mathscr{L}_{h_{\varrho(\tau)}} - \mathscr{L}_f)u, \varphi_i \rangle| \leqslant \int_0^{2s_0} |(\mathscr{L}_{h_{\varrho(\tau)}} - \mathscr{L}_f)u||\varphi_i|\, d\mu_f + \int_{s_0}^{2s_1} |(\mathscr{L}_{h_{\varrho(\tau)}} - \mathscr{L}_f)u||\varphi_i|\, d\mu_f + \int_{s_1}^{\infty} |(\mathscr{L}_{h_{\varrho(\tau)}} - \mathscr{L}_f)u||\varphi_i|\, d\mu_f. 
    \end{equation*} The remainder of the proof follows the usual strategy similar to for instance the proof for Corollary \ref{cor:L2LinearErrorLipschitz}. Indeed, notice: \begin{equation*}
        \begin{split}
            \int_0^{2s_0} &|(\mathscr{L}_{h_{\varrho(\tau)}} - \mathscr{L}_f)u||\varphi_i|\, d\mu_f \lesssim \varrho(\tau)^{1+\gamma_-}\int_0^{2s_0} \frac{s^{-1}|u''| + (1+s^{-2})|u'| + s^{-3}|u|}{(\varrho(\tau)+s)^{\gamma_-}}s^{n-1-\gamma_-}d\mathcal{L}^1 \\
            & \lesssim e^{\mathfrak{w}\tau}\varrho(\tau)^{1+\gamma_-}\|u\|_{2, \alpha, \beta}^{(\mathfrak{w})}\underbrace{ \int_0^{2s_0} \left(s^{n-1-(3\gamma_-+3+\varepsilon)} + s^{n-1-(3\gamma_-+1+\varepsilon)}\right) d\mathcal{L}^1 }_{< \infty} \lesssim e^{\mathfrak{w}\tau}\varrho(\tau)^{1+\gamma_-}\|u\|_{2, \alpha, \beta}^{(\mathfrak{w})},
        \end{split}
    \end{equation*} which follows from (\ref{eqn9.18}). The estimates over the parabolic and outer regions are similar and hence omitted.
\end{proof}

\begin{prop}[Contraction of $\widetilde{a}_2$]\label{prop:a2ContractionRho}
    Let $\varrho_1, \varrho_2$ satisfy Assumption \ref{asumpn:TimeParameter}. Then we have: \begin{equation}
        \|\widetilde{a}_2[\varrho_1] - \widetilde{a}_2[\varrho_2]\|_{1, \kappa_0, \tau_0} \lesssim \varrho_0(\tau_0)^{\gamma_--\delta(1+\gamma_--\nu)}\|\varrho_1 - \varrho_2\|_{1, \frac{-\lambda_2}{1+\gamma_-}, \tau_0}.
    \end{equation}
\end{prop}
\begin{proof}
    Throughout the proof, for simplicity, we shall denote by $\widetilde{a}_{2,i} = \widetilde{a}_2[\varrho_i]$ the fixed point of the mapping $A_2^{\varrho_i}$ and write $a_{2,i} = a_{2,0} + \widetilde{a}_{2,i}$, $u_{i,j} = \mathscr{S}[\varrho_i, a_{2,j}](u_{i,j})$ as usual for each $i = 1,2$. Now notice for all $\tau \leqslant \tau_0$: \begin{equation*}
        \begin{split}
            |\widetilde{a}_{2,1}(\tau) - \widetilde{a}_{2,2}(\tau)| & \leqslant \int_{-\infty}^{\tau} e^{-\lambda_2(\tau-t)}\left|\frac{\langle F_2[\varrho_1, \Dot{\varrho}_1, a_{2,1}, u_{1,1}](t)}{\langle \eta_1\phi_{2, \varrho_1(t)}, \varphi_2 \rangle} - \frac{F_2[\varrho_2, \Dot{\varrho}_2, a_{2,2}, u_{2,2}](t)}{\langle \eta_2\phi_{2, \varrho_2(t)}, \varphi_2\rangle} \right| \, dt \\
            & \leqslant \int_{-\infty}^{\tau} e^{-\lambda_2(\tau-t)}\frac{|F_2[\varrho_1, \Dot{\varrho}_1, a_{2,1}, u_{1,1}](t) - F_2[\varrho_2, \Dot{\varrho}_2, a_{2,2}, u_{2,2}](t)|}{\langle \eta_1\phi_{2, \varrho_1(t)}, \varphi_2 \rangle}\, dt \\
            & \qquad + \int_{-\infty}^{\tau} e^{-\lambda_2(\tau-t)}|F_2[\varrho_2, \Dot{\varrho}_2, a_{2,2}, u_{2,2}](t)|\frac{|\langle \eta_1\phi_{2, \varrho_1(t)} - \eta_2\phi_{2, \varrho_2(t)}, \varphi_2 \rangle|}{\langle \eta_1\phi_{2, \varrho_1(t)}, \varphi_2 \rangle\langle \eta_2\phi_{2, \varrho_2(t)}, \varphi_2 \rangle}\, dt.
        \end{split}
    \end{equation*} The second term above can be estimated using Lemma \ref{lemma:BasisScalingContractionL2} and the first part of Theorem \ref{thm:A2Existence} as follows: \begin{equation*}
        \begin{split}
            e^{-\kappa_0\tau}\int_{-\infty}^{\tau} & |F_2[\varrho_2, \Dot{\varrho}_2, a_{2,2}, u_{2,2}](t)|\frac{|\langle \eta_1\phi_{2, \varrho_1(t)} - \eta_2\phi_{2, \varrho_2(t)}, \varphi_2 \rangle|}{\langle \eta_1\phi_{2, \varrho_1(t)}, \varphi_2 \rangle\langle \eta_2\phi_{2, \varrho_2(t)}, \varphi_2 \rangle}\, dt \\
            & \lesssim e^{-(\kappa_0+\lambda_2)\tau} \int_{-\infty}^{\tau} \left(\varrho_0(t)^{1+\sigma}R_0 + \varrho_0(t)^{\delta(2+\gamma_-)}\right) |\langle \eta_1\phi_{2, \varrho_1(t)} - \eta_2\phi_{2, \varrho_2(t)}, \varphi_2 \rangle|\, dt \\
            & \lesssim \varrho_0(\tau)^{-\delta(1+\gamma_-)} \|\varrho_1-\varrho_2\|_{0, \frac{-\lambda_2}{1+\gamma_-}, \tau_0} \int_{-\infty}^{\tau} \left(\varrho_0(t)^{3+\sigma}R_0 + \varrho_0(t)^{2+\delta(2+\gamma_-)}\right)\, dt \lesssim \varrho_0(\tau)^{2+\delta}\|\varrho_1-\varrho_2\|_{0, \frac{-\lambda_2}{1+\gamma_-}, \tau_0}.
        \end{split}
    \end{equation*} Now writing $F_2^{i,j} = F_2[\varrho_i, \Dot{\varrho}_i, a_{2, j}, u_{i,j}]$, we notice the following pointwise estimate: \begin{equation*}
        \begin{split}
            |F_2^{1,1}(\tau) - F_2^{2,2}(\tau)| & \lesssim |\langle \mathscr{Q}_{\tau}^{\varrho_1, a_{2,1}}(\widetilde{u}_{1,1}) - \mathscr{Q}_{\tau}^{\varrho_2, a_{2,2}}(\widetilde{u}_{2,2}), \varphi_2 \rangle| + |\langle (E_2^{\varrho_1, a_{2,1}} - E_2^{\varrho_2, a_{2,2}})(\cdot, \tau), \varphi_2 \rangle| \\
            & \qquad + |\langle (\mathscr{L}_{h_{\varrho_1(\tau)}} - \mathscr{L}_f)u_{1,1} - (\mathscr{L}_{h_{\varrho_2(\tau)}} - \mathscr{L}_f)u_{2,2}, \varphi_2 \rangle| + |\langle a_{2,1}(\tau)\phi_{1, \varrho_1(\tau)} - a_{2,2}(\tau)\phi_{1, \varrho_2(\tau)}, \varphi_2\rangle| \\
            & \qquad + \left|\left((1+\gamma_-)\frac{\Dot{\varrho}_1(\tau)}{\varrho_1(\tau)} + \lambda_1\right)\varrho_1(\tau)^{1+\gamma_-}\langle \phi_{1, \varrho_1(\tau)} - \phi_{1, \varrho_2(\tau)}, \varphi_2 \rangle\right| \\
            & \qquad + |\langle \phi_{1, \varrho_2(\tau)}, \varphi_2 \rangle|\left(\left|\frac{\Dot{\varrho}_1(\tau)}{\varrho_1(\tau)}\varrho_1(\tau)^{1+\gamma_-} - \frac{\Dot{\varrho}_2(\tau)}{\varrho_2(\tau)}\varrho_2(\tau)^{1+\gamma_-}\right| + |\varrho_1(\tau)^{1+\gamma_-} - \varrho_2(\tau)^{1+\gamma_-}|\right)
        \end{split}
    \end{equation*} Following a similar argument as in the above proof using Corollaries \ref{cor:a2LipschitzQuadError1L2}, \ref{cor:a2LipschitzQuadError2L2}, \ref{cor:a2LipschitzQuadError3L2}, \ref{cor:a2LipschitzLinErrorL2}, \ref{cor:QuadErrorLipParam1L2FixA2}, \ref{cor:QuadErrorLipParam2L2FixA2}, \ref{cor:QuadErrorLipParam3L2FixA2}, \ref{cor:LinearErrorParamL2FixA2}, we obtain: \begin{equation*}
        \begin{split}
            |\langle \mathscr{Q}_{\tau}^{\varrho_1, a_{2,1}}&(\widetilde{u}_{1,1}) - \mathscr{Q}_{\tau}^{\varrho_2, a_{2,2}}(\widetilde{u}_{2,2}), \varphi_2 \rangle| \leqslant |\langle \mathscr{Q}_{\tau}^{\varrho_1, a_{2,1}}(\widetilde{u}_{1,1}) - \mathscr{Q}_{\tau}^{\varrho_1, a_{2,2}}(\widetilde{u}_{1,2}), \varphi_2 \rangle| + |\langle \mathscr{Q}_{\tau}^{\varrho_1, a_{2,2}}(\widetilde{u}_{1,2}) - \mathscr{Q}_{\tau}^{\varrho_2, a_{2,2}}(\widetilde{u}_{2,2}), \varphi_2 \rangle| \\
            & \lesssim e^{(-\lambda_2+\mathfrak{m})\tau}\left(\|u_{1,1} - u_{1,2}\|_{2, \alpha}^{(\mathfrak{m})} + \varrho_0(\tau)^{\delta(3+\gamma_-)}\|\widetilde{a}_{2,1} - \widetilde{a}_{2,2}\|_{0, \kappa_0, \tau_0}\right) \\
            & \qquad \quad + e^{(-\lambda_2+\mathfrak{m})\tau}\|u_{1,2} - u_{2,2}\|_{2, \alpha}^{(\mathfrak{m})} + \varrho_0(\tau)^{1+\gamma_-+2\delta}\|\varrho_1-\varrho_2\|_{0, \frac{-\lambda_2}{1+\gamma_-}, \tau_0} \\
            & \lesssim e^{(-\lambda_2+\mathfrak{m})\tau}\left((\varrho_0(\tau_0)^{\delta(1+\gamma_-+\nu)} + \varrho_0(\tau)^{2\delta})\|\widetilde{a}_{2,1} - \widetilde{a}_{2,2}\|_{0, \kappa_0, \tau_0} + (\varrho_0(\tau_0)^{\delta\nu} + \varrho_0(\tau)^{2\delta})\|\varrho_1-\varrho_2\|_{0, \frac{-\lambda_2}{1+\gamma_-}, \tau_0}\right),
        \end{split}
    \end{equation*} where we have used Proposition \ref{prop:LipA2solution} and \ref{prop:LipScalingEstimate} to derive the last inequality above. Now using Corollary \ref{cor:UnstableErrL2FixA2} and Proposition \ref{prop:UnstableErrorEsts}: \begin{equation*}
        \begin{split}
            |\langle (E_2^{\varrho_1, a_{2,1}} - E_2^{\varrho_2, a_{2,2}})(\cdot, \tau), \varphi_2 \rangle| & \lesssim |\langle (E_2^{\varrho_1, a_{2,1}} - E_2^{\varrho_1, a_{2,2}})(\cdot, \tau), \varphi_2 \rangle| + |\langle (E_2^{\varrho_1, a_{2,2}} - E_2^{\varrho_2, a_{2,2}})(\cdot, \tau), \varphi_2 \rangle| \\
            & \lesssim e^{\kappa_0\tau}\varrho_0(\tau)^{\delta\gamma_-}\|\widetilde{a}_{2,1} - \widetilde{a}_{2,2}\|_{0, \kappa_0, \tau_0} + e^{-\lambda_2\tau}\varrho_0(\tau)^2\|\varrho_1-\varrho_2\|_{1, \frac{-\lambda_2}{1+\gamma_-}, \tau_0}.
        \end{split}
    \end{equation*} Moreover, we obtain estimates of the remaining terms via a straight-forward computation: \begin{equation*}
        \begin{split}
            |\langle &(\mathscr{L}_{h_{\varrho_1(\tau)}} - \mathscr{L}_f)u_{1,1} - (\mathscr{L}_{h_{\varrho_2(\tau)}} - \mathscr{L}_f)u_{2,2}, \varphi_2 \rangle| \leqslant |\langle (\mathscr{L}_{h_{\varrho_1(\tau)}} - \mathscr{L}_f)(u_{1,1} - u_{2,2}), \varphi_2 \rangle| + |\langle (\mathscr{L}_{h_{\varrho_1(\tau)}} - \mathscr{L}_{h_{\varrho_2(\tau)}})u_{2,2}, \varphi_2 \rangle| \\
            & \quad \lesssim \varrho_1(\tau)^{1+\gamma_-}e^{\mathfrak{m}\tau}\|u_{1,1} - u_{2,2}\|_{2, \alpha}^{(\mathfrak{m})} + e^{(-\lambda_2+\kappa)\tau}\|u_{2,2}\|_{2, \alpha}^{(\kappa)}\|\varrho_1-\varrho_2\|_{0, \frac{-\lambda_2}{1+\gamma_-}, \tau_0} \\
            & \quad \lesssim e^{(-\lambda_2+\mathfrak{m})\tau} 
            (\|u_{1,1} - u_{1,2}\|_{2, \alpha}^{(\mathfrak{m})} + \|u_{1,2} - u_{2,2}\|_{2, \alpha}^{(\mathfrak{m})}) + e^{(-\lambda_2+\kappa)\tau}\|\varrho_1-\varrho_2\|_{0, \frac{-\lambda_2}{1+\gamma_-}, \tau_0} \\
            & \quad \lesssim e^{(-\lambda_2+\mathfrak{m})\tau}(\varrho_0(\tau_0)^{\delta(1+\gamma_-+\nu)}\|\widetilde{a}_{2,1} - \widetilde{a}_{2,2}\|_{0, \kappa_0, \tau_0} + \varrho_0(\tau_0)^{\delta\nu}\|\varrho_1-\varrho_2\|_{1, \frac{-\lambda_2}{1+\gamma_-}, \tau_0}) + e^{(-\lambda_2+\kappa)\tau}\|\varrho_1-\varrho_2\|_{0, \frac{-\lambda_2}{1+\gamma_-}, \tau_0}; \\
            |\langle & a_{2,1}(\tau)\phi_{1, \varrho_1(\tau)} - a_{2,2}(\tau)\phi_{1, \varrho_2(\tau)}, \varphi_2 \rangle| \leqslant a_{2,1}(\tau)|\langle \phi_{1, \varrho_1(\tau)} - \phi_{1, \varrho_2(\tau)}, \varphi_2 \rangle| + |\widetilde{a}_{2,1}(\tau) - \widetilde{a}_{2,2}(\tau)| |\langle \phi_{1, \varrho_2(\tau)}, \varphi_2 \rangle| \\
            & \quad \lesssim e^{-\lambda_2\tau}\varrho_0(\tau)\|\varrho_1-\varrho_2\|_{0, \frac{-\lambda_2}{1+\gamma_-}, \tau_0} + e^{\kappa_0\tau}\mathcal{O}(\varrho_2(\tau))\|\widetilde{a}_{2,1} - \widetilde{a}_{2,2}\|_{0, \kappa_0, \tau_0}; \\
            |(&(1+\gamma_-)\Dot{\varrho}_1(\tau)/\varrho_1(\tau) + \lambda_1)\varrho_1(\tau)^{1+\gamma_-}\langle \phi_{1, \varrho_1(\tau)} - \phi_{1, \varrho_2(\tau)}, \varphi_2 \rangle| \lesssim e^{-\lambda_2\tau}\varrho_0(\tau)\|\varrho_1-\varrho_2\|_{0, \frac{-\lambda_2}{1+\gamma_-}, \tau_0}; \\
            |\langle & \phi_{1, \varrho_2(\tau)}, \varphi_2 \rangle|\left(\left|\frac{\Dot{\varrho}_1(\tau)}{\varrho_1(\tau)}\varrho_1(\tau)^{1+\gamma_-} - \frac{\Dot{\varrho}_2(\tau)}{\varrho_2(\tau)}\varrho_2(\tau)^{1+\gamma_-}\right| + |\varrho_1(\tau)^{1+\gamma_-} - \varrho_2(\tau)^{1+\gamma_-}|\right) \lesssim e^{-\lambda_2\tau}\mathcal{O}(\varrho_2(\tau))\|\varrho_1-\varrho_2\|_{1, \frac{-\lambda_2}{1+\gamma_-}, \tau_0}.
        \end{split}
    \end{equation*} Now combining the above estimates, we obtain for all $\tau \leqslant \tau_0$: \begin{equation*}
        \begin{split}
            e^{-\kappa_0\tau}&\int_{-\infty}^{\tau} e^{-\lambda_2(\tau-t)} \frac{|F_2[\varrho_1, \Dot{\varrho}_1, a_{2,1}, u_{1,1}](t) - F_2[\varrho_2, \Dot{\varrho}_2, a_{2,2}, u_{2,2}](t)|}{\langle \eta_1\phi_{2, \varrho_1(t)}, \varphi_2 \rangle} \, dt \\
            & \lesssim \varrho_0(\tau)^{-\delta(1+\gamma_-)} \int_{-\infty}^{\tau} e^{\lambda_2t}\mathcal{O}(1)(e^{\kappa_0t}\varrho_0(t)^{\delta\gamma_-} + e^{(-\lambda_2+\mathfrak{m})t}\varrho_0(\tau_0)^{\delta(1+\gamma_-+\nu)}\|\widetilde{a}_{2,1} - \widetilde{a}_{2,2}\|_{0, \kappa_0, \tau_0}\, dt \\
            & \qquad + \varrho_0(\tau)^{-\delta(1+\gamma_-)} \int_{-\infty}^{\tau} e^{\lambda_2t}\mathcal{O}(1)(e^{(-\lambda_2+\mathfrak{m})t}\varrho_0(\tau_0)^{\delta\nu} + e^{-\lambda_2t}\varrho_0(t)^2)\|\varrho_1-\varrho_2\|_{1, \frac{-\lambda_2}{1+\gamma_-}, \tau_0}\, dt \\
            & \lesssim \varrho_0(\tau)^{-\delta(1+\gamma_-)}\int_{-\infty}^{\tau} \left( \varrho_0(t)^{\delta(1+2\gamma_-)}\|\widetilde{a}_{2,1} - \widetilde{a}_{2,2}\|_{0, \kappa_0, \tau_0} + \varrho_0(t)^{\gamma_-}\varrho_0(\tau_0)^{\delta\nu}\|\varrho_1-\varrho_2\|_{1, \frac{-\lambda_2}{1+\gamma_-}, \tau_0}\right) dt \\
            & \lesssim \varrho_0(\tau_0)^{\delta\gamma_-}\|\widetilde{a}_{2,1} - \widetilde{a}_{2,2}\|_{0, \kappa_0, \tau_0} + \varrho_0(\tau_0)^{\gamma_--\delta(1+\gamma_--\nu)}\|\varrho_1 - \varrho_2\|_{1, \frac{-\lambda_2}{1+\gamma_-}, \tau_0}.
        \end{split}
    \end{equation*} Now it suffices to pick $\delta \ll 1$ small with $\delta(1+\gamma_--\nu) < \gamma_-$, which then gives us for all $\tau \leqslant \tau_0$: \begin{equation*}
        e^{-\kappa_0\tau}|\widetilde{a}_{2,1}(\tau) - \widetilde{a}_{2,2}(\tau)| \lesssim \left( \varrho_0(\tau_0)^{\gamma_--\delta(1+\gamma_--\nu)} + \varrho_0(\tau)^{2+\delta}\right)\|\varrho_1-\varrho_2\|_{1, \frac{-\lambda_2}{1+\gamma_-}, \tau_0} + \varrho_0(\tau_0)^{\delta\gamma_-}\|\widetilde{a}_{2,1} - \widetilde{a}_{2,2}\|_{0, \kappa_0, \tau_0}.
    \end{equation*} up to picking $\tau_0 \ll -1$ sufficiently small, we can rearrange the above to obtain a weighted $C^0$ Lipschitz estimate for $\widetilde{a}_2[\cdot]$. Now it remains to notice via a straight-forward computation: \begin{equation*}
        |\Dot{\widetilde{a}}_{2,1}(\tau) - \Dot{\widetilde{a}}_{2,2}(\tau)| \leqslant |\lambda_2||\widetilde{a}_{2,1}(\tau) - \widetilde{a}_{2,2}(\tau)| + \left|\frac{F_2[\varrho_1, \Dot{\varrho}_1, a_{2,1}, u_{1,1}](\tau)}{\langle \eta_1\phi_{2,\varrho_1(\tau)}, \varphi_2 \rangle} - \frac{F_2[\varrho_2, \Dot{\varrho}_2, a_{2,2}, u_{2,2}](\tau)}{\langle \eta_1\phi_{2,\varrho_2(\tau)}, \varphi_2 \rangle}\right|,
    \end{equation*} which gives us via an entirely analogous computation using the Lipschitz estimates on $F_2$: \begin{equation*}
        \left\|\Dot{\widetilde{a}}_{2,1} - \Dot{\widetilde{a}}_{2,2} \right\|_{0, \kappa_0, \tau_0} \lesssim \varrho_0(\tau_0)^{\gamma_--\delta(1+\gamma_--\nu)}\|\varrho_1-\varrho_2\|_{1, \frac{-\lambda_2}{1+\gamma_-}, \tau_0}. \qedhere
    \end{equation*} 
\end{proof}


The ansatz in Assumption \ref{asumpn:TimeParameter} for the scaling parameter guarantees that any admissible $\varrho$ is a lower-order perturbation of some scalar multiple of $\varrho_0$, which also allows us to linearise the equation for $\varrho$. Indeed, we obtain under the ansatz $\varrho(\tau) = \varrho[w](\tau) = \varrho_0(\tau)(\overline{c}/\varrho_0(0)^{1+\gamma_-} + w(\tau))^{\frac{1}{1+\gamma_-}}$, the ODE for $\varrho$ becomes: \begin{equation}\label{eqn:WNonLinearEqn}
    \Dot{w}(\tau) - w(\tau) = -\frac{\overline{c}}{\overline{c}_0}\frac{\widetilde{a}_2[w](\tau)}{\varrho_0(\tau)^{1+\gamma_-}} + \frac{F_1[\varrho, \Dot{\varrho}, a_2[\varrho], \Dot{a}_2[\varrho], u]}{\varrho_0(\tau)^{1+\gamma_-}} = -\frac{\overline{c}}{\overline{c}_0}\frac{\widetilde{a}_2[w]}{\varrho_0(\tau)^{1+\gamma_-}} + \frac{F_1[w, \Dot{w}](\tau)}{\overline{c}_0\varrho_0(\tau)^{1+\gamma_-}}.
\end{equation} The above equation admits the following solution operators for fixed $w \in C^1_{\frac{-2\delta\lambda_2}{1+\gamma_-}}((-\infty, \tau_0])$: \begin{equation}\label{eqn:WSolnOp}
    \mathscr{W}[w](\tau) := \frac{\overline{c}}{\overline{c}_0}\int_{\tau}^{\tau_0} e^{\tau-t}\frac{\widetilde{a}_2[w](t)}{\varrho_0(t)^{1+\gamma_-}}\, dt - \int_{\tau}^{\tau_0} e^{\tau-t}\frac{F_1[w](t)}{\overline{c}_0\varrho_0(t)^{1+\gamma_-}\langle \phi_{1, \varrho[w](t)}, \varphi_1 \rangle}\, dt,
\end{equation} where we write for brevity $\widetilde{a}_2[w] = \widetilde{a}_2[\varrho[w]]$ and $F_1[w] = F_1[\varrho[w], \Dot{\varrho}[w], a_2[w], \Dot{a}_2[w], u]$ with $u = \mathscr{S}[\varrho[w], a_2[w]](u)$ the solution to the equation (\ref{eqn:NonLinearNonLocalPrjectedError}) associated with the parameter pair $(\varrho[w], a_2[w])$. We will first show that all $\varrho$-Lipschitz estimates above carry over to a Lipschitz estimate for the perturbation term $w \in C^1_{\frac{-\delta\lambda_2}{1+\gamma_-}}((-\infty, \tau_0])$.

\begin{lemma}\label{lemma:RhoAnsatz}
    Let $\tau_0 \leqslant \overline{\tau}_0 \ll -1$ be arbitrary and $\varrho_1, \varrho_2 \in C^1_{\frac{-\lambda_2}{1+\gamma_-}}((-\infty, \tau_0])$ given as follows: \begin{equation}
        \varrho_i(\tau) = \varrho_0(\tau)\left( \overline{c}/\varrho_0(0)^{1+\gamma_-} + w_i(\tau)\right)^{\frac{1}{1+\gamma_-}},
    \end{equation} for $i=1,2$, where $w_i(\tau) \searrow 0$ as $\tau \rightarrow -\infty$. Then we have for all $\tau \leqslant \tau_0$: \begin{equation}
        \frac{|\varrho_1(\tau) - \varrho_2(\tau)|}{\varrho_0(\tau)} + \frac{|\Dot{\varrho}_1(\tau) - \Dot{\varrho}_2(\tau)|}{\varrho_0(\tau)} \lesssim |w_1(\tau) - w_2(\tau)| + |\Dot{w}_1(\tau) - \Dot{w}_2(\tau)|.
    \end{equation}
\end{lemma}
\begin{rmk}
    Notice the above ansatz guarantees that, up to picking smaller $\tau_0 \ll -1$, we can find some constants $c_1, c_2 > 0$ such that $c_1\varrho_0(\tau) \leqslant \varrho(\tau) \leqslant c_2\varrho_0(\tau)$ for all $\tau \leqslant \tau_0$. Thus Lemma \ref{lemma:comparableWeightsInner} applies.
\end{rmk}
\begin{proof}
     This follows from a computation. Indeed, by the mean-value theorem with $x \mapsto x^{\frac{1}{1+\gamma_-}}$, up to picking smaller $\tau_0 \ll -1$: \begin{equation*}
        \begin{split}
            \frac{|\varrho_1(\tau) - \varrho_2(\tau)|}{\varrho_0(\tau)} & = \left|\left(\frac{\overline{c}}{\varrho_0(0)^{1+\gamma_-}} + w_1(\tau)\right)^{\frac{1}{1+\gamma_-}} - \left(\frac{\overline{c}}{\varrho_0(0)^{1+\gamma_-}} + w_2(\tau) \right)^{\frac{1}{1+\gamma_-}}\right| \\
            & \leqslant \frac{1}{1+\gamma_-}\left(\frac{2\varrho_0(0)^{1+\gamma_-}}{\overline{c}}\right)^{\frac{\gamma_-}{1+\gamma_-}}|w_1(\tau) - w_2(\tau)| \lesssim |w_1(\tau) - w_2(\tau)|. 
        \end{split}
    \end{equation*} Similarly, we can again compute using the mean-value theorem with $x \mapsto x^{\frac{\gamma_-}{1+\gamma_-}}$ and $x \mapsto x^{\frac{1}{1+\gamma_-}}$: \begin{equation*}
        \begin{split}
            \frac{|\Dot{\varrho}_1(\tau) - \Dot{\varrho}_2(\tau)|}{\varrho_0(\tau)} & = \frac{\Dot{\varrho}_0(\tau)}{\varrho_0(\tau)}\left|\left(\frac{\overline{c}}{\varrho_0(0)^{1+\gamma_-}} + w_1(\tau)\right)^{\frac{1}{1+\gamma_-}} - \left(\frac{\overline{c}}{\varrho_0(0)^{1+\gamma_-}} + w_2(\tau)\right)^{\frac{1}{1+\gamma_-}}\right| \\
            & \qquad + \left| \frac{\Dot{w}_1(\tau)}{(\overline{c}/\varrho_0(0)^{1+\gamma_-} + w_1(\tau))^{\frac{\gamma_-}{1+\gamma_-}}} - \frac{\Dot{w}_2(\tau)}{(\overline{c}/\varrho_0(0)^{1+\gamma_-} + w_2(\tau))^{\frac{\gamma_-}{1+\gamma_-}}} \right|\\
            & \lesssim |w_1(\tau) - w_2(\tau)| + |\Dot{w}_1(\tau) - \Dot{w}_2(\tau)|,
        \end{split}
    \end{equation*} which follows since by assumption $w_i$ are bounded in the $C^1$ sense over $(-\infty, \tau_0]$.
\end{proof}
\begin{cor}
    Let $w_1, w_2 \in C^1_{\frac{-\delta\lambda_2}{1+\gamma_-}}((-\infty, \tau_0])$. Then we have: \begin{equation}
        \|\widetilde{a}_2[\varrho[w_1]] - \widetilde{a}_2[\varrho[w_2]]\|_{1, \kappa_0, \tau_0} \lesssim \varrho_0(\tau_0)^{\gamma_- - \delta(\gamma_--\nu)}\|w_1-w_2\|_{1, \frac{-\delta\lambda_2}{1+\gamma_-}, \tau_0}.
    \end{equation}
\end{cor}

We are now ready to derive the existence of solution $w \in C^1_{\frac{-\delta\lambda_2}{1+\gamma_-}}((-\infty, \tau_0])$ to (\ref{eqn:WNonLinearEqn}), which in turn provides us with an admissible solution pair $(\varrho[w], a_2[w])$ to (\ref{eqn:TimeParamODE}). In particular, we obtain an ancient solution to the full rescaled flow equation as given in (\ref{eqn:RMCFAnsatzRhoA2}) with prescribed asymptotics over each region under $O(p) \times O(q)$-symmetry.

\begin{thm}\label{prop:existenceW}
    Let $w \in C^1_{\frac{-\delta\lambda_2}{1+\gamma_-}}((-\infty, \tau_0])$ be arbitrary and $\mathscr{W}$ as given in (\ref{eqn:WSolnOp}). Then: \begin{equation}
        \|\mathscr{W}[w]\|_{1, \frac{-\delta\lambda_2}{1+\gamma_-}, \tau_0} \lesssim \varrho_0(\tau)^{\delta\gamma_-}\|\widetilde{a}_2[w]\|_{0, \kappa_0, \tau_0} \lesssim \varrho_0(\tau)^{\delta\gamma_-}.
    \end{equation} Moreover, let $w_1, w_2 \in C^1_{\frac{-\delta\lambda_2}{1+\gamma_-}}((-\infty, \tau_0])$ be arbitrary. Then we have: \begin{equation}
        \|\mathscr{W}[w_1] - \mathscr{W}[w_2]\|_{1, \frac{-\delta\lambda_2}{1+\gamma_-}, \tau_0} \lesssim \varrho_0(\tau_0)^{1+\delta\gamma_-}\|w_1 - w_2\|_{1, \frac{-\delta\lambda_2}{1+\gamma_-}, \tau_0}.
    \end{equation} In particular, up to picking $\overline{\tau}_0 \ll -1$ small, the following mapping is well-defined and admits a fixed point: \begin{equation}
        \mathscr{W} \colon \overline{B}(0, 1) \subset C^1_{\frac{-\delta\lambda_2}{1+\gamma_-}}((-\infty, \tau_0]) \longrightarrow \overline{B}(0, 1) \subset C^1_{\frac{-\delta\lambda_2}{1+\gamma_-}}((-\infty, \tau_0]), \quad \mathscr{S}_0^w[w_0] := \mathscr{S}[w_0, w].
    \end{equation}
\end{thm}
\begin{proof}
    This follows from some straight-forward computation. Indeed, we first notice by Lemma \ref{lemma:phi1L2estimate}: \begin{equation*}
        \begin{split}
            \varrho_0(\tau)^{-\delta}|\mathscr{W}[w](\tau)| & \leqslant \varrho_0(\tau)^{-\delta}\int_{\tau}^{\tau_0} e^{\tau-t}\frac{|\widetilde{a}_2[w_0, w](t)|}{\varrho_0(t)^{1+\gamma_-}}\, dt + \varrho_0(\tau)^{-\delta}\int_{\tau}^{\tau_0} e^{\tau-t}\frac{F_1[w](t)}{\varrho_0(t)^{1+\gamma_-}\langle \phi_{1, \varrho[w](t)}, \varphi_1 \rangle}\, dt \\
            & \lesssim \varrho_0(\tau)^{-\delta} \int_{\tau}^{\tau_0} e^{\tau-t}\left(\varrho_0(t)^{\delta(1+\gamma_-)}\|\widetilde{a}_2[w_0, w]\|_{0, \kappa_0, \tau_0} + \varrho_0(t)^{2\delta\gamma_-} \right) dt \\
            & \lesssim \varrho_0(\tau)^{\delta\gamma_-}\|\widetilde{a}_2[w_0, w]\|_{0, \kappa_0, \tau_0} + \varrho_0(\tau)^{\delta(2\gamma_--1)}; \\
            \varrho_0(\tau)^{-\delta}\left|\frac{\partial}{\partial \tau}(\mathscr{W}[w](\tau))\right| & \leqslant \varrho_0(\tau)^{-\delta}\left(|\mathscr{W}[w](\tau)| + \frac{\overline{c}\widetilde{a}_2[w_0, w](\tau)|}{\varrho_0(\tau)^{1+\gamma_-}} + \frac{|F_1[w](\tau)|}{\varrho_0(\tau)^{1+\gamma_-}\langle \phi_{1, \varrho[w](\tau)}, \varphi_1 \rangle} \right) \\
            & \lesssim \varrho_0(\tau)^{\delta\gamma_-}\|\widetilde{a}_2[w_0, w]\|_{0, \kappa_0, \tau_0} + \varrho_0(\tau)^{\delta(2\gamma_--1)};
        \end{split}
    \end{equation*} where $\widetilde{a}_2[w] = \widetilde{a}_2[\varrho[w]]$ is the solution to (\ref{eqn:a2perturbNonLinear}) as derived in Theorem \ref{thm:A2Existence}. Now writing $\varrho_i = \varrho[w_i]$, $\widetilde{a}_{2,i}=\widetilde{a}_2[\varrho_i]$ and $u_{i,j} = \mathscr{S}[\varrho_i, a_{2,j}](u_{i,j})$, we notice by similar methods as in the proof of Proposition \ref{prop:a2ContractionRho}: \begin{equation*}
        \begin{split}
            |\langle \mathscr{Q}_{\tau}^{\varrho_1, a_2[\varrho_1]}(\widetilde{u}_{1,1}) - \mathscr{Q}_{\tau}^{\varrho_2, a_2[\varrho_2]}(\widetilde{u}_{2,2}), \varphi_1 \rangle| & \lesssim e^{(-\lambda_2+\mathfrak{m})\tau}(\varrho_0(\tau_0)^{\delta\nu} + \varrho_0(\tau)^{\delta\nu})\|\varrho_1-\varrho_2\|_{1, \frac{-\lambda_2}{1+\gamma_-}, \tau_0}  \\
            & \qquad + (\varrho_0(\tau_0)^{\delta(1+\gamma_-+\nu)} + e^{(-\lambda_2+\mathfrak{m})\tau}\varrho_0(\tau)^{\delta(3+\gamma_-)})\|\widetilde{a}_2[\varrho_1]-\widetilde{a}_2[\varrho_2]\|_{0, \kappa_0, \tau_0} \\
            & \lesssim e^{(-\lambda_2+\mathfrak{m})\tau}\varrho_0(\tau_0)^{\delta\nu}\|\varrho_1-\varrho_2\|_{1, \frac{-\lambda_2}{1+\gamma_-}, \tau_0}; \\
            |\langle (E_2^{\varrho_1, a_2[\varrho_1]}-E_2^{\varrho_2, a_2[\varrho_2]})(\cdot, \tau), \varphi_1 \rangle| & \lesssim e^{\kappa_0\tau}\varrho_0(\tau)^{\delta\gamma_-}\|\widetilde{a}_2[\varrho_1]-\widetilde{a}_2[\varrho_2]\|_{0, \kappa_0, \tau_0} + e^{\mathfrak{m}\tau}\varrho_0(\tau)^{2+2\delta}\|\varrho_1-\varrho_2\|_{1, \frac{-\lambda_2}{1+\gamma_-}, \tau_0} \\
            & \lesssim (e^{\kappa_0\tau}\varrho_0(\tau_0)^{\gamma_--\delta(1-\nu)} + e^{\mathfrak{m}\tau}\varrho_0(\tau)^{2+2\delta})\|\varrho_1-\varrho_2\|_{1, \frac{-\lambda_2}{1+\gamma_-}, \tau_0}; 
        \end{split}
    \end{equation*} and similarly, again using a method analogous to the proof of Proposition \ref{prop:a2ContractionRho}: \begin{equation*}
        \begin{split}
            |\langle (\mathscr{L}_{h_{\varrho_1(\tau)}} - \mathscr{L}_f)u_{1,1} - (\mathscr{L}_{h_{\varrho_2(\tau)}} - \mathscr{L}_f)u_{2,2}, \varphi_1 \rangle| &
            \lesssim e^{(-\lambda_2+\mathfrak{m})\tau}\varrho_0(\tau_0)^{\delta(1+\gamma_-+\nu)}\|\widetilde{a}_2[\varrho_1] - \widetilde{a}_2[\varrho_2]\|_{0, \kappa_0, \tau_0} \\
            & \qquad + (e^{(-\lambda_2+\mathfrak{m})\tau}\varrho_0(\tau_0)^{\delta\nu} + e^{(-\lambda_2+\kappa)\tau})\|\varrho_1-\varrho_2\|_{1, \frac{-\lambda_2}{1+\gamma_-}, \tau_0} \\
            & \lesssim e^{(-\lambda_2+\mathfrak{m})\tau}(\varrho_0(\tau_0)^{\delta\nu} + \varrho_0(\tau_0)^{\gamma_-+2\delta\nu})\|\varrho_1-\varrho_2\|_{1, \frac{-\lambda_2}{1+\gamma_-}, \tau_0}.
        \end{split}
    \end{equation*} Now notice by Lemma \ref{lemma:BasisScalingContractionL2} and an application of Proposition \ref{prop:a2ContractionRho}, we have: \begin{equation*}
        \begin{split}
            |(\Dot{\widetilde{a}}_{2,1}(\tau) + \lambda_2&\widetilde{a}_{2,1}(\tau))\langle \eta_1\phi_{2, \varrho_1(\tau)}, \varphi_1 \rangle - (\Dot{\widetilde{a}}_{2,2} + \lambda_2\widetilde{a}_{2,2}(\tau))\langle \eta_2\phi_{2,\varrho_2(\tau)},\varphi_1\rangle| \\
            & \lesssim (|\Dot{\widetilde{a}}_{2,1}(\tau) - \Dot{\widetilde{a}}_{2,2}(\tau)| + |\lambda_2||\widetilde{a}_{2,1}(\tau) - \widetilde{a}_{2,2}(\tau)|)|\langle \eta_1\phi_{2,\varrho_1(\tau)}, \varphi_1 \rangle| \\
            & \qquad + (|\Dot{\widetilde{a}}_{2,2}(\tau)| + |\lambda_2||\widetilde{a}_{2,2}(\tau)|)|\langle \eta_1\phi_{2,\varrho_1(\tau)} - \eta_2\phi_{2, \varrho_2(\tau)}, \varphi_1\rangle| \\
            & \lesssim \mathcal{O}(1)e^{\kappa_0\tau}\|\widetilde{a}_{2,1} - \widetilde{a}_{2,2}\|_{1, \kappa_0, \tau_0} + e^{\kappa_0\tau}\|\widetilde{a}_{2,2}\|_{1, \kappa_0, \tau_0}\varrho_0(\tau)^2\|\varrho_1-\varrho_2\|_{0, \frac{-\lambda_2}{1+\gamma_-}, \tau_0} \\
            & \lesssim e^{\kappa_0\tau}(\varrho_0(\tau_0)^{\delta(1+\gamma_-+\nu)} + \varrho_0(\tau)^2)\|\varrho_1-\varrho_2\|_{1, \frac{-\lambda_2}{1+\gamma_-}, \tau_0},
        \end{split}
    \end{equation*}
    In particular, combining the above inequalities, we obtain the following Lipschitz estimate in $F_1$: \begin{equation*}
        |F_1[w_1](\tau)- F_1[w_2](\tau)| \lesssim e^{\kappa_0\tau}\varrho_0(\tau_0)^{\delta(1+\gamma_-+\nu)}\|\varrho_1-\varrho_2\|_{1, \frac{-\lambda_2}{1+\gamma_-}, \tau_0} \lesssim e^{\kappa_0\tau}\varrho_0(\tau_0)^{\delta(2+\gamma_-+\nu)}\|w_1-w_2\|_{1, \frac{-\delta\lambda_2}{1+\gamma_-}, \tau_0}.
    \end{equation*} Therefore, we can now apply Proposition \ref{prop:a2ContractionRho}, Lemmas \ref{lemma:RhoAnsatz}, \ref{lemma:BasisScalingContractionL2} and the above estimate on $F_1$ to get: \begin{equation*}
        \begin{split}
            \varrho_0(\tau)^{-\delta}&|\mathscr{W}[w_1](\tau) - \mathscr{W}[w_2](\tau)| \leqslant \varrho_0(\tau)^{-\delta}\int_{\tau}^{\tau_0} e^{\tau-t}\frac{\overline{c}|\widetilde{a}_{2,1}(t) - \widetilde{a}_{2,2}(t)|}{\varrho_0(t)^{1+\gamma_-}} \, dt \\
            & \qquad \qquad \qquad \qquad \qquad \qquad \quad+ \varrho_0(\tau)^{-\delta}\int_{\tau}^{\tau_0} e^{\tau-t}\left|\frac{F_1[w_1](t)}{\varrho_0(t)^{1+\gamma_-}\langle \phi_{1, \varrho_1(t)}, \varphi_1 \rangle} - \frac{F_1[w_2](t)}{\varrho_0(t)^{1+\gamma_-}\langle \phi_{1, \varrho_2(t)}, \varphi_1 \rangle}\right|dt \\
            & \lesssim \varrho_0(\tau)^{-\delta} \int_{\tau}^{\tau_0} e^{\tau-t}\varrho_0(t)^{\delta(1+\gamma_-)}\|\widetilde{a}_{2,1} - \widetilde{a}_{2,2}\|_{0, \kappa_0, \tau_0}\, dt \\
            & \qquad + \varrho_0(\tau)^{-\delta} \int_{\tau}^{\tau_0} e^{\tau-t}\left(\frac{|F_1[w_1](t) - F_1[w_2](t)|}{\varrho_0(t)^{1+\gamma_-}|\langle \phi_{1,\varrho_1(t)}, \varphi_1 \rangle|} + \frac{|F_1[w_2](t)|}{\varrho_0(t)^{1+\gamma_-}}|\langle \phi_{1, \varrho_1(t)} - \phi_{1, \varrho_2(t)}, \varphi_1\rangle| \right) dt \\
            & \lesssim \varrho_0(\tau)^{\delta\gamma_-}\|\widetilde{a}_{2,1} - \widetilde{a}_{2,2}\|_{0, \kappa_0, \tau_0} + \varrho_0(\tau)^{-\delta}\int_{\tau}^{\tau_0} e^{\tau-t}\varrho_0(\tau)^{\delta(1+\gamma_-)}\varrho_0(\tau_0)^{\delta(2+\gamma_-+\nu)}\|w_1-w_2\|_{1, \frac{-\delta\lambda_2}{1+\gamma_-}, \tau_0} \, dt \\
            & \qquad + \varrho_0(\tau)^{-\delta} \int_{\tau}^{\tau_0} e^{\tau-t}(\varrho_0(t)^{\delta(1+\gamma_-)} + \varrho_0(t)^{2\delta\gamma_-})\varrho_0(t)\|\varrho_1-\varrho_2\|_{1, \frac{-\lambda_2}{1+\gamma_-}, \tau_0}\, dt \\
            & \lesssim \left(\varrho_0(\tau_0)^{\gamma_-+\delta\nu} + \varrho_0(\tau_0)^{\delta(2+2\gamma_-+\nu)} + \varrho_0(\tau_0)^{1+\delta\gamma_-} + \varrho_0(\tau_0)^{1+\delta(2\gamma_--1)} \right)\|w_1-w_2\|_{1, \frac{-\delta\lambda_2}{1+\gamma_-}, \tau_0}; \\
            \varrho_0(\tau)^{-\delta}&\left|\frac{\partial}{\partial \tau}(\mathscr{W}[w_1](\tau)) - \frac{\partial}{\partial \tau}(\mathscr{W}[w_2](\tau))\right| \leqslant \frac{|\mathscr{W}[w_1](\tau) - \mathscr{W}[w_2](\tau)|}{\varrho_0(\tau)^{\delta}} + \overline{c}\frac{|\widetilde{a}_{2,1}(\tau) - \widetilde{a}_{2,2}(\tau)|}{\varrho_(\tau)^{1+\gamma_-+\delta}} \\
            & \qquad \qquad \qquad \qquad \qquad \qquad \qquad \qquad + \left|\frac{F_1[w_1](\tau)}{\varrho_0(\tau)^{1+\gamma_-}\langle \phi_{1,\varrho_1(\tau)}, \varphi_1 \rangle} - \frac{F_1[w_2](\tau)}{\varrho_0(\tau)^{1+\gamma_-}\langle \phi_{1, \varrho_2(\tau)}, \varphi_1 \rangle} \right| \\
            & \lesssim \left(\varrho_0(\tau_0)^{\gamma_-+\delta\nu} + \varrho_0(\tau_0)^{\delta(2+2\gamma_-+\nu)} + \varrho_0(\tau_0)^{1+\delta\gamma_-} + \varrho_0(\tau_0)^{1+\delta(2\gamma_--1)} \right)\|w_1-w_2\|_{1, \frac{-\delta\lambda_2}{1+\gamma_-}, \tau_0};
        \end{split} 
    \end{equation*} which gives us the required Lipschitz estimates. In particular, $\mathscr{W}$ is a well-defined map $\overline{B}(0,1) \subset C^1_{\frac{-\delta\lambda_2}{1+\gamma_-}}((-\infty, \tau_0])$ with Lipschitz constant $< 1$ up to picking smaller $\tau_0 \ll -1$, which thus admits a fixed point by standard fixed point theorems.
\end{proof}

\begin{proof}[Proof of Theorem \ref{thm:PDEMain}]
    Using Theorems \ref{thm:A2Existence}, \ref{prop:existenceW} and parameters $\sigma,\varepsilon, \delta \ll 1$ therein, we obtain a pair of time-dependent parameters $(\varrho, a_2)$ such that $\mathscr{E}_{\tau}(\widetilde{u}) = \Pi_{>0}^{\varrho}\mathscr{E}_{\tau}^{\varrho, a_2}(\widetilde{u})$ for each $\tau \leqslant \tau_0 \leqslant \overline{\tau}_0$. Now evoking Theorem \ref{thm:existenceFixedParam} with $(\varrho, a_2)$ as chosen above, we can find an ancient solution to (\ref{eqn:projRMCF}) which in turn is equivalent to (\ref{eqn:RMCFNonLinearUnProj}).
\end{proof}

\begin{proof}[Proof of Theorem \ref{thm:informal}]
    Using Theorem \ref{thm:PDEMain}, we can construct an $O(p) \times O(q)$-symmetric solution to the rescaled flow as in (\ref{eqn:RMCFAnsatzRhoA2}). Notice it suffices to show that each time-slice of the rescaled flow crosses the cone since undoing the rescaling preserves the crossing. Up to picking smaller $\overline{\tau}_0 \ll -1$, we can assume that over the parabolic region: \begin{equation*}
        h_{\varrho(\tau)}(s) = f_{\mathbf{C}_{p,q}}(s) + C_h\varrho(\tau)^{1+\gamma_-}s^{-\gamma_-} + \mathcal{O}(\varrho(\tau)^{2\gamma_-+2}s^{-(1+2\gamma_-)}); \quad \phi_{2, \varrho(\tau)}(s) = -C_{2,2}s^{2-\gamma_-} + \mathcal{O}(\varrho(\tau)^2s^{-\gamma_-}),
    \end{equation*} which holds for all $\tau \leqslant \tau_0 \leqslant \overline{\tau}_0$. Now we have by construction: \begin{equation*}
        U(s, \tau) - f_{\mathbf{C}_{p,q}}(s) = C_h\varrho(\tau)^{1+\gamma_-}s^{-\gamma_-} - C_{2,2}a_2(\tau)s^{2-\gamma_-} + u(s, \tau).
    \end{equation*} Up to picking $s_0 \ll 1$ and $s_1 \gg 1$, we can guarantee $U(\cdot, \tau) - f_{\mathbf{C}_{p,q}} < 0$ at some point in the parabolic region. On the other hand, we have at HS scale, i.e. for $s \lesssim \varrho(\tau)$: \begin{equation*}
        U(s, \tau) - f_{\mathbf{C}_{p,q}}(s) \geqslant \varrho(\tau)(1+\mathcal{O}(1)s^2) - \frac{e^{\kappa\tau}}{\sqrt{\varrho(\tau)^2+s^2}^{\beta}} - c_{p,q}s \geqslant \varrho(\tau)(1+\mathcal{O}(1)s^2) - C(p,q)\varrho_0(\tau)^{1-\varepsilon} - c_{p,q}s,
    \end{equation*} which follows from the expansion of $h_{\varrho(\tau)}$ and $\phi_{2, \varrho(\tau)}$ near the origin. Now one can see that $U(\cdot, \tau) - f_{\mathbf{C}_{p,q}} > 0$ sufficiently close to the origin at HS scale, whence each time-slice admits at least one crossing point by smoothness of the flow.
\end{proof}
\appendix

\section{Expansion and asymptotics of Hardt-Simon profiles near infinity}

\begin{prop}[see \cite{Velzquez1994CurvatureBI}, \cite{liu24compactmcf}]
    Let $\mathbf{C}_{p,q} \subset \mathbb{R}^{n+1}$ be an area-minimising quadratic cone, i.e. $n \geqslant 7$ and $(p,q) \neq (2,6), (6,2)$. Then there exists an $O(p) \times O(q)$-invariant smooth area-minimiser $S_1 \subset \mathbb{R}^{n+1}$ which can be written as a normal (radial) graph over the cone at $\frac{c}{\sqrt{1 + c^2}}$ for some smooth function $w_1 \colon (\frac{c}{\sqrt{1 + c^2}}, \infty) \rightarrow \infty$, i.e. we have: \begin{equation}\label{eqn:NormalGraph}
        S_1 = \left\{ \left( \frac{r - cw_1(r)}{\sqrt{1 + c^2}}\theta, \frac{cr + w_1(r)}{\sqrt{1 + c^2}}\xi \right) \mid (r, \theta, \xi) \in \left( \frac{c}{\sqrt{1 + c^2}}, \infty \right) \times \mathbb{S}^{p-1} \times \mathbb{S}^{q-1} \right\},
    \end{equation} where the asymptotic behaviour of the normal perturbation term is given as follows upto first order: \begin{equation} \label{eqn5.7}
        w_1(r) \sim_{p,q} r^{-\gamma_-} \,\,\, \text{ and }\,\,\, w_1'(r) \sim_{p,q} r^{-(1 + \gamma_-)} \quad \text{ as }\, r \rightarrow \infty. 
    \end{equation}
    Moreover, $S_1$ can be determined by a smooth convex profile function $h_1 \colon [0, \infty) \rightarrow (0, \infty)$ which solves (\ref{eqn5.2}) such that: \begin{equation}\label{eqn5.8}
        h_1(s) - f_{\mathbf{C}_{p,q}}(s) \sim_{p,q} \, s^{-\gamma_-} \,\,\, \text{ and }\,\,\, h_1'(s) - f_{\mathbf{C}_{p,q}}'(s) \sim_{p,q,\gamma_-(n)} \, s^{-(1+\gamma_-)} \quad\, \text{ as }\, s \rightarrow \infty, 
    \end{equation} where $\gamma_{\pm} = \frac{n-2}{2} \pm \frac{1}{2}\sqrt{n^2 - 8n + 8}$. 
\end{prop}
\begin{rmk}[Higher order asymptotics]
    In fact, we also have the asymptotics of the HS profiles near the origin. More precisely, let $h_1$ be the profile for the scale-$1$ leaf of the Hardt-Simon foliation for $\mathbf{C}_{p,q}$. Then we have: \begin{equation}
        \begin{split}
            h_1(s) & = 1 + \frac{q-1}{2p}s^2 + \mathcal{O}(s^4) \qquad \qquad \qquad \text{ as }\,\, s \rightarrow 0; \\
            h_1(s) & = f_{\mathbf{C}_{p,q}} + C_hs^{-\gamma_-} + \mathcal{O}(s^{-(2\gamma_-+1)}) \quad \text{ as }\,\, s \rightarrow \infty;
        \end{split}
    \end{equation} which propagates to derivatives of all orders. The expansion near the origin follows from the fact (see \cite[Theorem]{HS85}) that $S_1$ is a real-analytic area-minimiser lying strictly on one side of $\mathbf{C}_{p,q}$. In particular, the $O(p) \times O(q)$-symmetry of the Hardt-Simon leaf forces $h_1$ to be an even function near the origin. Now the asymptotics follow from taking the initial data $h_1(0) = 1$ and $h_1'(0) = 0$ into consideration and Taylor expansion at $s = 0$. The precise constant $h''(0) = \frac{q-1}{p}$ follows from testing the expansion at main orders in the minimal surface equation (\ref{eqn:MinSurfpq}).
\end{rmk}
\begin{rmk}[Normal graph equation]
    We remark that using a parameterisation similar to \cite[Section 2]{GuoSesum18}, the profile curves of the HS leaves can be written as a normal graph of $w$ similar to (\ref{eqn:NormalGraph}) over the conical profile. Then $w$ solves at scale-$1$: \begin{equation}\label{eqn5.4}
        \frac{w''}{1 + (w')^2} + (p-1) \frac{c + w'}{r - cw} - (q-1) \frac{1 - cw'}{cr + w} = 0 \quad \text{ on }\, \left( \frac{c}{\sqrt{1 + c^2}}, \infty \right).
    \end{equation}
\end{rmk}
\begin{cor}[Profile perturbation estimates]
    Writing $h_1 = f_{\mathcal{C}_{p,q}} + v_1$ as a perturbation from the cone profile, we have: \begin{equation}\label{eqn5.10}
        |v_1(s)| \lesssim_{p,q} s^{-\gamma_-} \,\,\, \text{ and } \,\,\, |v_1'(s)| \lesssim_{p,q} s^{-(1 + \gamma_-)} \quad \text{ for all } \,\, s \in (0, \infty).
    \end{equation} In fact, we can improve the above to a global non-degenerate estimate: \begin{equation}
        |v_1(s)| \lesssim_{p,q} (1+s)^{-\gamma_-}\,\,\, \text{ and } \,\,\, |v_1'(s)| \lesssim_{p,q} (1+s)^{-(1 + \gamma_-)} \quad \text{ for all } \,\,s \in [0, \infty).
    \end{equation}
\end{cor}
\begin{proof}
    This follows from the asymptotic behaviour (\ref{eqn5.8}) of the profile. The smoothness of the profile function $h_1$ (thus also the perturbation term $v_1$) on a compact part, thus giving us a uniform lower bound for $s > 0$ small. Thus we can derive the improved estimate (\ref{eqn5.10}) which is non-degenerate as $s \searrow 0$.
\end{proof}

\begin{lemma}[Estimates on $w_1$]\label{lemma5.2}
    Let $m \in \mathbb{N}_0$. Then there exists some $C(p,q) \in (0, \infty)$ such that: \begin{equation}\label{eqn5.9}
        |w_1^{(m)}(r)| \leqslant C(p,q) r^{-(m + \gamma_-)} \quad \text{ for all }\, r \in \left( \frac{c}{\sqrt{1 + c^2}}, \infty \right).
    \end{equation}
\end{lemma}
\begin{proof}
    Using the asymptotic behaviour of $w_1$ upto first order, we can find $R_1(p,q) >> \frac{c}{\sqrt{1 + c^2}}$ such that: \begin{equation*}
        \max \left\{ \frac{|w_1(r)|}{r}, |w_1'(r)| \right\} \leqslant C(p,q) r^{-(\gamma_- + 1)} \quad \text{ for all }\, r \in [R_1, \infty). 
    \end{equation*} Now we can use equation (\ref{eqn5.4}) to deduce a second-order derivative estimate: \begin{equation*}
            |w_1''(r)| = \left( 1 + (w_1')^2 \right) \left| (p-1) \frac{c + w_1'}{r - cw_1} - (q-1) \frac{1 - cw_1'}{cr + w_1} \right| = (n-1) (1 + (w_1')^2) \left| \frac{w_1 + rw_1' + (\frac{1}{c} - c)w_1'w_1}{r^2 - w_1^2 + (\frac{1}{c} - c)w_1'w_1} \right|.
    \end{equation*} Clearly from the decay rate of $w_1$ in (\ref{eqn5.7}), there exists some $R_2(p,q) >> \frac{c}{\sqrt{1 + c^2}}$ where: \begin{equation*}
        \max\left\{ \frac{|w_1(r)|}{r}, \left|\frac{1}{c} - c\right||w_1'(r)|\frac{|w_1(r)|}{r} \right\} \leqslant \frac{1}{3} \quad \text{ for all }\,\, r \in (R_2, \infty).
    \end{equation*} Therefore, for all $r \geqslant R(p,q) := \max\{R_1, R_2\}$ large, the following estimates holds for $w_1''$: \begin{equation*}
        \begin{split}
            |w_1''(r)| & \lesssim_{p,q} \frac{1}{r} \frac{\frac{|w_1'|}{r} + |w_1'| + |\frac{1}{c} - c||w_1'|\frac{|w_1|}{r}}{1 - \frac{|w_1|}{r} - |\frac{1}{c} - c||w_1'|\frac{|w_1|}{r}} \\
            & \lesssim_{p,q} \frac{1}{r} \left( \frac{|w_1|}{r} + |w_1'| + \left|\frac{1}{c} - c\right||w_1'|\frac{|w_1|}{r} \right) \lesssim_{p,q} \frac{1}{r} \left( r^{-(1 + \gamma_-)} + r^{-2(1 + \gamma_-)} \right) \lesssim r^{-(2 + \gamma_-)}.  
        \end{split}
    \end{equation*} The zeroth and first order estimates follow directly from the Velazquez-type result (\ref{eqn5.7}) for all $r \geqslant R$. Now on the pre-compact part, we have for all $m = 0,1,2$: \begin{equation*}
        r^{\gamma_- + m}|w_1^{(m)}(r)| \leqslant R^{\gamma_- + m} \sup_{[\frac{c}{\sqrt{1 + c^2}}, R)} |w_1^{(m)}| \leqslant C\left(p,q,m, R, \|w_1\|_{C^m([\frac{c}{\sqrt{1 + c^2}}, R])}\right) = C(p,q),
        \end{equation*} where we can reduce the dependence to only $p,q$ since $w_1$ is the solution to an ODE where the coefficients only depend on $p,q$. Combining the uniform estimates for small $r$ and the tail-decay estimates gives us (\ref{eqn5.9}) for $m = 0,1,2$. Higher-order estimates are obtained via differentiating the MSE for radial graphs and an induction argument.
\end{proof}

\begin{lemma}[Estimates on the profile derivatives]
    Let $m \geqslant 2$. Then the profile function $h_1$ satisfies the following estimates: \begin{equation}\label{eqn5.13}
        |h_1^{(m)}(s)| \lesssim_{p,q} (1 + s)^{-(m + \gamma_-)} \quad \text{ for all }\, s \in [0, \infty).
    \end{equation}
\end{lemma}
\begin{proof}
    We will derive smoothness estimates from computing the geodesic curvature of the profile curve, which is a geometric invariant. First consider the parametrisation by normal perturbation $\gamma \colon r \mapsto (\gamma_1(r), \gamma_2(r)) (\frac{r - cw_1(r)}{\sqrt{1 + c^2}}, \frac{cr + w_1(r)}{\sqrt{1 + c^2}})$, where the geodesic curvature with respect to this parametrisation is computed as follows: \begin{equation*}
        k_{\gamma}(r) = \frac{\gamma_1'(r)\gamma_2''(r) - \gamma_2'(r)\gamma_1''(r)}{|\gamma'(r)|^{\frac{3}{2}}} = \frac{\frac{w_1''(r)(1 - cw_1'(r)) - (-cw_1''(r))(c + w_1'(r))}{1 + c^2}}{(\frac{1}{\sqrt{1 + c^2}}\sqrt{(r - cw_1(r))^2 + (cr + w_1(r))^2})^{\frac{3}{2}}} = \frac{w_1''(r)}{(1 + w_1'(r)^2)^{\frac{3}{2}}}.
    \end{equation*} Again using the asymptotics of the perturbation term $w_1$, we can find some $R(p,q) >> \frac{c}{\sqrt{1 + c^2}}$ such that: \begin{equation*}
        \max \left\{ \frac{|w_1(r)|}{r}, \, |w_1'(r)| \right\} \leqslant 1 \quad \text{ for all }\,\, r \in (R, \infty).
    \end{equation*} Thus we deduce the norm of the position vector for $\gamma$ is comparable to $r$ for $r \in (R, \infty)$, i.e. we have: \begin{equation*}
        r \leqslant |\gamma(r)| = \frac{1}{\sqrt{1 + c^2}}\sqrt{(r - cw_1(r))^2 + (cr + w_1(r))^2} = \frac{\sqrt{(1 + c^2)(r^2 + w_1(r)^2)}}{\sqrt{1 + c^2}} = r\sqrt{1 + \left(\frac{|w_1(r)|}{r}\right)^2} \leqslant \sqrt{2}r.
    \end{equation*} Combining the second-order estimate on $w_1$ and the above, i.e. $|\gamma(r)| \sim r$, we obtain curvature estimate for large $r$: \begin{equation}\label{eqn5.11}
        |k_{\gamma}(r)| = \frac{|w_1''(r)|}{(1 + w_1'(r)^2)^{\frac{3}{2}}} \lesssim |w_1''(r)| \lesssim_{p,q} \, r^{-(2 + \gamma_-)} \lesssim |\gamma(r)|^{-(2 + \gamma_-)} \quad \text{ for all }\, r \in (R, \infty).
    \end{equation} Since the profile curve is smooth, we obtain a uniform bound on its curvature on the compact part i.e. $r \in [0, R]$. This allows us to improve the above to a global intrinsic curvature estimate for the profile curve. Now under the profile parametrisation $\widetilde{\gamma} \colon s \mapsto (s, h_1(s))$, the geodesic curvature and the norm of the position vector are given by: \begin{equation*}
        k_{\widetilde{\gamma}}(s) = \frac{\widetilde{\gamma}_1'(s)\widetilde{\gamma}_2''(s) - \widetilde{\gamma}_1''(s)\widetilde{\gamma}_2'(s)}{|\widetilde{\gamma}'(s)|^{\frac{3}{2}}} = \frac{h_1''(s)}{(1 + h_1'(s)^2)^{\frac{3}{2}}} \quad \text{and} \quad \left|\widetilde{\gamma}(s)\right| = \sqrt{s^2 + h_1(s)^2} = s\sqrt{1 + \left( \frac{h_1(s)}{s} \right)^2}.
    \end{equation*} The asymptotic behaviour of the profile function implies that we can find some $\sigma_0(p,q) >> 1$ where: \begin{equation*}
        \max \left\{ |h_1'(s)|, \frac{h_1(s)}{s} \right\} \leqslant 1 \quad \text{ for all }\,\, s \in (\sigma_0, \infty).
    \end{equation*} Thus using the invariance of curvature under reparametrisation, we obtain for all $s > \sigma_0$: \begin{equation*}
        |h_1''(s)| \lesssim \frac{|h_1''(s)|}{(1 + h_1'(s)^2)^{\frac{3}{2}}} \lesssim_{p,q} |\widetilde{\gamma}(s)|^{-(2 + \gamma_-)} \lesssim_{p,q} s^{-(2 + \gamma_-)}.
    \end{equation*} Since the profile curve is smooth, we obtain a uniform lower bound for $s^{\gamma_- + 2}h_1''(s)$ on the compact part, i.e. $s \in [0, \sigma]$. In particular, we deduce the following global derivative estimate: \begin{equation*}
        |h_1''(s)| \lesssim_{p,q} (1 + s)^{-(\gamma_- + 2)} \quad \text{ for all }\,\, s \in [0, \infty).
    \end{equation*} Now higher-order smoothness estimates follow analogously from taking further covariant derivatives of (\ref{eqn5.11}).
\end{proof}


\noindent Moreover, we can derive the existence of a family of smooth minimal hypersurfaces with the same asymptotics via scaling $S_1$. More precisely, we define for each $\varrho \in (0, \infty)$: \begin{equation}
    h_{\varrho} \colon [0, \infty) \longrightarrow (0, \infty), \quad h_{\varrho}(s) := \varrho \cdot h_1\left( \frac{s}{\varrho} \right),
\end{equation} where via the chain rule $h_{\varrho}'(s) = h_1'(\frac{s}{\varrho})$ and $h_{\varrho}''(s) = \frac{1}{\varrho}h_1''(\frac{s}{\varrho})$. Now observe for any $\varrho \in (0, \infty)$, we have at any $s \in (0, \infty)$: \begin{equation*}
    \frac{h_{\varrho}''(s)}{1 + h_{\varrho}'(s)^2} + \frac{p-1}{s}h_{\varrho}'(s) - \frac{q-1}{h_{\varrho}(s)} = \frac{1}{\varrho} \left.\left( \frac{h_1''}{1 + (h_1')^2} + \frac{p-1}{\sigma} h_1' - \frac{q-1}{h_1}  \right)\right|_{\sigma = \frac{s}{\varrho}} = 0.
\end{equation*} In particular, for all fixed $\varrho \in (0, \infty)$, the rescaled profile function $h_{\varrho}$ is the solution to the following initial value problem: \begin{equation}
    \begin{dcases*}
        \frac{h''}{1 + (h')^2} + \frac{p-1}{s}h' - \frac{q-1}{h} = 0 \quad \text{ on }\,\, (0, \infty); \\
        h(0) = \varrho \quad \text{ and } \quad h'(0) = 0.
    \end{dcases*}
\end{equation} By rescaling and the asymptotic behaviour of the profile perturbation $h_1$, we obtain the following estimates.

\begin{cor}
    Let $\varrho \in (0, \infty)$. Then writing the rescaled profile as $h_{\varrho} = f_{\mathbf{C}_{p,q}} + v_{\varrho}$ with $v_{\varrho}(s) = \varrho v_1(\frac{s}{\varrho})$, we have as $s \rightarrow \infty$: \begin{equation}\label{eqn5.17}
        v_{\varrho}(s) = \varrho\cdot v_1\left(\frac{s}{\varrho}\right) \, \sim_{p,q} \, \varrho \left( \frac{s}{\varrho} \right)^{-\gamma_-} = \varrho^{1 + \gamma_-} s^{-\gamma_-} \quad \text{ and } \quad v_{\varrho}'(s) = v_1'\left(\frac{s}{\varrho}\right) \,\sim_{p,q}\, \left( \frac{s}{\varrho} \right)^{-(1 + \gamma_-)} = \varrho^{1 + \gamma_-}s^{-(1 + \gamma_-)}.
    \end{equation}
    Moreover, $h_{\varrho}''(s) = \frac{1}{\varrho}h_1''(\frac{s}{\varrho}) > 0$ for all $s \in (0, \infty)$ and the following estimates hold: for any $\varrho \in (0, \infty)$ and $m \geqslant 2$: \begin{equation}
       \begin{dcases*}
           \left|v_{\varrho}(s)\right| = \left||h_{\varrho}(s) - f_{\mathcal{C}_{p,q}(s)} \right| \lesssim_{p,q} \min \left\{ \varrho^{1 + \gamma_-}s^{-\gamma_-}, \, \varrho^{1 
            + \gamma_-}(\varrho + s)^{-\gamma_-} \right\} \\
            \left|v_{\varrho}'(s)\right| = \left|h_{\varrho}'(s) - f_{\mathcal{C}_{p,q}}'(s)\right| \lesssim_{p,q} \min \left\{\varrho^{1 + \gamma_-}s^{-(1+\gamma_-)}, \, \varrho^{1 + \gamma_-}(\varrho + s)^{-(1 + \gamma_-)} \right\}\\
            \left|v_{\varrho}^{(m)}(s)\right| = \left| h_{\varrho}^{(m)}(s) \right| \lesssim_{p,q} \varrho^{1 - m}\left(1 + \frac{s}{\varrho} \right)^{-(m + \gamma_-)} = \varrho^{1 + \gamma_-}(\varrho + s)^{-(m + \gamma_-)}
       \end{dcases*} \quad \text{ for all }\, s \in (0, \infty).
    \end{equation}
\end{cor}
\begin{proof}
    The proof follows from simply rescaling the estimates (\ref{eqn5.10}), (\ref{eqn5.11}), (\ref{eqn5.13}).
\end{proof}
\begin{rmk}
    It is worth pointing out that the following degenerate estimate also holds for higher-order derivatives of $v_{\varrho}$: \begin{equation}
        |v_{\varrho}^{(m)}(s)| \lesssim_{p,q} \varrho^{1 + \gamma_-}s^{-(m + \gamma_-)} \quad \text{ for all }\,\, s \in (0, \infty) \,\text{ and }\, m \in \mathbb{N}_0.
    \end{equation}
\end{rmk}

\begin{lemma}\label{lemma5.4}
    Let $\varrho \in (0, \infty)$. Then $h_{\varrho}(s) - sh_{\varrho}'(s) = v_{\varrho}(s) - sv_{\varrho}'(s) > 0$ for all $s \in (0, \infty)$. In particular, $h_{\varrho}'' > 0$ everywhere on $[0, \infty)$.
\end{lemma}
\begin{proof}
    We first notice that the quantity is monotone decreasing in $s$. Indeed, we have at each $s \in (0, \infty)$: \begin{equation*}
        \frac{d}{ds}\left( h_{\varrho}(s) - s h_{\varrho}'(s) \right) = h_{\varrho}'(s) - \left( h_{\varrho}'(s) + sh_{\varrho}''(s) \right) = -sh_{\varrho}''(s) < 0, 
    \end{equation*} which follows from the convexity of the (rescaled) profile. Moreover, using the asymptotics (\ref{eqn5.17}) for the rescaled profiles: \begin{equation*}
        h_{\varrho}(s) - sh_{\varrho}'(s) = \left( h_{\varrho}(s) - f_{\mathcal{C}_{p,q}}(s) \right) + s \left( h_{\varrho}'(s) - f_{\mathcal{C}_{p,q}}'(s) \right) \, \sim_{p,q}\, \varrho^{1 + \gamma_-} s^{\gamma_-} \quad \text{ as } \, s \rightarrow \infty.
    \end{equation*} In particular, this implies that $s \mapsto h_{\varrho}(s) - sh_{\varrho}'(s)$ remains positive near infinity, i.e. for $s >> 1$ sufficiently large. Thus it must be positive everywhere on $(0, \infty)$ since it is monotone increasing in $s$ everywhere from above. 
\end{proof}
\begin{cor}[Parameter-scaling]
    The family of rescaled profile functions $(h_{\varrho} \mid \varrho \in (0, \infty))$ is monotone-increasing with respect to the scaling parameter $\varrho$. More precisely, we have for all fixed $s \in [0, \infty)$: \begin{equation}
        \frac{\partial}{\partial \varrho} h_{\varrho}(s) = \frac{\partial}{\partial \varrho} \left( \varrho \cdot h_1\left( \frac{s}{\varrho} \right) \right) = h_1\left( \frac{s}{\varrho} \right) - \frac{s}{\varrho} h_1'\left(\frac{s}{\varrho}\right) = \frac{1}{\varrho}\left( h_{\varrho} - sh_{\varrho}' \right) > 0.
    \end{equation}
\end{cor}
\begin{proof}
    After a computation using the chain rule and Leibniz rule, the monotonicity follows directly from Lemma \ref{lemma5.4}.
\end{proof}

\noindent We will also need a uniform lower bound for the profile of the minimal surface asymptotic to the cone.

\begin{lemma}[Profile lower bound]
    Let $\varrho \in (0, \infty)$ be arbitrary. Then $h_{\varrho}(s) \geqslant \varrho$ and $h_{\varrho}'(s) \geqslant 0$ for all $s \in [0, \infty)$. 
\end{lemma}
\begin{proof}
    This follows easily from convexity of the profile along with the initial conditions in (\ref{eqn5.2}).
\end{proof}

\noindent In fact, using the asymptotics of Hardt-Simon profiles, we can prove a stronger estimate.

\begin{lemma}[Global estimate]
    Let $h_1$ be the profile of the scale-$1$ Hardt-Simon leaf for an area-minimising quadratic hypercone $\mathbf{C}_{p,q} \subset \mathbb{R}^{n+1}$. Then there exists some constants $0 < c \leqslant C < \infty$ such that the following global estimate holds: \begin{equation}\label{eqn:5.22}
        c(1+s) \leqslant h_1(s) \leqslant C(1+s) \quad \text{ for all }\,\, s \in [0, \infty).
    \end{equation} In particular, given any scale $\varrho \in (0, \infty)$, we can deduce the following scaling invariant estimate: \begin{equation}
        c(\varrho + s) \leqslant h_{\varrho}(s) := \varrho h_1(s/\varrho) \leqslant C(\varrho + s) \quad \text{ for all }\,\, s \in [0, \infty).
    \end{equation}
\end{lemma} 
\begin{proof}
    The first part follows since $\frac{h_1(s)}{1+s} \rightarrow 1 > 0$ as $s \downarrow 0$ while $\frac{h_1(s)}{1+s} \rightarrow f_{\mathbf{C}_{p,q}}'(s) = \sqrt{\frac{q-1}{p-1}} > 0$. In particular, the quotient does not degenerate near the origin nor infinity, while a continuity argument gives us boundedness over a (possibly large) compact annular region. The second part follows by rescaling, i.e. apply (\ref{eqn:5.22}) to $s \mapsto h_1(s/\varrho)$.
\end{proof}

\subsection{Improved asymptotics of Hardt-Simon minimal surfaces near infinity}

Let $h_1 \colon [0, \infty) \rightarrow (0, \infty)$ be the scale-$1$ Hardt-Simon profile, i.e. solution to: \begin{equation}
    \frac{h''}{1+(h')^2} + \frac{p-1}{s}h' - \frac{q-1}{h} = 0 \quad \text{ on }\,\, (0, \infty),
\end{equation} which also satisfies the initial conditions $h_1(0) = 1$ and $h_1'(0) = 0$. Recall from \cite[(2.13), (2.14)]{liu24compactmcf} (see also \cite{Velzquez1994CurvatureBI} and \cite[Section 2]{GuoSesum18}), we can deduce for some $C \in (0, \infty)$: \begin{equation*}
    h_1(s) = f_{\mathbf{C}_{p,q}}(s) + Cs^{-\gamma_-} + \mathcal{O}(s^{-(1+\gamma_-)}) \quad \text{ near }\,\, s = \infty.
\end{equation*} We can improve the asymptotic expansion of the perturbation term $v_1 := h_1 - f_{\mathbf{C}_{p,q}}$ by linearising the minimal surface equation near infinity. Indeed, writing $h_1(s) = f_{\mathbf{C}_{p,q}}(s) + v_1(s) = cs + v_1(s)$, the MSE becomes: \begin{equation*}
    \frac{v_1''}{1+(c+v_1')^2} + \frac{p-1}{s}c + \frac{p-1}{s}v_1' - \frac{q-1}{cs+v_1} = 0.
\end{equation*} Notice using the known asymptotics for $v_1$, we can find some $R \gg 1$ large such that $|v_1(s)| < cs$ for all $s \geqslant R$. Thus by the mean value theorem, we have for all $s \geqslant R$: \begin{equation*}
    \left|\frac{v_1''}{1+(c+v_1')^2} - \frac{v_1''}{1+c^2}\right| \lesssim |v_1''||v_1'| = \mathcal{O}(s^{-(2\gamma_-+3)}) \quad \text{and} \quad \left|\frac{q-1}{cs+v_1} - \frac{q-1}{cs} + \frac{q-1}{c^2s^2}v_1\right| \lesssim \frac{v_1^2}{s^3} = \mathcal{O}(s^{-(2\gamma_- + 3)}).
\end{equation*} The above corresponds to the estimates for the error arising from linearising the MSE at the cone profile: \begin{equation}
    H(h_1) = H(f_{\mathbf{C}_{p,q}} + v_1) = 0 \,\, \Longleftrightarrow \,\, L_0v_1 = \mathcal{N}(v_1), 
\end{equation} where from recalling $\frac{q-1}{cs} = \frac{p-1}{s}c$, we have denoted by: \begin{equation}
    \begin{split}
        L_0v_1 & := \frac{v_1''}{1+c^2} + \frac{p-1}{s}v_1' + \frac{q-1}{c^2s^2}v_1 = \frac{p-1}{n-1}v_1'' + \frac{p-1}{s}v_1' + \frac{p-1}{s^2}v_1; \\
        \mathcal{N}(v_1) & := \left(\frac{q-1}{cs+v_1} - \frac{p-1}{s}c + \frac{p-1}{s^2}v_1\right) - \left(\frac{v_1''}{1+(c+v_1')^2} - \frac{v_1''}{1+c^2}\right) = \mathcal{O}(s^{-(2\gamma_-+3)}).
    \end{split}
\end{equation}

\begin{lemma}\label{lemma:improvedAsympHS}
    Let $n \geq 8$. Then we obtain the following improved asymptotic expansion of $h_1$ near infinity: \begin{equation}
        h_1(s) = f_{\mathbf{C}_{p,q}}(s) + Cs^{-\gamma_-} + \mathcal{O}(s^{-(2\gamma_-+1)}) \quad \text{ near }\,\, s = \infty.
    \end{equation}
\end{lemma}
\begin{rmk}[Intuition for expansion at infinity]
    This should follow from approximating the non-linear MSE by its linearisation at the cone profile. Observe first that the non-linear error $\mathcal{N}(v_1)$ has faster decay, i.e. of order $\mathcal{O}(s^{-(2\gamma_-+3)})$. Elliptic estimates suggests that, modulo contributions from Jacobi fields, the perturbation should have decay with two orders less, i.e. $\mathcal{O}(s^{-(2\gamma_- + 1)})$. More precisely, we should expect: \begin{equation*}
        h_1(s) = f_{\mathbf{C}_{p,q}}(s) + Cs^{-\gamma_-} + \widetilde{C}s^{-\gamma_+} + \mathcal{O}(s^{-(2\gamma_-+1)}) \quad \text{ near }\,\, s = \infty,
    \end{equation*} where $s^{-\gamma_{\pm}} \in \ker(L_0)$. If $n = 7$, then the next order term is given by $\widetilde{C}s^{-\gamma_+}$ since $\gamma_+(7) = \gamma_-(7) + 1 < 2\gamma_-(7) + 1$. Thus the asymptotics of the Hardt-Simon profiles for $7$-dimensional minimising cones cannot be improved.
\end{rmk}
\begin{proof}
    Let $C_* \gg 1$ be some large constant to be chosen later and set $v_{\pm}(s) := Cs^{-\gamma_-} \pm C_* s^{-(2\gamma_-+1)}$. Then: \begin{equation*}
        L_0v_{\pm} = \underbrace{L_0(Cs^{-\gamma_-})}_{=0} \pm L_0(C_*s^{-2\gamma_-+1}) = \pm C_*s^{-(2\gamma_-+3)}((2\gamma_-+1)^2 - (n-2)(2\gamma_- + 1) + (n-1)).
    \end{equation*} Since for all $n \geq 8$, we have $2\gamma_-(n) + 1 \in (\gamma_-(n), \gamma_+(n))$ and thus: \begin{equation*}
        (2\gamma_-(n)+1)^2 - (n-2)(2\gamma_-(n) + 1) + (n-1) < 0,
    \end{equation*} which follows since $0 = \gamma_{\pm}^2-(n-2)\gamma_{\pm}+(n-1)$. In particular, by choosing $C_*, R \gg 1$ sufficiently large, we obtain: \begin{equation*}
        \begin{split}
            L_0(v_+ - v_1) & =  C_*((2\gamma_-+1)^2 - (n-2)(2\gamma_- + 1) + (n-1))s^{-(2\gamma_-+3)} - \mathcal{O}(s^{-(2\gamma_-+3)}) < 0 \,\, \text{ on }\,\, (0, \infty); \\
            L_0(v_- - v_1) & = -C_*((2\gamma_-+1)^2 - (n-2)(2\gamma_- + 1) + (n-1))s^{-(2\gamma_-+3)} - \mathcal{O}(s^{-(2\gamma_-+3)}) > 0 \,\, \text{ on }\,\, (0, \infty).
        \end{split}
    \end{equation*} Now notice if we write $v(s) = s^{-\gamma_-}w(s)$, then via a simple computation, we get: \begin{equation*}
        L_0v = \frac{p-1}{n-1}s^{-\gamma_-}\left(w'' + \frac{n-1-2\gamma_-}{s}w'\right) =: \widetilde{L}_0w,
    \end{equation*} where Hopf's strong maximum principle \cite[see Theorem 5.3]{GilbargTrudinger} applies for the uniformly elliptic operator $\widetilde{L}_0$ on $(R, \infty)$ without a zeroth-order term. The above computation shows that $w_{\pm}(s) := s^{\gamma_-}(v_{\pm}(s) - v_1(s))$ defines a sub-/super-solution respectively for $\widetilde{L}_0$ on $(R, \infty)$. By construction, we obtain $v_- < v_1 = h_1-f_{\mathbf{C}_{p,q}} < v_+$ on $(R, \infty)$, which gives us an improved asymptotic expansion.
\end{proof}

\subsection{Transformation to a radially symmetric equation on $\mathbb{R}^p$}\label{appendix:RadialLiftRp}

Observe if $u \colon \mathbb{R}^p \rightarrow \mathbb{R}$ is radially symmetric, then we have: \begin{equation}\label{eqn: radLap}
    \nabla_iu(x) = u'(|x|)\frac{x_i}{|x|} \quad \text{and} \quad \nabla_i\nabla_ju(x) = u''(|x|)\frac{x_ix_j}{|x|^2} + u'(|x|)\left( \frac{\delta_{ij}}{|x|} - \frac{x_ix_j}{|x|^3} \right),
\end{equation} where we identify $u$ with a function of one variable whose extension by rotational symmetry to $\mathbb{R}^p$ coincides with $u$.

\begin{lemma}[Laplacian with rotational symmetry]\label{lemma rotsym}
    Let $u \colon \mathbb{R}^p \rightarrow \mathbb{R}$ be rotationally symmetric and sufficiently regular. Then: \begin{equation}
        \Delta_{\mathbb{R}^p} u(x) = u''(|x|) + \frac{p-1}{|x|} u'(|x|) \quad \text{ for all }\, x \in \mathbb{R}^p \setminus \{0\}.
    \end{equation}
\end{lemma}

\begin{prop}
    Let $f : \mathbb R^p \to \mathbb R$ be a rotationally symmetric function $f(x) = f( |x|)$ on $\mathbb R^p$. Then the mean curvature flow can equivalently be written as
    \begin{equation} \label{eqn: alt equation for MCF}
        \partial_t f = \frac{f''}{1 + f'^2} + \frac{p-1}s f' - \frac{q-1}f = (\sqrt{ 1 + |\nabla  f|^2}) \operatorname{div}\left( \frac{\nabla f}{\sqrt{1+ |\nabla f|^2}}\right) - \frac{q-1}f,
    \end{equation}
    where $\nabla, \operatorname{div}$ are the operators for Euclidean space $\mathbb R^p$.
\end{prop}

\begin{rmk}
    In particular, taking the linearisation of \eqref{eqn: alt equation for MCF} at $f = h_{\varrho}$ gives an alternative expression for the linearised mean curvature flow equation that does not include the ``$\frac{p-1}s$'' term and is therefore more amenable to standard parabolic estimates.
\end{rmk}

\begin{prop}
    Let $U \colon \mathbb{R}^p \times (T, \tau_0) \rightarrow \mathbb{R}$ be the extension of the profile evolution for a rescaled flow to an evolution of radially symmetric functions on $\mathbb{R}^p$. Then we can equivalently rewrite the RMCF equation as follows: \begin{equation}\label{eqn: altRMCF}
        \frac{\partial U}{\partial \tau} = \frac{U''}{1 + (U')^2} + \left( \frac{p-1}{s} - \frac{s}{2} \right)U' - \frac{q-1}{U} + \frac{U}{2} = \sqrt{1 + |\nabla U|^2}\operatorname{div}_{\mathbb{R}^p}\left( \frac{\nabla U}{\sqrt{1 + |\nabla U|^2}} \right) + \frac{-x^i}{2}\nabla_iU + \frac{1}{2}U - \frac{q-1}{U}.
    \end{equation}
\end{prop}

\begin{prop}[Linearised equation at time-dependent HS leaves]\label{prop:TransformR^p}
    Let $u,h \colon \mathbb{R}^p \rightarrow \mathbb{R}$ be rotationally symmetric. Then the stability operator for the Gaussian area functional at the given profile $h$ can be written as an operator on rotationally symmetric functions over $\mathbb{R}^p$: \begin{equation}
       \begin{split}
            \mathscr{L}_h u & = \operatorname{div}_{\mathbb{R}^p}\left( \frac{\nabla u}{1 + |\nabla h|^2} \right) + \frac{1}{1 + |\nabla h|^2}\left( \frac{-\nabla^i\nabla^jh \nabla_jh}{1 + |\nabla h|^2} + \left(\frac{q-1}{h} - \frac{h}{2}\right)\nabla^ih - \frac{x^i}{2} \right) \nabla_iu \\
            & \qquad \qquad + \left( \frac{q-1}{h^2} + \frac{1}{2} + \frac{1}{2}(h - \langle x, h\nabla h \rangle_{\mathbb{R}^p})\left(\frac{q-1}{h} - \frac{h}{2}\right) \right)u \\ 
            & = \sqrt{1 + |\nabla h|^2}\operatorname{div}_{\mathbb{R}^p}\left(\frac{\nabla u}{\sqrt{1 + |\nabla h|^2}}\right) - \frac{\nabla^2u(\nabla h, \nabla h)}{1 + |\nabla h|^2} - \frac{\nabla^2h(\nabla h, \nabla u)}{1 + |\nabla h|^2} + \frac{2\nabla^2h(\nabla h, \nabla h)}{(1 + |\nabla h|^2)^2}\langle \nabla h, \nabla u \rangle \\
            & \qquad \qquad + \frac{-1}{1 + |\nabla h|^2} \frac{\langle x + h\nabla h, \nabla u \rangle}{2} + \left( \frac{q-1}{h^2} + \frac{1}{2} + \frac{1}{2}(h - \langle x, \nabla h \rangle)\left(\frac{q-1}{h} - \frac{h}{2}\right)\right)u
       \end{split}
    \end{equation} where $\nabla$ is the (flat) gradient operator over the Euclidean space $\mathbb{R}^p$.
\end{prop}

\noindent This allows us to rewrite the linearised rescaled flow equation as an equation on $\mathbb{R}^p$: \begin{equation}\label{eqn: linAltRMCF2}
    \begin{split}
        \frac{\partial u}{\partial \tau} & = \sqrt{1 + |\nabla h|^2}\operatorname{div}_{\mathbb{R}^p}\left(\frac{\nabla u}{\sqrt{1 + |\nabla h|^2}}\right) - \frac{\nabla^2u(\nabla h, \nabla h)}{1 + |\nabla h|^2} - \frac{\nabla^2h(\nabla h, \nabla u)}{1 + |\nabla h|^2} + \frac{2\nabla^2h(\nabla h, \nabla h)}{(1 + |\nabla h|^2)^2}\langle \nabla h, \nabla u \rangle \\
    & \qquad \qquad + \frac{-1}{1 + |\nabla h|^2} \frac{\langle x + h\nabla h, \nabla u \rangle}{2} + \left( \frac{q-1}{h^2} + \frac{1}{2} + \frac{1}{2}(h - \langle x, \nabla h \rangle)\left(\frac{q-1}{h} - \frac{h}{2}\right)\right)u + g.
    \end{split}
\end{equation}

\begin{lemma}
    Let $(\lambda, \tau_0) \in (0, \infty) \times (T, t)$ and $u$ a solution to (\ref{eqn: linAltRMCF2}) on $\mathbb{R}^p \times (T, \tau_0)$ for some $g$. Consider rescalings of $u$: \begin{equation} \label{eqn : rescaleRMCF}
        \overline{u} = u_{\lambda, \tau_0} \colon \left(0, \frac{s_0}{\lambda}\right) \times \left( \frac{T - \tau_0}{\lambda^2}, \frac{t - \tau_0}{\lambda^2} \right) \longrightarrow \mathbb{R}, \quad \overline{u}(x, \tau) := u(\lambda x, \tau_0 + \lambda^2\tau).
    \end{equation} Then writing $\overline{g}(x, \tau) = \lambda^2g(\lambda x, \tau_0 + \lambda^2\tau)$, we have that $\overline{u}$ solves the following equation: \begin{equation}
        \begin{split}
            \frac{\partial \overline{u}}{\partial \tau} & = \Delta_{\mathbb{R}^p}\overline{u} - \frac{\nabla^2\overline{u}(\widetilde{\nabla h}, \widetilde{\nabla h})}{1 + |\widetilde{\nabla h}|^2} + \frac{\lambda}{1 + |\widetilde{\nabla h}|^2}\left\langle \frac{2\widetilde{\nabla^2h}(\widetilde{\nabla h}, \widetilde{\nabla h})}{1 + |\widetilde{\nabla h}|^2}\widetilde{\nabla h} - 2\widetilde{\nabla^2h}(\cdot, \widetilde{\nabla h}) - \frac{\lambda x + \widetilde{h}\widetilde{\nabla h}}{2}, \nabla \overline{u} \right\rangle \\
            & \qquad \quad + \lambda^2\left( \frac{q-1}{\widetilde{h}^2} + \frac{1}{2} + \frac{1}{2}(\widetilde{h} - \langle \lambda x, \widetilde{\nabla h} \rangle)\left( \frac{q-1}{\widetilde{h}} - \frac{\widetilde{h}}{2} \right) \right)\overline{u} + \overline{g},
        \end{split}
    \end{equation} where we write $\widetilde{\nabla^mh}(x, \tau) = \nabla^m h(\lambda x, \tau_0 + \lambda^2\tau)$ for any $m = 0,1,2, \dots$.
\end{lemma}

\begin{lemma}\label{lemma:profileDecayRescaled}
    Let $\lambda > 0$, $\tau_0 \in (-\infty, 0]$ and denote by $\widetilde{h_{\varrho}}(x, \tau) = h_{\varrho(\tau_0 + \lambda^2\tau)}(\lambda x)$ the extension of the Hardt-Simon profile at scale $\varrho(\tau_0)$. Then we have for any $m, m', l \in \mathbb{N}_0$: \begin{equation}
        \nabla_x^m\widetilde{\nabla^lh_{\varrho}}(x, \tau) = \lambda^m \varrho^{-l+1} \nabla_x^{m+l}h_1\left( \frac{\lambda}{\varrho}x, \tau_0 + \lambda^2\tau \right) \quad \text{ and } \quad \nabla_t\widetilde{h_{\varrho}}(x, t) = \lambda^2\varrho^{-1}\left( h_{\varrho(\tau_0 + \lambda^2\tau)}(\lambda x) - \langle \lambda x, \widetilde{\nabla h_{\varrho}}(x, \tau) \right).
    \end{equation}
\end{lemma}

\section{Proof of Proposition \ref{prop:basis}}\label{appendix:JacobiBasisAsympProof}

\begin{proof}
    The proof will follow a standard fixed point theoretic approach (entirely analogous to \cite[Appendix B]{stolarski23}). Recall: \begin{equation}\label{eqn:divFormHS}
        L_1u = \frac{1}{\rho_1}\frac{d}{ds}\left(\frac{\rho_1}{1 + (h_1')^2}u'\right) + \frac{q-1}{h_1^2}u = 0.
    \end{equation} We will obtain the kernel elements by considering the ansatz $u_0(s) = s^{-\kappa} w(s)$ (resp. $v_0(s) = s^{-\kappa}w(s)$) for suitable $\kappa \geqslant 0$. Then by substituting the ansatz into the equation and integrating twice, we would obtain contraction maps in $w \in C^0$ which admit fixed points. The desired kernel elements will have different asymptotics near $s = 0$ and $s = \infty$ respectively, whence this pair will have to form a basis to the space of solutions to $L_1u = 0$. The details are as follows.
    \begin{proofparts}
        \item \textbf{Construction of $u_0$ near $s = 0$}:  We will first derive a suitable contraction mapping of $C^0([0, s_0])$ for some appropriate $s_0 > 0$. Assume first $u$ is sufficiently regular.
        Notice we can rearrange the equation (\ref{eqn:divFormHS}) and integrate over $[0, \kappa]$ to see: \begin{equation*}
            \frac{\rho_1(\kappa)}{1 + h_1'(\kappa)^2}u'(\kappa) = - (q-1) \int_0^{\kappa} \frac{u(\sigma)}{h_1^2(\sigma)}\rho_1(\sigma)\, d\sigma \,\, \Longleftrightarrow \,\, u'(\kappa) = - (q-1) \frac{1 + h_1'(\kappa)^2}{\rho_1(\kappa)} \int_0^{\kappa} \frac{u(\sigma)}{h_1^2(\sigma)}\rho_1(\sigma)\, d\sigma,
        \end{equation*} for all $\sigma \in [0, s_0]$. Integrating again with the initial condition $u(0) = 1$, we obtain by Fubini's theorem: \begin{equation*}
            u(s) := 1 - (q-1)\int_0^s \int_0^{\kappa} \frac{1 + h_1'(\kappa)^2}{\rho_1(\kappa)}\frac{u(\sigma)}{h_1^2(\sigma)}\rho_1(\sigma)\, d\sigma d\kappa = 1 - (q-1) \int_0^s \left(\int_{\sigma}^s \frac{1 + h_1'(\kappa)^2}{\rho_1(\kappa)} d\kappa\right) \frac{\rho_1(\sigma)}{h_1^2(\sigma)} u(\sigma)\, d\sigma.
        \end{equation*} Now for some $s_0 > 0$ to be determined later, we consider the following map of $C^0([0, s_0])$: \begin{equation}
            F_1 \colon C^0([0, s_0]) \longrightarrow C^0([0, s_0]), \quad F[u](s) := 1 + \int_0^s K_1(s, \sigma) u(\sigma)\, d\sigma,
        \end{equation} where $K_1(s, \sigma) := -(q-1) \frac{\rho_1(\sigma)}{h_1^2(\sigma)}\int_{\sigma}^s \frac{1 + h_1'(\kappa)^2}{\rho_1(\kappa)}\, d\kappa$. Since $h_1$ is smooth and non-degenerate near $s = 0$, we can see that $K$ is smooth and thus $F_1[u] \in C^{\infty}([0, s_0])$ for all $u \in C^0([0, s_0])$. Now recall from the initial data and real-analyticity of the scale-$1$ Hardt-Simon profile near the origin, we have for all $s \ll 1$ sufficiently small: \begin{equation*}
            \begin{split}
                \rho_1(s) & = \frac{s^{p-1}h_1(s)^{q-1}}{\sqrt{1 + h_1'(s)^2}} \leqslant s^{p-1}h_1(s)^{q-1} \lesssim_{p,q} s^{p-1}(1 + s^2 + \mathcal{O}(s^4))^{q-1} \lesssim_{p,q} s^{p-1}(1 + \mathcal{O}(s^{2(q-1)})); \\
                \rho_1(s) & = \frac{s^{p-1}h_1(s)^{q-1}}{\sqrt{1 + h_1'(s)^2}} \gtrsim_{p,q} s^{p-1}h_1(s)^{q-1} = s^{p-1}(1 + s^2 + \mathcal{O}(s^4))^{q-1} \geqslant s^{p-1}.
            \end{split}
        \end{equation*} Using the above control on the density $\rho_1$ and the convexity of the profile $h_1$, we can deduce a uniform bound on $K(s, \sigma)$: \begin{equation*}
            |K_1(s, \sigma)| \leqslant (q-1) \rho_1(\sigma) (1 + \|h_1'\|_{C^0([0, \infty))}^2) \int_{\sigma}^s \frac{d\kappa}{\rho_1(\kappa)} \lesssim_{p,q} \sigma^{p-1}(1 + \mathcal{O}(\sigma^{2(q-1)})) \int_{\sigma}^s \frac{d\kappa}{\kappa^{p-1}} \lesssim \sigma \leqslant s_0,
        \end{equation*} provided that we choose $s_0 \ll 1$ sufficiently small (i.e. within the radius of convergence for expansion of $h_1$ at $s = 0$). Thus: \begin{equation*}
            |F_1[u_1](s) - F_1[u_2](s)| \leqslant \int_0^s |K_1(s, \sigma)||u_1(\sigma) - u_2(\sigma)|\, d\sigma \lesssim_{p,q} \|u_1 - u_2\|_{C^0([0, s_0])} \int_0^s \sigma\, d\sigma \leqslant \frac{s_0^2}{2}\|u_1 - u_2\|_{C^0([0, s_0])},
        \end{equation*} which clearly holds for all $s \in [0, s_0]$. By choosing $s_0 \ll 1$, we can see that $F$ defines a contraction map, which thus admits a fixed point $u_0 = F_1[u_0] \in C^{\infty}([0, s_0]) \subset C^0([0, s_0])$ by Banach's fixed point theorem. Now notice by the estimate on $K_1(s, \sigma)$: \begin{equation*}
            |u_0(s)| = |F_1[u_0](s)| \leqslant 1 + \int_0^s |K_1(s, \sigma)||u_0(\sigma)|\, d\sigma \lesssim_{p,q} 1 + \|u_0\|_{C^0([0, s_0])} \int_0^s \sigma\, d\sigma = 1 + o(s^2) \quad \text{ as }\,\, s \rightarrow 0.
        \end{equation*} Moreover we can differentiate $K(\cdot, \sigma)$ using the Leibniz integral rule: \begin{equation*}
            \frac{\partial}{\partial s} K_1(s, \sigma) = -(q-1)\frac{\rho_1(\sigma)}{h_1^2(\sigma)}\frac{\partial}{\partial s} \int_{\sigma}^s \frac{1 + h_1'(\kappa)^2}{\rho_1(\kappa)}\,d\kappa = -(q-1)\frac{\rho_1(\sigma)}{h_1^2(\sigma)} \frac{1 + h_1(s)^2}{\rho_1(s)},
        \end{equation*} which then gives us: \begin{equation*}
            |u_0'(s)| = \left|-(q-1) \frac{1 + h_1(s)^2}{\rho_1(s)} \int_0^s \frac{\rho_1(\sigma)}{h_1^2(\sigma)} u_0(\sigma) \, d\sigma \right| \lesssim_{p,q} \frac{\|u_0\|_{C^0([0, s_0])}}{s^{p-1}} \int_0^s \sigma^{p-1}\, d\sigma \lesssim s\|u_0\|_{C^0([0, s_0])} = o(1).
        \end{equation*} We also notice that $u_0$ is necessarily a solution to the homogeneous equation $L_1u = 0$ from rearranging above: \begin{equation*}
           \frac{\rho_1(s)}{1 + h_1'(s)^2} u_0'(s) + \int_0^s \frac{q-1}{h_1^2(\sigma)}u_0(\sigma) \rho_1(\sigma)\, d\sigma = 0 \,\, \Longrightarrow \,\, \frac{1}{\rho_1(s)} \frac{d}{ds}\left(\frac{\rho_1(s)}{1 + h_1'(s)^2}u_0'(s)\right) + \frac{q-1}{h_1^2(s)}u_0(s) = 0,
        \end{equation*} which follows from differentiating again using the Leibniz integral rule. The standard existence and uniqueness theory for linear ODEs can now be used to extend $u_0$ to a smooth solution on $(0, \infty)$, which has the required asymptotics near $s = 0$. 
        \item \textbf{Construction of $v_0$ near $s = 0$:}  We consider the ansatz $v(s) = s^{-(p-2)}w(s)$ for solutions to the homogeneous equation $L_1u = 0$ where $w$ is for now assumed to be sufficiently smooth near the origin. Notice first: \begin{equation*}
            v'(s) = s^{-(p-2)}\left(w'(s) - \frac{p-2}{s}w(s)\right) \quad \text{and} \quad v''(s) = s^{-(p-2)}\left(w''(s) - \frac{2(p-2)}{s}w'(s) + \frac{(p-1)(p-2)}{s^2}w(s)\right).
        \end{equation*} Substituting the above into the linearised equation $L_1v = 0$ and rearranging gives us: \begin{equation*}
            s^{-(p-2)}\left(\frac{w''}{1 + (h_1')^2} + \left(\frac{p-1}{s} - \frac{2h_1''h_1'}{(1 + (h_1')^2)^2} + \frac{2(p-2)}{s(1 + (h_1')^2)}\right)w' + \left(\frac{q-1}{h_1^2} + \frac{2(p-2)}{s}\frac{h_1''h_1'}{(1 + (h_1')^2)^2}\right)w \right) = 0,
        \end{equation*} which can be reformulated into divergence form after multiplying both sides by $s^{-2(p-2)}$: \begin{equation}\label{eqn:new2}
            \frac{1}{\rho_1(s)}\frac{d}{ds}\left(\frac{s^{-2(p-2)\rho_1(s)}}{1 + h_1'(s)^2}w'(s)\right) + s^{-2(p-2)}\left(\frac{q-1}{h_1^2(s)} + \frac{2(p-2)}{s}\frac{h_1''(s)h_1'(s)}{(1 + h_1'(s)^2)^2}\right)w(s) = 0. 
        \end{equation} To simplify notations, we denote by $\xi_1(s) = s^{-2(p-2)}\rho_1(s)$ and $V(s) = \frac{q-1}{h_1^2(s)} + \frac{2(p-2)}{s}\frac{h_1''(s)h_1'(s)}{(1 + h_1'(s)^2)^2}$, where we remark: \begin{equation}\label{eqn:asym2}
            \begin{dcases*}
                \xi_1(s) = \frac{s^{-(p-3)} h_1(s)^{q-1}}{\sqrt{1 + h_1'(s)^2}} \sim_{p,q} s^{-(p-3)}(1 + \frac{q-1}{2p}s^2 + \mathcal{O}(s^4))^{q-1} \sim s^{-(p-3)}; \\
                \, V(s) = \frac{q-1}{h_1^2(s)} + \frac{2(p-2)}{s}\frac{h_1''(s)h_1'(s)}{(1 + h_1'(s)^2)^2} \lesssim_{p,q} 1 + \frac{1}{s}\left(\frac{\frac{(q-1)^2}{p^2}s}{(1 + o(1)^2)^2}\right) \lesssim_{p,q} s;
            \end{dcases*} \quad \text{ as } \,\, s \rightarrow 0.
        \end{equation} The above follows from the expansion of the Hardt-Simon profile at $s = 0$. Integrating the divergence form equation gives: \begin{equation*}
            \frac{\xi_1(\kappa)}{1 + h_1'(\kappa)^2}w'(\kappa) = \int_{\kappa}^{s_0} \xi_1(\sigma)V(\sigma)w(\sigma)\, d\sigma,
        \end{equation*} which follows by assuming a terminal data $w'(s_0) = 0$. Imposing in addition $w(s_0) = 0$, formally by Fubini's theorem: \begin{equation*}
            w(s) = 1 - \int_s^{s_0} \int_{\kappa}^{s_0} \frac{1 + h_1'(\kappa)^2}{\xi_1(\kappa)} \xi_1(\sigma)V(\sigma) w(\sigma)\, d\sigma\, d\kappa = 1 - \int_s^{s_0} \left(\xi_1(\sigma)V(\sigma) \int_s^{\sigma} \frac{1 + h_1'(\kappa)^2}{\xi_1(\kappa)} \, d\kappa \right) w(\sigma)\, d\sigma. 
        \end{equation*} where we set $K_2(s, \sigma) = -\xi_1(\sigma)V(\sigma) \int_s^{\sigma} \frac{1 + h_1'(\kappa)^2}{\xi_1(\kappa)} \, d\kappa$. Now consider the following mapping from $C^0([0, s_0])$ for $s_0 \ll 1$: \begin{equation}
            F_2 \colon C^0([0, s_0]) \longrightarrow C^0([0, s_0]), \quad F_2[w](s) = 1 + \int_s^{s_0} K_2(s, \sigma)w(\sigma)\, d\sigma.
        \end{equation} Notice from (\ref{eqn:asym2}) first the pointwise estimate on the kernel $K_2(s, \sigma)$: \begin{equation*}
            |K_2(s, \sigma)| \lesssim_{p,q} \xi_1(\sigma)V(\sigma) \int_s^{\sigma} \frac{d\kappa}{\xi_1(\kappa)} \lesssim \sigma^{-(p-3)} \int_s^{\sigma} \frac{d\kappa}{\kappa^{-(p-3)}} \lesssim \sigma,
        \end{equation*} which also implies that $F_2$ maps $C^0([0, s_0])$ to $C^0([0, s_0])$ for $s_0 \ll 1$. Now we have for all $w_1, w_2 \in C^0([0, s_0])$: \begin{equation*}
            |F_2[w_1](s) - F_2[w_2](s)| \leqslant \int_s^{s_0} K_2(s, \sigma)|w_1(\sigma) - w_2(\sigma)|\, d\sigma \lesssim_{p,q} \|w_1 - w_2\|_{C^0([0, s_0])} \int_0^{s_0} \sigma\, d\sigma \lesssim s_0^2\|w_1 - w_2\|_{C^0([0, s_0])},
        \end{equation*} which holds for all $s \in [0, s_0]$. Thus by Banach's fixed point theorem again, there exists some $w_0 \in C^0([0, s_0])$ such that: \begin{equation*}
            w_0(s) = F_2[w_0](s) = 1 + \int_s^{s_0} K_2(s, \sigma)w_0(\sigma)\, d\sigma \quad \text{ for all } \,\, s \in [0, s_0].
        \end{equation*} From the pointwise bound on $K_2$, we can easily see that $w_0$ must in fact be smooth on $[0, s_0]$. Using the Leibniz integral rule to differentiate the above expression, we can see that $w_0$ solves (\ref{eqn:new2}) and thus $v_0(s) = s^{-(p-2)}w_0(s)$ defines a solution to $L_1v = 0$ on $(0, s_0)$. Furthermore, notice: \begin{equation*}
           |w_0(s) - 1| = \left|\int_s^{s_0} K_2(s, \sigma)w_0(\sigma) \right| \lesssim_{p,q} \|w_0\|_{C^0([0, s_0])} \int_0^{s_0} \sigma\, d\sigma \lesssim s_0^2,
        \end{equation*} whence by choosing $s_0 \ll 1$ sufficiently small, we can make $w_0$ arbitrarily close to $1$ and thus $w_0 \sim 1$ near $s = 0$. Again using the existence and uniqueness theory for linear ODEs, we can $v_0$ to a global solution to $L_1v = 0$ on $(0, \infty)$ satisfying $v_0 \sim s^{-(p-2)}$ near the origin.
        \item \textbf{Construction of $u_{\pm}$ near $s = \infty$:} To obtain the behaviour of kernel elements near infinity, we first write the equation $L_1u = 0$ as a perturbation of the cone equation. Indeed, for all $u \in \ker L_1$: \begin{equation*}
           0 = (1 + h_1'(s)^2)L_1u(s) =  u'' + \left(\frac{p-1}{s}(1 + h_1'(s)^2) - \frac{2h_1''(s)h_1'(s)}{1 + h_1'(s)^2}\right)u'(s) + \frac{q-1}{h_1^2(s)}u(s).
        \end{equation*} Notice from the asymptotics of the scale-1 Hardt-Simon profile, we can deduce: \begin{equation*}
            1 + h_1'(s)^2 = 1 + \left( c + C_{p,q}s^{-(1+\gamma_-)} + \mathcal{O}(s^{-(2 + \gamma_-)}) \right)^2 = 1 + c^2 + \mathcal{O}(s^{-(1 + \gamma_-)}) = \frac{n-1}{p-1} + \mathcal{O}(s^{-(1+\gamma_-)}) \quad \text{ as }\,\, s \rightarrow \infty.
        \end{equation*} In particular, we can use the above to view $(1 + h_1'(s)^2)L_1u = 0$ as a perturbation of the cone equation near $s = \infty$ since: \begin{equation*}
            \begin{split}
                \frac{p-1}{s^2}(1 + h_1'(s)^2) - \frac{2h_1''(s)h_1'(s)}{1 + h_1'(s)^2} & = \frac{p-1}{s^2}\left(\frac{n-1}{p-1} + \mathcal{O}(s^{-(1+\gamma_-}))\right) + \mathcal{O}(s^{-(2 + \gamma_-)}) = \frac{n-1}{s} + \mathcal{O}(s^{-(2+\gamma_-)}); \\
                \frac{q-1}{h_1^2(s)}(1 + h_1'(s)^2) & = \frac{p-1}{s^2}\frac{1}{1 + \mathcal{O}(s^{-(1+\gamma_-)})}\left(\frac{n-1}{p-1} + \mathcal{O}(s^{-(1+\gamma_-)})\right) = \frac{n-1}{s^2} + \mathcal{O}(s^{-(3+\gamma_-)});
            \end{split}
        \end{equation*} which allows us to rewrite the equation as follows: \begin{equation}\label{eqn:rewrite3}
            u''(s) + \left(\frac{n-1}{s} + B_2(s)\right)u'(s) + \left(\frac{n-1}{s^2} + B_3(s)\right)u(s) = 0 \quad \text{ as }\,\, s \rightarrow \infty,
        \end{equation} where $B_k(s) = \mathcal{O}(s^{-(k+\gamma_-)})$ for $k = 2,3$. Now consider the ansatz $u(s) = s^{-\gamma}w(s)$ where $\gamma = \gamma_{\pm}$ solves the equation: \begin{equation*}
            \gamma(\gamma + 1) - (n-1)\gamma + (n-1) = \gamma^2 - (n-2)\gamma + (n-1) = 0 \quad \text{i.e. }\, \gamma = \gamma_{\pm} = \frac{n-2}{2} \pm \frac{1}{2}\sqrt{n^2 - 8n + 8}.
        \end{equation*} Similar to the computation in Part $2$, we can easily deduce: \begin{equation*}
            u'(s) = s^{-\gamma}\left(w'(s) - \frac{\gamma}{s}w(s)\right) \quad \text{ and } \quad u''(s) = s^{-\gamma}\left(w''(s) - \frac{2\gamma}{s}w'(s) + \frac{\gamma(\gamma+1)}{s^2}w(s)\right).
        \end{equation*} Substituting the ansatz into (\ref{eqn:rewrite3}) and using the equation solved by $\gamma$, we obtain an equation for $w$: \begin{equation*}
            s^{-\gamma}\left( w''(s) + \left(\frac{n-1-2\gamma}{s} + B_2(s)\right)w'(s) + \left(B_3(s) - \frac{\gamma}{s}B_2(s)\right)w(s) \right) = 0,
        \end{equation*} from which we can deduce a divergence-form equation satisfied by $w$: \begin{equation}
            \frac{d}{ds}\left(s^{n-1-2\gamma}w'(s)\right) = -s^{n-1-2\gamma}\left(B_2(s)w'(s) + \widetilde{B}_3(s)w(s)\right),
        \end{equation} where we have denoted by $\widetilde{B}_3(s) = B_3(s) - \frac{\gamma}{s}B_2(s) = \mathcal{O}(s^{-(3+\gamma)})$. Integrating over $(s_0, \kappa)$ with $w'(s_0) = 0$ gives: \begin{equation*}
            \kappa^{n-1-2\gamma}w'(\kappa) = -\int_{s_0}^{\kappa} \sigma^{n-1-2\gamma}B_2(\sigma)w'(\sigma)\, d\sigma - \int_{s_0}^{\kappa}\sigma^{n-1-2\gamma}\widetilde{B}_3(\sigma)w(\sigma)\, d\sigma.
        \end{equation*} Integrating again and formally applying Fubini's theorem gives us: \begin{equation*}
            w(s) - w(s_0) = -\int_{s_0}^s \left( \sigma^{n-1-2\gamma}B_2(\sigma) \int_{\sigma}^s \frac{d\kappa}{\kappa^{n-1-2\gamma}}\right)w'(\sigma)\, d\sigma - \int_{s_0}^s \left(\sigma^{n-1-2\gamma} \widetilde{B}_3(\sigma) \int_{\sigma}^s \frac{d\kappa}{\kappa^{n-1-2\gamma}} \right)w(\sigma)\, d\sigma.
        \end{equation*} Therefore we consider the following map of $C^1([s_0, \infty))$ for some $s_0 > 1$ to be determined later: \begin{equation}
            F \colon C^1([s_0, \infty)) \longrightarrow C^1([s_0, \infty)), \quad F[w](s) := 1 + \int_{s_0}^s \zeta_2(s, \sigma)w'(\sigma)\, d\sigma + \int_{s_0}^s \zeta_3(s, \sigma)w(\sigma)\, d\sigma,
        \end{equation} where we have denoted by $\zeta_2(s, \sigma) = -\sigma^{n-1-2\gamma}B_2(\sigma) \int_{\sigma}^s \frac{d\kappa}{\kappa^{n-1-2\gamma}}$ and $\zeta_3(s, \sigma) = \sigma^{n-1-2\gamma}\widetilde{B}_3(\sigma) \int_{\sigma}^s \frac{d\kappa}{\kappa^{n-1-2\gamma}}$. Notice: \begin{equation}
            \begin{split}
                |\zeta_k(s, \sigma)| & \lesssim \sigma^{n-1-2\gamma}\sigma^{-(k+\gamma)} \int_{\sigma}^s \frac{d\kappa}{\kappa^{n-1-2\gamma}} \lesssim \sigma^{-(k-1+\gamma)} \quad \text{ for }\,\, k= 2,3; \\
                \left|\frac{\partial \zeta_2}{\partial s}(s, \sigma)\right| & = \left|\sigma^{n-1-2\gamma}B_2(\sigma) s^{-n-1-2\gamma}\right| \lesssim \sigma^{n-1-2\gamma}\sigma^{-(2+\gamma)}s^{-(n-1-2\gamma)}; \\
                |\zeta_3(s, \sigma)| & = \left|\sigma^{n-1-2\gamma}\widetilde{B}_3(\sigma)s^{-(n-1-2\gamma)}\right| \lesssim \sigma^{n-1-2\gamma}\sigma^{-(3+\gamma)}s^{-(n-1-2\gamma)};
            \end{split}
        \end{equation} which follows from Leibniz's integral rule and the fact $\zeta_k(s,s) = 0$. Thus for all $w_1, w_2 \in C^1([s_0, \infty))$ and $s \geqslant s_0$: \begin{equation*}
            \begin{split}
                |F[w_1](s) - F[w_2](s)| & \lesssim \|w_1'-w_2'\|_{C^0([s_0, \infty))} \int_{s_0}^s \sigma^{-(1+\gamma)}\, d\sigma + \|w_1 - w_2\|_{C^0([s_0, \infty))} \int_{s_0}^s \sigma^{-(2+\gamma)}\, d\sigma \\
                 \lesssim s_0^{-\gamma}&\|w_1' - w_2'\|_{C^0([s_0, \infty))} + s_0^{-(1+\gamma)}\|w_1 - w_2\|_{C^0([s_0, \infty))} \lesssim s_0^{-\gamma}\|w_1-w_2\|_{C^1([s_0, \infty))}; \\
                \left|\frac{d}{ds}F[w_1](s) - \frac{d}{ds}F[w_2](s)\right| & \lesssim \int_{s_0}^s \left|\frac{\partial \zeta_2}{\partial s}(s, \sigma) \right||w_1'(\sigma) - w_2'(\sigma)|\, d\sigma + \int_{s_0}^s \left|\frac{\partial \zeta_3}{\partial s}(s, \sigma)\right| |w_1(\sigma) - w_2(\sigma)|\, d\sigma \\
                \lesssim s_0^{-(n-1-2\gamma)}&\|w_1 - w_2\|_{C^1([s_0, \infty))}\int_{s_0}^s \sigma^{n-1-2\gamma}\sigma^{-(2+\gamma)}\, d\sigma \lesssim s_0^{-(1+\gamma)}\|w_1 - w_2\|_{C^1([s_0, \infty))}.
            \end{split}
        \end{equation*} In particular, by choosing $s_0 \gg 1$ sufficiently large, $F$ defines a contraction of $C^1([s_0, \infty))$ and thus admits a fixed point $w_{\pm}$ for each choice of $\gamma = \gamma_{\pm}$: \begin{equation}
            w_{\pm}(s) = F_{\gamma_{\pm}}[w_{\pm}](s) = 1 + \int_{s_0}^s \zeta_2(s, \sigma)w_{\pm}'(\sigma)\, d\sigma + \int_{s_0}^s \zeta_3(s, \sigma)w_{\pm}(\sigma)\, d\sigma.
        \end{equation} Similar to previous steps, we can check that $u_{\pm}(s) = s^{-\gamma_{\pm}}w_{\pm}$ indeed defines a classical solution to $L_1u = 0$ on $[s_0, \infty)$ and $w_{\pm}(s) \sim 1$ near $s = \infty$. Standard existence and uniqueness theory for linear ODEs then applies which allows us to extend to a global solution on $[0, \infty)$ with required asymptotics near $s = \infty$.
    \end{proofparts} Now an interpolation argument gives us the required basis with prescribed asymptotics near $s = 0$ and $s = \infty$.
\end{proof}

\section{Proof of weighted Schauder estimates}

\subsection{Elliptic estimates: $L_{h_1}$-Jacobi equation}\label{appendix:ellipticEsts}

\begin{proof}[Proof of Proposition \ref{prop:EllipticSchauderOriginHS1}]
    Let $\lambda_k = 2^{-k}$ for all $k \in \mathbb{N}$, where $\lambda_k \rightarrow 0$ as $k \rightarrow \infty$. Consider rescalings by $\lambda_k$: \begin{equation*}
        \begin{dcases*}
            u_k(s) := \lambda_k^{-2}u(\lambda_ks); \\
            g_k(s) := g(\lambda_ks);
        \end{dcases*} \quad \text{ for all }\,\, s \in [0, \infty).
    \end{equation*} Using the elliptic equation solved by $u,g$, we can derive an equation solved by the rescaled functions $u_k, g_k$ for each $k \in \mathbb{N}$: \begin{equation*}
        \begin{split}
            g_k(s) & = g(\lambda_ks) = (L_{h_1}u)(\lambda_ks) = \frac{u''(\lambda_ks)}{1+h_1'(\lambda_ks)^2} + \left(\frac{p-1}{\lambda_ks} - \frac{2h_1''(\lambda_ks)h_1'(\lambda_ks)}{(1+h_1'(\lambda_ks)^2)^2} \right)u'(\lambda_ks) + \frac{q-1}{h_1^2(\lambda_ks)}u(\lambda_ks) \\
            & =  \frac{u''(\lambda_ks)}{1+h_1'(\lambda_ks)^2} + \left(\frac{p-1}{s} - \frac{2\lambda_k h_1''(\lambda_ks)h_1'(\lambda_ks)}{(1+h_1'(\lambda_ks)^2)^2} \right)\lambda_k^{-1}u'(\lambda_ks) + \frac{q-1}{\lambda_k^{-2}h_1^2(\lambda_ks)}\lambda_k^{-2}u(\lambda_ks)\\
            & = \frac{u_k''(s)}{1+h_{\lambda_k^{-1}}'(s)^2} + \left(\frac{p-1}{s} - \frac{2h_{\lambda_k^{-1}}''(s)h_{\lambda_k^{-1}}'(s)}{(1+h_{\lambda_k^{-1}}'(s)^2)^2}\right)u_k'(s) + \frac{q-1}{h_{\lambda_k^{-1}}^2(s)}u_k(s) = \left(L_{h_{\lambda_k^{-1}}}u_k\right)(s).
        \end{split}
    \end{equation*} Now notice it is straight-forward to check that $L_{h_{\lambda_k^{-1}}} \rightarrow \frac{\partial^2}{\partial s^2} + \frac{p-1}{s}\frac{\partial}{\partial s}$, in the sense that the coefficients converge locally uniformly in $s \in [0, \infty)$. Extending $u_k, g_k, h_{\lambda_k^{-1}}$ to radially symmetric functions on $\mathbb{R}^p$, we can see that the limiting operator is the radial Laplacian $\Delta_{\mathbb{R}^p}$. This implies that the standard interior elliptic Schauder estimate applies to give us: \begin{equation*}
        \|u_k\|_{C^{2, \alpha}([\frac{s_2}{2}, s_2])} \lesssim \|u_k\|_{C^0([\frac{s_2}{3}, 2s_2])} + \|g_k\|_{C^{0,\alpha}([\frac{s_2}{3}, 2s_2])} \quad \text{ for all }\,\, k \in \mathbb{N},
    \end{equation*} where the implicit constant in the above estimate is uniform in $k \in \mathbb{N}$. Multiplying both sides by $(1+\lambda_k)^{\gamma_-}$ gives: \begin{equation*}
        (1+\lambda_k)^{\gamma_-}\|u_k\|_{C^{2, \alpha}([\frac{s_2}{2}, s_2])} \lesssim (1+\lambda_k)^{\gamma_-}\|u_k\|_{C^0([\frac{s_2}{3}, 2s_2])} + (1+\lambda_k)^{\gamma_-}\|g_k\|_{C^{0,\alpha}([\frac{s_2}{3}, 2s_2])},
    \end{equation*} which holds for each fixed arbitrary $k \in \mathbb{N}$ (since $\lambda_k \rightarrow 0$). Now unpacking the definition of our rescalings gives: \begin{equation*}
        \begin{split}
            (1+\lambda_k)^{\gamma_-}&\|u_k\|_{C^{2, \alpha}(\frac{s_2}{2}, s_2)} = (1+\lambda_k)^{\gamma_-}\left(\sum_{j = 0}^2 \sup_{s \in [\frac{s_2}{2}, s_2]} |u_k^{(j)}(s)| + \sup_{\sigma_1 \neq \sigma_2 \in [\frac{s_2}{2}, s_2]} \frac{|u_k''(\sigma_1) - u_k''(\sigma_2)|}{|\sigma_1 - \sigma_2|^{\alpha}} \right) \\
            = \sum_{j = 0}^2 &\sup_{s \in [\frac{s_2}{2}\lambda_k, \lambda_ks_2]} \lambda_k^{j-2}(1+\lambda_k)^{\gamma_-}|u^{(j)}(s)| + \sup_{\sigma_1 \neq \sigma_2 \in [\frac{s_2}{2}\lambda_k, s_2\lambda_k]} \lambda_k^{\alpha}(1+\lambda_k)^{\gamma_-} \frac{|u''(\sigma_1) - u''(\sigma_2)|}{|\sigma_1 - \sigma_2|^{\alpha}} \\
            \sim \sum_{j = 0}^2 & \sup_{2^{-(k+1)}s_2, 2^{-ks_2}} s^{j-2}(1+s)^{\gamma_-}|u^{(j)}(s)| + \sup_{\sigma_1 \neq \sigma_2 \in [2^{-(k+1)}s_2, 2^{-k}s_2]} \left(\min_{i = 1,2} \sigma_i^{\alpha}(1+s)^{\gamma_-} \right) \frac{|u''(\sigma_1) - u''(\sigma_2)|}{|\sigma_1 - \sigma_2|^{\alpha}}; \\
            (1+\lambda_k)^{\gamma_-}&\|u_k\|_{C^0([\frac{s_2}{3}, 2s_2])} = \sup_{s \in [\frac{s_2}{3}, 2s_2]} \lambda_k^{-2}(1+\lambda_k)^{\gamma_-}|u(\lambda_ks)| \sim \sup_{s \in [\frac{s_2}{3}2^{-k}, 2^{-k+1}s_2]} s^{-2}(1+s)^{\gamma_-}|u(s)|; \\
            (1+\lambda_k)^{\gamma_-}&\|g_k\|_{C^{0,\alpha}([\frac{s_2}{3}, 2s_2])} = (1+\lambda_k)^{\gamma_-} \left( \sup_{s \in [\frac{s_2}{3}, 2s_2]} |g(\lambda_ks)| + \sup_{\sigma_1 \neq \sigma_2 \in [\frac{s_2}{3}, 2s_2]} \frac{|g(\lambda_k\sigma_1) - g(\lambda_k\sigma_2)|}{|\sigma_1 - \sigma_2|^{\alpha}} \right) \\ 
            & \sim \sup_{s \in [\frac{s_2}{3}2^{-k}, 2^{-k+1}s_2]} (1+s)^{\gamma_-}|g(s)| + \sup_{\sigma_1 \neq \sigma_2 \in [\frac{s_2}{3}2^{-k}, 2^{-k+1}s_2]} \left(\min_{i = 1,2} \sigma_i^{\alpha}(1+\sigma_i)^{\alpha} \right) \frac{|g(\sigma_1) - g(\sigma_2)|}{|\sigma_1 - \sigma_2|^{\alpha}}.
        \end{split}
    \end{equation*} Now substituting the above into the unweighted Schauder estimate for $u_k, g_k$ and taking supremum over all $k \in \mathbb{N}$ gives us the required weighted a priori estimate near the origin.
\end{proof}

\begin{proof}[Proof of Proposition \ref{prop:EllipticSchauderOriginHS1}]
    Let $\lambda_k = 2^k$ for all $k \in \mathbb{N}$ and notice $\lambda_k \downarrow \infty$ as $k \rightarrow \infty$. Consider the following rescalings: \begin{equation*}
        \begin{dcases*}
            u_k(s) := u(\lambda_ks); \\
            g_k(s) := \lambda_k^2g(\lambda_ks);
        \end{dcases*} \quad \text{ for all }\,\, s \in [0, \infty).
    \end{equation*} Now we can derive an equation satisfied by $u_k, g_k$ via rescaling the $L_1$-Poisson equation: \begin{equation*}
        \begin{split}
            g(\lambda_ks) & = (L_{h_1}u)(\lambda_ks) = \frac{u''(\lambda_ks)}{1+h_1'(\lambda_ks)^2} + \left(\frac{p-1}{\lambda_ks} - \frac{2h_1''(\lambda_ks)^2h_1'(\lambda_ks)}{(1+h_1'(\lambda_ks)^2)^2} \right)u'(\lambda_ks) + \frac{q-1}{h_1^2(\lambda_ks)}u(\lambda_ks) \\
            & = \frac{\lambda_k^{-2}u_k''(s)}{1+h_{\lambda_k^{-1}}'(s)^2} + \frac{1}{\lambda_k}\left(\frac{p-1}{s} + \frac{2h_{\lambda_k^{-1}}''(s)h_{\lambda_k^{-1}}'(s)}{(1+h_{\lambda_k^{-1}}'(s)^2)^2}\right)\frac{1}{\lambda_k}u_k'(s) + \frac{q-1}{\lambda_k^2h_{\lambda_k^{-1}}^2(s)}u_k(s) = \frac{1}{\lambda_k^2}\left(L_{h_{\lambda_k^{-1}}}u_k\right)(s),
        \end{split}
    \end{equation*} which in turn is equivalent to $L_{h_{\lambda_k^{-1}}}u_k = g_k$ for each $k \in \mathbb{N}$. Now recall $h_{\lambda_k^{-1}} \rightarrow f_{\mathbf{C}_{p,q}}$ in the $C^{\infty}_{loc}((0, \infty))$ sense, we can see that the coefficients of $L_{\lambda_k^{-1}}$ converge locally uniformly to the ones of the stability operator $L_f$ over the cone $\mathbf{C}_{p,q}$. Notice $L_f$ has uniformly bounded coefficients away from the origin, which thus implies the uniform-in-$k$ boundedness of coefficients of $L_{h_{\lambda_k^{-1}}}$ on $[R/2, \infty)$. In particular, standard interior elliptic estimate applies to give: \begin{equation*}
        \|u_k\|_{C^{2, \alpha}([\frac{R}{2}, R])} \lesssim_{p,q,R} \|u_k\|_{C^0([\frac{R}{3}, 2R])} + \|g_k\|_{C^{0,\alpha}([\frac{R}{3}, 2R])} \quad \text{ for all }\,\, k \in \mathbb{N}.
    \end{equation*} Now for each fixed $k \in \mathbb{N}$, multiplying both sides of the above inequality by $\lambda_k^{\gamma_- - 2}$ gives us: \begin{equation*}
        \lambda_k^{\gamma_--2}\|u_k\|_{C^{2, \alpha}([\frac{R}{2}, R])} \lesssim_{p,q,R} \lambda_k^{\gamma_--2}\|u_k\|_{C^0([\frac{R}{3}, 2R])} + \lambda_k^{\gamma_--2}\|g_k\|_{C^{0,\alpha}([\frac{R}{3}, 2R])}.
    \end{equation*} Unpacking the rescaling in our definition of $u_k, g_k$ yields terms comparable to the weighted norms: \begin{equation*}
        \begin{split}
            \lambda_k^{\gamma_--2}\|u_k\|_{C^{2, \alpha}([\frac{R}{2}, R])} & = \lambda_k^{\gamma_--2}\left(\sum_{j = 0}^2 \sup_{s \in [\frac{R}{2}, R]} |u_k^{(j)}(s)| + \sup_{\sigma_1 \neq \sigma_2 \in [\frac{R}{2}, R]} \frac{|u_k''(\sigma_1) - u_k''(\sigma_2)|}{|\sigma_1 - \sigma_2|^{\alpha}}\right) \\
            & = \sum_{j = 0}^2 \sup_{s \in [\frac{R}{2}\lambda_k, R\lambda_k]} \lambda_k^{\gamma_- - 2 + j} |u^{(j)}(s)| + \sup_{\sigma_1 \neq \sigma_2 \in [\frac{R}{2}\lambda_k, R\lambda_k]} \lambda_k^{\gamma_- + \alpha} \frac{|u''(\sigma_1) - u''(\sigma_2)|}{|\sigma_1 - \sigma_2|^{\alpha}} \\
            & \sim \sum_{j = 0}^2 \sup_{s \in [2^{k-1}R, 2^kR]} s^{\gamma_- - 2+j}|u^{(j)}(s)| + \sup_{\sigma_1 \neq \sigma_2 \in [2^{k-1}R, 2^kR]} \left(\min_{i = 1,2} \sigma_i^{\gamma_- + \alpha}\right) \frac{|u''(\sigma_1) - u''(\sigma_2)|}{|\sigma_1 - \sigma_2|^{\alpha}}; \\
            \lambda_k^{\gamma_- - 2}\|u_k\|_{C^0([\frac{R}{3}, 2R])} & = \sup_{s \in [\frac{R}{3}, 2R]} \lambda_k^{\gamma_--2}|u_k(s)| = \sup_{s \in [\frac{R}{3}, 2R]} \lambda_k^{\gamma_--2}|u(\lambda_k s)| \\
            & = \sup_{s \in [\frac{R}{3}\lambda_k, 2R\lambda_k]} \lambda_k^{\gamma_--2}|u(s)| \sim \sup_{s \in [2^k\frac{R}{3}, 2^{k+1}R]} s^{\gamma_--2}|u(s)|; \\
            \lambda_k^{\gamma_--2}\|g_k\|_{C^{0, \alpha}([\frac{R}{3}, 2R])} & = \sup_{s\in [\frac{R}{3}, 2R]} \lambda_k^{\gamma_--2}|g_k(s)| + \sup_{\sigma_1 \neq \sigma_2 \in [\frac{R}{3}, 2R]} \lambda_k^{\gamma_--2}\frac{|g_k(\sigma_1) - g_k(\sigma_2)|}{|\sigma_1 - \sigma_2|^{\alpha}} \\
            & = \sup_{s \in [\frac{R}{3}\lambda_k, 2R\lambda_k]} \lambda_k^{\gamma_-}|g(s)| + \sup_{\sigma_1 \neq \sigma_2 \in [\frac{R}{3}\lambda_k, 2R\lambda_k]}\lambda_k^{\gamma_-+\alpha} \frac{|g(\sigma_1) - g(\sigma_2)|}{|\sigma_1 - \sigma_2|^{\alpha}} \\
            & \sim \sup_{s \in [2^k\frac{R}{3}, 2^{k+1}R]} s^{\gamma_-}|g(s)| + \sup_{\sigma_1 \neq \sigma_2 \in [2^k\frac{R}{3}, 2^{k+1}R]} \left(\min_{i=1,2} \sigma_i^{\gamma_- + \alpha}\right)\frac{|g(\sigma_1) - g(\sigma_2)|}{|\sigma_1 - \sigma_2|^{\alpha}};
        \end{split}
    \end{equation*} whereas now it remains to substitute the above into the unweighted estimates for $u_k,g_k$ and taking supremum over $k \in \mathbb{N}$.
\end{proof}

\subsection{Parabolic estimates: parabolic Jacobi equation on scale-$1$ HS leaf}\label{appendix:ParabolicEsts}

\begin{proof}[Proof of Lemma \ref{lemma:ParabolicSchauderHS1}]
    Notice rewriting $(\frac{\partial}{\partial t} - L_{h_1})u = g$ as a radially symmetric equation in $\mathbb{R}^p$, we can obtain an uniformly parabolic equation with globally uniformly bounded coefficients everywhere. In the case of an ancient solution, for any fixed $t_0 \in (-\infty, -1)$, the non-standard interior-in-spacetime estimates in Theorem \ref{thm:brandt} applies: \begin{equation*}
        \begin{split}
            \sup_{t \in (t_0 + 1, 0]} \|u(\cdot, t)\|_{C^{2, \alpha}([0, 4])} & \lesssim_{p,q, \alpha} \sup_{t \in [t_0, 0]} \|u(\cdot, t)\|_{C^0([0, 5])} + \sup_{t \in [t_0, 0]} \|g(\cdot, t)\|_{C^{0,\alpha}([0, 5])} \\
            & \leqslant \sup_{t \leqslant 0} \|u(\cdot, t)\|_{C^0([0, 5])} + \sup_{t \leqslant 0} \|g(\cdot, t)\|_{C^{0,\alpha}([0, 5])},
        \end{split}
    \end{equation*} where we can now send $t_0 \searrow -\infty$ to deduce a $C^{2, \alpha}$ estimate over $t \in (-\infty, 0]$. Since $(1+s)^{\beta} \sim (1+s)^{\beta+j} \sim 1$ for all $j = 0,1,2$ and $s \in [0,5]$, the above is equivalent to a weighted estimate over some ball centred at the origin. Now it remains to show that the weighted estimate holds away from the origin. \\
    Let $\lambda_k = 2^{-k}$ for any $k \in \mathbb{N}$. Notice first $\lambda_k \rightarrow 0$ and consider the following choice of rescalings by $\lambda_k$: \begin{equation*}
      \begin{dcases*}
            u_k(s,t) := u\left(\frac{s}{\lambda_k}, \frac{t}{\lambda_k^2} \right); \\
            g_k(s, t) := \frac{1}{\lambda_k^2} g\left(\frac{s}{\lambda_k}, \frac{t}{\lambda_k}\right);
      \end{dcases*} \quad \text{ for all }\,\, (s, t) \in [0, \infty) \times (-\infty, 0].
    \end{equation*} Using the equation solved by $u,g$, we can deduce under the above choice of rescalings: \begin{equation*}
       \lambda_k^2g_k(s,t) = g\left(\frac{s}{\lambda_k}, \frac{t}{\lambda_k^2}\right) = \left(\left(\frac{\partial}{\partial t} - L_{h_1} \right)u\right)\left(\frac{s}{\lambda_k}, \frac{t}{\lambda_k} \right) = \lambda_k^2 \left(\left(\frac{\partial}{\partial t} - L_{h_{\lambda_k}} \right)u_k\right)(s,t).
    \end{equation*} Away from the origin, the RHS of the above equation degenerates to the linearised operator over the cone $\mathbf{C}_{p,q}$. More precisely, since $h_{\lambda_k} \rightarrow f_{\mathbf{C}_{p,q}}$ in the $C^{\infty}_{loc}((0, \infty))$ sense, we can deduce that the coefficients of $L_{\lambda_k}$ must be bounded uniformly in $k \in \mathbb{N}$. Thus the non-standard unweighted estimate gives us as above for the ancient solution: \begin{equation*}
        \sup_{t \leqslant 0} \|u_k(\cdot, t)\|_{C^{2, \alpha}([1,2])} \lesssim \sup_{t \leqslant 0} \|u_k(\cdot, t)\|_{C^0([\frac{1}{2}, 3])} + \sup_{t \leqslant 0} \|g_k(\cdot, t)\|_{C^{0,\alpha}([\frac{1}{2}, 3])},
    \end{equation*} Now notice unpacking the definition of our rescaling, we can rewrite the unweighted $C^{2, \alpha}$-norm into a weighted norm of $u$: \begin{equation*}
        \begin{split}
            \sup_{t \leqslant 0} \|u_k(\cdot, t)\|_{C^{2, \alpha}([1,2])} & = \sup_{t \leqslant 0}\left( \sum_{j = 0}^2 \sup_{s \in [1,2]} |u_k^{(j)}(s, t)| + \sup_{x \neq y \in [1,2]} \frac{|u_k''(x,t) - u_k''(y,t)|}{|x-y|^{\alpha}} \right) \\
            & = \sup_{t \leqslant 0} \left( \sum_{j = 0}^2 \lambda_k^{-j}\sup_{s \in [\lambda_k^{-1}, 2\lambda_k^{-1}]} |u^{(j)}(s, t)| + \lambda_k^{-(2+\alpha)}\sup_{s_1 \neq s_2 \in [\lambda_k^{-1}, 2\lambda_k^{-1}]} \frac{|u''(s_1, t) - u''(s_2,t)|}{|s_1 - s_2|^{\alpha}} \right) \\
            & \sim \sup_{t \leqslant 0} \left( \sum_{j = 0}^2 \sup_{s \in [2^k, 2^{k+1}]} s^j|u^{(j)}(s, t)| + \sup_{s_1 \neq s_2 \in [2^k, 2^{(k+1)}]} \left(\min_{i = 1,2} s_i^{2+\alpha}\right) \frac{|u''(s_1, t) - u''(s_2, t)|}{|s_1 - s_2|^{\alpha}}\right); \\
            \sup_{t \leqslant 0} \|u_k(\cdot, \tau)\|_{C^0([\frac{1}{2}, 3])} & = \sup_{t \leqslant 0} \sup_{s \in [\frac{1}{2}, 3]} |u(s, t)| = \sup_{t \leqslant 0} \sup_{s \in [\frac{1}{2}, 3]} |u(s/\lambda_k, t/\lambda_k^2)| = \sup_{t \leqslant 0} \sup_{s \in [2^{k-1}, 3\cdot 2^k]} |u(s, t)|; \\
            \sup_{t \leqslant 0} \|g_k(\cdot, t)\|_{C^{0,\alpha}([\frac{1}{2},3])} & = \sup_{t \leqslant 0} \left( \sup_{s \in [\frac{1}{2}, 3]} |g_k(s, t)| + \sup_{s_1 \neq s_2 \in [\frac{1}{2}, 3]} \frac{|g_k(s_1, t) - g_k(s_2, t)|}{|s_1 - s_2|^{\alpha}} \right)  \\
            & \sim \sup_{t \leqslant 0} \left( \sup_{s \in [2^{k-1}, 3\cdot 2^k]} |g(s, t)| + \sup_{s_1 \neq s_2 \in [2^{k-1}, 3\cdot 2^k]} \left(\min_{i = 1,2} s_i^{\alpha} \right) \frac{|g(s_1,t) - g(s_2,t)|}{|s_1 - s_2|^{\alpha}} \right).
        \end{split}
    \end{equation*} In particular, since we are working away from the origin, the unweighted estimate for each $k \in \mathbb{N}$ translates to the following weighted pointwise estimate for the unscaled function $u,g$ at an arbitrary $s \in [2^k, 2^{k+1}]$: \begin{equation*}
        \begin{split}
            \sup_{t \leqslant 0} & \left( \sum_{j = 0}^2 \sup_{s \in [2^k, 2^{k+1}]} s^j|u^{(j)}(s, t)| + \sup_{s_1 \neq s_2 \in [2^k, 2^{(k+1)}]} \left(\min_{i = 1,2} s_i^{2+\alpha}\right) \frac{|u''(s_1, t) - u''(s_2, t)|}{|s_1 - s_2|^{\alpha}}\right) \\
            & \lesssim \sup_{t \leqslant 0; s \in [2^{k-1}, 3\cdot 2^k]} |u(s, t)| + \sup_{t \leqslant 0} \left( \sup_{s \in [2^{k-1}, 3\cdot 2^k]} |g(s, t)| + \sup_{s_1 \neq s_2 \in [2^{k-1}, 3\cdot 2^k]} \left(\min_{i = 1,2} (1+s_i)^{\alpha} \right) \frac{|g(s_1,t) - g(s_2,t)|}{|s_1 - s_2|^{\alpha}} \right).
        \end{split}
    \end{equation*} Now it remains to multiply both sides of the above inequality by the non-degenerate weighting $(1+s)^{\beta}$ and taking supremum over $s \in [2^k, 2^{k+1}]$ and then over all $k \in \mathbb{N}$. This is precisely the weighted estimate in the statement away from the origin. 
\end{proof}

\bibliographystyle{alpha}
\bibliography{references}

\end{document}